\documentclass[12pt]{article}
\usepackage{amsmath, amssymb}
\usepackage[all]{xy}
\title{Orbifold modular invariants of fibrations of 
genus three \\ 
\:\: {\Large --- Castelnuovo-Horikawa index  and Hyperelliptic degree---}}
\date{}
\author{Tadashi Ashikaga}
\usepackage{graphicx}
\usepackage{pict2e}
\usepackage{amsthm}
\numberwithin{equation}{section}

\newtheorem{definition}{Definition}[section]
\newtheorem{lemma}[definition]{Lemma}
\newtheorem{theorem}[definition]{Theorem}
\newtheorem{prop}[definition]{Proposition}
\newtheorem{coro}[definition]{Corollary}
\newtheorem{remark}[definition]{Remark}
\newtheorem{example}[definition]{Example}

\newcommand{\wJ}{\widetilde{J}}

\newcommand{\wE}{\widetilde{E}}

\newcommand{\wf}{\widetilde{f}}
\newcommand{\wS}{\widetilde{S}}

\newcommand{\wF}{\widetilde{F}}
\newcommand{\wD}{\widetilde{D}}
\newcommand{\wP}{\widetilde{P}}

\newcommand{\ww}{\widetilde{w}}

\newcommand{\wDelta}{\widetilde{\Delta}}

\newcommand{\wdelta}{\widetilde{\delta}}
\newcommand{\wtheta}{\widetilde{\theta}}
\newcommand{\wpsi}{\widetilde{\psi}}

\newcommand{\whf}{\widehat{f}}
\newcommand{\whd}{\widehat{d}}

\newcommand{\whS}{\widehat{S}}
\newcommand{\whC}{\widehat{C}}
\newcommand{\whF}{\widehat{F}}

\newcommand{\whGamma}{\widehat{\Gamma}}
\newcommand{\be}{{\bf e}}

\newcommand{\bs}{{\bf s}}
\newcommand{\bo}{{\bf o}}
\newcommand{\bv}{{\bf v}}

\newcommand{\bB}{{\bf B}}
\newcommand{\bX}{{\bf X}}
\newcommand{\bY}{{\bf Y}}
\newcommand{\bC}{{\bf C}}
\newcommand{\bV}{{\bf V}}
\newcommand{\bGamma}{{\bf \Gamma}}
\newcommand{\bZ}{{\bf Z}}
\newcommand{\bI}{{\bf I}}

\newcommand{\bP}{{\bf P}}
\newcommand{\bJ}{{\bf J}}
\newcommand{\bL}{{\bf L}}
\newcommand{\bN}{{\bf N}}
\newcommand{\bA}{{\bf A}}

\newcommand{\bQ}{{\bf Q}}
\newcommand{\bD}{{\bf D}}

\newcommand{\bK}{{\bf K}}

\newcommand{\bS}{{\bf S}}
\newcommand{\bU}{{\bf U}}

\newcommand{\bO}{{\bf O}}
\newcommand{\bH}{{\bf H}}

\newcommand{\bff}{{\bf f}}

\newcommand{\bmm}{{\bf m}}
\newcommand{\cO}{{\cal O}}
\newcommand{\cH}{{\cal H}}
\newcommand{\cC}{{\cal C}}
\newcommand{\cB}{{\cal B}}
\newcommand{\cX}{{\cal X}}
\newcommand{\cM}{{\cal M}}
\newcommand{\cE}{{\cal E}}

\newcommand{\cL}{{\cal L}}
\newcommand{\cI}{{\cal I}}

\newcommand{\cA}{{\cal A}}
\newcommand{\cD}{{\cal D}}

\newcommand{\cP}{{\cal P}}

\newcommand{\cF}{{\cal F}}
\newcommand{\hF}{{\widehat F}}

\newcommand{\of}{\overline{f}}
\newcommand{\oF}{\overline{F}}
\newcommand{\oS}{\overline{S}}
\newcommand{\oM}{\overline{M}}
\newcommand{\oH}{\overline{H}}
\newcommand{\oE}{\overline{E}}
\newcommand{\ocE}{\overline{{\cal E}}}

\begin{document}

\maketitle


\begin{abstract}
We study geographical contributions of fiber germs,  
saying Castelnuovo-Horikawa indices,  
of non-hyperelliptic fibrations of genus 3 from the Castelnuovo line.
For this purpose, the study of degree of 
the pull back of hyperelliptic divisor 
$[\oH_3]$ on $\oM_3$ via the orbifold moduli map, 
saying Hyperelliptic degree, 
is essential.
By analyzing  the representations of automorphisms of 
hyperelliptic stable curves of genus 3 to their Kuranishi spaces and 
also localization of the signature of intersection 
forms via the monodromy data, 
we determine these two invariants.
\end{abstract}


\section{Introduction}
\label{Intro}

In this article, 
we study a non-hyperelliptic fibration of genus 3
\begin{equation}
\label{Eq1.1}
f: S \longrightarrow B,
\end{equation}
i.e. $f$ is a holomorphic map from a nonsingular complex surface $S$ to 
a nonsingular curve $B$ such that the general fiber of $f$ is a non-hyperelliptic 
curve of genus 3 assuming that $f$ is relatively minimal.  
In other words, $f$ is a one-parameter family of quartic curves admitting arbitrary degenerations including unstable fibers, 
which might be a traditional object from 19th century. 
In spite of atmosphere of simplicity of the definition, 
this object has a profound feature of complexity.
Our study is to detect a certain invariants determined by a neighborhood of a singular 
fiber or a certain special smooth fiber (say fiber germs). 
Our motivation comes from studies of the following: 

({\bf SI})  Surfaces of general type near the Castelnuovo line which is the 
geographical lower bound of canonical surfaces.

At the same time, this study deeply relate the following 
three subjects:

({\bf SII}) Simplest deformation of varieties whose degrees of canonical maps jump, 
i.e.
the specialization of non-hyperelliptic stable curves 
to a hyperelliptic stable curve of genus 3, 

({\bf SIII})  Representations of automorphisms of Riemann surfaces and stable curves of genus 3 
to some vector spaces consisting  of differential forms, and 
some properties of equi-symmetric strata of the moduli space of stable curves,

({\bf SIV}) Topological structure of fibered surfaces. In particular,  
a localization of the signature of intersection form.

In \S1.1, we explain our main motivation. 
In \S1.2, we explain our methods and the results.
In \S1.3, we comment on further historical backgrounds and related topics.

\subsection{Main motivation}
\label{sec1.1}
Our original motivation related to ({\bf SI}) as follows.
Let  $\cF_P=(f, f^{-1}(P)), \: P \in B$ be a fiber germ of (\ref{Eq1.1}).
In 1990, {\it the slope equality} for $f$
\begin{equation}
\label{Eq1.2}
K_S^2=3\chi(\cO_S)-10\chi(\cO_B)+\sum_{P \in B} {\rm Ind}(\cF_P), \:\:\:  
{\rm Ind}(\cF_P) \in \bZ_{\geq 0}, 
\end{equation}
was proved by Reid \cite{Reid}, 
where ${\rm Ind}(\cF_P)$ is (strictly) positive integer only 
for finite number of germs, 
which we call the {\it Castelnuovo-Horikawa index} of $\cF_P$$^{(*)}$.
\footnote{ (*) Reid \cite{Reid} call it Horikawa number and Horikawa \cite{certaingenus3} call it 
Castelnuovo index. We use this type of ``mixed name".
The symbol ${\rm Ind}(\cF_P)$ is due to \cite{certaingenus3}.}
We should also refer to the important contributions 
of Catanese-Ciliberto \cite{CC},  Beauville \cite{{Beauville}}, 
Konno \cite{KonnoOsaka},\cite{Konno1993} and Horikawa \cite{HorikawaNotes}.
Since (\ref{Eq1.2}) is crucial, 
we explain the historical background.

In 1977, for a genus 2 fibration $f: S \rightarrow B$, Horikawa \cite{Horikawagenus2} proved 
the slope equality 
\begin{equation}
\label{Eq1.3}
K_S^2=2\chi(\cO_S)-6\chi(\cO_B)+\sum_{P \in B} {\rm Ind}(\cF_P), \:\:\:  
{\rm Ind}(\cF_P) \in \bZ_{\geq 0}.
\end{equation}
Here ${\rm Ind}(\cF_P)$ is positive if and only if $\cF_P$ is one of types ${\rm I_k}, 
{\rm II_k}, {\rm III_k}, {\rm IV_k}, {\rm V}$  $( k \geq 1)$ whose values of  ${\rm Ind}(\cF_P)$ 
are $2k-1, \:2k, \:2k-1, \:2k, \:1$ respectively 
such that the structure of germ of each type is explicitly described.
Note that even if $\cF_P$ is a singular fiber germ, 
${\rm Ind}(\cF_P)$ equals to zero in the case where the 
``canonical double cover" has only rational double points, which is called 
a germ of type $0$.

Horikawa's analysis is deeply related to the geometry of surfaces 
on  the Noether line 
$K_S^2=2\chi(\cO_S)-6$ which is the geographical lower bound of surfaces of general type, 
and surfaces beyond this line 
$K_S^2=2\chi(\cO_S)-6+k_0$ for small positive integer $k_0$ (\cite{smallc12}).
These surfaces automatically have genus 2 fibrations over $B=\bP^1$ so that the structure of fibrations effect 
them.
The result \cite{Horikawagenus2} has many applications (cf. Xiao \cite{Xiao1985} etc.)

By going back to (\ref{Eq1.2}), the Castelnuovo line 
$K_S^2=3\chi(\cO_S)-10$ which is the geographical lower bound of canonical surfaces 
(\cite{Castelnuovo}, \cite[II,\S1]{smallc12}, see also \cite{Beauville}), i.e. 
surfaces whose canonical maps are birational onto images, 
have the same role as Noether line for (\ref{Eq1.3}).
The surface  on this line automatically has a non-hyperelliptic 
fibration $f$  over $B=\bP^1$ 
(except for small $p_g$) so that the singular fibers  comes from the resolution of rational double points of its canonical image, 
which we also  call a germ of type 0 (\cite{Castelnuovo}, \cite{AK1990}).

Konno \cite{Konno3pg6} studied canonical surfaces with $K_S^2=3\chi(\cO_S)-9$ and show that 
$S$ also  automatically has a fibration (\ref{Eq1.1}) over $B=\bP^1$ (except for small $p_g$) 
whose ``singular fiber germ" is of type 0 or, say (we call) of type ${\rm I_1}$ (\cite[\S9]{Konno3pg6}).
Type ${\rm I_1}$  fiber germ has a 
remarkable nature which realize the jumping phenomenon 
stated in ({\bf SII}), which we explain below in 
a little extended form.

 The exact geometric knowledge about the Castelnuovo-Horikawa index, or simply we call Index, 
 seems to be restricted 
 to the case where  Index$=0$ and $1$ which coincides with germs of type 0 and of type ${\rm I_1}$ respectively as above,  whereas Horikawa and Reid suggested some conjectural statements around 1990 as follows.
  
Horikawa \cite{certaingenus3} proposed the  following notion of germ of type ${\rm I_k}$ $(k \geq 1)$ such that 
the case $k=1$ coincides  with Konno's ${\rm I_1}$ which is geometrically natural 
$^{(*)}$.
\footnote{(*) As same as  Konno's description \cite[\S9]{Konno3pg6}, 
this equation expresses the relative canonical image of $f$.
We comment that, other types of germs called of type ${\rm II_k}$ $(k \geq 2)$ 
and ${\rm III_2}$ are also proposed in \cite{certaingenus3}.}
Let $Q$ be a conic, $(A, B)$ a pair of a conic and a quartic curve in $\bP^2$ and 
$\Delta=\{ t \in \bC \:|\: |t| < \epsilon \}$.
Let $S'$ be a surface on $\bP^2 \times \Delta$ defined by the non-normal family of quartic curves
\begin{equation}
\label{Eq1.4}
Q^2+t^kAQ+t^{2k}B=0, 
\end{equation}
such that, after successive  blowing ups along the ideal $(Q, t)$, the resulting surface $S''$, i.e.
\begin{equation}
\label{Eq1.5}
\xi^2+A\xi+B=0, \:\:\:\: t^k\xi-Q=0, 
\end{equation}
is assuming to have only rational double points.
Let $S \rightarrow S''$ be the resolution of singularities and 
$f: S \rightarrow \Delta$ be the natural map induced from the projection 
of the ambient space.
The fiber germ of type ${\rm I_k}$ is defined by this germ $\cF=(f, f^{-1}(0))$.

If $Q$ is a smooth conic and $A, B$ are generic in (\ref{Eq1.4}), then the fiber $f^{-1}(0)$ 
itself is a smooth hyperelliptic curve of genus 3, 
i.e. $f$ is a jumping family in the sense of ({\bf SII}).
One can check that ${\rm Ind}(\cF)=k$ for this germ.
Since the isomorphism class of $f^{-1}(0)$  is independent of $k$, 
the ``depth" of non-normality of the equation  (\ref{Eq1.4}) only distinguishes the 
Casteluovo-Horikawa index.
If $Q$ is singular conic or $A, B$ are rather special, then a more complicated fiber appears.

On the other hand, Reid \cite[p.8]{Reid} also essentially discussed this germ and suggested to consider 
the nature of ``k" as the local intersection multiplicity 
between the image of the moduli map of $f$ and the hyperelliptic divisor $[\oH_3]$ 
on Deligne-Mumford compactification $\oM_3$ of genus 3.

In this direction, 
the work of Cornalba-Harris \cite{CH} for the proof in semi-stable case 
of Xiao's slope inequality \cite{Xiao87} is important.
Tan \cite{Tan2010} \cite{Tan} and 
Chen-Lu-Tan \cite{CLT} also rigorously formulated the 
{\it modular invariant}, whose ``spirit" says that fundamental invariants of fiber germs 
could be pulled back from the moduli space via the moduli map.
According to their method, the above idea should be formulated as follows.

Let 
$f:S \rightarrow \Delta, \: F=f^{-1}(0)$ 
be a degeneration 
of non-hyperelliptic curves of genus 3 in general, and 
$J_f: \Delta \rightarrow \oM_3$ be the holomorphically extended moduli map of $f$.
By definition, if $F$ is semi-stable,  then the image $J_f(0)$ is the isomorphism class 
$[F']$ of $F'$ which is the stable curve obtained from $F$ by the contractions of chains of 
$(-2)$ curves.
If $F$ is unstable, then $J_f$ is defined via the stable reduction and the valuative criterion.
Namely, there exists $n \in \bN$ such that the base change 
$S \times_{\Delta} \wDelta \rightarrow \wDelta$ via the covering of disks 
$\wDelta \ni t \longmapsto t^n \in \Delta$  birationally has a stable model 
$\wf:\wS \rightarrow \wDelta, \: \wF=\wf^{-1}(0)$.
Then we have  the natural moduli map $J_{\wf}:\wDelta \rightarrow \oM_3$ which descend 
to $J_f(0)=[\wF]$.

We define the {\it hyperelliptic degree} $d_H(\cF)$ (or $d_{H}(f)$) of  fiber germ 
$\cF=(f, f^{-1}(0))$ by
\begin{equation}
\label{Eq1.6}
d_H(\cF)(=d_{H}(f)):=\frac{1}{n} \cdot {\rm deg}_0 (J_{\wf}^*[\oH_3])
=\frac{1}{n} \cdot {\rm I}_{J_{\wf}(0)} \left( J_{\wf}(\wDelta), [\oH_3] \right) \in \bQ, 
\end{equation}
where ${\rm deg}_0$ is the degree at the origin $0$ of the pull back divisor on $\wDelta$ interpreted the 
local intersection multiplicity $ {\rm I}_{J_{\wf}(0)}$ on $\oM_3$ at $J_{\wf}(0)$.
$d_H(\cF)$ is well-defined independent of the choice of $n$.
(We will introduce more computable definition for 
$d_H(\cF)$, see also Remark \ref{Remhypmult}.)
If $\cF$ is a generic germ of type ${\rm I_k}$, then one can check that $k=d_H(\cF)$.

Now for any genus $g$, 
$(J_f, \oM_g)$ has an orbifold structure itself in nature.
Based on the bordefication of Teichm\H{u}ller space due to Hubbard-Koch \cite{HK}, 
Matsumoto \cite{M2020} constructed a more precise orbifold structure $\oM_g^{{\rm orb}}$ on $\oM_g$, and the 
corresponding orbifold moduli map $J_f^{{\rm orb}}$ was also 
constructed (\cite[\S6.2]{AM}, \cite{Matsumoto2012}).
By using a bordefication \cite[\S4]{AM} of 
the result of Arbarello-Cornalba \cite{AC2009} about the relation of Teichm\H{u}ller space 
and Kuranishi space, 
the local structure of $(J_f^{{\rm orb}}, \oM_g^{{\rm orb}})$ could be 
identified with 
the natural map to the Kuranishi space of stable curves with a given type of automorphism, 
i.e. to a neighborhood of the equi-symmetric stratum of Catanese \cite{Catanese2012} or \cite[\S5.5]{AM}.
We call invariants obtained by the nature of $(J_f^{{\rm orb}}, \oM_g^{{\rm orb}})$ as 
{\it orbifold modular invariants}, which is presented 
in the title of  this  article.
We will discuss from this point of  view.

By going back to $g=3$, 
the topological monodromies of degenerations of genus 3 was
classified by \cite{AI}, 
which naturally induce the classification of automorphisms of stable curves of 
genus 3 for given equi-symmetric moduli points. i.e. is related to 
the subject ({\bf SIII}).
Then the natural question 
to detect the invariants $d_H(\cF)$ and ${\rm Ind}(\cF)$ 
for each list of this classification table arises. 
Our central aim is to answer this question, i.e. 

\medskip

{\bf (Central-Aim)} \ 
{\it For any fiber germ $\cF$ of a non-hyperelliptic fibration of genus 3, 
we determine the value of the hyperelliptic degree $d_H(\cF)$ 
and Castelnuovo-Horikawa index  ${\rm Ind}(\cF)$ explicitly. 
The former is done in Part I, and the latter is done in Part II.}

\medskip

At the same time, several parts in this articles 
are devoted to some discussions 
in more general setting of higher genus fibrations 
for the following aims.

\medskip
{\bf (Sub-Aims)} \ 
{\it Develop the studies of the following subjects;

{\bf (SV)} 
Detailed properties of orbifold moduli maps 
after \cite[\S6]{AM}.

{\bf (SVI)} 
Inductive methods to reduce the problem 
for a degeneration of genus $g$ to 
some problems of degenerations of genus $\leq g-1$. 

{\bf (SVII)} 
Invariants of fiber germs of maximal-gobal fibrations 
of odd genus.
}

\medskip

For instance, the discussions in \S3 are 
related to ({\bf SV}), those in \S7 are related to 
({\bf SVI}) and those in \S8.1 are related to ({\bf SVII}).

\subsection{Our methods and the results}
\label{subsec1.2}

The article is  divided into three Parts, i.e. Part I 
for the discussions of hyperelliptic degree, 
Part II for those of Castelnuovo-Horikawa index and 
Part III for summarizing the important Tables which 
are proved in Parts I and II.
Here we explain the  idea of our methods and the main results 
of the former two Parts.

\medskip

\noindent {\bf 1.2.1 \: Hyperelliptic degree (Part I)}

\medskip

We start to explain roughly the general viewpoint mainly discussed in \S3.
Let $f:S \rightarrow \Delta=\{ t \in \bC \:|\: |t| \leq \epsilon \}, \: F=f^{-1}(0)$ 
be a degeneration of curves of genus $g \geq 2$.
Let $\Sigma_g$ is a topological structure of Riemann surface of genus $g$, 
and $\mu_f:\Sigma_g \rightarrow \Sigma_g$ be the monodromy map of $f$. 
Then there exists an admissible system of simple closed curves 
$\cC=\{ \cC_1, \cdots, \cC_k \}$ on $\Sigma_g$ ($0 \leq k \leq 3g-3$) 
such that 
the restriction to the complement of the support of $\cC$ 
is isotopic a periodic map of period (say) $N$; 
$\mu_f^N |_{\Sigma_g \setminus {\rm supp} \:\cC} 
\simeq {\rm Id}_{\Sigma_g \setminus {\rm supp} \:\cC}$.

Let 
$h: \wDelta=\{ u \in \bC \:|\: |u| \leq \epsilon^{1/N} \} \ni u \longmapsto t=u^N \in \Delta$
be the covering map of disks of degree $N$.
Then there exists a stable degeneration 
$\wf: \wS \longrightarrow \wDelta, \: \wF=\wf^{-1}(0)$
with at most $A$-type singularities on $\wS$ and a cyclic group 
$G=\bZ/N\bZ$ acts on $\wf$ such that the quotient family 
$f^{\sharp}:S^{\sharp}=\wS/G \longrightarrow \Delta=\wDelta/G$ is 
birationaly equivalent to $f$.
We call 
\begin{equation}
\label{Beqorbmodel}
(f^{\sharp}, \wf, G, \wF)
\end{equation}
the {\it orbifold model} (or {\it orbifold structure})
of $f$ (\cite[Def.~6.5]{AM}).
Now let 
$$
\psi: \bX \longrightarrow \bB, \:\:\: \wF \cong \psi^{-1}(\bo), \:\: \bo \in \bB
$$
be the standard Kuranishi family of 
the stable curve $\wF$ (cf.\cite[Chap.XI, \S6]{ACG}) such that 
${\rm Aut}(\wF)$ acts on $\psi$.
Then there exists a natural holomorphic map 
$$
\wJ_{\wf}: \wDelta \longrightarrow \bB, \:\:\: J_{\wf}(0)=\bo,
$$ 
so that the restricted 
family of $\psi$ over the image 
$\psi^{-1}(\wJ_{\wf}(\wDelta)) \longrightarrow \wJ_{\wf}(\wDelta)$ 
has $G$-action and the pull back of this family via $\wJ_{\wf}$ 
induce the above orbifold structure of $f$.
We call
($\wJ_{\wf}, G$) the {\it orbifold moduli map} of $f$ 
(\cite[Def.~6.7]{AM}), which has the following property.

There exists a system of special coordinates ($z_1, \cdots, z_{3g-3}$) 
saying {\it Harris-Mumford coordinates} on $\bB$ 
and $3g-3$ pseudo-periodic functions $\varphi_i(u)$ ($1 \leq i \leq 3g-3$) 
such that the map $\wJ_{\wf}$ is given by 
$z_i=\varphi_i(u)$ (\cite[Def.~6.8, Th.~6.12]{AM}), i.e.
there exist natural numbers saying {\it the multiplicity} 
$\gamma_i$ and {\it the period} $N_i$ of $\varphi_i(u)$ so that 
the Taylor expansion at the origin satisfies
$\varphi_i(u)=\sum_{k=0}^{\infty} c_ku^{\gamma_i+kN_i}$ for 
$c_k \in \bC, c_0 \not= 0$.
We call 
$$
\bs(\varphi_i):=\frac{\gamma_i}{N_i}
$$
{\it the analytic screw number} of $\varphi_i(u)$ (\cite[Def.~6.11]{AM}).
The special importance of this notion comes from the fact 
that the hyperelliptic degree is nothing but a certain analytic screw 
number, which we will soon explain.

Now we decompose this positive rational number into
$$
\bs(\varphi_i)=\{ \bs(\varphi_i) ]+\bK(\varphi_i), \:\:\:\:
\{ \bs(\varphi_i) ] \in (0,1], \:\:\bK(\varphi_i) \in \bZ_{\geq 0}, 
$$
and we call $\{ \bs(\varphi_i) ]$ and 
$\bK(\varphi_i)$ {\it the leading term} and {\it the proper-integral term} 
of $\varphi_i(u)$ respectively.
Then the leading term $\{ \bs(\varphi_i) ]$ is determined by the 
eigen-value with respect the action of $G$ on 
the space of differntial forms 
\begin{equation}
\label{Eqimpvecsp}
\bV:=H^0(\wF, \omega_{\wF} \otimes \Omega_{\wF}^1)
\end{equation} 
in principle (\cite[Th.~6.12]{AM}), 
while the proper-integral term $\bK(\varphi_i)$ could take 
any non-negative integer.
Furthermore, for any preassigned non-negative integer $k$, there exists 
such a degeneration with $\bK(\varphi_i)=k$ 
by \cite[Th.~6.12]{AM}, 
but we might have omitted the detailed  proof of \cite[Th.~6.12]{AM}
by saying simple suggestion.
Therefore we prove again 
this ``freeness property" of parameter $\bK(\varphi_i)=k$ in Theorem 3.6.

Here we need more information for the map $\wJ_{\wf}$ 
in the special case where the moduli point $\wJ_{\wf}(0)$ is a 
hyperelliptic stable curve while $\wJ_{\wf}(t)$ for $t \not= 0$ 
is non-hyperelliptic, i.e. 
we should take care of the hyperelliptic locus $\bH$ on 
$\bB$ carefully.
For this purpose, we introduce the notion of 
{\it the mixed Harris-Mumford coordinates} ($z_1, \cdots, z_{3g-3})$ 
on $\bB$ such that 
some of ($2g-1$) parameters of them are the coordinates of the 
submanifold $\bH$ (Definition 3.11).
Then we extend the results of \cite[Th.~6.12]{AM} and Theorem 3.6 
to Theorems 3.12 and 3.13 by considering ``deformation directions" 
of $\wJ_{\wf}(0)$ to $\bB \setminus \bH$ or $\bH$.

Now, for an automorphism $\mu$ of a stable curve $\wF$, 
the notion of power $\mu^m$ ($m$-times composition) 
is extended as follows.
The data of $\mu$ consist of automorphisms of irreducible components 
of $\wF$ which are compatible with the action of $\mu$ to the dual 
graph of $\wF$.
Then we only choose a certain special components of $\wF$ and take 
some powers of the restriction to them of $\mu$ without 
disturbing the action of the dual graph.
We call this operation a {\it local power} of $\mu$ (\S3.4).
Then the leading term of an analytic screw number for some Harris-Mumford 
coordinate behave very simple under this operation (Proposition 3.7).
This fact will simplify our calculations in \S5.

From now on, we assume that $f$ is a {\it mixed} non-hyperelliptic 
degeneration of genus 3, i.e. the stable reduction fiber $\wF$ is hyperelliptic.
Since $g=3$, $\bH$ is a smooth divisor on $\bB$.
Then the hyperelliptic degree $\wF$ should be formulated (Definition 4.1) as 
\begin{equation*}
d_H(f)=\frac{1}{N} \cdot {\rm deg}_0 (\wJ_{\wf}^*[\bH]).
\end{equation*}
Let ($z_1, \cdots, z_6$) be the mixed Harris-Mumford coordinates on $\bB$ 
such that ($z_1, \cdots, z_5$) are the coordinates of $\bH$, i.e. 
$\bH$ is defined by $z_6=0$.
We express the map $\wJ$ by $z_i=\varphi_i(u)$ for $1 \leq i \leq 6$.
Then, as we already suggested, $d_H(f)$ coincides with 
the analytic screw number for $\varphi_6$ (Proposition 4.4);
$$
d_H(f)=\bs(\varphi_6).
$$
Our next task is to determine the leading term 
$\{ d_H(f)]:=\{ \bs(\varphi_6)]$.
Since the local structure of $\bB$ could be identified with 
an open  neighborhood at the origin of 
${\rm Ext}^1(\Omega_{\wF}^1, \cO_{\wF})$, 
which is the dual vector space of $\bV$ in (\ref{Eqimpvecsp}).
By (3.10), we have the exact sequence 
\begin{equation}
\label{EqTandV}
0 \longrightarrow T \longrightarrow \bV 
\longrightarrow V \longrightarrow 0, 
\end{equation}
where $V$ is the space 
of logarithmic quadratic differential forms of the normalized 
components of $\wF$ and 
T is the space of torsion sheaves at nodes of $\wF$.
Then there exists $\bv \in T$ or $\bv \in V$ such that 
the dual vector of $\bv$ could be identified with $z_6$.
We call $\bv$ 
{\it the $\bH$-vertical vector} (Definition 4.3).
Then the problem for $\{ d_H(f)]$ is reduced to determine 
the eigenvalue of $\bH$-vertical vector $\bv$ 
with respect to the action 
of the generator $\mu$ of $G$.
If $\bv \in T$, then this eigenvalue is directly calculated by 
the expression (2.2).
In the case where $\bv \in V$, if we know {\it the dressed total 
valency} (dTV for short) of $\mu$, 
then it is determined by Proposition 2.2.

Here, the data of topological monodromies 
of degenerations of 
genus 3 are classified by \cite{AI}, 
which are interpreted to the data of dTV's 
of automorphisms of stable curves of genus 3 (\cite{Tak}, \cite[\S6.1]{AM}).
Among them, those for hyperelliptic stable curves are 
selected by the interpretation of the data of 
hyperelliptic degeneration by Ishizaka \cite{I2004}.
More precisely, 
the types of irreducible decompositions of hyperelliptic 
stable curves of genus 3 are 
classified into 10 types (A) $\sim$ (N) 
in Figure I of \S2.2, 
and dTV's for automorphisms of each type are determined by \cite[Th.~1.8]{I2004}.

Moreover, by the arguments of powers or local powers of automorphisms, 
the problem is reduced to the case of some small classes of dTV's among all 
the possible ones by 
the results of  
Ishizaka \cite{Ishizaka2} and Hirose \cite{Hirose2010Osaka}.

Now we divide the above 10 types (A) $\sim$ (N) into 4 series 
$\overline{A}$, $\overline{B}$, $\overline{E}$ and $\overline{L}$ 
as in \S2.2.
If $\wF$ is in series $\overline{E}$, then 
the $\bH$-vertical vector $\bv$ belongs to $T$ in (\ref{EqTandV}).
Otherwise $\bv$ belongs to $V$.
The explicit determination of $\bv$ for each series 
could be done  by following  principally 
the method in \S3.5.
If $\wF$ contains an elliptic component, then 
we mainly use theta functions.
The whole $\bH$-vertical vectors and their desired 
eigenvalues are determined in \S5, which are summarized in Table I in \S12.1.
These calculations are the central part of 
Part I.

We obtain the following theorem.

\bigskip

\noindent {\bf Main Theorem I} (Theorem \ref{mainthm}) \ {\em 
Let $f:S \rightarrow \Delta$ be a mixed non-hyperelliptic degeneration 
of genus $3$.
Then 
the hyperelliptic degree of $f$ is determined  by 
\begin{equation}
\label{EqinMainTh}
d_{\cH}(f)= \whd_{\cH}(f) + \cL
\end{equation}
where 
the value $\whd_{\cH}(f)$  $(0 <  \whd_{\cH}(f) \leq 1)$  
is given by Table I in \S12. 
for each monodromy data 
and $\cL$ is a non-negative integer.

Conversely, for a given monodromy data,  
the value $\whd_{\cH}(f)$ in Table I in \S12 and any non-negaive integer $\cL$, 
there exists a mixed non-hyperelliptic 
degeneration $f:S \rightarrow \Delta$ of genus $3$ 
whose hyperelliptic degree coincides with $\whd_{\cH}(f)+\cL$.
}

\bigskip

\noindent {\bf 1.2.2 \: Castelnuovo-Horikawa index  (Part II)}

\medskip

Our strategy to calculate ${\rm Ind}(\cF)$ comes 
from the one given in \cite{AY} and \cite{A2010} 
which is related to the localization of the  signature for 
a  maximal-gonal fibration of 
odd genus, and we realize it here specially 
in the case where $g=3$ by the following steps.

\medskip

(Step 1) \ 
We calculate the orbifold pull back of the Harris-Mumford 
divisor $\cD_{HM}$ in ${\rm Pic}_{\bQ}(\oM_g)$ (\cite{HM}).
In the case where $g=3$, $\cD_{HM}$ coincides with 
the hyperelliptic divisor $[\oH_3]$ on $\oM_3$, 
and this process is nothing but to calculate 
$d_H(\cF)$ which is done in Part I.

(Step 2) \ We translate $d_H(\cF)$ into 
the orbifold pull back, 
saying $\sigma^{{\rm orb}}(\cF)$, of the 
signature divisor $\sigma_{{\rm sign}} \in 
{\rm Pic}_{\bQ}(\oM_3)$ (\cite{Smith}, \cite{AY}).

 (Step 3) \ We determine the local signature 
 $\sigma(f,F)$ of the original degeneration $f$ 
 by calculating the difference 
 $\sigma(\cF)-\sigma^{{\rm orb}}(\cF)={\rm Lsd}(\cF)$ 
 which is called  {\it the local signature defect} (\cite{A2010}).
 
 (Step 4) \ We  translate 
 $\sigma(f,F)$ into ${\rm Ind}(\cF)$ explicitly.
 
 \medskip
 
We will realize (Step 2) $\sim$ (Step 4) in Part II.
We explain these processes more closely.

 For a moment, let $f:S \rightarrow B$ be a fibration of genus $g \geq 2$ in general, and 
${\rm Sign}(S)$ be the signature of intersection form on $H^2(S, \bQ)$.
If $f$ has a ``good condition", then a local signature $\sigma(\cF_P) \in \bQ$ is well-defined which satisfies
\begin{equation}
\label{BEq1.3}
{\rm Sign}(S)=\sum_{P \in B} \sigma(\cF_P) \:\:\:\:\:\: ({\rm finite \:\: sum}).
\end{equation}
Moreover, if $f$ satisfies a ``further good condition", then 
the slope inequality is also formulated such that the ``Horikawa index" 
${\rm Ind}(\cF) \in \bQ_{\geq 0}$ with respect to this equality 
and $\sigma(\cF_P)$ 
have the relation given in \cite[(2.1.3)]{AK}.

Now by going back to our $g=3$ case, 
it follows from the argument in \S8 that the {\it Harris-Mumford local signature} $\sigma_{HM}(\cF)$ 
given by \cite[Cor.~4.3]{AY} and the Castelnuovo-Horikawa index ${\rm Ind}(\cF)$ satisfy 
the above condition. i.e.  the following relation induced by \cite[(2.1.3)]{AK} holds:
\begin{equation}
\label{BEq1.4}
{\rm Ind}(\cF)=\frac{9}{4} \sigma_{HM}(\cF) +\frac{5}{4} \cE_{{\rm top}}(\cF).
\end{equation}
Here $\cE_{{\rm top}}(\cF)$ is the {\it topological Euler contribution} (cf. \cite[Ch.III \S11]{BHPV}), 
i.e. the difference between the topological Euler numbers of the central fiber and the general fiber 
$\cE_{{\rm top}}(\cF)=\chi_{{\rm top}}(f^{-1}(0))+4$.
The local signature $\sigma_{HM}(\cF)$ is defined for any odd genus $g$ (\cite[Def.~4.1]{AY}) 
by using the Harris-Mumford divisor $\cD_{HM}$  
consisting of ``non maximal-gonal" curves on $\oM_g$ studied by \cite{HM}.
In our case $g=3$, $\cD_{HM}$ is nothing but the divisor of hyperelliptic stable curves $[\oH_3]$ on $\oM_3$,  as we 
already mentioned.
Since the hyperelliptic degree $d_H(\cF)$ 
is the degree of the pull back of $\oH_3$ via 
the orbifold moduli map by definition, it is applicable.
In fact, $\sigma_{HM}(\cF)$ in (\ref{BEq1.4}) is 
given by (cf. \cite[Cor.~4.3]{AY})
\begin{equation}
\label{BEq1.5}
\sigma_{HM}(\cF)=\frac{4}{9}d_H(\cF)+\frac{N_{{\rm sep}}}{3N}-\frac{5N_{{\rm nosep}}}{9N}
+{\rm Lsd}(\cF)+\sharp {\rm Cont}.
\end{equation}

We explain the other right-hand terms of (\ref{BEq1.5}).
We again consider the orbifold model (\ref{Beqorbmodel}) of $f$.
Then the natural number $N_{{\rm sep}}=\sum n(P_i)$  is defined by the summation of Milnor numbers of 
$A_{n(P_i)}$-singularities  
at the germs $(\wS, P_i)$ of separated nodes $P_i$ on $\wF$, and $N_{{\rm nosep}}$ is that of 
non-separated nodes.
The non-negative integer $\sharp {\rm Cont}$ is the number of times of $(-1)$-contractions from the normally minimal model 
$f':S' \rightarrow \Delta$ 
to the relatively minimal model $f$ (cf. \S3, Diagram I).

Let $\wf':\wS' \rightarrow \wDelta$ be the fibration obtained by the resolution of singularities 
$\wS' \rightarrow \wS$, i.e. $\wf'$ is the semi-stable reduction of $f$.
By considering the manifold with real boundary $(\wS', \partial \wS')$, 
let ${\rm Sign}(\wS')$ be the signature of the intersection form on $H^2(\wS', \partial \wS')$ 
and $\eta( \partial \wS', h_{\partial \wS'})$ be the eta invariant 
of Atiyah-Patodi-Singer \cite{APS} with respect to 
some metric $h_{\partial \wS'}$.
By considering the similar invariants for $f'$, 
the local signature defect ${\rm Lsd}(\cF)$ (\cite[\S5]{A2010}) is defined by 
$$
{\rm Lsd}(\cF) \:(={\rm Lsd}(f)) :={\rm Sign}(S')+\eta( \partial S', h_{\partial S'})
-\frac{1}{N}\left( {\rm Sign}(\wS')+\eta( \partial \wS', h_{\partial \wS'}) \right).
$$
Then ${\rm Lsd}(\cF)$ is explicitly described in terms of the monodromy data 
of $f$ (\cite[Cor.~5.2.2]{A2010}) 
independent of the choice of the metric.
Note that the notion of ${\rm Lsd}(\cF)$ is an analogy of the ones studied by Hirzeruch-Zagier \cite{HZ}, 
and the main term of \cite[Cor.~5.2.2]{A2010} is a ``geometric expression" of Dedekind sum.

Now from (\ref{BEq1.4}) and  (\ref{BEq1.5}), we have
\begin{equation}
\label{BEq1.6}
{\rm Ind}(\cF)=d_H(\cF)+\frac{9}{4}{\rm Lsd}(\cF)+\frac{5}{4} \cE_{{\rm top}}(\cF)
+\frac{3N_{{\rm sep}}}{4N}-\frac{5N_{{\rm nosep}}}{4N}
+\frac{9}{4}\sharp {\rm Cont}.
\end{equation}
Each right-hand term of (\ref{BEq1.6}) except for $d_H(\cF)$ is a topological invariant, 
and is expressed in terms of the monodromy data by using Lemma 7.5, \cite[Cor.~5.2.2]{A2010} 
and so on.
In order to calculate explicitly the right-hand terms, 
we introduce the following notion.

Let $\wF_i$ be the proper pull back of an irreducible component $F_i$ of $\wF$ 
via normalization.
Then there exists a degeneration $\of_i: \oS_i \rightarrow \Delta$ such that 
the monodormy of $\of_i$ is periodic whose total valency essentially coincides with 
the dressed total valency with respect to $\wF_i$ of the original monodromy of $f$, 
and the central fiber of the precise stable reduction of $\of_i$ is isomorphic to $\wF_i$.
We call $\of_i$ a {\it sub-degeneration} of $f$ (Def.~7.3 and Lemma 7.4).
Note that this notion is ``the converse" of 
{\it Matsumoto-Montesinos bonding} of Takamura \cite[Chap.~XII]{Tak} 
in some sense (see also \cite[Chap.3]{MM}, \cite[p.201]{AI}).
We have several sub-degenerations according to the number of irreducible 
components of $\wF$.
Now we define the ``term of contribution" to ${\rm Ind}(\cF)$ of $\of_i$ by 
\begin{equation}
\label{BEq1.7}
{\rm sub}(\of_i)=\frac{9}{4}{\rm Lsd}(\of_i)+\frac{5}{4}\chi_{{\rm top}}(\of_i^{-1}(0))
+\sharp {\rm Cont}(\of_i).
\end{equation}
Note that the necessary data, i.e. the cases $g \leq 3$, of the right-hand terms of (\ref{BEq1.7}) 
are calculated in Tables II, III, IV in \S13.
Then our formula (Theorem \ref{Thgenus3}) 
says that the Index is a summation of hyperelliptic degree, 
the contributions of sub-degenerations and other correction terms 
\begin{align}
\label{BEq1.11}
{\rm Ind}(\cF)=&d_H(\cF)+\sum_{i \in \overline{Irr}} {\rm sub}(\of_i)
+\sum_{P \in \overline{Nod}_{S}^{NA}} c_{S}^{NA}(P)
+\sum_{P \in \overline{Nod}_{S}^{A}} c_{S}^{A}(P) \notag \\
 &+\sum_{P \in \overline{Nod}_{NS}^{NA}} c_{S}^{NA}(P)
+\sum_{P \in \overline{Nod}_{SN}^{A}} c_{S}^{NA}(P)
+5-\sharp{\rm dcon}(f), 
\end{align}
where the correction terms are the summations of some contributions 
of nodes depending on their types (non-separated, separated, non-amphidrome 
and amphidrome) defined in \S \ref{subesecA} and 
the disappeared contraction number defined by 
(\ref{dcontdef}).

We have determined the values $d_H(\cF)$ by Main Theorem I.
We determine the other terms of (\ref{BEq1.11}) 
for all the possible fiber germs in subsections 
of \S \ref{VCHI}, 
which is the central part of our calculations in Part II.
Then we have the following classification theorem. 
We remenber that $f$ is mixed (resp. non-mixed) iff $\wF$ is 
hyperelliptic (resp. non-hyperelliptic).

\bigskip

\noindent {\bf Main Theorem II} (Theorem \ref{MT1}) 
\quad 
{\em 
Let $(f, F)$ be a nonhyperelliptic fiber germ of genus 3, and   
$L=\bK(d_H(f, F))$ be the proper integral part of its hyperelliptic degree.
Let $\overline{\cA}_{{\rm sep}}$ be the set of orbits of separated annuli with respect to the 
monodromy map $\mu_f$, and 
$K=\sum_{\cA \in \overline{\cA}_{{\rm sep}}}\bK(\cA)$ be the summation of the 
proper integral part of the absolute value of the screw number $\bs(\cA)$.
Then there exists an integer $\cI_0(f, F)$ which is 
uniquely determined by Nielsen-Matsumoto-Montesios'  data for $\mu_f$  
such that the Castelnuovo-Horikawa index is given by
\begin{equation}
\label{BEqInd1}
{\rm Ind}(f,F)=\cI_0(f, F)+L+2K.
\end{equation}
More precisely, we can divide into the following four cases:

{\rm (i)} \ If $f$ is non-mixed and $\overline{\cA}_{{\rm sep}}=\emptyset$, 
then 
${\rm Ind}(f,F)=\cI_0(f, F)$. 

{\rm (ii)} \ If $f$ is mixed and $\overline{\cA}_{{\rm sep}}=\emptyset$, 
then 
${\rm Ind}(f,F)=\cI_0(f, F)+L$.

{\rm (iii)} \ If $f$ is non-mixed and $\overline{\cA}_{{\rm sep}} \not= \emptyset$, 
then 
${\rm Ind}(f,F)=\cI_0(f, F)+2K$.

{\rm (iv)} \ If  $f$ is mixed and $\overline{\cA}_{{\rm sep}} \not= \emptyset$.
then 
${\rm Ind}(f,F)=\cI_0(f, F)+L+2K$.  

\noindent Then the classification of germs via the values of $\cI_0(f, F)$ in the cases 
where {\rm (i)}, {\rm (ii)}, {\rm (iii)}, {\rm (iv)} are given by  
Tables VII, VIII, IX, X in \S15 respectively.
}

\bigskip

If $f$ is semi-stable, then $\cI_0(f, F)=0$.
Therefore $\cI_0(f, F)$ might be non-zero only if $f$ is unstable.
We call $\cI_0(f, F)$ {\it the unstable defect} of ${\rm Ind}(f,F)$ 
(Definition 6.2).

Since $\bK(\cA) \geq -1$ in general, $K$ might be negative in some case.
Since the non-negativity of ${\rm Ind}(f,F)$ is essential, 
by setting 
$K^{+}=\sum_{\cA \in \overline{\cA}_{{\rm sep}}}max \left(\bK(\cA), 0 \right)$ 
and $\widetilde{\cI_0}(f, F)=\cI_0(f, F)+2(K-K^{+})$, 
we rewrite (\ref{BEqInd1}) as a summation of non-negative integers 
\begin{equation}
\label{BEqInd2}
{\rm Ind}(f,F)=\widetilde{\cI_0}(f, F)+L+2K^{+}, \:\:\:\: L \geq 0, \:K^{+} \geq 0, \:
\widetilde{\cI_0}(f, F) \geq 0.
\end{equation}
Here $\widetilde{\cI_0}(f, F)$ is easily determined from $\cI_0(f, F)$ 
and satisfies $0 \leq \widetilde{\cI_0}(f, F) \leq 5$ (Corollary 6.3).
One may consider $\widetilde{\cI_0}(f, F)$ as {\it the initial value} of 
${\rm Ind}(f,F)$,  and $L$ and $K^{+}$ as the ``free parameters", 
i.e. we have the following existence theorem.

\bigskip

\noindent {\bf Main Theorem III} (Theorem \ref{ThmainII}) \quad 
{\em 
For the existence of non-hyperelliptic fiber germs $(f, F)$ of genus 3, 
we have the following:

{\rm (i)} \ For any data $\cI_0(f, F)$ in Table VII in \S15,  
there exists a non-mixed germ $(f, F)$ with 
$\overline{\cA}_{{\rm sep}}=\emptyset$ 
such that the Castelnuovo-Horikawa index satisfies 
${\rm Ind}(f,F)=\cI_0(f, F)$.

{\rm (ii)} \ For any non-negative integer $\ell$ and a data $\cI_0(f, F)$ 
in Table VIII in \S15, there exist a mixed germ $(f, F)$ 
with $\overline{\cA}_{{\rm sep}}=\emptyset$ which 
satisfies 
$$
{\rm Ind}(f,F)=\cI_0(f, F)+\ell, \:\:\:\: \ell=[[d_H(f, F)].
$$

{\rm (iii)}  For any non-negative integer $k$ 
and the  value $\widetilde{\cI}_0(f, F)$
induced from a data $\cI_0(f, F)$ in Table IX in \S15, 
there exist a  non-mixed germ $(f, F)$ 
with $\overline{\cA}_{{\rm sep}} \not= \emptyset$  
which satisfies 
$$
{\rm Ind}(f,F)=\widetilde{\cI}_0(f, F)+2k, \:\:\:\: 
k=\sum_{\cA \in \overline{\cA}_{{\rm sep}}}max \left(\bK(\cA), 0 \right).
$$

{\rm (iv)} \ For any pair of non-negative integers $(\ell, k)$ and 
the value $\widetilde{\cI}_0(f, F)$
induced from a data $\cI_0(f, F)$ in Table X in \S15, 
there exist a mixed germ $(f, F)$ 
with $\overline{\cA}_{{\rm sep}} \not= \emptyset$  
which satisfies 
$$
{\rm Ind}(f,F)=\widetilde{\cI}_0(f, F)+\ell+2k, \:\:\:\: 
\ell=[[d_H(f, F)], \:\:\:\:
k=\sum_{\cA \in \overline{\cA}_{{\rm sep}}}max \left(\bK(\cA), 0 \right).
$$
}

\medskip

We comment on some implications induced from 
the above results and our discussions. 

\medskip

{\rm (1)} Since ${\rm Ind}(f,F)$ is not a topological invariant in general, 
some part of the right-hand terms of (\ref{BEqInd1}) or (\ref{BEqInd2}) 
cannot be distinguished by the configuration of the singular fiber $F$.
More precisely, $K^{(+)}$ surely appear as a length of $(-2)$-chain in
 $F$, 
while $L$ does not appear in the configuration of $F$ except for germs in 
Series $\oE$ (Remark 6.5).

As a simplest example, we again consider 
Konno-Horikawa's fiber germ of type ${\rm I_k}$.
Then, as we already noticed in \S1.1, 
the singular fiber $F$ consists of a smooth hyperelliptic curve for any 
non-negative integer $L$, where $L$ is distinguished by the ``depth of non-normality"  
on the relative canonical image. 
In our contest, this  belongs to a mixed germ with $\overline{\cA}_{{\rm sep}}=\emptyset$ 
such that $L$ is distinguished by the hyperelliptic degree.
This is one of our original motivation, which is suggested by Reid \cite[\S3.8]{Reid}.

\medskip

{\rm (2)} Multiple fibers are classified into 19 germs as in Table XI 
in \S16.1 such that 
their Indices are determined by Corollary \ref{multipleF}.
The result of this corollary suggests the difficulty to detect ``another free parameter $M$" 
with ${\rm Ind}(f,F)=L+2K+3M$ supported by $M$ virtual multiple fiber germs
comparing  with \cite[\S3.9]{Reid}.

\medskip

{\rm (3)} Ishizaka \cite[Th.~1.8]{I2004} proved some chirality,  
i.e. nature of automatic choice of odd or even, 
of the integral part of Nielsen's screw number for 
hyperelliptic fiber germs of genus 3 in Series $\oE$ by 
analyzing branch locus of families of double covering.
We prove in \S \ref{case IIa} similar chirality for 
mixed non-hyperelliptic fiber germs of genus 3 in Series $\oE$ 
by analyzing some properties of orbifold moduli maps,  
see Remark \ref{RemE(IIa)}.

\medskip

{\rm (4)} With respect to a global non-hyperelliptic fibration 
$f:S \rightarrow B$ of genus 3, 
we have a localization formula (\ref{glochiK}) for the invariants 
$(\chi_{f}, K_{S/B}^2)$ 
by using Indices and topological 
Euler contributions of fiber germs, 
see Corollary \ref{Otherinv}.
Since Indices are explicitly determined by our results, 
it might be applicable to some parts of Arakelov geometry in function fields 
from the viewpoints of Liu-Tan \cite{LiuTan2022} and Yamaki \cite{Yamaki2002}.

\bigskip

As we already explained, our basic method of the proof is to 
detect the local signature of the germ and translate it into 
the Index by (\ref{BEq1.4}) and (\ref{BEq1.5}).
This method allow us to determine only this invariant itself.
On the other hand, the original method of Horikawa \cite{Horikawagenus2} for genus 2 fiber germs 
contributes not only to determine the Index but also the related geometry, i.e. 
the singularities of relative canonical image and the number of 
base points of canonical linear system and so on.
In this sense, more detailed analysis, for instance the continuation 
of the method of \cite[\S9]{Konno3pg6},  \cite{certaingenus3} 
(see Remark \ref{RemCom}),   
or the study of the relation of relative canonical algebra and the Index 
after \cite{Me}, \cite{Reid}, \cite{CP}, \cite{Murakamihyp3} should be expected.


\subsection{Further historical background and related topics}
\label{subsec1.3}

We comment on further historical background 
relate to  the subjects ({\bf SI}) $\sim$ ({\bf SIV}).
Since there are a lot of works, we are sorry 
that the followings are only a  part of them.

For the slope equality, (\ref{Eq1.2}) was 
extended to Clifford general fibrations of odd genus by Konno \cite{Konno}, 
to plane curve fibrations of degree $\geq 4$ by Kuno \cite{Kuno2008} and Enokizono \cite{E2022}. See also \cite{AK} for the survey.
For the slope inequality after Xiao \cite{Xiao87}, we refer to 
Barja-Stoppino \cite{BarjaStoppino2015} which contains several 
important viewpoints including higher-dimensional fibrations.
We also refer to Lu-Zuo \cite{LuZuo2019} and 
Riva-Stoppino \cite{RivaStoppino2022} for related direction, and 
recent approaches by  Enokizono \cite{E} 
using Morsification and Artin stack.

For fibrations of genus 3, 
we refer to M.~Mendes-Lopes \cite{Me} for local study of relative canonical algebra, 
to Catanese-Pignatelli \cite{CP} and Murakami \cite{Murakamihyp3} for that of global study.
 From the viewpoint of Arakelov geometry in function field, we refer to Yamaki \cite{Yamaki2002} and 
 Liu-Tan \cite{LiuTan2022}.
 Fiber germs of hyperelliptic fibrations of genus 3 
 in terms of ${\rm Ind}(\cF_P)$ via Persson--Horikawa's slope equality 
 (\cite{P}, \cite[V]{smallc12}) 
 are classified by Enokizono \cite{E}.
Related geometry of Castelnuovo surfaces are developed 
by Takahashi \cite{Takahashi1998} and Ling \cite{Ling2022}.

For geometry of $M_3$ and $\oM_3$ in general, we refer to Faber \cite{F1990}, 
Katsylo \cite{Katsylo1996}, Looijenga \cite{Looijenga1993},  
Kond\={o} \cite{Kondo2000} and so on.
For jumping  deformation of varieties for canonical degree in general, 
 we refer  to Galloego-Gonz\'{a}les -Purnaprojna, e.g. 
  \cite{GGP2010}, \cite{GGP2023}.
  For stack theoretic  construction of moduli of surfaces 
 with  families of stable pointed curves, see 
 Abramovich-Vistori \cite{AV2000}.

From the viewpoint of modular forms, 
the Teichm\"{u}ller modular form of degree 3 introduced by Ichikawa \cite{Ichikawa1995}
is related to the hyperelliptic degree, 
because the support of this modular form on $M_3$ coincides with $[H_3]$.
Cl\'{e}ry-Faber-van der Geer \cite{CleryFaberGeer2020} 
studied, among many other things, the boundary analysis of 
this form.
Lercier-Garc\'{i}a-Ritzenthaler \cite{LGR} studied 
modular forms under the jumping deformation of genus 3.
For cycles on relative Jacobians and Siegel modular forms of genus 3, 
we refer to Collino-Pirola \cite{CollinoPirola1995}, Ma \cite{Ma2025} etc.

For study of equisymmetric strata on $M_g$,  
we refer to Harvey \cite{Harvey1971}, Broughton \cite{Broughton1990},  
Cornalba \cite{Cornalba1987} for foundations, and  
Bartolini-Costa-Izquierdo \cite{BCL2014} for low genera. 
Recently  
very detailed geometric structure of the  strata 
are developing by 
Hirakawa-Takamura \cite{HTAtlas}

 We comment on localizations of the signature 
of fibrations. 
In the case of genus 2, 
Xiao \cite{Xiao1985} determined the local signature  
for ``the fundamental units" of germs 
with respect the branch divisors of double coverings 
(see also \cite{AA1}), 
and Ueno \cite{Ueno1988} determined them for  any 
fiber germ in the classification table of Namikawa-Ueno \cite{NU2}.
These are algebro-geometric studies in 1980's.

After 1990's, several topological methods are appeared 
based on the works of Meyer \cite{Meyer1973}, Atiyah \cite{Atiyah1987} 
and so on.
Matsumoto \cite{Matsumoto1996} exploited this direction for genus 2 
Lefschetz fibrations by using Meyer functions.
Endo \cite{Endo} and Kuno \cite{Kuno2008} extended this direction.
Moreover, the method to use 
eta invariants and theta functions due to Furuta \cite{Furuta}, 
Sato \cite{Sato2013}, 
Yoshikawa \cite{Yoshikawa2000}, Iida \cite{Iida} 
and to use monodromy relation due to  Endo-Nagami \cite{EndoNagami} 
also have been appeared.
These are also surveyed in Kuno \cite{Kunosurvey}, 
Endo \cite{Endo2021} and \cite{AE}.
Recently some further approaches  by Yamashita \cite{Yoshikawa2000}, 
Enokizono \cite{Enokizonostrange} have been appeared.

\bigskip
\bigskip

\noindent 
{\bf Acknowledgement} \qquad 
The author would like to express his special thanks to 
Prof.~Yukio Matsumoto and 
Prof.~Kazuhiro Konno for 
many discussions and advices for a long time in life.
Thanks are also due to Prof.~Mizuho Ishizaka, 
Prof.~Shigeru Takamura, 
Prof.~Ken-ichi Yoshikawa and 
Prof.~Makoto Enokizono 
for fruitful discussions for important parts of arguments.
He thanks Prof.~Sheng-Li Tan,  Prof.~Xiao-Lei Liu, Prof.~Xin Lu  and 
Prof.~Chan Gong for useful discussions 
at Shanghai, Sendai and so on.
He thanks Prof.~Makoto Sakuma and Prof.~Ryota Hirakawa for 
useful advises.
Thanks are also due to Prof.~Hisaaki Endo, Prof.~Nariya Kawazumi, 
Prof.~Yusuke Kuno and Prof.~Mikio Furuta 
for discussion of local signature and mapping class group.
Lastly he thanks Prof.~Miles Reid  and Prof.~Eiji Horikawa 
for teaching him this theme around 1990, 
and Prof.~Sampei Usui for his encouragement 
for a long time in life.

\bigskip
\medskip

\noindent 
{\bf AI use} \qquad 
The ideas and the calculations were developed 
by the author himself without AI.
For some literatures for the study, he was advised 
by AI-answers of Google search.

\tableofcontents

\pagebreak


\part{Hyperelliptic Degree}

Part I is devoted to the study of hyperelliptic degree.

In $\S2$, 
we shortly summarize known results which are used afterwards.

In $\S3$, 
based on the results \cite{AM}, we discuss further properties of 
orbifold moduli maps of degenerations of curves of genus $g \geq 2$.

Based on these results, 
$\S4 \sim \S6$ are devoted to 
the study non-hyperelliptic degenerations of curves of genus $3$.
In $\S4$, we define the notion of hyperelliptic degree in our viewpoint and 
propose the principle for calculation, 
which is really done in $\S5$ for any fiber germ.
In $\S6$, we present the  main theorem of Part I.

\section{Preliminary results}
\label{HSC}

Here we review several well-known facts which will be 
used afterwards in this article.

In \S 2.1, we review the notion of types of  nodes 
of hyperelliptic stable curves according to Cornalba-Harris \cite{CH}, 
and also elementary properties on torsion sheaves at nodes of stable curves.

In \S 2.2,
we review the classification 
of dual graphs of hyperelliptic stable curves of genus $3$,  
and divides them into $4$ series by considering their types of nodes.

In \S 2.3, we review the classification of the automorphisms 
of the dual graphs of stable curves of genus 3, 
and also present the method to use them.

In \S 2.4, we review the notion of total valency 
for  an automorphism of a curve, and 
some facts about 
representations of it  to 
the spaces of their differential forms 
in terms of this notion.
These are used in \S 5 to study hyperelliptic degrees 
of our degenerations.

In \S 2.5, we review  the baskets 
of periodic topological maps 
and  analytic automorphisms of Riemann surfaces. 
Furthermore we review 
some  properties of equi-symmetric strata 
on moduli space of genus $2$ which will be used in \S 5.2.

In \S 2.6, we review elementary formulas of theta functions.
These are used in \S 5 to study elliptic components of singular fibers. 
Note that elliptic and theta functions are historically used 
as one of basic tools in degeneration theory of curves, for instance 
in Kodaira \cite[\S8]{Kodaira}, 
Namikawa-Ueno\cite[\S8]{NU1}, Takamura \cite[\S23]{TakSp} and so on.


\subsection{Types of nodes of hyperelliptic stable curves and \\
torsion sheaves}
\label{TypesTorsion}
In this subsection, we review the types of nodes of hyperelliptic stable curves 
and also elementary properties of 
torsion sheaves at nodes.

Let $C$ be a stable curve (\cite{DM}) of genus $g \geq 2$ over ${\rm Spec}\: \bC$, i.e. $C$ is a 
nodal curve  such that any nonsingular rational component of $C$ 
has at least three nodes on its support.
Then $C$ is said to be {\it hyperelliptic} if 
there exists an automorphism $\iota:C \rightarrow C$ of order $2$ 
with only isolated fixed points 
such that the quotient space $C/\langle \iota \rangle$ is 
a nodal rational curve, i.e. a tree of irreducible rational curves (cf. \cite[p.101]{ACG}).

This notion is equivalent to the limit of the smooth hyperelliptic curves 
in  Deligne-Mumford compactification $\overline{M}_g$, 
and $\iota$ is unique which is called  {\it the hyperelliptic involution}.
Then {\it the canonical double covering} is defined by 
\begin{equation}
\label{CDC}
\pi_{\iota}:C \longrightarrow \Gamma=C/\langle \iota \rangle.
\end{equation}
A node $P$ on $C$ is classified into the following types (\cite[p.468]{CH}, \cite[p.102]{ACG}).

\smallskip

\noindent {\rm (i)} Type $\eta_0$ :\ $P$ is non-separated, i.e. $C \setminus \{ P \}$ is connected.
The map $\iota$ preserves $P$, $\iota(P)=P$, 
and interchanges the both local branches of $P$.
Then $Q=\pi_{\iota}(P)$ is  a smooth point of $\Gamma$.

\smallskip

\noindent {\rm (ii)} Type $\delta_i$ ($1 \leq i \leq [g/2])$): \ 
$P$ is separated, i.e. $C \setminus \{ P \}$ is disconnected.
The map $\iota$ preserves $P$ 
and does not interchange the both local branches of $P$.
Two connected components of the closure of $C \setminus \{ P \}$ 
are hyperelliptic stable curves of genus $i$ and $g-i$ 
whose hyperelliptic involutions are  the restrictions of $\iota$, 
and $Q=\pi_{\iota}(P)$ is  a node  of $\Gamma$.

\smallskip

\noindent {\rm (iii)} Type $\eta_i$ ($1 \leq i \leq [(g-1)/2])$): \ 
$P$ does not coincide with $\iota(P)$ such that both of them are non-separated.
Two connected components of the closure of $C \setminus \{ P \}$ 
are hyperelliptic stable curves of genus $i$ and $g-i-1$ 
whose hyperelliptic involutions are  the restrictions of $\iota$.
The point  $Q=\pi_{\iota}(P)$ is  a node  of $\Gamma$.

\smallskip

Now we consider the torsion sheaf $\tau_P$ at a node $P$ of $C$.
By definition, $\tau_P$ is described as follows (cf. \cite[p.33]{HM}).
If  $C$ is locally defined by $xy=0$ near  $P$, the differential
$\omega_C \otimes \Omega_{C}^1$ (the tensor  of 
dualizing sheaf and Kahler diffential) is given by the pair  
$
\omega_1=dx^{\otimes 2}/x,  \:\:
\omega_2=dy^{\otimes 2}/y
$
which have the relation $y\omega_1=x\omega_2$. 
Therefore 
\begin{equation}
\label{Eq0101No1}
y\omega_1=\frac{ydx^{\otimes 2}}{x}=\frac{xdy^{\otimes 2}}{y} 
\end{equation}
generates a one-dimensional submodule over $\bC$, which is nothing but the generator of  
$\tau_{P}$.

\begin{lemma}
\label{Lem0101No1}
Let $\tau_P$ be the torsion sheaf of a node $P$ on a hyperelliptic 
stable curve $C$ with the hyperelliptic 
involution $\iota$.

\noindent {\rm (i)}
If $P$ is of type $\delta_i$ ($1 \leq i \leq [g/2])$) or of type $\eta_0$, then 
$\tau_P$ is invariant under the  action $\iota^*$ of the pull back of $\iota$; $\iota^*(\tau_P)=\tau_P$.

\noindent {\rm (ii)}
If $P$ is of type $\eta_i$ ($1 \leq i \leq [(g-1)/2])$), 
then $\tau_P \oplus \tau_{\iota(P)}$  is invariant under the  action $\iota^*$ so that 
$\iota^*$ interchanges both direct factors.
\end{lemma}

{\it Proof} \quad 
Assume  $C$ is locally defined by $xy=0$ near $P$.
If  $P$ is of type $\delta_i$,  
then $\iota$ acts as $x \mapsto -x, \: y \mapsto -y$.
Then we clearly have $\iota^*(ydx^{\otimes 2}/x)=ydx^{\otimes 2}/x$, 
which shows the invariance of $\tau_P$  by $\iota^*$ 
from  (\ref{Eq0101No1}).
If $P$ is of type $\eta_0$, then 
$\iota$ acts as $x \mapsto y, \: y \mapsto x$.
Therefore $\iota^*$ acts on $\tau_{P}$ as 
$$
\iota^*: y \omega_1=\frac{ydx^{\otimes 2}}{x} \longmapsto \frac{xdy^{\otimes 2}}{y}=x  \omega_2, 
$$
which shows the invariance by  (\ref{Eq0101No1}).
Thus we obtain (i).
The assertion (ii) is clear.
\qed


\subsection{Dual graphs of stable hyperelliptic curves of genus $3$}
\label{SHCgenus3}

In this subsection, we first review the classification 
of dual graphs of all stable curves of 
genus $3$, and select hyperelliptic ones among them,  and 
divide them into $4$ series. 

We assume that $C$ is  a stable curve of genus $3$.
We express the dual graph ${\bf dg}(C)$ of $C$ by following the notations 
in \cite{AI}.
The small circles (or may consider as vertices) mean the irreducible 
components of $C$.
The integer in the circle means  the {\it arithmetic genus} of the 
component.(If it is $0$, we omit it.)
Two circles are combined by the edges 
if the components have both local banks of 
the same nodes. 
The graphs are classified into $15$ {\it classes}
${\rm (A)}, \cdots, {\rm (O)}$ in \cite[p.221, Table 2]{AI}.
By adding the suffices 
which express the {\it genera}, i.e. the genera  of the components 
of the normalization
to the graphs of the 15 classes, we obtain 42 types of 
${\bf dg}(C)$'s (see \cite{F1990}, \cite[Lem.3.2]{AI}).

For instance, if $C$ is irreducible, then ${\bf dg}(C)$'s
 belong to the 
class ${\rm (A)}$ and are 
classified into four types ${\rm A}_i$ ($0\leq i \leq 3$) such that 
the genus of $C$ is $i$.
If $C$ consists of two irreducible components $C=C_1+C_2$, 
then ${\bf dg}(C)$'s 
belong to the 
class ${\rm (B)}$ and are  
classified into six types ${\rm B}_{i, j}$ ($0 \leq i \leq 2, 0 \leq j \leq 1$) 
such that the genera of $C_1$ and $C_2$ 
are $i$ and $j$ respectively.
The dual graphs of other types are given similarly.

\begin{figure}[h]

\setlength{\unitlength}{0.80mm}
\begin{picture}(180,160)(-8,24)

\put(10,170){\circle{8}}
\put(8.5, 168.5){\makebox(3,3){$3$}}
\put(8.5, 178){\makebox(3,3){$(A)$}}
\put(10,150){\circle{8}}
\put(10,164){\vector(0,-1){8}}
\put(2, 168){\makebox(3,3){$v_1$}}

\put(30,170){\circle{8}}
\put(50,170){\circle{8}}
\put(34,170){\line(1,0){12}}
\put(39, 171){\makebox(3,3){$e_1$}}
\put(38.5, 178){\makebox(3,3){$(B)$}}
\put(40,164){\vector(0,-1){8}}
\put(30,150){\circle{8}}
\put(50,150){\circle{8}}
\put(34,150){\line(1,0){12}}
\put(28.5, 168.5){\makebox(3,3){$2$}}
\put(48.5, 168.5){\makebox(3,3){$1$}}
\put(28.5, 175){\makebox(3,3){$v_1$}}
\put(48.5, 175){\makebox(3,3){$v_2$}}

\put(70,170){\circle{8}}
\put(90,170){\circle{8}}
\put(110,170){\circle{8}}
\put(68.5, 168.5){\makebox(3,3){$1$}}
\put(88.5, 168.5){\makebox(3,3){$1$}}
\put(108.5, 168.5){\makebox(3,3){$1$}}
\put(74,170){\line(1,0){12}}
\put(94,170){\line(1,0){12}}
\put(79, 171){\makebox(3,3){$e_1$}}
\put(99, 171){\makebox(3,3){$e_2$}}
\put(70,150){\circle{8}}
\put(90,150){\circle{8}}
\put(110,150){\circle{8}}
\put(74,150){\line(1,0){12}}
\put(94,150){\line(1,0){12}}
\put(90,164){\vector(0,-1){8}}
\put(88.5, 178){\makebox(3,3){$(C)$}}
\put(68.5, 175){\makebox(3,3){$v_1$}}
\put(108.5, 175){\makebox(3,3){$v_2$}}
\put(84, 163.5){\makebox(3,3){$v_3$}}

\put(130,170){\circle{8}}
\put(150,170){\circle{8}}
\put(128.5, 168.5){\makebox(3,3){$1$}}
\put(148.5, 168.5){\makebox(3,3){$1$}}
\put(133.9,172){\line(1,0){13}}
\put(133.9,168){\line(1,0){13}}
\put(139, 173){\makebox(3,3){$e_1$}}
\put(139, 163.5){\makebox(3,3){$e_2$}}
\put(140,162){\vector(0,-1){8}}
\put(139, 179){\makebox(3,3){$(E)$}}
\put(130,150){\circle{8}}
\put(150,150){\circle{8}}
\put(134,150){\line(1,0){12}}
\put(128.5, 175){\makebox(3,3){$v_1$}}
\put(148.5, 175){\makebox(3,3){$v_2$}}

\put(10,120){\circle{8}}
\put(30,120){\circle{8}}
\put(50,120){\circle{8}}
\put(70,120){\circle{8}}
\put(14,120){\line(1,0){12}}
\put(54,120){\line(1,0){12}}
\put(33.9,122){\line(1,0){13.1}}
\put(33.9,118){\line(1,0){13.1}}
\put(39, 123){\makebox(3,3){$e_1$}}
\put(39, 113.5){\makebox(3,3){$e_2$}}
\put(19, 121){\makebox(3,3){$e_3$}}
\put(59, 121){\makebox(3,3){$e_4$}}
\put(40,112){\vector(0,-1){8}}
\put(8.5, 118.5){\makebox(3,3){$1$}}
\put(68.5, 118.5){\makebox(3,3){$1$}}
\put(38.5, 131){\makebox(3,3){$(F)$}}
\put(10,100){\circle{8}}
\put(30,100){\circle{8}}
\put(50,100){\circle{8}}
\put(70,100){\circle{8}}
\put(14,100){\line(1,0){12}}
\put(34,100){\line(1,0){12}}
\put(54,100){\line(1,0){12}}
\put(8.5, 125){\makebox(3,3){$v_1$}}
\put(68.5, 125){\makebox(3,3){$v_2$}}
\put(28.5, 125){\makebox(3,3){$v_3$}}
\put(48.5, 125){\makebox(3,3){$v_4$}}

\put(90,120){\circle{8}}
\put(110,120){\circle{8}}
\put(130,120){\circle{8}}
\put(114,120){\line(1,0){12}}
\put(93.9,122){\line(1,0){13.1}}
\put(93.9,118){\line(1,0){13.1}}
\put(99, 123){\makebox(3,3){$e_1$}}
\put(99, 113.5){\makebox(3,3){$e_2$}}
\put(119, 121){\makebox(3,3){$e_3$}}
\put(110,114){\vector(0,-1){8}}
\put(108.5, 130.5){\makebox(3,3){$(G)$}}
\put(88.5, 118.5){\makebox(3,3){$1$}}
\put(128.5, 118.5){\makebox(3,3){$1$}}
\put(90,100){\circle{8}}
\put(110,100){\circle{8}}
\put(130,100){\circle{8}}
\put(94,100){\line(1,0){12}}
\put(114,100){\line(1,0){12}}
\put(88.5, 125){\makebox(3,3){$v_1$}}
\put(108.5, 125){\makebox(3,3){$v_2$}}
\put(128.5, 125){\makebox(3,3){$v_3$}}

\put(150,120){\circle{8}}
\put(170,127){\circle{8}}
\put(170,113){\circle{8}}
\put(148.5, 118.5){\makebox(3,3){$1$}}
\put(153.6,120.7){\line(2,1){12.2}}
\put(153.6,119.3){\line(2,-1){12.2}}
\put(168.6,123.5){\line(0,-1){7}}
\put(171.3,123.5){\line(0,-1){7}}
\put(164, 118.5){\makebox(3,3){$e_1$}}
\put(173.5, 118.5){\makebox(3,3){$e_2$}}
\put(158, 125.2){\makebox(3,3){$e_4$}}
\put(158, 110.8){\makebox(3,3){$e_3$}}
\put(158.5,109){\vector(0,-1){8}}
\put(161, 134){\makebox(3,3){$(J)$}}
\put(150,98){\circle{8}}
\put(170,98){\circle{8}}
\put(154,98){\line(1,0){12}}
\put(148.5, 125){\makebox(3,3){$v_3$}}
\put(175.5, 125){\makebox(3,3){$v_1$}}
\put(175.5, 111){\makebox(3,3){$v_2$}}

\put(10,70){\circle{8}}
\put(10,54){\circle{8}}
\put(30,62){\circle{8}}
\put(50,62){\circle{8}}
\put(34,62){\line(1,0){12}}
\put(13.8,69.6){\line(2,-1){12.2}}
\put(13.8,54.6){\line(2,1){12.2}}
\put(8.3,66.5){\line(0,-1){8.5}}
\put(11.7,66.5){\line(0,-1){8.5}}
\put(4, 60.5){\makebox(3,3){$e_1$}}
\put(13, 60.5){\makebox(3,3){$e_2$}}
\put(20, 67){\makebox(3,3){$e_3$}}
\put(20, 53){\makebox(3,3){$e_4$}}
\put(39, 63){\makebox(3,3){$e_5$}}
\put(30,50){\vector(0,-1){8}}
\put(48.5, 60.5){\makebox(3,3){$1$}}
\put(29, 78){\makebox(3,3){$(K)$}}
\put(10,34){\circle{8}}
\put(30,34){\circle{8}}
\put(50,34){\circle{8}}
\put(14,34){\line(1,0){12}}
\put(34,34){\line(1,0){12}}
\put(48.5, 67){\makebox(3,3){$v_4$}}
\put(28.5, 67){\makebox(3,3){$v_3$}}
\put(1.5, 68){\makebox(3,3){$v_1$}}
\put(1.5, 52){\makebox(3,3){$v_2$}}

\put(125,70){\circle{8}}
\put(145,70){\circle{8}}
\put(134, 71){\makebox(3,3){$e_6$}}
\put(134, 78){\makebox(3,3){$(N)$}}
\put(125,54){\circle{8}}
\put(145,54){\circle{8}}
\put(134, 49.5){\makebox(3,3){$e_5$}}
\put(135,47){\vector(0,-1){8}}
\put(129,70){\line(1,0){12}}
\put(129,54){\line(1,0){12}}
\put(123.3,66.5){\line(0,-1){8.5}}
\put(126.7,66.5){\line(0,-1){8.5}}
\put(119, 60.5){\makebox(3,3){$e_1$}}
\put(128, 60.5){\makebox(3,3){$e_2$}}
\put(143.3,66.5){\line(0,-1){8.5}}
\put(146.7,66.5){\line(0,-1){8.5}}
\put(139, 60.5){\makebox(3,3){$e_3$}}
\put(148, 60.5){\makebox(3,3){$e_4$}}
\put(125,34){\circle{8}}
\put(145,34){\circle{8}}
\put(129,34){\line(1,0){12}}
\put(117, 68.5){\makebox(3,3){$v_1$}}
\put(117, 52){\makebox(3,3){$v_2$}}
\put(150.5, 68.5){\makebox(3,3){$v_3$}}
\put(150.5, 52){\makebox(3,3){$v_4$}}

\put(83,70){\circle{8}}
\put(83,54){\circle{8}}
\qbezier(79.3,69.6)(68.0, 62.0)(79.3,54.4)
\qbezier(86.7,69.6)(98.0, 62.0)(86.7,54.4)
\put(69.5, 60.5){\makebox(3,3){$e_1$}}
\put(94.5, 60.5){\makebox(3,3){$e_4$}}
\put(81.5, 78){\makebox(3,3){$(L)$}}
\put(81.3,66.5){\line(0,-1){8.5}}
\put(84.7,66.5){\line(0,-1){8.5}}
\put(77, 60.5){\makebox(3,3){$e_2$}}
\put(86, 60.5){\makebox(3,3){$e_3$}}
\put(83,48){\vector(0,-1){8}}
\put(83,34){\circle{8}}
\put(75, 69.5){\makebox(3,3){$v_1$}}
\put(75, 51.5){\makebox(3,3){$v_2$}}

\end{picture}

\begin{center}
(Figure I) \ Dual graphs of hyperelliptic stable curves of genus $3$
\end{center}

\end{figure}

Now we assume that  $C$ is hyperelliptic stable curve of genus $3$.
Note that Ishizaka \cite{I2004} classified hyperelliptic degenerations of genus $3$.
Since the hyperelliptic locus $\overline{H}_3$ in $\overline{M}_3$ is 
codimension one, 
any hyperelliptic stable curve should be realized as the central fiber 
of one of his families. 
In particular, it follows from \cite[Th.1.8]{I2004} that 
the class of the dual graph of $C$ should be one of 
${\rm (A)}, {\rm (B)}, {\rm (C)}, {\rm (E)}, {\rm (F)}, {\rm (G)}, 
{\rm (J)}, {\rm (K)}, {\rm (L)}, {\rm (N)}$ as in Figure I.
The downarrows in this figure mean the canonical double covering maps.
The types of nodes of these curves are as follows.

$\cdot$ [Type $\delta_1$]\: $e_1$ in (B); $e_1, e_2$ in (C); 
$e_5$ in (K); $e_3, e_4$ in (F); $e_3$ in (G).

$\cdot$ [Type $\eta_1$]\: $e_3, e_4$ in (K);
$e_1, e_2$ in (E),(F) and  (G);
$e_3, e_4$ in (J);$e_5, e_6$ in (N).

$\cdot$ [Type $\eta_0$]\: $e_1, e_2$ in (K) and (J);
$e_1, e_2, e_3, e_4$ in (L) and (N).

\noindent For later use, we divide these 10 classes into  the following 4 series:

\noindent $\cdot$ {\bf Series $\overline{A}$} consists of one class ${\rm (A)}$,
i.e.  the corresponding  stable curve is 
irreducible.

\noindent $\cdot$ {\bf Series $\overline{B}$} consists of two classes, ${\rm (B)}, {\rm (C)}$, i.e. 
the corresponding  stable curve has a node of type $\delta_1$ without 
a node of type $\eta_1$.

\noindent $\cdot$ {\bf Series $\overline{E}$} consists of six classes 
${\rm (E)}, {\rm (F)}, {\rm (G)},{\rm (J)}, {\rm (K)}, {\rm (N)}$.
This type of stable curve has a node of type $\eta_1$, and is obtained 
by patching two 2-pointed stable curves of genus 1.

\noindent $\cdot$ {\bf Series $\overline{L}$} consists of one class ${\rm (L)}$.
The corresponding  stable curve is 4-connected.

The following figure is an illustration of these four series, where the numbers in the circles 
are the arithmetic genera of the parts of corresponding pointed stable curves.
Here, for instance, the type of the part of 2-pointed stable curve of  genus 1 of Series $\overline{E}$ 
is one of the five types given in Figure VII of \S \ref{secAut2pointedgenus1},  and so on.

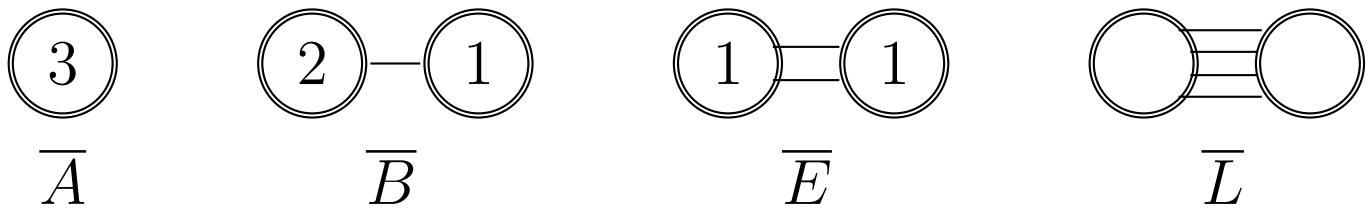
\begin{figure}[h]
\setlength{\unitlength}{0.55mm}
\begin{picture}(200,35)(-40,100)

\put(10,120){\circle{12}}
\put(10,120){\circle{13}}
\put(8.5, 118.5){\makebox(3,3){$3$}}
\put(8.5, 105){\makebox(3,3){$\overline{A}$}}

\put(40,120){\circle{12}}
\put(40,120){\circle{13}}
\put(38.5, 118.5){\makebox(3,3){$2$}}
\put(60,120){\circle{12}}
\put(60,120){\circle{13}}
\put(58.5, 118.5){\makebox(3,3){$1$}}
\put(47,120){\line(1,0){6}}
\put(48, 105){\makebox(3,3){$\overline{B}$}}

\put(90,120){\circle{12}}
\put(90,120){\circle{13}}
\put(88.5, 118.5){\makebox(3,3){$1$}}
\put(110,120){\circle{12}}
\put(110,120){\circle{13}}
\put(108.5, 118.5){\makebox(3,3){$1$}}
\put(95.4,122){\line(1,0){8}}
\put(95.4,118){\line(1,0){8}}
\put(98, 105){\makebox(3,3){$\overline{E}$}}

\put(140,120){\circle{12}}
\put(140,120){\circle{13}}
\put(160,120){\circle{12}}
\put(160,120){\circle{13}}
\put(145.6,121.4){\line(1,0){8}}
\put(145.6,118.6){\line(1,0){8}}
\put(144.2,124){\line(1,0){10}}
\put(144.2,116){\line(1,0){10}}
\put(148, 105){\makebox(3,3){$\overline{L}$}}

\end{picture}
\end{figure}

\subsection{Automorphisms of dual graphs of stable curves 
of genus 3}
\label{ADG}

In this subsection, we review the classification of 
automorphisms of dual graphs of stable curves of genus 3, 
and comments on the list of automorphisms of 
their stable curves.
  
The dual graphs of purely non-hyperelliptic 
stable curves of genus 3, i.e. cannot be realized as those 
of hyperelliptic stable curves, 
have the following 5 classes
(D), (H), (I), (M), (O) 
as in Figure II (cf. \cite[Table 2, p.221]{AI}).

\begin{figure}[h]

\setlength{\unitlength}{0.80mm}
\begin{picture}(200,80)(0,3)

\put(23, 74.5){\makebox(3,3){$(D)$}}
\put(5,67){\circle{8}}
\put(3.5, 65.5){\makebox(3,3){$1$}}
\put(3.5, 58){\makebox(3,3){$v_1$}}
\put(9,67){\line(1,0){12}}
\put(14, 69){\makebox(3,3){$e_1$}}
\put(25,67){\circle{8}}
\put(19, 59){\makebox(3,3){$v_4$}}
\put(29,67){\line(1,0){12}}
\put(34, 69){\makebox(3,3){$e_3$}}
\put(25,63){\line(0,-1){12}}
\put(27, 55){\makebox(3,3){$e_2$}}
\put(45,67){\circle{8}}
\put(43.5, 58){\makebox(3,3){$v_3$}}
\put(43.5, 65.5){\makebox(3,3){$1$}}
\put(25,47){\circle{8}}
\put(16, 45){\makebox(3,3){$v_2$}}
\put(23.5, 45.5){\makebox(3,3){$1$}}

\put(93, 74.5){\makebox(3,3){$(H)$}}
\put(85,67){\circle{8}}
\put(84, 58){\makebox(3,3){$v_1$}}
\put(83.5, 65.5){\makebox(3,3){$1$}}
\put(89,67){\line(1,0){12}}
\put(93.5, 67.3){\makebox(3,3){$e_1$}}
\put(93.5, 63.2){\makebox(3,3){$e_2$}}
\put(93.5, 59){\makebox(3,3){$e_3$}}
\qbezier(88.3,68.5)(95,74)(101.6, 68.5)
\qbezier(88.3,65.5)(95,60)(101.6, 65.5)
\put(105,67){\circle{8}}
\put(104.2, 58){\makebox(3,3){$v_2$}}

\put(163, 74.5){\makebox(3,3){$(I)$}}
\put(145,67){\circle{8}}
\put(144, 58){\makebox(3,3){$v_1$}}
\put(149,67){\line(1,0){12}}
\put(153.5, 67.3){\makebox(3,3){$e_1$}}
\put(153.5, 63.2){\makebox(3,3){$e_2$}}
\put(153.5, 59){\makebox(3,3){$e_3$}}
\qbezier(148.3,68.5)(155,74)(161.6, 68.5)
\qbezier(148.3,65.5)(155,60)(161.6, 65.5)
\put(165,67){\circle{8}}
\put(164, 58){\makebox(3,3){$v_2$}}
\put(169,67){\line(1,0){12}}
\put(185,67){\circle{8}}
\put(184, 58){\makebox(3,3){$v_3$}}
\put(183.5, 65.5){\makebox(3,3){$1$}}

\put(64, 46){\makebox(3,3){$(M)$}}
\put(65,38){\circle{8}}
\put(56.5, 37){\makebox(3,3){$v_1$}}
\put(62.9,34.9){\line(-1,-1){13.3}}
\put(48.5, 28.5){\makebox(3,3){$e_1$}}
\put(58, 25){\makebox(3,3){$e_2$}}
\put(70, 25){\makebox(3,3){$e_3$}}
\put(79, 28){\makebox(3,3){$e_4$}}
\put(61.2,36.2){\line(-1,-1){14.2}}
\put(67,35){\line(1,-1){13.3}}
\put(68.8,36.2){\line(1,-1){14.2}}
\put(48,18){\circle{8}}
\put(39.5, 16.5){\makebox(3,3){$v_2$}}
\put(52,18){\line(1,0){26}}
\put(64, 13){\makebox(3,3){$e_5$}}
\put(82,18){\circle{8}}
\put(88.5, 16){\makebox(3,3){$v_3$}}

\put(127.8, 51){\makebox(3,3){$(O)$}}
\put(129,43){\circle{8}}
\put(120.5, 42){\makebox(3,3){$v_1$}}
\put(125,41){\line(-1,-2){12}}
\put(115, 30){\makebox(3,3){$e_4$}}
\put(125, 32){\makebox(3,3){$e_1$}}
\put(140, 30){\makebox(3,3){$e_6$}}
\put(133,41){\line(1,-2){12}}
\put(121.8, 17){\makebox(3,3){$e_2$}}
\put(133.5, 17){\makebox(3,3){$e_3$}}
\put(129,39){\line(0,-1){10}}
\put(129,25){\circle{8}}
\put(133.2, 27.5){\makebox(3,3){$v_4$}}
\put(125,23){\line(-3,-2){10}}
\put(133,23){\line(3,-2){10}}
\put(113,13){\circle{8}}
\put(104.5, 11.5){\makebox(3,3){$v_2$}}
\put(117,13){\line(1,0){24}}
\put(129, 8){\makebox(3,3){$e_5$}}
\put(145,13){\circle{8}}
\put(151.5, 11){\makebox(3,3){$v_3$}}

\end{picture}
\begin{center}
(Figure II) Dual graphs of 
non-hyperelliptic stable curves of genus $3$
\end{center}

\end{figure}

By Figures I and II, 
all the dual graphs of 
stable curves of genus 3 have 15 classes 
${\rm (A)}, \cdots, {\rm (O)}$.
According to \cite[p.208]{AI}, we prepare 
the symbols of permutations of oriented edges and vertices (circles)
as follows:

II(0,1)=$\langle (e_1, e_2) \rangle$,
\ \ \ 
II(0,2)=$\langle (e_1, e_2) (e_3, e_4) \rangle$,
\ \ \
II(1,1)=$\langle (v_1, v_2) (e_1, e_2) \rangle$,

II(1,2)=$\langle (v_1, v_2) (e_1, -e_2) \rangle$,
\ \ \
II(1,3)=$\langle (v_1, v_2) (e_1, -e_1) 
(e_2, -e_2) \rangle$,

II(1,4)=$\langle (v_1, v_2) (e_1, -e_2) 
(e_3, e_4) \rangle$,
\ \ \
II(1,5)=$\langle (v_1, v_2) (e_1, -e_2) 
(e_3, -e_4) \rangle$,

II(1,6)=$\langle (v_1, v_2) (e_1, -e_1) 
(e_2, -e_2) (e_3, e_4) \rangle$,

II(1,7)=$\langle (v_1, v_2) (e_1, -e_1) 
(e_2, -e_2) (e_3, -e_4) \rangle$,

II(1,8)=$\langle (v_1, v_2) (e_1, -e_1) 
(e_2, -e_2) (e_3, -e_3) (e_4, -e_4) \rangle$,

II(1,9)=$\langle (v_1, v_2) (e_1, e_3)  
(e_2, e_4) (e_5, -e_5) \rangle$,

II(1,10)=$\langle (v_1, v_2) (e_1, e_2)  
(e_4, -e_4) (e_5, e_6) \rangle$,

II(2,1)=$\langle (v_1, v_2) (v_3, v_4) 
(e_1, -e_2) (e_3, e_4) \rangle$,

II(2,2)=$\langle (v_1, v_2) (v_3, v_4) 
(e_1, -e_1) (e_2, -e_2) (e_3, e_4) \rangle$,

II(2,3)=$\langle (v_1, v_2) (v_3, v_4) 
(e_1, -e_2) (e_3, -e_4) (e_5, e_6) \rangle$,

II(2,4)=$\langle (v_1, v_2) (v_3, v_4)  
(e_1, -e_1) (e_2, -e_2) (e_3, -e_3) 
(e_4, -e_4) (e_5, e_6) \rangle$,

II(2,5)=$\langle (v_1, v_2) (v_3, v_4)  
(e_1, -e_2) (e_3, -e_3) (e_4, -e_4) 
(e_5, e_6) \rangle$,

II(2,6)=$\langle (v_1, v_2) (v_3, v_4) 
(e_1, -e_5) (e_2, e_6) (e_3, -e_3) 
(e_4, -e_4) \rangle$,

II(2,7)=$\langle (v_1, v_4) (v_2, v_3) 
(e_5, -e_6) (e_1, e_3) (e_2, e_4)
\rangle$,

II(2,8)=$\langle (v_1, v_3) (v_2, v_4) 
(e_1, e_3) (e_2, e_4) (e_5, -e_5), 
(e_6, -e_6) \rangle$,

III(0,1)=$\langle 
(e_1, e_2, e_3) \rangle$,
\ \ \ 
III(1,1)=$\langle (v_1, v_2, v_3)  
(e_1, e_2, e_3) \rangle$,

III(1,2)=$\langle (v_1, v_2, v_3)  
(e_1, e_2, e_3) (e_4, e_5, e_6) \rangle$,

IV(0,1)=$\langle 
(e_1, e_2, e_3, e_4) \rangle$,
\ \ \ 
IV(1,1)=$\langle (v_1, v_2)  
(e_1, -e_2, e_3, -e_4) \rangle$,

IV(1,2)=$\langle (v_1, v_2) 
(e_1, e_3, e_2, e_4)(e_5, -e_5) \rangle$,

IV(1,3)=$\langle (v_1, v_3, v_2, v_4)
(e_6, e_3, -e_2, e_4)(e_1, e_5, -e_1, -e_5) \rangle$,

IV(2,1)=$\langle (v_1, v_4)(v_2, v_3) 
(e_1, e_3, e_2, e_4)(e_5, -e_6) \rangle$,

IV(2,2)=$\langle (v_1, v_3)(v_2, v_4) 
(e_1, -e_3, e_2, -e_4) (e_5, -e_5) (e_6, -e_6) \rangle$,

V(1,1)=$\langle (v_1, v_2)(e_1, -e_2) 
(e_3, -e_1) (e_2, -e_3) (e_4, -e_4) \rangle$,

\noindent where, for instance, the symbol 
$(e_1, e_2, e_3, e_4)$ means the orientation-preserving 
cyclic permutation while $(e_1, -e_2, e_3, -e_4)$ 
means the orientation-reversing 
cyclic permutation and so on.
Then we have the following.

\begin{lemma}(\cite[Lemma 3.4]{AI})
\label{LemADG}
The non-trivial cyclic automorphism groups 
of the dual graphs of stable curves of genus 3 
are classified as follows acording to their types:

{\rm (1)} $C_{iij} (0 \leq i, j \leq 1): {\rm II(1,1)}$.

{\rm (2)} $D_{iij} (0 \leq i, j \leq 1): {\rm II(1,1)},
 \: \: \:
D_{iii} (0 \leq i \leq 1): {\rm III(1,1)}$.

{\rm (3)} $E_{ij} (0 \leq i, j \leq 1): {\rm II(0,1)},
 \: \: \:
E_{ii} (0 \leq i \leq 1): {\rm II(0, 1)}, 
{\rm II(1, 2)}, {\rm II(1, 3)}$.

{\rm (4)} $F_{ij} (0 \leq i, j \leq 1): {\rm II(0,1)},
 \: \: \:
F_{ii} (0 \leq i \leq 1): {\rm II(0, 1)}, 
{\rm II(2, 1)}, {\rm II(2, 2)}$.

{\rm (5)} $G_{ij} (0 \leq i, j \leq 1): {\rm II(0,1)}$. 

{\rm (6)} $H_{i} (0 \leq i \leq 1): {\rm II(0,1)}, 
{\rm III(0,1)}$. 

{\rm (7)} $I_{i} (0 \leq i \leq 1): {\rm II(0,1)}, 
{\rm III(0,1)}$. 

{\rm (8)} $J_{i} (0 \leq i \leq 1): {\rm II(0,1)}, 
{\rm II(1,4)}, {\rm II(1,6)}$. 

{\rm (9)} $K_{i} (0 \leq i \leq 1): {\rm II(0,1)}, 
{\rm II(1,4)}, {\rm II(1,6)}$. 

{\rm (10)} $L: {\rm II(0,1)}, {\rm II(0,2)},
{\rm II(1,5)}, {\rm II(1,7)}, {\rm II(1,8)}, 
{\rm III(0,1)}, {\rm IV(0,1)}, {\rm IV(1,1)}, 
{\rm VI(1,1)}$. 

{\rm (11)} $M: {\rm II(0,1)}, {\rm II(0,2)},
{\rm II(1,9)}, {\rm IV(1,2)}$.

{\rm (12)} $N: {\rm II(0,1)}, {\rm II(0,2)},
{\rm II(2,3)}, {\rm II(2,4)}, {\rm II(2,5)}, 
{\rm II(2,7)}, {\rm II(2,8)}, {\rm IV(2,1)}, 
{\rm IV(2,2)}$.

{\rm (13)} $O: {\rm II(1,10)}, {\rm II(2,6)},
{\rm III(1,2)}, {\rm IV(1,3)}$.

\end{lemma}

By choosing the data 
in \cite[p.203 $\sim$ 206]{AI} 
of automorphisms of irreducible components 
which are compatible with each automorphism 
of the dual graph in Lemma \ref{LemADG}, 
the automorphisms of 
stable curves of genus 3 are classified in 
\cite[Prop.~3.8]{AI}.
Besides, in this article, 
we present them by 
using the {\it baskets of automorphisms (or monodromies)} 
(\cite{Ishizaka2}, \cite{Hirose2010Osaka}) 
as the following steps:

{\rm (i)} In \S2.4, we review the method of the basket
presentation. 
The necessary data of them for 
low genera used here are prepared in \S2.5 
and \S5.1.

{\rm (ii)} In subsections of \S5, 
we explicitly describe the automorphisms of 
hyperelliptic stable curves for  given dual graphs,  
and use them.

{\rm (iii)} In \S9.2, 
we totally translate the data in 
\cite[p.203 $\sim$ 206]{AI} into 
this type of formulation, and use them in \S10.

\subsection{Representations of automorphisms of pointed  curves}
\label{PRPC}

In this subsection, we review a well-known fact about representations 
of automorphisms of nonsingular curves to the spaces of differential forms. 

Let $C$ be a compact nonsingular curve of genus $g$, and 
$\varphi:C \rightarrow C$ be an (analytic) automorphism of order $n \geq 2$.
Let $G=\langle \varphi \rangle \cong \bZ/n\bZ$ be the cyclic group generated by $\varphi$ 
acting on $C$, 
and we denote the associated cyclic covering by 
\begin{equation}
\label{Eqassocover}
\pi_{\varphi}: C \longrightarrow W=C/G.
\end{equation}
Let $\overline{g}$ be the genus of $W$, and $P_1, \cdots, P_s \in W$ be the branch points 
for $\pi_{\varphi}$.
Let $\pi_{\varphi}^{-1}(P_i)= \{ Q_i^{(1)}, \cdots, Q_i^{(n/\lambda_i)} \}$ 
($1 \leq i \leq s$) be the ramification points, where $\lambda_i$'s are the 
ramification indices.
Then the map $\varphi^{n/\lambda_i}$ stabilize each point $Q_i^{(j)}$ and rotates 
the disk neighborhood of $Q_i^{(j)}$, say with the angle $2\pi \delta_i/\lambda_i$.
We call $\delta_i/\lambda_i$ {\it the covalency} at $P_i$.
Let $\sigma_i$ be the integer with $\sigma_i \delta_i \equiv 1$ (${\rm mod}\:\lambda_i$) and 
$1 \leq \sigma_i \leq \lambda_i-1$.
We call $\sigma_i/\lambda_i$ {\it the valency} at $P_i$.
We symbolically write these data by 
\begin{equation}
\label{totalvalency}
{\rm TV}(\varphi)=
\left( g, \overline{g}, n: \frac{\sigma_1}{\lambda_1} + \cdots +\frac{\sigma_s}{\lambda_s} \right), \:\:
{\rm TV}^c(\varphi)=
\left( g, \overline{g}, n: \left\{ \frac{\delta_1}{\lambda_1}, \cdots, 
\frac{\delta_s}{\lambda_s} \right\} \right)
\end{equation}
and call ${\rm TV}(\varphi)$ (resp.${\rm TV}^c(\varphi)$)
 {\it the total valency} (resp.~{\it the total co-valency}) 
 of $\varphi$. 
These  notions essentially come 
from Nielsen's study \cite{Nielsen1937}, \cite{Nielsen3}
of periodic maps, and 
the explicit computations are possible by Riemann-Hurwitz formula, 
Wiman's upper-bound \cite{Wiman}, 
Nielsen's integrability \cite[(4.6)]{Nielsen1937} and 
Harvey's theorem \cite{H1966}
(see \cite[\S1.3]{AI}).

Now we consider the vector space 
\begin{equation}
\label{eigenspaceV}
V=H^0(S, 2K_S+\sum_{i=1}^{s'} \pi_{\varphi}^{-1}(P_i) 
+\sum_{i=1}^{t} \pi_{\varphi}^{-1}(P_{s+i}))
\end{equation}
where $\{ P_1, \cdots, P_{s'} \}$ is a 
subset (it may be empty) of the set of branch points 
$\{ P_1, \cdots, P_{s'},$ $  P_{s'+1}, \cdots, P_{s} \}$ ($ s' \leq s$) 
for $\pi_{\varphi}$, 
$\{ P_{s+1}, \cdots, P_{s+t} \}$
is a subset of the set of un-branched points for $\pi_{\varphi}$ 
(which  is intended to be the set of possible poles, and may be empty)
and $K_S$ is the canonical bundle of $S$.  We assume that 
\begin{equation}
\label{assumpcardpoints}
2\overline{g}-2+s+t >0.
\end{equation}
Since $\varphi$ acts on each fiber of $\pi_{\varphi}: S \to W$ as a 
permutation of points, $\varphi$ naturally acts on the differential forms $v$ by 
\begin{equation}
\label{actsonform}
\varphi(v)=v \circ \varphi^{-1} \in V
\end{equation}
Since $\varphi$ is of order $n$, its eigenvalues are $n$-th roots of unity.

For a rational number $x$, we write $[x]$ the maximal integer not exceeding $x$ and 
$\{ x \}=x- [x] \in [0,1)$ its fractional part.
We also use the symbol $\be(x)=e^{2\pi i x}$.
We denote by $V_{\be(\alpha/n)}$ 
the eigenspace  
of eigenvalue $\be(\alpha/n)$ $(0 \leq \alpha \leq n-1)$ for 
the action $\varphi$ on $V$ defined by  (\ref{actsonform}).
The following result about the dimensions of the eigenspaces are well-known.


\begin{prop} \ 
\label{eigenspaceformula}
Let $\varphi: C \longrightarrow C$ be an automorphism of a nonsingular curve $C$ 
with the total (co-)valency (\ref{totalvalency}).
Then, under the assumption (\ref{assumpcardpoints}), we have
\begin{gather*}
{\rm dim} \:H^0\left(C, K_C \right)_{\be(\alpha/n)}
=\left\{ 
\begin{array}{ll}
\overline{g}-1+s-
\sum_{i=1}^{s} 
\left\{ \frac{ -\alpha \sigma_i}{\lambda_i} \right\} &
\mbox{if $1 \leq \alpha \leq n-1$} \\
\overline{g} & \mbox{if $\alpha=0$} 
\end{array}
\right.
\:\:\:\:\:\:\:\:\:\:\:\:\:\:\:\:\:\:\:\:\:\:\:\:\:\:\:\:\:\:\:\:\:\:\:
\:\:\:\:
\\
{\rm dim} \:V_{\be(\alpha/n)}
=3\overline{g}-3+2s +t
-\sum_{i=1}^{s'} \left( 
\left\{ \frac{ -\alpha \sigma_i-1}{\lambda_i} \right\} 
+\frac{1}{\lambda_i}
\right)
-\sum_{i=s'+1}^{s} \left( 
\left\{ \frac{ -\alpha \sigma_i-2}{\lambda_i} \right\} 
+\frac{2}{\lambda_i}
\right).
\end{gather*}
\end{prop}

{\it Proof} \quad 
These are  essentially proved in the discussion 
of the proof of Eichler's trace formula due to 
I.~Guerrero (cf. \cite[pp.274--277]{FK}), and 
also  is given by \cite[Prop.5.3]{AM}. 
\qed


\subsection{Baskets of periodic maps and strata for total valency on $\cM _2$}
\label{SubsecBaskCycAuto}

In this subsection, we review baskets of 
periodic maps and analytic cyclic automorphism of curves and  
related strata on the moduli space of genus 2.

Let $\Sigma_g$ be the topological structure of a Riemann surface of genus $g \geq 1$.
Let $\bGamma_g$ be the mapping class group 
of genus $g$, i.e. the group of the isotopy classes of oriented  
homeomorphism of $\Sigma_g$.
Let ${\cal P}_g$ be the subclass of ${\bf \Gamma}_g$ 
consisting of periodic maps (finite or elliptic elements of $\bGamma_g$ in other terminologies).
For an element $\mu \in {\cal P}_g$ of order $n$, the subgroup 
${\bf Bs}(\mu)=\{ \mu, \mu^2, \cdots,  \mu^{n-1},  \mu^{n}={\rm id} \}$  of ${\cal P}_g$ 
is called 
{\it the basket} of $\mu$.
We denote by $\hat{{\bf \Gamma}}_g$, 
$\hat{{\cal P}}_g$, $\hat{{\bf B}}{\bf s}(\mu)$ 
the conjugacy classes in ${\bf \Gamma}_g$ of 
${\bf \Gamma}_g$, ${\cal P}_g$, ${\bf Bs}(\mu)$ respectively.
If there exist some elements $\mu_1, \cdots, \mu_k \in {\cal P}_g$ 
such that  $\hat{{\cal P}}_g$ is written exactly as a union 
\begin{equation}
\label{Eqbaskets}
\hat{{\cal P}}_g=\bigcup_{i=1}^{k} \hat{{\bf B}}{\bf s}(\mu_i), \:\:\: \:\:
\hat{{\cal P}}_g  \not= \left( \hat{{\cal P}}_g  
\setminus  \hat{{\bf B}}{\bf s}(\mu_i)\right) \: (1 \leq \forall i \leq k), 
\end{equation}
then we call 
$ \mu_1, \cdots, \mu_k $ {\it the whole basket representatives} 
(or simply {\it representatives})  of $\hat{{\cal P}}_g$.
The choice of  $ \mu_1, \cdots, \mu_k $ is not unique for given genus.

If $g \geq 2$, such a finite representatives always exist.
The case $g=1$ is excluded, because an elliptic curve has 
isogeny of arbitrary degree.
In this case, by setting ${\cal P}_1'$ as the quotient of ${\cal P}_1$ modulo 
isogeny, the same argument is possible for its conjugacy class
$\hat{{\cal P}}_1'$.

For an element $\mu \in {\cal P}_g$, 
there exists an analytic automorphism 
$\mu_0: \Sigma_g \rightarrow \Sigma_g$ for some complex structure on $\Sigma_g$ 
such that $\mu$ is isotopic $\mu_0$. 
This fact is directly proved, or a simple 
corollary of the solution of Nielsen's realization problem.
We define the total valency 
${\rm TV}(\mu)$ of $\mu$ by means of 
${\rm TV}(\mu_0)$ given in (\ref{totalvalency}).
(This is an alternative definition of the original 
one in \cite{Nielsen3}, or \cite[Chap.1]{MM}.)

Now Nielsen's theorem \cite[\S11]{Nielsen3} says that the total valency is the 
complete conjugacy invariant of ${\cal P}_g$.
Therefore we may express the 
representatives $\{ \mu_1, \cdots, \mu_k  \}$  of 
$\hat{{\cal P}}_g$ by their total valencies 
$\{ TV(\mu_1), \cdots, TV(\mu_k) \}$.
The following lemma is easy and well-known.

\begin{lemma}
\label{genustwoonebasket}
The whole basket representatives of 
$\hat{{\cal P}}_1'$  and $\hat{{\cal P}}_2$ can be chosen as follows:

\noindent {\rm (i)} $\hat{{\cal P}}_1'$ \ : \ $\alpha_6=1/6+1/3+1/2,\:\: \alpha_4=1/4+1/4+1/2$.

\noindent {\rm (ii)} $\hat{{\cal P}}_2$ : \ $\beta_{10}=1/10+2/5+1/2, \: \beta_8=1/8+3/8+1/2, 
\:\beta_{6a}=1/6+1/6+2/3,\: 
\\ \hspace{1.7cm} \beta_{6b}=1/3+2/3+1/2+1/2$.
\end{lemma}

For instance, we have 
${\bf Bs}(\alpha_6)=\{ 1/6+1/3+1/2, 1/3+1/3+1/3, 1/2+1/2+1/2+1/2, 2/3+2/3+2/3, 
5/6+2/3+1/2, identity \}$ which corresponds to the elements of automorphisms 
of an elliptic curve modulo isogeny with period $\be(2/3)$.
For further discussions for total valencies and their baskets, we refer
to Hirose \cite{Hirose2010Osaka}, Ishizaka \cite{Ishizaka2} etc.

For preassigned invariant $TV(\mu)$, 
we call the locus of complex structures 
of Riemman surfaces in $\cM_g$ 
which have an analytic automorphism with this invariant 
{\it cyclic equi-symmetric strata} for $TV(\mu)$ 
in $\cM_g$.
We refer for this study to Cornalba \cite{Cornalba1987},  
Broughton \cite{Broughton1990} and so on.
Here we review the classical result for $g=2$, 
since we will use it in  \S \ref{SubsecTypeA2}.

\medskip

\noindent 
{\bf The strata on the moduli space $\cM_2$}

In general, let $C$ and $C'$ be two nonsingular curves of $g \geq 1$ and 
assume that $C'$ is a specialization of $C$.
Then ${\rm Aut}(C')$ contains at least one subgroup which 
is isomorphic to ${\rm Aut}(C)$ (\cite[Lemma 8]{Igusa1960}).

The maximal curves for $g=2$ with respect to the automorphism groups 
in the above sense 
are classified into the following three curves by Bolza \cite{Bolza1888}:

(1) $C_1= \{ y^2=x(x^4-1) \}$.
${\rm Aut}(C_1)$ is isomorphic to a $\bZ/2\bZ$-extension of 
the symmetric group of order $4$ with $|{\rm Aut}(C_1)|=48$, 
and contains $\bZ/8\bZ, \bZ/6\bZ, \bZ/4\bZ, \bZ/2\bZ$ as its 
cyclic subgroups.

(2) $C_2= \{ y^2=x^6-1 \}$.
${\rm Aut}(C_2)$ is a $\bZ/2\bZ$-extension of 
the dihedral group of order $12$ with $|{\rm Aut}(C_2)|=24$, 
and contains $\bZ/6\bZ, \bZ/4\bZ, \bZ/2\bZ$.

(3) $C_3= \{ y^2=x^5-1 \}$.
${\rm Aut}(C_3)$ is  a $\bZ/2\bZ$-extension of 
the cyclic group of order $5$ with $|{\rm Aut}(C_3)|=10$, 
and contains $\bZ/5\bZ,\bZ/2\bZ$.

The equi-symmetric stratifiication and the singularity on $\cM_2$ 
are essentially described by Igusa \cite[\S8]{Igusa1960}.
$\cM_2$ has no singularity except for a point $[C_3]$.
About the locus which possess the total valency 
given in Lemma \ref{genustwoonebasket} (ii), we have the following:

${\rm (a)}$ The locus of curves having the total valency $\beta_{10}$ 
consists of a single point $[C_3]$.
The corresponding automorphism is given by
\begin{equation}
\label{Eqbeta10}
\varphi_{C_3}: (x,y) \longmapsto \left(  \be(1/5)x, -y \right).
\end{equation}

${\rm (b)}$ 
The locus for  $\beta_{8}$ 
consists of a single point $[C_1]$.
The automorphism is given by
\begin{equation}
\label{Eqbeta8}
\varphi_{C_1}: (x,y) \longmapsto \left(  \be(1/4)x, -y \right).
\end{equation}

${\rm (c)}$ 
The locus for  $\beta_{6a}$ 
consists of a single point $[C_2]$.
The automorphism is given by
\begin{equation}
\label{Eqbeta6a}
\varphi_{C_2}: (x,y) \longmapsto \left(  \be(1/6)x, y \right).
\end{equation}

${\rm (d)}$ 
The locus for  $\beta_{6b}$ is an irreducible 1-dimensional subvariety on $\cM_2$,  
which is named as $S(3,0;1,1,2,2)$ by \cite{Cornalba1987}, and pass through 
the points $[C_1]$ and $[C_2]$.
In our notation, this symbol 
correspond to the locus of curves with total valency 
$1/3+1/3+2/3+2/3=\beta_{6a}^2=\beta_{6b}^2$.
A generic curve $C_4$ on $S(3,0;1,1,2,2)$ is given by 
$y^2=x^6-cx^3+1 \:\:(c \in \bC)$ 
so that the automorphism is given by
\begin{equation}
\label{Eqbeta6b}
\varphi_{C_4}: (x,y) \longmapsto \left(  \be(1/3)x, -y \right).
\end{equation}

These curves and the actions 
(\ref{Eqbeta10}) $\sim$ (\ref{Eqbeta6b}) are used for 
the explicit constructions of degenerations of curves of genus $2$ 
with periodic monodromies by Namikawa-Ueno \cite{NU1}.

\begin{remark}
\label{Remstrata}
For the related topic, Kuribayashi-Kuribayashi \cite{Kuribayashi1990} 
classified automorphism groups of genus $g \leq 4$.
For the representation of automorphisms of Riemann surface, we refer to 
Breuer \cite{Breuer2000}.
Recently, 
Hirakawa-Takamura \cite{HTAtlas} essentially determined 
equi-symmetric strata including their non-reduced structures
for any subgroup of automorphism groups of  many kind of non-singular curves, 
which at least contain the list of them for $g \leq 7$, and also 
develop their representations after \cite{Breuer2000}.

For the study of cyclic equi-symmetric strata with respect to  (marked) stable curves, we refer to 
Catanese \cite{Catanese2012} and \cite[\S5]{AM}.
\end{remark}


\subsection{Elementary formulas of theta functions}
\label{SubsecTheta}

Here we review some elementary formulas of theta functions which will be 
used in \S \ref{DHM}.

Let $\tau$ be an element in the fundamental region of the upper half plane 
with respect to $SL(2, \bZ)$, and let 
\begin{equation}
\label{Eqelliptic}
\cE_{\tau}=\bC/(\bZ+\bZ \tau)
\end{equation}
be the elliptic curve with the period $\tau$.
For $(\alpha/2, \beta/2) \in \bZ/2\bZ \times \bZ/2\bZ$ 
($0 \leq \alpha, \beta \leq 1$), 
the theta function with the half period is defined by 
\begin{equation}
\label{Eqtheta}
\Theta_{\alpha. \beta}(z, \tau)=
\sum_{n \in \bZ} \be \left( \frac{1}{2} \big( n+\frac{\alpha}{2} \big)^2 \tau 
+ \big( n+\frac{\alpha}{2} \big) \big(z+\frac{\beta}{2} \big) \right).
\end{equation}
The zero set of $\Theta_{\alpha. \beta}(z, \tau)$ is given by 
\begin{equation}
\label{zerotheta}
\left( \frac{1}{2}-\frac{\alpha}{2} \right) \tau +
\left( \frac{1}{2}-\frac{\beta}{2} \right) \in \cE_{\tau}.
\end{equation}
We need the following  transformation formula 
for  the variables of theta functions.

\begin{lemma}
\label{Lem0101No2}
We set $A_{\tau,z}=\be\left( -(\tau/8)-(z/2) \right)$. Then;

\noindent {\rm (i)}  $\Theta_{0,0}(-z, \tau)=\Theta_{0,0}(z, \tau)$, \ 
$\Theta_{0,1}(-z, \tau)=\Theta_{0,1}(z, \tau)$, 

$\Theta_{1,0}(-z, \tau)=\Theta_{1,0}(z, \tau)$, \ 
$\Theta_{1,1}(-z, \tau)=-\Theta_{1,1}(z, \tau)$, 

\noindent {\rm (ii)}  $\Theta_{0,0}(z+(1/2), \tau)=\Theta_{0,1}(z, \tau)$, \ 
$\Theta_{0,1}(z+(1/2), \tau)=\Theta_{0,0}(z, \tau)$, 

\ $\Theta_{1,0}(z+(1/2), \tau)=\Theta_{1,1}(z, \tau)$, \ 
$\Theta_{1,1}(z+(1/2), \tau)=-\Theta_{1,0}(z, \tau)$, 

\noindent {\rm (iii)}  $\Theta_{0,0}(z+(\tau/2), \tau)=A_{\tau,z} \Theta_{1,0}(z, \tau)$, \ 
$\Theta_{0,1}(z+(\tau/2), \tau)=-i A_{\tau,z} \Theta_{1,1}(z, \tau)$, 

\   $\Theta_{1,0}(z+(\tau/2), \tau)=A_{\tau,z} \Theta_{0,0}(z, \tau)$, \ 
$\Theta_{1,1}(z+(\tau/2), \tau)=-iA_{\tau,z}\Theta_{0,1}(z, \tau)$.
\end{lemma}

{\it Proof} \quad  Elementary (cf. \cite[p.19]{MumfordTataI}).
\qed

\bigskip

We especially consider the theta functions on the elliptic curve 
$E_i$ ($i=\sqrt{-1}$). 

\begin{lemma}
\label{Lem0101No3}
By setting $B_{i,z}=\be \big( (1/8)+(z^2/2i) \big)$, we have
$\Theta_{0,0}(iz, i)=B_{i,z} \Theta_{0,0}(z, i)$, \ 
$\Theta_{0,1}(iz, i)=B_{i,z} \Theta_{1,0}(z, i)$, 
$\Theta_{1,0}(iz, i)=B_{i,z} \Theta_{0,1}(z, i)$ and 
$\Theta_{1,1}(iz, i)=i B_{i,z}\Theta_{1,1}(z, i)$. 
\end{lemma}

{\it Proof} \qquad 
Jacobi's formula (cf.~\cite[p.36, Table V]{MumfordTataI}) says that 
$\Theta_{0,0}(z/\tau, -1/\tau)=$ $B_{\tau,z} \Theta_{0,0}(z, \tau)$, \ 
$\Theta_{0,1}(z/\tau, -1/\tau)=$ $B_{\tau,z} \Theta_{1,0}(z, \tau)$, \ 
$\Theta_{1,0}(z/\tau, -1/\tau)=B_{\tau,z} \Theta_{0,1}(z, \tau)$ and 
$\Theta_{1,1}(z/\tau, -1/\tau)=-i B_{\tau,z} \Theta_{1,1}(z, \tau)$, 
where $B_{\tau,z}=\be(-1/8)\tau^{1/2}\be(z^2/2\tau)$ and 
$\tau^{1/2}$ is the complex number $\sigma$ with $\sigma^2=\tau$ and 
${\rm Im} (\sigma )> 0$.
By substituting $\tau=i$ to them and also using Lemma \ref{Lem0101No2}, 
we obtain the assertion.
\qed

\section{Nature of orbifold moduli map of degeneration}

In this section, we discuss about the orbifold moduli maps of degenerations of curves 
of genus $g \geq 2$.
The basic nature of them are already given in \cite[\S6.3, \S7.1]{AM}, 
but here we supply several points in order not only to clarify 
the above discussions more explicitly 
but also to introduce some new notions in order to apply them in the next section.

In \S3.1, according to \cite{MM}, \cite{A2010}, \cite{AM} and \cite{Matsumoto2012},  
we review the notions of the topological monodromy, 
the precise stable reduction and the orbifold moduli map of 
degenerations of curves.
Note that, the original form \cite[\S2]{A2010} of the precise stable reduction 
is slightly revised in 
\cite[\S6.2]{AM} by using the pull back of the Kuranishi family.
We also comment on an example of Kodaira's degenerate elliptic curve 
form this viewpoint in Example \ref{Ex:KodIIstar}.
We correct some errors of \cite{AM} in Remark \ref{Remcorrection}.

In \S3.2, we discuss about a construction of the Kuranishi family of a stable curve 
with an automorphism, i.e. an equi-symmetric strata, more explicitly than those given in 
\cite[\S5.5]{AM}.
The method is essentially described in Arbarello-Cornalba-Griffiths \cite[Chap.~X]{ACG}, which 
we follow.
Note that the construction of equi-symmetric strata of stable curves was originated from 
Catanese \cite{Catanese2012}.
The method in \cite{AM} and also here is relatively explicit by the use of 
Harris-Mumford coordinates (\cite[\S1]{HM}, \cite[\S5.6]{AM}).

In \S3.3, 
we construct degenerations of Riemann surfaces 
by combining the data of an automorphism of a stable curve with 
an independent  set of integers
saying ``free parameters".
This  result is 
essentially due to \cite[Th.7.3]{AM}, 
which is described as a local analogue  of Kodaira's basic elliptic surfaces \cite[\S2]{Kodaira}.
(See also Example \ref{Ex:KodIIstar}.)
Here, based on the explicit construction of Kuranishi families with action given in \S 3.2, 
we supply a little more discussions than those given in \cite[\S7.1]{AM}.
This will be applied to the proof 
of Theorems \ref{mainthm} and \ref{ThmainII}
for existence 
of degenerations with expected natures.

In \S3.4,
we ``change" the original degeneration $f$ to a new $f'$ 
so that the component maps of some bodies of the monodromy map of $f'$ 
change $n$-th power of those of $f$ by leaving other component maps unchanged.
We realize it by changing the automorphism of the stable reduction fiber, 
which we call {\it a local $n$-th power of degeneration}.
We also prove some simple behavior of analytic screw numbers.
This result will be used in \S5.

In \S3.5,
we compare with the properties of orbifold moduli maps of hyperelliptic 
degenerations and non-hyperelliptic degenerations whose moduli points are hyperelliptic stable curves, 
saying {\it mixed non-hyperelliptic degenerations}.
For this purpose, we introduce another coordinates on the Kuranishi space of 
the hyperelliptic stable curve with group action
saying the {\it  mixed Harris-Mumford coordinates} (Definition \ref{goodHMcoord}), 
which consist of the simultaneous eigen-vectors for this action and 
hyperelliptic involution.
Our results (Theorems \ref{Thliftmodulimap} and \ref{Th:ExMixDeg}) are proposed in the frame of 
these coordinates, 
and will be applied to the discussions in \S4.1


\subsection{Monodromy and orbifold moduli map of degeneration}
\label{MonodModuliDeg}

In this subsection, we review fundamental facts about the monodromy, the precise stable reduction  
and the orbifold moduli map of degeneration of curves by following primarily 
\cite{MM}, \cite{AM} and \cite{A2010}.

Let $\cC(\Sigma_g)$ be the Harvey's curve complex (\cite{Harvey}) 
on a Riemann surface $\Sigma_g$ 
whose ($k-1$)-dimensional simplex 
$\sigma=\langle \cC_1, \ldots, \cC_k\rangle \in \cC(\Sigma_g)$ 
($0 \leq k \leq 3g-3$)
is a collection of disjoint, mutually non-isotopic essential simple closed 
curves on $\Sigma_g$.
An element 
$\mu:  \Sigma_g \rightarrow \Sigma_g$ of the mapping class group $\Gamma_g$ is called a 
{\it pseudo-periodic map (elliptic or parabolic type in 
other terminologies) of negative twist}
with respect to $\sigma=\langle \cC_1, \ldots, \cC_k\rangle$ if 

\noindent {\rm (i)} \ $\mu$ preserves $\sigma$, and 
the restriction $\mu |_{\cB}$ to the 
complement $\cB=\Sigma_g \setminus \coprod_{1 \leq i \leq k} \cC_i$  
is a periodic map, 
i.e. a certain power  $(\mu |_{\cB})^{N}$ is isotopic to 
the identity map ${\rm id}_{\cB}$. 

\noindent {\rm (ii)} \ Let $m(\cC_i)$  ($1 \leq i \leq k$) be the minimal natural number such that 
$\mu^{m(\cC_i)}(\overrightarrow{\cC_i})=\overrightarrow{\cC_i}$ as  oriented curves.
Then $\mu^{m(\cC_i)}$ acts on an annular neighborhood $\cA_i$ of $\cC_i$ as 
a right-handed (fractional in general) Dehn twist.

If $\sigma=\emptyset$, then $\mu$ is nothing but the periodic map which is discussed in 
\S \ref{SubsecBaskCycAuto}.
Now we decompose into connected components $\cB=\sum_{i=1}^{r} \cB_i$, and call $\cB_i$ 
{\it a body component} (\cite[Def.4.8]{MM}).
We also call the minimal natural number $N$  with the property stated in (i) 
{\it the pseudo-period}\index{pseudo-period}
of  $\mu$.
We denote the subset of $\Gamma_{g}$  
consisting of pseudo-periodic maps of negative twist 
with respect to $\sigma$ by 
\begin{equation}
\label{ppmapsymbol}
{\bf P}_{g}^{-}(\sigma)
\: \subset \: \Gamma_{g}.
\end{equation}
The set of congujacy classes of  (\ref{ppmapsymbol}) is denoted by 
$\widehat{{\bf P}_{g}^{-}}(\sigma)
\: \subset \: \widehat{\Gamma_{g}}$, which is characterized by the following data 
(\cite{Nielsen2},  \cite{MM}), which we call 
{\it the numerical data (a), (b), (c)} of $\mu$

\noindent {\rm (a)} the Nielsen valencies\index{ Nielsen valency} at  
the multiple points  and  at the boundary curves 
of $\{ \cB_{i} \}$, 

\noindent {\rm (b)} the Nielsen's screw numbers\index{screw number} 
$\{ \bs(\cC _j) \}$ of  $\{ \cA _j \}$ 
where $\cA _j$ is a small annular neighborhood of 
$\cC_j$ such that $|\bs(\cC _j)|$ $(\bs(\cC _j) \leq 0)$ is  
the fractional Dehn twist of $\cA _j$, 

\noindent {\rm (c)} the action of $\mu$ on the extended partition 
graph\index{action on the extended partition graph} 
$\bGamma(\mu)$, i.e. the one-dimensional oriented graph 
whose vertices  correspond to $\{ \cB _i \}$ 
and whose edges naturally correspond  to $\{ \cC _j \}$.

\medskip

Now let $S$ be a complex surface and 
$\Delta=\{ t \in \bC \:|\: |t| < \epsilon \}$ 
be a small disc.
Let $f:S \rightarrow \Delta$ be a proper surjective 
holomorphic map such that the general fiber $f^{-1}(t)$ 
($ t \in \Delta^*=\Delta \backslash \{ 0 \}$) is a 
smooth curve of genus $g \geq 2$ and the central fiber $F=f^{-1}(0)$ 
has no ($-1$) curve in the components.
We call $f$ (relatively minimal model of)  a 
{\it degeneration 
of curves of genus $g$}. 
For  the topological monodromy $\mu_f \in \whGamma_g$ of $f$, 
there exists an element $\sigma \in \cC(\Sigma_g)$ such that 
$\mu_f$ belongs to $\widehat{\bP}_g^{-}(\sigma)$ 
(cf. \cite{Nielsen2}, \cite{MM} etc.)

Next we review the process of {\it the precise stable reduction} of $f$, 
which is quite different from that of the ``usual" stable reduction 
(cf. \cite[Chap.X, \S4]{ACG} etc.) as we show 
in Example \ref{Ex:KodIIstar}.
Imayoshi \cite{Im81} presented the idea of this process, and by using \cite{Im81} and the earlier version (2001) of 
Takamura \cite{Tak}, it is formulated by \cite[\S2]{A2010}.
Recently, Takamura revised \cite{Tak} under a very detailed formulation 
(see for instance Chapter XI of \cite{Tak} for its core part).
The version which we explained here 
is described in \cite[\S6.3]{AM}.

Let $f^{(0)}:S^{(0)} \rightarrow \Delta^*$ 
be the restricted holomorphic family of $f$ over the punctured disk.
Let $N$ be the pseudo-period of $\mu_f$, and 
$\wf^{(0)}:\wS^{(0)} \rightarrow \wDelta^*
=\{ u \in \bC \:|\: 0 < |u| < \epsilon^{1/N} \}$ be the pull back of $f^{(0)}$ 
by the covering map $\wDelta^* \rightarrow \Delta^*$ of punctured disks 
defined by $u \mapsto t=u^N$.
Since the topological monodromy of $\wf^{(0)}$ coincides with $\mu_f^N$, 
it is a right-handed integral Dehn twist along $\sigma$.
Then there exists 
an analytic space $\wS$ and a holomorphic map $\wf:\wS \rightarrow \wDelta$ 
over disk which is a completion of $\wf^*$ 
such that the central fiber $\wF=\wf^{-1}(0)$ is a stable curve with topological type 
$\Sigma_g(\sigma)$ and $\wS$ has at most A-type singularities at 
nodes of $\wF$,  
where $\Sigma_g(\sigma)$ is the image of the 
topological  contraction map ${\rm cont}_{\sigma}: \Sigma_g \rightarrow \Sigma_g(\sigma)$ 
of $\sigma$ to nodes (\cite[\S6]{Im81}, \cite[Chap.3, 9]{MM}, \cite[\S36]{Tak}).

Let $\psi:\bX \rightarrow \bB$ be a standard 
Kuranishi family (\cite[Chap.~XI, \S6]{ACG}) of $\wF$.
Then there exists a holomorphic map 
\begin{equation}
\label{Eqmodmapkuranishi}
\wJ_{\wf}: \wDelta \longrightarrow \bB
\end{equation}
such that $\wf$ is the pull back of $\psi$ by $\wJ_{\wf}$, where 
$\wJ_{\wf}$ is unique up to identification of the isomorphism class of $\wF$. 
(This natural identification comes from $\sigma$-Weyl marking in \cite[\S6]{AM}.)
By the construction, the restricted fiber space of $\psi$ over 
$\wJ_{\wf}(\wDelta^*)$ has $G=\bZ/N\bZ$-action.
Therefore $\wF$ has $G$-action, and so $\psi$ has $G$-action. 
The family $\wf$ is the pull back of a restricted one-parameter family of 
$\psi$ with $G$-action.
Let $f^{\sharp}:S^{\sharp}=\wS/G \rightarrow \Delta=\wDelta/G$ 
be the quotient family.
Then $S^{\sharp}$ has at most cyclic and  dihedral singularities.
Let $\tau':S' \rightarrow S^{\sharp}$ be the minimal resolution of 
singularities, and $\tau:S' \rightarrow S$ be the contraction of 
($-1$) curves.
Then we obtain the original degeneration $f:S \rightarrow \Delta$ (\cite[\S7.1]{AM}).
We call $(\wf, f^{\sharp}, G, \wF)$ 
{\it the orbifold structure} of $f$.

The numerical data (a) $\sim$ (c) of $\mu_f$ are interpreted by the data of the 
action $G$ to $\wf$.
In particular, the data (a) and (c) are interpreted by $G$-action to 
the stable curve $\wF$ itself, while the data (b) is interpreted by 
$G$-action to  the family $\wf$ (cf. \cite[Prop.~6.2, \S6.2]{AM}).
These points will be again discussed in a rather new frame 
in \S \ref{SubsecED}.

\begin{figure}
\setlength{\unitlength}{0.90mm}
\begin{picture}(180,54)(-14,-22)

\put(50,0){\makebox(6,6)[l]{$\Delta \simeq \wDelta/G$}} 
\put(50,20){\makebox(6,12)[l]{$S^{\sharp} \simeq \wS/G$}} 
\put(53,21){\vector(0,-1){14}} 
\put(19,23){\makebox(6,6){$S'$}} 
\put(-9,23){\makebox(6,6){$S$}} 
\put(26,26){\vector(1,0){22}} 
\put(17,26){\vector(-1,0){19}}
\put(24,23){\vector(4,-3){25}} 
\put(-4,23){\vector(8,-3){51}} 
\put(39,11){\makebox(6,6){$f'$}} 
\put(12,8){\makebox(6,6){$f$}} 
\put(97,23){\makebox(6,6){$\wS$}} 
\put(96,25){\vector(-1,0){21}} 
\put(97,1){\makebox(6,6){$\wDelta$}} 
\put(96,3){\vector(-1,0){25}} 
\put(100,21){\vector(0,-1){13}} 
\put(102,11){\makebox(6,6){$\wf$}} 
\put(83,0){\makebox(6,12)[l]{$\pi$}} 
\put(83,22){\makebox(6,12)[l]{$\widetilde{\pi}$}} 
\put(33,20){\makebox(6,6){$\tau'$}} 
\put(7,20){\makebox(6,6){$\tau$}}
\put(54,12){\makebox(6,6){$f^{\sharp}$}} 

\put(130,1){\makebox(6,6){$\bB$}} 
\put(130,23){\makebox(6,6){$\bX$}} 
\put(133,21){\vector(0,-1){13}} 
\put(105,25){\vector(1,0){23}} 
\put(105,3.5){\vector(1,0){23}} 
\put(115,1){\makebox(6,12)[l]{$\wJ_{\wf}$}} 
\put(135.5,11){\makebox(6,6){$\psi$}} 

\put(137,-22){\makebox(6,6){$\bB/{\rm Aut}(\wF) \subset \overline{M}_g$}} 
\put(133,-1){\vector(0,-1){13}} 
\put(54,-1){\vector(4,-1){68}} 
\put(90,-21){\makebox(6,12)[l]{$J_f$}} 

\end{picture}
\begin{center}
(Diagram I) The process of pull back from Kuranishi family 
via precise stable reduction
\end{center}
\end{figure}

The usual moduli map $J_{f^{(0)}}:\Delta^* \rightarrow M_g$ 
is extended holomorphically to $J_f: \Delta \rightarrow \overline{M}_g|_{\rm loc}$,  
where $\overline{M}_g|_{\rm loc}$ is the local structure of $\overline{M}_g$ 
which is isomorphic to the quotient space $B/{\rm Aut}(\wF)$ of $B$ by the full 
automorphism group ${\rm Aut}(\wF)$ of $\wF$.
We call $J_f$ (resp. $\wJ_{\wf}$) the {\it moduli map} (resp. {\it lifted moduli map}), 
and the triple $\left( \wJ_{\wf}, J_f, G \right)$ 
{\it local orbifold moduli map} of $f$ (\cite[Def.~6.7]{AM}), 
which is 
a local part of the moduli map defined globally for fibered complex surface \cite[\S7.2]{AM}.
We call $J_f(0) \in \overline{M}_g$ the {\it moduli point} of $f$.

From the above discussions, 
we have obtained the commutative Diagram I.
This diagram is a local building block of the global 
recovery of a fibered complex surface from the universal 
degenerating  family $\overline{\pi}: \overline{Y}_g^{orb} \to \overline{M}_g^{orb}$ 
(\cite[\S7.3]{AM}).
Note that Diagram I is an extension in some sense of the method of 
local construction of Kodaira's basic elliptic surfaces 
given in \cite[\S8]{Kodaira}.
We explain this point by using the following typical example.

\begin{figure}[h]

\setlength{\unitlength}{0.90mm}
\begin{picture}(180,55)(-15,5)

\begingroup
\linethickness{1.2pt}
\put(32,12){\line(0,1){41}} 
\put(56,22){\line(0,1){31}} 
\put(8,22){\line(0,1){31}} 
\put(32,22){\circle*{2.5}} 
\cbezier(32,22)(37,27)(51,27)(56,22)
\cbezier(32,22)(27,27)(13,27)(8,22)
\cbezier(32,22)(38,19)(42,14)(44,8)
\cbezier(8,22)(14,19)(18,14)(20,8)
\cbezier(56,22)(50,19)(46,14)(44,8)
\cbezier(32,22)(26,19)(22,14)(20,8)
\cbezier(32,12)(26,15)(23,10)(20,8)
\cbezier(32,12)(38,15)(41,10)(44,8)
\endgroup
\put(41,38){\makebox(6,6)[b]{$\cF_0$}}
\put(41,18){\makebox(6,6)[b]{$\cF_1$}}
\put(17,38){\makebox(6,6)[b]{$\cF_5$}}
\put(17,18){\makebox(6,6)[b]{$\cF_4$}}
\put(32.5,14){\makebox(6,6)[b]{$\cF_2$}}
\put(25.5,14){\makebox(6,6)[b]{$\cF_3$}}
\put(0,8){\line(1,0){56}}
\put(18,3){\makebox(3,3){$-1$}}
\put(42,3){\makebox(3,3){$0$}}
\put(0,50){\makebox(3,3){$\cH$}}
\put(32,22){\circle{8}}
\put(34,28){\makebox(3,3){$\wDelta$}}

\put(90,13){\line(0,1){38}} 
\put(90,43){\circle*{2}} 
\put(83,42){\makebox(3,3){$5/6$}}
\put(90,32){\circle*{2}}
\put(83,31){\makebox(3,3){$2/3$}}
\put(90,21){\circle*{2}}
\put(83,20){\makebox(3,3){$1/2$}}
\put(88.5,53){\makebox(3,3){$6$}}
\put(87,5){\makebox(6,6){$S^{\sharp}|_0$}}
\put(95,32){\line(1,0){19}}
\put(95,32){\line(1,1){2}}
\put(95,32){\line(1,-1){2}}
\put(104,34){\makebox(3,3){$\tau_0$}}

\put(120,13){\line(0,1){38}}
\put(118.5,53){\makebox(3,3){$6$}}
\put(118,41){\line(1,1){9}}
\put(122,42){\makebox(3,3){$5$}}
\put(124,50){\line(1,-1){9}}
\put(128,46){\makebox(3,3){$4$}}
\put(130,41){\line(1,1){9}}
\put(134,42){\makebox(3,3){$3$}}
\put(136,50){\line(1,-1){9}}
\put(140.5,46){\makebox(3,3){$2$}}
\put(142,41){\line(1,1){9}}
\put(147,43){\makebox(3,3){$1$}}
\put(118,29){\line(1,1){9}}
\put(122,30){\makebox(3,3){$4$}}
\put(124,38){\line(1,-1){9}}
\put(129.5,33){\makebox(3,3){$2$}}
\put(118,21){\line(1,0){10}}
\put(122,17){\makebox(3,3){$3$}}
\put(119,7){\makebox(3,3){$F$}}

\end{picture}

\begin{center}
[Figure III] \ Kuranishi space and orbifold model at degenerate elliptic curve of type ${\rm II^*}$
\end{center}

\end{figure}

\begin{example}
\label{Ex:KodIIstar}
Let $f:S \rightarrow \Delta, \:F=f^{-1}(0)$ be the degeneration of elliptic curves of type ${\rm II}^*$ 
in \cite[p.565]{Kodaira}.
Then $F$ consists of $(-2)$-curves and has the irreducible decomposition
$$
F=6E_0+\sum_{i=0}^{4} (5-i)E_{1,i}+\sum_{i=0}^{1} (4-2i)E_{2,i}+3E_{3,0}.
$$
The essence of Kodaira construction \cite[\S8]{Kodaira} of $f$ 
is as follows in our terminology.
Let $\pi:\cC \longrightarrow \cH$ 
be the universal elliptic curve over the upper-half plane $\cH$.
Let $\cF_0$ be the usual fundamental region on $\cH$ 
for ${\rm SL(2,\bZ)}$-action.
Then six orbits $\cF_i$ $(0 \leq i \leq 5)$ of $\cF_0$ for ${\rm SL(2,\bZ)}$-action 
surround the point $\zeta=\be(1/3)$ as in Figure {\rm III} 
(cf.~\cite[Chap.1,\S1,Fig.2]{Silv}).
Then  $\cH$ is isomorphic to the Teichm\"{u}ller space of genus 1, 
and the universal curve $\pi$ is patched by standard Kuranishi families 
of elliptic curves.
We choose an open neighborhood $\wDelta$ at $\zeta$ on $\cH$ so that, for any point 
$x_0 \in \wDelta \cap \cF_0$, 
there exist five points $x_i \in \wDelta \cap \cF_i$ $(1 \leq i \leq 5)$ which are 
equivalent to $x_0$ with respect to  ${\rm SL(2,\bZ)}$-action.
Then the restriction of $\pi$ over $\wDelta$ 
$$
\wf=\pi |_{\wS}: \wS=\pi^{-1}(\wDelta) \longrightarrow \wDelta \subset \cH
$$
is isomorphic 
to a standard Kuranishi family of the elliptic curve $\cE_{\zeta}$.
Let $\mu_0:\cE_{\zeta} \rightarrow \cE_{\zeta}$ be the automorphism of order 6 
with total valency $5/6+2/3+1/2$, and we set $G=\langle \mu_0 \rangle \cong \bZ/6\bZ$.
Then $G$-action is relatively extended to $\wf$ such that the quotient family 
$f^{\sharp}:S^{\sharp} \rightarrow \Delta$ has three cyclic quotient 
singularities of types $5/6, \: 2/3$ and $1/2$ as in Figure {\rm III}, 
where the type $\sigma/\lambda$ means that 
it is the germ at the origin the quotient of $\bC^2$ by the action 
$(z, t) \longmapsto (\be(\sigma/\lambda)z, \be(1/\lambda)t)$.
By the resolution of $S^{\sharp}$, we obtain $f$.
The precise stable reduction of $f$ is the converse of this process, i.e. 
by the base change of degree $6$, we obtain the stable reduction $\wf$ which admit
$G$-action.

On the other hand, the process of usual stable reduction  of $f$ is as follows.
Let $\wDelta \rightarrow \Delta$ be the totally ramified cover of disks of degree 
$60={\rm lcm}(6,5,4,3,2,1,4,2,3)$, and $\wf':\wS' \rightarrow \wDelta$ be the normalization 
of the pull back of $f$ over $\wDelta$.
By the resolution of cyclic quotient singularities on $\wS'$ and some more modifications, we reach 
a stable reduction $\wf:\wS \rightarrow \wDelta$. 
Then $\wf$ should be a smooth family 
whose central fiber is the elliptic curve $\cE_{\zeta}$ with $G$-action, 
but it seems to be not easy to confirm this fact directly according to this process.
\end{example}

\begin{remark}{\bf (Corrections of \cite{AM})}
\label{Remcorrection}
We wrote incorrectly in a part of 
the paper \cite{AM}, which should be revised as follow.
We thank Prof.~Makoto Sakuma very much for the discussions of these points.

(I) \ 
We discuss in \cite{AM} under the assumption of genus $g \geq 2$.
Nevertheless the case $g=2$ is exceptional in the sense that any stable curve 
of $g=2$ has an automorphism of order $2$ (hyperelliptic involution),  
while a generic curve of $g \geq 3$ is automorphism free.
By this effect, a part of the statement in Theorem 4.4 that the action of $W(\sigma)$ 
on $X_{\epsilon}(\sigma)$ is properly discontinuous is false for 
$g=2$.
In this case, the analytic space $Y_{\epsilon}(\sigma)$ is non-reduced 
which do not satisfy the assumption of normality 
in \cite[\S4.3, p.205, line 20]{AM}.

The effect of this correction to the proof of Theorems 7.3 and 7.8 is 
superficial, and 
one can recover the results of these theorems 
containing the case $g=2$.
The reason is that the essential importance of the local structure 
of the universal family $\overline{\pi}$ 
for the purpose of the orbifold pull back in the sense of  Definition 4.10 
is the triple 
$(X_{\epsilon}(\sigma), D_{\epsilon}(\sigma), W(\sigma))$ 
(not the quotient space $Y_{\epsilon}(\sigma)$).

(II) \ Lemma 4.1 in page 198 was stated incorrectly, 
because one may misunderstand that the action of $W(\sigma)$ to 
$D_{\epsilon}(\sigma)$ has no fixed point.
This is not true.
We should revise the statement as follows:

 {\rm Lemma 4.1} \ 
{\em Let $w:  \Sigma_g(\sigma) \rightarrow S$ be an oriented homeomorphism 
and $f:S \rightarrow S$ be an analytic automorphism such that 
$f \circ w$ is isotopic $w$.
Then $f$ is the identity map.}

The proof is the same as the original one.
Since we used this Lemma in other places of \cite{AM} in the above meaning, 
a further correction related to this point is needless.

\end{remark}


\subsection{Explicit Kuranishi familiy of stable curve with action}
\label{Subsec:EK}

In this subsection, we construct a Kuranishi family of a stable curve with an automorphism 
in rather an explicit form in order to apply to analyze the orbifold moduli map 
in the next subsection.
The method here is essentially described in 
Arbarello-Cornalba-Griffiths \cite[Chap.XI, \S3]{ACG} and Harris-Mumford \cite[\S1]{HM}.

Let $\wF$ be a stable curve of genus $g \geq 2$, 
$\mu_0: \wF \rightarrow \wF$ be an (analytic) automorphism of order $N$ and 
$G=\langle \mu_0 \rangle \cong \bZ/N\bZ$ 
be the cyclic group generated by $\mu_0$.
We  explicitly construct a Kuranishi family 
$\psi:\bX \longrightarrow \bB, \: \psi^{-1}(b_0) \cong \wF \:( b_0 \in \bB)$
over a certain neighborhood at the origin of the vector space
\begin{equation}
\label{EqED2}
\bB \subset {\rm Ext^1}_{\cO_{\wF}}(\Omega_{\wF}^1, \cO_{\wF})) 
\cong \bC^{3g-3} 
\end{equation}
with a  relative automorphism 
$\mu_{\bX, \bB}=(\mu_{\bX},\mu_{\bB}) : (\bX, \bB) \longrightarrow (\bX, \bB)$ 
which is an extension of $\mu_0$ so that 
$\mu_{\bB}(b_0)=b_0$ and $\psi^{-1}(b)$ and $\psi^{-1}(\mu_{\bB}(b))$ is isomorphic for any $b \in \bB$.
Let 
\begin{equation}
\label{Eq:ConNod} 
\{ \wF_1, \cdots \wF_{\bar{r}} \}, \:\:\:
\{ P_1, \cdots P_{\bar{s}} \}
\end{equation}
be the set of 
irreducible components and nodes of $\wF$ which are mutually distinct 
orbits for the action $\mu_0$ respectively, and we fix 
the orders of them as in (\ref{Eq:ConNod}).
Let
${\rm Stab}_G(\wF_i)= \langle \mu_0^{m(\wF_i)} \rangle$ 
be the stabilizer of $\wF_i$ $(1 \leq i \leq {\bar{r}})$, 
and 
${\rm Stab}_G(U_{P_j})= \langle \mu_0^{m(P_j)} \rangle$ be that 
of a local neighborhood $U_{P_j}$ of $\wF$ at $P_j$ 
$(1 \leq j \leq {\bar{s}})$ for $G$ without changing both banks of $P_j$.
More precisely, we set 
$U_{P_j}=\{ (x_j, y_j, t_j) \in \bC^3 \:|\: x_j y_j=t_j, \: ||(x_j, y_j, t_j)|| < \epsilon \}$, 
where $\epsilon$ is a sufficiently small number and $|| \:\: ||$ is the Euclidian norm.
Then there exist rational numbers 
$0 \leq \delta_j^{(1)}/\lambda_j^{(1)},  \delta_j^{(2)}/\lambda_j^{(2)} < 1$, 
which is called  {\it the covalencies of both sides} 
at $P_j$, 
such that $\mu_0^{m(P_j)}$ acts on $U_{P_j}$ as 
\begin{equation}
\label{EqED3}
\mu_0^{m(P_j)}: \: 
(x_j, y_j, t_j) \longmapsto \left( 
\be \left( \frac{\delta_j^{(1)}}{\lambda_j^{(1)}} \right) x_j, 
\be \left( \frac{\delta_j^{(2)}}{\lambda_j^{(2)}} \right) y_j, 
\be \left( \frac{\delta_j^{(1)}}{\lambda_j^{(1)}} +\frac{\delta_j^{(2)}}{\lambda_j^{(2)}} \right) t_j
\right).
\end{equation}
If $m(P_j)$ is even and $\mu_0^{m(P_j)/2}$ interchanges both banks at $P_j$, then the 
covalencies of both sides at $P_j$ coincide with each other, say $\delta_j/\lambda_j$,  such that 
$\mu_0^{m(P_j)/2}$ acts on $U_{P_j}$ as 
\begin{equation}
\label{EqED4}
\mu_0^{m(P_j)/2}: \: 
(x_j, y_j, t_j) \longmapsto \left( 
\be \left( \frac{\delta_j}{2\lambda_j} \right) y_j, 
\be \left( \frac{\delta_j}{2\lambda_j} \right) x_j, 
\be \left( \frac{\delta_j}{\lambda_j} \right) t_j
\right).
\end{equation}
In this case, $P_j$ {\it is called an amphidrome node} for $\mu_0$.
Otherwise, $P_j$ is called {\it a non-amphidrome node} (cf.~\cite[\S2]{A2010} etc.).

Now we set $\wF_{i,k}=\mu_0^k(\wF_i)$ ($0 \leq k \leq m(\wF_i)-1$) and 
$P_{j,\ell}=\mu_0^{\ell}(P_j)$ ($0 \leq \ell \leq m(P_i)-1$).
By combining with their orbit decompositions, 
the irreducible decomposition of $\wF$ and the set $\cP$ 
of the nodes of $\wF$ are given as
\begin{equation}
\label{Eqorddecomp}
\wF=\sum_{i=1}^{\bar{r}} {\rm orb}_{\mu_0}(\wF_i), \:
\cP=\coprod_{j=1}^{\bar{s}} {\rm orb}_{\mu_0}(P_j), \:
{\rm orb}_{\mu_0}(\wF_i)=\sum_{k=0}^{m(\wF_i)-1} \wF_{i,k},\:
{\rm orb}_{\mu_0}(P_j)=\coprod_{\ell=0}^{m(P_j)-1} P_{j,\ell}.
\end{equation}
The number of the irreducible components and the nodes of $\wF$ are 
$r=\sum_{i=1}^{\bar{r}}m(\wF_i)$ and 
$s=\sum_{j=1}^{\bar{s}}m(P_j)$ respectively.
Let $\widehat{F}_{i,k}$ be the inverse image of $\wF_{i,k}$ 
via the normalization of $\wF$ and 
$\bP_{i,k}$ be the divisor on $\widehat{F}_{i,k}$ which is the pull back of the nodes of $\wF$,  
where we set  $\widehat{F}_{i,0}=\widehat{F}_{i}, \bP_{i,0}=\bP_{i}$.
{\it The numerical data} of $\mu_0$ is defined by (\cite[(5.26)]{AM})
\begin{equation}
\label{EqED5}
{\rm  Num}(\mu_0)=\left( N, \:(\mu_0)_{{\rm dg}(\wF)}, \: 
\coprod_{i=1}^{\bar{r}}{\rm dTV}(\mu_0^{m(\wF_i)}) \right), 
\end{equation}
where $(\mu_0)_{{\rm dg}(\wF)}$ is the action of $\mu_0$ to the dual graph ${\rm dg}(\wF)$ of $\wF$, 
${\rm dTV}(\mu_0^{m(\wF_i)})$ is the dressed total valency on the pointed Riemann surfaces 
$(\widehat{F}_{i}, \bP_{i})$, i.e. the data of total valency (\ref{totalvalency}) on 
$\widehat{F}_{i}$ for the lifted $\mu_0^{m(\wF_i)}$-action 
such that the valencies at the support of $\bP_{i}$ are distinguished by the bold faces etc. 
(\cite[(5.25)]{AM}, \cite[\S2]{AI}).
Note that 
the covalencies of both sides at $P_{j, \ell}$ coincides with the one at $P_{j}$, 
which  are included in the data (\ref{EqED5}), 
because they are ``duals" to the valencies at $\bP_{i}$'s.
Now we set 
\begin{equation}
\label{EqTandV}
T=\bigoplus_{j=1}^{\bar{s}} \bigoplus_{\ell=0}^{m(P_j)-1}\tau_{j,\ell}, \:\:
V=\bigoplus_{i=1}^{\bar{r}}  \bigoplus_{k=0}^{m(\wF_i)-1} V_{i,k}, \:\:
\tau_{j,\ell}=\tau_{P_{j,\ell}}, \:\:
V_{i,k}=
{\rm H}^0 (\hat{F}_{i,k}, 2K_{\hat{F}_{i,k}}+ \bP_{i,k}), 
\end{equation}
where $\tau_{P_{j,\ell}}$ is the torsion sheaf at $P_{j,\ell}$ given in (\ref{Eq0101No1}), 
and we set $V_{i,0}=V_i$.
Then 
the dual vector space of 
${\rm Ext^1}_{\cO_{\wF}}(\Omega_{\wF}^1, \cO_{\wF})$ is isomorphic to 
${\rm H}^0(\wF, \Omega_{\wF}^1 \otimes \omega_{\wF})$,  
and we have the 
exact sequence  (cf. \cite[Chap.XI, \S3]{ACG})
\begin{equation}
\label{dualfundamentalseq}
0 \longrightarrow  T
 \stackrel{\bar{q}_0}\longrightarrow  {\rm H}^0(\wF, \Omega_{\wF}^1 \otimes \omega_{\wF}) 
 \stackrel{\bar{q}_1}\longrightarrow 
 V
 \longrightarrow
0.
\end{equation}
Then $\mu_0$ naturally acts each on $T$ and $V$.
The action $\mu_0$ on $V$ cyclically permutes 
\begin{equation}
\label{Eq:Permu}
V_i=V_{i,0} \rightarrow V_{i,1} \rightarrow \cdots \rightarrow V_{i,m(\wF_i)-1} 
\rightarrow V_{i,0}=V_i
\end{equation}
such that $\mu_0^{m(\wF_i)}$ stabilizes each of $V_{i,k}$.
Let $N_i$ be the order of $\mu_0^{m(\wF_i)}$, and 
we set $q_i= {\rm dim}\:V_i (={\rm dim}\:V_{i, k})$.
Let $\{ v_{i,k}^{(\alpha)} \}_{0 \leq \alpha \leq q_i-1}$ be the set of eigen-vectors on $V_{i,k}$ 
for the action $\mu_0^{m(\wF_i)}$ such that the eigen-value of $v_{i,k}^{(\alpha)}$ is 
$\be(\theta_i^{(\alpha)}/N_i)$ for some $0 \leq \theta_i^{(\alpha)} \leq N_i-1$, 
which should be independent from $k$.
Note that $\be(\theta_i^{(\alpha)}/N_i)$  is 
determined by the data (\ref{EqED5}) by means of Proposition \ref{eigenspaceformula}.
For convenience, we order 
$\{ \theta_i^{(\alpha)}  \}_{0 \leq \alpha \leq q_i-1}$ satisfying
$\theta_i^{(\alpha)} \leq \theta_i^{(\alpha+1)}$ for any $\alpha$, and choose the eigen vectors 
which have norm 1 with suitable orientation under some identification of the fixed ambient complex vector space.

The tangent space of the Kuranishi space of the pointed Riemann surface 
$(\widehat{F}_{i,k}, \bP_{i,k})$ coincides with 
${\rm Ext^1}_{\cO_{\widehat{F}_{i,k}}}(\Omega_{\widehat{F}_{i,k}}^1(-\bP_{i,k}), \cO_{\widehat{F}_{i,k}})$ 
which is isomorphic to the dual vector space $V_{i,k}^*$.
We could construct the Kuranishi family over a neighborhood at the origin of $V_{i,k}^*$
\begin{align}
&\wpsi_{i,k}: \bY_{i,k} \longrightarrow \bU_{i,k} \subset V_{i,k}^* \cong \bC^{N_i}, \:\:
\wP_{i,k}:\bU_{i,k} \longrightarrow \bY_{i,k} \:\: ({\rm sections}), \notag \\
&(\wpsi_{i,k}^{-1}(0), \wP_{i,k}(0)) \cong (\widehat{F}_{i,k}, \bP_{i,k}), \: 0 \in \bU_{i,k}, 
\label{EqKurpair}
\end{align}
such that, by shrinking $\bU_{i,k}$ if necessary, 
the set of dual vectors
\begin{equation}
\label{EqcoorKP}
\{ z_{i,k}^{(\alpha)} \}_{0 \leq \alpha \leq q_i-1} \:\:\: {\rm where} \:\:
z_{i,k}^{(\alpha)}=(v_{i,k}^{(\alpha)})^*, 
\end{equation}
forms a system of coordinates on $\bU_{i,k}$.
Moreover, we may replace $\bU_{i,k}$ by a poly-disk with small radius $\epsilon$;
\begin{equation*}
\label{EqKurpairpoly}
\bU_{i,k}= \left\{ \{ z_{i,k}^{(\alpha)} \}_{0 \leq \alpha \leq q_i-1} \:\:|\:\:\:| z_{i,k}^{(\alpha)}| 
< \epsilon \:\: {\rm for}\: {\rm any}\: \alpha \right\}.
\end{equation*}
Then we define an automorphism 
$\mu_{\bU_{i,k}}^{m(\wF_{i})}: \bU_{i,k} \rightarrow \bU_{i,k}$ by
\begin{equation}
\label{Eqextmap}
\mu_{\bU_{i,k}}^{m(\wF_i)}:  z_{i,k}^{(\alpha)} \longmapsto 
\be \left( \frac{N_i-\theta_i^{(\alpha)}}{N_i} \right) z_{i,k}^{(\alpha)}, \:\:\: {\rm for} \:\:
0 \leq \alpha \leq q_i-1.
\end{equation}
Then we consider the product space 
$\bU_i=\prod_{k=0}^{m(\wF_i)-1} \bU_{i,k}$, and define the  automorphism 
$\mu_{\bU_i}: \bU_i \rightarrow \bU_i$
which is an extension of  (\ref{Eq:Permu}) and (\ref{Eqextmap}) as follows.
By using the coordinates (\ref{EqcoorKP}), any point $Q \in \bU_i$ is  mapped as 
\begin{equation}
\label{Eq:BproM}
Q=\{ z_{i,k}^{(\alpha)}= a_{i,k}^{(\alpha)} \}
\longmapsto 
\mu_{\bU_i}(Q)=\left\{ z_{i,k+1}^{(\alpha)}=
\be \left( \frac{N_i-\theta_i^{(\alpha)}}{m(\wF_i)N_i} \right) a_{i,k}^{(\alpha)} \right\}
\end{equation}
for  $0 \leq k \leq m(\wF_i)-1, \:0 \leq \alpha \leq q_i-1$, where we set 
$z_{i,m(\wF_i)}^{(\alpha)}=z_{i,0}^{(\alpha)}$.
Now, by the product of the families and sections of (\ref{EqKurpair}), we obtain
\begin{equation}
\label{Eq:ProYU}
\psi_i=\prod_{k=0}^{m(\wF_i)-1} \wpsi_{i,k} : \:
 \bY_i=\prod_{k=0}^{m(\wF_i)-1} \bY_{i,k} 
\longrightarrow 
\bU_i, \:\:\:
\wP=\prod_{k=0}^{m(\wF_i)-1} \wP_{i,k}: \bU_i \longrightarrow \bY_i.
\end{equation}
Since $\bY_{i,k}$ could be constructed by the method of Schiffer variations (cf.\cite[Chap.XI, \S2]{ACG}), 
the action (\ref{Eqextmap}) is lifted to $\bY_{i,k}$ so that the action $\mu_{\bU_i}$ given by 
(\ref{Eq:ProYU}) is lifted to $\bY_i$.
Therefore we obtain the relative automorphism 
$\mu_{i}: (\bY_{i}, \bU_{i}) \longrightarrow (\bY_{i}, \bU_{i})$. 

On the other hand, 
the action $\mu_0$ on $T$ cyclically permutes 
$\tau_{j,0} \rightarrow \tau_{j,1} \cdots \rightarrow \tau_{j,m(P_j)-1} 
\rightarrow \tau_{j,0}$ such that $\mu_0^{m(P_j)}$ stabilizes each of $\tau_{j, \ell}$.
Let $e_{j,\ell}$ be the natural generator of $\tau_{j, \ell}$.
Then $e_{j,\ell}$ is  the eigen-vector for 
$\mu_0^{m(P_j)}$-action such that
\begin{equation}
\label{Eq:EigenNA}
 \mu_0^{m(P_j)}(e_{j,\ell})=\be(\widehat{\bs}(P_j))e_{j,\ell}
 \:\:\:\: {\rm where}\:\:\:\:
 \widehat{\bs}(P_j):=-\frac{\delta_j^{(1)}}{\lambda_j^{(1)}}
 -\frac{\delta_j^{(2)}}{\lambda_j^{(2)}}
\end{equation}
by (\ref{Eq0101No1})(cf.~\cite[Lem.5.21]{AM}).
Then the smoothing deformation (or the plumbing in \cite[\S2, \S3]{Kra}) 
with respect to the parameter $z_{j, \ell}=(e_{j,\ell})^*$ is defined as follows.

Let $U_{P_{j,\ell}}$ be a sufficiently small open neighborhood at $P_{j,\ell}$ on $\wF$, and 
${\bf \Delta}_{j. \ell}= \{ z_{j, \ell} \in \bC \:| \: |z_{j, \ell}| < \epsilon \}$ be a small disk.
Then we patch $(\wF \setminus U_{P_{j,\ell}}) \times {\bf \Delta}_{j, \ell}$ and 
a suitable open neighborhood $A$ at the origin of the affine deformation 
$\{ (x_{j,\ell}, y_{j,\ell},z_{j,\ell}) \in \bC^3 \: | \: x_{j,\ell}y_{j,\ell}=z_{j,\ell} \}$ 
in canonical way (cf. \cite[p.184]{ACG}) so that we obtain the desired deformation
\begin{equation}
\label{EqKurnode}
\psi_{j, \ell}': \bZ_{j, \ell}=\left( (\wF \setminus U_{P_{j,\ell}}) \times {\bf \Delta}_{j, \ell} \right) 
\bigcup A \longrightarrow {\bf \Delta}_{j. \ell}, \:\:\:
(\psi_{j, \ell}')^{-1}(0) \cong \wF, \:\: 0 \in {\bf \Delta}_{j, \ell}.
\end{equation}
Then the automorphism $\mu_{{\bf \Delta}_{j, \ell}}^{m(P_j)}: 
{\bf \Delta}_{j, \ell} \longrightarrow {\bf \Delta}_{j, \ell}$ 
defined by
\begin{equation}
\label{EqautoKurnode}
\mu_{{\bf \Delta}_{j, \ell}}^{m(P_j)}: z_{j, \ell} \longmapsto 
\be (-\widehat{\bs}(P_j)) z_{j, \ell}.
\end{equation}
is naturally lifted to $\bZ_{j, \ell}$ so that 
we obtain the relative automorphism 
$\mu_{\psi_{j, \ell}'}^{m(P_j)}: (\bZ_{j, \ell}, {\bf \Delta}_{j, \ell}) 
\longrightarrow  (\bZ_{j, \ell}, {\bf \Delta}_{j, \ell})$.
Therefore the relative automorphism of the 
product family
\begin{equation}
\label{Eq:ProDel}
\psi_j': \:\bZ_j=\prod_{\ell=0}^{m(P_j)-1} \bZ_{j,\ell} 
\longrightarrow 
{\bf \Delta}_{j}=
\prod_{\ell=0}^{m(P_j)-1} {\bf \Delta}_{j,\ell}
\end{equation}
is induced form the automorphism $\mu_{{\bf \Delta}_j}:{\bf \Delta}_{j} \rightarrow {\bf \Delta}_{j}$ 
defined as
\begin{equation}
\label{Eq:DelPA}
Q=\{ z_{j, \ell}= b_{j,\ell} \}
\longmapsto 
\mu_{{\bf \Delta}_j}(Q)=\left\{ z_{j,\ell+1}=
\be \left( -\frac{\widehat{\bs}(P_j))}{m(P_j)} \right) b_{j, \ell} \right\}
\end{equation}
for  any $Q \in{\bf \Delta}_{j}$ and  $0 \leq \ell \leq m(P_j)-1$, where we set 
$z_{j,m(P_j)}=z_{j,0}$.

Under the above notations, we have the following proposition which is a  modification of 
the discussion in \cite[Chap.XI, \S3]{ACG} and \cite[\S1]{HM}.

\begin{prop} 
\label{propexplicitKuranishi}  
Let $\wF$ be a stable curve of genus $g \geq 2$ and $\mu_0:\wF \rightarrow \wF$ be an automorphism.
Then we have the following:

{\rm (i)} The standard Kuranishi family $\psi:\bX \rightarrow \bB$, $\psi^{-1}(b_0) \cong \wF \:\:(b_0 \in \bB)$ 
is isomorphic to the 
product of the ones defined by (\ref{Eq:ProYU}) and  (\ref{Eq:ProDel}), i.e. 
\begin{equation}
\label{EqbaseKuranishi}
\psi=\prod_{i=1}^{\bar{r}} \wpsi_{i} 
\prod_{j=1}^{\bar{s}} \psi_{j}': \:
\bX=
\prod_{i=1}^{\bar{r}} \bY_{i} 
\prod_{j=1}^{\bar{s}}  \bZ_{j} 
\longrightarrow 
\bB=
\prod_{i=1}^{\bar{r}}  \bU_{i} 
\prod_{j=1}^{\bar{s}}{\bf \Delta}_{j}.
\end{equation}
Here $b_0 \in \bB$ is the product of the origins of the direct factors of $\bB$.

{\rm (ii)} The set of the following dual vectors forms a system of coordinates of $\bB$
\begin{equation}
\label{EqHMcoord}
\{ z_{i,k}^{(\alpha)}, z_{j,\ell} \}_{1 \leq i \leq \bar{r}, \:0 \leq k \leq m(\wF_i)-1,\: 
1 \leq \alpha \leq q_i, \:
1 \leq j \leq \bar{s},\: 0 \leq \ell \leq m(P_j)-1} 
\end{equation}
which we call the system of 
{\em Harris-Mumford coordinates} (\cite[\S5.6]{AM}) for $\mu_0$. 

{\rm (iii)} The relative automorphism $\mu_{\bX,\bB}:(\bX, \bB) \rightarrow (\bX, \bB)$ which is an extension 
of $\mu_0$ is naturally induced from  the automorphism 
$\mu_{\bB}=\prod_{i=1}^{\bar{r}} \mu_{\bU_i} \prod_{j=1}^{\bar{s}} \mu_{{\bf \Delta}_j} : 
\bB \rightarrow \bB$ defined by (\ref{Eq:BproM}) and  (\ref{Eq:DelPA}).
\end{prop}

{\it Proof} \quad The Kodaira-Spencer map of the family (\ref{EqbaseKuranishi}) 
is an isomorphism essentially by \cite[Chap.XI,Th.3.17]{ACG}.
Hence the claim (i) follows from \cite[Chap.XI, Cor.4.6]{ACG}.
The claims (ii) and (iii) are clear from our construction.
\qed


\subsection{Existence of degeneration with free parameters}
\label{SubsecED}

In this subsection, 
we construct degenerations of Riemann surfaces 
by combining the data of an automorphism of a stable curve 
with some ``free parameters".
This  result is 
essentially due to \cite[Th.7.3]{AM}. 
But here,  based on Proposition \ref{propexplicitKuranishi}, 
we supply a little more discussions than those given in \cite[\S7.1]{AM}. 

As in the previous subsection, Let 
$\mu_0: \wF \rightarrow \wF$ be an automorphism of order $N$ of 
 a stable curve $\wF$ of genus $g \geq 2$, and we set
$G=\langle \mu_0 \rangle \cong \bZ/N\bZ$.
We prepare and review the following two definitions.

\begin{definition}
\label{DefMIS}
For a node $P_j$ on a stable curve $\wF$ with an automorphism $\mu_0$, we define 
{\em the minimal integral screw number} $\bK_{{\rm min}}(P_j)$  as follows.

\noindent {\rm (i)} In the case where  $P_j$ is non-amphiderome node, then
\begin{equation*}
\bK_{{\rm min}}(P_j)=
\left\{ 
\begin{array}{ll}
   -1,&
           \:  {\rm if} \:\:1 < \delta_j^{(1)}/\lambda_j^{(1)} +\delta_j^{(2)}/\lambda_j^{(2)} < 2,\\
   \:\:0,& 
           \:  {\rm if} \:\: 0 < \delta_j^{(1)}/\lambda_j^{(1)} +\delta_j^{(2)}/\lambda_j^{(2)} \leq 1,\\
   \:\:1, & 
           \:  {\rm if} \:\: \delta_j^{(1)}/\lambda_j^{(1)}=\delta_j^{(2)}/\lambda_j^{(2)}=0.
\end{array}
\right.      
\end{equation*}

\noindent {\rm (ii)} In the case where  $P_j$ is amphiderome node, then 
$\bK_{{\rm min}}(P_j)=0$.
\end{definition}

\begin{definition} (\cite[Def.~6.8, Lem.~6.10, Def.~6.11]{AM})
\label{Defppfct}
A holomorphic function $\varphi(u)$ of a complex variable $u$ 
is called a {\em pseudo-periodic function} if 
one of the following two equivalent conditions is satisfied;

\noindent
 {\rm (i)}
There exist $\bmm, L \in \bN$ such that 
the Taylor expansion at the origin is given by 
\begin{equation}
\label{Eqppfct}
\varphi(u)=\sum_{i=0}^{\infty} c_{\bmm+iL} u^{\bmm+iL}
\:\:\:\:\: (c_{\bmm+iL} \in \bC, \:\: c_{\bmm} \not= 0), 
\end{equation}

\noindent
 {\rm (ii)} $\varphi(u)$ admits an action 
$\bC \rightarrow \bC$ given by $u \mapsto \be(1/L)u$ 
with the charactor $\be(\bmm/L)$ such that 
the derivations of $\varphi(u)$ at the origin satisfy the following;
\begin{equation}
\label{equation0603no4}
\varphi \Big(\be \big( \frac{1}{L} \big) u \Big)= \be \big(  \frac{\bmm}{L} \big) \varphi(u), \:\:\:
\varphi^{(\bmm)}(0) \not= 0, \: \varphi^{(j)}(0) = 0 \:\: 
{\rm for} \:\: \forall j < \bmm.
\end{equation}

\noindent We call ${\bf m}(\varphi(u))=\bmm$ {\em the multiplicity}, 
such  minimal $L(\varphi(u))=L$ (i.e. $c_{\gamma+i_{0}L} \not=0, 
c_{\bmm+(i_{0}+1)L}$ $\not=0$, $\exists i_0 \in \bN$) 
{\em the period}, and 
the rasio 
$\bs(\varphi(u))=\bmm/L$ 
{\em the analytic screw number} of 
$\varphi(u)$ respectively.
\end{definition}

The following theorem is the ``converse" result for \cite[Th.6.12]{AM}, and essentially 
contained in \cite[Th.7.2]{AM}.
But here we re-formulate it 
in order to clarify the ``free parameters" contained in 
the lifted moduli map which is not contained in 
the data of automorphism of the stale curve.
 
\begin{theorem}
\label{ThExistence}
Let $\mu_0: \wF \rightarrow \wF$ be an automorphism of a stable curve of genus $g \geq 2$, and 
consider the representation of $\mu_0$ to the vector spaces $V$ and $T$ in (\ref{dualfundamentalseq}).
Let $\{ \bK_{i,\alpha}, \bK_j \}$ be the set of any integers for 
$1 \leq i \leq \bar{r}, \:1 \leq \alpha \leq q_i, \:1 \leq j \leq \bar{s}$ which satisfy 
\begin{equation}
\label{Eq:LK}
\bK_{i,\alpha} \geq 0, \:\:\:\: \bK_j \geq \bK_{{\rm min}}(P_j).
\end{equation}
Let $\wDelta=\{ u \in \bC \:|\: |u| < \epsilon' \}$ be a small disk.
Let $\varphi_i^{(\alpha)}(u)$ and  $\varphi_j(u)$ be  pseudo-periodic functions 
whose periods and analytic screw number satisfy 
\begin{equation}
\label{Eq:LsHM}
L(\varphi_i^{(\alpha)}(u))=\frac{N}{m(\wF_i)},\:\:
\bs(\varphi_i^{(\alpha)}(u))= \frac{N_i-\theta_i^{(\alpha)}}{N_i} 
+\bK_{i,\alpha} , \:\:
L(\varphi_j(u))=\frac{N}{m(P_j)}, \:\:\:
\end{equation}
\vspace{-0.2cm}
\begin{equation}
\label{Eq:permulti}
\bs(\varphi_j(u))=\begin{cases}
                    \frac{\delta_j^{(1)}}{\lambda_j^{(1)}}+
                     \frac{\delta_j^{(2)}}{\lambda_j^{(2)}} +\bK_j  
                     & \text{ if $P_j$ is non-amphidrome,} \:\:\:\:\:\:\:\:\:\:\:\:\:\:\:\:\:\:\:\:\:\\
                      2 \left( \frac{\delta_j}{\lambda_j}+\bK_j \right)  
                     & \text{ if $P_j$ is amphidrome.}\:\:\:\:\:\:\:\:\:\:\:\:\:\:\:\:\:\:\:\:\:
                     \end{cases}
\end{equation}
By using the Harris-Mumford coordinates 
$\{ z_{i,k}^{(\alpha)}, z_{j,\ell} \}$ for $\mu_0$ in (\ref{EqHMcoord}) 
of the Kuranishi space $\bB$ in (\ref{EqbaseKuranishi}), 
we define the holomorphic map $\wJ:\wDelta \longrightarrow \bB$ by
\begin{equation*}
\wJ: z_{i,k}^{(\alpha)}=\varphi_i^{(\alpha)}(u), \:\:\:
z_{j,\ell}=\varphi_j(u) \:\:\:\:\:\:\:(\forall i,k,\alpha, j, \ell).
\end{equation*}

\noindent 
Then there exists a relatively minimal degeneration $f: S \rightarrow \Delta$ of genus $g$ 
such that 

{\rm (i)} 
the  lifted moduli map of $f$ coincides with $\wJ$,

{\rm (ii)} 
the monodormy data {\rm (a)} and ${\rm (c)}$ (see \S \ref{MonodModuliDeg}) of $f$ 
has a natural bijective correspondence to the numerical data (\ref{EqED5}) of 
$\mu_0$.  The data {\rm (b)}, i.e. the Nielsen's screw number 
$\bs(\cC_j)$ at the cut curve $\cC_j$,  coincides with the minus of analytic screw 
number $-\bs(\varphi_j(u))$.
\end{theorem}

{\it Proof} \quad 
The generator of $G=\bZ/N\bZ$ canonically acts on $\wDelta$ 
by $u \mapsto \be(1/N)u$.
Since the action $\mu_{\bX, \bB}:(\bX, \bB) \rightarrow (\bX, \bB)$ is induced 
from (\ref{Eq:ProYU}) and  (\ref{Eq:ProDel}), 
it follows from (\ref{equation0603no4}) and (\ref{Eq:permulti}) that 
the restricted family over the image $\wJ(\wDelta)$ of the Kuranishi family 
\begin{equation*}
\label{Eq:restfam}
\psi'=\psi |_{\psi^{-1}(\wJ(\wDelta))}: \bX \supset \psi^{-1}(\wJ(\wDelta)) 
\longrightarrow \wJ(\wDelta) \subset \bB,
\end{equation*}
admit relative $G$-action.
In fact, we have
$$
\varphi_i^{(\alpha)} \left( \be \big( \frac{m(\wF_i)}{N} \big) u \right)=\varphi_i^{(\alpha)}(u), \:\:\:
\varphi_j \left( \be \big( \frac{m(P_j)}{N} \big) u \right)=\varphi_j(u)
$$
by (\ref{equation0603no4}) and (\ref{Eq:permulti}).
This is compatible with the representaion of the action of 
${\rm Stab}_{\mu_0}(\wF_i)=\langle \mu_0^{m(\wF_i)} \rangle$ and 
${\rm Stab}_{\mu_0}(P_j)=\langle \mu_0^{m(P_j)} \rangle$ 
to $\bB$ in ${\rm Ext^1}_{\cO_{\wF}}(\Omega_{\wF}^1, \cO_{\wF})$ via the map  $\mu_{\bX, \bB}$ 
with respect to the Harris-Mumford coordinates.

Let
$
\wf: \wS \longrightarrow \wDelta
$
be the holomorphic map obtained by the composition of the normalization and 
the second projection of the fiber product 
$\psi^{-1}(\wJ(\wDelta))  \times_{\wJ(\wDelta)} \wDelta \longrightarrow \wDelta$.
Then $\wf$ admits $G$-action and 
$\wf^{-1}(0)$ is isomorphic to $\wF$, and  $\wf^{-1}(u)$ ($u \not= 0$) is a smooth fiber.

In fact, since $\gamma(\varphi_j(u)) \geq 1$ for any $j$, 
the node $P_j$ on $\wF \:(=\psi'^{-1}(b_0)=\psi'^{-1}(\wJ(0)))$ 
is opened to annulus via smoothing by the deformation $\psi'$ so that 
$\psi'^{-1}(\wJ(u)))$ is a smooth fiber, which is isomorphic to $\wf^{-1}(u)$.

By identifying $\wF$ with $\wf^{-1}(0)$, the germ $(\wS, P_j)$ at the node $P_j$ of $\wF$ has 
singularity of type $xy=u^{\gamma(\varphi_j(u))}$.
Let $f^{\sharp}: S^{\sharp}=\wS/G \longrightarrow \Delta=\wDelta/G$ be the quotient family.
Then $S^{\sharp}$ has cyclic  or dihedral quotient singularities.
Let $S' \rightarrow S^{\sharp}$ be the minimal good resolution of singularities on 
$S^{\sharp}$, and $f':S' \rightarrow \Delta$ be the natural holomorphis map.
Let $S' \rightarrow S$ be the succession of $(-1)$-contractions 
so that the indeced fibration $f:S \rightarrow \Delta$ is relatively minimal.

The above process is clarified  by \cite[Chap.XI]{Tak} and \cite[\S2]{A2010}, and is 
nothing but the one which we explained in \S3.1 as Diagram I 
(although we start from different position in this subsection).
Therefore the assertion (i) is clear from the construction.
The assertion (ii) is also clear by means of \cite[Th.3.1.1]{A2010}.
\qed

\bigskip

Theorem \ref{ThExistence} says that the invariants 
$\bK_{i, \alpha}, \:\bK_j$ in (\ref{Eq:LK}) are not come from (\ref{EqED5}), i.e. 
are not the invariants of an automorphism 
of a stable curve, while $\bK_j$ is a topological invariant 
of a degeneration $f$ in the sense that it expresses an integral part of Dehn twists of the 
monodromy map.
In contrast to $\bK_j$, the invariant $\bK_{i, \alpha}$ is not a monodromy invariant  
and purely appeared in nature of the orbifold moduli map.

Another important nature of the orbifold moduli map is that 
the analytic screw numbers $\bs(\varphi_i^{(\alpha)}(u))$ and $\bs(\varphi_j(u))$ given in 
\cite[Th.6.12]{AM} and Theorem \ref{ThExistence} are ``locally" determined 
depending on the orbit of the component $\wF_i$ and the node $P_j$ respectively.
This contracts to the period $L(\varphi_i^{(\alpha)}(u))$ and $L(\varphi_j(u))$ 
which are determined by whole nature of $\mu_0$ on $\wF$.
This point is crucial for the discussion in the 
following subsection.

\subsection{ Local power of degeneration}
\label{Subsec:LP}

In this subsection, 
we define the notion  of {\it a local $n$-th power of degeneration}, and 
prove some simple behavior of analytic screw numbers under this operation.

We start from an automorphism $\mu_0:\wF \rightarrow \wF$ of a stable curve of genus $g \geq 2$.
Let $\wD$ be a $\mu_0$-invariant sub-curve of $\wF$.
Under the notation (\ref{Eqorddecomp}), we may assume that there exists $1 \leq \bar{r}' \leq \bar{r}$  
such that 
$\wD=\sum_{i=1}^{\bar{r}'} {\rm orb}_{\mu_0}(\wF_i)$. 
For a natural number  $n$, another automorphism $\mu_0':\wF \rightarrow \wF$ 
is said to be 
{\it equivalent to $\mu_0^n$ modulo outside} $\wD$, i.e.
\begin{equation}
\label{Eq:ModAu}
\mu_0' \equiv \mu_0^n \:\:\:\: ({\rm mod} \:\: \wF \setminus \wD)
\end{equation}
iff the restriction to $\wD$ for $\mu_0'$ coincides with that of $\mu_0^n$, i.e. 
$\mu_0' |_{\wD}=\mu_0^n |_{\wD}$.
In the case where $\wD \not= \wF$, if we want to extend the restriction map 
$\mu_0^n |_{\wD}$ to an automorphism of the whole curve $\wF$, then we have finitely many choice.
For instance, by fixing $\mu_0^n |_{\wD}$ and also the action to the dural graph of $\wF$, 
we could choose other total valencies which do not coincide with those of $\mu_0^n$ 
on some components in $\wF \setminus \wD$.
Many this type of  examples  will be appeared in \S5.

Now we compare with the Harris-Mumdord coordinates on the Kuranishi space $\bB$ 
of $\wF$ for the actions $\mu_0$ and $\mu_0'$ satisfying (\ref{Eq:ModAu}).
If ${\rm orb}_{\mu_0}(\wF_i)$ is contained the support of $\wD$, 
then the eigenvector $v_{i,k}^{(\alpha)}$ with eigenvalue $\be(\theta_i^{(\alpha)}/N_i)$ 
for the action $\mu_0^{m(\wF_i)}$ is also an eigenvector with eigenvalue $\be(n\theta_i^{(\alpha)}/N_i)$ 
for the action $(\mu_0')^{m(\wF_i)}=\mu_0^{nm(\wF_i)}$.
Then the dual vector $z_{i,k}^{(\alpha)}=(v_{i,k}^{(\alpha)})^*$ is a 
Harris-Mumford coordinate both for $\mu_0$ and $\mu_0'$.

Moreover, let $P_{j, \ell}$ be a node inside $\wD$, i.e. 
the irreducible components of $\wF$ which are both sides of $P_{j, \ell}$ are contained 
in the support of $\wD$.
Then the generator $e_{j, \ell}$ of the torsion sheaf $\tau_{P_{j,\ell}}$ is the 
eigenvector with eigenvalue $\be(-\delta^{(1)}/\lambda^{(1)}-\delta^{(2)}/\lambda^{(2)})$ 
for the action $\mu_0^{m(P_j)}$, which is also an eigenvector for the action 
$(\mu_0')^{m(\wF_i)}$ with eigenvalue $\be(-n\delta^{(1)}/\lambda^{(1)}-n\delta^{(2)}/\lambda^{(2)})$.
Then the dual vector $z_{j, \ell}=(e_{j, \ell})^*$ is a 
Harris-Mumdord coordinate both for $\mu_0$ and $\mu_0'$.

The above coordinates are common coordinates of the whole  system of Harris-Mumford coordinates 
of $\bB$ both for $\mu_0$ and $\mu_0'$, which we denoted by 
\begin{equation}
\label{Eq:ComHM}
\{ z_{i,k}^{(\alpha)}, \:z_{j, \ell} \}_{\wD}.
\end{equation}

Let $f': S' \rightarrow \Delta$ be a degeneration obtained by applying Theorem \ref{ThExistence} 
to such automorphism $\mu_0'$.
In other wards, $f'$ is a degeneration such that the automorphism $\mu_0'$ of the stable curve $\wF$ obtained 
obtained by the orbifold structure of $f'$ satisfies (\ref{Eq:ModAu}).
We call such $f'$ {\em a local $n$-th power degeneration of $f$ for $\wD$}, and is denoted by
\begin{equation}
\label{Eq:DefLP}
f' \in f^{[n, \wD]}, 
\end{equation}
where $f^{[n, \wD]}$ is the set of all degenerations which have this property.
Note that $f^{[n, \wD]}$ is a countable set, 
because we have finite choice for the extension of $\mu_0^n|_{\wD}$ to an automorphism of $\wF$ 
as already discussed, and have infinite choice of natural numbers of $K_{i, \alpha}, K_j$'s 
satisfying (\ref{Eq:LK}) to construct degenerations for each automorphism.

Moreover in each subsection of \S5, we also use 
more simplified notations case by case such as 
$f^{[n]}$, $f^{[n, *]}$, $f^{[n]}_{*}$ 
etc. instead of 
$f^{[n, \wD]}$  by 
clarifying the choice of dTV on $\wD$.

Now by the comparison of lifted moduli maps, we obtain the following.

\begin{prop}
\label{prop:ComLMM}
Let $f, f' \in f^{[n, \wD]}, \mu_0, \mu_0'$ be as above, and 
$\wJ_{f}, \wJ_{f'}: \wDelta \rightarrow \bB$ be the lifted moduli maps of $f$ and $f'$ respectively.
Let $\{ z_{i,k}^{(\alpha)}, \:z_{j, \ell} \}_{\wD}$ be the common Harris-Mumford coordinates in (\ref{Eq:ComHM}).
We express the projections to these coordinates of $\wJ_{f}$ and $\wJ_{f'}$ by the pseudo-periodic functions 
given in Theorem \ref{ThExistence} as 
$$
\wJ_{f}:z_{i,k}^{(\alpha)}=\varphi_{i,k}^{(\alpha)}(u), \:z_{j, \ell}=\varphi_{j, \ell}(u), \:\:\:\:\:
\wJ_{f'}:z_{i,k}^{(\alpha)}=(\varphi_{i,k}^{(\alpha)})'(u), \:z_{j, \ell}=\varphi'_{j, \ell}(u).
$$
Then the analytic screw numbers satisfy
$$
\bs\big( (\varphi_{i,k}^{(\alpha)})'(u) \big) \equiv n\bs\big( \varphi_{i,k}^{(\alpha)}(u) \big), \:\:\:\:
\bs\big( (\varphi_{j, \ell})'(u) \big) \equiv n\bs\big( \varphi_{j \ell}(u) \big) \:\:\:\:\:
({\rm mod} \: 1).
$$
\end{prop}

{\it Proof} \quad 
By the comparison of the eigenvalues of $v_{i,k}^{(\alpha)}$ and $e_{j, \ell}$ with respect 
to the actions $\mu_0$ and $\mu_0'$ discussed as above and Theorem \ref{ThExistence}, 
the assertion is clear.
\qed


\subsection{ Mixed-nonhyperelliptic and hyperelliptic degenerations}
\label{Subsec:MHD}
In this subsection, we compare with the properties of orbifold moduli maps of hyperelliptic 
degenerations and non-hyperelliptic degenerations whose moduli points are hyperelliptic stable curves.

Let $f:S \rightarrow \Delta, \:F=f^{-1}(0), \:0 \in \Delta$ be a 
degeneration of genus $g \geq 2$.
We say that $f$ is hyperelliptic (resp. non-hyperelliptic) if 
the general fiber $f^{-1}(t), \: t \not= 0$ is a hyperelliptic (resp. a non-hyperelliptic) curve.
If $f$ is hyperelliptic, then the moduli point $[\wF] \in \oM_g$ is automatically 
hyperelliptic stable curve.
Otherwise, we define the following.

\begin{definition}
\label{Def:MNHD}
For a non-hyperelliptic degeneration $f$ (of $g \geq 3$ automatically), 
we call $f$ {\em mixed} (resp. {\em non-mixed}) 
if the  moduli point $[\wF] \in \oM_g$ is a hyperelliptic (resp.non-hyperelliptic) 
stable curve.
\end{definition}

Our concern here is the comparison between mixed non-hyperelliptic and hyperelliptic degenerations 
from the following standpoint.
We start from a fixed hyperelliptic stable curve $\wF$ and an automorphism 
$\mu_0: \wF \rightarrow \wF$ with $G=\langle \mu_0 \rangle \cong \bZ/N\bZ$ as in \S3.3, and study 
the properties of $\wJ$ maps to the Kuranishi space $\wJ: \wDelta \rightarrow \bB$ 
which effect this type of structures of the resulting degenerations 
$f: S \rightarrow \Delta$ obtained by Theorem \ref{ThExistence}.

For this purpose, we introduce another system of coordinates on $\bB$, 
saying {\it the mixed Harris-Mumford coordinates} (see Def.~\ref{goodHMcoord}), 
which consist of the simultaneous eigenvectors for the actions $\mu_0$ and 
hyperelliptic involution $\iota_{\wF}:\wF \rightarrow \wF$.
By following the method in \cite[\S1]{HM}, we 
apply the  Raynolds operator, i.e. by taking ``the average of the actions of the whole 
elements of orbit".
Then we obtain these coordinates as explained below.

First, we note that 
$\mu_0$ commutes with $\iota_{\wF}$;
\begin{equation}
\label{Eq:CMap}
\iota_{\wF} \circ \mu_0=\mu_0 \circ \iota_{\wF}.
\end{equation}
In fact, let $\pi_{\iota_{\wF}}:\wF \rightarrow \Gamma=\wF/\langle  \iota_{\wF} \rangle$ 
be the canonical double covering , and consider the composition map 
$\pi_{\iota_{\wF}} \circ \mu:\wF \rightarrow \Gamma$.
We set $(\pi_{\iota_{\wF}} \circ \mu)^{-1}(Q)=\{ P_Q, P'_Q \}$ for $Q \in \Gamma$ 
($P'_Q$ may coincide with $P_Q$ for some $Q$).
If $(\pi_{\iota_{\wF}} \circ \mu)^{-1}(Q) \not= (\mu \circ \pi_{\iota_{\wF}})^{-1}(Q)$ for some $Q \in \Gamma$, 
then the  sheet change map $P_Q \mapsto P'_Q$ induces an automorphism of $\wF$ of order $2$ with isolated fixed points,  
which does not coincide with $\iota_{\wF}$.
This contradicts the uniqueness of the hyperelliptic involution 
(cf. \cite[Chap.X, Lem.3.5]{ACG}).
Therefore we obtain (\ref{Eq:CMap}).

Let $\bH$ be the locus consisting hyperelliptic stable curves in $\bB$, 
which could be considered  as an open neighborhood at the origin of the 
$\iota_{\wF}$-invariant subspace (cf.\cite[Chap.XI, p.210]{ACG}) 
\begin{equation}
\label{Eq:ISH}
\bH \subset {\rm Ext^1}_{\cO_{\wF}}(\Omega_{\wF}^1, \cO_{\wF})^{\iota_{\wF}} \cong \bC^{2g-1}.
\end{equation}
Then $\mu_0$ also acts on $\bH$ by (\ref{Eq:CMap}).
On the other hand, $\iota_{\wF}$ acts on the vector spaces $T$ and $V$ in (\ref{dualfundamentalseq}).
Let
$$
T=T^{\iota_{\wF}} \oplus T^{(-1)}, \:\:\:\: V=V^{\iota_{\wF}} \oplus V^{(-1)}
$$
be the decomposition of the $\iota_{\wF}$-invariant subspace and the $(-1)$-eigen space of $T$ and $V$.
From now on, we describe the linear basis of 
$T^{\iota_{\wF}}, \:T^{(-1)}, \:V^{\iota_{\wF}}$ and $V^{(-1)}$ 
consisting of eigenvectors with respect to $\mu_0$-action 
so that their eigenvalues are explicitly determined.

We discuss $T$ according to the classification of types of $P_j$ 
given in \S \ref{TypesTorsion}.
We first assume that $P_j$ is of type $\delta^{+}$ 
(i.e. type $\delta_k$ for $1 \leq k \leq [g/2]$), 
or of type $\eta_0$.
For each integer $\beta$ with $0 \leq \beta \leq m(P_j)-1$, 
we define $\Psi_{j,\beta}^{(+)} \in T$ by
\begin{equation}
\label{Eqsplinbasis}
\Psi_{j,\beta}^{(+)} = 
\begin{cases}
\frac{1}{m(P_j)} \sum_{\ell=0}^{m(P_j)-1} \be \left( -\frac{\ell \beta}{m(P_j)} \right) 
(e_{j,\ell})
&{\rm on}\: \bigoplus_{\ell=0}^{m(P_j)-1} \tau_{P_{j,\ell}}\\
0&{\rm on}\: \tau_Q \:\:(Q \not=P_{j,\ell}, \forall \ell).
\end{cases}
\end{equation}
where $e_{j}=e_{j,0}$. 
Then by (\ref{Eq:EigenNA}) and 
(\ref{Eq:DelPA}), we have 
\begin{align}
\mu_0(\Psi_{j,\beta}^{(+)}) &=
\frac{1}{m(P_j)} \sum_{\ell=0}^{m(P_j)-1} \be \left( -\frac{\ell \beta-\widehat{\bs}(P_j)}{m(P_j)} \right) 
e_{j,\ell+1} \notag \\
 &=\frac{1}{m(P_j)} \be \left( \frac{\widehat{\bs}(P_j)+\beta}{m(P_j)} \right) 
 \sum_{\ell=0}^{m(P_j)-1} \be \left( -\frac{(\ell+1) \beta}{m(P_j)} \right) e_{j, \ell+1} 
 =\be \left( \frac{\widehat{\bs}(P_j)+\beta}{m(P_j)} \right) \Psi_{j,\beta}^{(+)} \label{Eq:Gshift}
\end{align}
on $\bigoplus_{j=0}^{m(P_i)-1} \tau_{P_{i,j}}$.
Therefore $\Psi_{j,\beta}^{(+)}$ is an eigenvector on $T$ 
for $\mu_0$-action 
with eigenvalue $\be \left( (\widehat{\bs}(P_j)+\beta)/m(P_j) \right)$.
Moreover $\Psi_{j,\beta}^{(+)}$ is invariant for $\iota_{\wF}$-action 
by Lemma \ref{Lem0101No1}.
Note that $\{ \Psi_{j,\beta}^{(+)} \}_{0 \leq \beta \leq m(P_j)-1}$ is a linear base change 
of $\{ e_{j, \ell} \}_{0 \leq \ell \leq m(P_j)-1}$ of the vector subspace 
${\rm orb}_{\mu_0}(\tau_{P_j}) \subset T$ whose 
determinant is $\pm 1$ 
by a property of the Vandermonde determinant. 

We next assume that $P_j$ is of type $\eta^{+}$ 
(i.e. type $\eta_k$ ($1 \leq k \leq [(g-1)/2]$).
Furthermore we suppose that $P_{j'}=\iota_{\wF}(P_j)$ is not on the orbit 
${\rm orb}_{\mu_0}(P_j)$.
We assume $j' > j$ by the order (\ref{Eq:ConNod}).
By setting  $e_{j'}=\iota_{\wF}(e_j) \in \tau_{P_{j'}}$, 
we have $m(P_j)=m(P_{j'})$, $\widehat{\bs}(P_j)=\widehat{\bs}(P_{j'})$ and 
$\mu_0^{m(P_j)}(e_{j'})=\be (\widehat{\bs}(P_j))(e_{j'})$.
We also have $\iota_{\wF}(P_{j,\ell})=\mu_0^{\ell}(P_{j'})$ by (\ref{Eq:CMap}).
For $0 \leq \beta \leq m(P_i)-1$, 
we define $\Psi_{j,\beta}^{(+)}, \Psi_{j,\beta}^{(-)}\in T$  by
\begin{equation}
\label{Eqeigeneta0first}
\Psi_{j,\beta}^{(\pm)}=
\begin{cases}
\frac{1}{m(P_j)} \sum_{\ell=0}^{m(P_j)-1} \be \left( -\frac{\ell \beta}{m(P_j)} \right) 
\left( e_{j,\ell} \pm e_{j',\ell} \right)
&{\rm on}\: \bigoplus_{\ell=0}^{m(P_j)-1} 
\left( \tau_{P_{j,\ell}} \oplus \tau_{\iota_{\wF}(P_{j,\ell})} \right) \\
0&{\rm on}\: \tau_Q \:\:(Q \not=P_{j,\ell}, \iota_{\wF}(P_{j,\ell}),\forall \ell), 
\end{cases}
\end{equation}
where the sign $+$ (resp. $-$) in the right-hand side corresponds to 
$\Psi_{j,\beta}^{(+)}$ (resp.$\Psi_{j,\beta}^{(-)}$).

Suppose  that $\iota_{\wF}(P_j)$  is contained in ${\rm orb}_{\mu_0}(P_j)$.
Then $m(P_j)$ is automatically even so that 
$\mu_0^{\ell+(m(P_j)/2)}(e_j)$ coincides with $\iota_{\wF}(\mu_0^{\ell}(e_j))$. 
For $0 \leq \beta \leq (m(P_j)/2)-1$, 
we define 
 \begin{equation}
\label{Eqeigeneta0second}
\Psi_{j,\beta}^{(\pm)} = 
\begin{cases}
\frac{1}{m(P_j)} \left( \sum_{\ell=0}^{(m(P_j)/2)-1} \be \left( -\frac{\ell \beta }{m(P_j)} \right) 
e_{j,\ell}
\pm 
\sum_{\ell=m(P_j)/2}^{m(P_j)-1} \be \left( -\frac{\ell \beta}{m(P_j)} \right) 
e_{j,\ell} \right)
&{\rm on}\: \bigoplus_{\ell} \tau_{P_{j,\ell}}\\
0&{\rm otherwise}.
\end{cases}
\end{equation}
Then $\Psi_{j,\beta}^{(+)}$ and $\Psi_{j,\beta}^{(-)}$ 
are similarly eigenvectors on $T$ 
for $\mu_0$-action 
whose eigenvalues are   
$\be \left( \beta \widehat{\bs}(P_j)/m(P_j) \right)$.
Moreover $\Psi_{j,\beta}^{(+)}$ (resp. $\Psi_{j,\beta}^{(-)}$) 
is an eigenvector for $\iota_{\wF}$-action with 
eigenvalue $1$ (resp. $-1$) 
by Lemma \ref{Lem0101No1}.
We set 
\begin{align*}
&\bN \bO= 
\{ (j,\beta) \in \bZ^2\:| \: 1 \leq j \leq \bar{s}, \:P_j \:{\mbox  is \ of \ type}\: \delta^{+} \: 
{\mbox or} \:{\mbox type \ }\eta_0, \:
0 \leq \beta \leq m(P_j)-1 \},\\
&\bN \bA= 
\{ (j,\beta) \in \bZ^2 \:| \:  1 \leq j \leq \bar{s}, \:
P_j \:{\mbox  is \ of \ type}\: \eta^+, 
P_{j', \beta}=\iota_{\wF}(P_{j, \beta}) \not\in {\rm orb}_{\mu_0}(P_{j, \beta}), \:
j' > j, \\
&\:\:\:\:\:\:\:\:\:\:\:\:\:\:\:0 \leq \beta \leq m(P_j)-1 \},\\
&\bN \bB= 
\{ (j,\beta) \in \bZ^2 \:| \:  1 \leq j \leq \bar{s},  
P_i \:{\mbox  is \ of \ type}\: \eta^+, 
\iota_{\wF}(P_{j, \beta}) \in {\rm orb}_{\mu_0}(P_{j, \beta}), \\
&\:\:\:\:\:\:\:\:\:\:\:\:\:\:\:0 \leq \beta \leq \frac{m(P_j)}{2}-1 \}.\\
\end{align*}

\vspace{-0.7cm}

\begin{lemma}
\label{LemTbasis}
Let $T=T^{\iota_{\wF}} \oplus T^{(-)}$ be the decomposition of $T$ 
into eigenspaces for $\iota_{\wF}$-action of 
eigenvalues $1$ and $-1$. 
Then there exist $\bC$-linear basis of $T^{\iota_{\wF}}$ and $T^{(-)}$
consisting  of simultaneous eigenvectors 
for $\mu_0$-action and $\iota_{\wF}$-action as follows;
\begin{align*}
&T^{\iota_{\wF}} \cong \bigoplus_{(j, \beta) \in \bN \bO \coprod \bN \bA \coprod \bN \bB}
\bC \Psi_{j,\beta}^{(+)}, \:\:\:\:
\mu_0(\Psi_{j,\beta}^{(+)})
= \be \left( \frac{\widehat{\bs}(P_j)+\beta }{m(P_j)} \right) \Psi_{j,\beta}^{(+)}, \\
&T^{(-)} \cong \bigoplus_{(j, \beta) \in \bN \bA \coprod \bN \bB}
\bC \Psi_{j,\beta}^{(-)}, \:\:\:\:
\mu_0(\Psi_{j,\beta}^{(-)})
= \be \left( \frac{\widehat{\bs}(P_j)+\beta}{m(P_j)} \right) \Psi_{j,\beta}^{(-)}.
\end{align*}
\end{lemma}

{\it Proof} \quad By (\ref{Eqsplinbasis}), (\ref{Eqeigeneta0first}), (\ref{Eqeigeneta0second}) 
and the same discussion in (\ref{Eq:Gshift}), the assertion follows.
\qed

\bigskip
We similarly construct a linear basis of $V$ in (\ref{EqTandV}).
We first assume that $\iota_{\wF}$ preserves $\wF_i$; 
$\iota_{\wF}(\wF_i)=\wF_i$.
Then $\iota_{\wF}$ acts on $V_i$.
Let $V_i=V_i^{\iota_{\wF}} \oplus V_i^{(-)}$ be the decomposition 
to eigenspaces with eigenvalues $1$ and $-1$ for $\iota_{\wF}$-action. 
We set $q_i^{(+)}={\rm dim}\: V_i^{\iota_{\wF}}$ and 
$q_i^{(-)}={\rm dim}\: V_i^{(-)}$.
By (\ref{Eq:CMap}), 
$\mu_{0}^{m(\wF_i)}$ acts on $V_i^{\iota_{\wF}}$ 
and $V_i^{(-)}$ respectively. 
We reorder the eigenvectors $ \{ v_{i}^{(\alpha)} \}$ 
on $V_i$ for $\mu_{0}^{m(\wF_i)}$-action 
with the eigenvalue $\be(\theta_{i}^{(\alpha)}/N_i)$ so that 
$v_{i}^{(\alpha)}$ for $1 \leq \alpha \leq q_i^{(+)}$ 
belong to $V_i^{\iota_{\wF}}$  
and that for $ q_i^{(+)}+1 \leq \alpha \leq q_i^{(+)}+ q_i^{(-)}=q_i$ 
belong to 
$V_i^{(-)}$.
Note that the same properties hold for $\mu_{0}^{m(\wF_i)}$-action on 
$V_{i,k}$ ($0 \leq k \leq m(\wF_i)-1$).
For integers $\alpha, \gamma$ with 
$1 \leq \alpha \leq q_i$ and 
$0 \leq  \gamma \leq m(\wF_i)-1$,   
we define 
$\Phi_{i, \gamma}^{(\alpha)} \in V$ by
\begin{equation}
\label{EqsplinbasisVfirst}
 \Phi_{i, \gamma}^{(\alpha)}= 
\begin{cases}
\frac{1}{m(\wF_i)} \sum_{k=0}^{m(\wF_i)-1} \be 
\left( -\frac{k \gamma}{m(\wF_i)} \right) 
v_{i,k}^{(\alpha)}
&{\rm on}\: \bigoplus_{k=0}^{m(\wF_i)-1} V_{i,k}\\
0&{\rm on \; any \; other} \; V_{i',j'}
\end{cases}
\end{equation}
Furthermore we set $\Phi_{i, \alpha, \gamma}^{(+)}=\Phi_{i, \gamma}^{(\alpha)}$ 
in the case where $1 \leq \alpha \leq q_i^{(+)}$, 
and set 
$\Phi_{i, \alpha, \gamma}^{(-)}=\Phi_{i, \gamma}^{(\alpha)}$ 
in the case where $ q_i^{(+)}+1 \leq \alpha \leq q_i$.

Next, we assume that $\iota_{\wF}$ does not preserve $\wF_i$ 
such that $\wF_{i'}=\iota_{\wF}(\wF_i)$ does not belong to ${\rm orb}_{\mu_0}(\wF_i)$.
We set $v_{i'}^{(\alpha)}=\iota_{\wF}(v_{i}^{(\alpha)})$, 
which is an eigenvector of $V_{i'}$ for $\mu_0^{m(\wF_i)}$-action.
For $1 \leq  \alpha \leq q_i, 
0 \leq \gamma \leq m(\wF_i)-1$, 
we define 
$\Phi_{i, \alpha, \gamma}^{(+)}, \Phi_{i, \alpha, \gamma}^{(-)} \in V$ by
\begin{equation}
\label{EqsplinbasisVsecond}
\Phi_{i, \alpha, \gamma}^{(\pm)} = 
\begin{cases}
\frac{1}{m(\wF_i)} \sum_{k=0}^{m(\wF_i)-1} 
\be \left( -\frac{k \gamma}{m(\wF_i)} \right) 
\left( v_{i,k}^{(\alpha)} \pm v_{i',k}^{(\alpha)} \right)
&{\rm on}\: \bigoplus_{k=0}^{m(\wF_i)-1} (V_{i,k} \oplus V_{i',k})\\
0&{\rm otherwise.} 
\end{cases}
\end{equation}

We assume that $\iota_{\wF}$ does not preserve $\wF_i$ 
such that $\iota_{\wF}(\wF_i)$ belongs to ${\rm orb}_{\mu_0}(\wF_i)$.
Then $m(\wF_i)$ is automatically even such that 
$\iota_{\wF}(\wF_i)=\mu_0^{m(\wF_i)/2}$.
For $1 \leq  \alpha \leq q_i$ and 
$0 \leq \gamma \leq m(\wF_i)/2-1$,  
we define 
\begin{equation}
\label{EqsplinbasisVthird}
\Phi_{i, \alpha, \gamma}^{(\pm)} = 
\begin{cases}
\frac{1}{m(\wF_i)} \left( \sum_{k=0}^{m(\wF_i)/2-1} \be 
\left( -\frac{k \gamma}{m(\wF_i)} \right) 
v_{i,k}^{(\alpha)}
\pm
\sum_{k=m(\wF_i)/2}^{m(\wF_i)-1} \be 
\left( -\frac{k \gamma}{m(\wF_i)} \right) 
v_{i,k}^{(\alpha)} \right)
&{\rm on} \bigoplus_{k} V_{i,k}\\
0&{\rm otherwise.} 
\end{cases}
\end{equation}
By setting the following set of suffices, we have the next Lemma.
\begin{align*}
&\bI \bO^{(+)}= \{ (i,\alpha, \gamma) \in \bZ^3\:|\:1 \leq i \leq \bar{r}, \:
\iota_{\wF}(\wF_i)=\wF_i,\:
1 \leq  \alpha \leq q_i^{(+)}, \:
0 \leq \gamma \leq m(\wF_i)-1  \},\\
&\bI \bO^{(-)}=
\{ (i,\alpha, \gamma) \in \bZ^3\:|\:1 \leq i \leq \bar{r}, \:
\iota_{\wF}(\wF_i)=\wF_i,\:
 q_i^{(+)}+1 \leq  \alpha \leq q_i, \:
0 \leq \gamma \leq m(\wF_i)-1  \},
\\
&\bI \bA=
\{ (i,\alpha, \gamma) \in \bZ^3\:|\: 1 \leq i \leq \bar{r}, \:
\iota_{\wF}(\wF_i) \not\in {\rm orb}_{\mu_0}(\wF_i),\:\iota_{\wF}(\wF_i)=\wF_{i'},\: i'> i, \:
1 \leq \alpha \leq q_i, \\
&\:\:\:\:\:\:\:\:\:\:\:\:\:\:\:0 \leq  \gamma \leq m(\wF_i)-1 \},\\
&\bI \bB=
\{ (i,\alpha, \gamma) \in \bZ^3 \:|\:1 \leq i \leq \bar{r}, \:
\iota_{\wF}(\wF_i) \in {\rm orb}_{\mu_0}(\wF_i) \setminus \{ \wF_i \},\:
1 \leq \alpha \leq q_i, \\
&\:\:\:\:\:\:\:\:\:\:\:\:\:\:\:0 \leq  \gamma \leq m(\wF_i)/2-1 \}.
\end{align*}

\begin{lemma}
\label{LemeigenbasisV}
The direct factors $V^{\iota_{\wF}}$ and $V^{(-)}$ of the 
decomposition $V=V^{(\iota_{\wF})} \oplus V^{(-)}$  
have $\bC$-linear basis by simultaneous eigenvectors for $\mu_0$-action 
and $\iota_{\wF}$-action as follows;
\begin{align*}
&V^{\iota_{\wF}} \cong 
\bigoplus_{(i, \alpha, \gamma) 
\in \bI \bO^{(+)} \coprod \bI \bA \coprod \bI \bB}
\bC \Phi_{i, \alpha, \gamma}^{(+)}, \:\:\:
V^{(-)} \cong
\bigoplus_{(i, \alpha, \gamma) 
\in \bI \bO^{(-)} \coprod \bI \bA \coprod \bI \bB}
\bC \Phi_{i, \alpha, \gamma}^{(-)}, \\
&\mu_0(\Phi_{i, \alpha, \gamma}^{(\pm)})
= \be \left( \frac{1}{m(\wF_i)} \Big( \frac{\theta_{i}^{(\alpha)}}{N_i}+\gamma \Big) \right) 
\Phi_{i, \alpha, \gamma}^{(\pm)} \;\:\:
{\rm for}\;\: (i, \alpha, \gamma) \in \bI \bO^{(\pm)} \coprod \bI \bA \coprod  \bI \bB.
\end{align*}
\end{lemma}

{\it Proof} \quad By 
(\ref{EqsplinbasisVfirst}), (\ref{EqsplinbasisVsecond}), (\ref{EqsplinbasisVthird}) 
and the same discussion in (\ref{Eq:Gshift}),
the assertion follows.
\qed

\bigskip

Now we define  a variation of  Harris-Mumford 
coordinates (\cite[Def.~5.22]{AM}) of $\bB$.
Here for simplicity,  we denote the sets of suffices 
in Lemmata \ref{LemTbasis}, \ref{LemeigenbasisV}  by
$\bN^{(+)}=\bN \bO \coprod \bN \bA \coprod \bN \bB$, 
$\bN^{(-)}=\bN \bA \coprod \bN \bB, \:\:
\bI^{(+)}=\bI \bO^{(+)} \coprod \bI \bA \coprod  \bI \bB$ and 
$\bI^{(-)}=\bI \bO^{(-)} \coprod \bI \bA \coprod  \bI \bB$.

\begin{definition}
\label{goodHMcoord}
Let $\mu_0: \wF \rightarrow \wF$ be an automorphism of 
hyperelliptic stable curve $\wF$ of genus $g \geq 2$, 
and $\bB$ be the Kuranishi space of $\wF$ in (\ref{EqbaseKuranishi}).
We define {\em the mixed Harris-Mumford coordinates} of $\bB$ by 
\begin{equation}
\label{Eq:MixHM}
\{ z_{j, \beta}^{(+)}, \:z_{j', \beta'}^{(-)}, \:
z_{i, \alpha, \gamma}^{(+)}, \:z_{i', \alpha', \gamma'}^{(-)} \}_{(j, \beta) \in \bN^{(+)},\: 
(j', \beta') \in \bN^{(-)},\:
(i, \alpha, \gamma) \in \bI^{(+)}, \:
(i', \alpha', \gamma') \in \bI^{(-)}}
\end{equation}
where $z_{j, \beta}^{(+)}$ (resp.~$z_{j, \beta}^{(-)}$) 
is the dual vector of $\Psi_{j,\beta}^{(+)}$ (resp.~$\Psi_{j,\beta}^{(-)}$),  
and $z_{i, \alpha, \gamma}^{(+)}$ (resp.~$z_{i, \alpha, \gamma}^{(-)}$) 
is the dual vector of $\Phi_{i, \alpha, \gamma}^{(+)}$ 
(resp.~$\Phi_{i, \alpha, \gamma}^{(-)}$).
For brevity, we also express (\ref{Eq:MixHM}) by 
\begin{equation}
\label{Eq:MixHM2}
\{ z_{j, \beta}^{(\pm)},\:z_{i, \alpha, \gamma}^{(\pm)} 
\}_{(j, \beta) \in \bN^{(\pm)},\: (i, \alpha, \gamma) \in \bI^{(\pm)} }
\end{equation}
where the signs are taken consistently.
The coordinates (\ref{Eq:MixHM2}) are uniquely determined 
by $\mu_0$ in the sense that they are obtained by the linear base change 
whose coefficients are  given by the data of $\mu_0$
from the Harris-Mumford coordinates, which are also uniquely determined by $\mu_0$ 
under the canonical order as in Proposition \ref{propexplicitKuranishi} (ii).
\end{definition}

Now we express  the lifted moduli map of $f$ via mixed Harris-Mumford  coordinates explicitly. 
The following theorem 
is a variation of  \cite[Th.~6.12]{AM}.

\begin{theorem}
\label{Thliftmodulimap}
Let $f: S \rightarrow \Delta$ be a  hyperelliptic or a mixed non-hyperelliptic 
degeneration of genus $g \geq 2$, and 
$\wJ_{\wf}:\wDelta \rightarrow \bB$ 
be the lifted moduli map of $f$.
By using the mixed Harris-Mumford  coordinates (\ref{Eq:MixHM2}) of $\bB$, 
we express $\wJ_{\wf}$ by $(3g-3)$ holomorphic functions with respect to the variable $u$ on  $\wDelta$ as
\begin{equation}
\label{Eq:LMbyMHM}
z_{j, \beta}^{(\pm)}=\psi_{j, \beta}^{(\pm)}(u),\:\:\:
z_{i, \alpha, \gamma}^{(\pm)}= \varphi_{i, \alpha, \gamma}^{(\pm)}(u) \:\:\:\:{\rm for} \:\:
(j, \beta) \in \bN^{(\pm)}, \: (i, \alpha, \gamma) \in \bI^{(\pm)}
\end{equation}
where the signs are taken consistently.
Then we have the following.

{\rm (i)}
If $f$ is hyperelliptic, then 
$\psi_{j, \beta}^{(-}(u) \equiv 0$ (identically zero) for any $(j, \beta) \in \bN^{(-)}$, 
$\varphi_{i, \alpha, \gamma}^{(-)}(u) \equiv 0$ for any $(i, \alpha, \gamma) \in \bI^{(-)}$ 
and $\psi_{j, \beta}^{(+}(u) \not\equiv 0$ for any $(j, \beta) \in \bN^{(+)}$.
If $f$ is mixed non-hyperelliptic, then 
$\psi_{j, \beta}^{(\pm)}(u) \not\equiv 0$ for any $(j, \beta) \in \bN^{(\pm)}$.
In this case, at least one of $\psi_{j, \beta}^{(-)}(u)$ $((j,\beta) \in \bN^{(-)})$  and 
$\varphi_{i, \alpha, \gamma}^{(-)}(u)$  $((i, \alpha, \gamma) \in \bI^{(-)})$ 
is not identically zero. 

{\rm (ii)}
If $\psi_{j, \beta}^{(\pm}(u)$ or $\varphi_{i, \alpha, \gamma}^{(\pm)}(u)$ 
is not identically zero, then 
it is a pseudo-periodic function whose period 
and the analytic screw number is as follows;
\begin{align}
&L(\psi_{j,\beta}(u))=L(\varphi_{i,\alpha, \gamma}(u))
=N, \:\:\:\
\bs(\psi_{j,\beta}(u))
=-\frac{\widehat{\bs}(P_j)+\beta}{m(P_j)} +\bL_{j, \beta}, \label{Eq:LSbyMHM1} \\
&\bs(\varphi_{i,\alpha, \gamma}(u))=
-\frac{1}{m(\wF_i)} 
 \left( \frac{\wtheta_{i, \alpha}}{N_i} +\gamma \right) +\bL_{i,\alpha, \gamma} , \label{Eq:LSbyMHM2}
\end{align}
where $\bL_{j, \beta}$  and $\bL_{i,\alpha, \gamma}$ are some  integers which satisfy
\begin{equation}
\label{Eq:Kineq}
\bL_{j, \beta} > \frac{\widehat{\bs}(P_j)+\beta}{m(P_j)}, \:\:\:\:
\bL_{i,\alpha, \gamma} > 
\frac{1}{m(\wF_i)} 
 \left( \frac{\wtheta_{i, \alpha}}{N_i} + \beta \right).
\end{equation}
\end{theorem}

{\it Proof} \quad Claim (i) : 
Since the hyperelliptic locus $\bH$ in  $\bB$ 
is defined by $z_{j, \beta}^{(-)}=z_{i, \alpha, \gamma}^{(-)}=0$ 
for any $(j, \beta) \in \bN^{(-)}$, $(i, \alpha, \gamma) \in \bI^{(-)}$, 
and any node on $\wF$ has smoothing via the deformation $\wf$, 
the assertion is clear.

Claim (ii): The pseudo-periodicities of $\psi_{j,\beta}(u)$ and $\varphi_{i,\alpha, \gamma}(u)$ are 
clear from the nature of the mixed Harris-Mumford coordinates.
Since the generator $\mu_0$ of $G$ stabilize ${\rm orb}(P_j)$ and ${\rm orb}(\wF_i)$ as a 
set with its order $N$, the periods of $\psi_{j,\beta}(u)$ and $\varphi_{i,\alpha, \gamma}(u)$ 
should be $N$.
Their  analytic screw numbers come from the eigenvalues in Lemmata \ref{LemTbasis},  
\ref{LemeigenbasisV} and Definotion \ref{DefMIS} (ii), 
and the inequalities (\ref{Eq:Kineq}) come from the positivity of them.
\qed 

\bigskip
The description of $\wJ$-map in Theorem \ref{Thliftmodulimap} is  consistent 
of that  in \cite[Th.6.12]{AM}.
In fact, it follows from (\ref{Eq:LSbyMHM1}),  
(\ref{Eq:LSbyMHM2})  and \cite[(6.20), (6.21)]{AM} 
(i.e.~(\ref{Eq:LsHM}), (\ref{Eq:permulti}) in \S \ref{SubsecED}) that 
the action of the stabilizers for $P_j$ and $\wF_i$ effect these pseudo-periodic maps as 
\begin{align*}
&L(\psi_{j,\beta}(u^{m(P_j)}))=L(\varphi_{j}(u))=\frac{N}{m(P_j)}, \:\:
L(\psi_{i,\alpha, \gamma}(u^{m(\wF_i)}))=L(\varphi_{i}^{(\alpha)}(u))=\frac{N}{m(\wF_i)},\\
&\bs(\psi_{j,\beta}(u^{m(P_j)})) \equiv \bs(\varphi_{j}(u)) \equiv -\widehat{\bs}(P_j), \:\:
\bs(\psi_{i,\alpha, \gamma}(u^{m(\wF_i)})) \equiv \bs(\varphi_{i}^{(\alpha)}(u))
\equiv -\frac{\theta_i^{(\alpha)}}{N_i} \:\: ({\rm mod} \: 1).
\end{align*}

We also note that, from the comparison with the integral parts of 
the above analytic screw numbers, we have
\begin{equation}
\label{Eq:ComASN}
\bK_j=m(P_j)\bL_{j, \beta}-\beta, \:\:\:
\bK_{i, \alpha}=m(\wE_i)\bL_{i, \alpha, \gamma}-\gamma -1.
\end{equation}

It is needless to say that the description of $\wJ$-map in Theorem  \ref{Thliftmodulimap} 
is more precise than that in \cite[Th.6.12]{AM} in the case where 
$\wF$ is hyperelliptic.
The following theorem says the same fact given in Theorem \ref{ThExistence}
that the $G$-action on the image of $\wJ$-map could recover the original 
degeneration in different words.

\begin{theorem}
\label{Th:ExMixDeg}
Let $\mu_0:\wF \rightarrow \wF$ be an automorphism of a stable curve $\wF$ 
with the numerical data (\ref{EqED5}).
By using the mixed Harris-Mumford coordinates (\ref{Eq:MixHM}) 
of the standard Kuranishi 
space $\bB$ of $\wF$, we define a holomorphic map 
$\wJ: \wDelta=\{ u \in \bC \:| \:|u| \leq \epsilon' \} \longrightarrow \bB$ by 
\begin{equation*}
\wJ: z_{j, \beta}^{(\pm)}=\psi_{j, \beta}^{(\pm)}(u),\:\:\:
z_{i, \alpha, \gamma}^{(\pm)}= \varphi_{i, \alpha, \gamma}^{(\pm)}(u) \:\:\:\:{\rm for} \:\:
(j, \beta) \in \bN^{(\pm)}, \: (i, \alpha, \gamma) \in \bI^{(\pm)}
\end{equation*}
where $\psi_{j, \beta}^{(\pm)}(u)$, $z_{i, \alpha, \gamma}^{(\pm)}$ 
are pseudo-periodic functions with the same properties as  (\ref{Eq:LSbyMHM1}) and (\ref{Eq:LSbyMHM2})
or identically zero functions, and 
$\{ \bL_{j}, \bL_{i, \alpha} \}$ are any integers satisfying (\ref{Eq:Kineq}).

Then there exist a hyperelliptic or a mixed non-hyperelliptic degeneration 
$f: S \rightarrow \Delta$ whose lifted moduli map $\wJ_{\wf}$ coincides with $\wJ$.
The choice that $f$ is either hyperelliptic or mixed non-hyperelliptic is the same as in 
Theorem \ref{Thliftmodulimap}.
\end{theorem}

{\it Proof} \quad 
The assertion follows from Theorem \ref{ThExistence}
via the linear base change between the usual and the mixed Harris-Mumford coordinates of $\bB$.
\qed


\section{Hyperelliptic degree and analytic screw number}
\label{SecHyp}

Let $f: S \rightarrow \Delta$ be a  non-hyperelliptic degeneration of genus $3$.
The aim in this section is to 
define the notion of hyperelliptic degree for $f$ and 
express it by a certain analytic screw number.
Moreover we describe the  behavior of this invariant under the operation of a local power 
defined in \S 3.4.
The notations are the same as the previous sections.

Let $J_{\wf}: \wDelta \rightarrow \bB$ be the lifted moduli map.
The hyperelliptic locus $\bH$ 
on the Kuranishi space $\bB$ is a smooth divisor, and define 
a line bundle $[\bH]$ on $\bB$.

\begin{definition}
\label{Defhypmult}
We define {\em the hyperelliptic degree} of $f$ by 
\begin{equation}
\label{Eqhypmult}
 {\it d_H}(f)=\frac{1}{N} \cdot  
{\rm deg}_{[0]}J_{\wf}^*([\bH]).
\end{equation}
\end{definition}

 In other words, 
${\it d_H}(f)$ is defined as the local intersection multiplicity 
$I_{J_{\wf}(0)}(\bH, J_{\wf}(\wDelta))$ 
at the moduli point $J_{\wf}(0)$ divided by the pseudo-period $N$ of 
the monodromy.
By definition, if $f$ is non-mixed  (resp. mixed), then 
${\it d_H}(f)=0$ (resp. ${\it d_H}(f) > 0$) (see Def.~\ref{Def:MNHD}).

\begin{remark}
\label{Remhypmult}
From the viewpoint of Tan \cite{Tan2010},  ${\it d_H}(f)$ is given as follows.
Let $\wf':\wS' \rightarrow \wDelta'$ be the usual stable reduction of $f$ (cf. \cite[Chap.X, \S4]{ACG}) 
which is 
birationally equivalent to the fiber product of $S$ and $\wDelta'$ over $\Delta$, 
where $\wDelta' \rightarrow \Delta$ is the covering map of disks given by 
$t \mapsto t^{n}$.
Let $[\overline{H}_3] \in {\rm Pic}_{\bQ}(\overline{M}_3)$ the class of 
hyperelliptic divisor in the rational Picard group of $\overline{M}_3$ 
Let $J_{\wf'}: \wDelta' \longrightarrow \overline{M}_3$ be the moduli map. Then 
\begin{equation}
\label{Tanhypmult}
{\it d_H}(f)=\frac{1}{n} \cdot {\rm deg}_{[0]} \big( J_{\wf'}^*([\overline{H}_3]) \big).
\end{equation}
In fact, $ {\rm deg}_{[0]} \big( J_{\wf'}^*([\overline{H}_3]) \big)$ 
really means ${\rm deg}_{[0]}J_{\wf}^*([\bH])$ (cf. (cf.\cite[\S 3D, p.143]{HM}).
Moreover, since $\wf'$ is stable, the restriction of topological monodromy $\mu_{\wf'}$  
to the body $\cB$ (see \S3.1) satisfies 
$(\mu_{\wf'})^n |_{{\cal B}} \simeq {\rm id}_{{\cal B}}$  
where $n=k_0N$ for some $k_0 \in \bN$.
Since ${\rm deg}_{[0]} \big( J_{\wf'}^*([\overline{H}_3]) \big)=
 k_0 \cdot {\rm deg}_{[0]} \big( J_{\wf}^*([\overline{H}_3]) \big)$, we obtain  (\ref{Tanhypmult}).
\end{remark}

From now on, we assume that $f$ is a mixed degeneration.
Let $(z_1, \cdots, z_6)$ be the mixed Harris-Mumford  coordinates of 
$\bB$ with respect to $\mu$-action to $\wf$ 
such that $\bH$ is defined by $z_6=0$  
and  $(z_1, \cdots, z_5)$ are local coordinates of $\bH$.

\begin{definition}
\label{DefHVC}
We call $z_6$ in ${\rm Ext^1}_{\cO_{\wF}}(\Omega_{\wF}^1, \cO_{\wF}))$ 
the $\bH$-vertical vector, the dual $z_6^*$ of $z_6$ in ${\rm H}^0(\wF, \Omega_{\wF}^1 \otimes \omega_{\wF})$ 
the dual $\bH$-vertical vector.
\end{definition}

Let $z_i=\varphi_i(u)$ ($u \in \wDelta , \: 1 \leq i \leq 6$) be the expression of 
the local lifted moduli map $\wJ_{\wf}: \wDelta \rightarrow \bB$.
Since $f$ is non-hyperelliptic, $\varphi_6(u)$ is not identically zero and 
is a pseudo-periodic function of $u$ 
by Th.~\ref{Thliftmodulimap}. Then we have the following.

\begin{prop}
\label{propHDAS}
The hyperelliptic degree of a mixed degeneration $f$ of genus 3 coincides with 
the analytic screw number of the pseudo-periodic function $\varphi_6(u)$; 
\begin{equation}
\label{upfracdegno1}
{\it d_H}(f)=\bs(\varphi_6(u)).
\end{equation}
\end{prop}

{\it Proof} \quad 
Since $z_6=0$ is the defining equation of $\bH$, 
the multiplicity $\gamma(\varphi_6(u))$ coincides with 
${\rm deg}_{[0]}J_{\wf}^*([\bH])$.
Moreover the period $L(\varphi_6(u))$ coincides with $N$ by Theorem \ref{Thliftmodulimap}.
Hence the assertion is obvious.
\qed

\bigskip
For convenience, by adding the usual symbol of the fractional part 
$\{ x \}=x-[x] \in [0,1)$ for $x \in \bQ$, 
we define another symbol $\{ x \rangle \in (0, 1]$ as follows.

\begin{definition}
\label{Defquasifrac}
For $x \in \bQ$, we define 
{\em the leading part} $\{ x \rangle \in (0, 1]$ of $x$ by 
\begin{equation*}
\{ x \rangle=
\begin{cases}
\{ x \}&{\rm if}\: x \notin \bZ\\
1&{\rm if}\: x \in \bZ.
\end{cases}
\end{equation*}
\end{definition}

By using the above definition, we define a following decomposition of 
${\it d_H}(f)$.

\begin{definition}
\label{Defquasifrachd}
For the hyperelliptic degree ${\it d_H}(f)$ of 
a mixed non-hyperelliptic degeneration $f$, we set 
$\whd_{{\it H}}(f)=\{ {\it d_H}(f) \rangle$ and 
decompose ${\it d_H}(f)$ as follows.
$$
{\it d_H}(f)=\whd_{{\it H}}(f)+\bL({\it d_H}(f)), \:\:\: 
\whd_{{\it H}}(f) \in (0,1], \:\:\bL({\it d_H}(f)) \in \bZ_{\geq 0}.
$$ 
We call $\whd_{{\it H}}(f)$ and $\bL({\it d_H}(f))$ 
{\em the leading part} and  {\em the lower-integral part} 
of ${\it d_H}(f)$ respectively (or call $\whd_{{\it H}}(f)$ 
{\em leading hyperelliptic degree} etc.).
\end{definition}

As a consequence of Proposition \ref{propHDAS}, we have the following.

\begin{coro}
\label{Corupfrac}
The leading hyperelliptic degree $\whd_{{\it H}}(f)$ 
of a mixed non-hyperelliptic degeneration 
$f:S \rightarrow \Delta$ is determined 
by the topological monodromy $\mu_f$ of $f$.
More precisely, $\whd_{{\it H}}(f)$  is determined by the 
monodromy data (a) and (c) (in \S \ref{MonodModuliDeg}) of $\mu_f$.
\end{coro}

{\it Proof} \quad By the construction of Diagram I in \S \ref{MonodModuliDeg}, 
the set of data (a) and (c) of $\mu_f$ is equivalent 
to the data of automorphism  
$\varphi_0=\varphi|_{\varphi^{-1}(0)}: \wF \rightarrow \wF$ 
of the stable curve $\wF$ of the moduli point.
Since $g=3$, the representation of the automorphism $\varphi_0$ 
to ${\rm Ext^1}_{\cO_{\wF}}(\Omega_{\wF}^1, \cO_{\wF}) \simeq
{\rm H}^0(\wF, \Omega_{\wF}^1 \otimes \omega_{\wF})^*$ 
is fully faithful (cf. \cite[Chap.~XI]{ACG} etc.).

On the other hand, the analytic screw number $\bs(\varphi_{6}(f))$ modulo $N$ 
in Proposition \ref{propHDAS} is determined by the eigenvalues  of this linear 
representation by Theorem \ref{Thliftmodulimap}.
Hence we obtain the assertion.
\qed

\bigskip

By the definition of mixed Harris-Mumford coordinates, 
the $\bH$-vertical vector in Def.~\ref{DefHVC}  corresponds to some $\mu_0$-orbit of a 
component or a node  of $\wF$.
Let $\wD_{\bH}$ be the sub-curve of $\wF$ corresponds to this orbit by the argument of \S3.4, 
and $f^{[n, \wD_{\bH}]}$ be the set of $n$-th local power degenerations of $f$.

\begin{prop}
\label{relpowerupperfrac}
Let $f:S \rightarrow \Delta$ be a mixed non-hyperelliptic degeneration 
of genus $3$, and $f^{[n]}: S^{[n]} \rightarrow \Delta$ be 
a degeneration which belongs to $f^{[n, \wD_{\bH}]}$.
Then we have
$$
\whd_{{\it H}}(f^{[n]})= \{ n \whd_{{\it H}}(f) \rangle.
$$
\end{prop}

{\it Proof} \quad 
The assertion follows from Propositions \ref{prop:ComLMM} and \ref{propHDAS}.
\qed


\section{Determination of leading 
hyperelliptic degrees}
\label{DHM}

In this section, we assume that 
$f: S \rightarrow \Delta$ is a mixed non-hyperelliptic 
degeneration of genus $3$.
The aim here is to determine explicitly the 
leading part  of hyperelliptic degree $\whd_{{\it H}}(f)$.
This part is essential for the classification of these fiber germs via 
$d_{{\it H}}(f)$.
Our strategy consists of the following three steps:

\medskip

({\it Step 1}) \quad 
We first assign the type of hyperelliptic stable curve 
$\wF$ which is the moduli point of the series $\overline{A}, \overline{B},\overline{E},\overline{L}$ 
of \S \ref{SHCgenus3}.
In the case where series $\overline{A}$, we discuss for each type of  $A_3$, 
$A_2$, $A_1$ and $A_0$.

({\it Step 2}) \quad From Ishizaka's list \cite[Th.~1.8]{AM}, 
we choose numerical data (a) and  (c) in \S \ref{MonodModuliDeg} 
of topological monodromy of a hyperelliptic degeneration 
whose moduli point has the same type as the assigned one in Step I.
We may identify 
these data as those for a mixed non-hyperelliptic degeneration $f$, 
which also identified with the numerical data 
of an analytic automorphism 
$\mu_0:\wF \rightarrow \wF$ (see \S \ref{MonodModuliDeg}).

({\it Step 3}) \quad
We describe the extended action $\mu:B \rightarrow B$ of $\mu_0$ 
to the Kuranishi space $B$ of $\wF$ by using the precise Harris-Mumford coordinates,  
and find the $\bH$- vertical vector for each type and 
applying  Proposition \ref{propHDAS} and Theorem \ref{Thliftmodulimap}.
Here we may discuss only for ``generators'' in the classes of 
local power degenerations 
by Proposition \ref{relpowerupperfrac}.

\medskip

Based on the above strategy, 
we analyze the fiber germs according the nature of them case  by case.
For instance, if $\wF$ has an elliptic component, 
then we use theta functions in order to detect the $\bH$-vertical vectors.
This arguments appear in \S5.3 and \S5.5.

If $f$ is a member in Series $\overline{E}$, the discussion is rather delicate.
In this case, we prepare some properties 
of automorphisms of 2-pointed stable curves of genus 1 in \S 5.6, and apply them 
to the main discussion in \S5.7.

If $f$ is of type $A_3$, i.e. $\wF$ is a smooth hyperelliptic curve, 
we avoid to use Theorem \ref{Thliftmodulimap} and select the eigenvalue 
of $\bH$-vertical vector by eliminating the possible candidates of them 
in \S5.1.
This method is indirect in some sense.
As an appendix in \S5.9, we add rather direct proof of it 
by using some types of Dedekind sums.

The symbols of dressed total valencies of monodromies and automorphisms 
are essentially follow \cite{AI}, although 
some notations in \cite{AI} are not appropriate for the expressions of basket presentations and 
local power degenerations.
Therefore we change the notations in the following rules.

\medskip

\noindent {\bf The rule for notations of  automorphisms or monodromy data}

{\rm (i)} \ 
We use $``\gamma", ``\beta", ``\alpha", ``s"$ as the symbols of total valencies of 
genus $3,2,1,0$ respectively such that the lower suffices express their orders and 
the upper suffices express their powers (see  also Lemma \ref{genustwoonebasket}).
If there exists several maps in the same nature as above, we distinguish them 
by ``a", ``b" etc. in the lower suffices.
For instance, $\gamma_{8a}$ and $\gamma_{8b}$ in Theorem \ref{basketrepresentatives}  
are the mutually distinct total valencies of 
genus 3 of order 8.

 {\rm (ii)} \
 With respect to the dTV's
 of irreducible stable curves or Riemann surfaces with boundary, 
 we use the pair of symbols of the arithmetic genus and the genus of normalization 
 by translating the original 
 data given in \cite[p.203 $\sim$ 207]{AI}.
 For instance, the meaning of symbol $\gamma \beta_{10}^2$ in (\ref{EqA2nonamptv1})
is as follows.
Besides the twice power of valency $\beta_{10}$ of genus 2 in Lemma \ref{genustwoonebasket} 
is $\beta_{10}^2=2/5+2/5+1/5$, a part of the valencies 
$((2/5))+((2/5))$ written inside the double parentheses 
are attached to both non-separated nodes or banks of $\cB$
(cf.~\cite[\S3]{AI}).
At the top of this data, the symbol $\gamma$ of arithmetic genus 3 is added.

{\rm (iii)} \
 In general case, we express it as a ``summation" of the dTV's of 
 irreducible components considering as pointed irreducible stable curves.
 The symbols ``i", ``ii"  `iii" and `iiii" in the lower suffices of $\alpha, \beta, s$ etc. 
 express as ``one-pointed", ``two-pointed", ``three-pointed" and ``four-pointed" dTV's 
 respectively.
 If the automorphism of the graph is non-trivial, then the dTV of the components are those of 
 the stabilizers.
 
 The precise notations are explained in each subsection.


\subsection{The case of type $A_3$}
\label{SubsecTypeA3}

In this subsection, we assume that $f$ is of type $A_3$.
We first review the result of basket of 
periodic maps of genus 3 due to Ishizaka,  and then determine all 
the possible $\whd_{\cH}$.

By this assumption, 
$\wF$ is a smooth hyperelliptic curve, and 
the monodromy map $\mu_{f}: \Sigma_3 \rightarrow \Sigma_3$ is automatically periodic.
We use the notations in \S \ref{SubsecBaskCycAuto}.
The following result for $\hat{{\cal P}}_3$ is contained in Ishizaka
\cite[\S1.2]{I2004}, \cite[\S3]{Ishizaka2}.

\begin{theorem} {\rm (\cite{I2004}, \cite{Ishizaka2})}
\label{basketrepresentatives}
The class $\hat{{\cal P}}_3$ has the following nine basket representatives: 

$\gamma_{14}=1/14+3/7+1/2, \:\:\:\: \gamma_{12a}=1/12+5/12+1/2, \:\:\: 
\:\gamma_{8a}=1/8+1/8+3/4$, 

$\gamma_4=1/2+1/2 \:\:(N=4, g'=1), \:\:\:\: 
\gamma_{2}={\rm unramified}\:  {\rm cover}\:(N=2, g'=2), \:\:$

$\gamma_{12b}=11/12+3/4+1/3$, \:\:\: $\gamma_9=8/9+4/9+2/3$, \:\: 
$\gamma_{8b}=1/8+5/8+1/4$, \:\: 

$\gamma_7=1/7+2/7+4/7$.

\noindent Moreover the baskets generated 
by  $\gamma_{14}$, $\gamma_{12a}$, $\gamma_{8a}$, $\gamma_{4}$, $\gamma_{2}$ 
have hyperelliptic realization, i.e. each member
is realized as the topological monodromy of a certain hyperelliptic degeneration.
The baskets generated by  $\gamma_{12b}$, $\gamma_{9}$, 
$\gamma_{8b}$, $\gamma_7$  
have  no hyperelliptic realization.
\end{theorem}

We go back to a mixed non-hyperelliptic degeneration $f$ of type $A_3$.
As we discussed in \S4.3, the total valency of $\mu_f$ 
coincides with one of those of hyperelliptic degenerations.
Therefore it follows from Theorem \ref{basketrepresentatives} that $\mu_{f}$ 
is contained in a basket generated by one of $\gamma_i$ ($i=14, 12a, 8a, 4, 2$). 
As in \S3.4, we set  
$f_{\gamma_i}^{[k]}: S_{\gamma_i}^{[k]} \rightarrow \Delta$  the 
degeneration whose total valency  is $\gamma_i^k$ for $0 \leq k \leq N_i-1$, 
where $N_i$ is the period of $\gamma_i$.

Note that $f_{\gamma_i}^{[k]}$ and $f_{\gamma_i'}^{[k']}$ with $(i,k) \not=(i',k')$ 
may express the same topological monodromy.
For instance, 
$f_{\gamma_i}^{[0]}$ for any $i$ expresses the identity, 
and $f_{\gamma_{14}}^{[7]}=f_{\gamma_{12}}^{[6]}$
expresses the hyperelliptic involution.
We denote by $\whd_{\cH}(\gamma_i^{[k]})$ 
the leading  
hyperelliptic degree of $f_{\gamma_i}^{[k]}$ 
instead of $\whd_{\cH}(f_{\gamma_i}^{[k]})$ 
for sake of simplicity.


\begin{prop}
\label{hypmultperiodic}
In the case  where $f$ is of type $A_3$, 
the classification of leading hyperelliptic degrees are the following:
$$
\whd_{\cH}(\gamma_{14}^{[k]}) 
=\left\{ \frac{3k}{14} \right\rangle \:\: (0 \leq k \leq 13), \:\:\:
\whd_{\cH}(\gamma_{12a}^{[k]}) 
=\left\{  \frac{k}{4} \right\rangle \:\:(0 \leq k \leq 11), 
\:\:\:\:\:\:\:\:\:\:\:\:\:\:\:\:\:\:\:\:\:\:\:\:\:\:\:\:\:\:\:\:\:\:\:
\:\:\:\:\:\:\:\:\:\:
$$
\vspace{-0.4cm}
$$
\whd_{\cH}(\gamma_{8a}^{[k]}) 
 =\left\{  \frac{k}{4} \right\rangle \:\:(0 \leq k \leq 7),\:\:\:
\whd_{\cH}(\gamma_4^{[k]})  =1\:\:(0 \leq k \leq 3), \:\:\:
\whd_{\cH}(\gamma_2^{[k]}) 
= \left\{ \frac{k}{2}  \right\rangle \:\:(0 \leq k \leq 1).
$$
\end{prop}

{\it Proof} \quad 
By Proposition \ref{relpowerupperfrac}, 
it suffices to prove only for  $f_{\gamma_i}^{[1]}$. 
First we consider the case $\gamma_{14}=1/14+3/7+1/2$. 
By  Proposition \ref{eigenspaceformula}, we have the dimensions of the eigenspaces 
with respect to this  action 
as follows.
\begin{equation}
\label{specialeigenpaceone}
h^0(\widetilde{F}, K_{\widetilde{F}})_{\be(\nu/14)}=
2-\sum_{i=1}^3 \left( 
\left\{ \frac{(\lambda_i-\sigma_i)\nu}{\lambda_i} \right\}
\right)=
\left\{ 
\begin{array}{ll}
   1,&
           \:  \nu=9,11,13,\\
    0,& 
           \: {\rm otherwise},
\end{array}
\right. 
\:\:\:\:\:\:\:\:\:\:\:\:\:\:\:\:\:\:\:\:\:\:\:\:\:\:
\end{equation}
\begin{equation}
\label{specialeigenpacetwo}
h^0(\widetilde{F}, 2K_{\widetilde{F}})_{\be(\nu/14)}=
3-\sum_{i=1}^3 \left( 
\left\{ \frac{(\lambda_i-\sigma_i)\nu-2}{\lambda_i} \right\}+\frac{2}{\lambda_i}
\right)=
\left\{ 
\begin{array}{ll}
   1,&
           \:  \nu=4,6,8,10,11,12\\
    0,& 
           \: {\rm otherwise}.
\end{array}
\right. 
\end{equation}
Now we consider the local structure 
$H^1(\widetilde{F}, \Omega_{\widetilde{F}}^1) 
\simeq H^0(\widetilde{F}, 2K_{\widetilde{F}})^*$
of Kuranishi space of $\wF$.
Since $\widetilde{F}$   is a smooth hyperelliptic curve of genus 3, the cockerel of 
the injective natural map from the twice symmetric product 
\begin{equation}
\label{symmtwomap}
\phi: {\rm Symm}^2H^0(\widetilde{F},  K_{\widetilde{F}}) \longrightarrow H^0(\widetilde{F}, 2K_{\widetilde{F}})
\end{equation}
is one-dimensional. 
Since the eigenvalues for the action of  hyperlliptic involution $\iota_{\wF}$ on $H^0(\widetilde{F},  K_{\widetilde{F}})$ are $\pm 1$, 
an element in ${\rm Symm}^2H^0(\widetilde{F},  K_{\widetilde{F}})$ is invariant 
under $\iota_{\wF}$. 
Therefore  the dual $\bH$-vertical vector in Definition \ref{DefHVC} 
cannot be on the image $\phi$ of (\ref{symmtwomap}).

On the other hand, the set of eigenvalues for the action to 
$\phi( {\rm Symm}^2H^0(\widetilde{F},  K_{\widetilde{F}}))$  coincides with the set of 
the twice products of eigenvalues $\be(9/14), \be(11/14),\be(13/14))$ in 
(\ref{specialeigenpaceone}), i.e.~it is 
 $\{ \be(i/14) \: | \: i=4,6,8,10,12 \}$
which only excludes  $\be(11/14)$ 
among the list of the eigen-values in (\ref{specialeigenpacetwo}).
Thus the  eigenvalue for the ${\cal H}$-vertical vector for $\mu_0$ 
is $\be(-11/14)=\be(3/14)$. 
Hence from Proposition \ref{propHDAS}, 
we obtain $\whd_{\cH}(\gamma_{14}^{[1]})=3/14$.

Next we consider the case $\gamma_{8a}=1/8+1/8+3/4$.
The  sets of eigenvalues for the action to $H^0(\widetilde{F}, K_{\widetilde{F}})$ 
and $H^0(\widetilde{F}, 2K_{\widetilde{F}})$ are 
$\{ \be(i/8) \: | \: i=5,6,7 \}$ and 
$\{ \be(i/8) \: | \: i=2,3,4,5,6,6\}$ (the eigenspace for $\be(6/8)$ in the latter is 
two-dimensional), respectively. 
The twice products in the former exclude $\be(3/4)$ among 
the latter.
Hence $\whd_{\cH}(\gamma_{8a}^{[1]}) = 1/4$.

Next we consider the case $\gamma_2$, i.e.
$\mu_0$ induce on $\widetilde{F}$ has an unramified double covering to 
a curve of genus $2$.
An easy calculation  shows that ($-1$)-eigenspaces 
for $\mu_0$ in $H^0(\widetilde{F}, K_{\widetilde{F}})$ and 
$H^0(\widetilde{F}, 2K_{\widetilde{F}})$ are one-dimensional and 
three-dimensional respectively (cf. \cite[p.274]{FK}).
Let $\varphi_0, \varphi_1, \varphi_2$ be the canonical basis of 
$H^0(\widetilde{F}, K_{\widetilde{F}})$ such that $\mu_0^*\varphi_0=\varphi_0$, 
$\mu_0^*\varphi_1=\varphi_1$ and $\mu_0^*\varphi_2=-\varphi_2$. 
Since $\widetilde{F}$ is hyperelliptic, 
the above basis has a quadratic relation 
$\varphi_{i_0}^2=c\varphi_{i_1}\varphi_{i_2}$ where $\{ i_0, i_1, i_2 \}=\{ 1,2,3 \}$ 
as a set and $c$ is a non-zero constant.
Then it should be $\varphi_{2}^2=c\varphi_{0}\varphi_{1}$ by the coincidence of 
eigen-values of both sides.
Therefore $\phi( {\rm Symm}^2H^0(\widetilde{F},  K_{\widetilde{F}}))$ has a basis 
$\{ \varphi_{0}^2, \varphi_{1}^2, \varphi_{2}^2, \varphi_{0}\varphi_{2}, 
\varphi_{1}\varphi_{2} \}$, i.e. it has two-dimensional ($-1$)-engen-space.
Thus the cokernel  of (\ref{symmtwomap}) has eigenvalue ($-1$).
Hence  $\whd_{\cH}(\gamma_2^{[1]}) = 1/2$.

Since the discussion for the cases $\gamma_{12a}$ and $\gamma_{4}$ 
are similar, we omit them.
\qed

\bigskip

For another proof of Proposition \ref{hypmultperiodic}, see \S5.9.

\begin{example}
\label{Exgamma42}
We consider a degeneration of type $\gamma_4^{[2]}$,
i.e. its total valency is $N=2, 1/2+1/2+1/2+1/2, \overline{g}=2$ 
and its singular fiber is $F=2E_1+\sum_{i=2}^5 E_i$ where 
$E_1$ is an elliptic curve and $E_i$ ($1 \leq i \leq 5$) is a $(-2)$ curve 
with $E_1E_i=1$.
Such examples with $d_{\cH}=1$ 
were constructed in \cite{A1991} as  resolution spaces of 
a simple elliptic singularity of type $\widetilde{E}_7$ 
in pencils of quartic curves 
and applied to the  geography of canonical surfaces 
(see also \cite[Rem.~9.10]{Konno3pg6})
If one resolve these simple elliptic singularities inside families, 
then one could obtain a lot of tame degenerations of canonical surfaces 
in the geographical region $3\chi-10 \leq c_1^2 < 8\chi$.
These phenomenon might contribute the project of 
Usui \cite[(4.4)]{UsuiRonsetsu}.
\end{example}

\begin{remark}
Hirakawa \cite{Hirakawatetra}  constructed an example 
of global mixed non-hperelliptic pencil of type $A_3$
from the viewpoint of  polyhedral 
action.
\end{remark}

On the other hand, Ishizaka \cite{Ishizaka3} 
constructed explicit important families of type $A_3$ in terms of projective 
equations as follows.

\begin{example} {\bf (Ishizaka families of quartic curves 
with periodic monodromies)} \ 
\label{Ishizakaexperinonhyp}
Acording to \cite{Ishizaka3}, 
we first construct a degenerate family of quartic curves 
with periodic monodromy 
whose total valency coincides with  $\gamma_{14}=1/14+3/7+1/2$.
Let $S'$ be a singular surface on $\Delta \times \bP^2$ with its coordinate 
($u, X:Y:Z$) defined by 
$$
(YZ-X^2)^2-u^6(Y^4-XZ^3)=0.
$$
We define an automorphism $g_0:S' \rightarrow S'$ by 
\begin{equation*}
\label{ishizakaaction}
u \longmapsto \be \left( 1/14 \right) u, \:\:
X \longmapsto \be \left( 1/7\right) X, \:\:
Y \longmapsto \be \left( 2/7 \right) Y, \:\:
Z \longmapsto  Z
\end{equation*}
where $\be(x)=\exp(2\pi\sqrt{-1}x)$.
By putting $\widetilde{X}=YZ-X^2, \: 
\widetilde{Y}=Y^4-XZ^3$, the surface $S'$ is defined by 
$\widetilde{X}^2-u^6 \widetilde{Y}=0$, which has the singular locus 
$\widetilde{X}=u=0$.
Let $S$ be the nonsingular model obtained by the proper transform of $S'$ by 
the blow-ups along this locus, whose equation is given by 
$\widehat{X}^2-\widetilde{Y}=0$
where $\widehat{X}=\widetilde{X}/u^3$.
The action of $g_0$ is lifted to 
$\widehat{X} \longmapsto \be(1/14)\widehat{X}$ and 
$\widetilde{Y} \longmapsto \be(1/7)\widetilde{Y}$.
Then the central fiber $F$ of the natural morphism 
$f:S \rightarrow \Delta$ 
is a smooth hyperelliptic curve of genus 3, because $F$ is a double cover 
over a smooth conic with eight branch points 
$P_0, P_1 \cdots, P_7$ which are infinitely near points of 
$$
P_0=\{ (u,X:Y:Z)=(0,0:0:1) \}, \:\:
P_j=\{ (u,X:Y:Z)=(0,\be(4j/7):\be(j/7):1) \}
$$
for $1 \leq j \leq 7$ 
respectively, i.e. the intersection points of a  conic $YZ-X^2=0$ and 
a quartic curve $Y^4-XZ^3=0$.
The automorphism $g_0$ on $F$ has a unique fixed point 
$P_0$ such that the action around $P_0$ is given via 
the local parameter $\widehat{X}$ to the fiber direction of $f$ by 
$\widehat{X} \longmapsto \be(1/14)\widehat{X}$, 
i.e. the covalency and also the valency at $P_0$ are $1/14$.
Furthermore $g_0$ permutes cyclically $P_j$ $(1 \leq j \leq 7)$ such  that 
$g_0^7$ fixes these seven points with the action to the local parameter 
$g_0^7:\widehat{X} \mapsto -\widehat{X}$, i.e. the (co)valency 
here is $1/2$.
The map $g_0^2$ has two fixed points which are infinitely near points of 
$\{ (u, X:Y:Z)=(0,0:1:0) \}$ such that $g_0^2$ acts to the local parameter to 
the fiber direction by $X/Y \mapsto \be(5/7) (X/Y)$, i.e. 
the covalency and the valency here are $5/7$ and $3/7$ respectively.
Therefore the degeneration $f$ has the desired property.

If we change the automorphism $g_0$ on $S'$ to the power $g_0^j$ 
$(1 \leq j \leq 13)$, we obtain the families of the whole 
member  of the basket generated by $m_0$.

Note that, Ishizaka's original construction for 
$\gamma_{14}$ is given by the resolution 
of the quotient surface of the singular surface 
$(YZ-X^2)^2-t^3(Y^4-XZ^3)=0$ on 
$\Delta \times \bP^2$ with its coordinate $(t, X:Y:Z)$ by the action 
$t \longmapsto \be \left( 1/7 \right) t, \:\:
X \longmapsto \be \left( 1/7\right) X, \:\:
Y \longmapsto \be \left( 2/7 \right) Y, \:\:
Z \longmapsto  Z$.
The above construction is induced from 
two-to-one base change $u \longmapsto t=u^2$ of this  family. 

Next, his construction for $\gamma_{12a}$ 
(see Th.~\ref{basketrepresentatives})
is the 
resolution 
of the quotient of 
$(YZ-X^2)^2-t^3(XY^3-XZ^3)=0$ by the action 
$t \longmapsto \be \left( 1/6 \right) t, \:\:
X \longmapsto \be \left( 1/6\right) X, \:\:
Y \longmapsto \be \left( 1/3 \right) Y, \:\:
Z \longmapsto  Z$.
His construction for $\gamma_{8a}$ 
is the 
resolution 
of the quotient of 
$(YZ-X^2)^2-t^4(Y^4-Z^4)=0$ by the action 
$t \longmapsto \be \left( 1/8 \right) t, \:\:
X \longmapsto \be \left( 1/8\right) X, \:\:
Y \longmapsto \be \left( 1/4 \right) Y, \:\:
Z \longmapsto  Z$ and so on.
\end{example}


\subsection{The case of type $A_2$}
\label{SubsecTypeA2}

In this subsection, 
we assume that 
$f$ is of type $A_2$. We determine all $\whd_{\cH}$'s by using 
Proposition \ref{eigenspaceformula} 
and explicit equations of genus 2 curves 
discussed in \S \ref{SubsecBaskCycAuto}.

By this assumption, 
$\widetilde{F}$ is a hyperelliptic non-separated Lefschetz curve.
Let $P$ be the unique node of $ \wF$, which is of type $\eta_0$.
Let $h^{-1}(P)=P_1, P_2$ be the inverse image of $P$
via the normalization 
$h:\whF \rightarrow \wF$.
The natural lifting  $\widehat{\iota}_{\wF}: \whF \rightarrow \whF$ of 
hyperelliptic involution $\iota_{\wF}$ of $\wF$  
coincides with hyperelliptic involution of 
a smooth genus $2$ curve $\whF$ such that the composition map 
$\pi_{\iota_{\wF}} \circ h: \whF  
\rightarrow \widetilde{F} \rightarrow \bP^1$ 
coincides with the canonical double cover.
In particular, $P_1$ and $P_2$ are non-Weierstrass points on 
$\whF$.
By (\ref{dualfundamentalseq}),  we have an exact sequence 
\begin{equation}
\label{fundseqnonseparated}
0 \longrightarrow \tau_P \longrightarrow 
H^0(\widetilde{F}, \omega_{\widetilde{F}} \otimes  \Omega_{\widetilde{F}}^1) 
\longrightarrow 
H^0(\whF, 2K_{\whF}+P_1+P_2)  
\longrightarrow 0.
\end{equation}
The monodromy map $\rho_f: \Sigma_3 \rightarrow \Sigma_3$ 
induces a decomposition $\Sigma_3=\cB \cup \cA$ 
where $\cB$ is a genus $2$ body with two boundary curves and 
$\cA$ is an annulus around a simple closed curve.

First we assume $\cA$ is non-amphidrome.
By \cite[Th.~1.8]{I2004}, the dressed total valency on $\cB$ 
is one of the elements which belong to one of the following two baskets:
\begin{equation}
\label{EqA2nonamptv1}
{\rm (i)} \:\: \{ \gamma \beta_{10}^{2k} \}, 
 \: \gamma \beta_{10}^2=((2/5))+((2/5))+1/5 \:\:\:\:
 (0 \leq k \leq 4),\:\:\:\:\:\:\:
 \:\:\:\:\:\:\:\:\:\:\:\:\:\:\:\:\:\:\:\:
\end{equation}
\vspace{-0.8cm}
\begin{equation}
\label{EqA2nonamptv2}
{\rm (ii)} \:\: \{ \gamma \beta_{6a}^{k} \},  \: 
 \: \gamma \beta_{6a}=((1/6))+((1/6))+2/3 
 \:\:\:\:(0 \leq k \leq 5).\:\:\:\:\:\:\:
 \:\:\:\:\:\:\:\:\:\:\:\:\:\:\:\:\:\:\:\:
\end{equation}
The classification (\ref{EqA2nonamptv1}) and (\ref{EqA2nonamptv2})
is equivalent to that 
of automorphisms $\mu_0$ of $\widetilde{F}$ 
which do not interchange the two local branches at $P$.

Let $f_{\gamma \beta_{10}^{[2k]}}$ be the 
($2k$)-th local power degeneration such that the sub-curve $\wD$ 
defined in \S3.4 is the whole fiber $\wF$, 
i.e. the dressed total valency on $\cB$ 
coincides with $\gamma \beta_{10}^{2k}$ and the screw number at $\cA$ 
has infinitely many choice.
We use the simplified notation $\whd_{\cH}(\gamma \beta_{10}^{[2k]})$ 
instead of $\whd({f_{\gamma \beta_{10}^{[2k]}}})$.
It is similar for $\whd_{\cH}(\gamma \beta_{6a}^{[k]})$.
We use these types of notations without mentioning them afterwards.

\begin{prop}
\label{nonseplefmulthyp}
Assume that $f$ is of type $A_2$ 
and $\rho_f$ is non-amphidrome at $\cA$. Then 
the classification of leading hyperelliptic degrees are the following:
$$
\whd_{\cH}(\gamma \beta_{10}^{[2k]}) = \left\{ \frac{3k}{5} \right\rangle
\:\: (0 \leq k \leq 4), \:\:\:\:
\whd_{\cH}(\gamma \beta_{6a}^{[k]}) 
=\left\{ \frac{k}{6} \right\rangle
\:\: (0 \leq k \leq 5).
$$
\end{prop}

{\it Proof} \quad 
We consider the lifted automorphism on the normalization $\whF$ of $\wF$.
Since the torsion sheaf $\tau_P$ is $\iota_{\wF}$-invariant by 
Lemma \ref{Lem0101No1}(i), dual $\bH$-vertical vector $v$ may exist
on $H^0(\whF,  2K_{\whF}+P_1+P_2)$ from (\ref{fundseqnonseparated}).
We identify $H^0(\whF,  2K_{\whF})$ as a subspace of 
$H^0(\whF,  2K_{\whF}+P_1+P_2)$ via the inclusion 
$H^0(\whF,  2K_{\whF}) \hookrightarrow H^0(\whF,  2K_{\whF}+P_1+P_2)$
by the multiplication of a non-zero element 
of $H^0(\whF, P_1+P_2) \cong H^0(\bP^1, Q) \cong \bC^2$ 
where $Q=\pi_{\wF}(P)$.
Then $H^0(\whF,  2K_{\whF})$ is $\iota_{\whF}$-invariant.
Therefore $v$  exists in the 
complementary space 
$$
H^0(\whF,  2K_{\whF}+P_1+P_2) \: \backslash \: 
H^0(\whF,  2K_{\whF}).
$$
The points $P_1$ and $P_2$ are fixed by $\mu_0$ so that the co-valencies 
at $P_1$ and $P_2$ coincide with each other, say $\delta/\lambda$.  
We also put $\sigma/\lambda$ the valency at $P_i$ ($i=1,2$).
Here $\lambda$ coincides with the pseudo-period $N$ by (\ref{EqA2nonamptv1}),(\ref{EqA2nonamptv2}).
Therefore it follows from Proposition \ref{eigenspaceformula} that 
$$
h^0(\whF,  2K_{\whF}+P_1+P_2)_{\be(\nu/N)} -
h^0(\whF,  2K_{\whF})_{\be(\nu/N)}
\:\:\:\:\:\:\:\:\:\:\:\:\:\:\:\:\:\:\:\:\:\:\:\:\:\:\:\:\:\:\:\:\:\:\:\:\:\:\:\:
$$
$$
=2\left( \left\{ \frac{ -\nu \sigma-2}{\lambda} \right\} 
- \left\{ \frac{ -\nu \sigma-1}{\lambda} \right\} 
+\frac{1}{\lambda} \right)
=\left\{ 
\begin{array}{ll}
   2,&
           \:  \nu \equiv -\delta\:\: ({\rm mod} \: N), \\
   0,& 
           \: \nu \not\equiv -\delta \:\: ({\rm mod} \: N). 
\end{array}
\right.   
$$
Hence the eigenvalue of $\bH$-vertical vector 
should be  $\be(\delta/\lambda)$, i.e. 
we obtain
\begin{equation}
\label{EqA2nonampconc}
\whd_{\cH}(f)=\frac{\delta}{\lambda}.
\end{equation}
The assertion follows  by applying (\ref{EqA2nonampconc}) and  
Proposition \ref{relpowerupperfrac} to 
each total co-valency induced from (\ref{EqA2nonamptv1}),(\ref{EqA2nonamptv2}).
\qed

\begin{example}
\label{nonsepeigenex}
Let $\whF$ be the nonsingular curve of genus $2$ defined by 
the resolution of the plane curve $y^2=x^5-1$ (see 
\S \ref{SubsecBaskCycAuto} and \cite[p.326]{NU1}).
The hyperelliptic involution $\iota_{\whF}$ is given by $(x,y) \mapsto (x, -y)$.
The Weierstrass points are  six points 
$Q_i=\{ (x,y)=(\be(i/5), 0) \}$ $(1 \leq i \leq 5)$ 
and the infinitely near point $Q_{\infty}$ at  infinity.
The automorphism $\tilde{n}_0^2: (x,y) \mapsto (\be(3/5)x, y)$ has three 
fixed points $P_1=\{ (x,y)=(0, \sqrt{-1}) \}$, $P_2=\{ (x,y)=(0, -\sqrt{-1}) \}$ 
and $Q_{\infty}$ so that the co-valencies 
at $P_1, P_2$ and $Q_{\infty}$ are $3/5, 3/5$ and  $1/5$ respectively.
Note that  $P_1$ and $P_2$ are non-Weierstrass points.
 
Now  we consider 
the two quadratic forms $\omega=(dx)^2/xy$ and $\omega'=(dx)^2/xy^2$.
As divisors on $\whF$, we have 
$(\omega)=P_1+P_2-Q_{\infty}-\sum_{i=1}^5 Q_i$ and 
$(\omega')=P_1+P_2-6\: Q_{\infty}$. Hence 
$\omega$ and $\omega'$  belong to 
$H^0(\whF,  2K_{\whF}+P_1+P_2) \: \backslash \: 
H^0(\whF,  2K_{\whF})$.
Moreover
$$
(\iota_{\whF})^*\omega=-\omega, \:\: (\iota_{\whF})^*\omega'=\omega', \:\: 
(\tilde{n}_0^2)^*\omega=\be(-3/5)\omega, \:\: 
(\tilde{n}_0^2)^*\omega'=\be(-3/5)\omega'.
$$
Hence  $\omega$ and $\omega'$ span the space 
$H^0(\whF,  2K_{\whF}+P_1+P_2) \: \backslash \: 
H^0(\whF,  2K_{\whF})$ with the same 
eigen-value $\be(-3/5)$. Since $\omega$ is not $\iota_{\whF}$-invariant, 
$\omega$ is the dual 
$\bH$-vertical vector. 
\end{example}


Next we assume $\cA$ is amphidrome.
The total valency is one of  (20) $\sim$ (30) in \cite[p.204]{AI} in general, 
and any of them except for (28) has hyperelliptic realization by \cite[Th.~1.8]{I2004}.
Therefore they are classified into  the following three types:
\begin{equation}
\label{EqA2amp1}
 {\rm (i)} \: \{ \gamma \beta_{10b}^{k} \}, \:\:\:
\gamma \beta_{10b}=1/10+((2/5))+1/2 \:\:\:\:\:\:\:\:\:
(k=1,3,5,7,9), 
\:\:\:\:\:\:\:\:\:\:\:\:
\end{equation}
\vspace{-0.8cm}
\begin{equation}
\label{EqA2amp2}
{\rm (ii)} \: \{ \gamma \beta_{6b}^{k} \}, \:\:\: \:
\gamma \beta_{6b}=1/6+1/6+((2/3)) \:\:\:\:\:\:\:\:\:\:\:\:\:\:
 (k=1,3,5),
 \:\:\:\:\:\:\:\:\:\:\:\:\:\:\:\:\:\:\:
\end{equation}
\vspace{-0.7cm}
\begin{equation}
\label{EqA2amp3}
\:{\rm (iii)} \: \{ \gamma \beta_{6c}^{k} \}, \:\:\:
\gamma \beta_{6c}=((1/3))+2/3+1/2+1/2 \:\:\:\:
 (k=1,3,5),
 \:\:\:\:\:\:\:\:\:
\end{equation}
where the valency at both sides of $\cA$ is written inside the double parentheses.
Let $f_{\gamma \beta_{i}^{[k]}}$ ($i=10b, 6b, 6c$) be
the local power degeneration with $\wD=\wF$ of total valency
$\gamma \beta_{i}^{k}$.

In this case, since the similar discussion as the proof of Proposition \ref{nonseplefmulthyp} seems to be not sufficient 
to determine  $\whd_{\cH}$, we choose a method similar to Example \ref{nonsepeigenex}.
For this purpose, we use the discussion in  \S \ref{SubsecBaskCycAuto} about the 
cyclic equi-symmetric strata on $\cM_2$ as follows.

\begin{prop}
\label{ampnonseplefmulthyp}
Assume $f$ is of type $A_2$ 
and $\rho_f$ is amphidrome at $\cA$. Then 
the classification of leading hyperelliptic degrees are the following:
$$
\whd_{\cH}(\gamma \beta_{10b}^{[k]}) 
= \left\{ \frac{3k}{10} \right\} \:\: (k=1,3,5,7,9), \:\:\: 
\whd_{\cH}(\gamma \beta_{6b}^{[k]}) 
= \left\{ \frac{k}{3} \right\rangle \:\: (k=1,3,5), 
$$
$$
\whd_{\cH}(\gamma \beta_{6c}^{[k]}) = \left\{ \frac{k}{6} \right\} \:\: (k=1,3,5).
\:\:\:\:\:\:\:\:\:\:\:\:\:\: \:\:\:\:\:\:\:\:\:\:\:\:\:\: \:\:\:\:\:\:\:\:\:\:\:\:\:\:\:\:\:\:\:\:\:\:
\:\:\:\:\:\:\:\:\:\:\:\:\:\: \:\:\:\:\:\:\:\:\:\:\:\:
$$
\end{prop}

{\it Proof} \quad 
We consider the lifted automorphism 
$\widehat{\mu}_0: \whF \rightarrow \whF$ 
of $\mu_0$.
For each case (i) $\sim$ (iii) of (\ref{EqA2amp1}) $\sim$ (\ref{EqA2amp3}), 
$\whF$ and $\widehat{\mu}_0$ can be explicitly given by 
the results in \S 2.5
as follows.

(i)\ The curve $\whF$ and the automorphism 
are uniquely given by the resolution of $y^2=x^5-1$  and 
$\widehat{\mu}_0^k: (x,y) \mapsto (\be(-k/5)x, (-1)^k y)$.
Then $\omega=(dx)^2/xy$ is a dual $\cH$-vertical vector 
and we have 
$(\widehat{\mu}_0^k)^* \omega=\be(k/5)(-1)^k(dx)^2/xy=\be(-3k/10) \omega$. 
Hence $\whd_{\cH}(\gamma \beta_{10b}^{[k]}) = \{ 3k/10 \}$.

(ii) \ 
 The curve $\whF$ 
is uniquely given by the resolution of $y^2=x^6-1$ such that the 
automorphism is given by $\widehat{\mu}_0^k: (x,y) \mapsto (\be(k/6)x, y)$. 
The amphidrome points $P_1$ and $P_2$ for 
$\widehat{\mu}_0^k$ ($k=1,3,5$) coincides with 
the two infinitely near points at infinity.
A dual $\bH$-vertical vector is given by 
$\omega=(dx)^2/y$.
In fact, $\omega$ defines a divisor $P_1+P_2-\sum_{i=0}^{5}Q_i$ 
where $Q_i=\{ (x,y)=(\be(i/6), 0) \}$ 
so that $\omega$ has ($-1$)-eigenvalue with respect to the 
hyperelliptic involution $(x,y) \mapsto (x, -y)$.
Then $(\widehat{\mu}_0^k)^* \omega=\be(-k/3) \omega$.
Hence $\whd_{\cH}(\gamma \beta_{6b}^{[k]}) =\{ k/3 \rangle$.

(iii) \ 
By Cororally \ref{Corupfrac}, we may discuss on the generic curve on the 
equi-symmmetric 
strata which attain this total valency.
Therefore the curve $\whF$ 
is given by the resolution of $y^2=x^6+cx^3-1$ so that the 
automorphism is given by $\widehat{\mu}_0^k: (x,y) \mapsto (\be(k/3)x,( -1)^k y)$.
The amphidrome points $P_1$ and $P_2$ for 
$\widehat{\mu}_0^k$ ($k=1,3,5$) coincides with 
the two infinitely near points at infinity, and 
the dual $\bH$-vertical vector is also given by 
$\omega=(dx)^2/y$.
Then $(\widehat{\mu}_0^k)^* \omega=\be(-k/6) \omega$.
Hence $\whd_{\cH}(\gamma \beta_{6c}^{[k]}) =\{ k/6 \}$.
\qed


\subsection{The case of type $A_1$}
\label{SubsecTypeA2}

In this subsection, 
we assume that $f$ 
is of type $A_1$, 
and will determine  $\whd_{\cH}$ 
by using theta functions and their transformation laws 
in \S \ref{SubsecTheta}.

By the assumption, $\hF$ is an smooth elliptic curve.
From \cite[Th.1.8]{I2004} and \cite[p.205(viii)]{AI}, 
the necessary monodromy data, or equivalently the data of 
automorphisms of $\wF$, are the following; 

\noindent  \qquad ($\gamma \alpha_{1}$) {\rm Id}, \ \ 
($\gamma \alpha_{4a}$) $((1/4))+((1/4))+((1/2))_{\rm amp}$, \ \ \\
\qquad ($\gamma \alpha_{4a}^2$) $((1/2))+((1/2))+((1/2))+((1/2))$, \ \ 
($\gamma \alpha_{4a}^3$) $((3/4))+((3/4))+((1/2))_{\rm amp}$, \ \ \\
\qquad ($\gamma \alpha_{4b}$) $1/4+1/4+1/2+((1))_{\rm amp}+((1))_{\rm amp}, 
\:(P_1,P_2)$, \ \ \\ 
\qquad ($\gamma \alpha_{4b}^2$) $1/2+1/2+1/2+1/2+((1))_{\rm amp}+((1))_{\rm amp}$,\\
\qquad ($\gamma \alpha_{4b}^3$) 
$3/4+3/4+1/2+((1))_{\rm amp}+((1))_{\rm amp}, \:(P_1,P_2)$, \ \ \\ 
\qquad ($\gamma \alpha_{2}$) $1/2+1/2+1/2+1/2+((1))+((1)), \: (P_1,P_2)$, \ \ \\
\qquad ($\gamma \alpha_{2ua}$) 
${\rm Amp}(P_1,P_2)$ coming  from an unramified double cover, \ \ \\
\qquad ($\gamma \alpha_{2ub}$) $(P_1,P_2)$ coming  from an unramified double cover.

\medskip

Figure IV are illustrations for 
($\gamma \alpha_{4a}$), ($\gamma \alpha_{4a}^2$), 
($\gamma \alpha_{2}$), ($\gamma \alpha_{4b}^2$) 
where the lifted actions via the normalization $h$ 
are also given for ($\gamma \alpha_{4b}$) and ($\gamma \alpha_{4b}^2$).
We consider 
pseudo-power degenerations of the  above ones and 
their leading hyperelliptic degrees.

\begin{figure}[h]

\setlength{\unitlength}{0.80mm}
\begin{picture}(180,143)(0,17)

\begingroup
\linethickness{1.8pt}
\cbezier(45,140)(48,152)(78,152)(81,140)
\cbezier(45,140)(48,128)(78,128)(81,140)
\cbezier(59,140)(61,144)(65,144)(67,140)
\cbezier(59,140)(61,136)(65,136)(67,140)
\cbezier(45,140)(47,143)(51,143)(53,140)
\cbezier(45,140)(47,137)(51,137)(53,140)
\cbezier(73,140)(75,143)(79,143)(81,140)
\cbezier(73,140)(75,137)(79,137)(81,140)
\endgroup
\put(40,142){\makebox(6,6)[b]{$\frac{1}{4}$}} 
\put(40,132){\makebox(6,6)[b]{$\frac{1}{4}$}} 
\put(80,138){\makebox(6,6)[b]{$\frac{1}{2}$}} 
\cbezier(85,142)(93,152)(93,128)(85,138)
\put(85,142){\line(1,2){1.5}} 
\put(85,142){\line(1,0.2){2}} 
\put(85,138){\line(1,0){2}} 
\put(85,138){\line(1,-2){1.5}}
\put(60,121){\makebox(6,6)[b]{($\gamma \alpha_{4a}$)}}  

\begingroup
\linethickness{1.8pt}
\cbezier(115,140)(118,152)(148,152)(151,140)
\cbezier(115,140)(118,128)(148,128)(151,140)
\cbezier(129,140)(131,144)(135,144)(137,140)
\cbezier(129,140)(131,136)(135,136)(137,140)
\cbezier(115,140)(117,143)(121,143)(123,140)
\cbezier(115,140)(117,137)(121,137)(123,140)
\cbezier(143,140)(145,143)(149,143)(151,140)
\cbezier(143,140)(145,137)(149,137)(151,140)
\endgroup
\put(110,142){\makebox(6,6)[b]{$\frac{1}{2}$}} 
\put(110,132){\makebox(6,6)[b]{$\frac{1}{2}$}} 
\put(150,142){\makebox(6,6)[b]{$\frac{1}{2}$}} 
\put(150,132){\makebox(6,6)[b]{$\frac{1}{2}$}} 
\put(131,121){\makebox(6,6)[b]{($\gamma \alpha_{4a}^2$)}}

\put(10,88){\makebox(6,6)[b]{($\gamma \alpha_{2}$)}} 
\begingroup
\linethickness{1.8pt}
\cbezier(36,98)(39,107)(69,107)(72,98)
\cbezier(36,98)(37,95)(42,94)(44,94)
\qbezier(44,94)(51,91)(44,88)
\cbezier(44,88)(42,88)(37,87)(36,84)
\cbezier(36,84)(39,75)(69,75)(72,84)
\cbezier(72,84)(71,87)(66,88)(64,88)
\qbezier(64,88)(57,91)(64,94)
\cbezier(64,94)(66,94)(71,95)(72,98)
\cbezier(51,92)(53,96)(56,96)(58,92)
\cbezier(51,92)(53,88)(56,88)(58,92)
\put(36,98){\circle*{2}} 
\put(72,98){\circle*{2}} 
\put(36,84){\circle*{2}} 
\put(72,84){\circle*{2}} 
\endgroup
\put(46,98){\line(1,1){1.5}} 
\put(46,99.5){\line(1,-1){1.5}} 
\put(47,96.5){\makebox(6,6)[b]{$\frac{1}{2}$}} 
\put(46,82){\line(1,1){1.5}} 
\put(46,83.5){\line(1,-1){1.5}} 
\put(47,80){\makebox(6,6)[b]{$\frac{1}{2}$}} 
\put(62,98){\line(1,1){1.5}} 
\put(62,99.5){\line(1,-1){1.5}} 
\put(57,96.5){\makebox(6,6)[b]{$\frac{1}{2}$}} 
\put(62,82){\line(1,1){1.5}} 
\put(62,83.5){\line(1,-1){1.5}} 
\put(56.5,80){\makebox(6,6)[b]{$\frac{1}{2}$}} 
\put(29,95.5){\makebox(6,6)[b]{$P_1'$}} 
\put(28.5,81){\makebox(6,6)[b]{$P_1''$}} 
\put(73,95.5){\makebox(6,6)[b]{$P_2'$}} 
\put(73.5,81){\makebox(6,6)[b]{$P_2''$}} 
\cbezier(25,102)(27,112)(81,112)(83,102.5)
\cbezier(25,102)(26,96)(27,97.5)(28,98)
\cbezier(83,102.5)(82,97.5)(81,98)(79,98.5)
\put(28,98){\line(-1,1){1.5}} 
\put(28,98){\line(-1,-2){1}} 
\put(79,98.5){\line(1,1){1.5}} 
\put(79,98.5){\line(1,-2){1}} 
\cbezier(24,80)(27,70)(81,70)(84,80)
\cbezier(24,80)(25,84)(26,83)(27,83)
\put(27,83){\line(-1,1){1.5}} 
\put(27,83){\line(-1,-2){1}} 
\cbezier(84,80)(83,83)(82,83)(81,83)
\put(81,83){\line(1,1){1.5}} 
\put(81,83){\line(1,-2){1}}

\put(11,38){\makebox(6,6)[b]{($\gamma \alpha_{4b}$)}} 
\begingroup
\linethickness{1.8pt}
\cbezier(36,48)(39,57)(69,57)(72,48)
\cbezier(36,48)(37,45)(42,44)(44,44)
\qbezier(44,44)(51,41)(44,38)
\cbezier(44,38)(42,38)(37,37)(36,34)
\cbezier(36,34)(39,25)(69,25)(72,34)
\cbezier(72,34)(71,37)(66,38)(64,38)
\qbezier(64,38)(57,41)(64,44)
\cbezier(64,44)(66,44)(71,45)(72,48)
\cbezier(51,42)(53,46)(56,46)(58,42)
\cbezier(51,42)(53,38)(56,38)(58,42)
\put(36,48){\circle*{2}} 
\put(72,48){\circle*{2}} 
\put(36,34){\circle*{2}} 
\put(72,34){\circle*{2}} 
\endgroup
\put(29,45.5){\makebox(6,6)[b]{$P_1'$}} 
\put(28.5,31){\makebox(6,6)[b]{$P_1''$}} 
\put(73,45.5){\makebox(6,6)[b]{$P_2'$}} 
\put(73.5,31){\makebox(6,6)[b]{$P_2''$}} 
\cbezier(36,52)(39,61)(69,61)(72,52)
\put(72,52){\line(0,1){2.5}} 
\put(72,52){\line(-1,0){2}} 
\cbezier(36,30)(39,21)(69,21)(72,30)
\put(72,30){\line(0,-1){2.5}} 
\put(72,30){\line(-1,0){2}} 
\cbezier(78,38)(88,74)(40,64)(33.5,53.5)
\put(33.5,53.5){\line(0,1){2.5}} 
\put(33.5,53.5){\line(1,0){2}}
\cbezier(80,45)(86,11)(37,20)(31.5,29)
\put(31.5,29){\line(0,-1){2}} 
\put(31.5,29){\line(1,0){3}}
\put(46,98){\line(1,1){1.5}} 
\put(45.5,49.5){\line(1,-1){1.5}} 
\put(45.5,48){\line(1,1){1.5}} 
\put(46.5,47){\makebox(6,6)[b]{$\frac{1}{4}$}} 
\put(62,34.5){\line(1,-1){1.5}} 
\put(62,33){\line(1,1){1.5}} 
\put(56.5,31){\makebox(6,6)[b]{$\frac{1}{4}$}}
\put(62,49){\circle*{1}}
\put(56,46.5){\makebox(6,6)[b]{$\frac{1}{2}$}}
\put(47,33){\circle*{1}} 
\put(47,31){\makebox(6,6)[b]{$\frac{1}{2}$}}

\begingroup
\linethickness{1.8pt}
\cbezier(125,92)(128,104)(158,104)(161,92)
\cbezier(125,92)(128,80)(158,80)(161,92)
\cbezier(139,92)(141,96)(145,96)(147,92)
\cbezier(139,92)(141,88)(145,88)(147,92)
\cbezier(125,92)(127,95)(131,95)(133,92)
\cbezier(125,92)(127,89)(131,89)(133,92)
\cbezier(153,92)(155,95)(159,95)(161,92)
\cbezier(153,92)(155,89)(159,89)(161,92)
\endgroup
\put(118.5,89){\makebox(6,6)[b]{$P_1$}} 
\put(161.5,89){\makebox(6,6)[b]{$P_2$}} 
\put(135,96){\line(1,1){1.5}} 
\put(135,97.5){\line(1,-1){1.5}} 
\put(135,87){\line(1,1){1.5}} 
\put(135,88.5){\line(1,-1){1.5}} 
\put(150,96){\line(1,1){1.5}} 
\put(150,97.5){\line(1,-1){1.5}} 
\put(150,87){\line(1,1){1.5}} 
\put(150,88.5){\line(1,-1){1.5}} 
\cbezier(114,95)(115,110)(170,110)(171,95)
\cbezier(114,95)(115,91)(116,91)(117,91)
\cbezier(171,95)(170,91)(169,91)(168,91)
\put(117,91){\line(0,1){2}} 
\put(117,91){\line(-1,-1){2}} 
\put(168,91){\line(0,1){2}} 
\put(168,91){\line(1,-1){1.5}} 

\begingroup
\linethickness{1.8pt}
\cbezier(125,41)(128,53)(158,53)(161,41)
\cbezier(125,41)(128,29)(158,29)(161,41)
\cbezier(139,41)(141,45)(145,45)(147,41)
\cbezier(139,41)(141,37)(145,37)(147,41)
\cbezier(125,41)(127,44)(131,44)(133,41)
\cbezier(125,41)(127,38)(131,38)(133,41)
\cbezier(153,41)(155,44)(159,44)(161,41)
\cbezier(153,41)(155,38)(159,38)(161,41)
\endgroup
\put(118.5,38){\makebox(6,6)[b]{$P_1$}} 
\put(162,38){\makebox(6,6)[b]{$P_2$}} 
\cbezier(125.5,46)(129,56)(157,56)(160.5,46)
\put(160.5,46){\line(0,1){2.5}} 
\put(160.5,46){\line(-2,1){2}} 
\cbezier(125.5,36)(129,26)(157,26)(160.5,36)
\put(160.5,36){\line(0,-1){2.5}} 
\put(160.5,36){\line(-2,1){2}} 
\cbezier(170,40)(166,62)(127,62)(122,46)
\cbezier(161.5,36)(163,33)(169,31)(170,40)
\put(122,46){\line(0,1){2.5}} 
\put(122,46){\line(2,1){2}} 
\cbezier(173,39)(170,20)(128,21)(123,35)
\cbezier(162,44)(173,44)(173,40)(173,39)
\put(123,35){\line(0,-1){2.5}} 
\put(123,35){\line(2,-1){2}} 
\put(134,46){\line(1,-1){1.5}} 
\put(134,44.5){\line(1,1){1.5}} 
\put(150,37.5){\line(1,-1){1.5}} 
\put(150,36){\line(1,1){1.5}} 
\put(135,37){\circle*{1}} 
\put(150.5,45){\circle*{1}}

\put(86,91){\line(1,0){24}} 
\put(110,91){\line(-2,1){4}} 
\put(110,91){\line(-2,-1){4}} 
\put(86,41){\line(1,0){25}} 
\put(111,41){\line(-2,1){4}} 
\put(111,41){\line(-2,-1){4}} 
\put(96,85){\makebox(6,6)[b]{h}}  
\put(96,35){\makebox(6,6)[b]{h}}
\end{picture}

\begin{center}
[Figure IV] \ Examples of  monodromy data of type $A_1$ 
\end{center}

\end{figure}

\begin{prop}
\label{PropA1}
Assume  $f$ is of type $A_1$. Then 
the classification of leading hyperelliptic degrees 
of the local power degenerations with $\wD=\wF$ are the following:
$$
\whd_{\cH}(\gamma \alpha_{4a}^{[k]})
=\left\{ \frac{k}{4} \right\rangle \:\: (0 \leq k \leq 3), 
\:\:\:\:
\whd_{\cH}(\gamma \alpha_{4b}^{[k]})=\left\{ \frac{3k}{4}  \right\rangle
 \:\:(0 \leq k \leq 3), \:\:
$$
\vspace{-0.3cm}
$$
\whd_{\cH}(\gamma \alpha_{2})=1, \:\:\:\:
\whd_{\cH}(\gamma \alpha_{2ua}^{[1]})=1, \:\:\:\:
\whd_{\cH}(\gamma \alpha_{2ub}^{[1]})=\frac{1}{2}.
\:\:\:\:\:\:\:\:\:\:\:\:\:\:\:\:\:\:\:\:\:\:\:\:\:\:\:\:\:\:\:\:\:\:
$$
\end{prop}

{\it Proof} \quad 
({\it Step 1}) \  
We first consider the cases where the total valency is one of 
($\gamma \alpha_{2}$), ($\gamma \alpha_{2ua}$) 
and ($\gamma \alpha_{2ub}$) via 
an elliptic curve $\cE_{\tau}$ of arbitrary period $\tau$ in (\ref{Eqelliptic}).
Let 
$
P_1'(z=0), \  P_1''(z=1/2), \ 
P_2'(z=\tau/2), \  P_2''(z=1/2+\tau/2), \ 
$
$
Q_1(z=1/4), \ Q_2(z=3/4), \ 
Q_3(z=1/4+\tau/2), \ Q_4(z=3/4+\tau/2)
$
be the points of $\cE_{\tau}$, where $z$ is the global coordinate of 
$\cE_{\tau}$.
Let 
\begin{equation}
\label{EqStinvTrans}
\widetilde{\iota}:z \longmapsto -z, \:\:\:\: 
T_{a}:z \longmapsto z+a \:\:\: (a \in \bC) 
\end{equation}
be the standard involution 
and the transition automorphism of $\cE_{\tau}$ respectively.
Then the composite map 
\begin{equation}
\label{EqDefinvolution}
\iota=T_{1/2} \circ \widetilde{\iota}:  
\cE_{\tau} \ni z \longmapsto -z+\frac{1}{2} \in  \cE_{\tau} 
\end{equation}
is an involution which satisfies 
$\iota(P_1')=P_1''$, 
$\iota(P_2')=P_2''$ and 
$\iota(Q_j)=Q_j$ ($1 \leq j \leq 4$).

Let $\wF$ be the stable curve of genus $3$ with two nodes $P_i$ obtained by identifying $P_i'$ and $P_i''$ ($i=1,2$).
Then $\iota$ naturally induces the hyperelliptic involution 
$\iota_{\wF}:\wF \rightarrow \wF$ 
such that each $Q_j$ (considering as a point of $\wF$) 
is a branch point of the associated double covering 
$\pi_{\iota_{\wF}}:\wF \longrightarrow \wF/\iota \cong \bP^1$ 
and each node $P_i$ is of type $\eta_0$.
The normalization $\widehat{F}$ of $\wF$ is isomorphic to $\cE_{\tau}$ 
and the monodromy data of $\iota_{\wF}$ coincides with ($\gamma \alpha_{4b}^2$) 
(see Figure V).

\begin{figure}[h]

\setlength{\unitlength}{0.70mm}
\begin{picture}(180,55)(0,5)

\put(63,52.5){\makebox(12,6)[b]{$\whF \cong E_{\tau}$}} 
\begingroup
\linethickness{1.5pt}
\put(20,20){\line(1,0){40}} 
\put(20,20){\line(1,1){30}} 
\put(50,50){\line(1,0){40}} 
\put(60,20){\line(1,1){30}} 
\put(20,20){\circle*{2.5}} 
\put(30,20){\circle*{2.5}}
\put(40,20){\circle*{2.5}}
\put(50,20){\circle*{2.5}} 
\put(35,35){\circle*{2.5}}
\put(45,35){\circle*{2.5}} 
\put(55,35){\circle*{2.5}} 
\put(65,35){\circle*{2.5}} 
\endgroup
\put(16,11){\makebox(6,6)[b]{$P_1'$}} 
\put(27.5,11){\makebox(6,6)[b]{$Q_1$}} 
\put(37.5,10.5){\makebox(6,6)[b]{$P_1''$}} 
\put(47.5,11){\makebox(6,6)[b]{$Q_2$}} 
\put(57,12){\makebox(6,6)[b]{$1$}} 
\put(41,48){\makebox(6,6)[b]{$\tau$}} 
\put(25,32){\makebox(6,6)[b]{$P_2'$}} 
\put(41,27){\makebox(6,6)[b]{$Q_3$}} 
\put(51,26.5){\makebox(6,6)[b]{$P_2''$}} 
\put(60.5,26.5){\makebox(6,6)[b]{$Q_4$}}

\put(150,52.5){\makebox(,6)[b]{$\wF$}}
\begingroup
\linethickness{1.5pt}
\cbezier(122,40)(125,54)(175,54)(178,40)
\cbezier(122,40)(123,35)(124,36)(125,35)
\cbezier(122,30)(123,35)(124,34)(125,35)
\cbezier(122,30)(125,16)(175,16)(178,30)
\cbezier(125,35)(127,35.5)(129,36)(131,38)
\cbezier(131,38)(133,39)(135,38.5)(137,35)
\cbezier(125,35)(127,34.5)(129,34)(131,32)
\cbezier(131,32)(133,30)(135.5,31.5)(137,35)
\cbezier(178,40)(177,35)(176,36)(175,35)
\cbezier(178,30)(177,35)(176,34)(175,35)
\cbezier(175,35)(173,35.5)(171,36)(169,38)
\cbezier(169,38)(167,39)(165,38.5)(163,35)
\cbezier(175,35)(173,34.5)(171,34)(169,32)
\cbezier(169,32)(167,30)(165,31.5)(163,35)
\cbezier(144,35)(146,40)(154,40)(156,35)
\cbezier(144,35)(146,30)(154,30)(156,35)
\put(125,35){\circle*{2.5}} 
\put(137,35){\circle*{2.5}} 
\put(144,35){\circle*{2.5}} 
\put(156,35){\circle*{2.5}}
\put(163,35){\circle*{2.5}}  
\put(175,35){\circle*{2.5}} 
\endgroup
\put(115.5,31){\makebox(6,6)[b]{$P_1$}} 
\put(179,31){\makebox(6,6)[b]{$P_2$}} 
\put(136.8,27.8){\makebox(6,6)[b]{$Q_1$}} 
\put(139.5,37.3){\makebox(6,6)[b]{$Q_2$}} 
\put(154.5,37.3){\makebox(6,6)[b]{$Q_3$}} 
\put(158.5,27.8){\makebox(6,6)[b]{$Q_4$}} 

\put(80,35){\line(1,0){30}} 
\put(110,35){\line(-1,1){2}} 
\put(110,35){\line(-1,-1){2}} 
\put(92,29){\makebox(6,6)[b]{$h$}} 

\put(150,17){\line(0,-1){7}} 
\put(150,10){\line(1,1){2}} 
\put(150,10){\line(-1,1){2}} 
\put(153,11){\makebox(6,6)[b]{$\iota_{\wF}$}} 

\begingroup
\linethickness{1.5pt}
\put(122,7){\line(1,0){56}} 
\put(125,7){\circle*{2.5}} 
\put(137,7){\circle*{2.5}} 
\put(144,7){\circle*{2.5}} 
\put(156,7){\circle*{2.5}}
\put(163,7){\circle*{2.5}}  
\put(175,7){\circle*{2.5}} 
\endgroup
\put(180,5.3){\makebox(6,6)[b]{$\bP^1$}} 

\end{picture}

\begin{center}
[Figure V] \ Positions of nodes and ramification points for the case ($\gamma \alpha_{4b}^2$)
\end{center}

\end{figure}

We consider the vector space 
\begin{equation}
\label{EqVectSp}
V=H^0(\hF, 2K_{\hF}+\sum_{i=1}^{2} (P_i'+P_i''))
\cong \bC^4, 
\end{equation}
which is identified with the set of meromorphic quadratic differential 
forms on $\hF$ 
which have at most simple poles at $P_i', \: P_i''$.

We consider the theta function 
$\Theta_{\alpha, \beta}(z, \tau)$ 
in (\ref{Eqtheta}), where we often write it as  $\Theta_{\alpha, \beta}(z)$ 
or $\Theta_{\alpha, \beta}$ for simplicity.
As divisors on $\hF$, it follows from (\ref{zerotheta}) that 
$
(\Theta_{00})=P_2'', \ 
(\Theta_{01})=P_2', \ 
(\Theta_{10})=P_1'', \  
(\Theta_{11})=P_1'.
$
As the group law $\dotplus$ of $\wF$, we have 
$(\Theta_{00})\dotplus (\Theta_{11})=(\Theta_{01})\dotplus (\Theta_{10})$, 
$(\Theta_{00})\dotplus (\Theta_{01})=(\Theta_{10})\dotplus (\Theta_{11})$ and so on.
Hence by Abel's theorem, 
\begin{equation}
\label{EqOmegai}
\omega_1(z)=\frac{\Theta_{10}(z)\Theta_{01}(z)}{\Theta_{00}(z)\Theta_{11}(z)}, \:\:
\omega_2(z)=\frac{\Theta_{10}(z)\Theta_{11}(z)}{\Theta_{00}(z)\Theta_{01}(z)}, \:\:
\omega_3(z)=\frac{\Theta_{01}(z)\Theta_{11}(z)}{\Theta_{00}(z)\Theta_{10}(z)}
\end{equation}
and also 
$1/\omega_1(z)$, $1/\omega_2(z)$, $1/\omega_3(z)$ are meromorphic functions on $\hF$.
By Lemma \ref{Lem0101No2}, 
the map $\iota$  in (\ref{EqDefinvolution}) acts as 
\begin{equation}
\label{EqActOmega}
\iota: \: \omega_1(z) \longmapsto \frac{1}{\omega_1(z)}, \ \ 
\omega_2(z) \longmapsto \omega_2(z), \ \ 
\omega_3(z) \longmapsto \frac{1}{\omega_3(z)}.
\end{equation}
Now the element 
\begin{equation}
\label{EqOmegaTilde}
\widetilde{\omega}:=\left( \omega_1(z)-\frac{1}{\omega_1(z)} \right)(dz)^2 \: \in \:V
\end{equation} 
satisfies  $\iota^*(\widetilde{\omega})=-\widetilde{\omega}$ by (\ref{EqActOmega}).
In particular $\widetilde{\omega}$ is $\bH$-vertical. We consider $f$ for each case 
($\gamma \alpha_{2}$), ($\gamma \alpha_{2ua}$) 
and ($\gamma \alpha_{2ub}$);

(i) ($\gamma \alpha_{2}$): 
The composition map $T_{\tau/2} \circ \widetilde{\iota}: z \mapsto -z+\tau/2$ 
interchanges $P_1'$ with  $P_2'$, and $P_1''$ with  $P_2''$ such that 
$(T_{\tau/2})^2={\rm id}_{\hF}$.
Therefore this map induces ($\gamma \alpha_{2}$).
By Lemma \ref{Lem0101No2}, we have 
$(T_{\tau/2} \circ \widetilde{\iota})^*(\omega_1)=-1/\omega_1$.
Thus 
the element $\widetilde{\omega}$ in (\ref{EqOmegaTilde}) 
a $\cH$-vertical vector with respect 
to $T_{\tau/2} \circ \widetilde{\iota}$ with the eigenvalue $1$. 
Hence $\whd_{\cH}(\gamma \alpha_{2})=1$.

(ii) ($\gamma \alpha_{2ua}$):
Since the transition map $T_{1/2}$  satisfies 
$T_{1/2}(P_i')=P_i''$ ($i=1,2$), the 
automorphism $(T_{1/2})_{\wF}$ of $\wF$ induced by $T_{1/2}$ 
satisfies ($\gamma \alpha_{2ua}$). 
Since $T_{1/2}^{-1}=T_{1/2}$, we have $T_{1/2}^*(\omega_1)=-1/\omega_1$
by Lemma \ref{Lem0101No2} and (\ref{actsonform}). 
Therefore 
the element $\widetilde{\omega}$ 
a $\bH$-vertical vector with respect to $T_{1/2}$ with the eigenvalue $1$. 
Hence $\whd_{\cH}(\gamma \alpha_{2ua}^{[1]})=1$.

(iii) ($\gamma \alpha_{2ub}$):
The transition map $T_{\tau/2}$ satisfies 
$T_{\tau/2}(P_1')=P_2'$ and $T_{\tau/2}(P_1'')=P_2''$.
The automorphism $(T_{\tau/2})_{\wF}$ of $\wF$ induced by $T_{\tau/2}$ 
satisfies ($\gamma \alpha_{2ubA}$).
Since $T_{\tau/2}^{-1}=T_{\tau/2}$, we have $T_{\tau/2}^*(\omega_1)=1/\omega_1$
by Lemma \ref{Lem0101No2} and (\ref{actsonform}). 
Therefore 
the element $\widetilde{\omega}$ is 
a $\bH$-vertical vector with respect to $T_{\tau/2}$ with the eigenvalue $1/2$.
Hence $\whd_{\cH}(\gamma \alpha_{2ub}^{[1]})=1/2$.

\medskip

({\it Step 2}) \quad 
We consider the cases ($\gamma \alpha_{4a}^{[k]}$) and ($\gamma \alpha_{4b}^{[k]}$).
Let $\cE_{i}$ be the elliptic curve with period $i=\sqrt{-1}$.
Let $P_1'(z=0)$, 
$P_1''(z=1/2+i/2)$,
$P_2'(z=1/2)$ and 
$P_2''(z=i/2)$ be the 2-torsion points on $\cE_{i}$.
Let  $\wF$ be the stable curve of genus $3$ with two nodes $P_j$ ($j=1,2$), 
where $P_j$ is given by the identification of $P_j'$ and $P_j''$.
The involution 
$$
\iota:\cE_{i} \ni z \longmapsto -z+\frac{1}{2}+\frac{i}{2} \in \cE_i
$$
interchanges $P_j'$ and $P_j''$ ($j=1,2$), and fixes the points 
$Q_1(z=1/4+i/4)$, 
$Q_2(z=1/4+3i/4)$,
$Q_3(z=3/4+i/4)$ and 
$Q_4(z=3/4+3i/4)$.
The induced involution $\iota_{\wF}$ of $\iota$ on $\wF$ 
is nothing but the hyperelliptic involution.
First we consider the automorphism of order $4$ 
\begin{equation}
\label{Eqizmap}
\mu_0:\cE_{i} \ni z \longmapsto iz \in \cE_i, 
\end{equation}
which fixes $P_1'$ and $P_1''$, and also interchanges $P_2'$ and $P_2''$.
The induced automorphism $(\mu_0)_{\wF}$ of $\mu_0$ on $\wF$ has the 
total valency ($\gamma \alpha_{4aA}$).
We similarly consider $V$ and $\omega_j(z)$ 
as in (\ref{EqVectSp}), (\ref{EqOmegai}) for period $\tau=i$.
Since $\mu_0^{-1}(z)=-iz$ and $\iota^{-1}=\iota$, 
we easily have 
\begin{gather*}
\mu_0^* \left( \omega_2(z)dz^2 \right)=i\omega_3(z)dz^2, \:\:
\mu_0^* \left( \omega_3(z)dz^2 \right)=i\omega_2(z)dz^2, \\
\iota^* \left( \omega_2(z)dz^2 \right)=\frac{dz^2}{\omega_2(z)}, \:\:\:\:
\iota^* \left( \omega_3(z)dz^2 \right)=-\frac{dz^2}{\omega_3(z)}, 
\:\:\:\:\:\:\:\:\:
\end{gather*}
by Lemmata \ref{Lem0101No3} and \ref{Lem0101No2}. 
Then the element 
\begin{equation}
\label{Eq4AIelt}
\widetilde{\omega}
=\sum_{j=0}^{3}(i)^j(\mu_0^*)^j 
\left( \big( \omega_2(z)-\frac{1}{\omega_2(z)} \big) dz^2 \right) 
=2\left( \omega_2(z)-\frac{1}{\omega_2(z)} -
\omega_3(z)-\frac{1}{\omega_3(z)} 
\right)dz^2 \: \in \:V
\end{equation}
satisfies  $\mu_0^*(\widetilde{\omega})=-i\widetilde{\omega}$ and 
$\iota^*(\widetilde{\omega})=-\widetilde{\omega}$, i.e.
$\widetilde{\omega}$ 
a $\bH$-vertical vector for  $\mu_0$ with the eigenvalue $\be(3/4)$.
Hence $\whd_{\cH}(\gamma \alpha_{4a}^{[k]})=\{ k/4 \rangle$.

Next we consider the automorphism of order $4$ 
\begin{equation}
\label{Eqizmapg1}
\mu_1:\cE_{i} \ni z \longmapsto iz+\frac{1}{2} \in \cE_i, 
\end{equation}
which cyclically permutes 
$P_1' \mapsto P_2' \mapsto  P_1'' \mapsto P_2' \mapsto P_1'$, 
fixes $Q_1$ and $Q_4$ and also permutes $Q_2$ and $Q_3$.
The induced automorphism $(\mu_1)_{\wF}$ of $\mu_1$ on $\wF$ has the 
monodromy data ($\gamma \alpha_{4b}$).
We similarly have 
$\mu_1^* \left( \omega_2(z)dz^2 \right)=-i\omega_3(z)dz^2$ and 
$\mu_1^* \left( \omega_3(z)dz^2 \right)=(i/\omega_2(z))dz^2$.
Then the element
\begin{equation*}
\label{Eq4AIIelt}
\widetilde{\omega}_1
=\sum_{j=0}^{3}(-i)^j(\mu_1^*)^j 
\left( \big( \omega_2(z)-\frac{1}{\omega_2(z)} \big) dz^2 \right) 
=2\left( \omega_2(z)-\frac{1}{\omega_2(z)} -
\omega_3(z)-\frac{1}{\omega_3(z)} 
\right)dz^2 \: \in \:V
\end{equation*}
satisfies $\mu_1^*(\widetilde{\omega}_1)=i\widetilde{\omega}_1$ 
and $\iota^*(\widetilde{\omega}_1) = - \widetilde{\omega}_1$.
Thus $\widetilde{\omega}_1$ is 
a $\bH$-vertical vector for  $\mu_1$ with the eigenvalue $\be(1/4)$.
Hence $\whd_{\cH}(\gamma \alpha_{4b}^{[k]})= \{ 3k/4 \rangle $.
\qed

\subsection{The case type $A_0$}
\label{SubsecTypeA0}

In this subsection, 
we assume that $f$ 
is of type $A_0$.
The normalization $\hF$ of $\wF$ is a rational curve such that 
the total valency is one of the following six cases by \cite[Th.1.8]{I2004}, 
\cite[p.206]{AI}:

\noindent ($\gamma s_{1}=\gamma s_{6}^0$) {\rm Id}, \ 
($\gamma s_{6}$) 
${\rm Amp}(P_1, P_2,P_3), 
(P_1', P_2', P_3', P_1'', P_2'', P_3''), 
1/6+5/6+((1))$, \\
($\gamma s_{6}^2$) $(P_1, P_2,P_3), 
1/3+2/3+((1))+((1))$, \\
($\gamma s_{6}^3$) ${\rm Amp}(P_1, P_2, P_3), 
1/2+1/2+((1))+((1))+((1))$, \\
($\gamma s_{2a}$) ${\rm Amp}(P_1), (P_2, P_3), 
1/2+1/2+((1))+((1))+((1))$, \\
($\gamma s_{2b}$) $(P_1 \:{\rm fixed}), 
(P_2, P_3), 
((1/2))+((1/2))+((1))+((1))$.

Figure VI are illustrations of 
the lifted actions to $\whF \cong \bP^1$ in these cases.

\begin{figure}[h]

\setlength{\unitlength}{0.70mm}
\begin{picture}(200,50)(0,0)

\begingroup
\linethickness{1.8pt}
\multiput(35,28)(40,0){5}{\circle{30}} 
\multiput(35,36)(40,0){5}{\circle{1}} 
\multiput(27,36)(40,0){5}{\circle{1}} 
\multiput(43,36)(40,0){5}{\circle{1}} 
\multiput(35,22)(40,0){5}{\circle{1}} 
\multiput(27,22)(40,0){5}{\circle{1}} 
\multiput(43,22)(40,0){5}{\circle{1}} 
\endgroup
\put(32,3){\makebox(6,6)[b]{$(\gamma s_{6})$}} 
\put(72,3){\makebox(6,6)[b]{$(\gamma s_{6}^2)$}} 
\put(112,3){\makebox(6,6)[b]{$(\gamma s_{6}^3)$}} 
\put(152,3){\makebox(6,6)[b]{$(\gamma s_{2a})$}} 
\put(192,3){\makebox(6,6)[b]{$(\gamma s_{2b})$}} 

\multiput(107,36)(8,0){3}{\line(0,-1){14}} 
\multiput(107,22)(8,0){3}{\line(-1,1){2}}
\multiput(107,22)(8,0){3}{\line(1,1){2}} 
\multiput(107,36)(8,0){3}{\line(-1,-1){2}}
\multiput(107,36)(8,0){3}{\line(1,-1){2}} 
\multiput(108.5,29.5)(8,0){2}{\line(1,-1){2}} 
\multiput(108.5,27.5)(8,0){2}{\line(1,1){2}} 
\put(109.8,24.8){\makebox(6,6)[b]{$\frac{1}{2}$}} 
\put(117.8,24.8){\makebox(6,6)[b]{$\frac{1}{2}$}} 

\multiput(147,22)(40,0){2}{\line(1,0){8}} 
\multiput(147,36)(40,0){2}{\line(1,0){8}} 
\multiput(155,22)(40,0){2}{\line(-1,1){2}}
\multiput(155,36)(40,0){2}{\line(-1,1){2}}
\multiput(155,22)(40,0){2}{\line(-1,-1){2}}   
\multiput(155,36)(40,0){2}{\line(-1,-1){2}}
\multiput(147,22)(40,0){2}{\line(1,1){2}}
\multiput(147,36)(40,0){2}{\line(1,1){2}}
\multiput(147,22)(40,0){2}{\line(1,-1){2}}   
\multiput(147,36)(40,0){2}{\line(1,-1){2}} 
\put(163,36){\line(0,-1){14}} 
\put(163,22){\line(1,1){2}}  
\put(163,22){\line(-1,1){2}} 
\put(163,36){\line(1,-1){2}}  
\put(163,36){\line(-1,-1){2}} 
\multiput(145,29)(10,0){2}{\line(1,-1){2}} 
\multiput(145,27)(10,0){2}{\line(1,1){2}} 
\put(146.5,25){\makebox(6,6)[b]{$\frac{1}{2}$}} 
\put(156.5,25){\makebox(6,6)[b]{$\frac{1}{2}$}} 

\put(203.0,21){\makebox(6,6)[b]{$\frac{1}{2}$}} 
\put(196.5,32){\makebox(6,6)[b]{$\frac{1}{2}$}} 
\cbezier(204,35.5)(205,31)(201,31)(201.5,34.8)
\put(201.5,34.8){\line(-1,-1){1.5}}
\put(201.5,34.8){\line(2,-1){1.8}} 
\cbezier(204,21.5)(205,17)(201,17)(201.5,20.8)
\put(201.5,20.8){\line(-1,-1){1.5}}
\put(201.5,20.8){\line(2,-1){1.8}} 

\multiput(35,22)(40,0){2}{\line(1,0){8}} 
\multiput(35,36)(40,0){2}{\line(1,0){8}} 
\multiput(27,22)(40,0){2}{\line(1,0){8}} 
\multiput(27,36)(40,0){2}{\line(1,0){8}}
\multiput(43,22)(40,0){2}{\line(-1,1){2}}
\multiput(43,36)(40,0){2}{\line(-1,1){2}} 
\multiput(43,22)(40,0){2}{\line(-1,-1){2}}
\multiput(43,36)(40,0){2}{\line(-1,-1){2}} 
\multiput(35,22)(40,0){2}{\line(-1,1){2}}
\multiput(35,36)(40,0){2}{\line(-1,1){2}} 
\multiput(35,22)(40,0){2}{\line(-1,-1){2}}
\multiput(35,36)(40,0){2}{\line(-1,-1){2}} 
\put(27,22){\line(5,4){16}}
\put(27,22){\line(1,3){1.2}}
\put(27,22){\line(3,1){4}} 
\cbezier(27,36)(23,45)(60,42)(43,22)
\put(27,36){\line(-1,1){2}}
\put(27,36){\line(1,1){2}} 
\multiput(24.5,30)(14,0){2}{\line(1,-1){2}} 
\multiput(24.5,28)(14,0){2}{\line(1,1){2}} 
\put(26,26){\makebox(6,6)[b]{$\frac{1}{6}$}} 
\put(40,25.5){\makebox(6,6)[b]{$\frac{5}{6}$}} 

\cbezier(67,36)(62,42)(88,42)(83,36)
\put(67,36){\line(-1,1){2}}
\put(67,36){\line(1,1){2}} 
\cbezier(67,22)(62,15)(88,15)(83,22)
\put(67,22){\line(-1,-1){2}}
\put(67,22){\line(1,-1){2}} 
\multiput(67,29)(12,0){2}{\line(1,-1){2}} 
\multiput(67,27)(12,0){2}{\line(1,1){2}} 
\put(68.5,25){\makebox(6,6)[b]{$\frac{1}{3}$}} 
\put(81,25){\makebox(6,6)[b]{$\frac{2}{3}$}} 
\put(15,35){\makebox(6,6)[b]{$P_1'$}} 
\put(48.5,35){\makebox(6,6)[b]{$P_3'$}} 
\put(13,18){\makebox(6,6)[b]{$P_1''$}} 
\put(50,18){\makebox(6,6)[b]{$P_3''$}} 
\put(32.3,14){\makebox(6,6)[b]{$P_2''$}} 
\put(32.4,44){\makebox(6,6)[b]{$P_2'$}}  
\put(7,27){\makebox(6,6)[b]{$\whF$}}

\end{picture}

\begin{center}
[Figure VI] \ The lifted action to  $\whF \cong \bP^1$ for the type $A_0$
\end{center}

\end{figure}

We consider 
local power degenerations with $\wD=\wF$ of the  above ones and their $\whd_{\cH}$'s.

\begin{prop}
\label{PropA0}
Assume  $f$ is of type $A_0$. Then 
the classification of leading hyperelliptic degrees are the following:
$$
\whd_{\cH}(\gamma s_{6}^{[k]})=\left\{ \frac{k}{2} \right\rangle \:\:(0 \leq k \leq 3), 
\:\:\: \whd_{\cH}(\gamma s_{2a}^{[1]})=1, \:\:\:\:
\whd_{\cH}(\gamma s_{2b}^{[1]})=\frac{1}{2}.
$$
\end{prop}

{\it Proof} \quad 
Let $P_i$ ($1 \leq i \leq 3$) be the nodes of $\wF$, 
and $P_i', P_i''$ be the pre-image of $P_i$ on $\hF$ 
via the normalization.
Let $\iota_{\wF}: \wF \rightarrow \wF$ be the hyperelliptic involution.
Since each $P_i$ is of type $\eta_0$, 
it follows from Lemma \ref{Lem0101No1} that the torsion sheaf 
$\tau_{P_i}$ is $\iota_{\wF}^*$-invariant.
Therefore an $\cH$-vertical element is contained in 
$V=H^0(\hF, 2K_{\hF}+\sum_{i=1}^3 (P_i'+P_i''))$.
Let $z$ be an inhomogeneous coordinate of $\hF \cong \bP^1$.
We choose a special complex structure on $\hF$ so that 
the lifting automorphism $\iota_{\hF}:\hF \rightarrow \hF$ 
of $\iota_{\wF}$ is given by 
$z \mapsto -z$, and 
the coordinates of the pre-images of nodes are given by 
$P_1'(z=1)$, $P_1''(z=-1)$, $P_2'(z=\be(1/6))$, $P_2''(z=\be(5/6))$,
$P_3'(z=\be(1/3))$, 
$P_3''(z=\be(2/3))$.
We define an automorphism $\mu_0:\hF \rightarrow \hF$ for each case as follows:

(i) ($\gamma s_{6}^{[k]}$): 
We define $\mu_0:z \mapsto \be(1/6)z$.
Then $\mu_0$ permutes $P_1',P_2',P_3',P_1'',P_2'',P_3''$
cyclically by this order, fixes $z=0$ with valency $1/6$ and also fixes $z=\infty$ 
with valency $5/6$ so that 
the induced automorphism $(\mu_0)_{\wF}:\wF \rightarrow \wF$ satisfies 
the condition ($\gamma s_{6}$).
Then we easily obtain that the element 
$$
\ww=\sum_{i=0}^{5} \frac{dz^{\otimes 2}}{\prod_{j=0}^4 
\left( z-\be((i+j)/6) \right)} \in V
$$
is a $\bH$-vertical vector for $\mu_0$ with the eigenvalue $1/2$.
Thus we have 
 $\whd_{\cH}(\gamma s_{6}^{[k]})=\{ k/2 \rangle$.

(ii) ($\gamma s_{2a}^{[1]}$): 
We define $\mu_0: z \mapsto -1/z$.
Then $(\mu_0)_{\wF}$ satisfies 
($\gamma s_{2a}$).
The element 
\begin{equation*}
\label{EqA0xv4ww}
\ww=\frac{ dz^{\otimes 2}}{(z-\be(1/6))(z-\be(1/3))(z-1)(z+1)} \in V
\end{equation*}
is a $\bH$-vertical vector 
with the eigenvalue $1$.
Thus we obtain $\whd_{\cH}(\gamma s_{2a}^{[1]})=1$.

(iii) ($\gamma s_{2b}^{[1]}$): 
We define $\mu_0: z \mapsto 1/z$.
Then $(\mu_0)_{\wF}$ satisfies 
($\gamma s_{2b}$).
The element 
\begin{equation*}
\label{EqA0xv4ww}
\ww=\frac{ dz^{\otimes 2}}{(z-\be(1/6))(z-\be(1/3))(z-1)(z+1)} 
-\frac{ dz^{\otimes 2}}{(z-\be(5/6))(z-\be(2/3))(z-1)(z+1)} 
\in V
\end{equation*}
is a $\bH$-vertical vector for $\mu_0$ with the eigenvalue $1/2$.
Thus we obtain $\whd_{\cH}(\gamma s_{2b}^{[1]})=1/2$.
\qed


\subsection{The case of series $\overline{B}$}
\label{secSeriesB}

In this subsection, 
we assume that $f$ 
is one of the type in series  $\overline{B}$.
Then $\wF$ has a decomposition $\wF=F^{(1)}+F^{(2)}$ such that 
$F^{(i)}$ is a one-pointed stable curve of genus $i$ and the node 
$P=F^{(1)} \cap F^{(2)}$ of $\wF$ is  type $\delta_1$.
Let $\delta^{(i)}/\lambda^{(i)}$ ($i=1, 2$) be the co-valency at $P$ 
on the bank of $F^{(i)}$ of the automorphism 
$\mu_0:\wF \rightarrow \wF$.

\begin{prop}
\label{PropB1}
Under the above assumption, we suppose that $P$ is fixed by 
$\mu_0$. Then 
$$
\whd_{\cH}(f)=\frac{\delta^{(2)}}{\lambda^{(2)}}.
$$
\end{prop}

{\it Proof} \quad 
Let $\iota_{\wF}:\wF \rightarrow \wF$ be the hyperelliptic involution, 
and 
$\iota_{F^{(i)}}=\iota_{\wF}|_{F^{(i)}}:F^{(i)} \rightarrow F^{(i)}$ ($i=1,2$) be 
the restriction.
Then $\iota_{F^{(i)}}$ itself is the hyperelliptic involution of 
stable curve $F^{(i)}$  of genus $i$ such that $P$ is a  ramification point 
for $\iota_{F^{(i)}}$.
We consider the natural inclusion
\begin{equation}
\label{Eqtwovecinc}
V_1 \oplus V_2 \hookrightarrow V, \:\:\:{\rm where} \:\:\:
V_i=H^0(F^{(i)}, \omega_{F^{(i)}} \otimes \Omega_{F^{(i)}}^1), \:\:
V=H^0(\wF, \omega_{\wF} \otimes \Omega_{\wF}^1).
\end{equation}
Since ${\rm dim}V-{\rm dim}V_1-{\rm dim}V_2=6-1-3=2$, 
the quotient vector space $V/(V_1 \oplus V_2)$ has dimension $2$.
We can choose a linear basis of $V/(V_1 \oplus V_2)$ as follows.

Let $F^{(2)}_1$ be the irreducible component of $F^{(2)}$ which 
contains the point $P$, and $\hF^{(2)}_1$ be its normalization.
Let $\bP_1$ and $\bP_2$ be the divisor on 
$\hF^{(1)}$ (normalization of $F^{(1)}$) and $\hF^{(2)}_1$ which are 
the pull back of nodes of $F^{(1)}$ and $F^{(2)}$ respectively
($\bP_i$ may be empty).

We apply the exact sequence (\ref{dualfundamentalseq}) to each of 
$V$, $V_1$, $V_2$, and compare with them.
Then the torsion part of $V$ is the direct sum of the torsion parts of $V_1$ and $V_2$ 
plus $\tau_P$.
The variable part of $V$ is obtained from 
the direct sum of variable parts of $V_1 \oplus V_2$ 
by substituting 
$H^0(\hF^{(1)}, 2K_{\hF^{(1)}}+\bP_1) \oplus 
H^0(\hF^{(2)}_1, 2K_{\hF^{(2)}_1}+\bP_2)$ 
and then adding 
$H^0(\hF^{(1)}, 2K_{\hF^{(1)}}+P+\bP_1) \oplus $ $
H^0(\hF^{(2)}_1, 2K_{\hF^{(2)}_1}+P+\bP_2)$.
Since $F^{(1)}$ is of genus $1$, we have
$H^0(\hF^{(1)}, 2K_{\hF^{(1)}}+P+\bP_1) \cong H^0(\hF^{(1)}, 2K_{\hF^{(1)}}+\bP_1)$.
Moreover, since the co-kernel of the natural injective map 
$\hat{i}:H^0(\hF^{(2)}_1, 2K_{\hF^{(2)}_1}+\bP_2) \rightarrow H^0(\hF^{(2)}_1, 2K_{\hF^{(2)}_1}+P+\bP_2)$ has $1$-dimensional, 
there exists an element in the complement 
$$
\ww \in H^0(\hF^{(2)}_1, 2K_{\hF^{(2)}_1}+P+\bP_2) 
\setminus \hat{i} \left( H^0(\hF^{(2)}_1, 2K_{\hF^{(2)}_1}+\bP_2) \right)
$$ 
such that 
$$
V /(V_1 \oplus V_2) \cong  \bC \tau_P \oplus \bC \ww.
$$
Since $V_i$ is $\iota_{F^{(i)}}$-invariant for $i=1,2$, 
$V_1 \oplus V_2$ is $\iota_{\wF}$-invariant.
Moreover $\tau_P$ is $\iota_{\wF}$-invariant by Lemma \ref{Lem0101No1}.
Hence $\ww$ should be a $\cH$-vertical element.
We may assume that $\ww$ is an eigenvector for $\mu_0$-action.
The lifting of $\mu_0$-action to $\hF^{(2)}_1$ has order $\lambda^{(2)}$, 
because $P$ is a fixed point.
Therefore it follows from Proposition \ref{eigenspaceformula} and a similar argument 
in the proof of Proposition \ref{nonseplefmulthyp} that 
the eigen-value of $\ww$ for this action is $\be(-\delta^{(2)}/\lambda^{(2)})$.
Hence the assersion follows from Proposition \ref{propHDAS}.
\qed

\bigskip

Next, for each class of $B_{21}, B_{20}, B_{11}, B_{10}, B_{00}, 
C_{111}, C_{110}, C_{101}, C_{010}, C_{000}$  
(see \cite[Lemma 3.2]{AI}) of Series $\overline{B}$, we determine the value $\delta^{(2)}/\lambda^{(2)}$ 
in Proposition \ref{PropB1} $^{(*)}$.
\footnote{(*) \ 
Although the stable curve of type $C$ has two nodes of type $\delta_1$, 
there is no confusion to apply Proposition \ref{PropB1}.
Because the co-valencies at them coincide with each other.}

We first determine the monodromy data with hyperelliptic realization.

(1) Class $B_{2\ell}$ ($\ell=0,1$): \ 
The component $F^{(2)}$ of $\wF$ is a smooth curve of genus $2$.
Since $\mu_0$ is compatible with $\iota_{\whF}$, the point $P$ is 
a Weierstrass point of the curve $F^{(2)}$.
Therefore, by using Lemma \ref{genustwoonebasket},  the dTV
on one-pointed genus two curve $(F^{(2)}, P)$ 
should be one of the power of 
\begin{equation}
\label{Eqgenus2one}
\beta_{10i}={\bf \frac{1}{10}}+\frac{2}{5}+\frac{1}{2}, \:\:\:\:
\beta_{8i}={\bf \frac{1}{8}}+\frac{3}{8}+\frac{1}{2}, \:\:\:\:
\end{equation}
where the valencies written by bold-face 
are attached to the bank of node $P$.
Note that the symbol ``{\it i}" in $\beta_{10i}$ and $\beta_{8i}$ means that they belong to 
the ``one-pointed" dTV as we explained at the beginning of this section.

\begin{remark}
\label{RemtwoHNR}
The baskets generated by ${\bf 1/6}+1/6+2/3$ and ${\bf 1/5}+1/5+3/5$ as dressed total valencies 
on $F^{(2)}$ have  no hyperelliptic realization of genus $3$.

In fact, the total valency $1/6+1/6+2/3$ of genus 2 is 
only realizable (modulo isomorphism) by the automorphism $x \mapsto \be(1/6)x, \:y \mapsto y$ 
on the curve $y^2=x^6-1$ (see \S2.5) such that $(x,y)=(0,\sqrt{-1}), (0, -\sqrt{-1})$ 
are the fixed points of valency $1/6$. Since these are not Weierstrass points, they cannot be 
the support of the node $P$ on $\wF$.

The total valency $1/5+1/5+3/5$ is 
only realizable by the automorphism $x \mapsto \be(1/5)x$, $y \mapsto y$ 
on the curve $y^2=x^5-1$ such that $(x,y)=(0,\sqrt{-1}), (0, -\sqrt{-1})$ 
are the fixed points of valency $1/5$. These are also not Weierstrass points.

These points are missing  in Ishizaka's argument 
for the case $B_{2i}$ in \cite[Th.1.8]{I2004}.
\end{remark}

Now let ($\beta_{ji} \cdot *$) be the monodormy data of $f$ such that 
dTV on  $(F^{(2)}, P)$ coincides with  $\beta_{ji}$ 
($j=10,8$) 
and dTV on  $(F^{(1)}, P)$ is arbitrary, 
and let $f_{(\beta_{ji} \cdot *)}^{[k]}$ be the $k$-th 
local power degeneration with $\wD=F^{(2)}$.
Then a degeneration $f$ of type $B_{2\ell}$ has 
hyperelliptic realization if and only if $f$ is one of 
$f_{(\beta_{ji} \cdot *)}^{[k]}$ for $j=10, 8$.

(2) Class $B_{1\ell}$ ($\ell=0,1$): \ 
The component $F^{(2)}$ has a non-separated node $Q$ such that 
the normalization $\whF^{(2)}$ of $F^{(2)}$ 
is a smooth elliptic curve.
We consider the dTV
\begin{equation*}
\beta \alpha_{6i}={\bf \frac{1}{6}}+ \big( \big( \frac{1}{3} \big) \big)_{{\rm amp}} 
+\frac{1}{2}
\end{equation*}
on $(F^{(2)}, P)$ where ${\bf 1/6}$ is attached to the bank of $P$ and $((1/3))$ is 
attached to the bank of non-separated amphidrome node $Q$ on $F^{(2)}$.
Let ($\beta \alpha_{6i} \cdot *$) be the monodromy data of $f$ such that 
dTV at $(F^{(2)}, P)$ coincides with  $\beta  \alpha_{6i}$,  
and $f_{(\beta \alpha_{6i} \cdot *)}^{[k]}$ be the $k$-th 
local power degeneration with $\wD=F^{(2)}$.
By \cite[Th.1.8]{I2004}, a degeneration $f$ of type $B_{1\ell}$ has 
hyperelliptic realization if and only if $f$ is of type 
$f_{(\beta  \alpha_{6i} \cdot *)}^{[k]}$.
In fact, the power $\beta  \alpha_{6i}^k$ ($1 \leq k \leq 6$) generate 
all the members in \cite[p.205 (vii)]{AI} except for 
(vii4), (vii7), (vii8) which have not hyperelliptic realization 
by \cite[Th.1.8]{I2004}.

By using the similar notations, the desired local power degenerations 
for other cases are as follows.

(3) Class $B_{0\ell}$ ($\ell=0,1$): \ 
By using dTV's in \cite[p.206 (xiv)]{AI}, we have
\begin{equation*}
f_{(\beta s_{4i} \cdot *)}^{[k]}; \:\:\:\:
\beta s_{4i}={\bf \frac{1}{4}}+ \frac{3}{4} + \big( \big( 1 \big) \big)_{{\rm amp}}.
\end{equation*}

(4) Class $C_{\ell m1}$ ($0 \leq \ell, m \leq 1$): \ 
The node $P$ on $F^{(2)}$ exists on the component $v_3$ 
of graph (C) in Figure I (in \S2.2).
By using  dTV  of two-pointed elliptic curve in \cite[p.205 (v)]{AI} at $v_3$ such that 
dTV's of other components are arbitrary possible ones, 
we have local power degenerations 
\begin{equation*}
f_{(\alpha_{4aii} \cdot *)}^{[k]};\:\:\:\:
\alpha_{4aii}={\bf \frac{1}{4}}+ {\bf \frac{1}{4}}+\frac{1}{2}.
\end{equation*}

(5) Class $C_{\ell m0}$ ($0 \leq \ell, m \leq 1$): \ 
By  using  dTV of two-pointed nodal elliptic curve in \cite[p.206 (xii)]{AI}
at $v_3$ similarly as above, we have 
\begin{equation*}
f_{(\alpha s_{2aii} \cdot *)}^{[k]}; \:\:\:\:
\alpha s_{2aii}={\bf \frac{1}{2}}+ {\bf \frac{1}{2}}+\big( \big( 1 \big) \big)_{{\rm amp}}.
\end{equation*}

\begin{prop}
\label{CorSeriesBfixed}
Assume  $f$ is in Series $\overline{B}$ such that $P$ is fixed by $\mu_0$. Then 
the classification of leading hyperelliptic degrees are the following:
\begin{align*}
\whd_{\cH}((\beta_{10i} \cdot *)^{[k]})=\frac{k}{10} 
\:\:\:(1 \leq k \leq 10), \:\:\:
&\whd_{\cH}((\beta_{8i} \cdot *)^{[k]})=\frac{k}{8} \:\:(1 \leq k \leq 8),\:\: \\
\whd_{\cH}((\beta \alpha_{6i} \cdot *)^{[k]}) \:
=\frac{k}{6} \:\:\:(1 \leq k \leq 6),\:\:\:\:
&\whd_{\cH}((\beta s_{4i} \cdot *)^{[k]}) =
\frac{k}{4} \:\:\:(1 \leq k \leq 4),\:\:\\
\whd_{\cH}((\alpha_{4ii} \cdot *)^{[k]})=
\frac{k}{4} \:\:\:(1 \leq k \leq 4),\:\:\:\:\:\:
&\whd_{\cH}((\alpha s_{2aii} \cdot *)^{[k]})
=\frac{k}{2} \:\:(1 \leq k \leq 2).
\end{align*}
\end{prop}

{\it Proof} \quad Clear from Proposition \ref{PropB1} 
and Proposition \ref{relpowerupperfrac}.
\qed

\bigskip

Next we assume that $P$ is not fixed by $\mu_0$.
This case occur only when $f$ is of type $C$, i.e. 
$\wF$ has a decomposition 
$\wF=\sum_{i=1}^3 F^{(i)}$ where each $F^{(i)}$ is a stable curve of 
genus $1$, and has two nodes $P_1=F^{(1)} \cap F^{(2)}$ 
and $P_2=F^{(2)} \cap F^{(3)}$ of type $\delta_2$ 
such that $\mu_0$ interchanges $F^{(1)}$ and $F^{(3)}$.
Moreover one of the followings occur
(\cite[Th.~1.8]{I2004}, \cite[pp.205,206]{AI}):

\noindent (I) $(F^{(2)},P_1,P_2)$ is a two-pointed smooth elliptic curve whose 
dTV is one of 

($\alpha_{4bii}$) 1/4+1/4+ {\bf 1/2},\ \ 
($\alpha_{4bii}^3$) 3/4+3/4+ {\bf 1/2},\ \ 
($\alpha_{2bii}$) 1/2+1/2+1/2+1/2+ {\bf 1},

($\alpha_{2uii}$) unramified double cover 

\noindent (II) $(F^{(2)},P_1,P_2)$ is a two-pointed nodal elliptic curve 
with a node $P_3$ inside  $F^{(2)}$ whose 
dTV is one of 

($\alpha s_{2bii}$) ${\rm Amp}\{ P_3 \}, (P_1, P_2), 
1/2+1/2+((1))_{{\rm amp}}+1$, 

($\alpha s_{2cii}$) $(P_1, P_2), 
((1/2))+((1/2))+{\bf 1}$.

\noindent 
Note that ($\alpha_{2bii}$) is different from ($\alpha_{4bii}^2$), 
because ($\alpha_{2bii}$) interchanges $P_1$ and $P_2$ while 
($\alpha_{4bii}^2$) fixes $P_1$ and $P_2$.

We consider 
local power degenerations with $\wD=\wF^{(2)}$ 
of the   above ones and their $\whd_{\cH}$'s.

\begin{prop}
\label{PropB2}
Assume  $f$ is in Series $\overline{B}$ such that $P$ is not fixed by $\mu_0$. Then 
the classification of leading hyperelliptic degrees are the following:
\begin{align*}
\whd_{\cH}((\alpha_{4bii} \cdot *)^{[k]})=&\left\{ \frac{3k}{4} \right\rangle
\:\:(k=1,3),
\:\:\:\:
\whd_{\cH}((\alpha_{2bii} \cdot *)^{[1]})=1,\\
\whd_{\cH}((\alpha_{2uii} \cdot *)^{[1]})=&\frac{1}{2}, \:\:\:
\whd_{\cH}((\alpha s_{2bii} \cdot *)^{[1]})=1, \:\:\:
\whd_{\cH}((\alpha s_{2cii} \cdot *)^{[1]})=\frac{1}{2}.
\end{align*}
\end{prop}

{\it Proof} \quad 
({\it Step 1}) \ We consider the case ($\alpha_{4bii} \cdot *$).
By the similar argument as in the proof of Prop.~\ref{PropB1}, 
we may assume that the $\bH$-vertical vector $\ww$ is contaiend in 
$H^0(F^{(2)},2K_{F^{(2)}}+P_1+P_2) 
\setminus  H^0(F^{(2)},2K_{F^{(2)}})$.
We will choose $\ww$ as follows.

We identify $F^{(2)}$ as an elliptic curve $\cE_i$ 
in (\ref{Eqelliptic}), and let 
$P_1(z=1/2)$,\ $P_2(z=i/2)$,\ $Q_1(z=0)$,\ $Q_2(z=1/2+i/2)$ 
be the $2$-torsion points on $F^{(2)}$.
We consider an automorphism
\begin{equation}
\label{EqB2}
\mu_0: F^{(2)} \in z \longrightarrow iz \in F^{(2)}.
\end{equation}
Then $Q_1$, $Q_2$ are fixed points for $\mu_0$ with the co-valency $1/4$ 
and $P_1$, $P_2$ are fixed points for $\mu_0^2$, i.e. $\mu_0$ 
satisfies the condition ($\alpha_{4bii}$).
The restriction to $F^{(2)}$ of the hyperelliptic involution of $\wF$ is given 
by $\iota=\mu_0^2:z \mapsto -z$.
Since $(\Theta_{00})=Q_2$,\ $(\Theta_{01})=P_1$,\ $(\Theta_{10})=P_2$,\ 
$(\Theta_{11})=Q_1$ by (\ref{zerotheta}), 
it follows from  Lemmata \ref{Lem0101No2} and \ref{Lem0101No3} that the element 
$$
\ww=\frac{\Theta_{00}(z) \Theta_{11}(z)}{\Theta_{01}(z) \Theta_{10}(z)} 
\cdot dz^2 \: \in H^0(F^{(2)},2K_{F^{(2)}}+P_1+P_2)
$$
satisfies $\mu_0^*(\ww)=i\ww$ and $\tau^*(\ww)=-\ww$, 
i.e. $\ww$ is a $\bH$-vertical vector with the eigenvalue $\be(1/4)$.
Hence we have 
$\whd_{\cH}((\alpha_{4bii} \cdot *)^{[k]})=\left\{ 3k/4 \right\rangle$. 

({\it Step 2}) \ We consider the case ($\alpha_{2bii} \cdot *$).
Let $F^{(2)}$ be an elliptic curve $\cE_{\tau}$, and we set 
$P_1=\{ z=0 \}$ and  $P_2=\{ z=1/2+\tau/2 \}$.
We may assume that the restriction of hyperelliptic involution of $\wF$ to $F^{(2)}$ 
is given by $\iota|_{F^{(2)}}:z \mapsto -z$, 
and the restriction of the automorphism of $\wF$ to $F^{(2)}$ is give by 
$\mu_0: z \mapsto -z+1/2+\tau/2$.
Then the element 
\begin{equation}
\label{Eq2CIIww}
\ww=\frac{\Theta_{10}(z) \Theta_{01}(z)}{\Theta_{00}(z) \Theta_{11}(z)} 
\cdot dz^2 \: \in H^0(F^{(2)},2K_{F^{(2)}}+P_1+P_2)
\end{equation}
satisfies $(\mu_0)^*(\ww)=\ww$ and $(\iota|_{F^{(2)}})^*(\ww)=-\ww$ 
by Lemma \ref{Lem0101No2}.
Therefore $\ww$ induces an $\bH$-vertical vector with the eigenvalue $1$. 
Thus we have 
$\whd_{\cH}((\alpha_{2bii} \cdot *)^{[1]})=1$. 

({\it Step 3}) \ We consider the case ($\alpha_{2uii} \cdot *$).
Assume that $F^{(2)}$, $P_1$, $P_2$ and $\iota|_{F^{(2)}}$ are as same as in Step 2.
Then  the map $\mu_0: z \mapsto z+1/2+\tau/2$ induces the condition ($\alpha_{2uii}$), 
and the element $\ww$ in (\ref{Eq2CIIww}) satisfies $(\mu_0)^*(\ww)=-\ww$.
Thus we have 
$\whd_{\cH}((\alpha_{2uii} \cdot *)^{[1]})=1/2$.

({\it Step 4}) \ Let $\hF^{(2)} \cong \bP^1$ be the normalization of $F^{(2)}$ 
such that $P_3', P_3''$ are the pre-image of node $P_3$ on $F^{(2)}$.
We fix an inhomogeneous coordinate $z$ of $\hF^{(2)}$ such that 
the lift of hyperelliptic involution of $\wF$ is given by 
$\iota_{\hF^{(2)}}: z \rightarrow -z$.
We set 
$P_1(z=0)$,\ $P_2(z=\infty)$,\ $P_3'(z=1)$,\ 
$P_3''(z=-1)$.
We will choose an $\bH$-vertical vector $\ww$ in 
$V=H^0(\hF^{(2)},2K_{\hF^{(2)}}+P_1+P_2+P_3'+P_3'')$ for each case as follows:

{\rm (i)} ($\alpha s_{2bii} \cdot *$): We consider 
the automorphism of $\hF^{(2)}$ defined by 
$\mu_0:z \longmapsto -1/z$.
Then $\mu_0$ interchanges $P_1$ and $P_2$, and also $P_3'$ and $P_3''$ respectively 
so that $\mu_0$ induces the condition ($\alpha s_{2bii}$).
The differential form  
\begin{equation}
\label{Eqs2ciielt}
\ww=\frac{dz^{\otimes 2}}{z(z+1)(z-1)} 
\end{equation}
has poles of order $1$ at $P_1, P_2, P_3', P_3''$, and is considered as an element 
of $V$. 
Moreover we have $\mu_0^*(\ww)=\ww$ and $\tau^*(\ww)=-\ww$, i.e. 
$\ww$ is a $\bH$-vertical vector for $\mu_0$ with the eigenvalue $1$.
Hence we have $\whd_{\cH}((\alpha s_{2bii} \cdot *)^{[1]})=1$.

{\rm (ii)} ($\alpha s_{2cii} \cdot *$): We consider 
the automorphism of $\hF^{(2)}$ defined by 
$\mu_0:z \longmapsto 1/z$.
Then $\mu_0$ interchanges $P_1$ and $P_2$, fixes $P_3'$ and $P_3''$ 
so that $\mu_0$ induces the condition ($\alpha s_{2cii}$).
The same differential form  $\ww \in V$ as in (\ref{Eqs2ciielt})
satisfies $\mu_0^*(\ww)=-\ww$, i.e. 
$\ww$ is a $\bH$-vertical vector for $\mu_0$ with the eigenvalue $\be(1/2)$.
Hence we have $\whd_{\cH}((\alpha s_{2cii} \cdot *)^{[1]})=1/2$.
\qed


\subsection{Automorphisms of 2-pointed stable curves of genus 1}
\label{secAut2pointedgenus1}

In this subsection, as a preparation for the  subsection \ref{secSeriesE}, 
we discuss  the following five types of  2-pointed hyperelliptic stable curves of genus 1 
$(C^{[j]};Q_1, Q_2)$ ($1 \leq j \leq 5$) in  Figure VII and the classification of automorphisms 
$\varphi^{[j]}:C^{[j]} \rightarrow C^{[j]}$ such that 

[Type I] $\varphi^{[j]}$ preserves $Q_1$ and $Q_2$, or

[Type II] $\varphi^{[j]}$ interchanges $Q_1$ and $Q_2$.

\noindent We discuss for each of $1 \leq j \leq 5$ in the following {\bf I} $\sim$ {\bf V} 
respectively.


\begin{figure}[h]
\setlength{\unitlength}{0.8mm}
\begin{picture}(200,90)(0,23)

\begingroup
\linethickness{1.8pt}
\cbezier(8,80)(9,95)(49,95)(50,80)
\cbezier(8,80)(9,65)(49,65)(50,80)
\cbezier(23,80)(24,85)(34, 85)(35,80)
\cbezier(23,80)(24,75)(34, 75)(35,80)
\endgroup
\put(0,78){\makebox(6,6)[b]{$P_3$}} 
\put(16,78){\makebox(6,6)[b]{$P_2$}} 
\put(36,78){\makebox(6,6)[b]{$P_1$}} 
\put(52,78){\makebox(6,6)[b]{$P_0$}} 
\put(31,85){\makebox(6,6)[b]{$Q_1$}} 
\put(31,70){\makebox(6,6)[b]{$Q_2$}} 
\put(28,61){\makebox(6,6)[b]{$C^{[1]}$}} 
\put(7,81){\line(1,-1){2}} 
\put(7,79){\line(1,1){2}}
\put(22,81){\line(1,-1){2}} 
\put(22,79){\line(1,1){2}}
\put(34,81){\line(1,-1){2}} 
\put(34,79){\line(1,1){2}}
\put(49,81){\line(1,-1){2}} 
\put(49,79){\line(1,1){2}}
\put(28,89){\line(1,-1){2}} 
\put(28,87){\line(1,1){2}}
\put(28,73){\line(1,-1){2}} 
\put(28,71){\line(1,1){2}}
\cbezier(55,87)(62,86)(62,72)(55,71)
\put(55,70.7){\vector(-1,-1){0}}
\put(61,75.5){\makebox(6,6)[b]{$\iota^{[1]}$}}

\begingroup
\linethickness{1.8pt}
\cbezier(72,80)(73,95)(103,95)(104,80)
\cbezier(72,80)(73,65)(103,65)(104,80)
\cbezier(92,80)(93,86)(103,86)(104,80)
\cbezier(92,80)(93,74)(103,74)(104,80)
\endgroup
\put(71,81){\line(1,-1){2}} 
\put(71,79){\line(1,1){2}}
\put(91,81){\line(1,-1){2}} 
\put(91,79){\line(1,1){2}}
\put(103,81){\line(1,-1){2}} 
\put(103,79){\line(1,1){2}}
\put(73,78){\makebox(6,6)[b]{$P_0$}} 
\put(85,78){\makebox(6,6)[b]{$P_{\infty}$}} 
\put(105,78){\makebox(6,6)[b]{$P_1$}} 
\put(80,88){\line(1,-1){2}} 
\put(80,86){\line(1,1){2}}
\put(80,74){\line(1,-1){2}} 
\put(80,72){\line(1,1){2}}
\put(83,85){\makebox(6,6)[b]{$Q_1$}} 
\put(83,71){\makebox(6,6)[b]{$Q_2$}} 
\put(86,60.5){\makebox(6,6)[b]{$C^{[2]}$}} 
\cbezier(108,87)(115,86)(115,72)(108,71)
\put(108,70.7){\vector(-1,-1){0}}
\put(114,75){\makebox(6,6)[b]{$\iota^{[2]}$}}

\begingroup
\linethickness{1.8pt}
\cbezier(128,80)(129,95)(153,95)(154,80)
\cbezier(128,80)(129,65)(153,65)(154,80)
\cbezier(137.5,80)(138.5,85)(143.5,85)(144.5,80)
\cbezier(137.5,80)(138.5,75)(143.5,75)(144.5,80)
\cbezier(154,80)(155,95)(177,95)(178,80)
\cbezier(154,80)(155,65)(177,65)(178,80)
\endgroup
\put(127,81){\line(1,-1){2}} 
\put(127,79){\line(1,1){2}}
\put(136.5,81){\line(1,-1){2}} 
\put(136.5,79){\line(1,1){2}}
\put(143.5,81){\line(1,-1){2}} 
\put(143.5,79){\line(1,1){2}}
\put(153,81){\line(1,-1){2}} 
\put(153,79){\line(1,1){2}}
\put(177,81){\line(1,-1){2}} 
\put(177,79){\line(1,1){2}}
\put(165,87){\line(1,-1){2}} 
\put(165,85){\line(1,1){2}}
\put(165,75){\line(1,-1){2}} 
\put(165,73){\line(1,1){2}}
\put(121,80){\makebox(6,6)[b]{$P_{\infty}$}} 
\put(131,78){\makebox(6,6)[b]{$P_2$}} 
\put(145,78){\makebox(6,6)[b]{$P_1$}} 
\put(155,78){\makebox(6,6)[b]{$P_0$}} 
\put(180,78){\makebox(6,6)[b]{$P_{\infty}'$}} 
\put(168,82){\makebox(6,6)[b]{$Q_1$}} 
\put(168,72){\makebox(6,6)[b]{$Q_2$}}
\put(152,61.5){\makebox(6,6)[b]{$C^{[3]}$}} 
\cbezier(185,87)(192,86)(192,72)(185,71)
\put(185,70.7){\vector(-1,-1){0}}
\put(191,75){\makebox(6,6)[b]{$\iota^{[3]}$}}
\put(174.5,64.5){\makebox(6,6)[b]{$C^{[3]}_1$}} 
\put(127,64){\makebox(6,6)[b]{$C^{[3]}_2$}}

\begingroup
\linethickness{1.8pt}
\cbezier(30,43)(31,58)(55,58)(56,43)
\cbezier(30,43)(31,28)(55,28)(56,43)
\cbezier(30,43)(31,48)(40,48)(41,43)
\cbezier(30,43)(31,38)(40,38)(41,43)
\cbezier(56,43)(57,58)(79,58)(80,43)
\cbezier(56,43)(57,28)(79,28)(80,43)
\endgroup
\put(29,44){\line(1,-1){2}} 
\put(29,42){\line(1,1){2}}
\put(40,44){\line(1,-1){2}} 
\put(40,42){\line(1,1){2}}
\put(55,44){\line(1,-1){2}} 
\put(55,42){\line(1,1){2}}
\put(79,44){\line(1,-1){2}} 
\put(79,42){\line(1,1){2}}
\put(67,49.5){\line(1,-1){2}} 
\put(67,47.5){\line(1,1){2}}
\put(67,37.5){\line(1,-1){2}} 
\put(67,35.5){\line(1,1){2}}
\put(22,41){\makebox(6,6)[b]{$P_1$}} 
\put(43,41){\makebox(6,6)[b]{$P_{\infty}$}} 
\put(57,41){\makebox(6,6)[b]{$P_0$}} 
\put(82,40.5){\makebox(6,6)[b]{$P_{\infty}'$}} 
\put(70,45){\makebox(6,6)[b]{$Q_1$}} 
\put(70,35){\makebox(6,6)[b]{$Q_2$}} 
\put(53.5,25.5){\makebox(6,6)[b]{$C^{[4]}$}} 
\cbezier(87,50)(94,49)(94,37)(87,36)
\put(87,35.7){\vector(-1,-1){0}}
\put(93,40.3){\makebox(6,6)[b]{$\iota^{[4]}$}}
\put(76,28.5){\makebox(6,6)[b]{$C^{[4]}_1$}} 
\put(25.5,29){\makebox(6,6)[b]{$C^{[4]}_2$}} 

\begingroup
\linethickness{1.8pt}
\cbezier(117,47)(118,56.5)(156,56.5)(157,47)
\cbezier(117,47)(118,44.5)(120,44)(122,43)
\cbezier(122,43)(128.5,44)(130,46)(130,46)
\cbezier(152,43)(154,44)(156,44.5)(157,47)
\cbezier(152,43)(145.5,44)(144,46)(144,46)
\cbezier(130,46)(133,48)(141,48)(144,46)
\endgroup

\begingroup
\linethickness{1.8pt}
\cbezier(117,39)(118,29.5)(156,29.5)(157,39)
\cbezier(117,39)(118,42)(120,43)(122,43)
\cbezier(122,43)(128.5,42)(129,40)(130,40)
\cbezier(152,43)(154,43.5)(156.3,41.5)(157,39)
\cbezier(152,43)(145.5,42)(143,39)(144,40)
\cbezier(130,40)(133,38)(141,38)(144,40)
\endgroup
\put(121,44){\line(1,-1){2}} 
\put(121,42){\line(1,1){2}}
\put(151,44){\line(1,-1){2}} 
\put(151,42){\line(1,1){2}}
\put(135,52){\line(1,-1){2}} 
\put(135,50){\line(1,1){2}}
\put(135,36){\line(1,-1){2}} 
\put(135,34){\line(1,1){2}}
\put(120,44.5){\makebox(6,6)[b]{$P_0$}} 
\put(148.8,44.8){\makebox(6,6)[b]{$P_{\infty}$}}
\put(138,48){\makebox(6,6)[b]{$Q_1$}} 
\put(138,33){\makebox(6,6)[b]{$Q_2$}}
\put(136,24.5){\makebox(6,6)[b]{$C^{[5]}$}} 
\cbezier(159,50)(166,49)(166,37)(159,36)
\put(159,35.7){\vector(-1,-1){0}}
\put(165.5,40.3){\makebox(6,6)[b]{$\iota^{[5]}$}} 
\put(110.5,46.5){\makebox(6,6)[b]{$C^{[5]}_1$}} 
\put(110.5,29.3){\makebox(6,6)[b]{$C^{[5]}_2$}} 

\end{picture}

\begin{center}
[Figure VII] \ Stable curves $C^{[j]}$ ($1 \leq j \leq 5$) of genus 1 with two marked points $Q_1$ and $Q_2$.\\ 
Each of $P_i, P_i'$ ($i=0,1,2,3, \infty$) is a  fixed point for hyperelliptic involution $\iota^{[j]}$.

\end{center}

\end{figure}

{\bf I.}  \ Let $C^{[1]}$ be an elliptic curve of period $\tau$; 
$C^{[1]} \cong \bC/(\bZ + \tau \bZ)$.
Let $z$ be a global coordinate of $C^{[1]}$, i.e. a coordinate of the universal cover $\bC$.
We set $Q_1=\{ z=c_0 \}$ and $Q_2=\{ z=-c_0 \}$ for $c_0 \in \bC^*=\bC \setminus \{ 0 \}$,  and 
the hyperelliptic involution $\iota_{C^{[1]}}:C^{[1]} \rightarrow C^{[1]}$ is given by 
$z \mapsto -z$. 
Then $\iota_{C^{[1]}}$ has four fixed points $P_0, P_1, P_2, P_3$ 
which are 2-torsion points and also satisfies $\iota_{C^{[1]}}(Q_1)=Q_2$.
For small disc neighborhoods $U_{Q_1}=\{ |z-c_0| < \epsilon \}$ of $Q_1$ and 
$U_{Q_2}=\{ |z+c_0| < \epsilon \}$ of $Q_2$, 
we define local coordinates by $x_1=z-c_0$ on $U_{Q_1}$, and 
by $x_2=z+c_0$ on $U_{Q_2}$.
Then the restrictions of hyperelliptic involution 
$\iota_{C^{[1]}}|_{U_{Q_1}}: U_{Q_1} \rightarrow U_{Q_2}$ 
and $\iota_{C^{[2]}}|_{U_{Q_2}}: U_{Q_2} \rightarrow U_{Q_1}$ 
are given by 
\begin{equation}
\label{EqreshypI}
\iota_{C^{[1]}}: x_1 \longmapsto x_2=-x_1, \:\: x_2 \longmapsto x_1=-x_2.
\end{equation}
By using the dressed total valencies in \cite[p.205(v)]{AI}, 
the classification of automorphisms of $(C^{[1]};Q_1, Q_2)$ of types I and II are as follows, 
where the valencies written in boldface are attached to $Q_1, Q_2$:

\medskip

\noindent 
[Type I] ($\alpha_{1ii}$) Identity, \:($\alpha_{3aii}$) {\bf 1/3}+{\bf 1/3}+1/3, 
\:($\alpha_{3aii}^2$) {\bf 2/3}+{\bf 2/3}+2/3, \\
($\alpha_{4aii}$) {\bf 1/4}+{\bf 1/4}+1/2, 
\:($\alpha_{4aii}^2$) {\bf 1/2}+{\bf 1/2}+1/2+1/2, 
\:($\alpha_{4aii}^3$) {\bf 3/4}+{\bf 3/4}+1/2,

\noindent 
[Type II] \:($\alpha_{6bii}$) 1/6+{\bf 1/3}+1/2, \:($\alpha_{6bii}^5$) 5/6+{\bf 2/3}+1/2, 
\:($\alpha_{4bii}$) 1/4+1/4+{\bf 1/2}, \\ ($\alpha_{2bii}$) 1/2+1/2+1/2+1/2+{\bf 1}, 
\:($\alpha_{4bii}^3$) 3/4+3/4+{\bf 1/2}, 
\:($\alpha_{2uii}$) translation by half period.

\medskip

Note that these data are also used 
for the analysis of class C in \S \ref{secSeriesB}.

In order to realize these automorphisms, we should choose special period $\tau$ (with complex multiplications) 
and special positions for $Q_1$ and $Q_2$ in many cases.
For later use, we discuss these points for automorphisms of Type II as follows:

{\rm (i)} \: ($\alpha_{6bii}^k$)  for $k=1,5$ occur if and only if 
$\tau=\be(1/3)$, $Q_1=\{ z=(1/\sqrt{3})\be(1/6) \}$, $Q_2=\{ z=(2/\sqrt{3})\be(1/6) \}$ 
and the corresponding automorphism is given by 
$\varphi_k: z \mapsto \be(k/6)z$.
By using the local coordinates $x_1=z-(1/\sqrt{3})\be(1/6)$ on $U_{Q_1}$ and 
$x_2=z-(2/\sqrt{3})\be(1/6)$ on $U_{Q_2}$, 
the restriction map of $\varphi_1^k$ on ${U_{Q_1} \cup U_{Q_2}}$ is given by 
\begin{equation}
\label{Eqres6eii}
\varphi_k|_{U_{Q_1} \cup U_{Q_2}}: x_1 \longmapsto x_2=\be(k/6)x_1, \:\: x_2 \longmapsto x_1=\be(1/6)x_2.
\end{equation}
Note that this map is well-defined modulo $\bZ+\be(1/6)\bZ$.

{\rm (ii)} \: ($\alpha_{4bii}^k$)  for $k=1,3$ occur if and only if 
$\tau=\be(1/4)$, $Q_1=\{ z=1/2 \}$, $Q_2=\{ z=\sqrt{-1}/2 \}$ 
and the automorphism is 
$z \mapsto \be(k/4)z$.
By the similar local coordinates $x_i$ on $U_{Q_i}$ ($i=1,2$), 
the restriction  map on ${U_{Q_1} \cup U_{Q_2}}$ is given by 
\begin{equation}
\label{Eqres4eii}
 x_1 \longmapsto x_2=\be(k/4)x_1, \:\: x_2 \longmapsto x_1=\be(1/4)x_2.
\end{equation}

{\rm (iii)} \: ($\alpha_{2bii}$) and ($\alpha_{2uii}$) occur 
for any period $\tau$.
($\alpha_{2bii}$) coincides with the hyperelliptic involution which we already described.
($\alpha_{2uii}$) is given by the translation of half period, for instance $z \mapsto z+1/2$, 
and locally near $Q_1$ and $Q_2$ given by 
\begin{equation}
\label{Eqres2eiitr}
x_1 \longmapsto x_2=x_1, \:\: x_2 \longmapsto x_1=x_2.
\end{equation}

{\bf II.}  \:Let $C^{[2]}$ be an irreducible stable curve with a node $P_1$, and 
$\tau:\whC^{[2]} \rightarrow C^{[2]}$ be the normalization.
Let $z$ be the inhomogeneous coordinate of $\tau:\whC^{[2]} \cong \bP^1$ 
such that the pre-images $\{ P_1^{(1)}, P_1^{(2)} \}=\tau^{-1}(P)$ are defined by $z=\pm 1$, 
and $Q_1, Q_2$ are defined by $z=\pm c_0$ ($c_0 \not= 0,1$) respectively.
The lift of the hyperelliptic involution 
$\hat{\tau}_{C^{[2]}}:\whC^{[2]} \rightarrow \whC^{[2]}$ 
is given by $z \mapsto -z$.
By the local coordinates $x_1=z-c_0$ and $x_2=z+c_0$ around $Q_1$ and $Q_2$ respectively, 
the map $\hat{\tau}_{C^{[2]}}$ is locally given by 
\begin{equation}
\label{EqresIIhyp}
 x_1 \longmapsto x_2=-x_1, \:\: x_2 \longmapsto x_1=-x_2.
\end{equation}
The automorphisms of $(C^{[2]};Q_1, Q_2)$ are classified as follows (\cite[p.206(xii)]{AI}), 
where the valencies with  double parentheses are attached to $P$: 

\medskip

\noindent 
[Type I] ($\alpha s_{1ii}$) Id, ($\alpha s_{2aii}$) ${\bf 1/2}+{\bf 1/2}+((1))_{{\rm amp}}$, \:

\noindent 
[Type II] ($\alpha s_{2bii}$) $1/2+1/2+((1))_{{\rm amp}}+{\bf 1}$, \: 
($\alpha s_{2cii}$) $((1/2))+((1/2))+{\bf 1}$. \: 

\medskip

\noindent 
The automorphisms of Type II are given as follows.

{\rm (i)} ($\alpha s_{2bii}$) is the data of   hyperelliptic involution of $C^{[2]}$.

{\rm (ii)} ($\alpha s_{2cii}$) is induced 
from the automorphism of $\whC^{[2]}$ given by 
$z \mapsto 1/z$ such that $P_1'=\{ z=\sqrt{-1} \}$ and $P_1''=\{ z=-\sqrt{-1} \}$.
Let $x_1=z-1$ and $x_2'=(1/z)+1$ be the local coordinates of $Q_1$ and $Q_2$ respectively.
Then this map is locally given by
\begin{equation}
\label{Eqress2eiib}
x_1 \longmapsto x_2'=x_1, \:\: x_2' \longmapsto x_1=x_2'.
\end{equation}

{\bf III.} \  Let $C^{[3]}$ be a stable curve consisting  of a rational component $C^{[3]}_1$ and 
a smooth elliptic component $C^{[3]}_2$
with $C^{[3]}_1 \cap C^{[3]}_2 =P_0$ (a node) such that 
both  $Q_1$ and $Q_2$ are sit on $C^{[3]}_1$.
Let $z_1$ be a homogeneous coordinate of $C^{[3]}_1 \cong \bP^1$, and 
$z_2$ be a global coordinate of $C^{[3]}_2$ as in {\bf I}.
The hyperelliptic involution $\iota_{C^{[3]}}$ is given by 
$z_1 \rightarrow -z_1, \:z_2 \rightarrow -z_2$ 
so that $Q_1 = \{ z_1=c_0 \}$ and $Q_2 = \{ z_1=-c_0 \}$ for $c_0 \not=0$.
By using local coordinates $x_1=z_1-c_0$ and $x_2=z_1+c_0$ near $Q_1$ and $Q_2$ respectively, 
the map $\iota_{C^{[3]}}$
 is locally given as same as in (\ref{EqreshypI}).
 The automorphisms $\varphi:C^{[3]} \rightarrow C^{[3]}$ are classified as follows:
 
\medskip

\noindent 
[Type I] ($s_{1iii*}$) The restriction $\varphi|_{C^{[3]}_1}$ is trivial, and 
$\varphi|_{C^{[3]}_2}$ is one of the list in \cite[p.204(iv)]{AI}.

\noindent 
[Type II] ($s_{2aiii*}$) $\varphi|_{C^{[3]}_1}$ is given by  $1/2+1/2+((1))_{{\rm amp}}+{\bf 1}$, 
and $\varphi|_{C^{[3]}_2}$ is one of \cite[p.204(iv)]{AI}.

\medskip

{\bf IV.} \: The curve $C^{[4]}$ consists of a rational component $C^{[4]}_1$ and 
a component $C^{[4]}_2$ with a non-separated node $P_1$ such that 
$C^{[4]}_1 \cap C^{[4]}_2 =P_0$ (a separated node).
Both $Q_1$ and $Q_2$ are sit on $C^{[4]}_1$.
The definitions and properties of $\iota_{C^{[4]}}$, $x_1, x_2$ and the automorphisms of Types I and 
II are essentially same as those of $C^{[4]}$ except for $\varphi|_{C^{[4]}_2}$, i.e. 
that is one of the list in \cite[p.206(xi)]{AI}.
We use the same symbols ($s_{1iii*}$) and ($s_{2aiii*}$) for these automorphisms.

\medskip

{\bf V.}  \: The curve $C^{[5]}$ consists of 
two rational components $C^{[5]}_i$ ($i=1,2$) with 
$C^{[5]}_1 \cap C^{[5]}_2=\{ P_0, P_{\infty} \}$ (two nodes) 
such that $Q_i$ sits on $C^{[5]}_i$.
Let $z_i$ be an inhomogeneous coordinate on $C^{[5]}_i \cong \bP^1$ such that 
$P_0$ (resp. $P_{\infty}$) is defined by $z_i=0$ (resp. $z_i=\infty$) on each of 
$C^{[5]}_i$ for $i=1,2$.
The hyperelliptic involution $\iota_{C^{[5]}}$ is given by 
$z_1 \rightarrow -z_1, \:z_2 \rightarrow -z_2$ 
so that $Q_1 = \{ z_1=c_0 \}$ and $Q_2 = \{ z_1=-c_0 \}$ for $c_0 \not=0$, 
and is locally near $Q_1$ and $Q_2$ given by the same manner as in (\ref{EqreshypI}).
The automorphisms are classifies as follows:

\medskip

\noindent 
[Type I]  ($s_{1iii2}$) ${\rm Id}$, \  i.e. $\varphi$ fixes both of $C^{[5]}_1$ and $C^{[5]}_2$ 
with total valency ${\rm Id}=s_{1iii}$,

\noindent  ($s_{2biii2}$) ${\bf 1/2}+1/2+((1))_{P_0, P_{\infty}}$, \ 
i.e. $\varphi$ fixes both of them 
with total valency $s_{2biii}$.

\noindent 
[Type II] 
($s_{1iii}^{\star}$) ${\rm Id}$, \  i.e. the  hyperelliptic involution of $C^{[5]}$, 

\noindent 
($s_{2biii}^{\star}$) ${\bf 1/2}+1/2+((1))$ \ i.e. $\varphi$ interchanges $C^{[5]}_1$ and $C^{[5]}_2$, 
$P_0$ and $P_{\infty}$ such that $\varphi^2=s_{2biii}$.

\medskip

Note that ($s_{2biii}^{\star}$) is realized by $\varphi:z_1 \mapsto z_2=1/z_1, \: 
z_2 \mapsto z_1=1/z_2$ and 
$Q_1= \{ z_1=\sqrt{-1} \}$, $Q_2= \{ z_2=-\sqrt{-1} \}$.
By using the similar local coordinates near $Q_1$ and $Q_2$ as in the case ($\alpha s_{2bii}$) of {\bf II}, 
$\varphi$ is locally given by the same manner as in 
(\ref{Eqress2eiib}).

Now we define the following.

\begin{definition}
\label{Deftopcov}
Let $\varphi:(C^{[j]};Q_1, Q_2) \rightarrow (C^{[j]};Q_1, Q_2)$ be 
an automorphism of type II of an 2-pointed stable curve of genus 1.
If there exist local coordinates $x_i$ on $U_{Q_i}$ ($i=1,2$) with 
$U_{Q_1} \cap U_{Q_2} = \emptyset$ such that $\varphi$ is locally given by
$$
\varphi|_{U_{Q_1} \cup U_{Q_2}} : \:
x_1 \longmapsto x_2=\be \left( \big( \frac{\delta}{\lambda} \big)^{{\rm top}} \right) x_1, \:\:\:
x_2 \longmapsto x_1=\be \left( \big( \frac{\delta}{\lambda} \big)^{{\rm top}} \right) x_2
$$
for some $0 \leq (\delta/\lambda)^{{\rm top}} <1$, then we call 
$ (\delta/\lambda)^{{\rm top}}$ the {\em top covalency} of $\varphi$.
\end{definition}

This notion is clearly well-defined.
In this situation, the co-valency $(\delta/\lambda)_Q$ 
at $Q=Q_1, Q_2$ have the relation 
$$
2\big( \frac{\delta}{\lambda} \big)^{{\rm top}} \equiv \big( \frac{\delta}{\lambda} \big)_Q \:\:\:\:\:\:
({\rm mod} \:1), 
$$
or equivalently we have $(\delta/\lambda)^{{\rm top}}=(1/2) \left( (\delta/\lambda)_Q +\epsilon \right)$
for $\epsilon=0$ or $1$.
 In order to determine the value $\epsilon$, an explicit discussion for $\varphi$ should be needed, 
 which we already have done in {\bf I} $\sim$ {\bf V}.
 Then the proof of the following Lemma is straightforward from 
 (\ref{EqreshypI}) $\sim$ (\ref{Eqress2eiib}).

\begin{lemma}
\label{Lemtopcov}
For automorphisms of type II of 2-pointed curves of genus 1
in {\bf I} $\sim$ {\bf V}, their  top 
co-valencies $(\delta/\lambda)^{{\rm top}}$ are as follows:

\medskip

\noindent 
\begin{tabular}{|c||c|c|c|c|c|c|c|c|} 
\hline
curve & \multicolumn{3}{|c|}{${\bf I}$} & 
\multicolumn{2}{|c|}{${\bf II}$} &
\multicolumn{1}{|c|}{${\bf III, IV}$} &
\multicolumn{2}{|c|}{${\bf V}$}
\\ \hline
auto. &  
$\alpha_{6bii}^k, \:k=1,5$ & 
$\alpha_{4bii}^k, \:1 \leq k \leq 3$ & 
$\alpha_{2uii}$ & 
$\alpha s_{2bii}$ &
$\alpha s_{2cii}$ &
$s_{2iii*}$ &
$s_{1iii}^{\star}$ &
$s_{2biii}^{\star}$ 
\\ \hline
$\big( \frac{\delta}{\lambda} \big)^{{\rm top}}$ &
$\frac{k}{6}$ &
$\frac{k}{4}$ &
$0$ &
$\frac{1}{2}$  &
$0$ &
$\frac{1}{2}$ &
$\frac{1}{2}$ &
$0$ 
\\ \hline \hline
\end{tabular}
\end{lemma}


\subsection{The case of series $\overline{E}$}
\label{secSeriesE}

In this subsection, 
we assume  that $f$ 
is one of the type in series  $\overline{E}$.
Then $\wF$ has a decomposition into two two-pointed stable curves of genus $1$ as 
\begin{equation}
\label{EqdecompE}
\wF=F^{(1)}+F^{(2)}, \:\:\:\:F^{(1)} \cap F^{(2)}=\{ Q_1, Q_2 \}
\end{equation}
where ($F^{(i)};Q_1, Q_2$) ($i=1,2$) are ones of 
($C^{[j]};Q_1, Q_2$) ($1 \leq j \leq 5$) in \S \ref{secAut2pointedgenus1}, and 
$Q_1$ and $Q_2$ are a pair of nodes of type $\eta_1$.
If $(F^{(1)};Q_1, Q_2)=(C^{[j_1]};Q_1, Q_2)$ and 
 $(F^{(2)};Q_1, Q_2)=(C^{[j_2]};Q_1, Q_2)$, then we symbolically express the type of $\wF$ as 
$\{ C^{[j_1]}:=:C^{[j_2]} \}$.
Then by using the notations in \cite[Lemma 3.2]{AI}, the stable curve $\wF$ are classified 
into the following 15 types; \ \ \ 
($E_{1,1}$) $\{ C^{[1]}:=:C^{[1]} \}$, \ \ 
($E_{1,0}$) $\{ C^{[1]}:=:C^{[2]} \}$, \  \ 
($E_{0,0}$) $\{ C^{[2]}:=:C^{[2]} \}$, \\
($F_{1,1}$) $\{ C^{[3]}:=:C^{[3]} \}$, \ 
($F_{1,0}$) $\{ C^{[3]}:=:C^{[4]} \}$, \ 
($F_{0,0}$) $\{ C^{[4]}:=:C^{[4]} \}$, \ 
($G_{1,1}$) $\{ C^{[1]}:=:C^{[3]} \}$, \ 
($G_{0,1}$) $\{ C^{[1]}:=:C^{[4]} \}$, \ 
($G_{1,0}$) $\{ C^{[2]}:=:C^{[3]} \}$, \ 
($G_{0,0}$) $\{ C^{[2]}:=:C^{[4]} \}$, \ 
($J_{1}$) $\{ C^{[1]}:=:C^{[5]} \}$, \ 
($J_{0}$) $\{ C^{[2]}:=:C^{[5]} \}$, \ 
($K_{1}$) $\{ C^{[3]}:=:C^{[5]} \}$, \ 
($K_{0}$) $\{ C^{[4]}:=:C^{[5]} \}$, \ 
($N$) $\{ C^{[5]}:=:C^{[5]} \}$.

\medskip

The restriction $\iota_{\wF}|_{F^{(i)}}$ ($i=1,2$)
of the  hyperelliptic involution of $\wF$ to
each component  $F^{(i)}$ coincides with the hyperelliptic involution described in 
\S \ref{secAut2pointedgenus1}.
Therefore it follows from (\ref{EqreshypI}), (\ref{EqresIIhyp}) and so on that there exists 
local parameters ($x_i, y_i$) with  $x_iy_i=0$ near $Q_i$ such that $\iota_{\wF}$ is locally 
given by
\begin{equation}
\label{EqhypFtildeloc}
\iota_{\wF}: x_1 \longmapsto x_2=-x_1, \: 
x_2 \longmapsto x_1=-x_2, \: 
y_1 \longmapsto y_2=-y_1, \: 
y_2 \longmapsto y_1=-y_2. 
\end{equation}
Let $e_i$ be the generator of the torsion sheaf $\tau_{Q_i}$ as in (\ref{Eq0101No1}), i.e. 
\begin{equation}
\label{EqtorQi}
e_i=\frac{y_idx_i^{\otimes 2}}{x_i}=\frac{x_idy_i^{\otimes 2}}{y_i}. 
\end{equation}
It follows from (\ref{EqhypFtildeloc}) and (\ref{EqtorQi}) that 
$(\iota_{\wF})^*(e_1)=e_2$ and $(\iota_{\wF})^*(e_2)=e_1$.
Hence the element 
\begin{equation}
\label{Eqomegaimp}
\omega:=e_1-e_2 \in \tau_{Q_1} \oplus \tau_{Q_2}
\end{equation}
satisfies $(\iota_{\wF})^*(\omega)=-\omega$. 
Especially $\omega$ is not $(\iota_{\wF})^*$-invariant.
We will use $\omega$ many times in the following calculations.
Now let $\mu_0:\wF \rightarrow \wF$ be the induced automorphism.
We classify them into the following types (Ia), (Ib), (IIa) and (IIb).

\noindent (I) $\mu_0$ fixes $Q_1$ and $Q_2$. Moreover\\
\quad (Ia) $\mu_0$ fixes  $F^{(1)}$ and $F^{(2)}$, or 
\ (Ib) $\mu_0$ interchanges $F^{(1)}$ and $F^{(2)}$.\\
(II) $\mu_0$ interchanges $Q_1$ and $Q_2$. Moreover\\
\quad (IIa) $\mu_0$ fixes  $F^{(1)}$ and $F^{(2)}$, or 
\  (IIb) $\mu_0$ interchanges $F^{(1)}$ and $F^{(2)}$.

\medskip

First we consider the types (Ia),(Ib) and (IIb).
By the classification \cite[Prop.~3.8]{AI} for each type, the covalencies of both banks of $Q_1$  and $Q_2$ 
coincide with 
each other respectively, which are denoted by $\delta^{(1)}_{Q}/\lambda^{(1)}_{Q}$ and 
$\delta^{(2)}_{Q}/\lambda^{(2)}_{Q}$.
Moreover in the case  (Ib) or (IIb), we further have 
$\delta^{(1)}_{Q}/\lambda^{(1)}_{Q}=\delta^{(2)}_{Q}/\lambda^{(2)}_{Q}$, 
which is denoted by $\delta_{Q}/\lambda_{Q}$.

\begin{lemma}
\label{LemmaE}
For any mixed degeneration $f$ in Series $\overline{E}$ such that the corresponding automorphism $\mu_0$ is 
in the class {\rm (Ia)}, {\rm (Ib)} or {\rm (IIb)}, we have 
$$
{\rm (Ia)} \:\: \whd_{\cH}(f)
=\left\{  \frac{\delta^{(1)}_{Q}}{\lambda^{(1)}_{Q}} 
+ \frac{\delta^{(2)}_{Q}}{\lambda^{(2)}_{Q}} \right\rangle, \:\:\:\:
{\rm (Ib)} \:\:
\whd_{\cH}(f)=\left\{ \frac{\delta_{Q}}{\lambda_{Q}} \right\rangle,  
\:\:\:\:
{\rm (IIb)} \:\:
\whd_{\cH}(f)=\left\{ \frac{\delta_{Q}}{\lambda_{Q}} +\frac{1}{2} \right\rangle. 
$$
\end{lemma}

{\it Proof} \quad  {\rm (Ia)}:
For the sake of brevity, we write $\delta^{(1)}_Q/\lambda^{(1)}_Q=\delta^{(1)}/\lambda^{(1)}$ and so on.
Since $\mu_0$ locally acts as 
$x_i \mapsto \be(\delta^{(1)}/\lambda^{(1)})x_i$, 
$y_i \mapsto \be(\delta^{(2)}/\lambda^{(2)})y_i$, 
we have
\begin{equation}
\label{EqEtypeIproof}
\mu_0^*(e_i)=\mu_0^* \left( \frac{y_idx_i^{\otimes 2}}{x_i} \right) 
=\frac{\be(-\delta^{(2)}/\lambda^{(2)})y_i \cdot \be(-2\delta^{(1)}/\lambda^{(1)})dx_i^{\otimes 2}}
{\be(-\delta^{(1)}/\lambda^{(1)})x_i}
=\be(-\delta^{(1)}/\lambda^{(1)}-\delta^{(2)}/\lambda^{(2)})e_i.
\end{equation}
Therefore we have $\mu_0^*(\omega)=\be(-\delta^{(1)}/\lambda^{(1)}-\delta^{(2)}/\lambda^{(2)})\omega$, i.e. 
$\omega$ is a $\cH$-vertical vector with the eigenvalue
$-\delta^{(1)}/\lambda^{(1)}-\delta^{(2)}/\lambda^{(2)}$. 
Hence we obtain the assertion.

{\rm (Ib)}: 
Since the map $\mu_0$ is locally given by
$x_i \mapsto y_i=\be(\delta/2\lambda)x_i$, 
$y_i \mapsto x_i=\be(\delta/2\lambda)y_i$, 
we similarly have 
$\mu_0^*(e_i)=\be(-\delta/\lambda)e_i$  for $i=1,2$.
Thus we have $\mu_0^*(\omega)=\be(-\delta/\lambda)\omega$.
Hence we obtain the assertion.

{\rm (IIb)}: In this case, 
$\mu_0$ is locally given by 
$x_1 \mapsto y_2=\pm \be(\delta/2\lambda)x_1$, 
$y_2 \mapsto \pm x_1=\be(\delta/2\lambda)y_2$, 
$x_2 \mapsto y_1=\pm \be(\delta/2\lambda)x_2$ and 
$y_1 \mapsto \pm x_2=\be(\delta/2\lambda)y_1$, 
we  have 
$\mu_0^*(e_1)=\be(-\delta/\lambda)e_2$ and 
$\mu_0^*(e_2)=\be(-\delta/\lambda)e_1$.
Thus we have $\mu_0^*(\omega)=-\be(-\delta/\lambda)\omega
=\be(-\delta/\lambda-1/2)\omega$.
Hence we obtain the assertion.
\qed

\bigskip

We discuss for each type more precisely.
If  $\mu_0$ is of type {\rm (Ia)}, 
then the total valencies ${\rm tv}^{(i)}_{{\rm I}}$ at the component $F^{(i)}$ of $\wF$ is one of the list 
of that of type I given  in \S \ref{secAut2pointedgenus1}.
We symbolically write this data  by $({\rm tv}^{(1)}_{{\rm I}} \cdot {\rm tv}^{(2)}_{{\rm I}})$. 
For instance, in the case $J_1$, 
the total valency of $F^{(1)} \simeq C^{[1]}$ is one of 
$\alpha_{3aii}^{k_1}$ ($0 \leq k_1 \leq 3$) and $\alpha_{4aii}^{k_1}$ ($0 \leq k_1 \leq 4$) 
($k_1=0$ corresponds to {\rm Id}) in the list of type I of {\bf I} in \S \ref{secAut2pointedgenus1},  
and the total valency of $F^{(2)} \simeq C^{[5]}$ is $s_{2biii2}^{k_2}$ ($0 \leq k_2 \leq 1$) 
in that of {\bf V}, consequently these data are written by 
$(\alpha_{3aii}^{k_1}  \cdot s_{2biii2}^{k_2})$ and 
$(\alpha_{4aii}^{k_1}  \cdot s_{2biii2}^{k_2})$.
The range of powers of integers (e.g.~$0 \leq k_1 \leq 3$ etc.) are 
omitted.$^{(*)}$
\footnote{ (*) Note that, for instance, if one consider $k_1$-th power of monodromy 
$\alpha_{3aii}^{k_1}$ for arbitrary non-negative 
integer $k_1$, the result for $\whd_{\cH}$ in Prop.~\ref{propEI} is also true.
Here $k_1=0$ (or $k_2=0$) means Identity map.}

If  $\mu_0$ is of type {\rm (Ib)} or {\rm (IIb)}, 
the total valencies on $F^{(1)}$ and $F^{(2)}$ coincides with each other. 
We symbolically write it by $({\rm tv}^{(1)}_{{\rm I}})^{\star}$ in the case {\rm (Ib)}, 
and $({\rm tv}^{(1)}_{{\rm I}})^{\star \star}$ in the case {\rm (IIb)}.


\begin{prop}
\label{propEI}
Assume $f$ is in Series $\overline{E}$ and  $\mu_0$ is type {\rm (Ia)}, {\rm (Ib)} or {\rm (IIb)}.
Then the classification of leading hyperelliptic degrees are the following.

\medskip

\noindent {\rm (Ia)} $[E_{1,1}]$ \ 
$\whd_{\cH}(\alpha_{3aii}^{k_1} \cdot \alpha_{3aii}^{k_2})=
\{ (k_1+k_2)/3 \rangle$,  
$\whd_{\cH}(\alpha_{3aii}^{k_1} \cdot \alpha_{4aii}^{k_2})=
\{ (4k_1+3k_2)/12 \rangle$,  

\qquad \quad \:$\whd_{\cH}(\alpha_{4aii}^{k_1} \cdot \alpha_{4aii}^{k_2})=
\{ (k_1+k_2)/4 \rangle$,

\ \ $[E_{1,0}]$  
$\whd_{\cH}(\alpha_{3aii}^{k_1} \cdot \alpha s_{2aii}^{k_2})=
\{ (2k_1+3k_2)/6 \rangle$, 
$\whd_{\cH}(\alpha_{4aii}^{k_1} \cdot \alpha s_{2aii}^{k_2})=
\{ (k_1+2k_2)/4 \rangle$,  

\ \ $[E_{0,0}]$ 
$\whd_{\cH}(\alpha s_{2aii}^{k_1} \cdot \alpha s_{2aii}^{k_2})=
\{ (k_1+k_2)/2 \rangle$,

\ \ $[F_{1,1}], [F_{1,0}], [F_{0,0}]$ \:
$\whd_{\cH}(s_{1iii*} \cdot s_{1iii*})=1$, 

\ \ $[G_{1,1}], [G_{0,1}]$ \:
$\whd_{\cH}(\alpha_{3aii}^{k} \cdot s_{1iii*})=\{ k/3 \rangle$, 
$\whd_{\cH}(\alpha_{4aii}^{k} \cdot s_{1iii*})=\{ k/4 \rangle$, 

\ \ $[G_{1,0}], [G_{0,0}]$ \:
$\whd_{\cH}(\alpha s_{2aii}^{k} \cdot s_{1iii*})=\{ k/2 \rangle$,

\ \ $[J_{1}]$ \  
$\whd_{\cH}(\alpha_{3aii}^{k_1}  \cdot s_{2biii2}^{k_2})=
\{ (2k_1+3k_2)/6 \rangle$, 
$\whd_{\cH}(\alpha_{4aii}^{k_1} \cdot s_{2biii2}^{k_2})=
\{ (k_1+2k_2)/4 \rangle$,
 
\ \ $[J_{0}]$ \ 
$\whd_{\cH}(\alpha s_{2aii}^{k_1} \cdot s_{2biii2}^{k_2})=
\{ (k_1+k_2)/2 \rangle$,

\ \ $[K_{1}], [K_{0}]$ \  
$\whd_{\cH}(s_{1iii*} \cdot s_{2biii2}^{k})=
\{ k/2 \rangle$,

\ \  $[N]$ \; 
$\whd_{\cH}(s_{2biii2}^{k_1} \cdot s_{2biii2}^{k_2})=
\{ (k_1+k_2)/2 \rangle$,

\noindent {\rm (Ib)} $[E_{1,1}]$  \:
$\whd_{\cH}((\alpha_{3aii}^{k})^{\star})=
\{ k/3 \rangle$, 
$\whd_{\cH}((\alpha_{4aii}^{k})^{\star})=
\{ k/4 \rangle$,  
\ \ $[E_{0,0}]$ \: $\whd_{\cH}((\alpha s_{2aii}^{k})^{\star})=
\{ k/2 \rangle$,

\ \ $[F_{1,1}], [F_{0,0}]$ \:$\whd_{\cH}((s_{1iii2})^{\star})=1$,

\ \ $[N]$  \: $\whd_{\cH}((s_{2iii2}^{k})^{\star})=
\{ k/2 \rangle$,

\noindent {\rm (IIb)} $[E_{1,1}]$  \:
$\whd_{\cH}((\alpha_{3aii}^{k})^{\star \star})=
\{ (2k+3)/6 \rangle$, 
$\whd_{\cH}((\alpha_{4aii}^{k})^{\star \star})=
\{ (k+2)/4 \rangle$,  

\ \ $[E_{0,0}]$ \: $\whd_{\cH}((\alpha s_{2aii}^{k})^{\star \star})=
\{ (k+1)/2 \rangle$,

\ \ $[F_{1,1}], [F_{0,0}]$ \:
$\whd_{\cH}((s_{1iii*})^{\star \star})=1/2$, 

\ \  $[N]$  \:
 $\whd_{\cH}(((s_{2biii}^{\star})^{k})^{\star \star})=
\{ (k+1)/2 \rangle$.

\end{prop}

{\it Proof} \quad Easy  from Lemma \ref{LemmaE}.
\qed

\bigskip

Next we assume that $\mu_0$ is of type {\rm (IIa)}. 
This type is rather delicate comparing with  the previous ones.
Since the restriction to each component $\mu_0|_{F^{(i)}}$ is of type II 
in the sense of \S \ref{secAut2pointedgenus1}, we could consider 
the top co-valency $(\delta/\lambda)^{{\rm top}}_{F^{(i)}}$ of $\mu_0|_{F^{(i)}}$ 
in Definition \ref{Deftopcov}.

\begin{lemma}
\label{LemmaEIIa}
If the automorphism $\mu_0$ for $f$ in Series $\overline{E}$ is of type {\rm (IIa)}, then
$$
\whd_{\cH}(f)= \left\{ \Big( \frac{\delta}{\lambda} \Big)^{{\rm top}}_{F^{(1)}} 
+ \Big( \frac{\delta}{\lambda} \Big)^{{\rm top}}_{F^{(2)}} 
+\frac{1}{2}
\right\rangle.
$$
\end{lemma}

{\it Proof} \quad 
By using local parameters ($x_i, y_i$) with  $x_iy_i=0$ near $Q_i$, the map $\mu_0$ is locally given 
by $x_1 \longmapsto x_2=\be((\delta/\lambda)^{{\rm top}}_{F^{(1)}})x_1$, 
$x_2 \longmapsto x_1=\be((\delta/\lambda)^{{\rm top}}_{F^{(1)}})x_2$, 
$y_1 \longmapsto y_2=\be((\delta/\lambda)^{{\rm top}}_{F^{(2)}})y_1$ and 
$y_2 \longmapsto y_1=\be((\delta/\lambda)^{{\rm top}}_{F^{(2)}})y_2$.
Therefore by the similar calculation as in (\ref{EqEtypeIproof}), we have 
$\mu_0^*(e_1)=\be(-(\delta/\lambda)^{{\rm top}}_{F^{(1)}}-
(\delta/\lambda)^{{\rm top}}_{F^{(2)}})e_2$ and 
$\mu_0^*(e_2)=\be(-(\delta/\lambda)^{{\rm top}}_{F^{(1)}}-
(\delta/\lambda)^{{\rm top}}_{F^{(2)}})e_1$.
Hence for the element $\omega$ in (\ref{Eqomegaimp}), we have 
$\mu_0^*(\omega)=
\be(-(\delta/\lambda)^{{\rm top}}_{F^{(1)}}-
(\delta/\lambda)^{{\rm top}}_{F^{(2)}}-1/2)\omega$.
Thus the assertion follows.
\qed

\bigskip

Similarly as in the case {\rm (Ia), we symbolically express the data of $\varphi_0$ of type {\rm (IIa) 
by $({\rm tv}^{(1)}_{{\rm II}} \cdot {\rm tv}^{(2)}_{{\rm II}})$, 
where ${\rm tv}^{(j)}_{{\rm II}}$ is the total valency on $F^{(j)}$ of type II given 
in \S \ref{secAut2pointedgenus1}.
(We also omit the range of powers of symbols of total
valencies, e.g. $\alpha_{6eii}^{k}$ for $k=1,5$ etc.)

\begin{prop}
\label{CorSeriesE}
The classification of $\whd_{\cH}$ for  type {\rm (IIa)} in series $\overline{E}$ are the following.

\noindent $[E_{1,1}]$ 
$\whd_{\cH}(\alpha_{6bii}^{k_1} \cdot \alpha_{6bii}^{k_2})=
\{ (k_1+k_2+3)/6 \rangle$, \ 
$\whd_{\cH}(\alpha_{6bii}^{k_1} \cdot \alpha_{4bii}^{k_2})=
\{ (2k_1+3k_2+6)/12 \rangle$, 

\quad $\whd_{\cH}(\alpha_{4bii}^{k_1} \cdot \alpha_{4bii}^{k_2})=
\{ (k_1+k_2+2)/4 \rangle$, \ 
$\whd_{\cH}(\alpha_{6bii}^{k} \cdot \alpha_{2uii})=
\{ (k+3)/6 \rangle$, 

\quad $\whd_{\cH}(\alpha_{4bii}^{k} \cdot \alpha_{2uii})=
\{ (k+2)/4 \rangle$, \ 
$\whd_{\cH}(\alpha_{2uii} \cdot \alpha_{2uii})=
1/2$,

\noindent  $[E_{1,0}]$ 
$\whd_{\cH}(\alpha_{6bii}^{k} \cdot \alpha s_{2bii})=
\{ k/6 \rangle$, \ 
$\whd_{\cH}(\alpha_{4bii}^{k} \cdot \alpha s_{2bii})=
\{ k/4 \rangle$, \ 
$\whd_{\cH}(\alpha_{2uii} \cdot \alpha s_{2bii})=
1$,

\quad 
$\whd_{\cH}(\alpha_{6bii}^{k} \cdot \alpha s_{2cii})=
\{ (k+3)/6 \rangle$,
$\whd_{\cH}(\alpha_{4bii}^{k} \cdot \alpha s_{2cii})=
\{ (k+2)/4 \rangle$, \\ 
\qquad \   $\whd_{\cH}(\alpha_{2uii} \cdot \alpha s_{2cii})=
1/2$,

\noindent $[E_{0,0}]$ 
$\whd_{\cH}(\alpha s_{2bii} \cdot \alpha s_{2bii})=
\whd_{\cH}(\alpha s_{2cii} \cdot \alpha s_{2cii})=
1/2$, \ 
$\whd_{\cH}(\alpha s_{2bii} \cdot \alpha s_{2cii})=
1$,

\noindent  $[F_{1,1}], [F_{1,0}], [F_{0,0}]$ \ 
$\whd_{\cH}(s_{2aiii*} \cdot s_{2aiii*})=1/2$, 

\noindent  $[G_{1,1}], [G_{0,1}]$ \ 
$\whd_{\cH}(\alpha_{6bii}^{k} \cdot s_{2aiii*})=
\{ k/6 \rangle$, 
$\whd_{\cH}(\alpha_{4bii}^{k} \cdot s_{2aiii*})=
\{ k/4 \rangle$, 
$\whd_{\cH}(\alpha_{2uii} \cdot s_{2aiii*})=1$, 

\noindent  $[G_{1,0}], [G_{0,0}]$ \ 
$\whd_{\cH}(\alpha s_{2bii} \cdot s_{2aiii*})=1/2$, \ 
$\whd_{\cH}(\alpha s_{2cii} \cdot s_{2aiii*})=1$

\noindent $[J_1]$ 
$\whd_{\cH}(\alpha_{6bii}^{k} \cdot s_{1iii}^{\star})=
\{ k/6 \rangle$, 
$\whd_{\cH}(\alpha_{4bii}^{k} \cdot s_{1iii}^{\star})=
\{ k/4 \rangle$, 
$\whd_{\cH}(\alpha_{2uii} \cdot s_{1iii}^{\star})=1$, 

\;$\whd_{\cH}(\alpha_{6bii}^{k} \cdot s_{2biii}^{\star})=
\{ (k+3)/6 \rangle$, 
$\whd_{\cH}(\alpha_{4bii}^{k} \cdot s_{2biii}^{\star})=
\{ (k+2)/4 \rangle$, 
$\whd_{\cH}(\alpha_{2uii} \cdot s_{2biii}^{\star})=1/2$, 

\noindent $[J_0]$ 
$\whd_{\cH}(\alpha s_{2bii} \cdot s_{1iii}^{\star})=
\whd_{\cH}(\alpha s_{2cii} \cdot s_{2biii}^{\star})
=1/2$, 
$\whd_{\cH}(\alpha s_{2bii} \cdot s_{2biii}^{\star})=
\whd_{\cH}(\alpha s_{2cii} \cdot s_{1iii}^{\star})
=1$,

\noindent $[K_1]$, $[K_0]$ \ 
$\whd_{\cH}(s_{2aiii*} \cdot s_{1iii}^{\star})
=1/2$, \ 
$\whd_{\cH}(s_{2aiii*} \cdot s_{2biii}^{\star})
=1$.

\noindent $[N]$ \ 
$\whd_{\cH}(s_{1iii}^{\star} \cdot s_{1iii}^{\star})=
\whd_{\cH}(s_{2biii}^{\star} \cdot s_{2biii}^{\star})
=1/2$, \ 
$\whd_{\cH}(s_{1iii}^{\star} \cdot s_{2biii}^{\star})
=1$.

\end{prop}

{\it Proof} \quad Easy from Lemmata \ref{Lemtopcov} and \ref{LemmaEIIa}.
\qed


\subsection{The case of type $L$}
\label{secSeriesL}

In this subsection, 
we assume  that $f$ 
is  type  $L$.
Then $\wF$ has an ireducible  
decomposition $\wF=F^{(1)}+F^{(2)}$ 
such that each $F^{(i)}$ is a nonsingular rational curve
and has four nodes 
$F^{(1)} \cap F^{(2)}=\{ P_1, P_2, P_3, P_4 \}$ of type $\eta_1$.
The induced automorphism $\mu_0:\wF \rightarrow \wF$ 
is one of the following under the notations in Lemma \ref{LemADG}.

\begin{figure}[h]

\setlength{\unitlength}{0.8mm}
\begin{picture}(200,55)(2,10)

\put(22.5,12){\makebox(6,6)[b]{$(s_{1aiiii}^{\star})$}}
\put(6,37){\makebox(6,6)[b]{$\whF$}}
\begingroup
\linethickness{1.8pt}
\cbezier(10,50)(11,60)(39,60)(40,50)
\cbezier(10,50)(11,40)(39,40)(40,50)
\cbezier(10,30)(11,40)(39,40)(40,30)
\cbezier(10,30)(10,19)(40,19)(40,30)
\multiput(16,50)(40,0){5}{\circle{1}} 
\multiput(22,50)(40,0){5}{\circle{1}} 
\multiput(28,50)(40,0){5}{\circle{1}} 
\multiput(34,50)(40,0){5}{\circle{1}} 
\multiput(16,30)(40,0){5}{\circle{1}} 
\multiput(22,30)(40,0){5}{\circle{1}} 
\multiput(28,30)(40,0){5}{\circle{1}} 
\multiput(34,30)(40,0){5}{\circle{1}}
\endgroup
\put(14.5,50.5){\makebox(6,6)[b]{$P_1'$}} 
\put(19.5,50.5){\makebox(6,6)[b]{$P_2'$}} 
\put(25,50.5){\makebox(6,6)[b]{$P_3'$}} 
\put(30,50.5){\makebox(6,6)[b]{$P_4'$}}
\put(14,23.5){\makebox(6,6)[b]{$P_1''$}} 
\put(19,23.5){\makebox(6,6)[b]{$P_2''$}} 
\put(24,23.5){\makebox(6,6)[b]{$P_3''$}} 
\put(29.5,23.5){\makebox(6,6)[b]{$P_4''$}}
\multiput(16,50)(40,0){2}{\line(0,-1){20}}
\multiput(16,50)(40,0){2}{\line(-1,-1){2}} 
\multiput(16,50)(40,0){2}{\line(1,-1){2}} 
\multiput(16,30)(40,0){2}{\line(-1,1){2}} 
\multiput(16,30)(40,0){2}{\line(1,1){2}} 
\multiput(22,50)(40,0){2}{\line(0,-1){20}}
\multiput(22,50)(40,0){2}{\line(-1,-1){2}} 
\multiput(22,50)(40,0){2}{\line(1,-1){2}} 
\multiput(22,30)(40,0){2}{\line(-1,1){2}} 
\multiput(22,30)(40,0){2}{\line(1,1){2}} 
\multiput(28,50)(6,0){2}{\line(0,-1){20}}
\multiput(28,50)(6,0){2}{\line(-1,-1){2}} 
\multiput(28,50)(6,0){2}{\line(1,-1){2}} 
\multiput(28,30)(6,0){2}{\line(-1,1){2}} 
\multiput(28,30)(6,0){2}{\line(1,1){2}} 
   
\put(62.5,12){\makebox(6,6)[b]{$(s_{1biiii}^{\star})$}} 
\begingroup
\linethickness{1.8pt}
\cbezier(50,50)(52,60)(78,60)(80,50)
\cbezier(50,50)(52,40)(78,40)(80,50)
\cbezier(50,30)(52,40)(78,40)(80,30)
\cbezier(50,30)(52,20)(78,20)(80,30)
\endgroup
\multiput(68,50)(40,0){2}{\line(1,-3){6.3}} 
\multiput(68,50)(40,0){2}{\line(-1,-2){1.3}} 
\multiput(68,50)(40,0){2}{\line(2,-1){2.5}} 
\multiput(74.5,30.5)(40,0){2}{\line(1,2){1.3}} 
\multiput(74.5,30.5)(40,0){2}{\line(-2,1){2.5}} 
\multiput(74,50)(40,0){2}{\line(-1,-3){6.3}} 
\multiput(74,50)(40,0){2}{\line(-2,-1){2.5}} 
\multiput(74,50)(40,0){2}{\line(1,-2){1.3}} 
\multiput(67.5,30.5)(40,0){2}{\line(-1,2){1.3}} 
\multiput(67.5,30.5)(40,0){2}{\line(2,1){2.5}}

\put(102.5,12){\makebox(6,6)[b]{$(s_{1ciiii}^{\star})$}} 
\begingroup
\linethickness{1.8pt}
\cbezier(90,50)(92,60)(118,60)(120,50)
\cbezier(90,50)(92,40)(118,40)(120,50)
\cbezier(90,30)(92,40)(118,40)(120,30)
\cbezier(90,30)(92,20)(118,20)(120,30)
\endgroup
\multiput(96,50)(40,0){3}{\line(1,-3){6.3}} 
\put(96,50){\line(-1,-2){1.3}} 
\put(96,50){\line(2,-1){2.5}} 
\multiput(102.5,30.5)(40,0){3}{\line(1,2){1.3}} 
\multiput(102.5,30.5)(40,0){3}{\line(-2,1){2.5}} 
\multiput(102,50)(40,0){3}{\line(-1,-3){6.3}} 
\put(102,50){\line(-2,-1){2.5}} 
\put(102,50){\line(1,-2){1.3}} 
\put(95.5,30.5){\line(-1,2){1.3}} 
\put(95.5,30.5){\line(2,1){2.5}}

\put(142.5,12){\makebox(6,6)[b]{$(s_{3iiii}^{\star})^5$}} 
\begingroup
\linethickness{1.8pt}
\cbezier(130,50)(132,60)(158,60)(160,50)
\cbezier(130,50)(132,40)(158,40)(160,50)
\cbezier(130,30)(132,40)(158,40)(160,30)
\cbezier(130,30)(132,20)(158,20)(160,30)
\endgroup
\put(154,50){\line(0,-1){20}}
\put(154,50){\line(-1,-1){2}} 
\put(154,50){\line(1,-1){2}} 
\put(154,30){\line(-1,1){2}} 
\put(154,30){\line(1,1){2}} 
\multiput(142,50)(40,0){2}{\line(1,-3){6.3}} 
\multiput(148.5,30.5)(40,0){2}{\line(1,2){1.3}} 
\multiput(148.5,30.5)(40,0){2}{\line(-2,1){2.5}} 
\multiput(142,50)(40,0){2}{\line(-1,-1){2}} 
\multiput(142,50)(40,0){2}{\line(0,-1){3}}
\multiput(148.2,50)(40,0){2}{\line(-1,-3){5.9}} 
\multiput(148.2,50)(40,0){2}{\line(-1,-1){2}} 
\multiput(148.2,50)(40,0){2}{\line(0,-1){3}}
\cbezier(148,30)(123,17)(130,55)(136,50)
\multiput(136,50)(40,0){2}{\line(-2,1){2.5}} 
\multiput(136,50.7)(40,0){2}{\line(-1,-1){2}}
\cbezier(148,50)(152,55)(160,18)(136,30)
\put(136,30){\line(1,-1){2}} 
\put(136,30){\line(1,0){3}}
\put(154,47){\makebox(6,6)[b]{${\bf \frac{2}{3}}$}} 
\put(142,53){\circle*{1}} 
\put(142,50){\makebox(6,6)[b]{$\frac{1}{3}$}} 
\put(142,26){\circle*{1}}

\put(182.5,12){\makebox(6,6)[b]{$(s_{2aiiii}^{\star})$}} 
\begingroup
\linethickness{1.8pt}
\cbezier(170,50)(172,60)(198,60)(200,50)
\cbezier(170,50)(172,40)(198,40)(200,50)
\cbezier(170,30)(172,40)(198,40)(200,30)
\cbezier(170,30)(172,20)(198,20)(200,30)
\endgroup
\put(188,50){\line(1,-3){6.3}} 
\put(194.5,30.5){\line(1,2){1.3}} 
\put(194.5,30.5){\line(-2,1){2.5}} 
\put(194.2,50){\line(-1,-3){5.9}} 
\put(194.2,50){\line(-1,-1){2}} 
\put(194.2,50){\line(0,-1){3}}
\cbezier(194,30)(160,16)(168,55)(176,50)
\cbezier(194,50)(202,55)(208,16)(176,30)
\put(176,30){\line(1,-1){2}} 
\put(176,30){\line(1,0){3}}
\put(192,53){\circle*{1}}
\put(178,53){\circle*{1}}
\put(178,25.5){\circle*{1}}
\put(192,25.5){\circle*{1}}
\put(178,52){\makebox(6,6)[b]{$\frac{1}{2}$}} 
\put(186.5,52){\makebox(6,6)[b]{$\frac{1}{2}$}} 

\end{picture}

\begin{center}
[Figure VIII] \ Examples of lifted actions to  $\whF \cong \bP^1 \coprod \bP^1$ 
for the cases (I) of type $L$
\end{center}

\end{figure}

\noindent (I) \ 
$\mu_0$ interchanges $F^{(1)}$ and $F^{(2)}$ such that;

$(s_{3iiii}^{\star})$ ${\rm VI(1,1)}$, $(P_1, -P_2, P_3, -P_1, P_2, -P_3), (P_4, -P_4)$,
\:$\mu_0^2$ has dTV  ${\bf 2/3}+ 1/3$,

$(s_{3iiii}^{\star})^5$ ${\rm VI(1,1)}$, $(P_1, -P_2, P_3, -P_1, P_2, -P_3), (P_4, -P_4)$,
\:$\mu_0^2$ has dTV  ${\bf 1/3}+ 2/3$,

($s_{2aiiii}^{\star}$) ${\rm IV(1,1)}$, $(P_1, -P_2, P_3, -P_4)$,
\:$\mu_0^2$ has total valency  $1/2+ 1/2$,  

($s_{1aiiii}^{\star}$) ${\rm II(1,8)}$, 
$(P_1, -P_1),(P_2, -P_2),(P_3, -P_3), (P_4, -P_4)$, 

($s_{1biiii}^{\star}$) ${\rm II(1,7)}$, $(P_1, -P_1),(P_2, -P_2),(P_3, -P_4)$, \ \ \ 

($s_{1ciiii}^{\star}$) ${\rm II(1,5)}$, $(P_1, -P_2),(P_3, -P_4)$,

\medskip

\noindent (II) \ 
$\mu_0$ fixes  $F^{(i)}$ ($i=1,2$) and both total valencies 
coincide with each other such that 

$(s_{4iiii})$ \ ${\rm IV(0,1)}$, $(P_1, P_2, P_3, P_4), \:
3/4+ 1/4+((1))$, \ 

$(s_{3iiii}^{\star})^4$ \ ${\rm III(0,1)}$, $(P_1, P_2, P_3), \:
{\bf 1/3}+ 2/3+((1))$, \

$(s_{3iiii}^{\star})^2$ \ ${\rm III(0,1)}$, $(P_1, P_2, P_3), \:
{\bf 2/3}+ 1/3+((1))$,\ 

($s_{4iiii}^2$) ${\rm II(0,2)}$, $(P_1, P_2), (P_3, P_4), \:
1/2+ 1/2+{\bf 1}+{\bf 1}$, \ 

($s_{2biiii}$) ${\rm II(0,1)}$, $(P_1, P_2), \:
{\bf 1/2}+ {\bf 1/2}+((1))$, \  \ 

($s_{1iiii}$)   {\rm Id}, {\rm Id}.

\medskip

Examples of lifted actions to $\whF \cong \bP^1 \coprod \bP^1$ 
in the case (I) are illustrated in Figure VIII.
The above data come from  reformulations 
of \cite[Prop.~3.8 (39)]{AI}, 
and these are realizable as 
mixed non-hyperelliptic degenerations 
by \cite[Th.1.8]{I2004} and \S4.3.
With respect to local power degenerations with 
$\wD=\wF$ for the above cases, we have 
the following:

\begin{prop}
\label{PropL}
Assume  $f$ is in class  $L$. Then 
the classification of leading hyperelliptic degrees are the following:
$$
\whd_{\cH}((s_{3iiii}^{\star})^{[k]})=\left\{ \frac{5k}{6} \right\rangle \:\: (1 \leq k \leq 5),
\:\:\:
\whd_{\cH}((s_{2iiii}^{\star})^{[k]})=1 \:\:(1 \leq k \leq 2), \:\:\:
\whd_{\cH}(s_{1aiiii}^{\star})=\frac{1}{2}, 
$$
\vspace{-0.4cm}
$$
\whd_{\cH}(s_{1biiii}^{\star})=1,\:\:\:\:\:
\whd_{\cH}(s_{1ciiii}^{\star})=\frac{1}{2},\:\:\:\:\:
\whd_{\cH}(s_{4iiii}^{[k]})=\left\{ \frac{k}{2} \right\rangle \:\: (0 \leq k \leq 2),\:\:\:\:\:
\whd_{\cH}(s_{2biiii})=\frac{1}{2}.
$$
\end{prop}

{\it Proof} \quad 
First we could assume that $\wF$ should  be constructed as follows as an analytic space.
Let $F^{(j)}$ ($j=1,2$) be two copies of $\bP^1=\bC \cup \{ \infty \}$ and 
$z_j$ be the inhomogeneous coordinate of $F^{(j)}$.
We a priori fix four mutually distinct elements 
$a_1, a_2, a_3, a_4 \in \bC \cup \{ \infty \}$, and let 
$P_{\ell}^{(j)}=\{ z_j=a_{\ell} \}$ $(1 \leq \ell \leq 4)$ be points on $F^{(j)}$.
Let $U_{\ell}^{(j)}=\{ z_j \in \bC \:|\: |z_j-a_{\ell}| < \epsilon \}$ be 
a small disk neighborhood of $P_{\ell}^{(j)}$ on $F^{(j)}$.
On the other hand, let 
$V_{\ell}=\{ (x_1^{(\ell)}, x_2^{(\ell)}) \in \bC^2 \:|\: x_1^{(k)}x_2^{(\ell)}=1,\: 
|x_1^{(\ell)}| < \epsilon', \: |x_2^{(\ell)}| < \epsilon' \}$ 
be a suitable  analytic neighborhood of a node $P_{\ell}$.
Then $\wF$ could be obtained by patching six pieces $F^{(1)}$, $F^{(2)}$ and $V_{\ell}$ by 
identifying 
$$
x_j^{(\ell)}=z_j-a_{\ell}\:\:\: {\rm on} \:\:\: U_{\ell}^{(j)}=F^{(j)} \cap V_{\ell}
 \:\:\:\: (j=1,2, \ell=1,2,3,4).
$$
Then the natural quotient map by this identification 
$\tau:F^{(1)} \coprod F^{(2)} \rightarrow \wF$ 
may be considered as the normalization map such that 
$P_{\ell}^{(j)}$ is the pre-image of $P_{\ell}$ on $F^{(j)}$.
Moreover the hyperelliptic involution $\iota_{\wF}$ of $\wF$ is naturally defined by 
\begin{equation}
\label{EqhypL}
\iota_{\wF}: z_1 \longmapsto z_2=z_1, \:\:\:z_2 \longmapsto z_1=z_2.
\end{equation}
By identifying $P_{\ell}^{(j)}$ with $P_{\ell}$, 
we set 
$V_j=H^0(F^{(j)}, 2K_{F^{(j)}}+\sum_{\ell=1}^4 P_{\ell}) 
\cong \bC$. 
We choose $\{ a_{\ell} \}_{1 \leq \ell \leq 4}$,  i.e. $\{ P_{\ell} \}_{1 \leq \ell \leq 4}$ 
for each case in the following way.
Note that it is sufficient to discuss only for the generators of the baskets by 
Proposition \ref{relpowerupperfrac}.

Case ($s_{4iiii}$): 
Assume that $P_1, P_2, P_3, P_4$ is defined on $F^{(j)}$ by 
$z_j=1, i, -1, -i$ ($i=\sqrt{-1}$) for $j=1,2$ respectively. 
The automorphism $\mu_0:\wF \rightarrow \wF$ induced by 
$\mu_0|_{F^{(j)}}: z_j \mapsto iz_j$ for $j=1,2$ satisfies the condition 
($s_{4iiii}$).
Indeed, $\mu_0|_{F^{(j)}}$ fixes the points $z_j=0$ with the covalency $1/4$ 
and $z_j=\infty$ with the co-valency $3/4$, and permutes $P_1, P_2, P_3, P_4$ 
cyclically.
We define 
\begin{equation}
\label{Eqell1}
\ww=w_1 -w_2, \:\:\: w_j=
\frac{dz_j^{\otimes 2}}{(z_j-1)(z_j-i)(z_j+1)(z_j+i)} \in V_j.
\end{equation}
Then we easily have $\mu_0^*(\ww)=-\ww$ and $(\iota_{\wF})^*(\ww)=-\ww \:(\not= \ww)$, 
i.e. $\ww$ is $\bH$-vertical with the eigenvalue $1/2$. 
Hence $\whd_{\cH}(s_{4iiii})=1/2$.

Case ($s_{2aiiii}^{\star}$):  We choose  $P_1, P_2, P_3, P_4$ 
the same way as in the case ($s_{4iiii}$).
Then the automorphism $\mu_0: z_1 \mapsto z_2=i z_1, \:
z_2 \mapsto z_1=i z_2$ satisfies  ($s_{2aiiii}^{\star}$).
We also choose $w_j$ and 
$\ww$ as in (\ref{Eqell1}).
Then $\ww$ is $\bH$-vertical  with the eigenvalue $1$.
Hence $\whd_{\cH}(s_{2aiiii}^{\star})=1$.

Case ($s_{3iiii}^{\star}$):
Assume that $P_1, P_2, P_3, P_4$ is defined on $F^{(j)}$ by 
$z_j=1, \:\be(1/3), \:\be(2/3), \:0$ respectively. 
The automorphism $\mu_0:\wF \rightarrow \wF$ defined by 
$z_1 \mapsto z_2=\be(1/3) z_1, \:
z_2 \mapsto z_1=\be(1/3) z_2$ satisfies the condition ($s_{3iiii}^{\star}$).
We define 
\begin{equation}
\label{Eqell3}
\ww=w_1 -w_2, \:\:\: w_j=
\frac{dz_j^{\otimes 2}}{z_j(z_j-1)(z_j-\be(1/3))(z_j-\be(2/3))} \in V_j.
\end{equation}
Then we easily have $\mu_0^*(\ww)=-\be(2/3)\ww =\be(1/6)\ww$ and $(\iota_{\wF})^*(\ww)=-\ww$
by (\ref{Eqell1}), 
i.e. $\ww$ is  $\bH$-vertival with the eigenvalue $1/6$. 
Hence $\whd_{\cH}(s_{3iiii}^{\star})=5/6$.

Case ($s_{2biiii}$):
Assume that $P_1, P_2, P_3, P_4$ is defined on $F^{(j)}$ by 
$z_j=1, -1, 0,\:\infty$ respectively. 
The automorphism $\mu_0:\wF \rightarrow \wF$ defined by 
$z_j \mapsto -z_j$ ($j=1,2$) satisfies the condition ($s_{2biiii}$).
We set 
$w_j=dz_j^{\otimes 2}/z_j(z_j+1)(z_j-1) \in V_j$ and $\ww=w_1 \oplus w_2$.
Then we have $(\mu_0)^*\ww=-\ww$ and $(\iota_{\wF})^*\ww=-\ww$, i.e. 
$\ww$ is  $\bH$-vertical with the eigenvalue $1/2$.
Hence $\whd_{\cH}(s_{2biiii})=1/2$.

Case ($s_{1biiii}^{\star}$): 
Assume that $P_j$'s, $w_j$'s and $\ww$ are as same as in the case ($s_{2biiii}$).
Then the automorphism $\mu_0$ defined by 
$z_1 \mapsto z_2=-1/z_1, \:
z_2 \mapsto z_1=-1/z_2$ satisfies ($s_{1biiii}^{\star}$), and $\ww$ is 
$\bH$-vertical with the eigenvalue $1$.
 Hence $\whd_{\cH}(s_{1biiii}^{\star})=1$.
 
 Case ($s_{1ciiii}^{\star}$): 
 Assume that $P_1, P_2, P_3, P_4$ is defined on $F^{(j)}$ by 
$z_j=1, \:-1, \:a, \:-a$ ($a \not=0,1,\infty$) respectively. 
Then $\mu_0: z_1 \mapsto z_2=-z_1, \:
z_2 \mapsto z_1=-z_2$ satisfies ($s_{1ciiii}^{\star}$).
We set 
$w_j=dz_j^{\otimes 2}/(z_j+1)(z_j-1)(z_j+a)(z_j-a) \in V_j$.
Then $\ww=w_1 \oplus (-w_2)$ is 
$\bH$-vertical with the eigenvalue $1/2$.
Hence $\whd_{\cH}(s_{1ciiii}^{\star})=1/2$.

Case ($s_{1aiiii}^{\star}$):
Since this map coincides with $\iota_{\wF}$, 
the assertion is clear.
\qed


\subsection{Appendix to \S5.1:\ Another method via Dedekind sum and Eichler type trace formula
}
\label{AppendixxDedekind}

We have determined the leading part of hyperelliptic degrees 
of smooth moduli points (i.e.~of type $A_3$) 
in Proposition \ref{hypmultperiodic}. 
Here we present  another proof by of it by using Dedekind sum.
Since the local signature defect, 
which is another invariant of this germ (see \S7.1), 
is also written by Dedekind sum,   
this fact might be meaningful in future.

We first follow the notations in \S \ref{PRPC}.
For an automorphism $\varphi: C \rightarrow C$ of order $N$  
of  a non-singular curve 
$C$ of genus $g \geq 2$, 
the usual trace of pluri-canonical representation is 
$$
{\rm Tr }\: \varphi|_{H^0(C, qK_C)}
=\sum_{\nu=0}^{N-1} \epsilon_{\nu}h^0(C, qK_C)_{\epsilon_{\nu}} \:\:\:
(\epsilon_{\nu}=\be(\nu/N), \:q \geq 1), 
$$ 
which  can be written  
in terms of the fixed points data for  $\varphi$ 
by Eichler (cf. \cite[p.281]{FK}).
As a modified version, we 
define the following:

\medskip

\begin{definition}
\label{Definition A.1.} 
We define the age of the action of $\varphi$ on $H^0(C, qK_C)$ 
by 
$$
{\rm Age }\: \varphi|_{H^0(C, qK_C)}
=\frac{1}{2\pi \sqrt{-1}} \sum_{\nu=0}^{N-1} {\rm Log}\: \epsilon_{\nu} \cdot 
h^0(C, qK_C)_{\epsilon_{\nu}}
= \frac{1}{N} \sum_{\nu=0}^{N-1} \nu \cdot h^0(C, qK_C)_{\epsilon_{\nu}}.
$$
\end{definition}

The naming ``age'' comes from Reid \cite{Reid} for a similar situation of a 
cyclic quotient singularity (see also \cite[Appendix of \S1]{HM}).
From another viewpoint, 
${\rm Age }\: \varphi|_{H^0(C, qK_C)}$ coincides with the trace 
${\rm Tr}\: \varphi|_{{\rm det} H^0(C, qK_C)}$ 
for $\varphi$-action to the determinant line  
${\rm det} H^0(C, qK_C)$ (cf.\cite{Freed}), 
which is pointed out to us by Prof.~Ken-ichi Yoshikawa.

We prepare a terminology from analytic number theory.
For integers $a,b, n$ with $b \geq 2$ and  $\gcd(|a|, b)=1$,  Rademacher-Dedekind sum (cf. \cite{BR})
 is defined by 
$$
r_n(a,b)=\sum_{k=0}^{b-1}\left( \left( \frac{ka+n}{b} \right) \right) 
\left( \left( \frac{k}{b} \right) \right) 
$$
where $((x))=\{ x \}-1/2$ for $x \notin {\bZ}$, and 
$((x))=0$ for $x \in {\bZ}$.
The (classical) Dedekind sum is the case $n=0$, i.e. 
$\bs(a,b)=r_0(a,b)$.
On the other hand, 
for $a_1, a_2, b, n \in \bZ$ with $b \geq 2$ and $\gcd(|a_1|, b)=\gcd(|a_2|, b)=1$, 
Fourier-Dedekind sum is defined by 
$$
s_n(a_1, a_2: b)=\frac{1}{b} \sum_{k=1}^{b-1} 
\frac{\be \left( \frac{kn}{b} \right)}
   {\left(1-\be \left( \frac{ka_1}{b} \right) \right) \left(1-\be \left( \frac{ka_2}{b} \right) \right)}.
$$
We put 
$\chi_b(n)=1$ if $b | n$, and $\chi_b(n)=0$ if $b \not| \:n$. 
The following proposition may be  an extension of Eichler's 
trace formula.

\begin{prop}
\label{Proposition A.2.}
 For an automorphism $\varphi$ 
with the total (co)valency (\ref{totalvalency}), we have 
$$
{\rm Age }\: \varphi|_{H^0(C, qK_C)}=
\sum_{i=1}^s \left( \bs(\sigma_i, \lambda_i)
-\sum_{k=0}^{q-1} \left\{ \frac{-k\delta_i}{\lambda_i} \right\} 
\right)
+\frac{(2q-1)(g- \overline{g})}{2}.
$$
\end{prop}

{\it Proof} \quad 
By combining the  formulas in \cite[p.407(B)]{YPG} and  \cite[\S1.3 (1.10)]{BR}, 
we have 
\begin{equation}
\label{recursionFD}
s_{n+a_2}(a_1, a_2:b)-s_n(a_1, a_2:b)=
\left\{ \frac{-na_1^{-1}}{b} \right\}+\frac{1}{2b}-\frac{1}{2}
\end{equation}
where $a_1^{-1}a_1 \equiv 1 \:\:({\rm mod}\:\:b)$.
The relation between Rademacher-Dedekind sum and Fourier-Dedekind sum 
(cf. \cite[Lemma 8.10]{BR}) is given by 
\begin{equation}
\label{RDFD}
r_n(a,b)=-s_n(a,1:b)+\frac{1}{2} \left\{  \frac{n}{b} \right\} +
\frac{1}{2} \left\{ \frac{na^{-1}}{b} \right\} 
-\frac{1}{4b}+\frac{3}{4}\chi_b(n) -\frac{1}{2}.
\end{equation}
Moreover we easily have 
\begin{equation}
\label{easyformula}
r_n(a,b)=
\sum_{k=0}^{b-1} \left\{ \frac{ka+n}{b} \right\} \left\{ \frac{k}{b} \right\} 
+\frac{1}{2} 
 \left\{ \frac{n}{b} \right\} + \frac{1}{2}  \left\{ -\frac{na^{-1}}{b} \right\} 
 -\frac{1}{4}b+\frac{1}{4}\chi_b(n)+\frac{\delta_{n,0}}{4}
\end{equation}
where $\delta_{n,0}=1$ if $n=0$, and $\delta_{n,0}=0$  if $n \not= 0$.
Now it follows from 
Proposition \ref{eigenspaceformula} that 
$$
{\rm Age }\: \varphi|_{H^0(C, qK_C)}=
 \frac{1}{N} \sum_{\nu=1}^{N-1} 
 \nu \left( (2q-1)(\overline{g}-1)+qs-\sum_{i=1}^s \left(
\left\{ \frac{-\sigma_i \nu-q}{\lambda_i} \right\} +\frac{q}{\lambda_i} \right)
\right)
\:\:\:\:\:\:\:\:\:\:\:\:\:\:
$$
\begin{equation}
\label{firsteq}
=\frac{1}{2}(N-1)\left( (2q-1)(\overline{g}-1)+qs \right)
-\frac{1}{2}(N-1)\sum_{i=1}^s  \frac{q}{\lambda_i} 
- \frac{1}{N} \sum_{i=1}^s \sum_{\nu=1}^{N-1} \nu 
\left\{ \frac{-\sigma_i \nu-q}{\lambda_i} \right\}.
\end{equation}
By putting $\nu=\ell \lambda_i + \hat{\nu}$ ($0 \leq \ell \leq (N/\lambda_i)-1, \: 
0 \leq \hat{\nu} \leq \lambda_i-1$), we have
\begin{equation}
\label{sumfrac}
 \frac{1}{N} \sum_{\nu=1}^{N-1} \nu \left\{ \frac{-\sigma_i \nu-q}{\lambda_i} \right\}=
\frac{1}{4} (\lambda_i-1) \left( \frac{N}{\lambda_i}-1 \right)+
\sum_{\hat{\nu}=0}^{\lambda_i-1} 
\left\{ \frac{-\sigma_i \hat{\nu}-q}{\lambda_i} \right\} 
\left\{ \frac{\hat{\nu}}{\lambda_i} \right\}.
\end{equation}
Since $r_{-q}(-\sigma_i, \lambda_i)=-r_{q}(\sigma_i, \lambda_i)$, it follows from 
 (\ref{RDFD}) and (\ref{easyformula}) that 
\begin{equation}
\label{secondeq}
 \sum_{\hat{\nu}=0}^{\lambda_i-1} 
\left\{ \frac{-\sigma_i \hat{\nu}-q}{\lambda_i} \right\} 
\left\{ \frac{\hat{\nu}}{\lambda_i} \right\} =
 s_q(\sigma_i, 1 ;\lambda_i)+\frac{1}{4\lambda_i}
 +\frac{\lambda_i}{4}-\frac{1}{2}.
\end{equation}
Since $s_0(\sigma_i,1:\lambda_i)=-\bs(\sigma_i, \lambda_i)-(1/4\lambda)+(1/4)$ 
by  (\ref{RDFD}), it follows from 
(\ref{recursionFD}) that 
\begin{equation}
\label{recapply}
s_q(\sigma_i,1:\lambda_i)=-\bs(\sigma_i, \lambda_i)
+\sum_{k=0}^{q-1} \left\{ \frac{ -k\delta_i}{\lambda_i} \right\}
-\frac{(2q-1)(\lambda_i-1)}{4\lambda_i}.
\end{equation}
We also have 
$\sum_{i=1}^s (1/\lambda_i)=2\overline{g}-2+s-(2g-2)/N$ 
by Riemann-Hurwitz formula.
Hence the assertion follows from 
(\ref{firsteq}), (\ref{sumfrac}), (\ref{secondeq}) and (\ref{recapply}) by an 
easy calculation.
\qed

\bigskip

We go back to the situation in \S \ref{SubsecTypeA3}.
Let $\varphi_0, \varphi_1, \varphi_2$ be the basis of $H^0(\widetilde{F}, K_{\widetilde{F}})$ 
which are eigen-vectors for $\mu_0$-action with their eigenvalues 
$\be(\alpha_i)$ ($0 \leq \alpha_i \leq N-1, \: 0 \leq i \leq 2$) respectively.
Then the elements $\varphi_0^2, \varphi_1^2, \varphi_2^2,$ $ \varphi_0 \varphi_1, 
\varphi_0 \varphi_2, \varphi_1 \varphi_2$ are eigen-vectors in 
$H^0(\widetilde{F}, 2K_{\widetilde{F}})$ for $g_0$-action.
Since the image 
of the map $\phi$ in 
(\ref{symmtwomap}) is codimention one, two of them coincides with each other 
modulo constant multiple.
But the coincidence $\varphi_{i_1}^2=c \varphi_{i_2}^2$ 
($i_1 \not= i_2, \:\exists c \in \bC \setminus \{ 0 \} $) is impossible 
by the reason that the canonical image of $\widetilde{F}$ is a smooth conic in 
$\bP^2$.
Therefore we have $\varphi_{i_1}^2=c\varphi_{i_2} \varphi_{i_3}$ 
where $i_1, i_2, i_3$ are mutually distinct suffixes.
Hence $2\alpha_{i_1} \equiv \alpha_{i_2} + \alpha_{i_3}$ (${\rm mod} \: N$).
More precisely we have 
\begin{equation}
\label{defquadricsign}
2\alpha_{i_1}=\alpha_{i_2} + \alpha_{i_3}+\epsilon N, \:\:\:-1 \leq \epsilon \leq 1 \:\:\:
(\epsilon \in \bZ).
\end{equation}
The number $\epsilon=\epsilon(\mu_0)$ depends only on 
the automorphism  $\mu_0$ of $\widetilde{F}$.
Then we have:

\begin{prop}
\label{Proposition A.3.}
Let $f:S \rightarrow \Delta$ be a mixed degeneration of genus $3$ of type $A_3$ 
such that the (co)valency of the automorphism 
$\mu_0: \wF \rightarrow \wF$  is given by 
(\ref{totalvalency}).
Then the leading part of hyperelliptic degree of $f$ is given by 
$$
\whd_{\cH}(f)
=\left\{ \sum_{i=1}^s \left( 
 \frac{7}{3} \bs(\sigma_i, \lambda_i)
- \frac{\delta_i}{\lambda_i}
\right) +\frac{1}{2}-\frac{\overline{g}}{6}+
\frac{\epsilon(\mu_0)}{3} \right \rangle. 
$$
\end{prop}

{\it Proof} \quad 
Let $\be(\beta_i/N)$ ($1 \leq i \leq 6$) be the eigenvalues in $H^0(\widetilde{F}, 2K_{\widetilde{F}})$ for $\mu_0$-action, where we  count the same times of the 
eigenvalue as the dimension of its eigenspace. 
By the previous argument, the five of $\beta_1, \cdots, \beta_6$ coincide with 
$2\alpha_0, 2\alpha_1, 2\alpha_2, \alpha_{i_0}+\alpha_{i_1}, \alpha_{i_0}+\alpha_{i_2}$ 
modulo $N$.
It follows from (\ref{defquadricsign}) that 
\begin{equation}
\label{symtwotrace}
2\alpha_{i_0}+\alpha_{i_1}+\alpha_{i_2}+2\sum_{i=0}^2 \alpha_i
=\frac{10}{3} \sum_{i=0}^2 \alpha_i+\frac{\epsilon(\mu_0) N}{3}.
\end{equation}
Since the hyperelliptic multiplicity modulo 1 coincide with $-1/(2\pi \sqrt{-1})$-times of 
the eigenvalue for $\mu_0$-action 
in the co-kernel of the map 
$\phi$ in (\ref{symmtwomap}), it follows from (\ref{symtwotrace}) 
that 
$$
m_{\cH}(F) \equiv  -\left( \frac{1}{N} \sum_{i=1}^{6} \beta_i
 -\frac{10}{3N} \sum_{i=0}^{2} \alpha_i -  \frac{\epsilon(\mu_0)}{3} \right)
 \:\:\:\:\:\:\:\:\:\:\:\:\:\:\:\:\:\: \:\:\:\:\:\:\:\:\:\:\:\:\:\:\:\:\:\: \:\:\:\:\:\:\:\:\:\:\:\:\:\:\:\:\:\:\:\:\:\:\:\:\:\:\:\:\:\:
 \:\:\:\:\:\:\:\:\:
$$
$$
 \equiv  
- {\rm Age }\:\: \mu_0|_{H^0(C, 2K_C)}+
 \frac{10}{3} \cdot {\rm Age }\:\: \mu_0|_{H^0(C, K_C)}
+ \frac{\epsilon(\mu_0)}{3} 
\:\:\:\:\:\:\:
({\rm mod} \:\:1).
 $$
 Therefore the assertion  follows from  Proposition \ref{Proposition A.2.}
\qed

\bigskip

Proposition \ref{hypmultperiodic} follows from Proposition \ref{Proposition A.3.}.
In fact, we consider the case $m_0=1/14+3/7+1/2$.
Since 
$\overline{g}=0$ and 
$\epsilon(\mu_0)=0$ by (\ref{specialeigenpaceone}),  
we easily have 
$\{ m_{\cH}(F_{0,1}) \}= 3/14$ by 
elementary calculations of Dekind sums.
Note that, since the number $\epsilon(\mu_0)$ for the germs $F_{0,j}$ coincides with 
$
\left\{ 9j/14 \right\}+\left\{ 13j/14 \right\}-
2\left\{  11j/14 \right\}, 
$
the same calculation is possible for $F_{0,j}$.
The other baskets are also similar.


\section{Classification and existence  on hyperelliptic degree}
\label{Sumres}

By summarizing the previous results, we have the following theorem.

\begin{theorem}
\label{mainthm}
Let $f:S \rightarrow \Delta$ be a mixed non-hyperelliptic degeneration 
of genus $3$.
Then 
the hyperelliptic degree of $f$ is determined  by 
\begin{equation}
\label{EqinMainTh}
d_{\cH}(f)= \whd_{\cH}(f) + \cL
\end{equation}
where 
the value $\whd_{\cH}(f)$  $(0 <  \whd_{\cH}(f) \leq 1)$  
is given by the above Table I in \S12 for each 
monodromy data 
and $\cL$ is a non-negative integer.

Conversely, for a given monodormy data,  
the value $\whd_{\cH}(f)$ in Table I  in \S12 
and any non-negaive integer $\cL$, 
there exists a mixed non-hyperelliptic 
degeneration $f:S \rightarrow \Delta$ of genus $3$ 
whose hyperelliptic degree coincides with $\whd_{\cH}(f)+\cL$.
\end{theorem}

\bigskip

{\it Proof} \quad 
From Propositions  
\ref{hypmultperiodic}, 
\ref{nonseplefmulthyp},
\ref{ampnonseplefmulthyp},
\ref{PropA1},
\ref{PropA0},
\ref{CorSeriesBfixed},
\ref{PropB2},
\ref{propEI},
\ref{CorSeriesE},
\ref{PropL},
we have the former assertion.
The latter assertion follows from Theorems \ref{ThExistence} and \ref{Th:ExMixDeg}.
\qed

\pagebreak


\part{Castelnuovo-Horikawa Index}

Part II is devoted to the study of Castelnuovo-Horikawa index.

In \S7, we review and calculate  topological invariants of fiber germs 
including local signature defects and so on.
We also define the Takamura auxiliaries for some special 
non-amphidrome nodes and calculate them.

In \S8, we define the pre-Horikawa index for a fiber germ 
of maximal-gonal fibration of odd genus, and show  
the coincidence of it for $g=3$ case 
with the Castelnuovo-Horikawa index historically 
formulated by several methods.

In \S9, we present the key formula  and also prepare 
some simplified notations for dressed total valencies of automorphisms for 
pointed stable curves of low genus.

In \S10, we calculate Castelnuovo-Horikawa indices 
for each germ of 
types $A, B, C, D$ and Series $\overline{E}, \overline{H}, \overline{L}$.

In \S11, we present and prove the main theorems of Part II and their 
consequences.


\section{Topological invariants of degenerations}
\label{LSD}

In this section, we prepare to calculate 
topological invariants of degenerations 
which will be used afterwards, i.e. 
we discuss about local signature defects, 
topological Euler contributions, contraction and disappeared contraction 
numbers.

More precisely, 
for a given degeneration with pseudo-periodic monodromy,
we construct several {\it sub-degenerations} with periodic monodromy
which are induced from the component maps of the original 
monodromy map.
Then we compare with the summation of invariants of sub-degenerations 
and those of the original one, 
and describe the difference or ``correcting terms" of these two quantities.
Among them, the most delicate invariant is defined as {\it Takamura auxiliary}
based on his analysis \cite{Tak}.

In \S7.1, we review the notion of local signature defect.
In \S7.2, we calculate invariants of degenerations with periodic monodromies 
whose  genera are at most 3.
In \S7.3, we define the notions of sub-degeneration and Takamura auxiliary 
and present the method of calculations by using these notions.
These results are summarized in Tables II $\sim$ VI in \S13, \S14.

We comment that a correction in the discussion of \cite{A2010} is 
presented in Remark \ref{-1eigenspace}.

For fundamental notions of degenerations of Riemann surfaces, we refer to \cite{MM}, \cite{AM}.

\subsection{Local signature defect of degeneration}
\label{LSDPSSR}

In this short subsection, we review the notion of 
local signature defect of a degeneration defined by \cite{A2010}.

Let $S$ be a complex surface with boundary, 
$\Delta=\{ t \in \bC | \: |t| \leq \epsilon \}$ 
be a sufficiently small closed disc and 
$f:S \rightarrow \Delta$ 
be a relatively  minimal degeneration of genus $g \geq 1$ with a singular fiber $F=f^{-1}(0)$, and consider the fiber germ 
$(f,F)$.

Let 
$\of:\oS \rightarrow \Delta$ 
be the normally minimal model of $f$, i.e. the reduced scheme of $\oF=\of^{-1}(0)$ is normal crossing. 
We denote the restriction of $\of$ to its boundary by 
$\partial \of : \partial \oS \rightarrow \partial \Delta \simeq S^1$.
Since the restricted family over the punctured disk 
$\of^{-1}(\Delta^*) \rightarrow \Delta^*=\Delta \setminus \{ 0 \}$ 
is differentiably locally trivial, 
there exists a Riemannian metric $h_{\oS}=\{ h_{ij} \}$ on $\oS$ such that 
the restriction over a tubular neighborhood of $\partial \oS$ 
is a product metric.
We put $h_{\partial \oS}$ the restriction of $h_{\oS}$ to  $\partial \oS$.
The choice of $h_{\oS}$ is not unique, and we fix one of them.
Let ${\rm Sign} (\oS)$ be the signature of the intersection 
form on $H^2(\oS, \partial \oS; \bQ)$, and 
$\eta(\partial \oS, h_{\partial \oS})$ 
be the eta-invariant (\cite{APS}).
We denote  the {\it local signature} of Furuta type  (\cite{Furuta}, \cite{Sato2013}) by 
$$
\sigma(\of, F;h_{\partial \oS})={\rm Sign} (\oS )+\eta(\partial \oS,h_{\partial \oS} ).
$$
Let $\{ \wf:\wS \rightarrow \wDelta, \:
f^{\sharp}:S^{\sharp}=\wS/G \rightarrow \delta=\wDelta/G, \: 
G=\bZ/N\bZ, \:\wF=\wf^{-1}(0) \}$ 
be the orbifold structure of $f$ (see \S3.2), and 
$\widehat{S} \rightarrow \wS$ be the resolution of A-type singularities 
on $\wS$.
We obtain the natural morphism $\widehat{f}:\whS \rightarrow \wDelta$, 
which is called {\it the semi-stable reduction}  of $f$.
We put 
$\sigma(\whf, \whF; h_{\partial \whS})
= {\rm Sign} (\whS)+\eta(\partial \whS, h_{\partial \whS})$ 
where $\whF=\whf^{-1}(0)$ and $h_{\partial \whS}$ is the natural pull back 
of $h_{\partial \oS}$, and define 
\begin{equation}
\label{EqLsd}
{\rm Lsd}(\of, \oF;h_{\partial \oS}):=
\sigma(\of, \oF;h_{\partial \oS})-\frac{1}{N}\sigma(\whf, \whF; h_{\partial \whS}), 
\end{equation}
which is called  the {\it local signature defect} of $(\of, \oF;h_{\partial \oS})$.
In fact, this invariant is independent of the choice of the metric $h_{\partial \oS}$, 
and is written only by the monodromy data (\cite[\S5]{A2010}).
We usually omit $h_{\partial \oS}$ and write 
${\rm Lsd}(\of, \oF)$ or ${\rm Lsd}(\oF)$ 
instead of ${\rm Lsd}(\of, \oF;h_{\partial \oS})$.

\subsection{Invariants for  periodic monodromy}
\label{CPM}

In this subsection, we assume that the monodromy $\mu_f$ for a degeneration $f$ is periodic, i.e. 
the power $\mu_f^N$ is isotopic to the identity map.
Here we calculate the local signature defect, Euler contribution of $f$ and 
the contraction number from 
a normally minimal model $\of$ to the relatively minimal model $f$, and present 
Tables II $\sim$ IV (in \S13).

We consider the total valency and total co-valency of $\mu_f$, 
which could be identified with the data of the 
automorphism (\ref{totalvalency}).
Let 
$$
\frac{\lambda_{\alpha}}{\sigma_{\alpha}}
=
[[K_1(\alpha), K_2(\alpha),  \cdots , 
K_{r(\alpha)}(\alpha)]]
:=K_1(\alpha)-\frac{\strut 1}
    {\displaystyle K_2 (\alpha)
      - \cdots \cdots \frac{1}{K_{r(\alpha)}(\alpha)}}   
$$
be the continued fraction.
By  \cite[pp.449,445]{A2010}, we have
\begin{equation}
\label{periodicLsd}
{\rm Lsd}(\oF)=\sum_{\alpha=1}^s \left( -4\bs(\sigma_{\alpha},\lambda_{\alpha})+r(\alpha)
\right)=
-\frac{1}{3} 
\sum_{\alpha=1}^{s} 
\left( 
\frac{\sigma_{\alpha}+\delta_{\alpha}}{\lambda_{\alpha}}+ 
\sum_{j=1}^{r(\alpha)} K_{j}(\alpha)
\right)
\end{equation}
where $\bs(\sigma_{\alpha},\lambda_{\alpha})$ is the Dedekind sum.
On the other hand, let $\chi_{{\rm top}}(\oF)$ be the topological Euler number of 
$\oF$.
Since $\oF$ has star-shaped configuration with the central curve of genus $\overline{g}$ 
attached to $s$ chains of rational curves of length $r(\alpha)$ ($1 \leq \alpha \leq s$), 
we have 
\begin{equation}
\label{topeulerperiodic}
\chi_{{\rm top}}(\oF)=2-2\overline{g}+\sum_{\alpha=1}^{s} r(\alpha).
\end{equation}
We also  use {\it the topological Euler contribution} 
$\cE_{{\rm top}}(\oF):=\chi_{{\rm top}}(\oF)-(2-2g)$.
Let $\sharp{\rm cont}(f)$ be the number of contractions of ($-1$)-curves obtaining $f$ 
from $\of$.
A blow-down process induce one-dimensional decrease of negative eigen-space 
of the intersection form.
Therefore the difference of local signatures  and topological Euler numbers are given by
\begin{equation}
\label{diffeulersign}
\sigma(f, F)-\sigma(\bar{f}, \bar{F})=\sharp{\rm cont}(f), \:\:\:
\chi_{{\rm top}}(F)-\chi_{{\rm top}}(\bar{F})=-\sharp{\rm cont}(f).
\end{equation}

Now by Theorem \ref{basketrepresentatives},  
the set  of periodic maps  ${\cal P}_3$ of genus 3 
is expressed as a union of nine baskets 
generated by 
$\gamma_{14}, \gamma_{12a},  \gamma_{8a}, \gamma_4, \gamma_{2}, \gamma_{12b}, \gamma_9,
\gamma_{8b}, \gamma_7$. 
Among them, the baskets generated 
by  $\gamma_{14}$, $\gamma_{12a}$, $\gamma_{8a}$, $\gamma_{4}$, $\gamma_{2}$ 
have hyperelliptic realization.  
Furthermore, ${\cal P}_2$ is generated by 
$\beta_{10}, \beta_{8},\beta_{6a},\beta_{6b}$, 
and ${\cal P}_1$ is generated by $\alpha_6, \alpha_4$ 
modulo translations 
by Lemma \ref{genustwoonebasket}. 
Based on these results, we have the following, 
where $(\delta/\lambda)^{{\rm fix}}$ is the co-valency at the fixed point 
of $\mu_f$.


\begin{prop}
\label{threeinv32}
The invariants ${\rm Lsd}(\oF)$, $\chi_{{\rm top}}(\oF)$,  
$\sharp{\rm cont}(f)$ and the leading hyperelliptic degrees $\{ d_{\cH}(f) \rangle$
for $g=3$ with periodic monodromy
are determined as in Table II in \S13. 
The invariants ${\rm Lsd}(\oF)$, $\chi_{{\rm top}}(\oF)$ 
and $\sharp{\rm cont}(f)$ and $(\delta/\lambda)^{{\rm fix}}$ 
for germs of $g=1, 2$ with periodic monodromy 
are determined as in Tables III and IV in \S13.
respectively. 
\end{prop}

{\it Proof} \quad 
Note that  $\{ d_{\cH}(f) \rangle$ is determined in \S5.1. 
For other invariants, the assertion follows from (\ref{periodicLsd}) $\sim$ (\ref{diffeulersign}) and 
Matsumoto-Montesinos' algorithm (\cite{MM}) to determine the singular fiber from total valency.
For instance, we consider the case $\gamma_{14}^5=3/14+2/7+1/2$.
Since $14/3=[[5,3]], 7/2=[[4,2]], 2/1=[[2]]$, we have 
$\chi_{{\rm top}}(\oF) = 2+2+2+1=7$ and 
\begin{equation*}
{\rm Lsd}(\oF) =
-\frac{1}{3}\left( \frac{3+5}{14}+\frac{2+4}{7}+\frac{1+1}{2}+5+3+4+2+2 \right)=-\frac{7}{43}.
\end{equation*}
The configuration of $\oF$ is as in Figure IX, 
where a circle means a nonsingular rational component of $\oF$, the number inside the circle 
means the multiplicity and the number beside the circle means the self-intersection number.
By two times blowing down of ($-1$) curves successively, we obtain the relatively 
minimal fiber $F$.
Hence we have $\sharp{\rm cont}(f)=2$.
The other cases are similar.
\qed

\begin{figure}[h]

\setlength{\unitlength}{1.20mm}
\begin{picture}(150,37)(0,0)

\put(30,25){\circle{10}}
\multiput(13,25)(8,0){2}{\circle{8}}
\multiput(39,25)(8,0){2}{\circle{8}}
\put(30,16){\circle{8}}

\put(28, 31){\makebox(3,3){$-1$}}
\put(19.5, 30){\makebox(3,3){$-5$}}
\put(11.5, 30){\makebox(3,3){$-3$}}
\put(37.5, 30){\makebox(3,3){$-4$}}
\put(45.5, 30){\makebox(3,3){$-2$}}
\put(35.5, 14){\makebox(3,3){$-2$}}

\put(28.5, 23.5){\makebox(3,3){$14$}}
\put(19.5, 23.5){\makebox(3,3){$3$}}
\put(12, 23.5){\makebox(3,3){$1$}}
\put(37.5, 23.5){\makebox(3,3){$4$}}
\put(45.5, 23.5){\makebox(3,3){$2$}}
\put(29, 14.5){\makebox(3,3){$7$}}

\put(29, 5){\makebox(3,3){$\oF$}}

\put(55,25){\vector(1,0){20}}
\put(60,17){\makebox(9,9){$contract$}} 
\put(60,13){\makebox(9,9){$2\:times$}} 

\multiput(85,25)(8,0){4}{\circle{8}}

\put(95.5, 28.5){\makebox(3,3){$Q$}}
\put(97,13.5){\makebox(9,9){$contact \:of$}} 
\put(97,9.5){\makebox(9,9){$ord.2\:at\:Q$}} 
\begingroup
\linethickness{1.8pt}
\put(97,25){\circle{0.5}} 
\endgroup

\put(83, 30){\makebox(3,3){$-3$}}
\put(90, 30){\makebox(3,3){$-3$}}
\put(100, 30){\makebox(3,3){$-2$}}
\put(107, 30){\makebox(3,3){$-2$}}

\put(84, 23.5){\makebox(3,3){$1$}}
\put(91.5, 23.5){\makebox(3,3){$3$}}
\put(99.5, 23.5){\makebox(3,3){$4$}}
\put(107.5, 23.5){\makebox(3,3){$2$}}

\put(97, 5){\makebox(3,3){$F$}}

\end{picture}

\vspace{-0.6cm}
\begin{center}
Figure IX: Contraction from $\oF$ to  $F$ 
for $3/14+2/7+1/2$,  
where a circle means $\bP^1$, the number inside 
(resp. outside) a circle means multiplicity (resp. self-intersection number)
\end{center}

\end{figure}

\begin{coro}
\label{ellipticrelation}
For a germ ($\of, \oF$) of $g=1$, we have two relations 
$$
3\: {\rm Lsd}(\oF)=-2\: \chi_{{\rm top}}(\oF)-\sharp{\rm cont}(f), \:\:\:\:
12 \:(\delta/\lambda)^{{\rm fix}}=\chi_{{\rm top}}(\oF)-\sharp{\rm cont}(f).
$$
\end{coro}

{\it Proof} \quad Clear from Table IV in in \S13.
\qed


\subsection{Sub-degenerations and Takamura auxiliaries} 

In this subsection, we assume that the monodromy map 
$\mu_f:\Sigma_g \rightarrow \Sigma_g$ is arbitrary, i.e. 
is a pseudo-periodc map of negative twist.
The aim here is to 
define the notion of {\it sub-degeneraions} for a given degeneration $f$
so that $f$ might be considered as ``a summation'' of 
sub-degenerations of lower genera plus  
some ``correcting terms''.
We also calculate these correcting terms with respect to 
the local signature defect, the topological 
Euler contribution  and the contraction number 
for a degeneration of genus $3$.

By recalling the description of $\mu_f$ in \S \ref{MonodModuliDeg}, let 
$\Sigma_g=\cB \cup \cA' \cup \cA''$ 
be the decomposition to 
the set of body connected components $\cB=\coprod \cB_i$, 
the set of non-amphidrome annuli $\cA'=\coprod \cA_j$ of the cut 
curves for $\mu_f$ and 
the set of amphidrome annuli $\cA''=\coprod \widetilde{\cA}_k$ of them.
Let $n_{\cB}, n_{\cA'} n_{\cA''}$ be the number of orbits for  
the cyclic action generated by $\mu_f$ 
to $\cB, \cA', \cA''$ respectively, and let 
$\cB/\sim \: =\coprod_{i=1}^{n_{\cB}} \:  [\cB_i]$,  
$\cA'/\sim \: =\coprod_{j=1}^{n_{\cA'}} \: [\cA_j]$, 
$\cA''/\sim \: =\coprod_{k=1}^{n_{\cA''}}  \: [\widetilde{\cA}_k]$
be the orbit decompositions.
Let $N_i$ be the minimal natural number with $(\mu_f)^{N_i}(\cB_i)=\cB_i$.
 Let 
$
\{ m_{\alpha}, \lambda_{\alpha}^{(i)}, 
    \sigma_{\alpha}^{(i)}, \delta_{\alpha}^{(i)} \}_{1 \leq \alpha \leq s(i)}
$
be the set of all the valencies which are attached to multiple points and 
boundary curves of $\cB_i$.
Put 
$g(\cB_i)$ the genus of the Riemann surface $\cB_i$ with boundary.
Since these data for another body component contained in the orbit of $\cB_i$ 
coincide with those of $\cB_i$, we write the total data on $\cB$ by 
\begin{equation}
\label{valencyonbody}
\left\{ N_i, g(\cB_i), \{ m_{\alpha}, \lambda_{\alpha}^{(i)}, 
    \sigma_{\alpha}^{(i)}, \delta_{\alpha}^{(i)} \}_{1 \leq \alpha \leq s(i)} 
   \right\}_{1 \leq i \leq n_{\cB}}.
\end{equation}
 By definition, we have 
 $$
 N=\gcd(N_1, \cdots, N_{n_{\cB}}).
 $$
 
 
\begin{definition}
\label{subdegeneration}
Let $\of: \oS \rightarrow \Delta$ be the normally minimal degeneration of genus $g$ 
such that the data of $\mu_f$ is given by  (\ref{valencyonbody}).
The  sub-degenerations 
$\{ \of_i: \oS_i \longrightarrow \Delta \}_{1 \leq i  \leq n(B)}$ of $\of$ is 
defined to be the set of normally minimal degenerations so that 

\noindent {\rm (i)} \ The general fiber of $\of_i$ is a closed Riemann surface of genus $g(\cB_i)$,

\noindent {\rm (ii)} \ The monodromy map 
$\mu_{f_i}$ of $\of_i$ is periodic with its period $N_i$, 

\noindent {\rm (iii)} \ The valency data of $\mu_{f_i}$  coincide with that in 
(\ref{valencyonbody}) for the body $\cB_i$.
\end{definition}


\begin{lemma}
\label{existencesubdegeneration}
The sub-degenerations $\{ \of_i \}_{1 \leq i  \leq n({\cB})}$ 
of a degeneration $\of$ exist.
\end{lemma}

{\it Proof} \quad 
Assume 
$\{ m_{\alpha}, \lambda_{\alpha}, 
    \sigma_{\alpha}, \delta_{\alpha} \}$
is the valency of a connected component $\partial \cB_{\alpha}$ of the boundary 
$\partial \cB_i$ of $\cB_i$.
Then there exist $m_{\alpha}$ connected boundary components 
$\partial \cB_{\alpha}, \mu_f(\partial \cB_{\alpha})$, 
$\cdots, (\mu_f)^{m_{\alpha}-1}(\partial \cB_{\alpha})$ 
which permute cyclically and the self-map 
$(\mu_f)^{m_{\alpha}}: \partial \cB_{\alpha} \rightarrow \partial \cB_{\alpha}$
is the rotation of  angle $2\pi \delta_{\alpha}/\lambda_{\alpha}$.

On the other hand, we define a self-homeomorphism $\mu'$ of the disjoint union of unit disks 
$\coprod_{j=0}^{m_{\alpha}-1} D_j$ 
by $\mu'(D_j)=D_{j+1}$ and $(\mu')^{m_{\alpha}}: D_0 \rightarrow D_0$ 
is the rotation of  angle $2\pi  \delta_{\alpha}/\lambda_{\alpha}$.
We patch each $D_j$ to $\cB_i$ along 
$(\mu_f)^{j}(\partial \cB_{\alpha}) \simeq \partial D_j \simeq S^{1}$.
Then the map $\mu_f$ is also extended via $\mu'$ to the obtained surface.

We produce this process for all the connected components of $\partial \cB_i$.
Then we obtain a closed orientable surface of genus $g(\cB_i)$ without boundary 
and a periodic homeomorphism $\overline{\mu}' : F_i \rightarrow F_i$ of period $N_i$ 
so that all the valencies (\ref{valencyonbody}) are attached to multiple points.

By Nielsen's realization,  
there exists a complex structure on $F_i$ such that $\overline{\mu}'$ 
can be considered as an analytic cyclic automorphism.
Then we define an analytic automorphism 
$\widetilde{\mu}: F_i \times \Delta \longrightarrow  F_i  \times \Delta$ by 
$(z, t) \mapsto (\overline{\mu}'(z), \be(1/N_i)t)$.
Then the cyclic group $G_i=\bZ/N_i\bZ$ acts on $ F_i \times \Delta$ via $\widetilde{\mu}$.
Let $S_i$ be the minimal resolution of singularities on the quotient space 
$(F_i \times \Delta)/G_i$. 
Then the natural map $f_i: S_i \rightarrow \Delta'=\Delta/G_i$ 
satisfies the desired property (see the argument in \cite{Tak}, \cite[\S3]{A2010}). 
\qed

\bigskip

Note that the analytic structure of a sub-degeneration $\of_i$ 
is not uniquely determined$^{(*)}$ by $\of$. \footnote{(*) The family constructed 
in the proof of Lemma \ref{existencesubdegeneration} has constant moduli. 
One the other hand, we also can construct such family with variable moduli 
by using Kuranishi 
fmailiy (cf. \cite[\S7.1]{AM})}
The relatively minimal model $f_i: S_i \rightarrow \Delta$ 
of $\of_i$ is called {\it the relatively minimal sub-degeneration} 
of $f$ or $\overline{f}$. We set $\oF_i=\of_i^{-1}(0)$.

Now for a non-amphidrome annulus $\cA_{j}$, let 
$(m(\cA_{j}), \lambda^{(1)}(\cA_{j}), \sigma^{(1)}(\cA_{j}), \delta^{(1)}(\cA_{j}))$ 
and 
$(m(\cA_{j}),  $ $\lambda^{(2)}(\cA_{j}), \sigma^{(2)}(\cA_{j}), \delta^{(2)}(\cA_{j}))$
be the valencies of both boundary curves (\cite[Def.~1.5]{MM}).
The screw number (cf.\cite[Def.~2.4]{MM}) is negative and given by (\cite[p.23]{MM}) 
\begin{equation}
\label{Eq2.6}
\bs(\cA_{j})
 =  - \frac{\delta^{(1)}(\cA_{j})}{\lambda^{(1)}(\cA_{j})}
      - \frac{\delta^{(2)}(\cA_{j})}{\lambda^{(2)}(\cA_{j})} - \bK(\cA_{j}), \:\:\:\: \bK(\cA_{j}) \in \bZ.
\end{equation}
We call $\bK(\cA_{j})$ the {\it proper integral part} of $\bs(\cA_{j})$, which 
have the following range:

\noindent {\rm (i)} 
If $\delta^{(1)}(\cA_{j}) / \lambda^{(1)}(\cA_{j})=
\delta^{(2)}(\cA_{j}) / \lambda^{(2)}(\cA_{j})=0$, then $\bK(\cA_{j}) \geq 1$, 

\noindent {\rm (ii)} 
If $0 < \delta^{(1)}(\cA_{j}) / \lambda^{(1)}(\cA_{j}) +
\delta^{(2)}(\cA_{j}) / \lambda^{(2)}(\cA_{j}) \leq 1$, then $\bK(\cA_{j}) \geq 0$, 

\noindent {\rm (iii)} 
If $1< \delta^{(1)}(\cA_{j}) / \lambda^{(1)}(\cA_{j}) +
\delta^{(2)}(\cA_{j}) / \lambda^{(2)}(\cA_{j}) < 2$, then $\bK(\cA_{j}) \geq -1$.

\noindent Note that the discussions related to the case $\bK(\cA_{j}) =-1$ are delicate in many cases.

For an amphidrome annulus $\widetilde{\cA}_j$, the valency of both boundary curves 
coincide with each other which we write as 
$(m(\widetilde{\cA}_j), \lambda(\widetilde{\cA}_j), 
\sigma(\widetilde{\cA}_j), \delta(\widetilde{\cA}_j))$. 
The screw number is given by  (\cite[p.37]{MM})
\begin{equation}
\label{Eq2.7}
\bs(\widetilde{\cA}_j)=
-\frac{2\delta(\widetilde{\cA}_j)}{\lambda(\widetilde{\cA}_j)}-2\bK(\widetilde{\cA}_j),  
\:\:\:\:\: \bK(\cA_{j}) \in \bZ_{\geq 0}.
\end{equation}

Now, by using sub-degenerations, the local signature defect is given by  (\cite[Cor.5.2.2]{A2010}) 
\begin{equation}
\label{lsdformulaingeneral}
{\rm Lsd}(\of, \oF)=
 \sum_{i=1}^{n_B} {\rm Lsd}(\of_i,\oF_i)
+ \sum_{j=1}^{n_{A'}}
\left(
\frac{\delta^{(1)}(\cA_{j})}{\lambda^{(1)}(\cA_{j})}
+\frac{\delta^{(2)}(\cA_{j})}{\lambda^{(2)}(\cA_{j})}
+\epsilon_{\rm at}(\cA_{j})
\right)
+
\sum_{j=1}^{n_{A''}}
\left( 
\frac{\delta(\widetilde{\cA_{j}})}{\lambda(\widetilde{\cA_{j}})}
-2
\right)
\end{equation}
where $\epsilon_{\rm at}(\cA_{j})=0$ if $\bK(\cA_{j}) \geq 0$,  and is 
non-trivial rational number if $\bK(\cA_{j})=-1$. 
More precisely, the number 
$\epsilon_{\rm at}(\cA_{j})$ (analytic Takamura auxiliary) is 
described as follows:
We fix a non-amphidrome annulus $\cA_{j}$ with $\bK(\cA_{j})=-1$, 
and write $\lambda^{(1)}(\cA_{j})=\lambda^{(1)}$, $\delta^{(1)}(\cA_{j})=\delta^{(1)}$ 
and so on for simplicity.
Let 
$$
\frac{\lambda^{(1)}}{\sigma^{(1)}}=
[[K_1, K_2, \cdots, K_r]], 
\:\:\:
\frac{\lambda^{(2)}}{\sigma^{(2)}}=
[[L_1, L_2, \cdots, L_{r'}]]
$$
be the continued  fractions,  and 
$\{ n_i \}_{i=0}^{r+1}$, 
$\{ m_i \}_{i=0}^{r'+1}$ 
be their usual multiplicity sequences respectively (\cite[p.422]{A2010}).
By Takamura \cite{Tak}, 
there exists an unique pair 
$(\omega, \omega')$ of integers with $0 \leq \omega \leq r$, 
$0 \leq \omega' \leq r'$, $(\omega, \omega') \neq (0, 0)$  
which satisfies 
$n_{\omega}=m_{\omega'}$ and $n_{\omega+1}+m_{\omega'+1}=n_{\omega}.$
Then 
\begin{equation}
\label{asformula}
\epsilon_{{\rm at}}= 
\left\{ 
\begin{array}{ll}
\displaystyle{ 
   \frac{1}{3} \left( 
      \sum_{i=\omega+1}^{r} K_i+  
         \sum_{i=\omega'+1}^{r'} L_i-1 \right)},& 
           \: \omega \geq 1, \omega' \geq 1\\
\displaystyle{ 
   \frac{1}{3} \left( \sum_{i=\omega}^{r} K_i+  
         \sum_{i=1}^{r'} L_i-\alpha^*-2
              \right)},& 
           \:\omega \geq 2, \omega'=0\\
 \displaystyle{ 
   \frac{1}{3} \left( \sum_{i=1}^{r} K_i+  
         \sum_{i=\omega'}^{r'} L_i-\alpha^{**}-2
              \right)},& 
           \:\omega =0, \omega' \geq 2\\          
 \displaystyle{ 
   \frac{1}{3} \left( \sum_{i=1}^{r} K_i+  
         \sum_{i=1}^{r'} L_i
        -\beta^*-2
              \right)},& 
           \:\omega= 1, \omega' =0  \:\: {\rm or} \:\:     \omega= 0, \omega' =1. 
\end{array}
\right.      
\end{equation}
Here 
$\alpha^*$,  $\alpha^{**}$, 
$\beta^*$
is defined as
$$
\alpha^{*}=\frac{\bar{v}-v}{d}, \:\:\:
\alpha^{**}=\frac{\bar{v}^*-v^*}{d}, \:\:\:
\beta^*=
         \frac{\lambda^{(2)}}{\lambda^{(1)}}
         +\frac{\lambda^{(1)}}{\lambda^{(2)}}
        - \sum_{i=1}^2 \frac{\sigma^{(i)}}{\lambda^{(i)}}.
$$
by putting 
\begin{eqnarray*}
d&=&-\lambda^{(1)} \lambda^{(2)} \bs(\cA)
= \delta^{(1)} \lambda^{(2)}+\delta^{(2)} \lambda^{(1)}
+\bK \lambda^{(1)} \lambda^{(2)}, \:\:\:
\sigma^{(i)} \delta^{(i)}=
\widehat{\sigma}^{(i)} \lambda^{(i)}+1\:\: (i=1, 2), \\
v&=&\sigma^{(1)} \delta^{(2)}+\lambda^{(2)} \widehat{\sigma}^{(1)}
+ \sigma^{(1)} \lambda^{(2)} \bK, \:\:\:
v^{*}=\sigma^{(2)} \delta^{(1)}+\lambda^{(1)} \widehat{\sigma}^{(2)}
+ \sigma^{(2)} \lambda^{(1)} \bK, \\
\bar{v} &\equiv& v \: ({\rm mod} \: d), \: 1 \leq \bar{v} \leq d-1, \: \:\:
\bar{v}^{*}  \equiv v^{*}  \: ({\rm mod} \:  d), \: 1 \leq \bar{v}^{*} \leq d-1.
\end{eqnarray*}
In \cite{A2010}, the case of $\omega =0, \omega' \geq 1$ is omitted 
by the reason of symmetry to $\omega  \geq 1, \omega' =0$.
Here we add it  as above in  order to  strengthen the difference between $\alpha^*$ 
and $\alpha^{**}$.
The summation $ \sum_{i=\omega+1}^{r} K_i$
in the formula for $\epsilon_{{\rm as}}$ for  the case $\omega \geq 2, \omega'=0$ 
of \cite[p.448]{A2010} is an error, and it 
should be corrected to $ \sum_{i=\omega}^{r} K_i$.


The formula (\ref{lsdformulaingeneral}) describe the difference of local 
signature defects between the original degeneration and the sum of its 
sub-degenerations.
We  discuss the same point for the topological Euler number.
Since $\of$ is normally minimal degeneration, 
the  topological structure of the central fiber 
$\oF$ coincides with that of 
Matsumoto-Montesinos' quotient space of $\mu_f$ (\cite[Chap.3]{MM}). 
Therefore we identify with both of them 
for the following topological argument.

We fix a non-amphidrome annulus $\cA$  and use the simplified notations as above.
The number ${\bf r}(\pi_{\mu_f}(\cA))$ of spheres  in the chain 
on the arc $\pi_{\mu_f}(\cA)$ of $F$ 
(cf. \cite[pp. 425, 426]{A2010}) is given by 
\begin{equation}
\label{topeulerarc}
{\bf r}(\pi_{\mu_f}(\cA))=
\left\{ 
\begin{array}{ll}
   r+r'+\bK-1,&
           \:  \bK \geq 0\\
   \omega+\omega'-1,& 
           \: \bK=-1. 
\end{array}
\right.      
\end{equation}
Let ${\rm Ch}(\sigma^{(i)}/\lambda^{(i)}$) ($i=1,2$)  be the chains of spheres 
of length $r$, $r'$ respectively 
corresponding to the continued fractions of the 
boundary valencies $\sigma^{(i)}/\lambda^{(i)}$ of $\cA$.
Let $F^{(-)}$ be the topological space obtained by throwing  the arc 
$\pi_{\mu_f}(\cA)$ away from  $\oF$ 
and then attaching two chains ${\rm Ch}(\sigma^{(i)}/\lambda^{(i)}$) ($i=1,2$)  
to both banks.
This surgery process really occurs as the local level of the 
construction of sub-degenerations.
Then it follows from (\ref{topeulerarc}) that 
\begin{equation}
\label{topeulerdefference}
\chi_{{\rm top}}(\oF)=\chi_{{\rm top}}(F^{(-)})+\bK-2-\epsilon_{{\rm tt}}(\cA)
\end{equation}
where an integer $\epsilon_{{\rm tt}}(\cA)$ (topological Takamura auxiliary) 
is defined by
\begin{equation}
\label{auxtop}
\epsilon_{{\rm tt}}(\cA)=
\left\{ 
\begin{array}{ll}
   0,&
           \:  \bK \geq 0\\
    r-\omega+r'-\omega'-1,& 
           \: \bK=-1.
\end{array}
\right.      
\end{equation}

For an amphidrome annulus $\widetilde{\cA}$, the similar surgery process from $\oF$ to 
$F^{(-)}$ behaves by throwing $r+\bK+2$ spheres and attaching 
$r$ spheres to both 
banks, where $r:=r(\widetilde{\cA})$ is the length of the continued fraction 
of the valency at $\widetilde{\cA}$.
Therefore the analogous result for  (\ref{topeulerdefference}) is given by 
\begin{equation}
\label{amphidromesurgery}
\chi_{{\rm top}}(\oF)=\chi_{{\rm top}}(F^{(-)})+\bK(\widetilde{\cA})+2.
\end{equation}
By iterating  the above surgery processes 
for every non-amphidrome and amphidrome annuli of $\oF$ successively, 
we reach the disjoint union  $\coprod_{i=1}^{n_B} \oF_i$.
Therefore it follows from (\ref{topeulerdefference}) 
and (\ref{amphidromesurgery}) that 
\begin{equation}
\label{differncetopeulerformula}
\chi_{{\rm top}}(\oF)=
\sum_{i=1}^{n_B}\chi_{{\rm top}} (\oF_i)
+ \sum_{j=1}^{n_{A'}}
\left(
\bK(\cA_j)-2-\epsilon_{{\rm tt}}(\cA_j)
\right)
+
\sum_{k=1}^{n_{A''}}
\left( 
\bK(\widetilde{\cA}_j)+2
\right).
\end{equation}
We compare the topological Euler number of the  relatively 
minimal fiber $F$ and the summation of 
relatively minimal fibers $F_i$ $(1 \leq i \leq n_B)$ 
of its sub-degenerations.
First note that the summation $\sum_{i=1}^{n_B} \sharp {\rm cont}(\of_i)$ of the numbers of 
($-1$) blow-downs from $\oF_i$ to $F_i$ does not coincide with 
the number $\sharp {\rm cont}(f)$ of ($-1$) blow-downs from $\oF$ to $F$ 
in general.
We define {\it the disappeared contraction number} $\sharp {\rm dcon}(f)$ 
by 
\begin{equation}
\label{dcontdef}
\sharp {\rm dcon}(f):=\sum_{i=1}^{n_B} \sharp {\rm cont}(\of_i)-\sharp {\rm cont}(f).
\end{equation}
Note that the calculations for $\sharp {\rm cont}(f)$ are rather delicate, and several 
examples will be appeared in  \S \ref{VCHI}.
Now we have the following lemma and proposition.


\begin{lemma}
\label{differncetopeulerrelmin}
The topological Euler contribution of $F$ satisfies 
\begin{align*}
\cE_{{\rm top}}(F)=&
\sum_{i=1}^{n_B} \left( \chi_{{\rm top}} (\oF_i)-\sharp {\rm cont}(\of_i) \right)
+ \sum_{j=1}^{n_{A'}}
\left(
\bK(\cA_j)-2-\epsilon_{{\rm tt}}(\cA_j)
\right) \notag \\
 &+
\sum_{k=1}^{n_{A''}}
\left( 
\bK(\widetilde{\cA}_k)+2
\right)+\sharp {\rm dcon}(f) -(2-2g).
\end{align*}
\end{lemma}

{\it Proof} \quad Since the topological Euler number decreases one by 
a blown down process, the claim follows from 
(\ref{differncetopeulerformula}) and (\ref{dcontdef}).
\qed


\begin{prop}
\label{correctingnumber}
{\rm (i)} \ Assume that the cut curves  $\cC_{\mu_f}$ for $\mu_f$ consist of  a single separated 
simple closed curve so that 
the decomposition is given by 
$\Sigma_3=\cB_1 \cup \cA \cup \cB_2$ where $\cB_i$ is a genus $i$ $(i=1,2)$ body 
and $\cA$ is non-amphidrome with $\bK(\cA)=-1$.
Let  $\sigma^{(i)}/\lambda^{(i)}$ be the valency of $\cA$ at the side of $\cB_i$.
Then $\epsilon_{at}(\cA)$ and $\epsilon_{tt}(\cA)$ coincide with the 
number $\epsilon_t(\cA)$ in Table V in \S14.
Moreover $\sharp {\rm dcon}(f)$ is also given as in Table V.

{\rm (ii)} \
Assume that $\cC_{\mu_f}$ is a single non-separated curve so that 
the decomposition for $\mu_f$ is given by 
$\Sigma_3=\cB_2 \cup \cA$ 
and $\cA=\cA(\cC_{\mu_f})$ is non-amphidrome with $\bK(\cA)=-1$.
Let  $\sigma^{(i)}/\lambda^{(i)}$ be the valency  at the both sides of  $\cA$.
Then $\epsilon_{at}(\cA)$ and $\epsilon_{tt}(\cA)$ conincide with the 
number $\epsilon_t(\cA)$ in Table VI in \S14.
Moreover $\sharp {\rm dcon}(f)$ is also given as in Table VI.

(In Table V, the covalencies 
$\delta^{(1)}/\lambda^{(1)}$ (resp. $\delta^{(2)}/\lambda^{(2)}$) are written 
in the vertical (resp. horizontal) direction. 
The symbol $\times$ means that $\bK(\cA)=-1$ does not occur. 
In Table VI, 
$\delta^{(1)}/\lambda^{(1)}$ and $\delta^{(2)}/\lambda^{(2)}$
are written in the same box.)
\end{prop}

\begin{definition}
\label{DefTak}
We call $\epsilon_t(\cA)$ in Proposition \ref{correctingnumber} the {\em Takamura auxiliary} of $\cA$.
\end{definition}

{\it Proof of Proposition \ref{correctingnumber}} \quad 
First  note that, since the action of $\mu$ to the partition graph of $\Sigma_3$ by the admissible system 
of cut curves  in these cases are  trivial, each  co-valency $\delta^{(1)}/\lambda^{(1)}$, 
$\delta^{(2)}/\lambda^{(2)}$  are  the fixed co-valencies of both bodies.
Since $\delta^{(1)}/\lambda^{(1)}+\delta^{(2)}/\lambda^{(2)}  >1$ by $\bK(\cA)=-1$, 
the list of valencies in Tables V, VI are complete.

Now we pick up some of them so that they are different types 
by the classification  in (\ref{asformula}).
Assume $(\sigma^{(1)}/\lambda^{(1)}, \sigma^{(2)}/\lambda^{(2)})=(5/6, 7/10)$, i.e. 
$(\delta^{(1)}/\lambda^{(1)}, \delta^{(2)}/\lambda^{(2)})=(5/6, 3/10)$.
Then the continued fractions are $[[2,2,2,2,2]]$ and $[[2,2,4]]$, i.e. $r=5, r'=3$.
Since the ordinary multiple sequences are $\{ 6,5,4,3,2,1 \}$ and 
$\{ 10, 7, 4, 1 \}$,  the abstract multiplicity sequence (cf. \cite[p.425]{A2010}) 
is $\{ 6,5,4,7, 10 \}$, i.e. $\omega=2, \omega'=2$.
Therefore $\epsilon_{{\rm at}}=(1/3)(2+2+2+4-1)=3$ and 
$\epsilon_{{\rm tt}}=2+2-1=3$.
Since the self-intersection numbers of two core components are $-2$ and $-2$, 
there exist no $(-1)$ curves in the components of $F$, i.e. 
$\sharp{\rm dcon}=0$.

Assume $(\sigma^{(1)}/\lambda^{(1)}, \sigma^{(2)}/\lambda^{(2)})=
(\delta^{(1)}/\lambda^{(1)}, \delta^{(2)}/\lambda^{(2)})=(1/4, 9/10)$. 
Then the continued fractions are $[[4]]$ and $[[2,2,2,2,2,2,2,2,2]]$, i.e. $r=1, r'=9$.
Since the ordinary multiple sequences are $\{ 4,1 \}$ and 
$\{ 10,9,8,7,6,5,4,3,2,1 \}$,  the abstract multiplicity sequence 
is $\{ 4,5,6,7,8,9,10 \}$, i.e. $\omega=0, \omega'=6$.
Since $d=9 \cdot 4+10 \cdot 1-10 \cdot 4=6$, 
$v^{*}=1 \cdot 9+0-1 \cdot 10=-1$ and $\overline{v}^*=5$, we have $\alpha^{**}=1$.
Therefore $\epsilon_{{\rm at}}=(1/3)(2 \times 4+4-1-2)=3$ and 
$\epsilon_{{\rm tt}}=3$.
There exist  two $(-1)$ curves (containing infinitely near ones)  
on the periodic elliptic degeneration 
before surgery, although there exist no $(-1)$ curves after surgery, 
 i.e. $\sharp{\rm dcon}=2$.

Assume $(\sigma^{(1)}/\lambda^{(1)}, \sigma^{(2)}/\lambda^{(2)})=(1/3, 3/10)$, 
i.e. $(\delta^{(1)}/\lambda^{(1)}, \delta^{(2)}/\lambda^{(2)})=(1/3, 7/10)$.
Then the continued fractions are $[[3]]$ and $[[4,2,2]]$, i.e. $r=1, r'=3$.
Since the ordinary multiple sequences are $\{ 3,1 \}$ and 
$\{ 10,3,2,1 \}$,  the abstract multiplicity sequence 
is $\{ 3,10 \}$, i.e. $\omega=0, \omega'=1$.
We have $\beta^*=(3/10)+(10/3)-(1/3)-(3/10)=3$.
Therefore $\epsilon_{{\rm at}}=(1/3)(3+4+2+2-3-2)=2$ and 
$\epsilon_{{\rm tt}}=2$.
There exist one $(-1)$ curve before surgery, 
although there exist no $(-1)$ curves after surgery, 
i.e. $\sharp{\rm dcon}=1$.

The other cases are similar, and are omitted. 
\qed

\begin{remark}
\label{-1eigenspace}
The discussion of the proof of formula (42) in \cite[p.456]{A2010} 
is curious, and should be corrected as follows:
In the notation of G-signature theorem \cite[p.582]{AS}, 
the twisted normal bundle $N^g(-1)$ coincides with $[H_j]|_{H_j}$ in \cite[p.456]{A2010} 
in our case.
Since ${\cal L}(N^g(-1))$ is trivial by its dimension, the local contribution to 
G-signature  in this case is given by 
$$
\frac{1}{2\ell \lambda n}\sum_{k=1}^{n} H_j^2=\frac{1}{2\ell \lambda}.
$$
Therefore the result is essentially true.
\end{remark}

\section{A formula for Castelnuovo-Horikawa index}
\label{FCHI}
In this section, 
we review and formulate  Castelnuovo-Horikawa index,  
and also 
present a formula for it 
by using its hyperelliptic degree and monodormy invariants.

In \S8.1, we discuss with a maximal-gonal fibration of arbitrary odd genus, 
which is an extension of a non-hyperelliptic fibration of genus 3.
By using Harris-Mumford formula \cite{HM} and a relation between the local signature 
and the Horikawa index (\cite{AK}, \cite{AY}), 
we propose a formula for ``pre-Horikawa index" for the maximal-gonal fibration 
with respect to Konno's geographical lower bound \cite{Konno}.

In \S8.2, we prove that our pre-Horikawa index for $g=3$ coincides with the ones for 
Castelnuovo-Horikawa index formulated by Reid \cite{Reid}, Catanese-Ciliberto \cite{CC}, 
Horikawa \cite{certaingenus3} 
and Konno \cite{KonnoOsaka}, \cite{Konno1993}.

\subsection{Pre-Horikawa index of Harris-Mumford type}
\label{PIHM}

In this subsection, we assume that $f: S \rightarrow \Delta,\; F=f^{-1}(0)$ is a 
maximal-gonal (or Harris-Mumfrod general) 
relatively minimal degeneration of odd genus $g=2k-1$ ($k \geq 2$), i.e. the general fiber of $f$ is a 
$(k+1)$-gonal curve. 
From the viewpoint of \cite{AY}, 
we present a formula for pre-Horikawa index $\overline{{\rm Ind}}(f,F)$ which 
is a local contribution from Konno's geographical lower bound (\cite{Konno}), 
but is not assured to be non-negative in general.

Let $\cD_{{\rm HM}}$ be the  $\bQ$-divisor on $\overline{M}_g$ consisting of at most 
$k$-gonal curves, whose $\bQ$-linear equivalence class is expressed by \cite[\S6]{HM} as 
\begin{equation}
\label{HMdiv}
\cD_{{\rm HM}}=b\lambda-\sum_{i=0}^{k}a_i\delta_i, \
\end{equation}
where 
$b=6(k+1) \cdot ((2k-4)!/k!(k-2)!), \:
a_0=k \cdot ((2k-4)!/k!(k-2)!)$ and 
$a_i= 3i(2k-1-i) \cdot ((2k-4)!/k!(k-2)!)$ 
for $i \geq 1$.
Here $\lambda$ is the Hodge bundle, $\delta_0$ is the divisor of the closure of non-separated Lefschetz curves 
and $\delta_i$ ($i \geq 1$) is the divisor of 
the closure of separated Lefschetz curves of  genus type ($i, g-i$).

According to Enokizono \cite[\S6.1]{E}, 
we consider {\it Horikawa divisor} $\cD_{{\rm Hor}}$ in 
rational Picard group ${\rm Pic}_{\bQ}(\overline{M}_g)$ 
as the effective divisor which is written by $\lambda-s\kappa_1$ for the maximal rational number  $s$, 
where $\kappa_1$ is the first Morita-Mumford class.
In our case, by Noether's formula $12\lambda=\kappa_1+\delta$ ($\delta=\sum_{i=0}^k \delta_i$) and (\ref{HMdiv}), 
we have $\lambda-s\kappa_1=((12-s)/b)\cD_{{\rm HM}}+\sum_{i=0}^k \big( ((12-s)a_i/b)-1 )\big) \delta_i$.
Since $0 < a_0 < a_i$ for $i \geq 1$, we have $s=12-(b/a_0)=6-(6/k)$, i.e. 
\begin{equation}
\label{Horikawadiv}
s=\frac{6(g-1)}{g+1}, \:\:\:\: 
\cD_{{\rm Hor}}=\frac{1}{a_0}\cD_{{\rm HM}}+\sum_{i=1}^k \left( \frac{a_i}{a_0}-1 \right) \delta_i.
\end{equation}
On the other hand, {\it signature divisor} $\cD_{{\rm sign}}$  in ${\rm Pic}_{\bQ}(\overline{M}_g)$ 
is defined by $\cD_{{\rm sign}}= 4\lambda-\delta$ (\cite{Smith}, \cite{AY}). 
In our case, a similar argument as above says that
\begin{equation}
\label{sigdiv}
\cD_{{\rm sign}}=\frac{4}{b}\cD_{{\rm HM}}+\sum_{i=0}^k \left( \frac{4a_i}{b}-1 \right) \delta_i.
\end{equation}
By (\ref{Horikawadiv}) and (\ref{sigdiv}), we  have
\begin{equation}
\label{Horandsigdiv}
\cD_{{\rm Hor}}=\frac{b}{4a_0}\cD_{{\rm sign}}+\left( \frac{b}{4a_0}-1 \right) \delta.
\end{equation}
Motivated by (\ref{Horandsigdiv}) and also by using the local signature 
and topological Euler 
contribution of relatively minimal fiber germ ($f,F$), we define the following:

\begin{definition}
\label{defpreindex}
For a fiber germ $(f, F)$ of maximal-gonal fibration of odd genus, we define 
{\em pre-Horikawa index} $\overline{Ind}(f,F)$ by
\begin{equation}
\label{Defpreind}
\overline{Ind}(f,F)=\frac{b}{4a_0}\sigma(f, F)+\left( \frac{b}{4a_0}-1 \right) \cE_{{\rm top}}(F).
\end{equation}
\end{definition}
We calculate $\overline{Ind}(f,F)$ explicitly.
First we consider the lifted moduli map 
$\wJ_{\wf}: \wDelta \rightarrow \bB$ (cf. \cite[\S6.3]{AM}), where $\bB$ is  the Kuranishi 
space of stable curve $\wF=\wf^{-1}(0)$.
Let $\widetilde{\cD}_{{\rm HM}}$, $\widetilde{\delta_i}$ be the  divisor 
on $\bB$ which is the pullback of $\cD_{{\rm HM}}$, $\delta_i$ respectively via the 
natural local covering 
$\bB \longrightarrow \overline{M}_g|_{{\rm loc}} \cong \bB/{\rm Aut}(\wF)$.
We consider the degrees at the origin of the pull back via $\wJ_{\wf}$ of these divisors 
dividing by the pseudo-period of the monodromy 
\begin{equation}
\label{HMboubdarydegree}
d_{{\rm HM}}(f)=\frac{1}{N} \cdot {\rm deg}_{0}\wJ_{\wf}^*(\widetilde{\cD}_{{\rm HM}}), \:\:\:\:\:\:\:
d\delta_{i}(f)=\frac{1}{N} \cdot {\rm deg}_{0}\wJ_{\wf}^*(\widetilde{\delta_i}), 
\end{equation}
which we call the {\it Harris-Mumford degree} and the {\it i-th boundary degree} 
respectively.
Note that the  definitions (\ref{HMboubdarydegree}) 
coincide with the ones induced by the pull back 
as the Picard functor on $\overline{M}_g$ corresponding to  $\cD_{{\rm HM}}$ 
and $\delta_i$ (cf. \cite[\S3D]{HarrisMorrison}).

We call  a node $P$ on $\wF$ is {\it of type $\delta_i$} if the Lefschetz curve 
obtained by smoothing all the nodes on $\wF$ except for $P$   is of type $\delta_i$.
Then the set ${\rm Nod}(\wF)$ of nodes on $\wF$ 
decomposes into the disjoint union of subsets ${\rm Nod}^{(i)}(\wF)$ of 
nodes of type  $\delta_i$'s; 
${\rm Nod}(\wF) = \coprod_{0 \leq i \leq k} {\rm Nod}^{(i)}(\wF)$.
On the other hand, we denote by ${\rm Nam}(\wF)$ (resp. ${\rm Am}(\wF)$) 
the subset of ${\rm Nod}(\wF)$ 
consisting non-amphidrome (resp. amphidrome) nodes (cf. \cite[\S3]{A2010}), 
and set ${\rm Nam}^{(i)}(\wF)={\rm Nod}^{(i)}(\wF) \cap {\rm Nam}(\wF)$, 
${\rm Am}^{(i)}(\wF)={\rm Nod}^{(i)}(\wF) \cap {\rm Am}(\wF)$.
Then we have 
${\rm Nod}(\wF) 
= \coprod_{0 \leq i \leq k} \left( {\rm Nam}^{(i)}(\wF) \coprod {\rm Am}^{(i)}(\wF) \right)$.
Since the properties of being of type $\delta_i$, being amphidorme etc. are invariant 
under the natural action of $G=\bZ / N\bZ$,  
we have the $G$-orbit decomposition of set of nodes 
\begin{equation}
\label{orbnodedecomp}
\overline{{\rm Nod}}(\wF) 
= \coprod_{0 \leq i \leq k} 
\left( \overline{{\rm Nam}}^{(i)}(\wF) \coprod \overline{{\rm Am}}^{(i)}(\wF) \right), 
\end{equation}
where $\overline{{\rm Nam}}^{(i)}(\wF)$ means ${\rm Nam}^{(i)}(\wF)/G$ etc.

From now on, according to \cite[Th.~3.1]{A2010}, we identify the data of the action of $G$ 
to $\wf$ with the monodromy data of $f$. For instance, 
we use the notation $(m(P), \lambda(P), \sigma(P), \delta(P))$, $\bs(P)$ 
and $\bK(P)$  at a node $P$ instead of 
$(m(\cA), \lambda(\cA), \sigma(\cA), \delta(\cA))$,  $\bs(\cA)$ 
and $\bK(\cA)$ respectively given in \S2.3 
for the annular neighborhood $\cA$ of cut curve, 
i.e. the corresponding vanishing cycle to $P$.
From (\ref{Eq2.6}) (\ref{Eq2.7}),  the absolute value of the screw number satisfies 
\begin{equation}
\label{EqAbsscrew}
|\bs(P)|=\left\{ \begin{array}{ll}
\frac{\delta^{(1)(P)}}{\lambda^{(1)}(P)}+\frac{\delta^{(2)}(P)}{\lambda^{(2)}(P)}
+\bK(P)& \: {\rm if}\:\: P \in {\rm Nam}(\wF),\\
\frac{2\delta(P)}{\lambda(P)}
+2\bK(P)&
\: {\rm if}\:\: P \in {\rm Am}(\wF).
\end{array} \right.
\end{equation}
Then we have the following Lemma and Theorem.
\begin{lemma}
\label{Lemboundarydeg}
The $i$-th boundary degree $(0 \leq i \leq k)$ satisfies
$$
d\delta_{i}(f)=\sum_{[P] \in \overline{{\rm Nam}}^{(i)}(\wF)}|\bs(P)|
+\sum_{[P] \in \overline{{\rm Am}}^{(i)}(\wF)}\frac{|\bs(P)|}{2}
$$
where $P$ is a representative of the orbit $[P]$ for $G$ containing $P$.
\end{lemma}

{\it Proof} \quad 
The result is essentially included in the discussion of \cite[\S6.3]{AM}, but 
here we present an alternative proof.
We first remark that $\wdelta=\sum_{i=0}^k \wdelta_i$ is a simple 
normal crossing divisor on a ($3g-3$)-dimensional complex manifold $\bB$.
Now by using a new parameter space $\Delta'=\{ s \in \bC \:|\: |s| < \epsilon \}$,
we deform the map $\wJ_{\wf}$ to a generic direction on $B$ 
$$
\bJ:\wDelta \times \Delta' \longrightarrow \bB \times \Delta', \:\:\:\:\:
\bJ|_{s=0}=\wJ_{\wf}, 
$$
such that the restriction $\bJ_s=\bJ|_s: \wDelta_s=
\wDelta \times \{ s \} \longrightarrow \bB_s=\bB \times \{ s \}$ for $s \not= 0$ 
has the image $\bJ_s(\wDelta_s)$ which intersects $\wdelta \subset \bB_s \cong \bB$ 
transversally.
Then the family of curves $S_s \rightarrow \wDelta_s$ obtained by 
the pull back  from  the Kuranishi family $\bX \rightarrow \bB$ via 
the map $\bJ_s$ is a Lefschetz fibration 
so that the number of singular fibers of type $\delta_i$ coincides with 
$\sum_{P \in {\rm Nod}^{(i)}(\wF)} n(P)$, 
where $n(P)$ is the Milnor number of singularity of type A on $\wS$ at $P$. 

On the other hand, we have 
$n(P)=N|\bs(P)|/m(P)$ by \cite[\S3.1]{A2010} and  \cite[(6.9), (6.11)]{AM}.
If $P$ is non-amphidrome (resp. amphidrome), then $P$ has $m(P)$
(resp. $m(P)/2$) copies on $\wF$ by the action of $G$.
Therefore the intersection multiplicity satisfies
$$
I(\bJ_s(\wDelta_s), \wdelta_i)=
\sum_{P \in {\rm Nam}^{(i)}(\wF)}N|\bs(P)|
+\sum_{P \in {\rm Am}^{(i)}(\wF)}\frac{N|\bs(P)|}{2}.
$$
By the conservation of intersection multiplicity via local deformation, 
we have $I(\bJ_s(\wDelta_s), \wdelta_i)$ $=I_{0}(\wJ_{\wf}(\wDelta), \wdelta_i)=
{\rm deg}_{0}\wJ_{\wf}^*(\widetilde{\delta_i})$.
Hence the assertion follows.
\qed

\medskip

\begin{theorem}
\label{Thppreindex}
Let $(f, F)$ be a fiber germ of relatively minimal maximal-gonal fibration 
of genus $g=2k-1$ $(k \geq 2)$. Then we have 
\begin{align}
\label{exppreindexformula}
 &\overline{Ind}(f,F)=
\frac{(k-1)!(k-2)!}{(2k-4)!} \cdot d_{{\rm HM}}(f)
+\sum_{i=1}^k \sum_{ P \in {\rm Nod}^{(i)}(\wF)} \frac{(6i-1)k-3i(i+1)}{k} \cdot \bK(P)
\notag\\
 &+\sum_{i=1}^{n_B} \left\{ \frac{3(k+1)}{2k}{\rm Lsd}(\of_i, \oF_i)
+\frac{k+3}{2k} \chi_{{\rm top}}(\oF_i)+ \sharp {\rm cont}(\of_i)
\right\} 
\notag\\
 &+ \sum_{i=0}^k \sum_{P \in \overline{{\rm Nam}}^{(i)}(\wF)}
\left\{ \alpha(i)  \left( \frac{\delta^{(1)}(P)}{\lambda^{(1)}(P)}
+\frac{\delta^{(2)}(P)}{\lambda^{(2)}(P)} \right) 
 +2+\epsilon_{tt}(P) 
 +\frac{3(k+1)}{2k}\left( \epsilon_{at}(P)-\epsilon_{tt}(P)-2 \right) \right\}
 \notag\\
 &  +\sum_{i=0}^k \sum_{P \in \overline{{\rm Am}}^{(i)}(\wF)}
   \left(  \alpha(i) \cdot \frac{\delta(P)}{\lambda(P)}-2 \right)
   +\frac{2(k-1)(k+3)}{k}-\sharp {\rm dcon}(f), 
\end{align}
where
\begin{equation*}
\label{Eqalphai}
\alpha(i)=\left\{ \begin{array}{ll}
1& \:\:\: {\rm if}\:\: i=0, \\
\frac{3i(2k-1-i)}{k}&
\:\:\: {\rm if}\:\: 1 \leq i \leq k.
\end{array} \right.
\end{equation*}
\end{theorem}

{\it Proof} \quad 
By (\ref{EqLsd}), (\ref{diffeulersign}) and (\ref{sigdiv}), we have 
\begin{equation}
\label{Eqlocalsig1st}
\sigma(f,F)=\frac{1}{N} J_{\wf}^* \left( 
\frac{4}{b}\widetilde{\cD}_{{\rm HM}}+
\sum_{i=0}^k \left( \frac{4a_i}{b}-1 \right) \widetilde{\delta}_i
\right)+{\rm Lsd}(\of, \oF)+\sharp {\rm cont}(f).
\end{equation}
Therefore it follows from (\ref{Eqlocalsig1st}), (\ref{lsdformulaingeneral}), (\ref{HMboubdarydegree}), (\ref{EqAbsscrew}) and Lemma \ref{Lemboundarydeg} that 
\begin{align}
\label{Eqlocsigexp}
 &\sigma(f,F)=\frac{4}{b} \cdot d_{{\rm HM}}(f)+
\sum_{i=0}^k \frac{4a_i}{b} \left( 
\sum_{[P] \in \overline{{\rm Nam}}^{(i)}(\wF)}|\bs(P)|
+\sum_{[P] \in \overline{{\rm Am}}^{(i)}(\wF)}\frac{|\bs(P)|}{2}
\right) 
 \notag\\
 &  +\sum_{i=1}^{n_B} {\rm Lsd}(\of_i, \oF_i) 
 +\sum_{P \in \overline{{\rm Nam}}}\left( -\bK(P)+\epsilon_{at}(P) \right)
 +\sum_{P \in \overline{{\rm Am}}}\left( -\bK(P)-2 \right) + \sharp {\rm cont}(f).
 \end{align}
 From (\ref{Defpreind}), (\ref{Eqlocsigexp}), 
 Lemma \ref{differncetopeulerrelmin}, (\ref{dcontdef}) and (\ref{EqAbsscrew}), we obtain
 \begin{align}
\label{Eqpreindontheway}
 &\overline{Ind}(f,F)=\frac{1}{a_0} \cdot d_{{\rm HM}}(f)
+\sum_{i=1}^{n_B} \left\{ \frac{b}{4a_0}{\rm Lsd}(\of_i, \oF_i)
+\left( \frac{b}{4a_0}-1 \right) \chi_{{\rm top}}(\oF_i)+ \sharp {\rm cont}(\of_i)
\right\}  \notag\\
 &+\sum_{i=0}^k \sum_{P \in \overline{{\rm Nam}}^{(i)}(\wF)}
\left\{ \left( \frac{a_i}{a_0}-1 \right)\bK(P)
+\frac{a_i}{a_0}
\left( \frac{\delta^{(1)}(P)}{\lambda^{(1)}(P)}
+\frac{\delta^{(2)}(P)}{\lambda^{(2)}(P)} \right) 
 +2+\epsilon_{tt}(P)
\right. \notag \\
 &\left. +\frac{b}{4a_0}\left( \epsilon_{at}(P)-\epsilon_{tt}(P)-2 \right)
\right\}
 +\sum_{i=0}^k \sum_{P \in \overline{{\rm Am}}^{(i)}(\wF)}
 \left\{ \left( \frac{a_i}{a_0}-1 \right)\bK(P)
 +\frac{a_i}{a_0} \cdot \frac{\delta(P)}{\lambda(P)}-2 \right\} 
 \notag\\ 
 &+\left( 1- \frac{b}{4a_0} \right) (2-2g)-\sharp {\rm dcon}(f).
\end{align}
The assertion follows from (\ref{Eqpreindontheway}).
\qed

\bigskip

\begin{remark}
For a fiber germ of fibrations of even genus, a similar discussion 
as Theorem \ref{Thppreindex} is 
possible based on the work of Eisenbud-Harris \cite{EH} (cf. \cite{AY}).
\end{remark}

In particular, we consider the case $g=3$.
Then $f$ is a non-hyperelliptic degeneration and $\cD_{{\rm HM}}$ 
coincides with the divisor $\oH_3$ of stable hyperelliptic curves on $\oM_3$.
Therefore Harris-Mumford degree $d_{{\rm HM}}(f)$ is nothing but 
the hyperelliptic degree  $d_{{\rm H}}(f)$.
Moreover we have $\epsilon(P):=\epsilon_{as}(P)=\epsilon_{te}(P)$ for 
$P \in {\rm Nod}(\wF)$ by Proposition \ref{correctingnumber}.
Hence Theorem \ref{Thppreindex} implies the following:

\begin{coro}
\label{Corgenus3preHor}
Let $(f, F)$ be a fiber germ of non-hyperelliptic fibration of genus $3$.
By setting $\alpha(0)=1$, $\alpha(1)=3$ and 
$\overline{{\rm NAm}}^{(1)}(\wF)=
\overline{{\rm Nam}}^{(1)}(\wF) \coprod  \overline{{\rm Am}}^{(1)}(\wF)$, we have 
\begin{align}
\label{Eqpreindgenus3}
 \overline{Ind}(f,F)&=d_{{\rm H}}(f)
+\sum_{P \in \overline{{\rm NAm}}^{(1)}(\wF)}2\bK(P) 
+\sum_{i=1}^{n_B} \left\{ \frac{9}{4}{\rm Lsd}(\of_i, \oF_i)
+\frac{5}{4}\chi_{{\rm top}}(\oF_i)  + \sharp {\rm cont}(\of_i)
\right\} \notag \\  
  &+\sum_{i=0}^1 \sum_{P \in \overline{{\rm Nam}}^{(i)}(\wF)}
\left\{ 
\alpha(i) \left( \frac{\delta^{(1)}(P)}{\lambda^{(1)}(P)}
+\frac{\delta^{(2)}(P)}{\lambda^{(2)}(P)} \right) 
-\frac{5}{2}+\epsilon(P) \right\} \notag \\
  &+\sum_{i=0}^1 \sum_{P \in \overline{{\rm Am}}^{(i)}(\wF)}
 \left( 
 \alpha(i) \cdot \frac{\delta(P)}{\lambda(P)}-2 \right) 
 +5-\sharp {\rm dcon}(f).
\end{align}
\end{coro}

\bigskip
Now the role of pre-Horikawa index from the global viewpoint is the 
following.
Let $S$ (resp.~$B$) be a non-singular compact complex surface (resp.~complex curve), 
and $f:S \rightarrow B$ be a relatively minimal maximal-gonal fibration 
of genus $g=2k-1$ ($k \geq 2$).
Let $K_{S/B}$ be the relative canonical bundle and we set 
$\chi_{f}={\rm deg} f_*(K_{S/B})$.
We have $\chi_{f}=\chi(\cO_{S})-(g-1)(g(B)-1)$ and 
$K_{S/B}^2=K_{S}^2-8(g-1)(g(B)-1)$ where $g(B)$ is the genus of $B$.
We define the {\it extended critical set} for $f$ by 
$$
{\rm Ecrit}(f)=\{ P \in B \:|\: F_P=f^{-1}(P) \: {\rm is} \: 
{\rm singular}\: {\rm curve}\:\: 
{\rm or}\:\: {\rm smooth} \:{\rm curve} \: {\rm with}\:{\rm gonality}\leq k \}.
$$
\begin{prop}
\label{locsigtopreHor}
By the above situation, we have
$$
(K_{S/B})^2-\frac{6(g-1)}{g+1}\chi_{f}=
\sum_{P \in {\rm Ecrit}(f)} \overline{Ind}(f,F_P)
$$
\end{prop}

{\it Proof} \quad 
It is well-known that 
$\cE(S/B)=\sum_{P \in {\rm Ecrit}(\bff)} \cE(F_P)$, 
where $\cE(S/B)=\chi_{{\rm top}}(S)-(2-2g)\chi_{{\rm top}}(B)$.
Furthermore it follows from \cite{AY} and \cite{A2010} that 
$$
{\rm Sign}(S)=\sum_{P \in {\rm Ecrit}(f)} \sigma(f,F_P).
$$
The relative version of Noether and Hirzebruch formula say that 
$(K_{S/B})^2+\cE(S/B)=12\chi_{f}$ and 
$(K_{S/B})^2-2\cE(S/B)=3 \: {\rm Sign}(S)$.
Hence an easy calculation by using these formulas imply the assertion 
(see also the argument in \cite[\S2]{AK}).
\qed

\bigskip

By using Koszul complex induced from relative canonical algebra, 
Konno \cite{Konno} determined the slope lower bound $6(g-1)/(g+1)$ and 
showed the slope equality for this fibration $f$, i.e 
he constructed an invariant  ${\rm Ind}_K(f, F_P) \geq 0$ for any 
$P \in {\rm Ecrit}(f)$ which satisfies 
$(K_{S/B})^2-(6(g-1)/(g+1))\chi_{f}=
\sum_{P \in {\rm Ecrit}(f)} \overline{Ind}_K(f,F_P)$. 
By this non-negativity property, ${\rm Ind}_K(f, F_P)$ should be called 
{\it Horikawa index of Konno type} for $f$.

On the other hand, $\overline{Ind}(f,F_P)$ in Proposition \ref{locsigtopreHor}
has no certification to be non-negative at this stage (expect for $g=3$ 
discussed in the next subsection).
This is the reason of the naming ``pre"-Horikawa index.
Here one could expects the following.

{\it Conjecture: \  
 $\overline{Ind}(f,F_P)$ is non-negative, or more strongly, 
 $\overline{Ind}(f,F_P)$ coincides with  
${\rm Ind}_K(f, F_P)$  for any odd genus.}


\subsection{Several formulations of Castelnuovo-Horikawa index}

In this subsection, we show the non-negatively of $\overline{Ind}(f,F)$ defined 
in the previous subsection in the case where $g=3$. 
At the same time, we  prove 
the coincidence of Horikawa indices defined historically by several methods 
for non-hyperelliptic fibration of genus 3.

Let ${\bf Deg}_g=\{ (f,F) \:|\:f:S \rightarrow \Delta, \:F=f^{-1}(0) \}$ 
be the set of fiber germs of degenerations of curves of genus $g$.
An invariant $\cX$ on a subset $\bD'$ of ${\bf Deg}_g$, we mean a function
$\cX: \bD' \rightarrow \bQ$.
The following definition is motivated 
by the argument of Terasoma \cite{Te}.

\begin{definition}  
\label{alginv}
\noindent {\rm (i)} Two germs $(f, F), (f', F') \in {\bf Deg}_g$ 
represented by $f:S \rightarrow \Delta$ and $f':S' \rightarrow \Delta$ 
are said to be 
{\em algebraically equivalent}  
iff there exists a natural number $n$ such that 
$S \times_{\Delta}\bC[[t]]/(t^n) \simeq S' \times_{\Delta}\bC[[t]]/(t^n)$.

\noindent {\rm (ii)}
An invariant $\cX$ on $\bD'$ 
is said to be  an 
{\em algebraic invariant} iff 
for any two algebraically equivalent germs $(f,F), (f', F') \in \bD'$, we have 
$\cX(f,F)=\cX(f',F')$.
\end{definition}

Let ${\bf Deg}_{NH3}$ be the subset of ${\bf Deg}_3$ consisting of all fiber germs of 
non-hyperelliptic degeneration. We have the following.

\begin{lemma}
\label{uniquenonneglemma}
Assume that an invariant $\cX$ on ${\bf Deg}_{NH3}$ satisfies the following:

\noindent {\rm (i)}  $\cX$ is an algebraic invariant. 

\noindent {\rm (ii)} For any global non-hyperelliptic fibration 
$f:S \rightarrow B$ of genus $3$, we have
\begin{equation}
\label{EqLocconcent}
(K_{S/B})^2-3\chi_{f}=
\sum_{P \in {\rm Ecrit}(f)} \cX(f,F_P)
\end{equation}
where ${\rm Ecrit}(f)=\{ P \in B \:|\: F_P$ is a singular fiber or 
a smooth hyperelliptic fiber $\}$.

\noindent {\rm (iii)} $\cX(f,F)=0$ for any germ of 
generic non-separated Lefschetz fiber. 
Here ``generic" means that it is non-hyperelliptic (i.e.with very ample dualizing sheaf) 
without non-trivial automorphism.

Then such an invariant $\cX$ is unique, and moreover, is a non-negative invariant, i.e.  
$\cX(f,F)$ $\geq 0$ for any  
$(f,F) \in {\bf Deg}_{NH3}$.
\end{lemma}

For the proof of this lemma, we need the following result due to Kuno and Enokizono.

\begin{prop} {\rm (\cite[\S2]{Kuno2008},  
\cite[Lemma 4.2]{E2022})}
\label{kunolemma}
Let $f:S \rightarrow \Delta$ be a degeneration of 
plane curves of degree $d\geq 4$, i.e. the general fiber $f^{-1}(t) \:(t \in \Delta^*)$ is 
a nonsingular curve with very ample $g_d^2$.
Then  there exists a global 
fibration $\bff: \bS \rightarrow \bP^1$ of plane curves 
so that 

\noindent {\rm (a)} there exist a point $x_0 \in \bP^1$ such  that 
$(\bff, \bff^{-1}(x_0))$ is algebraically equivalent to $(f,F)$, 

\noindent {\rm (b)} any singular fiber of $\bff$ except for $\bff^{-1}(x_0)$  
is a generic non-separated  Lefschetz fiber$^{(*)}$
\footnote{ $^{(*)}$
Although the non-hyperellipticity 
and the automorphism-freeness of this Lefschetz fiber is omitted in 
their claims, it is clear since this fiber is obtained by their construction
as a generic embedded deformation 
in an ambient local $\bP^2$-bundle.}.
\end{prop}


{\it Proof of Lemma \ref{uniquenonneglemma}} \quad 
Since the general fiber $f^{-1}(t)$ ($\forall t \in \Delta^*$) of 
a non-hyperelliptic degeneration $f: S \rightarrow \Delta, \:F=f^{-1}(0)$ of genus 3 
has $g_4^2$, it is a degeneration of 
plane curves of degree 4 in the above sense.
Let $\bff:\bS \rightarrow \bP^1$ be a global fibration of plane curves of degree 4 
given by Proposition \ref{kunolemma}.
By our assumptions (i) $\sim$ (iii) and properties (a), (b) of \bff, 
there exists a point $x_0 \in \bP^1$ such that 
$$
\cX(f,F)=\cX(\bff, \bff^{-1}(x_0))=(K_{\bS/\bP^1})^2-3\chi_{\bff}.
$$
The slope inequality of Konno \cite[Th.1.2]{KonnoOsaka} says that 
$(K_{\bS/\bP^1})^2-3\chi_{\bff} \geq 0$.
Therefore we have $\cX(f,F) \geq 0$.
Since the invariant $\cX$ is determined by the global invariants 
of a fixed fibration $\bff$, the uniqueness of $\cX$ is clear.
\qed

\bigskip

We go back the pre-Horikawa index $\overline{Ind}(f,F)$ for $g=3$ 
in (\ref{Eqpreindgenus3}).


\begin{prop}
\label{nonnegpreH}
For $g=3$, we have $\overline{Ind}(f,F) \geq 0$.
\end{prop}

{\it Proof} \quad 
It suffices to prove  (i) $\sim$ (iii) in 
Lemma \ref{uniquenonneglemma} for $\cX=\overline{Ind}(f,F)$.
First, $d_{{\rm H}}(f)$ is algebraic invariant by the the definition of local 
intersection multiplicity on Kuranishi space $\bB$.
Since the other terms in the right-hand  of (\ref{Eqpreindgenus3}) are monodromy invariants,
they are also algebraic invariants. Therefore the condition (i) is true.

The condition (ii) comes from Proposition \ref{locsigtopreHor} for $g=3$.

If $(f',F')$ is a germ of non-separated non-hyperelliptic Lefschetz fiber
without non-trivial automorphism, then 
$F'$ has a unique non-amphidrome non-separated node $P$ such that 
$\bK(P)=\delta^{(1)}(P)/\lambda^{(1)}(P)=\delta^{(2)}(P)/\lambda^{(2)}(P)=0$, 
$d_{{\rm H}}(f)=0$, $n_B=1$, $\chi_{{\rm top}}(\oF_1)=-4$ and the other 
monodormy invariants in the right-hand of (\ref{Eqpreindgenus3}) vanish.
Hence the condition (iii) is also true.
\qed
 
\bigskip

By Proposition \ref{nonnegpreH}, we could call $\overline{Ind}(f,F)$ 
as one of the formulations of Horikawa index for a 
non-hyperelliptic fiber germ $(f,F), \: f:S \rightarrow \Delta$ of genus 3.
Here we review other two types of formulations of Horikawa index for this germ.

\medskip

{\bf I. Castelnuovo type formulation} \quad 
Let $\Phi_{K_f}: S \longrightarrow S'=\Phi_{K_f}(S) \subset \bP(f_*K_{S/\Delta})$ 
be the relative  canonical (rational)  map of $f$, and 
$\pi'=\pi|_{S'}:S' \rightarrow \Delta$ be the restriction of the natural 
projection $\pi:\bP(f_*K_{S/\Delta}) \rightarrow \Delta$.
Then $\Phi_{K_f}$ is an embedding over the punctured disk $\Delta^*$, 
and the support of singularities on $S'$ is contained at most in the central fiber 
$F'=(\pi')^{-1}(0)$.
Let $S'' \rightarrow S'$ be a resolution of singularities. 
By the succession of contractions of possibly infinitely near ($-1$)-curves on $S''$ (if necessary), 
we reach the original surface $S$ by the relatively minimality of $f$.

Now, by the same argument as 
Proposition \ref{kunolemma} (cf.~\cite{E2022}, \cite{Kuno2008}), 
there exists a 2-dimensional compact complex space $\bS'$ and a proper holomorphic map 
$\bff':\bS' \rightarrow \bP^1$ whose  general fibers are non-hyperelliptic 
curves of genus 3, and a point $x_0 \in \bP^1$ so that 

\noindent {\rm (a)} the germ ($\bff', (\bff')^{-1}(x_0)$) 
is  algebraically 
equivalent to  ($\pi', F'$) in the sense of Def.\ref{alginv}(i), 

\noindent {\rm (b)} the support of singularities on $\bS'$ is contained in 
$ (\bff')^{-1}(x_0)$, and any singular fiber except for $(\bff')^{-1}(x_0)$ 
 is a generic non-separated Lefschetz fiber, 
 
\noindent {\rm (c)} there exists a vector bundle $E$ of rank 3 on $\bP^1$ 
which is a completion of $f_*K_{S/\Delta}$ such that 
$\bS'$ is linearly equivalent to $4T+a\Gamma$ ($\exists a \in \bZ$) on 
$X=\bP(E)$, where $T=\cO_X(1)$ and $\Gamma$ is a fiber (see also 
the argument \cite[p.387]{AA1}).

Let $\bS'' \rightarrow \bS'$ be a resolution of singularities and 
$\bS'' \rightarrow \widetilde{\bS}$ be the succession of 
($-1$)-contractions such that 
the induced fibration $\widetilde{\bff}: \widetilde{\bS} \rightarrow \bP^1$ is 
relatively minimal.
We define
\begin{equation}
\label{EqCastHindex}
{\rm Ind}_C(f,F)=(K_{\widetilde{\bS}}^2-\omega_{\bS'}^2)
-3\left( \chi(\cO_{\widetilde{\bS}})-\chi(\cO_{\bS'}) \right). 
\end{equation}
This is well-defined as algebraic invariant of fiber germ ($f,F$) 
which is independent of the choice of the completion $\widetilde{\bff}$, 
because the resolution process of singularity  is determined by the algebraic structure 
of singularity.
By  {\rm (c)}, we easily have $\omega_{\bS'}^2=3\chi(\cO_{\bS'})-10$  (cf.\cite[p.521]{AK}).
We also have $K_{\widetilde{\bS}}^2 \geq 3\chi(\cO_{\widetilde{\bS}})-10$ 
by \cite[Th.1.2]{KonnoOsaka}.
Hence we have
\begin{equation}
\label{nonnegindC}
{\rm Ind}_C(f,F) \geq 0.
\end{equation}

On the other hand, we start from a global relatively minimal non-hyperelliptic 
fibration $\bff:\bS \rightarrow B$ 
of genus 3.
Let $\Phi_{\bS/B}: \bS \rightarrow \bS' \subset X=\bP(\bff_*K_{\bS/B})$ 
be the relative canonical rational map.
Then $\Phi_{\bS/B}$ is an embedding over $B \setminus {\rm Ecrit}_{\bff}$.
The singular locus of $\bS'$ is contained $(\pi')^{-1}({\rm Ecrit}_{\bff})$,  
where $\pi':\bS' \rightarrow B$ is the restriction of the projection 
$X \rightarrow B$.
By putting ${\rm Ecrit}_{\bff}=\{ b_1, \cdots, b_{\ell} \}$, let 
$\bS'=S_0 \leftarrow S_1 \leftarrow \cdots \leftarrow S_{\ell}=\bS''$ be the 
composition of blow-ups so that $S_{i-1} \leftarrow S_{i}$ 
is the infinitely near process to $(\pi')^{-1}(b_i)$ and $\bS''$ is non-singular.
Put $\bff'': \bS'' \rightarrow B$ the natural morphism.
By contacting ($-1$) curves on $\bS''$ successively, we obtain the original surface $\bS$.
Let $\sharp{\rm cont}(i)$ be the number of contractions of ($-1$) curves 
for  obtaining $\bff^{-1}(b_i)$ from $(\bff'')^{-1}(b_i)$.
Then we have 
\begin{align}
\label{EqlocgloindC}
 K_{\bS/B}^2-3\chi_{\bff}&
 =\sum_{i=1}^{\ell} \left( \omega_{S_{i+1}}^2-\omega_{S_{i}}^2
+3 \left( \chi(\cO_{S_{i+1}})-\chi(\cO_{S_{i}}) \right)
+\sharp{\rm cont}(i) 
\right) \notag \\
 &=\sum_{b_i \in {\rm Ecrit}_{\bff}} {\rm Ind}_{{\rm C}}(\bff, \bff^{-1}(b_i)).
\end{align}
By (\ref{nonnegindC}) and (\ref{EqlocgloindC}), the invariant ${\rm Ind}_C(f,F)$ 
should be a formulation of 
Horikawa index for this germ (see \cite{certaingenus3}).

\medskip

{\bf II. Formulation via relative canonical algebra} \quad 
Motivated by the argument of Catanese-Cilibert \cite{CC}, Reid \cite{Reid} 
defined as follows: For this germ $(f, F)$, 
the multiplication map from the symmetric product 
${\rm Symm}^2 (f_*K_{S/\Delta}) \rightarrow f_*K_{S/\Delta}^{\otimes 2}$ 
is injective and  is an isomorphism over $\Delta^*$.
Define 
\begin{equation}
\label{reidindex}
{\rm Ind}_{{\rm R}}(f,F)={\rm length}\: {\rm Coker}\:
\left( {\rm Symm}^2 (f_*K_{S/\Delta}) \rightarrow f_*K_{S/\Delta}^{\otimes 2} \right), 
\end{equation}
which is an algebraic invariant by definition.
Moreover the equality  $K_{\bS/B}^2-3\chi_{\bff}=$ $\sum_{b 
\in {\rm Ecrit}_{\bff}} {\rm Ind}_{{\rm R}}(\bff, (\bff)^{-1}(b))$ 
holds for global $\bff$ (\cite{Reid}), and 
${\rm Ind}_{{\rm R}}(f,F) \geq 0$ is clear by definition.
Reid calls  ${\rm Ind}_{{\rm R}}(f,F)$ {\it Horikawa number}.
Note that this formulation is a prototype of those of Konno \cite{Konno} for Clifford general fibrations 
and Enokizono \cite{E2022} for plane curve fibrations for higher genus.

We have obtained three types of formulation (\ref{Corgenus3preHor}), (\ref{nonnegindC}) and 
(\ref{reidindex}) for this germ.
These notions coincide with each other as follows.


\begin{prop}
\label{coincidence}
For any extended critical fiber germ $(f, F)$ of a relatively minimal 
non-hyperelliptic degeneration
of genus $3$, we have 
\begin{equation}
\label{Eqthreecoincidence}
\overline{{\rm Ind}}(f, F)={\rm Ind}_{{\rm C}}(f, F)={\rm Ind}_{{\rm R}}(f, F).
\end{equation}
\end{prop}

{\it Proof} \quad 
We prove the claim by assuring {\rm (i)} $\sim$ {\rm (iii)} of 
Lemma \ref{uniquenonneglemma} for these three invariants.
It remains to prove 
the condition {\rm (iii) for ${\rm Ind}_{{\rm C}}$ and ${\rm Ind}_{{\rm R}}$, because 
others are already assured by the previous arguments.

(The case ${\rm Ind}_{{\rm C}}$) \ 
If the central fiber $F$ of a degeneration $f:S \rightarrow \Delta$ is a 
generic noon-separated Lefschetz fiber, the dualizing sheaf $\omega_F$ is 
very ample.
Therefore the relative canonical image $S'$ is isomorphic to $S$.
In particular, $S'$ is non-singular. Therefore we have ${\rm Ind}_{{\rm C}}(f,F)=0$.

(The case ${\rm Ind}_{{\rm R}}$) \ 
The map 
${\rm Symm}^2 H^0(F, \omega_{F}) \longrightarrow 
H^0(F, \omega_{F}^{\otimes 2})$ is surjective 
by  Max-Noether theorem for 
an irreducible reduced non-hyperelliptic  Gorenstein curve $F$
(cf.~\cite[Appendix A]{Konnobook}).
In particular, we have ${\rm Ind}_{{\rm R}}(f,F)=0$ for such germ by Nakayama's lemma.
\qed

Now we have reached  the central definition of our discussion.

\begin{definition}
\label{defcashorithree}
We denote the invariant (\ref{Eqthreecoincidence}) simply by ${\rm Ind}(f,F)$,  
which we call the {\em Castelnuovo-Horikawa index} of $(f,F)$. 
(Reid \cite{Reid} call it Horikawa number and Horikawa \cite{certaingenus3} call it 
Castelnuovo index. We use this type of ``mixed name".)
\end{definition}

\begin{remark}
\label{remCT}
 Chen-Tan \cite{CT} also defined
another pre-Horikawa index ${\rm Ind}_{{\rm CT}}(f,F)$ for this germ with a section by using triple covering.
It is expected that  ${\rm Ind}_{{\rm CT}}(f,F)$ 
also coincides with ${\rm Ind}(f,F)$.
\end{remark}

\begin{remark}
\label{RemKYE}
A formulation of Horikawa index induces that of local signature 
in general (cf.~\cite[\S2]{AK}).
With respect to (\ref{Eqthreecoincidence}), the support and the values of 
this local signature 
coincides with Kuno's one using extended Meyer cocycle (\cite{Kuno2008}) and also 
Yoshikawa's one  (\cite{Yoshikawa2000}) using theta function.
On the other hand, 
Enokizono \cite{Enokizonostrange} constructed another 
local signature for non-hyperelliptic genus $3$  germs whose support and vales are 
completely different from the above one.
\end{remark}


\section{Preparations for calculations of Indices}
\label{subsec4prep}
Here, let $f:S \rightarrow \Delta, \: F=f^{-1}(0)$ be a degeneration of non-hyperelliptic 
curves of genus 3, and ${\rm Ind}(f,F)$ be the Castelnuovo-Horikawa index in 
Definition \ref{defcashorithree}. Among the three equivalent expressions of ${\rm Ind}(f,F)$ 
in (\ref{Eqthreecoincidence}), we choose $\overline{{\rm Ind}}(f,F)$ which is 
explicitly given by (\ref{Eqpreindgenus3}) for our purpose. 
In this section, we have some preparations for calculating ${\rm Ind}(f,F)$ 
based on (\ref{Eqpreindgenus3}).
The notations are as same as the previous sections.

In \S9,1, we rewrite the formula for ${\rm Ind}(f,F)$ 
by noticing  each contributions of building blocks of nodes and sub-degenerations.

In \S9,2, we summarize the symbols of dressed total valencies of the monodromy data 
which are used in \S \ref{VCHI}.


\subsection{Contributions of nodes and sub-degenerations}
\label{subesecA}

In this subsection, we rewrite the formula for ${\rm Ind}(f,F)$ of (\ref{Eqpreindgenus3}) 
 by choosing parts of contributions of nodes and sub-degenerations.
 First we define the following.
 
\begin{definition}
\label{Def4.1} \ 
{\rm (i)}  Assume $P$ is a non-amphidrome node of the central fiber $\wF$  of the precise  stable 
reduction $\wf$ with action by $G$.
We define the {\em Kronecker's delta $\delta_P^*$ at $P$} by 
\begin{equation}
\label{deltaatP}
\delta_P^*={\rm max}(0, -\bK(P))=
\left\{ 
\begin{array}{ll}
   1,&
           \:\:{\rm if} \:  \bK(P)=-1\\
   0,& 
           \:\:{\rm if} \: \bK(P) \geq 0, 
\end{array}
\right.
\end{equation}
and define  the {\em auxiliary} at $P$ by 
\begin{equation}
\label{Eqepsilonbydelta}
\epsilon(P)= 
\epsilon_{t} \left( 
\frac{\delta^{(1)}(P)}{\lambda^{(1)}(P)}, \frac{\delta^{(2)}(P)}{\lambda^{(2)}(P)} 
\right) \delta_P^*, 
\end{equation}
where $\epsilon_{t}(\delta^{(1)}(P)/\lambda^{(1)}(P), \delta^{(2)}(P)/\lambda^{(2)}(P))$ 
is the Takamura auxiliary in Definition \ref{DefTak} for the non-amphidrome annulus with 
co-valencies $(\delta^{(1)}(P)/\lambda^{(1)}(P), \delta^{(2)}(P)/\lambda^{(2)}(P))$,   
whose values are given in Tables V and  VI in  \S14.

Furthermore, if  $P$ is a separated node, then we define the {\em contribution} at $P$ by
\begin{equation}
\label{csna}
c_{S}^{NA}(P)=
2\bK(P)+
3 \left( \frac{\delta^{(1)}(P)}{\lambda^{(1)}(P)}
+\frac{\delta^{(2)}(P)}{\lambda^{(2)}(P)} \right) 
-\frac{5}{2}+\epsilon(P).
\end{equation}
If  $P$ is a non-separated node, then we also define the {\em contribution} at $P$ by
\begin{equation}
\label{cnsna}
c_{NS}^{NA}(P)=
\frac{\delta^{(1)}(P)}{\lambda^{(1)}(P)}
+\frac{\delta^{(2)}(P)}{\lambda^{(2)}(P)} 
-\frac{5}{2}+\epsilon(P).
\end{equation}

\noindent {\rm (ii)} Assume $P \in \wF$ is an amphidrome node.
If  $P$ is a separated node, then we define 
\begin{equation}
\label{csa}
c_{S}^{A}(P)=
2\bK(P)+3 \cdot \frac{\delta(P)}{\lambda(P)}-2.
\end{equation}
If  $P$ is a non-separated node, then we define 
\begin{equation}
\label{cnsa}
c_{NS}^{A}(P)=
\frac{\delta(P)}{\lambda(P)}-2.
\end{equation}

\noindent {\rm (iii)} For a sub-degeneration ${\rm sub}(\of_i)$ $(1 \leq i \leq n_B)$ of $f$, 
we  define its {\em contribution} by 
\begin{equation}
\label{eqcontris}
{\rm sub}(\of_i)=\frac{9}{4}{\rm Lsd}(\of_i, \oF_i)
+\frac{5}{4}\chi_{{\rm top}}(\oF_i)+ \sharp {\rm cont}(\of_i).
\end{equation}

\end{definition}

The following result is a direct consequence of Corollary \ref{Corgenus3preHor} and 
Proposition \ref{coincidence}.

\begin{theorem}
\label{Thgenus3}
Let $(f, F)$ be a fiber germ of non-hyperelliptic fibration of genus $3$.
Then the Castelnuovo-Horikawa index is given by
\begin{equation}
\label{Eqcontri}
{\rm Ind}(f,F)=d_{H}(f)+\sum_{i=1}^{n_B} {\rm sub}(\of_i) 
+c_{S}^{NA}+c_{S}^{A}+c_{NA}^{NS}+c_{A}^{NS}+5-\sharp{\rm dcon}(f), 
\end{equation}
where 
$c_{S}^{NA}=\sum_{P \in \overline{{\rm Nam}}^{(1)}(\wF)}c_{S}^{NA}(P)$, 
$c_{S}^{A}=\sum_{P \in \overline{{\rm Am}}^{(1)}(\wF)}c_{S}^{A}(P)$, 
$c_{NA}^{NS}=\sum_{P \in \overline{{\rm Nam}}^{(0)}(\wF)}c_{NA}^{NS}(P)$ and 
$c_{A}^{NS}=\sum_{P \in \overline{{\rm Am}}^{(0)}(\wF)}c_{A}^{NS}(P)$ 
(see (\ref{orbnodedecomp})).
\end{theorem}

\begin{example}
Assume that  $P$ is a separated non-amphidrome node with co-valencies 
$(1/4, 4/5)$. Since $\epsilon_t(1/4,4/5)=3$ by Table V in \S14, we have
$$
c_{S}^{NA}(P)=
2\bK(P)+\frac{13}{20}+3\delta_P^*=
\left\{ 
\begin{array}{ll}
  2\bK(P)+\frac{13}{20},&
          \:\:{\rm if} \:  \bK(P) \geq 0\\
  \frac{23}{20},& 
          \:\:{\rm if} \: \bK(P) = -1. 
\end{array}
\right.
$$
\end{example}

We discuss with the contribution of sub-degeneration $\of_i:\oS_i \rightarrow \Delta$ 
of genus $g' \leq 2$.

\begin{lemma}
\label{Lemsubgenusone}
Let $\of_i:\oS_i \rightarrow \Delta$ be  a degeneration of genus $g'$ 
(with periodic monodromy).

\noindent 
{\rm (i)} If $g'=2$, then  ${\rm sub}(\of_i)$ are  given in the column of ``sub" 
in Table III in \S13.

\noindent 
{\rm (ii)} If $g'=1$, then ${\rm sub}(\of_i)$  satisfies 
$$
{\rm sub}(\of_i)=-3 \left( \frac{\delta}{\lambda} \right)^{{\rm fix}}
$$
where $(\delta/\lambda)^{{\rm fix}}$ is the co-valency at the fixed point 
of $\mu_{\of_i}$.
\end{lemma}

{\it Proof} \quad By substituting the data of other columns of Table III to 
the definition (\ref{eqcontris}), we have the assertion (i). 
The assertion (ii) follows from 
Corollary \ref{ellipticrelation}.
\qed

\begin{remark} {\bf (treatment of the contribution of sub-degeneration of genus 0)}
\label{remsubgenuszero}

If $\of_i:\oS_i \rightarrow \Delta$ is a degeneration of genus $0$ 
with total valency $1/m+(m-1)/m \:\:(m \geq 2)$, then the irreducible decomposition 
$\oF_i$ of the normally minimal model is given by 
$\oF_i=mE_0+E_1+(m-1)E_{2,1}+(m-2)E_{2,2}+ \cdots +2E_{2,m-2}+E_{2,m-1}$ with 
$E_0^2=-1, \:E_1^2=-m,\: E_{2, j}^2=-2$ $(1 \leq j \leq m-1)$ such that 
the dual graph is a chain of $\bP^1$ as in Figure X.
We have $\chi_{{\rm top}}(\oF_i)=m+2$ and 
$$
{\rm Lsd}(\of_i)=-\frac{1}{3} \left( 
\frac{1+1}{m}+\frac{(m-1)+(m-1)}{m}
+m+2(m-1)
\right) = -m.
$$
The components $E_0, \:E_{2,1}, \cdots, E_{2,m-1}$ are infinitely near $(-1)$ curves 
and should be contracted to points by this order so that the relatively minimal model 
is a $\bP^1$-bundle over $\Delta$ whose central fiber is the proper image of $E_1$, 
i.e. $\sharp {\rm cont}(\of_i)=m$.
Therefore we have 
${\rm sub}(\of_i)=(9/4) \cdot (-m)+(5/4)(m+2)+m=5/2$.

\begin{figure}[h]

\setlength{\unitlength}{1.20mm}
\begin{picture}(150,50)(0,0)

\begingroup
\linethickness{1.1pt}
\multiput(19,30)(70,0){2}{\circle{12}}
\endgroup
\multiput(18, 28.5)(70,0){2}{\makebox(3,3){${\bf m}$}}
\put(17, 37.5){\makebox(3,3){$-1$}}
\put(18, 19){\makebox(3,3){$E_1$}}
\put(87, 37.5){\makebox(3,3){$-2$}}
\multiput(8,30)(70,0){2}{\circle{10}}
\multiput(7, 28.5)(70,0){2}{\makebox(3,3){$1$}}
\multiput(6, 37)(70,0){2}{\makebox(3,3){$-m$}}
\put(7, 20){\makebox(3,3){$E_{0}$}}
\put(18, 19){\makebox(3,3){$E_{1}$}}
\multiput(30,30)(70,0){2}{\circle{10}}
\multiput(28.8, 28.5)(70,0){2}{\makebox(3,3){$m-1$}}
\multiput(28.5, 37)(70,0){2}{\makebox(3,3){$-2$}}
\put(29, 20){\makebox(3,3){$E_{2,1}$}}
\multiput(40,30)(70,0){2}{\circle{10}}
\multiput(38.8, 28.5)(70,0){2}{\makebox(3,3){$m-2$}}
\multiput(38.5, 37)(70,0){2}{\makebox(3,3){$-2$}}
\put(39, 20){\makebox(3,3){$E_{2,2}$}}
\multiput(48,30)(3.5,0){2}{\circle*{1}}
\multiput(118,30)(3.5,0){2}{\circle*{1}}
\multiput(59,30)(70,0){2}{\circle{10}}
\multiput(58, 28.5)(70,0){2}{\makebox(3,3){$1$}}
\multiput(58.5, 37)(70,0){2}{\makebox(3,3){$-2$}}
\put(59, 20){\makebox(3,3){$E_{2,m-1}$}}

\put(89,19){\circle{10}}
\put(88,17.5){\makebox(3,3){$m$}}
\put(80, 17){\makebox(3,3){$E_{3}$}}
\multiput(89,8.5)(0,3.5){2}{\circle*{1}}

\put(31, 44){\makebox(3,3){$\oF_i$}}
\put(100, 44){\makebox(3,3){$\oF$}}

\end{picture}

\vspace{-0.6cm}
\begin{center}
Figure X: Embedding of degenerate  fiber $\oF_i$  of genus $0$ to
a normally minimal fiber $\oF$ 
\end{center}

\end{figure}

Nevertheless, if we embed $\oF_i$ as a sub-divisor of normally minimal 
fiber $\oF$ of the original degeneration $f$ of genus 3, then other components 
of $\oF$ (like $F_3$ etc. in Figure X) must intersect $E_0$ so that the 
self-intersection number of $E_0$ as a component of $\oF$ is strictly smaller 
than $-1$.
Consequently, the above contractions never occur so that this ''loosing process" 
contributes $m$ to $\sharp{\rm dcon}(f)$ in (\ref{Eqcontri}).
Thus $\of_i$ really contributes ${\rm Ind}(f,F)$ by
\begin{equation}
\label{Eqsubdash}
{\rm sub}'(\of_i):= {\rm sub}(\of_i)-m=\frac{5}{2}-m.
\end{equation}
By using ${\rm sub}'(\of_i)$ as the contribution of sub-degeneration 
instead of ${\rm sub}(\of_i)$, this type of 
disappeared contraction never been counted as a part of contribution to 
$\sharp {\rm cont}(\of_i)$  in our discussion afterwards. 

\end{remark}


\subsection{Monodromy power symbols of  dressed total valencies}
\label{subsecC}

In our discussions of the following section, 
we frequently use dressed total valency of a Riemnann surface with boundary,  
or equivalently that of an automorphism $f$ of a 
pointed irreducible stable curve ($C, P_1, \cdots, P_n$) 
of small genus.
These are classified in \cite[p.203 $\sim$ 206]{AI}, 
but here we completely rewrite them by using the notion of powers of elements in the  baskets of monodromies 
as in \S \ref{SubsecBaskCycAuto} and \S5.

We review the role of our notations.
We use $s, \alpha, \beta, \gamma$ as the symbols of total valencies of genus $0,1,2,3$ respectively 
by lining up those of the arithmetic genus and the genus of normalization if they are different 
each other.
We also express the order of the map and the number of times of ``i" as the number of assigned points 
in the lower suffices.
If there exists several maps in the same nature as above, we distinguish them 
by ``a``, `b" etc. in the lower suffices.

(I) First we consider the case where the arithmetic genus of $C$ is at most one.
We divide into the following eight classes  $[\alpha_{i}]$ $\sim$  $[s_{iiii}]$.

\noindent ${\rm (I.1) \ Class} \:[\alpha_i]$ :
One-pointed smooth elliptic curve $(C,P)$ (see \cite[(iv), p.204]{AI}).

We choose $\alpha_{6i}={\bf 1/6}+1/3+1/2$ and 
$\alpha_{4i}={\bf 1/4}+1/2+1/2$ as the generators of the basket, 
where the bold-faced valencies are attached to the assigned point $P$.
For other members, several expressions are possible as follows:

\quad $\alpha_{3i}=\alpha_{6i}^2={\bf 1/3}+1/3+1/3$, \ \ 
$\alpha_{3i}^2=\alpha_{6i}^4={\bf 2/3}+2/3+2/3$, \ \ 

\quad $\alpha_{2i}=\alpha_{6i}^3=\alpha_{4i}^2={\bf 1/2}+1/2+1/2+1/2$, \ \ 
$\alpha_{1i}=\alpha_{6i}^0=\alpha_{4i}^0=\alpha_{3i}^0=\alpha_{2i}^0={\rm Id}_{(C,P)}.$

\medskip

\noindent ${\rm (I.2) \ Class} \: [\alpha_{ii}]$:
Two-pointed smooth elliptic curve $(C,P_1,P_2)$  (\cite[(v), p.205]{AI}).

First we assume $f \in {\rm Aut}(C,P_1,P_2)$ fixes each $P_j$ $(j=1,2)$. 
We choose $\alpha_{4aii}={\bf 1/4}+{\bf 1/4}+1/2$  and 
$\alpha_{3aii}={\bf 1/3}+{\bf 1/3}+1/3$ as the generators of the basket, 
where the bold-faced valencies are attached to the assigned points $P_1$ and $P_2$.
Other members are as follows:

\quad $\alpha_{4aii}^3={\bf 3/4}+{\bf 3/4}+1/2$, \ \ 
$\alpha_{3aii}^2={\bf 2/3}+{\bf 2/3}+2/3$, \ \ 

\quad $\alpha_{2aii}=\alpha_{4ii}^2={\bf 1/2}+{\bf 1/2}+1/2+1/2$, \ \ 
$\alpha_{1aii}={\rm Id}_{(C,P_1,P_2)}$.

Next we assume ($P_1,P_2$), i.e. $f$ interchanges $P_1$ and $P_2$. 
We denote the members as 
$\alpha_{6bii}=1/6+{\bf 1/3}+1/2$,  $\alpha_{6bii}^5=5/6+{\bf 2/3}+1/2$, 
$\alpha_{4bii}=1/4+1/4+{\bf 1/2}$, $\alpha_{4bii}^3=3/4+3/4+{\bf 1/2}$, 
$\alpha_{2bii}=1/2+1/2+1/2+1/2+{\bf 1}$, 
and $\alpha_{2uii}=${\it unramified double cover}.
(Note that $\alpha_{2bii} \not= \alpha_{4bii}^2, \alpha_{6bii}^3$.)

\medskip

\noindent ${\rm (I.3) \ Class} \: [\alpha_{iii}]$: Three-pointed smooth elliptic curve $(C,P_1,P_2,P_3)$  (\cite[(vi), p.205]{AI}).

Assume $f \in {\rm Aut}(C,P_1,P_2,P_3)$ fixes each $P_j$ $(j=1,2, 3)$. 
We denote the members as  
$\alpha_{3aiii}={\bf 1/3}+{\bf 1/3}+{\bf 1/3}$, \ 
$\alpha_{3aiii}^2={\bf 2/3}+{\bf 2/3}+{\bf 2/3}$, \ 
$\alpha_{2aiii}^2={\bf 1/2}+{\bf 1/2}+{\bf 1/2}+1/2$, \ 
$\alpha_{1aiii}={\rm Id}_{(C,P_1,P_2, P_3)}$.

Assume $f$ satisfies ($P_1,P_2$) by fixing $P_3$. 
We denote the members as 
$\alpha_{6biii}={\bf 1/6}+{\bf 1/3}+1/2$, \ 
$\alpha_{6biii}^5={\bf 5/6}+{\bf 2/3}+1/2$, \ 
$\alpha_{4biii}={\bf 1/4}+{\bf 1/4}+1/2$, \ 
$\alpha_{4biii}^3={\bf 3/4}+{\bf 3/4}+1/2$, \ 
$\alpha_{2biii}^3={\bf 1/2}+1/2+1/2+1/2+{\bf 1}$ and 
$\alpha_{2uiii}=$ coming from an unramified double cover.

Assume $f$ satisfies ($P_1,P_2, P_3$), 
i.e. permutes cyclically. 
We denote the members as
$\alpha_{6ciii}={\bf 1/6}+1/3+{\bf 1/2}$, \ 
$\alpha_{6ciii}^5={\bf 5/6}+2/3+{\bf 1/2}$, \ 
$\alpha_{3ciii}=\alpha_{6ciii}^2=1/3+1/3+1/3+{\bf 1}$, \ 
$\alpha_{3ciii}^2=2/3+2/3+2/3+{\bf 1}$ and 
$\alpha_{3uiii}=$ coming  from an unramified triple cover.

\medskip

\noindent ${\rm (I.4) \ Class} \: [\alpha s_{i}]$: 
One-pointed nodal elliptic curve $(C,P)$ with a node $Q$ (\cite[(xi), p.206]{AI}).

The basket consists of two elements 
$\alpha s_{2i}={\bf 1/2}+1/2 +((1))_{{\rm amp}}$ and  
$\alpha s_{1i}={\rm Id}_{(C,P)}$, 
where $((1))_{{\rm amp}}$ (i.e. $1$-times amphidrome rotation)  is attached to $Q$.

\medskip

\noindent ${\rm (I.5) \ Class} \: [\alpha s_{ii}]$: 
Two-pointed nodal elliptic curve $(C,P_1, P_2)$ with a node $Q$ 
(\cite[(xii), p.206]{AI}).
\ Assume $f$ fixes each $P_j$ $(j=1,2)$. 
We denote the members as

\qquad $\alpha s_{2aii}={\bf 1/2}+{\bf 1/2} +((1))_{{\rm amp}}$, \ \ 
$\alpha s_{1aii}={\rm Id}_{(C,P_1, P_2)}$.

Assume  $f$ satisfies ($P_1,P_2$).
We denote the members as

\qquad $\alpha s_{2bii}=1/2+1/2+((1))_{{\rm amp}}+{\bf 1}$, \ 
$\alpha s_{2b'ii}=((1/2))+((1/2))+{\bf 1}$,  

\noindent where $Q$ for $\alpha s_{2b'ii}$ is non-amphidrome with both-sided valencies $1/2$.

\medskip

\noindent ${\rm (I.6) \ Class} \: [\alpha s_{iii}]$: 
Three-pointed nodal elliptic curve $(C,P_1, P_2, P_3)$ with a node $Q$ 
(\cite[(xiii), p.206]{AI}).
The members consists of 

$\alpha s_{3iii}=((1/3))+((2/3))+{\bf 1}$, \ 
$\alpha s_{2iii}=((1/2))+1/2+((1))_{{\rm amp}}+{\bf 1}$, 
$\alpha s_{1iii}={\rm Id}_{(C,P_1,P_2, P_3)}$.

\medskip

\noindent ${\rm (I.7) \ Class} \: [s_{iii}]$: 
Three-pointed smooth rational curve $(C,P_1, P_2, P_3)$ 
(\cite[(ix), p.206]{AI}).

If $f$ fixes each $P_j$ $(j=1,2,3)$, then 
$s_{1iii}={\rm Id}_{(C,P_1,P_2, P_3)}$.

If $f$ satisfies ($P_1,P_2$) by fixing $P_3$, then $s_{2iii}={\bf 1/2}+1/2+{\bf 1}$.

If $f$ satisfies ($P_1,P_2, P_3$), then $s_{3iii}=1/3+2/3+{\bf 1}$.

\medskip

\noindent ${\rm (I.8) \ Class} \: [s_{iiii}]$: 
Four-pointed  smooth rational curve $(C, P_1,P_2,P_3,P_4)$ 
(\cite[(x), p.206]{AI}).

If $f$ fixes each $P_j$ $(j=1,2,3,4)$, then 
$s_{1iii}={\rm Id}_{(C,P_1,P_2, P_3,P_4)}$.

If $f$ satisfies ($P_1, P_3$) and ($P_2, P_4$), then 
$s_{2iiii}=s_{4iiii}^2=1/2+ 1/2+{\bf 1}+{\bf 1}$.

If $f$ satisfies($P_1, P_2$), $f(P_3)=P_3$, $f(P_4)=P_4$, 
then  $s_{2aiiii}={\bf 1/2}+ {\bf 1/2}+{\bf 1}$.

If $f(P_1)=P_1$, ($P_2, P_3, P_4$), then $s_{3iiii}={\bf 1/3}+ 2/3+{\bf 1}$ or 
$s_{3iiii}^2={\bf 2/3}+ 1/3+{\bf 1}$.

If $f$ satisfies ($P_1, P_2, P_3, P_4$), then $s_{4iiii}=1/4+ 3/4+{\bf 1}$.

\medskip

(II) Next we consider the case where the arithmetic genus of $C$ is $2$. 
We divide into the following three classes $[\beta_i]$, $[\beta \alpha_i]$ and  
$[\beta s_i]$.

\noindent ${\rm (II.1) \ Class} \: [\beta_i]$: 
One-pointed smooth genus two curve $(C, P)$  
(\cite[(ii), p.203]{AI}). \ 
It consists of the following four baskets.

\noindent 
(1) 
$\beta_{10i}={\bf 1/10}+2/5+1/2$, \ 
$\beta_{10i}^2={\bf 1/5}+2/5+2/5$, \ 
$\beta_{10i}^3={\bf 7/10}+4/5+1/2$, \\ 
\quad \ \ $\beta_{10i}^4={\bf 3/5}+1/5+1/5$, \ 
$\beta_{10i}^5={\bf 1/2}+1/2+1/2+1/2+1/2+1/2$, \ 
$\beta_{10i}^6={\bf 2/5}+4/5+4/5$, \\ 
\quad \ \ $\beta_{10i}^7={\bf 3/10}+1/5+1/2$, \ 
$\beta_{10i}^8={\bf 4/5}+3/5+3/5$, \ 
$\beta_{10i}^9={\bf 9/10}+3/5+1/2$, \ $\beta_{1i}={\rm Id}$.

\noindent 
(2)
$\beta_{8i}={\bf 1/8}+3/8+1/2$, \ 
$\beta_{8i}^2={\bf 1/4}+3/4+1/2+1/2$, \ 
$\beta_{8i}^3={\bf 3/8}+1/8+1/2$, \ 
$\beta_{8i}^4=\beta_{10i}^5$, \\ 
\quad \ \ $\beta_{8i}^5={\bf 5/8}+7/8+1/2$, \ 
$\beta_{8i}^6={\bf 3/4}+1/4+1/2+1/2$, \ 
$\beta_{8i}^7={\bf 7/8}+5/8+1/2$.

\noindent 
(3)
$\beta_{6ai}={\bf 1/6}+1/6+2/3$, \ 
$\beta_{6ai}^2={\bf 1/3}+1/3+2/3+2/3$, \ 
$\beta_{6ai}^3={\bf 1/2}+1/2 \:(\overline{g}=1)$, \\ 
\quad \ \ $\beta_{6ai}^4={\bf 2/3}+2/3+1/3$+1/3, \
$\beta_{6ai}^5={\bf 5/6}+5/6+1/3$.

\noindent 
(4)
$\beta_{5ai}={\bf 1/5}+1/5+3/5$, \ 
$\beta_{5ai}^2={\bf 3/5}+3/5+4/5$, \ 
$\beta_{5ai}^3={\bf 2/5}+2/5+1/5$, \\ 
\quad \ \ $\beta_{5ai}^4={\bf 4/5}+4/5+2/5$.

\medskip

\noindent ${\rm (II.2) \ Class} \: [\beta \alpha_i]$: 
One-pointed nodal genus two curve $(C, P)$ 
with a node $Q$ 
(\cite[(vii), p.205]{AI}).\ 
It consists of the following two baskets.

\noindent 
(1) 
$\beta \alpha_{6i}={\bf 1/6}+((1/3))_{{\rm amp}}+1/2$, \ 
$\beta \alpha_{6i}^2={\bf 1/3}+((1/3))+((1/3))$, \\
\quad \ \  $\beta \alpha_{6i}^3={\bf 1/2}+1/2+1/2+1/2+((1))_{{\rm amp}}$, \ 
$\beta \alpha_{6i}^4={\bf 2/3}+((2/3))+((2/3))$, \\ 
\quad \ \ $\beta \alpha_{6i}^5={\bf 5/6}+((2/3))_{{\rm amp}}+1/2$, \ 
$\beta \alpha_{1i}={\rm Id}$.

\noindent 
(2) 
$\beta \alpha_{4i}={\bf 1/4}+1/4+((1/2))_{{\rm amp}}$, \ 
$\beta \alpha_{4i}^2={\bf 1/2}+((1/2))+((1/2))+1/2$, \\
\quad \ \ $\beta \alpha_{4i}^3={\bf 3/4}+3/4+((1/2))_{{\rm amp}}$.

\medskip

\noindent ${\rm (II.3) \ Class} \: [\beta s_i]$: 
One-pointed nodal genus two curve $(C, P)$ 
with nodes $Q_1$, $Q_2$ 
(\cite[(xiv), p.206]{AI}).
\ It consists of the following two baskets.

\noindent 
(1) 
$\beta s_{4i}={\bf 1/4}+3/4+((1))_{{\rm amp}} \:\: (Q_1, Q_2)$, \ 
$\beta s_{4i}^2={\bf 1/2}+1/2+((1))_{{\rm amp},Q_1}+((1))_{{\rm amp},Q_2}$, \\
\quad \ \ $\beta s_{4i}^3={\bf 3/4}+1/4+((1))_{{\rm amp}} \:\: (Q_1, Q_2)$, \ 
$\beta s_{1i}={\rm Id}$.

\noindent 
(2) 
$\beta s_{2ai}={\bf 1/2}+1/2+((1))+((1)) \:\: (Q_1, Q_2)$.

\medskip

(III) We consider the case where $C$ has the arithmetic genus $3$ with nodes and without 
marked points. We divide into the following three classes 
$[\gamma \beta$], $[\gamma \alpha]$ and $[\gamma s]$.

\noindent ${\rm (III.1) \ Class} \: [\gamma \beta]$: 
Nodal genus three curve $C$ with  a node $Q$ 
(\cite[(iii), p.203]{AI}).

Assume $Q$ is non-amphidrome. Then there exist five baskets 
whose generators are 
$\gamma \beta_{5a}=((2/5))+((2/5))+1/5$, \ \ 
$\gamma \beta_{6a}=((1/6))+((1/6))+2/3$, \ \ 
$\gamma \beta_{8}=((1/8))+((3/8))+1/2$, \ \ 
$\gamma \beta_{5b}=((1/5))+((2/5))+2/5$, \ \ 
$\gamma \beta_{3b}=((1/3))+((2/3))+1/3+2/3$ 
respectively, where 
the valencies surrounded by double parentheses are attached to both sides of $Q$.
Two baskets generated by $\gamma \beta_{5a}$ and $\gamma \beta_{6a}$ are already appeared 
in \S5.2 as monodormies of mixed germs.
Other three baskets are given as monodromies of non-mixed germs, whose members (except for generators) are 
as follows:

$\gamma \beta_{8}^2=((1/4))+((3/4))+1/2+1/2$, \
$\gamma \beta_{8}^4=((1/2))+((1/2))+1/2+1/2+1/2+1/2$, \

$\gamma \beta_{8}^5=((5/8))+((7/8))+1/2$, \
$\gamma \beta_{8}^3=\gamma \beta_{8}$, $\gamma \beta_{8}^6=\gamma \beta_{8}^2$, 
$\gamma \beta_{8}^7=\gamma \beta_{8}^5$, 

$\gamma \beta_{5b}^2=((2/5))+((4/5))+4/5$, \
$\gamma \beta_{5b}^3=((3/5))+((1/5))+1/5$, \

$\gamma \beta_{5b}^4=((4/5))+((3/5))+3/5$, \ $\gamma \beta_{1}={\rm Id}_{C}$.

Assume $Q$ is amphidrome. Then 
$\gamma \beta_{10b}=1/10+((2/5))+1/2$, \
$\gamma \beta_{6b}=1/6+1/6+((2/3))$, \
$\gamma \beta_{6c}=((1/3))+2/3+1/2+1/2$ 
and their odd powers $\gamma \beta_{10b}^k$ ($k=1,3,5,7$), 
$\gamma \beta_{6b}^k$ ($k=1,3,5$), 
$\gamma \beta_{6c}^k$ ($k=1,3,5$) are 
appeared 
in \S5.2 as monodormies of mixed germs.
The members for non-mixed germs consist of unique element

$\gamma \beta_{4a}=1/4+3/4+((1/2))+1/2$.

\medskip

\noindent ${\rm (III.2) \ Class} \: [\gamma \alpha]$: 
Nodal genus three curve $C$ with nodes $Q_1$,  $Q_2$
(\cite[(viii), p.205]{AI}).

The five baskets generated by the following elements are 
given in 
\S5.3 as monodormies of mixed germs; \ 
$\gamma \alpha_{4a}=((1/4))+((1/4))+((1/2))_{{\rm amp}}$, \ 
$\gamma \alpha_{4b}=1/4+1/4+1/2+((1))_{{\rm amp}}+((1))_{{\rm amp}}$  with $(Q_1, Q_2)$, \ 
$\gamma \alpha_{2a}=1/2+1/2+1/2+1/2+((1))_{{\rm amp}}+((1))_{{\rm amp}}$, \ 
$\gamma \alpha_{2b}=$ coming from unramified double cover with ${\rm Amp}(Q_1, Q_2)$, \ 
$\gamma \alpha_{2c}=$ coming from unramified double cover with $(Q_1, Q_2)$.
The members for non-mixed germs consist of the following two elements;

$\gamma \alpha_{2d}=((1/2))+((1/2))+1/2+1/2+((1))$, \ 

$\gamma \alpha_{4c}=$ coming from unramified 4-fold cover with 
$(Q_1, Q_2)$, ${\rm Amp}(Q_1, Q_2)$.

\medskip

\noindent ${\rm (III.3) \ Class} \: [\gamma s]$: 
Nodal genus three curve $C$ with nodes $Q_1$, 
$Q_2$, $Q_3$
(\cite[(xv), p.206]{AI}).

The three baskets generated by the following elements are appeared in 
\S5.4 as monodormies of mixed germs; 
 
$\gamma s_{6}=1/6+5/6+((1))$ with ${\rm Amp}(Q_1, Q_2, Q_3)$, 

$\gamma s_{2a}=1/2+1/2+((1))+((1))+((1))$ with ${\rm Amp}(Q_1)$ and $(Q_2, Q_3)$,

$\gamma s_{2b}=((1/2))+((1/2))+((1))+((1))$ with $(Q_1, Q_2)$ and $f(Q_3)=Q_3$.

\noindent The members for non-mixed germs consist of the following two elements;

$\gamma s_{2c}=((1/2))+((1/2))+((1))+((1))$ with ${\rm Amp}(Q_1, Q_2)$, 

$\gamma s_{4}=((1/4))+((3/4))+((1))$ with ${\rm Amp}(Q_1, Q_2)$ and $f(Q_3)=Q_3$.

\section{Determination of values of Indices}
\label{VCHI}

We simply call Index as the Castelnuovo-Horikawa index for a non-hyperelliptic fiber germ $(f,F)$
of genus 3.
The aim of this section is to determine the value of Index of any germ.

According to the classification of the types or series of the stable reduction fiber $\wF$ in \S.2.2 
(\cite[Table 2, P.221]{AI}), 
we discuss them by separating the cases into 
types A, B, C, D and series ${\overline E}, {\overline H}, {\overline L}$.
Here series ${\overline E}$  consists of six types E, F, G, J, K, N, 
series ${\overline H}$ consists of three types H, I, O, 
and series ${\overline L}$  consists of two  types L and M.

The table of Indices for each type or series is complete in the sense that 
the Index of any member of it is included.
But we remark that, if there are several expressions as  powers of some generators
for the same monodromy, we choose one of them and indicate the value of Index for it.

If $(f,F)$ is a mixed germ, i.e. $\wF$ is hyperelliptic,  then we symply 
set (if there is no confusion) the lower integral  part of the hyperelliptic degree as 
\begin{equation}
\label{EqL}
L:={\bf L}(d_{H}(f,F))=d_{H}(f,F) -\{ d_{H}(f,F) \rangle \in \bZ_{\geq 0}
\end{equation}
If $(f,F)$ is a non-mixed germ, i.e. $\wF$ is non-hyperelliptic, then we set $L=0$.

The  notations are essentially same as the previous sections.
But we might sometimes use more simplified ones, which are explained in each subsection.

\subsection{Germs of type A}
\label{subsec4A}

In this subsection, we determine ${\rm Ind}(f,F)$ for a germ $(f,F)$ of 
type $A_j$ ($0 \leq j \leq 3$), i.e. the stable reduction fiber $\wF$ 
is irreducible with ($3-j$) nodes.

The classification of mixed germs is given in 
\S5.1 $\sim$ \S5.4, 
while the non-mixed germs of type $A_3$ coincide with the germs  which satisfy 
$\{ d_{H}(f,F) \rangle =0$ in Table II in \S13.
Non-mixed germs of  type $A_j$ ($0 \leq j \leq 2$) are as follows.

[$A_2$]: $\gamma \beta_{8}^{\ell}$ $(1 \leq \ell \leq 7)$, \  
$\gamma \beta_{5b}^{\ell}$ $(1 \leq \ell \leq 4)$, \ 
$\gamma \beta_{3b}$, \ 
$\gamma \beta_{4a}$,

[$A_1$]: $\gamma \alpha_{2d}$, \ 
$\gamma \alpha_{4c}$, \ \ 
[$A_0$]: $\gamma s_{2c}$, \ $\gamma s_{4}$. 


\begin{prop}
\label{typeAthm}
Let $(f,F)$ be a fiber germ of type A of non-hyperelliptic degeneration of genus $3$.
Then the Castelnuovo-Horikawa index ${\rm Ind}(f,F)$ has the following value.

\noindent {\rm (1)} If $(f,F)$ is of type $A_3$, then ${\rm Ind}(f,F)$ is written 
in the column of ``Ind" of Table II in \S14.1.

\noindent {\rm (2)} Assume $(f,F)$ is of type $A_2$.
If the unique node $P$ on $\wF$ is non-amphidrome, then we have the following table:  
\begin{small}
\begin{center}
\begin{tabular}{|c||c|c|c|c|c|c|c|c|c|} \hline
${\rm dTV}$ 
&$\gamma \beta_1$&$\gamma \beta_{5a}$
&$\gamma \beta_{5a}^2$
&$\gamma \beta_{5a}^{\ell}(\ell=3,4)$
&$\gamma \beta_{5b}$
&$\gamma \beta_{5b}^2$&$\gamma \beta_{5b}^3$&$\gamma \beta_{5b}^4$
&  \\
\hline
${\rm Ind}$
&$L+1$&$L+\delta_P^*+2$&$L+\delta_P^*+1$&$L$&$1$&$2\delta_P^*$&
$0$&$2\delta_P^*$& \\
\hline \hline
${\rm dTV}$
&$\gamma \beta_{6a}$&$\gamma \beta_{6a}^2$&$\gamma \beta_{6a}^3$
&$\gamma \beta_{6a}^{\ell}(\ell=4,5)$
&$\gamma \beta_{8}$&$\gamma \beta_{8}^2$
&$\gamma \beta_{8}^4$
&$\gamma \beta_{8}^5$&$\gamma \beta_{3b}$
\\
\hline
${\rm Ind}$
&$L$&$L$&$L+2$&$L+\delta_P^*+1$&$0$&$0$&$0$&$\delta_P^*$&$0$ 
\\
\hline
\end{tabular}
\end{center}
\end{small}
where $\gamma \beta_{5b}^j$ means $\gamma \beta_{10b}^{2j}$ in the notations of (III.1) 
in \S \ref{subsecC}. (We use the similar notations afterwards.)
Moreover if $P$ is amphidrome, then we have the following table:  
\begin{flushleft}
\begin{tabular}{|c||c|c|c|c|c|c|c|c|} \hline
${\rm dTV}$ 
&$\gamma \beta_{10b}^{\ell}$ $(\ell=1,3,5,7)$ &$\gamma \beta_{10b}^{9}$
&$\gamma \beta_{6b}$&$\gamma \beta_{6b}^3$&$\gamma \beta_{6b}^5$&$\gamma \beta_{6c}$
&$\gamma \beta_{6c}^5$&$\gamma \beta_{4a}$ 
\\
\hline
${\rm Ind}$
&$L+1$&$L$&$L+1$&$L+2$&$L$&$L+1$&$L+2$&$0$ \\
\hline
\end{tabular}
\end{flushleft}
\noindent {\rm (3)} If $(f,F)$ is of type $A_1$, then we have the following table:  
\begin{flushleft}
\begin{tabular}{|c||c|c|c|c|c|} \hline
${\rm dTV}$ 
&$\gamma \alpha_{1}$
&$\gamma \alpha_{4a}^{\ell} \:(\ell=1,2)$
&$\gamma \alpha_{4a}^3$
&$\gamma \alpha_{4b}^{\ell} \: (1 \leq \ell \leq 3)$
&$\gamma \alpha_{2a}$
\\
\hline
${\rm Ind}$
&$L+2$
&$L+1$
&$L+\delta_P^*+1$
&$L+2$
&$L+2$
\\
\hline \hline
${\rm dTV}$ 
&$\gamma \alpha_{2b}$
&$\gamma \alpha_{2c}$
&$\gamma \alpha_{2d}$
&$\gamma \alpha_{4c}$
& 
\\
\hline
${\rm Ind}$
&$L+2$
&$L+3$
&$0$
&$3$ 
& \\
\hline
\end{tabular}
\end{flushleft}
\noindent {\rm (4)} If $(f,F)$ is of type $A_0$, then we have the following table: 
\begin{flushleft}
\begin{tabular}{|c||c|c|c|c|c|c|c|c|} \hline
${\rm dTV}$ 
&$\gamma s_{1}$&$\gamma s_{6} (=\gamma s_{6}^5)$&$\gamma s_{6}^2 (=\gamma s_{6}^4)$&$\gamma s_{6}^3$
&$\gamma s_{2a}$&$\gamma s_{2b}$&$\gamma s_{2c}$&$\gamma s_{4}$ \\
\hline
${\rm Ind}$
&$L+1$&$L+1$&$L+3$&$L+3$&$L+3$&$L+2$&$2$&$1$ \\
\hline
\end{tabular}
\end{flushleft}
\end{prop}

\medskip

{\it Proof} \quad We use simplified notations  ${\rm Ind}:={\rm Ind}(f,F)$, 
$d_H:=d_H(f)$, $\delta^{(1)}/\lambda^{(1)}:=\delta^{(1)}(P)/\lambda^{(1)}(P)$
and so on if there is no confusion.
We use the same notations afterwards.

(1) Assume $f$ is of type $A_{3}$. 
Then $\of$ itself is a unique sub-degeneration of genus $3$.
From (\ref{Eqcontri}), we have ${\rm Ind}=d_H+{\rm sub}(\of)+5-\sharp{\rm decon}$.
Here ${\rm sub}(\of)$ is determined by the columns of ${\rm Lsd}$, $\chi_{{\rm top}}$ and 
$\sharp{\rm cont}$ given in Table II, and $d_H$ has been determined 
by Proposition 5.2 (see also Table II).
Moreover we have $\sharp{\rm decon}=0$.
Hence the assertion follows from simple calculations.

(2) Assume $f$ is of type $A_{2}$. 
$f$ has a unique sub-degeneration $\of_1:\oS_1 \rightarrow \Delta$ of genus 2.
By (\ref{Eqcontri}), 
if $P$ is non-amphidrome, we have 
${\rm Ind}=d_H+{\rm sub}(\of_1)+c_{NS}^{NA}+5-\sharp{\rm decon}$.
If $P$ is amphidrome, then ${\rm Ind}=d_H+{\rm sub}(\of_1)+c_{NS}^{A}+5-\sharp{\rm decon}$.
Here $d_H$ and ${\rm sub}(\of_1)$ are determined by Propositions 5.5, 5.7 
and Table III in \S13 respectively.
We have $\sharp{\rm decon}=0$ by Table VI in \S14, 
and $c_{NS}^{NA}$ and $c_{NS}^{A}$ is easily calculated 
for each case.

For example, we consider the case where $P$ is non-amphidrome such that 
${\rm dTV}$ is $\gamma \beta_{5a}={\bf 2/5}+{\bf 2/5}+1/5$.
Then we have $d_H=3/5+L$ and ${\rm sub}(\of_1)=-23/10$.
Since $\delta^{(1)}/\lambda^{(1)}=\delta^{(2)}/\lambda^{(2)}=3/5$ and 
$\cE(3/5,3/5)=1$ by Table VI, we have $c_{NS}^{NA}=-13/10+\delta_P^*$.
Hence ${\rm Ind}=L+\delta_P^*+2$.

We consider the case  where $P$ is amphidrome such that 
${\rm dTV}$ is $\gamma \beta_{10b}=1/10+((2/5))+{\bf 2/5}+1/2$.
Since $d_H=3/10+L$, ${\rm sub}(\of_1)=-29/10$ and $c_{NS}^{A}=3/5-2=-7/10$, 
we have ${\rm Ind}=L+1$.
The other cases are similar.

(3) Assume $f$ is of type $A_{1}$. 
$f$ has a unique sub-degeneration $\of_1$ of genus $1$, and (\ref{Eqcontri}) is 
reduced to 
\begin{equation}
\label{EqA1Ind}
{\rm Ind}=d_H+{\rm sub}(\of_1)+c_{NS}^{NA}+c_{NS}^{A}+5-\sharp{\rm dcon}.
\end{equation}
For example, we consider the case 
$\gamma \alpha_{4a}^3=((3/4))+((3/4))+((1/2))_{{\rm amp}}$.
In this case, $\wF$ has a non-amphidrome node $P$ with boundary covalencies $3/4$ and $3/4$,  
and an amphidrome node with co-valency $1/2$.
Then we have $c_{NS}^{NA}=3/4+3/4+\cE(3/4, 3/4)\delta_P^*-5/2 = \delta_P^*-1$ 
by Table V in \S14.1, and $c_{NS}^{A}=1/2-2=-3/2$.
Moreover we have $d_H=L+3/4$ by Proposition 5.8, 
${\rm sub}(\of_1)=-3 \cdot 3/4=-9/4$ by Lemma \ref{Lemsubgenusone} 
and clearly have $\sharp{\rm dcon}=0$.
Hence we obtain ${\rm Ind}=L+\delta_P^*+1$ from (\ref{EqA1Ind}).

We consider the case 
$\gamma \alpha_{4b}=1/4+1/4+1/2+((1))_{{\rm amp}}+((1))_{{\rm amp}}, (P_1, P_2)$ 
(see \S5.3, Figure IV).
In this case, two amphidrome nodes $P_1$ and $P_2$ 
sit on the same orbit with co-valency 
$1$ $^{(*)}$.\footnote{(*) This fact is 
explicitly assured as follows. We go back to the notations in Step 2 of the proof of Proposition 5.8.
Let $x=z, \:y=z-(1/2+i/2)$ be the local coordinates around the preimage $P'_1, P''_1$ 
of $P_1$ via the normalization map respectively, which may be considered as the 
local parameters of both banks of the node $P_1$ of $\wF$.
Since the generator of the stabilizer at $P_1$ is the twice composition of 
the map given in (5.19),
it locally acts as $(x,y, t) \mapsto (-y,-x, -t)$, i.e.  the half of the covalency is $1/2$.}
Therefore we have $c_{NS}^{A}=1-2=-1$. We also  have $d_H=L+3/4$, 
${\rm sub}(\of_1)=-3 \cdot 1/4=-3/4$ and 
$c_{NS}^{NA}=0$.
Since the core component  of 
the normally minimal fiber $\oF$ of $f$ has self-intersection number ($-2$), 
none of the  components of  $\oF$ has ($-1$)-contraction.
On the other hand, if we choose the sub-divisor $\oF_1$ of $\oF$ such that 
$\oF_1$ is the normally minimal fiber of sub-degeneration $\of_1$, 
the corresponding core component is a ($-1$)-curve in $\oF_1$ so that $\sharp{\rm cont}({\of_1})=2$.
(In Figure XI, core components are illustrated by bold-faces.)
Hence we have $\sharp{\rm dcon}=2$, and obtain 
${\rm Ind}=L+2$ from (\ref{EqA1Ind}).

\begin{figure}[h]

\setlength{\unitlength}{0.60mm}
\begin{picture}(220,60)(-8,0)

\begingroup
\linethickness{1.1pt}
\put(81,40){\circle{16}}
\endgroup
\put(87,28.5){\circle{10}}
\put(86, 27){\makebox(3,3){$1$}}
\put(96, 27){\makebox(3,3){$-4$}}
\put(75,28.5){\circle{10}}
\put(74, 27){\makebox(3,3){$1$}}
\put(63, 27){\makebox(3,3){$-4$}}
\put(81,53){\circle{10}}
\put(80, 51.5){\makebox(3,3){$2$}}
\put(90, 51.5){\makebox(3,3){$-2$}}
\put(80, 38.5){\makebox(3,3){${\bf 4}$}}
\put(93, 38.5){\makebox(3,3){${\bf -2}$}}
\put(67,40){\circle{12}}
\put(66, 38.5){\makebox(3,3){$4$}}
\put(65, 48){\makebox(3,3){$-2$}}
\multiput(50,40)(3.5,0){3}{\circle*{1}}
\put(40,40){\circle{12}}
\put(39, 38.5){\makebox(3,3){$4$}}
\put(38, 48){\makebox(3,3){$-2$}}
\put(28,40){\circle{12}}
\put(27, 38.5){\makebox(3,3){$4$}}
\put(27, 48){\makebox(3,3){$-2$}}
\put(18.5,46){\circle{10}}
\put(17, 44.5){\makebox(3,3){$2$}}
\put(6, 44.5){\makebox(3,3){$-2$}}
\put(18.5,34){\circle{10}}
\put(17, 32.5){\makebox(3,3){$2$}}
\put(6, 32.5){\makebox(3,3){$-2$}}
\put(44, 15){\makebox(3,3){$\oF$}}

\begingroup
\linethickness{1.1pt}
\put(141,40){\circle{16}}
\endgroup
\put(140, 38.5){\makebox(3,3){${\bf 4}$}}
\put(126, 38.5){\makebox(3,3){${\bf -1}$}}
\put(147,28.5){\circle{10}}
\put(146, 27){\makebox(3,3){$1$}}
\put(156, 27){\makebox(3,3){$-4$}}
\put(135,28.5){\circle{10}}
\put(134, 27){\makebox(3,3){$1$}}
\put(123, 27){\makebox(3,3){$-4$}}
\put(141,53){\circle{10}}
\put(140, 51.5){\makebox(3,3){$2$}}
\put(129, 51){\makebox(3,3){$-2$}}
\put(141, 14){\makebox(3,3){$\oF_1$}}

\put(155,40){\vector(1,0){28}}
\put(164,48){\makebox(9,9){$contrac.$}} 
\put(164,41){\makebox(9,9){$2\:times$}} 
\begingroup
\linethickness{1.8pt}
\put(196.7,35.5){\circle{0.5}} 
\endgroup

\put(192,36){\circle{10}}
\put(191, 34.5){\makebox(3,3){$1$}}
\put(190, 25){\makebox(3,3){$-2$}}
\put(202,36){\circle{10}}
\put(201, 34.5){\makebox(3,3){$1$}}
\put(201, 25){\makebox(3,3){$-2$}}
\put(195.5, 42.5){\makebox(3,3){$Q$}}
\put(215,48){\makebox(9,9){$contact \:of$}} 
\put(215,41){\makebox(9,9){$ord.2\:at\:Q$}} 

\end{picture}

\vspace{-0.8cm}
\begin{center}
Figure XI: Comparison of $\oF$ with $\oF_1$ 
\end{center}

\end{figure}

\noindent The values $h({\rm dTV}):=(d_H,\:{\rm sub}(\of_1), \:c_{NS}^{NA}, \:
c_{NS}^{A},\:\sharp{\rm dcon}) \in \bQ^5$  
for other monodromies are 

$h(\gamma \alpha_{1})=(L+1,0,-5,0,0)$, \ 
$h(\gamma \alpha_{4a})=(L+1/4, -3/4,-2,-3/2,0)$, 

$h(\gamma \alpha_{4a}^2)=(L+1/2, $ $-3/2, -3, 0,0)$, \ 
$h(\gamma \alpha_{4b}^2)=(L+1/2, -3/2, 0, -2,0$), 

$h(\gamma \alpha_{4b}^3)=(L+1/4, -9/4, 0, -1,0$), \ 
$h(\gamma \alpha_{2a})=(L+1, -3/2, -5/2, 0,0)$,

$h(\gamma \alpha_{2b})=(L+1, 0, 0, -4,0)$, \ 
$h(\gamma \alpha_{2c})=(L+1/2, 0, -5/2, 0,0)$, 

$h(\gamma \alpha_{2d})=(0, -3/2, -3/2, -2,0)$, \ 
$h(\gamma \alpha_{4c})= (0, 0, 0, -2,0)$.

\noindent 
By substituting these data to (\ref{EqA1Ind}), we obtain the desired results.

(4) Assume $f$ is of type $A_{0}$. 
$f$ has a unique sub-degeneration $\of_1$ of genus $0$, and (\ref{Eqcontri}) is 
reduced to the same form as (\ref{EqA1Ind}).
For example, we consider the case $\gamma s_{6}=1/6+5/6+((1)), {\rm Amp}(P_1,P_2,P_3),$ $ 
(P_1',P_2', P_3',$ $ P_1'', P_2'',P_3'')$ (see \S5.4, Figure VI).
Since all the nodes $P_1,P_2,P_3$ on $\wF$ are amphidrome with co-valency $1$ 
and sit on the same orbit, we have $c_{NS}^{A}=1-2=-1$ and $c_{NS}^{N}=0$.
We also have $d_H=L+1/2$ by Proposition 5.9.
By Remark \ref{remsubgenuszero}, we have 
${\rm sub}(\of_1)=5/2$ and $\sharp{\rm dcon}=6$.
Thus we obtain ${\rm Ind}=L$ from (\ref{EqA1Ind}).
Next, the value $h({\rm dTV})=(d_H,\:{\rm sub}(\of_1), \:c_{NS}^{NA}, \:
c_{NS}^{A},\:\sharp{\rm decon})$) of other monodromies are 

$h(\gamma s_{1})=(L+1, 5/2, -15/2, 0,0)$, \ 
$h(\gamma s_{6}^2)=(L+1, 5/2, -5/2, 0,3)$, 

$h(\gamma s_{6}^3)=(L+1/2, 5/2, 0, -3,2)$, \ 
$h(\gamma s_{2a})=(L+1, 5/2, -5/2, -1,2)$, 

$h(\gamma s_{2b})=(L+1/2, 5/2, -4, 0,2)$, \ 
$h(\gamma s_{2c})=(0, 5/2, -3/2, -2, 2)$, 

$h(\gamma s_{4})=(0, 5/2, -3/2, -1,4)$.

\noindent 
By substituting these data to (\ref{EqA1Ind}), we obtain the desired results.
\qed


\subsection{Germs of type B}
\label{subsec4B}

In this subsection, we determine ${\rm Ind}(f,F)$ for a germ $(f,F)$ of 
type $B_{i,j}$ ($0 \leq i \leq 2, 0 \leq j \leq 1$), i.e. $\wF$ 
has two irreducible components 
$\wF^{(2)}$ and $\wF^{(1)}$ with arithmetic genus $2$ and $1$ such that 
$P=\wF^{(2)} \cap \wF^{(1)}$ 
is a separable node, 
and the genera of normalization of $\wF^{(2)}$ and $\wF^{(1)}$ 
are $i$ and $j$ respectively.
We express the dressed total valency ${\rm dTV}:={\rm dTV}(f)$ of $f$  by those of 
one-pointed stable curves of arithmetic genera $2$ and $1$ given in \S4.3 as
$$
{\rm dTV}={\rm dTV}(\wF^{(2)}) \cdot {\rm dTV}(\wF^{(1)})
$$
where ${\rm dTV}(\wF^{(2)})$ (resp.~${\rm dTV}(\wF^{(1)})$) is one of the members 
in $[\beta_i], \:[\beta \alpha_i], \:[\beta s_i]$ (resp.~$[\alpha_i], \: [\alpha s_i]$).
By \cite[Th.1.8]{I2004} and Remark 5.11, 
the classification of non-mixed germs are as follows.

[$B_{2,j}$] ($j=0,1$) \ \ $\beta_{6ai}^{\ell} \cdot *$ \ $(1 \leq \ell \leq 5)$, \ \ 
$\beta_{5ai}^{\ell} \cdot *$ \ $(1 \leq \ell \leq 4)$

[$B_{1,j}$] ($j=0,1$) \ \ $\beta \alpha_{4i}^{\ell} \cdot *$ \ $(1 \leq \ell \leq 3)$,

[$B_{0,j}$] ($j=0,1$) \ \ $\beta s_{2ai} \cdot *$, 

\noindent where $*$ means any member in $[\alpha_i]$ and $[\alpha s_i]$.
We also simply denote by $K_P=\bK(P)$.
(We use the same notations afterwards.)


\begin{prop}
\label{typeBthm}
Let $(f,F)$ be a fiber germ of type B of non-hyperelliptic degeneration of genus $3$.
Then we have the following tables for Castelnuovo-Horikawa index ${\rm Ind}(f,F)$. 

\noindent {\rm (1)} If $(f,F)$ is of type $B_{2,1}$, then we have the following table where 
$\alpha_{i}^{{\rm genI}}$ (resp.~$\alpha_{i}^{{\rm genII}}$)
means any member in $[\alpha_i]$ except for 
$\alpha_{6i}$ (resp. $\alpha_{4i}^{3}$).
\begin{flushleft}
\vspace{-0.4cm}
\begin{small}
\begin{tabular}{|c||c|c|c|c|c|} \hline
${\rm dTV}$ 
&$\beta_{1i} \cdot *$ 
&$\beta_{10i} \cdot *$ 
&$\beta_{10i}^2 \cdot *$ 
&$\beta_{10i}^3 \cdot *$ 
&$\beta_{10i}^4 \cdot *$ \\
\hline
${\rm Ind}$
&$L+2K_P+1$
&$L+2K_P$
&$L+2K_P+3 \delta_P^*+1$
&$L+2K_P+3 \delta_P^*$
&$L+2K_P+2 \delta_P^*+1$ \\
\hline
\end{tabular}

\begin{tabular}{|c||c|c|c|c|} \hline
${\rm dTV}$
&$\beta_{10i}^{\ell} \cdot *$ $(\ell=5,6)$ 
&$\beta_{10i}^{\ell} \cdot *$ $(\ell=7,8)$,  $\beta_{10i}^9 \cdot \alpha_{i}^{{\rm genI}}$ 
&$\beta_{10i}^9 \cdot \alpha_{6i}$ 
&$\beta_{8i} \cdot \alpha_i$ \\
\hline
${\rm Ind}$
&$L+2K_P+ \delta_P^*+1$
&$L+2K_P+\delta_P^*+2$
&$L+2K_P+2 \delta_P^*+2$
&$L+2K_P$ \\
\hline
\end{tabular}

\begin{tabular}{|c||c|c|c|c|} \hline
${\rm dTV}$
&$\beta_{8i}^2 \cdot *$
&$\beta_{8i}^3 \cdot *$ 
&$\beta_{8i}^{\ell} \cdot *$ $(\ell=4,5)$ 
&$\beta_{8i}^6 \cdot *,\:  \beta_{8i}^7 \cdot \alpha_i^{{\rm genI}}$ \\
\hline
${\rm Ind}$
&$L+2K_P+3 \delta_P^*$
&$L+2K_P+2 \delta_P^*+1$
&$L+2K_P+ \delta_P^*+1$ 
&$L+2K_P+ \delta_P^*+2$  \\
\hline
\end{tabular}

\begin{tabular}{|c||c|c|c|c|c|} \hline
${\rm dTV}$
&$\beta_{8i}^7 \cdot \alpha_{6i}$ 
&$\beta_{6ai} \cdot *$
&$\beta_{6ai}^2 \cdot *$  
&$\beta_{6ai}^3 \cdot *$ 
&$\beta_{6ai}^\ell \cdot *$ $(\ell=4,5)$ \\
\hline
${\rm Ind}$
&$L+2K_P+2 \delta_P^*+2$
&$2K_P$
&$2K_P+2\delta_P^*$
&$2K_P+ \delta_P^*+2$
&$2K_P+\delta_P^*+1$ \\
\hline
\hline
${\rm dTV}$
&$\beta_{5ai} \cdot *$ 
&$\beta_{5ai}^2 \cdot *$
&$\beta_{5ai}^3 \cdot *$  
&$\beta_{5ai}^4 \cdot \alpha_{4i}^{3}$ 
&$\beta_{5ai}^4 \cdot \alpha_{i}^{{\rm genII}}$ \\
\hline
${\rm Ind}$
&$2K_P+3 \delta_P^*$
&$2K_P+2 \delta_P^*$
&$2K_P+2\delta_P^*+2$
&$2K_P+ 3\delta_P^*+1$
&$2K_P+\delta_P^*+1$ \\
\hline
\end{tabular}
\end{small}
\end{flushleft}


\noindent {\rm (2)} If $(f,F)$ is of type $B_{2,0}$, we have the following table, where $k=1.2$.
\begin{flushleft}
\vspace{-0.4cm}
\begin{small}
\begin{tabular}{|c||c|c|c|} \hline
${\rm dTV}$ 
&$\beta_{1i} \cdot \alpha s_{ki}$ 
&$\beta_{10i}^{\ell} \cdot \alpha s_{ki} \:(\ell=1,3)$ 
&$\beta_{10i}^{\ell} \cdot \alpha s_{ki} \:(\ell=2, 4,5)$ 
 \\
\hline
${\rm Ind}$
&$L+2K_P+k$
&$L+2K_P+k-1$
&$L+2K_P+k$
 \\
\hline
\hline
${\rm dTV}$
&$\beta_{10i}^6 \cdot \alpha s_{ki}$ 
&$\beta_{10i}^{\ell} \cdot \alpha s_{ki}$ $(\ell=7,8,9)$
&$\beta_{8i}^{\ell} \cdot \alpha s_{ki}$ $(\ell=1,2)$
\\
\hline
${\rm Ind}$
&$L+2K_P+ (k-1) \delta_P^*+k$
&$L+2K_P+(k-1) \delta_P^*+k+1$
&$L+2K_P+k-1$
\\
\hline
\hline
${\rm dTV}$
&$\beta_{8i}^{\ell} \cdot \alpha s_{ki}$ $(\ell=3,4)$
&$\beta_{8i}^{5} \cdot \alpha s_{ki}$ 
&$\beta_{8i}^{\ell} \cdot \alpha s_{ki}$ $(\ell=6,7)$
\\
\hline
${\rm Ind}$
&$L+2K_P+k$
&$L+2K_P+(k-1) \delta_P^*+k$
&$L+2K_P+(k-1) \delta_P^*+k+1$
\\
\hline
\end{tabular}

\begin{tabular}{|c||c|c|c|c|} 
\hline
${\rm dTV}$
&$\beta_{6ai} \cdot \alpha s_{ki}$
&$\beta_{6ai}^2 \cdot \alpha s_{ki}$
&$\beta_{6ai}^3 \cdot \alpha s_{ki}$  
&$\beta_{6ai}^{\ell} \cdot \alpha s_{ki}$ $(\ell=4,5)$
\\
\hline
${\rm Ind}$
&$2K_P+k-1$
&$2K_P+k-1$
&$2K_P+k+1$
&$2K_P+ (k-1)\delta_P^*+k$ 
\\
\hline
\hline
${\rm dTV}$
&$\beta_{5ai} \cdot \alpha s_{ki}$
&$\beta_{5ai}^2 \cdot \alpha s_{ki}$
&$\beta_{5ai}^3 \cdot \alpha s_{ki}$
&$\beta_{5ai}^4 \cdot \alpha s_{ki}$
\\
\hline
${\rm Ind}$
&$2K_P+3(k-1)\delta_P^*$
&$2K_P+2(k-1)\delta_P^*$
&$2K_P+2(k-1)\delta_P^*+2$
&$2K_P+(k-1)\delta_P^*+1$
\\
\hline
\end{tabular}
\end{small}
\end{flushleft}

\noindent {\rm (3)} If $(f,F)$ is of type $B_{1,j}$ $(j=1,0)$, then we have 
the following table where $Q_1$ is a non-separated node on $\wF^{(1)}$ and 
${\rm dTV}|_{\wF^{(1)}}=*^{{\rm gen}}$ means  any member   
in $[\alpha_i]$ and $[\alpha s_i]$ except for $\alpha s_{2i}$.

\begin{flushleft}
\begin{small}
\begin{tabular}{|c||c|c|c|c|} \hline
${\rm dTV}$ 
&$\beta \alpha_{1i} \cdot *^{{\rm gen}}$
&$\beta \alpha_{6i} \cdot *^{{\rm gen}}$ 
&$\beta \alpha_{6i}^{\ell} \cdot *^{{\rm gen}}$ $(\ell=2,3)$
&$\beta \alpha_{6i}^4 \cdot *^{{\rm gen}}$ 
\\
\hline
${\rm Ind}$
&$L+2K_P+1$
&$L+2K_P$
&$L+2K_P+ \delta_P^*+\ell-1$
&$L+2K_P+\delta_P^*+\delta_{Q_1}^*+2$ 
\\
\hline
\hline
${\rm dTV}$
&$\beta \alpha_{1i} \cdot \alpha s_{2i}$
&$\beta \alpha_{6i} \cdot \alpha s_{2i}$ 
&$\beta \alpha_{6i}^{\ell} \cdot \alpha s_{2i}$ $(\ell=2,3)$
&$\beta \alpha_{6i}^4 \cdot \alpha s_{2i}$ 
\\
\hline
${\rm Ind}$
&$L+2K_P+1$
&$L+2K_P+1$
&$L+2K_P+\ell$
&$L+2K_P+\delta_P^*+\delta_{Q_1}^*+3$ 
\\
\hline
\end{tabular}

\begin{tabular}{|c||c|c|c|c|} 
\hline
${\rm dTV}$ 
&$\beta \alpha_{6i}^5 \cdot *^{{\rm gen}}$ 
&$\beta \alpha_{4i} \cdot *^{{\rm gen}}$ 
&$\beta \alpha_{4i}^2 \cdot *^{{\rm gen}}$
&$\beta \alpha_{4i}^3 \cdot *^{{\rm gen}}$
\\
\hline
${\rm Ind}$
&$L+2K_P+\delta_P^*+2$
&$2K_P+ \delta_P^*+1$
&$2K_P+\delta_P^*+1$
&$2K_P+\delta_P^*+1$ \\
\hline
\hline
${\rm dTV}$ 
&$\beta \alpha_{6i}^5 \cdot \alpha s_{2i}$ 
&$\beta \alpha_{4i} \cdot \alpha s_{2i}$
&$\beta \alpha_{4i}^2 \cdot \alpha s_{2i}$
&$\beta \alpha_{4i}^3 \cdot \alpha s_{2i}$
\\
\hline
${\rm Ind}$
&$L+2K_P+\delta_P^*+3$
&$2K_P+1$
&$2K_P+2$
&$2K_P+\delta_P^*+2$
\\
\hline
\end{tabular}

\end{small}
\end{flushleft}


\noindent {\rm (4)} Assume $(f,F)$ is of type $B_{0,j}$ $(j=1,0)$.
By the similar notations as in {\rm (3)}, we have

\begin{flushleft}
\begin{small}
\begin{tabular}{|c||c|c|c|c|} \hline
${\rm dTV}$ 
&$\beta s_{1i} \cdot *^{{\rm gen}}$ 
&$\beta s_{4i} \cdot *^{{\rm gen}}$ 
&$\beta s_{4i}^{\ell} \cdot *^{{\rm gen}}\:(\ell=2,3)$ 
&$\beta s_{2ai} \cdot *^{{\rm gen}}$ 
\\
\hline
${\rm Ind}$
&$L+2K_P+1$
&$L+2K_P+ \delta_P^*+1$
&$L+2K_P +\delta_P^*+3$
&$2K_P+ \delta_P^*+2$ \\
\hline
\hline
${\rm dTV}$ 
&$\beta s_{1i} \cdot \alpha s_{2i}$ 
&$\beta s_{4i} \cdot \alpha s_{2i}$ 
&$\beta s_{4i}^{\ell} \cdot \alpha s_{2i} \:(\ell=2,3)$ 
&$\beta s_{2ai} \cdot \alpha s_{2i}$ 
\\
\hline
${\rm Ind}$
&$L+2K_P+2$
&$L+2K_P+2$
&$L+2K_P+ (\ell-2) \delta_P^*+4$
&$2K_P+3$ \\
\hline
\end{tabular}
\end{small}
\end{flushleft}

\end{prop}

\medskip

{\it Proof} \quad We use simplified notations as in the proof of Proposition \ref{typeAthm}.

(1) \ Assume $f$ is of type $B_{2,1}$. 
First, since  $\sharp{\rm dcon}(f)$ is 
determined by the co-valencies $\delta^{1)}/\lambda^{(1)}, \delta^{2)}/\lambda^{(2)}$
of banks of $P$ in this case given by Table V in \S14.1, we modify (\ref{Eqepsilonbydelta}) as 
\begin{equation}
\label{EqmodTakamuraaux}
\ocE\left( \frac{\delta^{(1)}}{\lambda^{(1)}}, \frac{\delta^{2)}}{\lambda^{(2)}} \right) 
:=\epsilon_t \left( \frac{\delta^{(1)}}{\lambda^{(1)}}, \frac{\delta^{2)}}{\lambda^{(2)}} \right) 
-\sharp{\rm dcon}(f). 
\end{equation}
If the basket on $\wF^{(2)}$ is generated by $\beta_{10i}$ or $\beta_{8i}$, 
it follows from (\ref{Eqcontri}), Proposition 5.1, (\ref{csna}), 
(\ref{EqmodTakamuraaux}) and Lemma \ref{Lemsubgenusone} that 
\begin{equation}
\label{B21Ind}
{\rm Ind}=L+2K_P+ \frac{4 \delta^{(2)}}{\lambda^{(2)}}+{\rm sub}(\of_2)
+\ocE\left( \frac{\delta^{(1)}}{\lambda^{(1)}}, \frac{\delta^{(2)}}{\lambda^{(2)}}
\right) \delta_P^* +\frac{5}{2}, 
\end{equation}
where $\of_2$ is the sub-degeneration which corresponds to $\wF_2$.
For each data of ${\rm dTV}$, by substituting  the value of ``sub" 
in Table III in \S13 and 
the value of ``$\ocE$" in Table V to the corresponding terms of (\ref{B21Ind}), 
we obtain the desired results.
Note that, since $\ocE(1/6, 9/10)=\ocE(1/6, 7/8)=2$ and 
$\ocE(\delta/\lambda, 9/10)=\ocE(\delta/\lambda, 7/8)=1$ for $\delta/\lambda \not=1/6$, 
we have expressed the ${\rm Indices}$ of 
$\beta_{10i}^9 \cdot *$, $\beta_{10i}^9 \cdot \alpha_{6i}$, 
$\beta_{8i}^7 \cdot *$ and $\beta_{8i}^7 \cdot \alpha_{6i}$ as 
in the table.

If the basket on $\wF^{(2)}$ is generated by
$\beta_{6ai}$, from  $d_{H}=0$, 
we have 
\begin{equation}
\label{B21Ind2}
{\rm Ind}=2K_P+\frac{3 \delta^{(2)}}{\lambda^{(2)}}+{\rm sub}(\of_2)
+\ocE\left( \frac{\delta^{(1)}}{\lambda^{(1)}}, \frac{\delta^{(2)}}{\lambda^{(2)}} \right) 
\delta_P^*+\frac{5}{2}. 
\end{equation}
Then by using the Tables III and V, we similarly have the assertion.
In the case where this generator is $\beta_{5ai}$, the discussion is similar.

(2) \ Assume $f$ is of type $B_{2,0}$. 
Suppose that dTV on $\wF^{(1)}$ is 
$\alpha s_{2i}={\bf 1/2}+1/2+((1))$.
Since the unique non-separated node is amphidrome with trivial co-valency, 
we have $c_{NS}^A=-2$.
We also have ${\rm sub}(\of_1)=5/2$ and $\sharp{\rm dcon}(f)=2$ 
by Remark \ref{remsubgenuszero}.
Therefore as in the case of type $B_{2,1}$, 
we similarly obtain the same formulas as (\ref{B21Ind})  and (\ref{B21Ind2}) 
depending on dTV of $\wF^{(2)}$.
The case ${\rm dTV}|_{\wF^{(1)}}=\alpha s_{1i}$ is similar.
Hence we obtain the assertion.

(3) \ Assume $f$ is of type $B_{1,1}$. 
Since ${\rm sub}(\of_i)=-3\delta^{(i)}/\lambda^{(i)}$ ($i=1,2$) by 
Lemma \ref{Lemsubgenusone},  it follows from 
(\ref{Eqcontri}),  (\ref{Eqepsilonbydelta}), (\ref{csna}),  (\ref{cnsna}), (\ref{cnsa}) that 
\begin{align}
{\rm Ind}&=d_H+2K_P+
\epsilon (P) 
+\frac{\delta_{Q_1}^{(1)}}{\lambda_{Q_1}^{(1)}}
+\frac{\delta_{Q_1}^{(2)}}{\lambda_{Q_1}^{(2)}}
+\epsilon (Q_1) 
-\sharp{\rm dcon}(f),\label{nonamQ1}
\\
{\rm Ind}&=
d_H+2K_P+\epsilon (P) 
+\frac{\delta_{Q_1}}{\lambda_{Q_1}}+\frac{1}{2}
-\sharp{\rm dcon}(f),\label{amQ1}
\end{align}
where  (\ref{nonamQ1}) (resp.~(\ref{amQ1})) 
is the formula when the non-separated node $Q_1$ on $\wF^{(2)}$ 
is non-amphidrome (resp. amphidrome).
We apply (\ref{nonamQ1}) to the cases $\beta \alpha_{1i}$, 
$\beta \alpha_{6i}^{\ell}$ ($\ell=2,4$) and 
$\beta \alpha_{4i}^2$, and apply (\ref{amQ1}) to the cases 
$\beta \alpha_{6i}^{\ell}$ ($\ell=1,3,5$) and 
$\beta \alpha_{4i}^{\ell}$ ($\ell=1,3$) by using Proposition 5.11 
and Table V, we easily obtain the desired results.

In the case where $f$ is of type $B_{1.0}$, since the discussions are similar to 
those for type $B_{1.1}$, we omit them except for the following delicate example.

We consider the case ${\rm dTV}=\beta \alpha_{4i} \cdot \alpha s_{2i}$,  
i.e. the unique non-separated node 
on $\wF^{(2)}$ (resp.~$\wF^{(1)}$) is amphidrome with co-valency $1/2$ (resp.~$1$).
Since $d_H=0$, ${\rm sub}'(\of_1)=1/2$ by (\ref{Eqsubdash}), we easily have 
${\rm Ind}=2K_P+2-\sharp{\rm dcon}|_{\wF^{(2)}}$.
Now, even if $K_P \geq 0$, we have $\sharp{\rm dcon}|_{\wF^{(2)}}=1$.
In fact, the sub-degeneration of genus $1$ with the total valency $1/4+1/4+1/2$ has 
contraction number $2$, while the embedded sub-divisor of it in the normally minimal 
fiber of $f$ has contraction number $1$ similarly as in Figure XI.
Thus we have ${\rm Ind}=2K_P+1$ in this case.

(4) \ Assume $(f,F)$ is type $B_{0,j}$. 
If ${\rm dTV}|_{\wF^{(2)}}={\rm Id}_{\wF^{(2)}}$, then we easily 
obtain the desired result.
Suppose ${\rm dTV}|_{\wF^{(2)}} \not= {\rm Id}_{\wF^{(2)}}$.
Then two non-separated  nodes on $\wF^{(2)}$ are on the same orbit for the action $\mu_{f}$, 
and we denote one of them by $Q_1$.
Furthermore, we assume that ${\rm dTV}|_{\wF^{(1)}}$ is generic, 
i.e.~one of  the member of $[\alpha_i]$ or $\alpha s_{1i}$.
Since $Q_1$ is amphidrome, it follows from 
(\ref{Eqcontri}), (\ref{Eqepsilonbydelta}), (\ref{csna}), (\ref{cnsa}),
Lemma \ref{Lemsubgenusone} and Remark \ref{remsubgenuszero} that 
\begin{equation}
\label{B0iIndgeneric}
{\rm Ind}=d_H+2K_P
+\epsilon (P) 
+\frac{3\delta^{(2)}}{\lambda^{(2)}}
+{\rm sub}(\of_2)
+\frac{\delta_{Q_1}}{\lambda_{Q_{1}}}
+\frac{1}{2}
-\sharp{\rm dcon}|_{\wF{(2)}}.
\end{equation}
For each ${\rm dTV}|_{\wF^{(2)}}$, i.e. one of $\beta s_{4i}^{\ell}$ ($1 \leq \ell \leq 3$) 
or $\beta s_{2ai}$, we substitute the values obtained by 
Lemma \ref{Lemsubgenusone}, Remark \ref{remsubgenuszero} and Table V 
for the corresponding terms in (\ref{B0iIndgeneric}), we obtain the desired results.

If ${\rm dTV}|_{\wF^{(1)}}=\alpha s_{2i}$,
then we similarly have 
\begin{equation}
\label{B0iIndspecial}
{\rm Ind}=d_H+2K_P
+\epsilon (P) 
+\frac{3\delta^{(2)}}{\lambda^{(2)}}
+{\rm sub}(\of_2)
+\frac{\delta_{Q_1}}{\lambda_{Q_{1}}}
+\frac{3}{2}
-\sharp{\rm dcon}|_{\wF{(2)}}.
\end{equation}
By similar calculations using (\ref{B0iIndspecial}), we also obtain the desired results.
\qed


\subsection{Germs of type C}
\label{subsec4C}

In this subsection, we determine ${\rm Ind}(f,F)$ for a germ $(f,F)$ of 
type $C_{i,j,k}$ ($0 \leq i, j, k \leq 1$), 
i.e.~$\wF$ 
has  the irreducible decomposition $\wF=\sum_{i=1}^3 \wF^{(i)}$ such that 
each $\wF^{(i)}$ has arithmetic genus $1$ and 
$P_1=\wF^{(1)} \cap \wF^{(3)}$ and 
$P_2=\wF^{(2)} \cap \wF^{(3)}$ are two separated nodes on $\wF$ 
and the genus of the normalization of $\wF^{(1)}$, $\wF^{(2)}$, $\wF^{(3)}$ 
are $i$, $j$, $k$ respectively.

We follow \S5.5 for mixed germs, 
and also \cite[Th.1.8]{I2004} for non-mixed  germs 
whose classification are as follows by the notations in \S \ref{subsecC}.

[$C_{111}$, $C_{101}$, $C_{001}$] \ ${\rm Id}$,  
${\rm dTV}|_{\wF^{(3)}}=\alpha_{3aii}, \:\alpha_{3aii}^2$, 

[$C_{111}$, $C_{001}$] \ ${\rm II(1,1)}$,  
${\rm dTV}|_{\wF^{(3)}}=\alpha_{6bii}, \:\alpha_{6bii}^5$, 

\noindent where the action of $\mu_f$ to the dual graph of $\wF$ is trivial in the former case, 
and interchages $F^{(1)}$ and $F^{(2)}$ in the latte case 
(${\rm II(1,1)}$ is the symbol in \cite[p.218]{AI}).

Two nodes $P_1$ and $P_2$ on $\wF$ are automatically non-amphidrome. 
As an extenison of (\ref{deltaatP}), we define the {\it first and second 
Kronecker's delta for the pair} $\bP=(P_1, P_2)$ by 
\begin{equation*}
\label{deltaforpair}
\delta_{\bP}^I={\rm max}(0, |-K_{P_1}|, |-K_{P_2}|), \:\:\:
\delta_{\bP}^{II}={\rm max} 
\left( 0, \lfloor \frac{-K_{P_1}-K_{P_2}}{2} \rfloor, \frac{-K_{P_1}-K_{P_2}}{2}
\right),
\end{equation*}
where $\lfloor x \rfloor$ is the round down of $x$. For instance, we have 
\begin{equation}
\label{ExdoubleK}
\delta_{\bP}^I+3\delta_{\bP}^{II}=
\left\{ 
\begin{array}{ll}
   4,&
           \:\:{\rm if} \:  K_{P_1}=K_{P_2}=-1,\\
   1,& 
           \:\:{\rm if} \: '' K_{P_1} = -1,  K_{P_2} \geq 0" \:{\rm or} \: 
                           '' K_{P_2} = -1,  K_{P_1} \geq 0",\\
   0, &     \:\:{\rm if} \:  K_{P_1} \geq 0, \: K_{P_2} \geq 0.
\end{array}
\right.
\end{equation}
Then we have the following classification of the Castelnuovo-Horikawa indices for type C.

\begin{prop}
\label{typeCthm}
Let $(f,F)$ be a fiber germ of type C as above.

\noindent {\rm (1)}  Suppose that the action to the dual grapf of $\wF$ is trivial.
 We set $K_{\bP}=K_{P_1}+K_{P_2}$.
 
If $(f,F)$ is of type $C_{111}$, then we have the following table, 
where $\alpha_{4aii} \cdot *$ means that 
${\rm dTV}|_{\wF^{(3)}}=\alpha_{4aii}$, 
${\rm dTV}|_{\wF^{(j)}}$ ($j=1,2$) is 
arbitrary member of $[ \alpha_i ]$ in \S \ref{subsecC}, and so on.

\vspace{-0.2cm}
\begin{small}
\begin{flushleft}
\begin{tabular}{|c||c|c|c|} 
\hline
${\rm dTV}$ 
&$\alpha_{1aii} \cdot *$ 
&$\alpha_{4aii} \cdot *$
&$\alpha_{2aii} \cdot *$ 
\\
\hline
${\rm Ind}$
&$L+2K_{\bP}+1$
&$L+2K_{\bP}+\delta_{\bP}^I+3\delta_{\bP}^{II}+1$
&$L+2K_{\bP}+\sum_{i=1}^2 \delta_{P_i}^*+2$
\\
\hline
\hline
${\rm dTV}$ 
&$\alpha_{4aii}^3 \cdot *$ 
&$\alpha_{3aii}^2 \cdot *$
&$\alpha_{3aii} \cdot *$
\\
\hline
${\rm Ind}$
&$L+2K_{\bP}+\sum_{i=1}^2 \delta_{P_i}^*+3$
&$2K_{\bP}+\sum_{i=1}^2 \delta_{P_i}^*+2$
&$2K_{\bP}+\delta_{\bP}^I+2\delta_{\bP}^{II}+1$
\\
\hline
\end{tabular}
\end{flushleft}
\end{small}

If $(f,F)$ is of type $C_{101}$, we have the following where 
$1 \leq k \leq 3$, $1 \leq \ell \leq 2$ and   
$\alpha_{4aii}^k \cdot \alpha s_{1i}$ means 
${\rm dTV}|_{\wF^{(3)}}=\alpha_{4aii}^k $, 
${\rm dTV}|_{\wF^{(2)}}=\alpha s_{1i}$ and 
${\rm dTV}|_{\wF^{(1)}}$ is arbitrary in $[ \alpha_i ]$, etc.
\begin{small} 
\begin{flushleft}
\begin{tabular}{|c||c|c|c|} 
\hline
${\rm dTV}$ 
&$\alpha_{1aii} \cdot \alpha s_{\ell i}$  
&$\alpha_{4aii}^k \cdot \alpha s_{1i}$  
&$\alpha_{4aii}^{\ell} \cdot \alpha s_{2i}$  
\\
\hline
${\rm Ind}$
&$L+2K_{\bP}+\ell$
&$L+2K_{\bP}+\delta_{P_1}^*+k$
&$L+2K_{\bP}+\delta_{P_1}^*+\ell+1$ \\
\hline
\end{tabular}

\begin{tabular}{|c||c|c|c|c|} 
\hline
${\rm dTV}$ 
&$\alpha_{4aii}^3 \cdot \alpha s_{2i}$ 
&$\alpha_{3aii}^2 \cdot \alpha s_{1i}$  
&$\alpha_{3aii}^2 \cdot \alpha s_{2i}$ 
&$\alpha_{3aii} \cdot \alpha s_{\ell i}$ 
\\
\hline
${\rm Ind}$
&$L+2K_{\bP}+\sum_{i=1}^2 \delta_{P_i}^*+4$
&$2K_{\bP}+\delta_{P_1}^*+2$
&$2K_{\bP}+\sum_{i=1}^2 \delta_{P_i}^*+3$ 
& $2K_{\bP}+\delta_{P_1}^*+\ell$
\\
\hline
\end{tabular}
\end{flushleft}
\end{small}

If $(f,F)$ is of type $C_{001}$, then we have the following,  where 
$1 \leq k \leq 3$, $1 \leq \ell \leq 2$ and 
$\alpha_{4aii}^k \cdot \alpha s_{1i} \cdot \alpha s_{2i} $ means that 
${\rm dTV}|_{\wF^{(3)}}=\alpha_{4aii}^k$, 
${\rm dTV}|_{\wF^{(2)}}= \alpha s_{1i}$, 
${\rm dTV}|_{\wF^{(1)}} =\alpha s_{2i}$,  etc.
\begin{small}
\begin{flushleft}
\begin{tabular}{|c||c|c|c|} 
\hline
${\rm dTV}$ 
&$\alpha_{1aii} \cdot \alpha s_{1i} \cdot \alpha s_{1i}$ \: 
&$\alpha_{1aii} \cdot \alpha s_{1i} \cdot \alpha s_{2i}$ \: 
&$\alpha_{1aii} \cdot \alpha s_{2i} \cdot \alpha s_{2i}$ \: 
\\
\hline
${\rm Ind}$
&$L+2K_{\bP}+1$
&$L+2K_{\bP}+\delta_{P_1}^*+2$
&$L+2K_{\bP}+\delta_{P_1}^*+\delta_{P_2}^*+3$ \\
\hline
\hline
${\rm dTV}$ 
&$\alpha_{4aii}^k \cdot \alpha s_{1i} \cdot \alpha s_{1i}$
&$\alpha_{4aii}^k \cdot \alpha s_{1i} \cdot \alpha s_{2i}$
&$\alpha_{4aii}^k \cdot \alpha s_{2i} \cdot \alpha s_{2i}$
\\
\hline
${\rm Ind}$
&$L+2K_{\bP}+k$
&$L+2K_{\bP}+\delta_{P_1}^*+k+1$
&$L+2K_{\bP}+\delta_{P_1}^*+\delta_{P_2}^*+k+2$ \\
\hline
\hline
${\rm dTV}$ 
&$\alpha_{3aii}^{\ell} \cdot \alpha s_{1i} \cdot \alpha s_{1i}$
&$\alpha_{3aii}^{\ell} \cdot \alpha s_{1i} \cdot \alpha s_{2i}$
&$\alpha_{3aii}^{\ell} \cdot \alpha s_{2i} \cdot \alpha s_{2i}$
\\
\hline
${\rm Ind}$
&$2K_{\bP}+\ell$
&$2K_{\bP}+\delta_{P_1}^*+\ell+1$
&$2K_{\bP}+\delta_{P_1}^*+\delta_{P_2}^*+\ell+2$ \\
\hline
\end{tabular}
\end{flushleft}
\end{small}

If $(f,F)$ is one of types $C_{110}, C_{100}, C_{000}$,  
then 
we have the following table where 
$k=1,2$ and $k_1, k_2 \in \{ 1,2 \}$.
For type $C_{110}$, the symbol $\alpha s_{\ell aii} \cdot *$ $(\ell=1,2)$ 
means that ${\rm dTV}|_{\wF^{(3)}}=\alpha s_{\ell aii}$ and ${\rm dTV}|_{\wF^{(j)}}$ 
$(j=1,2)$ is arbitrary member in $[\alpha_i]$.
For type $C_{100}$, the symbol $\alpha s_{\ell aii} \cdot \alpha s_{ki}$ 
means that ${\rm dTV}|_{\wF^{(3)}}=\alpha s_{\ell aii}$, ${\rm dTV}|_{\wF^{(2)}}=\alpha s_{ki}$ 
and ${\rm dTV}|_{\wF^{(1)}}$ 
$(j=1,2)$ is arbitrary in $[\alpha_i]$.
For type $C_{000}$, the symbol $\alpha s_{\ell aii} \cdot \alpha s_{k_1i} \cdot \alpha s_{k_2i}$ 
means that ${\rm dTV}|_{\wF^{(3)}}=\alpha s_{\ell aii}$, ${\rm dTV}|_{\wF^{(2)}}=\alpha s_{k_1i}$ 
and ${\rm dTV}|_{\wF^{(1)}}=\alpha s_{k_2i}$. 
\begin{flushleft}
\begin{tabular}{|c||c|c|c|} 
\hline
${\rm dTV}$ 
&$\alpha s_{1aii} \cdot *$ 
&$\alpha s_{1aii} \cdot \alpha s_{ki}$ 
&$\alpha s_{1aii} \cdot \alpha s_{k_1i} \cdot \alpha s_{k_2i}$ 
\\
\hline
${\rm Ind}$
&$L+2K_{\bP}+1$
&$L+2K_{\bP}+k$
&$L+2K_{\bP}+k_1+k_2-1$ \\
\hline
\hline
${\rm dTV}$ 
&$\alpha s_{2aii} \cdot *$ 
&$\alpha s_{2aii} \cdot \alpha s_{ki}$ 
&$\alpha s_{2aii} \cdot \alpha s_{k_1i} \cdot \alpha s_{k_2i}$
\\
\hline
${\rm Ind}$
&$L+2K_{\bP}+\delta_{P_1}^*+\delta_{P_2}^*+3$
&$L+2K_{\bP}+\delta_{P_1}^*+k+2$
&$L+2K_{\bP}+k_1+k_2+1$
\\
\hline
\end{tabular}
\end{flushleft}

\noindent {\rm (2)} Suppose that the action to the dual grapf is $\bZ/2\bZ$, say 
${\rm Aut(graph\: \wF)=II(1,1)}$.
Then $P_1$ and $P_2$ are on the same orbit, which we denote by $P$.


If $(f,F)$ is of type $C_{111}$,  then we have the following table.
Here the symbol $\alpha_{4bii}^k \cdot *$ means that 
${\rm dTV}|_{\wF^{(3)}}=\alpha_{4bii}^k$ and 
${\rm dTV}|_{\wF^{(1)}}={\rm dTV}|_{\wF^{(2)}}$ is arbitrary member in $[\alpha_i]$, etc.
\begin{flushleft}
\begin{tabular}{|c||c|c|c|} 
\hline
${\rm dTV}$ 
&$\alpha_{4bii}^k \cdot *$ \: $(k=1,3)$
&$\alpha_{2bii} \cdot *$
&$\alpha_{2uii} \cdot *$
\\
\hline
${\rm Ind}$
&$L+2K_{P}+\delta_{P}^*+5-k$
&$L+2K_{P}+2$
&$L+2K_{P}+3$
\\
\hline
\hline
${\rm dTV}$ 
&$\alpha_{6bii} \cdot *$
&$\alpha_{6bii}^5 \cdot *$
& 
\\
\hline
${\rm Ind}$
&$2K_{P}+\delta_{P}^*+3$ 
&$2K_{P}+\delta_{P}^*+2$ 
& 
\\
\hline
\end{tabular}
\end{flushleft}

If $(f,F)$ is of type $C_{001}$,  
then we have the following table, where $k=1,2$ and the symbol 
$\alpha_{4bii} \cdot \alpha s_{ki}$ means that 
${\rm dTV}|_{\wF^{(3)}}=\alpha_{4bii}$ and 
${\rm dTV}|_{\wF^{(1)}}={\rm dTV}|_{\wF^{(2)}}=\alpha s_{ki}$, etc.
\begin{flushleft}
\begin{tabular}{|c||c|c|c|c|} 
\hline
${\rm dTV}$ 
&$\alpha_{4bii} \cdot \alpha s_{ki}$
&$\alpha_{4bii}^3 \cdot \alpha s_{ki}$ 
&$\alpha_{2bii} \cdot \alpha s_{ki}$
&$\alpha_{2uii} \cdot \alpha s_{ki}$
\\
\hline
${\rm Ind}$
&$L+2K_{P}+3+k$
&$L+2K_{P}+1+k$
&$L+2K_{P}+1+k$
&$L+2K_{P}+2+k$
\\
\hline
\hline
${\rm dTV}$ 
&$\alpha_{6bii} \cdot \alpha s_{ki}$
&$\alpha_{6bii}^5 \cdot \alpha s_{1i}$ 
&$\alpha_{6bii}^5 \cdot \alpha s_{2i}$
& 
\\
\hline
${\rm Ind}$
&$L+2K_{P}+2+k$
&$2K_{P}+2$
&$2K_{P}+\delta_P^*+3$
& 
\\
\hline
\end{tabular}
\end{flushleft}

If $(f,F)$ is one of types $C_{110}$ and $C_{000}$,  
we have the following, where $k=1,2$ and 
the symbol $\alpha s_{2bii} \cdot *$ means 
${\rm dTV}|_{\wF^{(3)}}=\alpha s_{2bii}$ and 
${\rm dTV}|_{\wF^{(1)}}={\rm dTV}|_{\wF^{(2)}}$ is arbitrary in $[\alpha_i]$, etc.
\begin{flushleft}
\begin{tabular}{|c||c|c|c|c|} 
\hline
${\rm dTV}$ 
&$\alpha s_{2bii} \cdot *$ 
&$\alpha s_{2b'ii} \cdot *$
&$\alpha s_{2bii} \cdot \alpha s_{ki}$
&$\alpha s_{2b'ii} \cdot \alpha s_{ki}$
\\
\hline
${\rm Ind}$
&$L+2K_{P}+3$
&$L+2K_{P}+2$
&$L+2K_{P}+k+1$
&$L+2K_{P}+5-k$
\\
\hline
\end{tabular}
\end{flushleft}

\end{prop}

{\it Proof} \quad We consider the case (1).
From (\ref{Eqcontri}) and (\ref{csna}), we have 
\begin{equation}
\label{Cno1}
{\rm Ind}=d_{H}+2K_{\bP}+\sum_{i=1}^{3} {\rm sub}(\of_i) +
\sum_{i=1}^2
\left( \frac{3\delta^{(1)}_{P_i}}{\lambda^{(1)}_{P_i}}
+\frac{3\delta^{(2)}_{P_i}}{\lambda^{(2)}_{P_i}} +\epsilon(P_i) \right)
+c_{NA}^{NS}+c_{A}^{NS}-\sharp{\rm dcon}.
\end{equation}
We assume that $f$ is of type $C_{111}$.
By the classification of ${\rm dTV}|_{\wF^{(3)}}$, 
the co-valencies at $P_1$ and $P_2$ of $\wF^{(3)}$-side  coincide with 
each other, 
i.e. $\delta^{(2)}_{P_1}/\lambda^{(2)}_{P_1}=\delta^{(1)}_{P_2}/\lambda^{(1)}_{P_2}$.
Therefore it follows from (\ref{Cno1}) and Lemma \ref{Lemsubgenusone} that 
\begin{equation}
\label{Cno2}
{\rm Ind}=d_{H}+2K_{\bP}+
\frac{3\delta^{(2)}_{P_1}}{\lambda^{(2)}_{P_1}}+\sum_{i=1}^2 \epsilon(P_i) 
-\sharp{\rm dcon}.
\end{equation}
By substituting the values in Proposition 5.11 and Table V in \S14.
to the terms in (\ref{Cno2}) for each possible ${\rm dTV}$, we obtain the 
desired table for $C_{111}$.

In fact, for instance, we consider the case $\alpha_{4aii} \cdot *$, i.e. 
${\rm dTV}|_{\wF^{(3)}}={\bf 1/4}+{\bf 1/4}+1/2$. 
We have $d_{H}=L+1/4$ by Proposition 5.11.
We discuss for the following three cases:

\noindent {\rm (i)} 
Suppose  $\delta^{(1)}_{P_1}/\lambda^{(1)}_{P_1} \not= 5/6$ and 
$\delta^{(2)}_{P_2}/\lambda^{(2)}_{P_2} \not= 5/6$,  i.e. $K_{P_1} \geq 0$ 
and  $K_{P_2} \geq 0$. 
Then we have 
${\rm Ind}=d_{H}+2K_{\bP}+1$ by (\ref{Cno2}).

\noindent {\rm (ii)} 
Suppose  $\delta^{(1)}_{P_1}/\lambda^{(1)}_{P_1}= 5/6$ and 
$\delta^{(2)}_{P_2}/\lambda^{(2)}_{P_2} \not= 5/6$.  
From Table V, we have $\epsilon(P_1)=\cE(1/4,5/6)\delta_{P_1}^*=3\delta_{P_1}^*$ 
and $\sharp{\rm dcon}=\sharp {\rm dcon}|_{\wF^{(3)}}=2$.
Hence ${\rm Ind}=(L+1/4)+2(-1)+2K_{P_2}+3/4+(3-2)\delta_{P_1}^*
=L+2K_{P_2}$ by (\ref{Cno2}).

\noindent {\rm (iii)} 
Suppose  $\delta^{(1)}_{P_1}/\lambda^{(1)}_{P_1}
=\delta^{(2)}_{P_2}/\lambda^{(2)}_{P_2}=5/6$.  
We have $\epsilon(P_i)=3\delta_{P_i}^*$ ($i=1,2$) by Table V.
We claim that $\sharp{\rm dcon}=\sharp {\rm dcon}|_{\wF^{(3)}}=2$.
In fact, we describe the singular fiber $F$ in the case where $\bK(P_1)=\bK(P_2)=-1$ 
in Figure XII.
$f$ has three sub-degenerations whose singular fibers are $\oF_j$ ($1 \leq j \leq 3$) 
such that $\oF_3$ has two (including infinitely near) $(-1)$ components 
(see also Figure XI in \S \ref{subsec4A}). 
Since the corresponding components in $F$ are not $(-1)$ curves, we have 
$\sharp{\rm dcon}=\sharp {\rm dcon}|_{\wF^{(3)}}=2$.
Hence ${\rm Ind}=(L+1/4)+2(-1)+2(-1)+3/4+3\delta_{P_1}^*+
3\delta_{P_2}^*-2
=L+1$. 

\begin{figure}[h]

\setlength{\unitlength}{0.50mm}
\begin{picture}(265,60)(-15,0)

\begingroup
\linethickness{1.1pt}
\put(6,28){\circle{12}}
\put(5, 26.5){\makebox(3,3){${\bf 6}$}}
\endgroup
\put(6,39){\circle{10}}
\put(5, 37.5){\makebox(3,3){$4$}}
\put(6,49){\circle{10}}
\put(5, 47.5){\makebox(3,3){$2$}}
\put(6,17){\circle{10}}
\put(5, 15.5){\makebox(3,3){$3$}}
\put(17,28){\circle{10}}
\put(16, 26.5){\makebox(3,3){$5$}}
\put(27,28){\circle{10}}
\put(26, 26.5){\makebox(3,3){$4$}}
\put(37,28){\circle{10}}
\put(36, 26.5){\makebox(3,3){$3$}}
\put(47,28){\circle{10}}
\put(46, 26.5){\makebox(3,3){$2$}}
\put(57,28){\circle{10}}
\put(56, 26.5){\makebox(3,3){$1$}}

\put(67, 26.5){\makebox(3,3){$+$}}

\put(79,28){\circle{10}}
\put(78, 26.5){\makebox(3,3){$1$}}
\begingroup
\linethickness{1.1pt}
\put(90,28){\circle{12}}
\put(89, 26.5){\makebox(3,3){${\bf 4}$}}
\endgroup
\put(101,28){\circle{10}}
\put(100, 26.5){\makebox(3,3){$1$}}
\put(90,39){\circle{10}}
\put(89, 37.5){\makebox(3,3){$2$}}

\put(111, 26.5){\makebox(3,3){$+$}}

\begingroup
\linethickness{1.1pt}
\put(124,28){\circle{12}}
\put(123, 26.5){\makebox(3,3){${\bf 6}$}}
\endgroup
\put(135,28){\circle{10}}
\put(134, 26.5){\makebox(3,3){$5$}}
\put(145,28){\circle{10}}
\put(144, 26.5){\makebox(3,3){$4$}}
\put(155,28){\circle{10}}
\put(154, 26.5){\makebox(3,3){$3$}}
\put(165,28){\circle{10}}
\put(164, 26.5){\makebox(3,3){$2$}}
\put(175,28){\circle{10}}
\put(174, 26.5){\makebox(3,3){$1$}}
\put(124,39){\circle{10}}
\put(123, 37.5){\makebox(3,3){$4$}}
\put(124,49){\circle{10}}
\put(123, 47.5){\makebox(3,3){$2$}}
\put(124,17){\circle{10}}
\put(123, 15.5){\makebox(3,3){$3$}}

\put(191, 25){\makebox(3,5){$\Longrightarrow$}}

\begingroup
\linethickness{1.1pt}
\put(209,28){\circle{12}}
\put(208, 26.5){\makebox(3,3){${\bf 6}$}}
\endgroup
\put(220,28){\circle{10}}
\put(219, 26.5){\makebox(3,3){$5$}}
\begingroup
\linethickness{1.1pt}
\put(231,28){\circle{12}}
\put(230, 26.5){\makebox(3,3){${\bf 4}$}}
\endgroup
\put(242,28){\circle{10}}
\put(241, 26.5){\makebox(3,3){$5$}}
\begingroup
\linethickness{1.1pt}
\put(253,28){\circle{12}}
\put(252, 26.5){\makebox(3,3){${\bf 6}$}}
\endgroup
\put(209,17){\circle{10}}
\put(208, 15.5){\makebox(3,3){$3$}}
\put(209,39){\circle{10}}
\put(208, 37.5){\makebox(3,3){$4$}}
\put(209,49){\circle{10}}
\put(208, 47.5){\makebox(3,3){$2$}}
\put(231,39){\circle{10}}
\put(230, 37.5){\makebox(3,3){$2$}}
\put(253,39){\circle{10}}
\put(252, 37.5){\makebox(3,3){$4$}}
\put(253,49){\circle{10}}
\put(252, 47.5){\makebox(3,3){$2$}}
\put(253,17){\circle{10}}
\put(252, 15.5){\makebox(3,3){$3$}}

\put(33, 4){\makebox(3,3){$\oF_1$}}
\put(91, 4){\makebox(3,3){$\oF_3$}}
\put(151, 4){\makebox(3,3){$\oF_2$}}
\put(230, 4){\makebox(3,3){$F$}}

\end{picture}

\begin{center}
Figure XII:\ The fiber $F$ in the case ${\rm (iii)}$ and its three sub-degenerate fibers.
All the components  are $(-2)$ curves except for those of $\oF_3$.
\end{center}

\end{figure}

From  {\rm (i)} $\sim$ {\rm (iii)}  and (\ref{ExdoubleK}), we obtain 
${\rm Ind}=L+2K_{\bP}+\delta_{P_1,P_2}^I+3\delta_{P_1,P_2}^{II}+1$ 
in this case.
Since the other cases for type $C_{111}$ are similar, we omit them.

Next we assume that $f$ is of type $C_{101}$.
Then ${\rm dTV}|_{\wF^{(j)}}$ ($j=1,3$) coincide with those of type $C_{111}$, 
and ${\rm dTV}|_{\wF^{(2)}}$ is one of $\alpha s_{1i}$  and $\alpha s_{2i}$
Suppose ${\rm dTV}|_{\wF^{(2)}}=\alpha s_{2i}={\bf 1/2}+1/2+((1))$.
Since an unique non-separated node on $\wF^{(2)}$ is amphidrome with covalency $1$, 
we have $c_{NS}^{A}=-1$ by (\ref{cnsa}), and moreover we have 
${\rm sub}'(\of_2)=1/2$ 
by (\ref{Eqsubdash}).
Therefore it follows from (\ref{Cno1}) and Lemma \ref{Lemsubgenusone} that 
\begin{equation}
\label{Cno3}
{\rm Ind}=d_{H}+2K_{\bP}+
\frac{3\delta^{(1)}_{P_2}}{\lambda^{(1)}_{P_2}}+\epsilon(P_1) 
+\cE \left( \frac{\delta^{(1)}_{P_2}}{\lambda^{(1)}_{P_2}}, \frac{1}{2} \right) \delta_{P_2}^*
+1 -\sharp{\rm dcon}|_{\of_3}.
\end{equation}
By substituting the values in Proposition 5.11 and Table V 
to the terms in (\ref{Cno3}) for each possible ${\rm dTV}$, we obtain the 
desired table in  $C_{111}$.
The case ${\rm dTV}|_{\wF^{(2)}}=\alpha s_{1i}$ is similar.
In the case where $f$ is one of types $C_{001}$, $C_{110}$, $C_{100}$ and $C_{000}$, 
the discussion are similar (but not short), which are omitted.

We consider the case (2).
Suppose $f$ is of type $C_{111}$.
Then $\wF^{(1)}$ and $\wF^{(2)}$, $P_1$ and $P_2$ are on the same orbit, and we choose 
$\wF^{(1)}$ and $P_1$ as their representatives respectively.
From (\ref{Eqcontri}) and Lemma \ref{Lemsubgenusone}, we have 
\begin{equation}
\label{Cno4}
{\rm Ind}=d_{H}+2K_{P_1}+
3 \left( \frac{\delta^{(2)}_{P_1}}{\lambda^{(2)}_{P_1}}
-\left( \frac{\delta}{\lambda} \right)_{\wF^{(3)}}^{{\rm fix}} \right)
+\epsilon(P_1) 
+\frac{5}{2} -\sharp{\rm dcon}, 
\end{equation}
where $(\delta / \lambda)_{\wF^{(3)}}^{{\rm fix}}$ is the covalency at the fixed 
point (of $\mu_{\wF}$-action) on $\wF^{(3)}$ and 
$\delta^{(2)}_{P_1} / \lambda^{(2)}_{P_1}$ is the covalency at the bank $\wF^{(3)}$
of non-amphidrome 
node $P_1$. 
By substituting the values in Proposition 5.12 and Table V 
to the terms in (\ref{Cno4}) for each possible ${\rm dTV}$, we obtain the 
desired table for $C_{111}$.

In fact, for instance, we consider the case $\alpha s_{4bii} \cdot *$.
Since ${\rm dTV}|_{\wF^{(3)}}=1/4+1/4+{\bf 1/2}$, 
we have $\delta^{(2)}_{P_1} / \lambda^{(2)}_{P_1}=1/2$, 
$(\delta / \lambda)_{\wF^{(3)}}^{{\rm fix}}=1/4$, 
$\epsilon(P_1)=
\cE ( \delta^{(1)}_{P_1} / \lambda^{(1)}_{P_1}, 1/2) \delta_{P_1}^*=\delta_{P_1}^*$ by Table V 
and $\sharp{\rm dcon}=0$.
We have $d_{H}=L+3/4$ by Proposition 5.12.
Therefore by (\ref{Cno4}), we obtain 
${\rm Ind}=L+2K_{P_1}+\delta_{P_1}^*+4$ in this case.
The other cases are similar.

In the case where $f$ is one of types $C_{001}$, $C_{110}$ and $C_{000}$, 
the discussion are similar (but not short), which are omitted.
\qed


\subsection{Germs of type D}
\label{subsec4D}

In this subsection, we determine ${\rm Ind}(f,F)$ for a germ $(f,F)$ of 
type $D_{i,j,k}$ ($0 \leq i, j, k \leq 1$) (\cite[Prop.~3.8, Table 2]{AI}), 
i.e.~$\wF$ 
has  the irreducible decomposition $\wF=\sum_{i=1}^4 \wF^{(i)}$ such that 
$\wF^{(4)}$ is smooth rational, 
$\wF^{(\ell)}$
has arithmetic genus $1$ whose 
genus of the normalization has $i,j,k$ for $\ell=1,2,3$ respectively 
and $P_{\ell}=\wF^{(\ell)} \cap \wF^{(4)}$ 
is a separated node.

If $(f,F)$ is of type $D_{1,1,1}$ or $D_{0,0,0}$, 
then the automorphism ${\rm Aut}({\rm grapf}\: \wF)$ of the graph is
one of ${\rm Id}$, ${\rm II(1,1)}=(\wF^{(1)}, \wF^{(2)})$ 
and ${\rm III(1,1)}=(\wF^{(1)}, \wF^{(2)}, \wF^{(3)})$ (cyclic permutation) 
in the notations of \cite[p.208]{AI}.
If $(f,F)$ is of type $D_{1,1,0}$ or $D_{0,0,1}$, then ${\rm Aut}({\rm grapf}\: \wF)$ 
is ${\rm Id}$ or ${\rm II(1,1)}$.
The dressed total valency on $\wF^{(\ell)}$ ($\ell=1,2,3$) is one of the list of $[\alpha_i]$ 
or $[\alpha s_i]$  in \S \ref{subsecC}, and  dTV on $\wF^{(4)}$
is one of $[s_{iii}]$.

Here we express the data of $\mu_f$ in terms of ${\rm Aut}({\rm grapf}\: \wF)$  and 
dTV's on the components 
which contribute the value of ${\rm Ind}(f,F)$ by neglecting the data which 
do not contribute it.

\begin{prop}
\label{typeDthm}
Let $(f,F)$ be a fiber germ of type D.
We set $K_{\bP}=\sum_{i=1}^3 K_{P_i}$.

Assume  $(f,F)$ is of type $D_{111}$. Then we have
\begin{small}
\begin{flushleft}
\begin{tabular}{|c||c|c|c|} 
\hline
${\rm dTV}$ 
&${\rm Id}$ 
&${\rm II(1,1)}$
&${\rm III(1,1)}$ 
\\
\hline
${\rm Ind}$
&$2K_{\bP}$
&$2(K_{P_1}+K_{P_3})+\delta_{P_3}^*+2$
&$2K_{P_1}+2$
\\
\hline
\end{tabular}
\end{flushleft}
\end{small}

Assume $(f,F)$ is of type $D_{110}$. We write ${\rm dTV}(\wF^{(3)})$  beside 
${\rm Aut}({\rm grapf}\: \wF)$ in the following table. Then we have 
\begin{small}
\begin{flushleft}
\begin{tabular}{|c||c|c|c|c|} 
\hline
${\rm dTV}$ 
&${\rm Id}; \alpha s_{1i}$ 
&${\rm Id}; \alpha s_{2i}$ 
&${\rm II(1,1)}; \alpha s_{1i}$
&${\rm II(1,1)}; \alpha s_{2i}$
\\
\hline
${\rm Ind}$
&$2K_{\bP}$
&$2K_{\bP}+1$
&$2(K_{P_1}+K_{P_3})+2$
&$2(K_{P_1}+K_{P_3})+3$
\\
\hline
\end{tabular}
\end{flushleft}
\end{small}

Assume $(f,F)$ is of type $D_{100}$.
If ${\rm Aut}({\rm grapf}\: \wF)={\rm Id}$, 
we write  ${\rm dTV}(\wF^{(2)}), {\rm dTV}(\wF^{(3)})$ 
beside it as ${\rm dTV}(\wF^{(2)}) \cdot {\rm dTV}(\wF^{(3)})$.
If ${\rm Aut}({\rm grapf}\: \wF)={\rm II(1,1)}$, 
we write ${\rm dTV}(\wF^{(2)})$ beside it.
Then
\begin{small}
\begin{flushleft}
\begin{tabular}{|c||c|c|c|c|} 
\hline
${\rm dTV}$ 
&${\rm Id}; \alpha s_{1i} \cdot \alpha s_{1i}$ 
&${\rm Id}; \alpha s_{1i} \cdot \alpha s_{2i}$ 
&${\rm Id}; \alpha s_{2i} \cdot \alpha s_{2i}$ 
&${\rm II(1,1)}; \alpha s_{ki}$ $(k=1,2)$
\\
\hline
${\rm Ind}$
&$2K_{\bP}$
&$2K_{\bP}+1$
&$2K_{\bP}+2$
&$2(K_{P_1}+K_{P_2})+\delta_{P_1}^*+k+1$
\\
\hline
\end{tabular}
\end{flushleft}
\end{small}

Assume $(f,F)$ is of type $D_{000}$.
If ${\rm Aut}({\rm grapf}\: \wF)={\rm Id}$, 
${\rm dTV}(\wF^{(1)}), {\rm dTV}(\wF^{(2)}),$ ${\rm dTV}(\wF^{(3)})$ 
are written beside it.
If ${\rm Aut}({\rm grapf}\: \wF)={\rm II(1,1)}$, 
${\rm dTV}(\wF^{(1)}),{\rm dTV}(\wF^{(2)})$ are similarly written. 
If ${\rm Aut}({\rm grapf}\: \wF)={\rm III(1,1)}$, 
${\rm dTV}(\wF^{(1)})$ is written.  Then 
\vspace{-0.3cm}
\begin{small}
\begin{flushleft}
\begin{tabular}{|c||c|c|c|c|} 
\hline
${\rm dTV}$ 
&${\rm Id}; \alpha s_{1i} \cdot \alpha s_{1i} \cdot \alpha s_{1i}$ 
&${\rm Id}; \alpha s_{1i} \cdot \alpha s_{1i} \cdot \alpha s_{2i}$ 
&${\rm Id}; \alpha s_{1i} \cdot \alpha s_{2i} \cdot \alpha s_{2i}$ 
&${\rm Id}; \alpha s_{2i} \cdot  \alpha s_{2i} \cdot \alpha s_{2i}$ 
\\
\hline
${\rm Ind}$
&$2K_{\bP}$
&$2K_{\bP}+1$
&$2K_{\bP}+2$
&$2K_{\bP}+3$
\\
\hline
\hline
${\rm dTV}$ 
&${\rm II(1,1)}; \alpha s_{1i} \cdot \alpha s_{1i}$
&${\rm II(1,1)}; \alpha s_{1i} \cdot \alpha s_{2i}$
&${\rm II(1,1)}; \alpha s_{2i} \cdot \alpha s_{2i}$
&${\rm III(1,1)}; \alpha s_{k i}$ $(k=1,2)$
\\
\hline
${\rm Ind}$
&$2(K_{P_1}+K_{P_2})+2$
&$2(K_{P_1}+K_{P_2})+3$
&$2(K_{P_1}+K_{P_2})+4$
&$2K_{P_1}+k+1$
\\
\hline
\end{tabular}
\end{flushleft}
\end{small}
\end{prop}

\medskip

{\it Proof} \quad 
Since degenerations of type D are non-mixed, we have 
$d_H(f)=0$.

Now suppose $(f,F)$ is of type $D_{100}$, and let $Q_j$ be a non-separated node 
on $\wF^{(j)}$ for $j=2,3$.
We first assume ${\rm Aut}({\rm grapf}\: \wF)={\rm Id}$.
Then ${\rm dTV}(\wF^{(4)})$ is trivial.
We have 
\begin{equation}
\label{DEq1}
{\rm Ind}=\sum_{i=1}^4 {\rm sub}(\of_i)+\sum_{i=1}^3 c_S^{NA}(P_i)
+\sum_{j=2}^3 c_{NS}^{\cdot}(Q_j)+5-\sharp{\rm dcon}
\end{equation}
by (\ref{Eqcontri}).
Moreover we have ${\rm sub}(\of_1)=-3\delta_{P_1}^{(1)}/\lambda_{P_1}^{(1)}$,  
${\rm sub}(\of_4)=5/2$ and 
$c_S^{NA}(P_1)=2K_{P_1}+3\delta_{P_1}^{(1)}/\lambda_{P_1}^{(1)}-5/2$ 
by Lemma \ref{Lemsubgenusone}, (\ref{Eqsubdash}) 
and (\ref{csna}).
If ${\rm dTV}(\wF^{(j)})=\alpha s_{1i}$, then ${\rm sub}(\of_j)=5/2$, 
$c_S^{NA}(P_j)=2K_{P_j}-5/2=$ and $c_{NS}^{NA}(Q_j)=-5/2$. 
If ${\rm dTV}(\wF^{(j)})=\alpha s_{2i}$, then ${\rm sub}(\of_j')=1/2$, 
$c_S^{NA}(P_j)=2K_{P_j}+3/2-5/2=2K_{P_j}-1$ and $c_{NS}^{A}(Q_j)=1-2=-1$. 
We clearly have $\sharp{\rm dcon}=0$.
By substituting these values to (\ref{DEq1}), we obtain the desired result.

Next we assume ${\rm Aut}({\rm grapf}\: \wF)={\rm II(1,1)}$.
We choose a representative $\wF^{(2)}$ of the orbit $\{ \wF^{(2)}, \wF^{(3)} \}$.
We automatically have ${\rm dTV}(\wF^{(4)})=s_{2iii}={\bf 1/2}+1/2+{\bf 1}$. 
We have 
\begin{equation}
\label{DEq2}
{\rm Ind}={\rm sub}(\of_1)+{\rm sub}(\of_2)+{\rm sub}(\of_4)
+c_S^{NA}(P_1)+c_S^{NA}(P_2)
+c_{NS}^{\cdot}(Q_2)+5-\sharp{\rm dcon}.
\end{equation}
By using Table V in \S14.1, we have 
$c_S^{NA}(P_1)=2K_{P_1}+3\delta_{P_1}^{(1)}/\lambda_{P_1}^{(1)}+3/2-5/2+
\cE(\delta_{P_1}^{(1)}/\lambda_{P_1}^{(1)},1/2)\delta_{P_1}^*=
2K_{P_1}+3\delta_{P_1}^{(1)}/\lambda_{P_1}^{(1)}+\delta_{P_1}^*-1$.
The calculations of  the other terms of (\ref{DEq2}) are the same as in the case 
for ${\rm Aut}({\rm grapf}\: \wF)={\rm Id}$.
Therefore we easily have the desired result.

The discussions for the types $D_{111}$, $D_{110}$ and $D_{000}$ are similar, 
which are omitted.
\qed


\subsection{Germs of series ${\overline E}$}
\label{subsec4E}

In this subsection, we determine ${\rm Ind}(f,F)$ for a germ $(f,F)$ of 
series ${\overline E}$, i.e. of types
$E_{i,j}$, $F_{i,j}$, $G_{i,j}$, $J_i$, $K_i$, $N$  
($0 \leq i, j \leq 1$).
Then $\wF$ 
has  a decomposition $\wF=\sum_{i=1}^2 \wF^{(i)}$ with 
$\wF^{(1)} \cap \wF^{(2)} = \{ Q_1, Q_2 \}$ so that 
each $(\wF^{(i)}, Q_1, Q_2)$ ($i=1,2$)  is a two-pointed stable curve of 
genus $1$, which is isomorphic to one of 
$(C^{[1]}, Q_1, Q_2), \cdots, (C^{[5]}, Q_1, Q_2)$ given in 
\S5.6.
We symbolically write 
$\wF=\{ C^{[i_1]}:=: C^{[i_2]} \}$ for $1 \leq i_1, i_2 \leq 5$ 
as in \S5.7.
Automorphisms $\mu_0:\wF \rightarrow \wF$ are classified into the 
following four types:

{\rm (Ia)} \ $\mu_0$ fixes $Q_1$ and $Q_2$, and also fixes $\wF^{(1)}$ and $\wF^{(2)}$, 

{\rm (Ib)} \ $\mu_0$ fixes $Q_1$ and $Q_2$, and interchanges $\wF^{(1)}$ and $\wF^{(2)}$, 

{\rm (IIa)} \ $\mu_0$ interchanges $Q_1$ and $Q_2$, and fixes $\wF^{(1)}$ and $\wF^{(2)}$, 

{\rm (IIb)} \ $\mu_0$ interchanges $Q_1$ and $Q_2$, and also interchanges $\wF^{(1)}$ and $\wF^{(2)}$. 

\noindent The hyperelliptic degress are described in  
Lemmata 5.15, 5.17. 

In general, for a rational number $x$, we define the 
{\em lower integral part} $[[x] \in \bZ$  by
\begin{equation}
\label{Eqlintx}
[[x]=
\left\{ 
\begin{array}{ll}
   [x],&
           \:\:{\rm if} \:\:  x \not\in \bZ,\\
   x-1,& 
           \:\:{\rm if} \:\:  x \in \bZ.
\end{array}
\right.
\end{equation}

From now on, we discuss for each case of {\rm (Ia)} $\sim$ {\rm (IIb)}.


\subsubsection{The case (Ia)}
\label{case Ia}

We consider the case (Ia).
Let ${\rm Sub}(\wF^{(i)})$ ($i=1,2$) be the summation of the contribution of 
sub-degenerations  ${\rm sub}(\of_j)$ whose core components$^{(*)}$ are in $\wF^{(i)}$, 
\footnote { (*) For a rational core component, we alternatively use 
${\rm sub}'$ in (\ref{Eqsubdash}) as in the previous discussions.}
and $c_{\wF^{(i)}}$ be the summation of contribution of 
nodes on $\wF^{(i)}$ (except for $Q_1$ and $Q_2$).
Since the co-valencies at $Q_1$ and $Q_2$ are coincides with each other by \S \ref{subsecC}(I.2) and (I.5), we 
have $c_{Q_1}+c_{Q_2}=
2\left( \delta_{Q_1}^{(1)}/\lambda_{Q_1}^{(1)}+ \delta_{Q_1}^{(2)}/\lambda_{Q_1}^{(2)} \right) 
+2\epsilon({Q_1})-5$.
By setting $L_0=[[\delta_{Q_1}^{(1)}/\lambda_{Q_1}^{(1)}+ \delta_{Q_1}^{(2)}/\lambda_{Q_1}^{(2)}]$ 
as in (\ref{Eqlintx}), we have 
$d_{H}=\delta_{Q_1}^{(1)}/\lambda_{Q_1}^{(1)}+ \delta_{Q_1}^{(2)}/\lambda_{Q_1}^{(2)}+L-L_0$ 
from Lemma 5.15.
Therefore we have 
\begin{equation}
\label{EqIa1}
{\rm Ind}=L-L_0+\sum_{i=1}^2 {\rm Tsub}(\wF^{(i)})+2\epsilon(Q_1)-\sharp{\rm dcon}
\end{equation}
by (\ref{Eqcontri}), where we set 
\begin{equation}
\label{EqIa2}
{\rm Tsub}(\wF^{(i)})=
{\rm Sub}(\wF^{(i)})+\frac{3\delta_{Q_1}^{(i)}}{\lambda_{Q_1}^{(i)}}+c_{\wF^{(i)}}, 
\end{equation}
which we call the {\it total sub-contribution} of $\wF^{(i)}$ with respect to (Ia).
Since $\wF^{(i)}$ is isomorphic to one of $C^{[1]} \sim C^{[5]}$ 
in \S5.6, 
we first describe it for each case, and then apply  it to determine the 
Castelnuovo-Horikawa index.

\begin{lemma}
\label{LemIa1}
The total sub-contribution of $\wF^{(i)} \cong C^{[j]}$ ($1 \leq j \leq 5$) 
with respect to {\rm (Ia)} are given by the following table, 
where 
{\rm dTV} on the nodal elliptic component 
of $C^{[j]}$ 
are expressed for $j=2,4$, and 
$P$ is the unique separated node on $C^{[j]}$ for $j=3,4$.
\begin{flushleft}
\begin{small}
\begin{tabular}{|c||c|c|c|c|c|c|c|} \hline
$\wF^{(i)}$ 
&$C^{[1]}$ 
&$C^{[2]},\alpha s_{1aii}$
&$C^{[2]},\alpha s_{2aii}$
&$C^{[3]}$
&$C^{[4]},\alpha s_{1i}$
&$C^{[4]},\alpha s_{2i}$
&$C^{[5]}$
\\
\hline
${\rm Tsub}$
&$0$
&$0$
&$1$
&$2K_P$
&$2K_P$
&$2K_P+1$
&$0$ 
\\
\hline
\end{tabular}
\end{small}
\end{flushleft}
\end{lemma}

\medskip

{\it Proof} \quad 
For instance, suppose $\wF^{(i)}$ is isomorphic to $C^{[4]}$.
Then $\wF^{(i)}$ has the irreducible decomposition $F_1+F_2$ such that 
$P=F_1 \cap F_2$ is a separated node, $Q_1$ and $Q_2$ sit on $F_2 \cong \bP^1$ 
and $F_1$ is a nodal elliptic curve with a node $Q_3$.
Furthermore, suppose $dTV|_{F_1}=\alpha s_{2i}={\bf 1/2}+1/2+((1))_{{\rm amp}}$.
Then we have $\delta_{Q_1}/\lambda_{Q_1}=0$, 
${\rm Sub}(\wF^{(i)})={\rm sub}(\of_1)+{\rm sub}(\of_2)=1/2+5/2=3$ by 
Remark \ref{remsubgenuszero}, and 
$c_{\wF^{(i)}}=c_P+c_{Q_3}=(2K_P+3/2-5/2)+(1-2)=2K_P-2$.
By substituting these values to (\ref{EqIa2}), we obtain 
${\rm Tsub}(\wF^{(i)})=2K_P+1$.

The other cases are similar, which are omitted
\qed

\begin{prop}
\label{SeriesEIaTh}
Let $(f,F)$ be a germ in  Series E with an automorphism of type {\rm (Ia)}.

 {\rm (1)} \ Suppose $(f, F)$ is of type E. Then we have 
\vspace{-0.4cm}
\begin{flushleft}
\begin{small}
\begin{tabular}{|c||c|c|c|c|c|c|} \hline
${\rm dTV}$ 
&$\alpha_{4aii}^3 \cdot \alpha_{3aii}$ 
&$(\alpha_{aii})^{{\rm big}}$
&$(\alpha_{aii})^{{\rm small}}$
& $\alpha_{1aii} \cdot \alpha_{1aii}$ 
& $\alpha s_{1aii} \cdot \alpha_{1aii}$ 
& $\alpha s_{1aii} \cdot \alpha_{aii}^{{\rm gen}}$ 
\\
\hline
${\rm Ind}$
&$L+3\delta_{Q_1}^*-1$
&$L+2\delta_{Q_1}^*-1$
&$L$ 
&$L+1$
&$L+1$
&$L$
\\
\hline
\hline
${\rm dTV}$ 
&$\alpha s_{2aii} \cdot \alpha_{4aii}^3$ 
&$\alpha s_{2aii} \cdot \alpha_{3aii}^2$ 
&$\alpha s_{2aii} \cdot \alpha_{aii}^{{\rm gen}}$ 
&$\alpha s_{1aii} \cdot \alpha s_{1aii}$ 
&$\alpha s_{1aii} \cdot \alpha s_{2aii}$ 
&$\alpha s_{2aii} \cdot \alpha s_{2aii}$ 
\\
\hline
${\rm Ind}$
&$L+2\delta_{Q_1}^*$
&$L+2\delta_{Q_1}^*$
&$L+1$
&$L+1$
&$L+1$
&$L+2$  
\\
\hline
\end{tabular}
\end{small}
\end{flushleft}
where $\alpha_{aii}^{{\rm big}}$ consists of $\alpha_{4aii}^3 \cdot \alpha_{4aii}^3$,  
$\alpha_{4aii}^3 \cdot \alpha_{3aii}^2$,  $\alpha_{4aii}^3 \cdot \alpha_{2aii}$, 
$\alpha_{3aii}^2 \cdot \alpha_{3aii}^2$.  
Moreover $\alpha_{aii}^{{\rm small}}$ consists of all other members of type 
$\alpha_{naii}^k \cdot \alpha_{n'aii}^{k'}$ $(\exists n, k, n',k' \in \bN)$ 
except for $\alpha_{4aii}^3 \cdot \alpha_{3aii}$,  $\alpha_{1aii} \cdot \alpha_{1aii}$ and 
$\alpha_{aii}^{{\rm big}}$.
Furthermore $\alpha s_{1aii} \cdot \alpha_{aii}^{{\rm gen}}$ means any member of type 
$\alpha s_{1aii} \cdot \alpha_{naii}^{k}$
except for $\alpha s_{1aii} \cdot \alpha_{1aii}$, 
and $\alpha s_{2aii} \cdot \alpha_{aii}^{{\rm gen}}$ 
means any member of type 
$\alpha s_{2aii} \cdot \alpha_{naii}^k$
except for 
$\alpha s_{2aii} \cdot \alpha_{4aii}^3$  and $\alpha s_{2aii} \cdot \alpha_{3aii}^2$.

{\rm (2)} \ Suppose $(f, F)$ is of type F. 
$\wF^{(i)}$ has a decomposition $\wF^{(i)}_1+\wF^{(i)}_2$ with 
$P_i=\wF^{(i)}_1  \cap \wF^{(i)}_2$ such that $\wF^{(i)}_1$ has arithmetic genus 1 
and $Q_1$, $Q_2$ sit on $\wF^{(i)}_2 \cong \bP^1$ for $i=1,2$.
Since ${\rm dTV}|_{\wF^{(i)}_2}$ is trivial, ${\rm dTV}(f)$ is determined 
by  ${\rm dTV}|_{\wF^{(i)}_1}$,  which is one of the list of $[\alpha_i], [\alpha s_i]$ in 
\S \ref{subsecC}.
We express
${\rm dTV}(f)={\rm dTV}|_{\wF^{(1)}_1} \cdot {\rm dTV}|_{\wF^{(2)}_1}$, 
and set $K_{\bP}=K_{P_1}+K_{P_2}$,
Then 
\begin{flushleft}
\begin{small}
\begin{tabular}{|c||c|c|c|c|c|} \hline
${\rm dTV}$ 
&$\alpha_{i}^* \cdot \alpha_{i}^*$ 
&$\alpha_{i}^* \cdot \alpha s_{ki}$  
&$\alpha s_{1i} \cdot \alpha s_{1i}$ 
&$\alpha s_{1i} \cdot \alpha s_{2i}$ 
&$\alpha s_{2i} \cdot \alpha s_{2i}$ 
\\
\hline
${\rm Ind}$
&$L+2K_{\bP}+1$
&$L+2K_{\bP}+k$
&$L+2K_{\bP}+1$
&$L+2K_{\bP}+2$
&$L+2K_{\bP}+3$
\\
\hline
\end{tabular}
\end{small}
\end{flushleft}
where $\alpha_{i}^*$ means any member in $[\alpha_i]$ and $k=1,2$.

{\rm (3)} \ Suppose $(f, F)$ is of type G. 
$\wF^{(1)}$ is irreducible of arithmetic genus 1 and $\wF^{(2)}$ has a decomposition 
$\wF^{(2)}_1+\wF^{(2)}_2$ with 
$P=\wF^{(2)}_1  \cap \wF^{(2)}_2$ such that $\wF^{(2)}_1$ has arithmetic genus $1$ 
and $Q_1$, $Q_2$ sit on $\wF^{(2)}_2 \cong \bP^1$.
Since ${\rm dTV}|_{\wF^{(2)}_2}$ is trivial,  we express
${\rm dTV}(f)={\rm dTV}|_{\wF^{(1)}} \cdot {\rm dTV}|_{\wF^{(2)}_1}$.
Then we have the following table, where 
$\alpha_{aii}^{{\rm gen}}$ means 
any member of  $[\alpha_{aii}]$ 
except for $\alpha_{1aii}$, and $\alpha s_{aii}^*$  
(resp.~$\alpha_{i}^*$) means 
any member of  $[\alpha s_{aii}]$ (resp.~$[\alpha_{i}]$) 
in \S \ref{subsecC}.
\vspace{-0.4cm}
\begin{flushleft}
\begin{small}
\begin{tabular}{|c||c|c|c|c|c|c|} \hline
${\rm dTV}$ 
&$\alpha_{aii}^{{\rm gen}} \cdot \alpha_{i}^*$ 
&$\alpha_{aii}^{{\rm gen}} \cdot \alpha s_{1i}$
&$\alpha_{aii}^{{\rm gen}} \cdot \alpha s_{2i}$
&$\alpha_{1aii} \cdot \alpha_{i}^*$
&$\alpha_{1aii} \cdot \alpha s_{1i}$
&$\alpha_{1aii} \cdot \alpha s_{2i}$
\\
\hline
${\rm Ind}$
&$L+2K_P$
&$L+2K_P$
&$L+2K_P+1$
&$L+2K_P+1$
&$L+2K_P+1$
&$L+2K_P+2$
\\
\hline
\hline
${\rm dTV}$ 
&$\alpha s_{aii}^* \cdot \alpha s_{1i}$ 
&$\alpha s_{aii}^* \cdot \alpha s_{2i}$ 
&$\alpha s_{1aii} \cdot \alpha_{i}^{{\rm gen}}$ 
&$\alpha s_{2aii} \cdot \alpha_{i}^{{\rm gen}}$ 
&$\alpha s_{1aii} \cdot \alpha_{1i}$
&$\alpha s_{2aii} \cdot \alpha_{1i}$ 
\\
\hline
${\rm Ind}$
&$L+2K_P+1$
&$L+2K_P+2$
&$L+2K_P$
&$L+2K_P+1$
&$L+2K_P+1$
&$L+2K_P+2$
\\
\hline
\end{tabular}
\end{small}
\end{flushleft}

{\rm (4)} \ Suppose $(f, F)$ is of type J. 
$\wF^{(1)}$ is irreducible of arithmetic genus 1 and $\wF^{(2)}$ has a decomposition 
$\wF^{(2)}_1+\wF^{(2)}_2$ 
such that 
$Q_i$ sit on $\wF^{(2)}_i \cong \bP^1$ for $i=1,2$.
If ${\rm dTV}|_{\wF^{(2)}_j}
=s_{1iii}$ $(j=1,2)$,  
we  express
${\rm dTV}(f)={\rm dTV}|_{\wF^{(1)}} \cdot s_{1iii}$.
If ${\rm dTV}|_{\wF^{(2)}_j}
=s_{2iii}$,  
we  express
${\rm dTV}(f)={\rm dTV}|_{\wF^{(1)}} \cdot s_{2iii}$.
Then we have the following table, where 
$\alpha_{aii}^{{\rm genI}}$ (resp. $\alpha_{aii}^{{\rm genII}}$) means 
any member of $[\alpha_{aii}]$  in \S \ref{subsecC} except for 
$\alpha_{1aii}$ (resp. except for 
$\alpha_{4aii}^3$, $\alpha_{3aii}^2$), and 
$\ell=1,2$.
\begin{flushleft}
\begin{small}
\begin{tabular}{|c||c|c|c|c|c|c|} \hline
${\rm dTV}$ 
&$\alpha_{aii}^{{\rm genI}} \cdot s_{1iii}$ 
&$\alpha_{1aii}\cdot s_{1iii}$
&$\alpha_{aii}^{{\rm genII}} \cdot s_{2iii}$
&$\alpha_{4aii}^3 \cdot s_{2iii}$, \ $\alpha_{3aii}^{2} \cdot s_{2iii}$
&$s_{\ell ii} \cdot s_{1iii}$ 
&$s_{\ell ii} \cdot s_{2iii}$
\\
\hline
${\rm Ind}$
&$L$
&$L+1$
&$L$
&$L+2\delta_{Q_1}^*-1$
&$L+1$
&$L+\ell -1$
\\
\hline
\end{tabular}
\end{small}
\end{flushleft}

{\rm (5)} \ Suppose $(f, F)$ is  type K.
$\wF^{(1)}$ has a decomposition 
$\wF^{(1)}_1+\wF^{(1)}_2$ with 
$P=\wF^{(1)}_1  \cap \wF^{(1)}_2$ such that $\wF^{(1)}_1$ has arithmetic genus $1$ 
and $Q_1$, $Q_2$ sit on $\wF^{(1)}_2 \cong \bP^1$.
$\wF^{(2)}$ has a decomposition 
$\wF^{(2)}_1+\wF^{(2)}_2$ 
such that 
$Q_i$ sit on $\wF^{(2)}_i \cong \bP^1$ for $i=1,2$.
Since ${\rm dTV}|_{\wF^{(1)}_2}$ is trivial and 
${\rm dTV}|_{\wF^{(2)}_1}={\rm dTV}|_{\wF^{(2)}_2}$,  
we express
${\rm dTV}(f)={\rm dTV}|_{\wF^{(1)}_1} \cdot {\rm dTV}|_{\wF^{(2)}_1}$.
Then we have
\begin{flushleft}
\begin{small}
\begin{tabular}{|c||c|c|c|} \hline
${\rm dTV}$ 
&$\alpha_{i}^* \cdot s_{iii}^*$ 
&$\alpha s_{1i} \cdot s_{iii}^*$ 
&$\alpha s_{2i} \cdot s_{iii}^*$ 
\\
\hline
${\rm Ind}$
&$L+2K_P$
&$L+2K_P$
&$L+2K_P+1$
\\
\hline
\end{tabular}
\end{small}
\end{flushleft}
where $s_{iii}^*$ means any member of $[s_{iii}]$.

{\rm (6)} \ Suppose $(f, F)$ is  type N.
$\wF^{(i)}$ $(i=1,2)$ has a decomposition 
$\wF^{(i)}_1+\wF^{(i)}_2$ 
such that 
$Q_j$ sit on $\wF^{(i)}_j \cong \bP^1$ for $j=1,2$.
Since ${\rm dTV}|_{\wF^{(i)}_1}={\rm dTV}|_{\wF^{(i)}_2}$,  
we express
${\rm dTV}(f)={\rm dTV}|_{\wF^{(1)}_1} \cdot {\rm dTV}|_{\wF^{(2)}_1}$.
Then we have 
$$
{\rm Ind}(s_{iii}^* \cdot s_{iii}^*)=L.
$$
\end{prop}

{\it Proof} \quad 
(1) \ Suppose $f$ is of type $E_{11}$.
Since $\wF$ is written by $\{ C^{[1]}:=: C^{[1]} \}$, 
it follows from (\ref{EqIa1}) and Lemma \ref{LemIa1} that  
\begin{equation}
\label{EqIa3}
{\rm Ind}=L-L_0+2\epsilon(Q_1)-\sharp{\rm dcon}.
\end{equation}
If ${\rm dTV}$ belongs to  $(\alpha_{aii})^{{\rm big}}$, 
then we have $L_0=1$, $\epsilon(Q_1)=\delta_{Q_1}^*$ and $\sharp{\rm dcon}=0$ by Table V in \S14.1.
Therefore ${\rm Ind}=L+2\delta_{Q_1}^*-1$ by (\ref{EqIa3}).
If ${\rm dTV}=\alpha_{4aii}^3 \cdot \alpha_{3aii}$, 
then it follows from $L_0=1$, $\cE(3/4,1/2)=2$ and $\sharp{\rm dcon}=1$ that 
${\rm Ind}=L-1+(2+2-1)\delta_{Q_1}^*=L+3\delta_{Q_1}^*-1$.
If ${\rm dTV}$ belongs to  $(\alpha_{aii})^{{\rm small}}$, then it follows from $L_0=\epsilon(Q_1)=
\sharp{\rm dcon}=0$ that ${\rm Ind}=L$.
If ${\rm dTV}=\alpha_{1aii} \cdot \alpha_{1aii}$, then it follows from $L_0=-1$ and 
$\epsilon(Q_1)=\sharp{\rm dcon}=0$ that ${\rm Ind}=L+1$.

Suppose $f$ is type $E_{01}$.
Then $\wF$ is written by $\{ C^{[2]}:=: C^{[1]} \}$.
Furthermore we assume  ${\rm dTV}|_{\wF^{(1)}}=\alpha s_{2ii}={\bf 1/2}+{\bf 1/2}+((1))$.
Then, from (\ref{EqIa1}) and Lemma \ref{LemIa1}, we have  
\begin{equation}
\label{EqIa4}
{\rm Ind}=L-L_0+1+2\epsilon(Q_1)-\sharp{\rm dcon}.
\end{equation}
If ${\rm dTV}|_{\wF^{(2)}}=\alpha_{4aii}^3$ or $\alpha_{3aii}^2$, then we have 
$L_0=1$ and $\epsilon(Q_1)=\delta_{Q_1}^*$ by $\cE(3/4,1/2)=\cE(2/3,1/2)=1$, and 
$\sharp{\rm dcon}=0$.
Therefore we have ${\rm Ind}=L+2\delta_{Q_1}^*$ by (\ref{EqIa4}).
If ${\rm dTV}|_{\wF^{(2)}} \not= \alpha_{4aii}^3, \alpha_{3aii}^2$, then 
it follows from $L_0=\epsilon(Q_1)=\sharp{\rm dcon}=0$ that 
${\rm Ind}=L+1$.
For the case of type $E_{01}$ with ${\rm dTV}|_{\wF^{(1)}}=\alpha s_{1ii}$ or
of type $E_{00}$, the discussion is similar.

(2) \ 
Suppose $f$ is  type $F_{10}$, i.e.  
$\wF=\{ C^{[3]}:=: C^{[4]} \}$, and
${\rm dTV}|_{\wF^{(2)}_1}=s_{2i}$.
Then we have $L_0=-1$ and $\epsilon(Q_1)=\sharp{\rm dcon}=0$.
Therefore it follows from Lemma \ref{LemIa1} and (\ref{EqIa1}) that 
${\rm Ind}=L+2K_{P_1}+2K_{P_2}+2$.
We omit the other cases.

(4) \ 
Suppose $f$ is  type $J_{1}$, i.e.  
$\wF=\{ C^{[1]}:=: C^{[5]} \}$.
Moreover assume ${\rm dTV}|_{\wF^{(2)}_j}
={\bf 1/2}+1/2 +{\bf 1}
=s_{2iii}$ $(j=1,2)$ and 
${\rm dTV}|_{\wF^{(1)}}=\alpha_{4aii}^3$ or $\alpha_{3aii}^2$.
Then we have $L_0=1$, $\epsilon(Q_1)=\delta_{Q_1}^*$ and 
$\sharp{\rm dcon}=0$ by Table V.
By  Lemma \ref{LemIa1}, we have ${\rm Tsub}(\wF^{(1)})={\rm Tsub}(\wF^{(2)})=0$.
Hence we obtain ${\rm Ind}=L+2\delta_{Q_1}^*-1$ by (\ref{EqIa1}).
We omit the other cases.

For the case (3),  we have 
$\wF=\{ C^{[i]}:=: C^{[j]} \}$ ($i=1,2$, $j=3,4$).
For the case (5),  we have $\wF=\{ C^{[i]}:=: C^{[5]} \}$ ($i=3,4$).
For the case (6),  we have $\wF=\{ C^{[5]}:=: C^{[5]} \}$.
In these cases, we easily have the assertions by 
(\ref{EqIa1}) and Lemma \ref{LemIa1}.
\qed


\subsubsection{The case (IIa)}
\label{case IIa}

We consider the case (IIa). We use similar notation as in \S \ref{case Ia}.
The nodes $Q_1$ and $Q_2$ have the same orbit, and we choose $Q_1$ as its representative.
We have 
$c(Q_1)=\delta_{Q_1}^{(1)}/\lambda_{Q_1}^{(1)}+ \delta_{Q_1}^{(2)}/\lambda_{Q_1}^{(2)}
+\epsilon(Q_1)-5/2$.
By setting $L_1=
[[((\delta/\lambda)_{\wF^{(1)}})^{{\rm top}}
+((\delta/\lambda)_{\wF^{(2)}})^{{\rm top}} +1/2]$,  
we have 
$d_{H}=((\delta/\lambda)_{\wF^{(1)}})^{{\rm top}}
+((\delta/\lambda)_{\wF^{(2)}})^{{\rm top}}+1/2+L-L_1$ 
from Lemma 5.17.
Hence
\begin{equation}
\label{EqIIa1}
{\rm Ind}=L-L_1+\sum_{i=1}^2 {\rm Tsub}(\wF^{(i)})+\epsilon(Q_1)+3-\sharp{\rm dcon}
\end{equation}
by (\ref{Eqcontri}), where the total sub-contribution ${\rm Tsub}(\wF^{(i)})$ 
with respect to (IIa) is given by
\begin{equation}
\label{EqIIa2}
{\rm Tsub}(\wF^{(i)})=
{\rm Sub}(\wF^{(i)})+\left( \frac{\delta}{\lambda} \right)_{\wF^{(i)}}^{{\rm top}}
+\frac{\delta_{Q_1}^{(i)}}{\lambda_{Q_1}^{(i)}}+c_{\wF^{(i)}}.
\end{equation}
These are explicitly described as follows.

\begin{lemma}
\label{LemIIa1}
The total sub-contribution of $\wF^{(i)} \cong C^{[j]}$ ($1 \leq j \leq 5$) 
with respect to (IIa) are the following.
In the table, 
{\rm dTV} on the (arithmetic) elliptic component is also written for  $C^{[1]} \sim C^{[4]}$, 
where $\alpha_{bii}^{{\rm gen}}$ means any member of $[\alpha_{bii}]$ in \S \ref{subsecC}
except for $\alpha_{6bii}^5$ and $\alpha_{4bii}^3$.
In the case where $C^{[5]}$, ${\rm Aut(graph)}$ satisfies ${\rm II(1,1)}$ of \cite[p.208]{AI} 
and we also write dTV of the stabilizer of a component as a member of $[s_{iii}]$ in \S \ref{subsecC}.
\begin{flushleft}
\begin{small}
\begin{tabular}{|c||c|c|c|c|c|} \hline
$\wF^{(i)}$ 
&$C^{[1]}, \alpha_{6bii}^5, \alpha_{4bii}^3$ 
&$C^{[1]}, \alpha_{bii}^{{\rm gen}}$   
&$C^{[2]}, \alpha s_{b2ii}$
&$C^{[2]}, \alpha s_{b'2ii}$
&$C^{[3]}$
\\
\hline
${\rm Tsub}$
&$-1$
&$0$
&$0$
&$-1$
&$2K_P+\delta_P^*$
\\
\hline
\hline
$\wF^{(i)}$ 
&$C^{[4]}, \alpha s_{1i}$
&$C^{[4]}, \alpha s_{2i}$
&$C^{[5]}, {\rm II(1,1)}, s_{1iii}$
& $C^{[5]},{\rm II(1,1)}, s_{2iii}$
& 
\\
\hline
${\rm Tsub}$
&$2K_P$
&$2K_P+1$
&$1$ 
&$0$  
& 
\\
\hline
\end{tabular}
\end{small}
\end{flushleft}
\end{lemma}

\medskip

{\it Proof} \quad 
The case $C^{[1]}$: \ By Lemma \ref{Lemsubgenusone}, we have 
${\rm Tsub}=-2(\delta/\lambda)^{{\rm top}}+\delta_Q/\lambda_Q$.
Then the assertion follows from a simple calculation.
For instance, we have ${\rm Tsub}( \alpha_{6bii}^5)=-2 \cdot (5/6)+(2/3)=-1$ 
and so on.

The case $C^{[2]}$: \ If dTV$=\alpha s_{2bii}$, then we have Tsub=1/2 
by Lemma \ref{Lemtopcov}. 
Since Sub=1/2 by (\ref{Eqsubdash}), we obtain 
${\rm Tsub}=1/2+1/2+0+(1-2)=0$.
If dTV=$\alpha s_{2b'ii}$, then we similarly have 
${\rm Tsub}=1/2+0+0+(1/2+1/2+0-5/2)=-1$.

The case $C^{[3]}$: \ 
$\wF^{(i)} \cong C^{[3]}$ has a decomposition 
$F_1+F_2$ with 
$P=F_1  \cap F_2$ such that $F_1$ has  genus $1$ 
and $Q_1$, $Q_2$ sit on $F_2 \cong \bP^1$.
Here ${\rm dTV}|_{F_2}$ automatically coincides with 
${\bf 1/2}+1/2+((1))$.
Since $\cE(1/2, 3/4)=\cE(1/2,2/3)=1$ by Table V, we have 
$\epsilon(P)=\delta_{P}^*$.
Therefore it follows from Lemma 5.14, Lemma \ref{Lemsubgenusone} 
and (\ref{Eqsubdash}) that 
${\rm Tsub}=\left( -3((\delta/\lambda)_{F_1})^{{\rm top}}+1/2 \right) 
+1/2+0+\left( 2K_P+(3 \delta_P/\lambda_P)+3/2+\delta_{P}^*-5/2 \right)=2K_P+\delta_{P}^*$.

The cases $C^{[4]}$ and $C^{[5]}$ are similar, which are omitted.
\qed

\bigskip

We have the following theorem, where the notations for the irreducible decompositions of 
$\wF$ 
for each type are the same as in 
Proposition \ref{SeriesEIaTh}.

\begin{prop}
\label{SeriesEIIaTh}
Let $(f,F)$ be a fiber germ in  Series E with an automorphism {\rm (IIa)}.

 {\rm (1)} \ Suppose $(f, F)$ is  type E. 
 We express
${\rm dTV}(f)={\rm dTV}|_{\wF^{(1)}_1} \cdot {\rm dTV}|_{\wF^{(2)}_1}$.
Moreover  if $(f,F)$ is of type $E_{11}$, then we have the following table.
\begin{flushleft}
\begin{small}
\begin{tabular}{|c||c|c|c|c|} \hline
${\rm dTV}$ 
&$\alpha_{6bii} \cdot \alpha_{6bii}$ 
&$\alpha_{6bii} \cdot \alpha_{6bii}^5$
&$\alpha_{6bii}^5 \cdot \alpha_{6bii}^5$ 
&$\alpha_{6bii} \cdot \alpha_{4bii}^k$ $(k=1,2)$ 
\\
\hline
${\rm Ind}$
&$L+1$
&$L$
&$L+\delta_{Q_1}-1$
&$L+1$
\\
\hline
\hline
${\rm dTV}$ 
&$\alpha_{6bii} \cdot \alpha_{4bii}^3$
&$\alpha_{6bii}^5 \cdot \alpha_{4bii}^k$ $(k=1,3)$
&$\alpha_{6bii}^5 \cdot \alpha_{4bii}^2$  
&$\alpha_{4bii} \cdot \alpha_{4bii}^k$ $(k=1,2)$
\\
\hline
${\rm Ind}$
&$L$
&$L+\delta_{Q_1}^*+(1/2)(1-k)$
&$L+1$
&$L+k-1$
\\
\hline
\hline
${\rm dTV}$
&$\alpha_{4bii} \cdot \alpha_{4bii}^3$ 
&$\alpha_{4bii}^2 \cdot \alpha_{4bii}^2$ 
&$\alpha_{4bii}^3 \cdot \alpha_{4bii}^k$  $(k=2,3)$
&$\alpha_{6bii} \cdot \alpha_{2uii}$ 
\\
\hline
${\rm Ind}$
&$L$
&$L+2$
&$L+3-k$
&$L+2$
\\
\hline
\hline
${\rm dTV}$
&$\alpha_{6bii}^5 \cdot \alpha_{2uii}$ 
&$\alpha_{4bii}^k \cdot \alpha_{2uii}$ $(k=1,2)$
&$\alpha_{4bii}^3 \cdot \alpha_{2uii}$ 
&$\alpha_{2uii} \cdot \alpha_{2uii}$ 
\\
\hline
${\rm Ind}$
&$L+1$
&$L+k+1$
&$L+1$
&$L+3$
\\
\hline
\end{tabular}
\end{small}
\end{flushleft}

If $(f,F)$ is of type $E_{10}$, then we have 

\begin{flushleft}
\begin{small}
\begin{tabular}{|c||c|c|c|c|c|} \hline
${\rm dTV}$ 
&$\alpha_{6bii} \cdot \alpha s_{2bii}$ 
&$\alpha_{6bii}^5 \cdot \alpha s_{2bii}$
&$\alpha_{4bii}^k \cdot \alpha s_{2bii}$ $(k=1,2)$
&$\alpha_{4bii}^3 \cdot \alpha s_{2bii}$ 
&$\alpha_{2uii} \cdot \alpha s_{2bii}$ 
\\
\hline
${\rm Ind}$
&$L+1$
&$L+1$
&$L+k$
&$L+1$
&$L+3$
\\
\hline
\hline
${\rm dTV}$ 
&$\alpha_{6bii} \cdot \alpha s_{2b'ii}$ 
&$\alpha_{6bii}^5 \cdot \alpha s_{2b'ii}$
&$\alpha_{4bii}^k \cdot \alpha s_{2b'ii}$ $(k=1,2)$
&$\alpha_{4bii}^3 \cdot \alpha s_{2b'ii}$ 
&$\alpha_{2uii} \cdot \alpha s_{2b'ii}$ 
\\
\hline
${\rm Ind}$
&$L+1$
&$L$
&$L+k$
&$L$
&$L+2$
\\
\hline
\end{tabular}
\end{small}
\end{flushleft}

If $(f,F)$ is of type $E_{00}$, then we have 

\begin{flushleft}
\begin{small}
\begin{tabular}{|c||c|c|c|} \hline
${\rm dTV}$ 
&$\alpha s_{2bii} \cdot \alpha s_{2bii}$ 
&$\alpha s_{2bii} \cdot \alpha s_{2b'ii}$ 
&$\alpha s_{2b'ii} \cdot \alpha s_{2b'ii}$ 
\\
\hline
${\rm Ind}$
&$L+2$
&$L+2$
&$L+1$
\\
\hline
\end{tabular}
\end{small}
\end{flushleft}

 {\rm (2)} \ Suppose $(f, F)$ is  type F.
 Since ${\rm dTV}|_{\wF^{(1)}_2}
={\rm dTV}|_{\wF^{(2)}_2}
={\bf 1/2}+1/2+((1))$ 
automatically, 
${\rm dTV}(f)$ is determined 
by  ${\rm dTV}|_{\wF^{(i)}_1}$ for $i=1,2$.
We express 
${\rm dTV}(f)={\rm dTV}|_{\wF^{(1)}_1} \cdot {\rm dTV}|_{\wF^{(2)}_1}$. 
Then we have

\begin{flushleft}
\begin{small}
\begin{tabular}{|c||c|c|c|} \hline
${\rm dTV}$ 
&$\alpha_i^* \cdot \alpha_i^*$ 
&$\alpha_i^* \cdot \alpha s_{ki}$  $(k=1,2)$
&$\alpha s_{k_1i} \cdot \alpha s_{k_2i}$ $(k_1,k_2=1,2)$
\\
\hline
${\rm Ind}$
&$L+2K_{\bP}+\delta_{P_1}^*+\delta_{P_2}^*+2$
&$L+2K_{\bP}+\delta_{P_1}^*+k+1$
&$L+2K_{\bP}+k_1+k_2$
\\
\hline
\end{tabular}
\end{small}
\end{flushleft}

{\rm (3)} \ Suppose $(f, F)$ is  type G.
Since ${\rm dTV}|_{\wF^{(2)}_2}
={\bf 1/2}+1/2+((1))$ 
automatically, we express 
${\rm dTV}(f)={\rm dTV}|_{\wF^{(1)}} \cdot {\rm dTV}|_{\wF^{(2)}_1}$. 
Then we have the following table, where $\ell=1,2$ and 
$\alpha_{bii}^{{\rm gen}}$ means any member of $[\alpha_{bii}]$ 
except for $\alpha_{2bii}$ and $\alpha_{2uii}$.

\vspace{-0.4cm}
\begin{flushleft}
\begin{small}
\begin{tabular}{|c||c|c|c|c|} \hline
${\rm dTV}$ 
&$\alpha_{bii}^{{\rm gen}} \cdot \alpha_i^*$
&$\alpha_{2bii} \cdot \alpha_i^*$
&$\alpha_{2uii} \cdot \alpha_i^*$
&$\alpha_{bii}^{{\rm gen}} \cdot \alpha s_{\ell i}$
\\
\hline
${\rm Ind}$
&$L+2K_{P}+\delta_{P}^*+1$
&$L+2K_{P}+\delta_{P}^*+2$
&$L+2K_{P}+\delta_{P}^*+3$
& $L+2K_{P}+\ell$
\\
\hline
\hline
${\rm dTV}$ 
&$\alpha_{2bii} \cdot \alpha s_{\ell i}$
&$\alpha_{2uii} \cdot \alpha s_{\ell i}$
&$\alpha s_{2bii} \cdot \alpha_i^*$, $\alpha s_{2b'ii} \cdot \alpha_i^*$
&$\alpha s_{2bii} \cdot \alpha s_{\ell i}$,  $\alpha s_{2b'ii} \cdot \alpha s_{\ell i}$
\\
\hline
${\rm Ind}$
&$L+2K_{P}+\ell+1$
&$L+2K_{P}+\ell+2$
&$L+2K_{P}+\delta_{P}^*+2$
&$L+2K_{P}+\ell+1$
\\
\hline
\end{tabular}
\end{small}
\end{flushleft}

{\rm (4)} \ Suppose $(f, F)$ is  type J.
By  expressing  
${\rm dTV}(f)={\rm dTV}|_{\wF^{(1)}} \cdot {\rm dTV}|_{\wF^{(2)}}$, 
we have the following
(where $\alpha_{bii}^{{\rm gen}}$ is the same as in (3)).

\begin{flushleft}
\begin{small}
\begin{tabular}{|c||c|c|c|c|c|} \hline
${\rm dTV}$ 
&$\alpha_{bii}^{{\rm gen}} \cdot s_{1iii}$
&$\alpha_{2bii} \cdot s_{1iii}$
&$\alpha_{2uii} \cdot s_{1iii}$ 
&$\alpha_{bii}^{{\rm gen}} \cdot s_{2iii}$
&$\alpha_{2bii} \cdot s_{2iii}$
\\
\hline
${\rm Ind}$
&$L+2$
&$L+3$
&$L+4$
&$L+1$
&$L+2$
\\
\hline
\hline
${\rm dTV}$
&$\alpha_{2uii} \cdot s_{2iii}$
&$\alpha s_{2bii} \cdot s_{1iii}$
&$\alpha s_{2bii} \cdot s_{2iii}$
&$\alpha s_{2b'ii} \cdot s_{1iii}$
&$\alpha s_{2b'ii} \cdot s_{2iii}$
\\
\hline
${\rm Ind}$
&$L+3$
&$L+3$
&$L+3$
&$L+3$
&$L+2$
\\
\hline
\end{tabular}
\end{small}
\end{flushleft}

{\rm (5)} \ Suppose $(f, F)$ is type K.
By  expressing  
${\rm dTV}(f)={\rm dTV}|_{\wF^{(1)}_1} \cdot {\rm dTV}|_{\wF^{(2)}}$ 
by the same reason as in (2) and (3), 
we have the following, where $\ell=1,2$.

\begin{flushleft}
\begin{small}
\begin{tabular}{|c||c|c|} \hline
${\rm dTV}$ 
&$\alpha_i^* \cdot s_{1iii}, \:\:\: \alpha_i^* \cdot s_{2iii}$ 
&$\alpha s_{\ell i} \cdot s_{1iii}, \:\:\: \alpha s_{\ell i} \cdot  s_{2iii}$
\\
\hline
${\rm Ind}$
&$L+2K_{P}+\delta_{P}^*+3$
&$L+2K_{P}+\ell +2$
\\
\hline
\end{tabular}
\end{small}
\end{flushleft}

{\rm (6)} \ Suppose $(f, F)$ is  type N.
Then we have the following.

\begin{flushleft}
\begin{small}
\begin{tabular}{|c||c|c|c|} \hline
${\rm dTV}$ 
&$s_{1iii} \cdot s_{1iii}$
&$s_{1iii} \cdot s_{2iii}$
&$s_{2iii} \cdot s_{2iii}$
\\
\hline
${\rm Ind}$
&$L+4$
&$L+4$
&$L+3$
\\
\hline
\end{tabular}
\end{small}
\end{flushleft}

\end{prop}

{\it Proof} \quad 
{\rm (1)} \ Suppose $f$ is  type $E_{11}$.
First, note that $K_{Q_1}=-1$ occur iff 
${\rm dTV}=\alpha_{6bii}^5 \cdot \alpha_{6bii}^5$ or 
$\alpha_{6bii}^5 \cdot \alpha_{4bii}^k$ $(k=1,3)$.
In these cases, we have $\epsilon(Q_1)=\delta_{Q_1}^*$ by 
$\cE(2/3,2/3)=\cE(2/3,1/2)=1$, and 
the local disappeared contraction (i.e. which causes by the effect of $K=-1$) 
does not occur (see Table V in \S14.1).

The other disappeared contraction (which appears even if $K \geq 0$ by the ``global"  reason) 
occur iff ${\rm dTV}|_{\wF^{(i)}}=\alpha_{6bii}$ or $\alpha_{4bii}$.
For each of these two cases, the contribution to $\sharp{\rm dcon}$ is $1$. 
See Figure XIII for  the case ${\rm dTV}|_{\wF^{(i)}}=\alpha_{6bii}$.

\begin{figure}[h]

\setlength{\unitlength}{0.60mm}
\begin{picture}(250,50)(0,0)

\put(20,30){\circle{10}}
\put(20,40){\circle{10}}
\put(20,20){\circle{10}}
\put(30,30){\circle{10}}
\put(42,30){\vector(1,0){28}}
\put(51,38){\makebox(9,9){$contrac.$}} 
\put(51,31){\makebox(9,9){$3\:times$}} 
\put(78,30){\circle{10}}

\put(18.7,28.7){\makebox(3,3){$6$}}
\put(18.7,38.7){\makebox(3,3){$1$}}
\put(18.7,18.7){\makebox(3,3){$3$}}
\put(28.7,28.7){\makebox(3,3){$2$}}
\put(76.7,28.7){\makebox(3,3){$1$}}
\put(7.3, 28.7){\makebox(3,3){$-1$}}
\put(7.3, 38.7){\makebox(3,3){$-6$}}
\put(7.3, 18.7){\makebox(3,3){$-2$}}
\put(29.7, 37.4){\makebox(3,3){$-3$}}

\begingroup
\linethickness{1.8pt}
\put(83,30){\circle{0.5}} 
\endgroup
\put(86, 28){\makebox(3,3){$P$}}

\put(120,30){\circle{10}}
\put(130,30){\circle{10}}
\put(140,30){\circle{10}}
\put(150,30){\circle{10}}
\put(120,40){\circle{10}}
\put(120,20){\circle{10}}

\put(118.7,28.7){\makebox(3,3){$6$}}
\put(118.7,38.7){\makebox(3,3){$1$}}
\put(118.7,18.7){\makebox(3,3){$3$}}
\put(128.7,28.7){\makebox(3,3){$2$}}
\put(138.7,28.7){\makebox(3,3){$2$}}
\put(148.7,28.7){\makebox(3,3){$2$}}
\put(107.3, 28.7){\makebox(3,3){$-1$}}
\put(107.3, 38.7){\makebox(3,3){$-6$}}
\put(107.3, 18.7){\makebox(3,3){$-2$}}
\put(128.8, 38){\makebox(3,3){$-4$}}
\put(138.8, 38){\makebox(3,3){$-2$}}
\put(148.8, 38){\makebox(3,3){$-2$}}

\multiput(159,30)(3.5,0){3}{\circle*{1}}
\put(170,30){\vector(1,0){28}}
\put(179,38){\makebox(9,9){$contrac.$}} 
\put(179,31){\makebox(9,9){$2\:times$}} 
\put(206,30){\circle{10}}
\put(216,30){\circle{10}}
\put(226,30){\circle{10}}
\put(236,30){\circle{10}}

\put(204.7,28.7){\makebox(3,3){$1$}}
\put(214.7,28.7){\makebox(3,3){$2$}}
\put(224.7,28.7){\makebox(3,3){$2$}}
\put(234.7,28.7){\makebox(3,3){$2$}}
\put(204.5,38.5){\makebox(3,3){$-4$}}
\put(214.5,38.5){\makebox(3,3){$-2$}}
\put(224.5,38.5){\makebox(3,3){$-2$}}
\put(234.5,38.5){\makebox(3,3){$-2$}}

\multiput(244.5,30)(3.5,0){3}{\circle*{1}}
\begingroup
\linethickness{1.8pt}
\put(211,30){\circle{0.5}} 
\endgroup
\put(210, 19){\makebox(3,3){$P'$}}

\end{picture}

\vspace{-0.9cm}
\begin{center}
(Figure XIII)
\end{center}
\begin{small}
(Comments on Figure XIII: \ The components of multiplicities 6, 3, 2 are successively 
contracted to points such that the resulting fiber has a unique component with a simple cusp at $P$.
On the right fiber, the components of multiplicities 6, 3 are 
contracted to points such that the resulting fiber is locally ``tree type",  where $P'$ is a 
point of contact of order 2.
Hence this contributes to $\sharp{\rm dcon}$ by $3-2=1$.)
\end{small}
\end{figure}

From these data, Lemma \ref{LemIIa1} and  (\ref{EqIIa1}), we obtain the desired result.
For instance, we consider the case ${\rm dTV}=\alpha_{6bii}^5 \cdot \alpha_{4bii}$.
Then we have $L_1=[[5/6+1/4+1/2]=1$, 
${\rm Tsub}(C^{[1]}, \alpha_{6bii}^5)=-1$, ${\rm Tsub}(C^{[1]}, \alpha_{4bii})=0$, 
$\epsilon(Q_1)=\delta_{Q_1}^*$ and $\sharp{\rm dcon}=1$. 
Hence ${\rm Ind}=L+\delta_{Q_1}^*$.
The other cases are similar.

If  $f$ is of type $E_{10}$, the assertion similarly follows from 
(\ref{EqIIa1}) and Lemma \ref{LemIIa1}.
For instance we consider the case 
${\rm dTV}=\alpha_{6bii} \cdot \alpha s_{2bii}$.
From Lemma 5.14, we have $L_1=[[1/6+1/2+1/2]=1$.
Moreover ${\rm Tsub}(C^{[1]}, \alpha_{6bii})=0$, ${\rm Tsub}(C^{[2]}, \alpha s_{2bii})=0$, 
$\epsilon(Q_1)=0$ and $\sharp{\rm dcon}=1$. 
Hence we have ${\rm Ind}=L+1$.
The other cases are similar.

In the case where $f$ is of type $E_{00}$, the discussions is similar as above, which is omitted.

{\rm (2)} \
For instance, assume $f$ is of type $F_{10}$ with ${\rm dTV}|_{\wF^{(2)}_1}=\alpha s_{2i}$.
We have $L_1=[[1/2+1/2+1/2]=1$ by Lemma 5.14,  
${\rm Tsub}(\wF^{[1]})=2K_{P_1}+\delta_{P_1}^*$ and ${\rm Tsub}(\wF^{[2]})=2K_{P_2}+1$ 
by Lemma \ref{LemIIa1}.
Since $\epsilon(Q_1)=\sharp{\rm dcon}=0$ is clear, we obtain 
${\rm Ind}=L+2K_{P_1}+\delta_{P_1}^*+2K_{P_1}+2$ by (\ref{EqIIa1}).
The other cases are similar.

{\rm (3)} \
For instance, assume $f$ is of type $G_{10}$ with ${\rm dTV}|_{\wF^{(2)}_2}=\alpha s_{\ell i}$ 
and ${\rm dTV}|_{\wF^{(1)}}=\alpha^{{\rm gen}}_{bii}$, i.e. one of $\alpha_{6bii}^5, 
\alpha_{4bii}^3, \alpha_{4bii}, \alpha_{6bii}$.
From Lemmata \ref{LemIIa1} and 5.14, we have 
${\rm Tsub}(\wF^{[2]})=2K_{P}+\ell-1$ and $L_1=1$.
Moreover, if ${\rm dTV}|_{\wF^{(1)}}=\alpha_{6bii}^5$ or $\alpha_{4bii}^3$, 
then we have ${\rm Tsub}(\wF^{[1]})=-1$ and $\sharp{\rm dcon}=0$.
If ${\rm dTV}|_{\wF^{(1)}}=\alpha_{6bii}$ or $\alpha_{4bii}$, 
then we have ${\rm Tsub}(\wF^{[1]})=0$ and $\sharp{\rm dcon}=1$.
Since $\epsilon(Q_1)=0$ is clear, we obtain 
${\rm Ind}=L+2K_{P}+\ell$ by (\ref{EqIIa1}).
The other cases are similar.

{\rm (4)} \ For instance, assume $f$ is of type $J_{0}$ with 
${\rm dTV}|_{\wF^{(1)}}=\alpha s_{2b'ii}$ 
and ${\rm dTV}|_{\wF^{(2)}}=s_{1iii}$.
From Lemmata \ref{LemIIa1} and 5.14, we have 
${\rm Tsub}(\wF^{[1]})=-1$,  ${\rm Tsub}(\wF^{[12})=1$ and $L_1=[[0+1/2+1/2]=0$.
Since $\epsilon(Q_1)=\sharp{\rm dcon}=0$ is clear, we obtain 
${\rm Ind}=L+3$ by (\ref{EqIIa1}).
The other cases are similar.

The discussions for {\rm (5)} and {\rm (6)} are similar as above by using 
 (\ref{EqIIa1}), Lemmata \ref{LemIIa1} and 5.14, which are 
 omitted.
 \qed
 
 \begin{remark}
 \label{RemE(IIa)}
 {\bf (An extension of Ishizaka's chirality for the screw number)} 
 
 With respect to hyperelliptic degenerations 
 of Series E ${\rm (IIa)}$, Ishizaka \cite[Th.1.8]{I2004} 
 discovered the chirality (i.e. a property 
 to be even or odd) for the integral part $K_Q$ of screw number ${\bf s}_Q$ at $Q=Q_i$ ($i=1,2$).
 Here we also show the similar properties for mixed degenerations of these types.
 
 Let $e_i$ be the generator of the torsion sheaf $\tau_{Q_i}$.
 Then $\ww:=e_1-e_2 \in \tau_{Q_1} \oplus \tau_{Q_2} \subset H^0(\wF, \omega_{\wF} \otimes \Omega_{\wF}^1)$ 
 is an $\cH$-vertical vector (see \S3.2).
 We choose a system of local coordinates $(z_1, \cdots, z_6)$ at the origin of the Kuranishi space $\bB$ 
 of $\wF$ such that $z_6$ corresponds to  the dual vector of $\ww$, and express the 6-th projection 
 of the image of the lifted moduli map $\wJ_f: \wDelta \rightarrow \bB$ by 
 $z_6=cu^n$, where $c$ is a unit with respect to a parameter $u$ of $\wDelta$.
 Then the integer $n$ can be expressed by two ways as follows.
 First by Lemma 5.18, we have
 \begin{equation}
 \label{ChiralityPre1}
 n=Nd_H(f)=N \left( \left. \left\{ \left( \frac{\delta}{\lambda} \right)_{\wF_1}^{{\rm top}} 
 +\left( \frac{\delta}{\lambda} \right)_{\wF_2}^{{\rm top}} +\frac{1}{2} \right. \right\rangle +L \right).
 \end{equation}
 On the other hand, it follows from \cite[(6.21)]{AM} that 
 \begin{equation}
 \label{ChiralityPre2}
 n=\frac{N}{2} \cdot |\bs_Q|=\frac{N}{2} \left( \frac{\delta_Q^{(1)}}{\lambda_Q^{(1)}}
 +\frac{\delta_Q^{(2)}}{\lambda_Q^{(2)}}+\bK_Q \right).
 \end{equation}
 Thus by (\ref{ChiralityPre1}) and (\ref{ChiralityPre2}), we obtain
  \begin{equation}
 \label{Chirality}
 \bK_Q=2L+ \epsilon, \:\:\:{\rm where} \:\:\: 
 \epsilon=2\left( \left. \left\{ \left( \frac{\delta}{\lambda} \right)_{\wF_1}^{{\rm top}} 
 +\left( \frac{\delta}{\lambda} \right)_{\wF_2}^{{\rm top}} +\frac{1}{2} \right. \right\rangle \right)
 -\frac{\delta_Q^{(1)}}{\lambda_Q^{(1)}}-\frac{\delta_Q^{(2)}}{\lambda_Q^{(2)}}.
 \end{equation}
 The chirality of the integer $\epsilon$ induces the chirality of $\bK_Q$.
 
 For example, we consider the case ${\rm E_{11}}$, dTV$=\alpha_{6bii}^5 \cdot \alpha_{6bii}^5$.
 Since $(\delta/\lambda)_{F^{(i)}}^{{\rm top}}=5/6$ and $\delta_Q^{(i)}/\lambda_Q^{(i)}=2/3$ 
 for $i=1,2$, we have $\bK_Q=2L-1$, i.e. $\bK_Q$ should be odd.
 Moreover, if $L=0$, then $\delta_Q^*=1$, and so ${\rm Ind}=0$.
 The other cases are similar.
 \end{remark}


\subsubsection{The case (Ib)}
\label{case Ib}

We consider the case (Ib). 
Then $\wF^{(1)}$ and $\wF^{(2)}$ have the same orbit, and we choose  $\wF^{(1)}$ as its representative.
Since the nodes $Q_1$ and $Q_2$ are amphidrome with the same co-valency 
by \S \ref{subsec4prep} (C), we have 
$c(Q_1)+c(Q_2)=2(\lambda_{Q_1}/\delta_{Q_1}-2)$ from (\ref{cnsa}).
We set $L_2=[[\lambda_{Q_1}/\delta_{Q_1}]$, 
i.e. if $\lambda_{Q_1}/\delta_{Q_1} \not= 0$ then $L_2=0$, and 
if $\lambda_{Q_1}/\delta_{Q_1} = 0$ then $L_2=-1$. 
From Lemma 5.15, we have 
$d_{H}=L-L_2+\lambda_{Q_1}/\delta_{Q_1}$.
Moreover, since $K_{Q_1} \geq 0$ and $\mu_0^2$ fixes each $Q_i$ $(i=1,2)$, 
any local and global disappeared contraction never occur, i.e. $\sharp{\rm dcon}=0$.
(Compare with the discussion in the proof of Proposition \ref{SeriesEIIaTh} (1).)
Therefore it follows from  (\ref{Eqcontri}) that 
\begin{equation}
\label{EqIb1}
{\rm Ind}=L-L_2+{\rm Tsub}(\wF^{(1)})+1, 
\end{equation}
where the total sub-contribution ${\rm Tsub}(\wF^{(1)})$ 
with respect to (Ib) coincides with the one with respect to (Ia) given by 
(\ref{EqIa2}), i.e. 
${\rm Tsub}(\wF^{(1)})=
{\rm Sub}(\wF^{(1)})+ 3 (\delta_{Q_1}/\lambda_{Q_1})+c_{\wF^{(1)}}$.
Therefore we also could use the table in Lemma \ref{LemIa1} for the equation 
(\ref{EqIb1}).

\begin{prop}
\label{SeriesEIbTh}
Let $(f,F)$ be a fiber germ in  Series E with an automorphism  {\rm (Ib)}.

 {\rm (1)} \ Suppose $(f, F)$ is  type E. 
By expressing ${\rm dTV}(f)={\rm dTV}|_{\wF^{(1)}}$, 
we have the following, 
where $\alpha_{aii}^{{\rm gen}}$ means any member  of $[\alpha_{aii}]$ 
except for $\alpha_{1aii}$. 
\begin{flushleft}
\begin{small}
\begin{tabular}{|c||c|c|c|} \hline
${\rm dTV}$ 
&$\alpha_{aii}^{{\rm gen}}$
&$\alpha_{1aii}$
&$\alpha s_{\ell aii}$ $(\ell=1,2)$
\\
\hline
${\rm Ind}$
&$L+1$
&$L+2$
&$L+1$
\\
\hline
\end{tabular}
\end{small}
\end{flushleft}

 {\rm (2)} \ Suppose $(f, F)$ is type F. 
Since $\wF^{(1)}_2$ has trivial stabilizer,  
we express ${\rm dTV}(f)={\rm dTV}|_{\wF^{(1)}_1}$.
Then we have the following, 
where $\alpha_{ii}^{*}$ means any member  of \S \ref{subsec4prep} (C) (1). 
\begin{flushleft}
\begin{small}
\begin{tabular}{|c||c|c|c|} \hline
${\rm dTV}$ 
&$\alpha_i^*$ 
&$\alpha s_{1i}$ 
&$\alpha s_{2i}$ 
\\
\hline
${\rm Ind}$
&$L+2K_{P_1}+2$
&$L+2K_{P_1}+2$
&$L+2K_{P_1}+3$
\\
\hline
\end{tabular}
\end{small}
\end{flushleft}

 {\rm (3)} \ Suppose $(f, F)$ is of type N. 
 Then we have the following table.
 \begin{flushleft}
\begin{small}
\begin{tabular}{|c||c|c|} \hline
${\rm dTV}$ 
&$s_{1iii}$ 
&$s_{2iii}$ 
\\
\hline
${\rm Ind}$
&$L+2$
&$L+1$
\\
\hline
\end{tabular}
\end{small}
\end{flushleft}

 \end{prop}
 
 \medskip
 
 {\it Proof} \quad The assertions easily follows from (\ref{EqIb1}) and Lemma \ref{LemIa1}.
 \qed
 

\subsubsection{The case (IIb)}
\label{case IIb}

We consider the case (IIb). 
We choose  $\wF^{(1)}$ as the representative of its orbit.
Since the nodes $Q_1$ and $Q_2$ have the same co-valency as the both-sided ones 
of a non-amphidrome annulus, we have 
$c_{Q_1}=2\delta_{Q_1}/\lambda_{Q_1}+\epsilon(Q_1)-5/2$ by (\ref{cnsna}).  
By setting 
$L_3=[[\lambda_{Q_1}/\delta_{Q_1}+1/2]$, 
we have $d_{H}=L-L_3+\lambda_{Q_1}/\delta_{Q_1}+1/2$ 
by Lemma 5.15.
Therefore we obtain 
\begin{equation}
\label{EqIIb1}
{\rm Ind}=L-L_3+{\rm Tsub}(\wF^{(1)})+\epsilon(Q_1)+3-\sharp{\rm dcon}
\end{equation}
from  (\ref{Eqcontri}), where ${\rm Tsub}(\wF^{(1)})=
{\rm Sub}(\wF^{(1)})+ 3 (\delta_{Q_1}/\lambda_{Q_1})+c_{\wF^{(1)}}$ which is 
the same as (\ref{EqIa2}).
Therefore we also could use the table in Lemma \ref{LemIa1} for the equation 
(\ref{EqIIb1}).

\begin{prop}
\label{SeriesEIIbTh}
Let $(f,F)$ be a fiber germ in  Series E with an automorphism  {\rm (IIb)}.

 {\rm (1)} \ Suppose $(f, F)$ is  type E. 
 By expressing ${\rm dTV}(f)={\rm dTV}|_{\wF^{(1)}}$, 
we have the following, where 
$\alpha_{aii}^{{\rm genII}}$ means 
any member of $[\alpha_{aii}]$ except for 
$\alpha_{4aii}^3$, $\alpha_{3aii}^2$ (as in Th.~\ref{SeriesEIaTh}(4)).
\begin{flushleft}
\begin{small}
\begin{tabular}{|c||c|c|c|c|c|} \hline
${\rm dTV}$ 
&$\alpha_{4aii}^3$
&$\alpha_{3aii}^2$ 
&$\alpha_{aii}^{{\rm genII}}$  
&$\alpha s_{1aii}$ 
&$\alpha s_{2aii}$
\\
\hline
${\rm Ind}$
&$L+\delta_{Q_1}^*+2$
&$L+\delta_{Q_1}^*+2$
&$L+3$
&$L+3$
&$L+4$
\\
\hline
\end{tabular}
\end{small}
\end{flushleft}

 {\rm (2)} \ Suppose $(f, F)$ is  type F. 
 Since ${\rm dTV}|_{\wF^{(i)}_2}$ is trivial, 
we express 
${\rm dTV}(f)={\rm dTV}|_{\wF^{(1)}_1}$. 
Then we have the following table.
\begin{flushleft}
\begin{small}
\begin{tabular}{|c||c|c|c|} \hline
${\rm dTV}$ 
&$\alpha_i^*$ 
&$\alpha s_{1i}$ 
&$\alpha s_{2i}$ 
\\
\hline
${\rm Ind}$
&$L+2K_{P_1}+3$
&$L+2K_{P_1}+3$
&$L+2K_{P_1}+4$
\\
\hline
\end{tabular}
\end{small}
\end{flushleft}

 {\rm (3)} \ Suppose $(f, F)$ is  type N. 
  By expressing ${\rm dTV}(f)={\rm dTV}|_{\wF^{(1)}}$, 
we have 
\begin{flushleft}
\begin{small}
\begin{tabular}{|c||c|c|} \hline
${\rm dTV}$ 
&$s_{1iii}$ 
&$s_{2iii}$ 
\\
\hline
${\rm Ind}$
&$L+3$
&$L+3$
\\
\hline
\end{tabular}
\end{small}
\end{flushleft}

\end{prop}

{\it Proof} \quad 
{\rm (1)} \ 
Assume $f$ is of type $E_{11}$.
We have ${\rm Tsub}(\wF^{(1)})={\rm Tsub}(C^{[1]})=0$ by Lemma \ref{LemIa1}.
If ${\rm dTV}=\alpha_{4aii}^3$ or $\alpha_{3aii}^2$, then $L_3=1$. 
Otherwise $L_3=0$.
Since $\cE(3/4,3/4)=\cE(2/3,2/3)=1$ by Table V, we have $\epsilon(Q_1)=\delta_{Q_1}^*$.
Local and global disappeared contraction never occur in any case.
Thus we obtain the assertion by (\ref{EqIIb1}).

Assume $f$ is of type $E_{00}$.
If ${\rm dTV}=s_{\ell aii}$ \ ($\ell=1,2$), then we similarly have 
${\rm Tsub}(\wF^{(1)})=\ell-1$ and $L_3=\epsilon(Q_1)=\sharp{\rm dcon}=0$.
Hence we obtain the assertion by (\ref{EqIIb1}).

{\rm (2)} \ If $f$ is of type $F_{11}$, then 
${\rm Tsub}(\wF^{(1)})={\rm Tsub}(C^{[3]})=2K_{P_1}$ by Lemma \ref{LemIa1}.
If $f$ is of type $F_{00}$ with ${\rm dTV}=\alpha s_{\ell i}$  ($\ell=1,2$), 
then ${\rm Tsub}(\wF^{(1)})={\rm Tsub}(C^{[4})=2K_{P_1}+\ell -1$.
We have $L_3=\epsilon(Q_1)=\sharp{\rm dcon}=0$ for any case.
Hence the assertion follows from (\ref{EqIIb1}).

{\rm (3)} \ Since ${\rm Tsub}(\wF^{(1)})=L_3=\epsilon(Q_1)=\sharp{\rm dcon}=0$ 
for both two cases, we have the assertion from (\ref{EqIIb1}).
\qed


\subsection{Germs of series ${\overline H}$}
\label{subsec4E}

In this subsection, we determine ${\rm Ind}(f,F)$ for a germ $(f,F)$ 
 of types
$H_{i}$, $I_{i}$ or $O$  
($i=0, 1$) given in \S \ref{ADG}, say series 
${\overline H}$ in total.
Then $\wF$ 
has  a decomposition $\wF=\sum_{i=1}^2 \wF^{(i)}$ with 
$\wF^{(1)} \cap \wF^{(2)} = \{ Q_1, Q_2, Q_3 \}$ so that 
$(\wF^{(2)}, Q_1, Q_2, Q_3)$ is a three-pointed nonsingular rational curve 
and $(\wF^{(1)}, Q_1, Q_2, Q_3)$ is as follows: 

 (type $H_i$) \ $\wF^{(1)}$ is a smooth elliptic curve ($i=1$) or 
a nodal  elliptic curve ($i=0$).

(type $I_i$) \ $\wF^{(1)}$ has an irreducible decomposition 
$\wF^{(11)} \cup \wF^{(12)}$ with a separated node $P=\wF^{(11)} \cap \wF^{(12)}$ 
such that 
$\wF^{(11)}$ is a smooth elliptic curve ($i=1$) or 
a nodal  elliptic curve ($i=0$), 
$\wF^{(12)}$ is a nonsingular rational curve and $Q_j$ ($j=1,2,3$) sits on $\wF^{(12)}$.

 (type $O$) \ $\wF^{(1)}$ has an irreducible decomposition 
$\wF^{(11)} \cup \wF^{(12)} \cup \wF^{(13)}$ with $\wF^{(11)} \cap \wF^{(12)}=Q_4$, 
 $\wF^{(12)} \cap \wF^{(13)}=Q_5$, $\wF^{(13)} \cap \wF^{(11)}=Q_6$ 
such that 
$\wF^{(1j)}$ is a smooth rational  curve  
and $Q_j$  sits on $\wF^{(1j)}$ for $j=1,2,3$.

The data of $\mu_f$ are classified by Lemma \ref{LemADG} and 
\cite[Prop.~3.8]{AI}. 
All germs of series H are non-mixed, i.e. $d_H(f,F)=0$.

\begin{prop}
\label{SeriesHTh}
For germs ($f,F$) in the series H, ${\rm Ind}(f,F)$ are given as follows.

{\rm (1)} If $(f, F)$ is of type $H_1$, 
we could express the necessary data of $\mu_f$ by ${\rm Aut(graph \:\wF)}$ and 
$dTV(F^{(1)})$ in the list of $[\alpha_{iii}]$.
If $(f, F)$ is of type $H_0$, then ${\rm Ind}(f,F)$ 
is uniquely determined for any  member of $[\alpha s_{iii}]$.
We have
\begin{flushleft}
\begin{small}
\begin{tabular}{|c||c|c|c|c|} \hline
$\mu_f$
&${\rm Id}; \: \alpha_{aiii}^*$
&${\rm II(0,1)}; \: \alpha_{6biii}^5,\: \alpha_{4biii}^3$ 
&${\rm II(0,1)}; \: \alpha_{6biii}$ 
&${\rm II(0,1)};\: \alpha_{4biii}, \:\alpha_{2biii}$
\\
\hline
\hline
${\rm Ind}$
&$0$
&$\delta_{Q_3}^*$
&$1$
&$0$
\\
\hline
\hline
$\mu_f$
&${\rm III(0,1)};\: \alpha_{6ciii}^5, \:\alpha_{3ciii}^2$
&${\rm III(0,1)};\: \alpha_{6ciii}, \:\alpha_{3uiii}$
&${\rm III(0,1)};\: \alpha_{3ciii}$
&$\alpha s_{iii}^*$
\\
\hline
${\rm Ind}$
&$0$
&$2$
&$1$
&$0$
\\
\hline
\end{tabular}
\end{small}
\end{flushleft}

{\rm (2)}  Assume $(f, F)$ is of type $I_1$.
If ${\rm Aut(graph \:\wF)}={\rm Id}$ or ${\rm II(0,1)}$, 
then ${\rm Ind}(f,F)$ is independent from dTV's.
If ${\rm Aut(graph \:\wF)}={\rm III(0,1)}$, 
it is determined whether $dTV(F^{(12)})$ is 
$s_{3iiii}$ or $s_{3iiii}^2$. We have
\begin{flushleft}
\begin{small}
\begin{tabular}{|c||c|c|c|c|} \hline
$\mu_f$
&${\rm Id}$ 
&${\rm II(0,1)}$ 
&${\rm III(0,1)}; \:s_{3iiii}^2$ 
&${\rm III(0,1)}; \:s_{3iii}$
\\
\hline
${\rm Ind}$
&$2K_P$
&$2K_P+1+\delta_{P}^*$
&$2K_P+1+\delta_{P}^*$
&$2K_P+2\delta_{P}^*$
\\
\hline
\end{tabular}
\end{small}
\end{flushleft}

 Assume $(f, F)$ is type $I_0$.
If ${\rm Aut(graph \:\wF)}={\rm Id}$ or ${\rm II(0,1)}$, 
then ${\rm Ind}(f,F)$ is determined determined 
whether $dTV(F^{(11)})$ is $\alpha s_{1i}$ or $\alpha s_{2i}$.
If ${\rm Aut(graph \:\wF)}={\rm III(0,1)}$, 
it is determined whether $dTV(F^{(12)})$ is 
$s_{3iiii}$ or $s_{3iiii}^2$. We have
\begin{flushleft}
\begin{small}
\begin{tabular}{|c||c|c|c|c|} \hline
$\mu_f$
&${\rm Id}$, ${\rm II(0,1)}$; \:$\alpha s_{1i}$
&${\rm Id}$, ${\rm II(0,1)}$; \:$\alpha s_{2i}$
&${\rm III(0,1)}; \:s_{3iiii}^2$ 
&${\rm III(0,1)}; \:s_{3iiii}$
\\
\hline
${\rm Ind}$
&$2K_P$
&$2K_P+1$
&$2K_P+2+\delta_{P}^*$
&$2K_P+1+2\delta_{P}^*$
\\
\hline
\end{tabular}
\end{small}
\end{flushleft}

{\rm (3)}  If $(f, F)$ is of type $O$, 
then ${\rm Ind}(f,F)$ is determined by ${\rm Aut(grapf \:\wF)}$ as follows.
\begin{flushleft}
\begin{small}
\begin{tabular}{|c||c|c|c|c|c|} \hline
$\mu_f$
&${\rm Id}$ 
&${\rm II(1,10)}$ 
&${\rm II(2,6)}$ 
&${\rm III(1,2)}$
&${\rm IV(1,3)}$
\\
\hline
\hline
${\rm Ind}$
&$0$
&$1$
&$3$
&$2$
&$4$
\\
\hline
\end{tabular}
\end{small}
\end{flushleft}

\end{prop}

{\it Proof} \quad 
(1) \ Assume $(f, F)$ is  type $H_1$.
It follows from (\ref{Eqcontri}) that 
\begin{equation}
\label{EqH1}
{\rm Ind}={\rm sub}(\of_1)+{\rm sub}(\of_2)+c_{NS}^{NA}+5-\sharp{\rm dcon}.
\end{equation}
We substitute the suitable values to (\ref{EqH1}) by this order in the following way.
Here we choose a reasonable representative of the orbits of nodes in the case where 
${\rm Aut(grapf \:\wF)}={\rm II(0,1)}, {\rm III(0,1)}$.

If ${\rm Aut(grapf \:\wF)}={\rm Id}$, then 
${\rm Ind}=-3\delta^{(1)}/\lambda^{(1)}+5/2+3(\delta^{(1)}/\lambda^{(1)}-5/2)+5-0=0$.

If ${\rm Aut(grapf \:\wF)}={\rm II(0,1)}$, we calculate it for each dTV  of $[\alpha_{biii}]$.
For instance, in the case where  $\alpha_{6biii}^5={\bf 5/6}+{\bf 2/3}+1/2$, we have 
${\rm Ind}=-3 \cdot 5/6+(5/2-2)+(2/3+0-5/2)+\left( 5/6+1/2+\cE(5/6,1/2)\delta_{Q_3}^*
+5-0 \right)=\delta_{Q_3}^*$.
We omit the other cases.

If ${\rm Aut(grapf \:\wF)}={\rm III(0,1)}$, for instance, we consider the case 
$\alpha_{6ciii}^5=5/6+2/3+{\bf 1/2}$.
Then we have 
${\rm Ind}=-3 \cdot 1/6+(5/2-3)+(1/2+0-5/2)+5-0=2$.
We omit the cases of other members in $[\alpha_{ciii}]$.

Assume $(f, F)$ is  type $H_0$, and consider the case ${\rm Aut(grapf \:\wF)}={\rm II(0,1)}$.
Since ${\rm dTV}(\wF^{(2)})={\bf 1/2}+1/2+((1))$ and another node $Q_4$ on $\wF^{(2)}$ 
is amphidrome, we have 
$
{\rm Ind}={\rm sub}(\of_1')+{\rm sub}(\of_2')+c_{NS}^{NA}(Q_1)+
c_{NS}^{NA}(Q_3)+c_{NS}^{NA}(Q_4)+
5-\sharp{\rm dcon}
=(5/2-2)+(5/2-2)+2(0+0-5/2)+(1-2)+5-0=0$.
We omit the cases ${\rm Aut(grapf \:\wF)}={\rm Id}, \:{\rm III(0,1)}$.

(2) \ Assume $(f, F)$ is  type $I_1$.
It follows from (\ref{Eqcontri}) that 
\begin{equation}
\label{EqH2}
{\rm Ind}=\sum_{i=1}^3{\rm sub}(\of_i)+c_{S}^{NA}(P)+
\sum_{i=1}^r c_{NS}^{NA}(Q_i)+5-\sharp{\rm dcon}
\end{equation}
where $r=3,2,1$ correspond to ${\rm Aut(grapf \:\wF)}
={\rm Id}, \:{\rm II(0,1)},\: {\rm III(0,1)}$ respectively.
We substitute the suitable values to (\ref{EqH2}) by this order. 

If ${\rm Aut(grapf \:\wF)}={\rm Id}$, then 
${\rm Ind}=-3\delta^{(1)}_P/\lambda^{(1)}_P+5/2+5/2+(2K_P+
3\delta^{(1)}_P/\lambda^{(1)}_P+0-5/2)+(0+0-5/2)+5-0=2K_P$.

If ${\rm Aut(grapf \:\wF)}={\rm II(0,1)}$, then 
${\rm Ind}=-3\delta^{(1)}_P/\lambda^{(1)}_P+1/2+1/2+
\big( 2K_P+
3\delta^{(1)}_P/\lambda^{(1)}_P
+3/2+\cE(\delta^{(1)}_P/\lambda^{(1)}_P,1/2)\delta_{P}^*-5/2 \big)
+(0+0-5/2)+(1/2+1/2-5/2)+5-0=2K_P+1+\delta_{P}^*$.

If ${\rm Aut(grapf \:\wF)}={\rm III(0,1)}$ and $dTV(F^{(12)})={\rm (d2)}$, then 
${\rm Ind}=-3\delta^{(1)}_P/\lambda^{(1)}_P+(-1/2)+(-1/2)+
\big( 2K_P+3\delta^{(1)}_P/\lambda^{(1)}_P+3\cdot 1/3
+\cE(\delta^{(1)}_P/\lambda^{(1)}_P,1/3)\delta_{P}^*-5/2 \big)
+(0+0-5/2)+5-0=2K_P+2\delta_{P}^*$.
The case where $dTV(F^{(12)})={\rm (d1)}$ is similar.

Assume $(f, F)$ is of type $I_0$, and consider the case where 
${\rm Aut(grapf \:\wF)}={\rm II(0,1)}$ and 
${\rm dTV}(F^{(11)})=\alpha s_{2i}={\bf 1/2}+1/2+((1))$.
Since another node $Q_4$ on $\wF^{(11)}$ is amphidrome, we have 
${\rm Ind}=\sum_{i=1}^3 {\rm sub}(\of_i)+c_{S}^{NA}(P)+c_{NS}^{NA}(Q_1)+
c_{NS}^{NA}(Q_3)+c_{NS}^{A}(Q_4)+
5-\sharp{\rm dcon}
=3 \cdot 1/2+
\big( 2K_P+3\cdot 1/2+3\cdot 1/2-5/2 \big)+
2 \cdot (0+0-5/2)+(1-2)+5-0=2K_{P}+1$.
We omit the other cases.

Assume $(f, F)$ is  type $O$.
For instance, we consider the case where 
${\rm Aut(grapf \:\wF)}={\rm II(2,6)}$.
We have 2-orbits of components with trivial total valency,
2-orbits of non-separated non-amphidrome nodes with trivial covalency of both sides,
and  2-orbits of non-separated amphidrome nodes with $2\pi$-twist.
Thus we have 
${\rm Ind}=2 \cdot 5/2+2(0+0-5/2)+2(1-2)+5-0=3$.
 The other cases are similar.
\qed


\subsection{Germs of series ${\overline L}$}
\label{subsec4L}

In this subsection, we determine ${\rm Ind}(f,F)$ for a germ $(f,F)$ of 
series ${\overline L}$, i.e. of types
$L$ or $M$ in \S \ref{ADG}.
Then $\wF$ 
has  a decomposition $\wF=\sum_{i=1}^2 \wF^{(i)}$ with 
$\wF^{(1)} \cap \wF^{(2)} = \{ Q_1, Q_2, Q_3, Q_4 \}$ so that 
$(\wF^{(2)}, Q_1, Q_2, Q_3, Q_4)$ is a four-pointed nonsingular rational curve 
and $(\wF^{(1)}, Q_1, Q_2, Q_3, Q_4)$ is as follows: 

 (type $L$) \ $\wF^{(1)}$ is a smooth rational curve,

(type $M$) \ $\wF^{(1)}$ has two  irreducible rational components 
$\wF^{(11)}$ and $\wF^{(12)}$ which intersect at a points
$Q_5=\wF^{(11)} \cap \wF^{(12)}$ 
and $Q_1, Q_2$ (resp.~$Q_3, Q_4$) sit on $\wF^{(11)}$ (resp.~$\wF^{(12)}$).

The data of $\mu_f$ are classified by \cite[Prop.~3.8]{AI}.  
Any germ of type L is mixed, i.e. $d_H(f,F) > 0$, while 
any germ of type M is non-mixed, i.e. $d_H(f,F) =0$.
Then ${\rm Ind}(f,F)$ is determined  by ${\rm Aut(graph \:\wF)}$ 
in the following way.

\begin{prop}
\label{ThSeriesL}

If $(f, F)$ is of type $L$, then we have
\begin{flushleft}
\begin{small}
\begin{tabular}{|c||c|c|c|c|c|} \hline
$\mu_f$
&${\rm Id},{\rm II(0,1)},{\rm II(1,5)},{\rm VI(1,1)}$
&${\rm II(0,2)},{\rm II(1,7)}$ 
&${\rm III(0,1)}$
&${\rm IV(0,1)}$
&${\rm II(1,8)},{\rm IV(1,1)}$
\\
\hline
\hline
${\rm Ind}$
&$L+1$
&$L+2$
&$L+1+\delta_{Q_4}^*$
&$L$
&$L+4$
\\
\hline
\end{tabular}
\end{small}
\end{flushleft}

If $(f, F)$ is of type $M$, then we have
\begin{flushleft}
\begin{small}
\begin{tabular}{|c||c|c|c|c|c|} \hline
$\mu_f$
&${\rm Id}$
&${\rm II(0,1)}$ 
&${\rm II(0,2)}$
&${\rm II(1,9)}$
&${\rm IV(1,2)}$
\\
\hline
\hline
${\rm Ind}$
&$0$
&$0$
&$0$
&$2$
&$0$
\\
\hline
\end{tabular}
\end{small}
\end{flushleft}

\end{prop}

\medskip

{\it Proof} \qquad 
Assume ${\rm Ind}(f,F)$ is  type L.
For instance, we consider the case where 
${\rm Aut(graph \:\wF)}={\rm III(0,1)}$, i.e. 
$\mu_f$ cyclically permutes ($Q_1, Q_2, Q_3$) and we choose 
$Q_1$ as a representative of this orbit.
Then  ${\rm dTV}(F^{(i)})$ ($i=1,2$) $\alpha_{3iiii}^2={\bf 2/3}+1/3+{\bf 1}$ or 
$\alpha_{3iiii}={\bf 1/3}+2/3+{\bf 1}$.
We consider the former case.
Since $\{ d_H \rangle =2/3$
by Proposition 5.21, we have 
${\rm Ind}=d_H+\sum_{i=1}^2 {\rm sub}(\of_i)+c_{NS}^{NA}(Q_1)
+c_{NS}^{NA}(Q_4)+5-\sharp{\rm dcon}
=2/3+L+2(5/2-3)+(0+0-5/2)+\left( 2/3+2/3-5/2+\cE(2/3,2/3)\delta_{Q_4}^* \right)
+5-0
=L+1+\delta_{Q_4}^*$.
The latter case is similar.

We consider the case where ${\rm Aut(graph \:\wF)}={\rm VI(1,1)}$, i.e. 
$\mu_f$ permute ($\wF^{(1)}, \wF^{(2)}$), 
($Q_1, -Q_2, Q_3, -Q_1, Q_2, -Q_3$) (see  ($s_{6L}$) in \S5.8).
We have ${\rm dTV}(\wF^{(i)})={\bf 2/3}+1/3$, or ${\bf 1/3}+2/3$.
We consider the former case.
It follows from Proposition 5.21 that 
${\rm Ind}=d_H+{\rm sub}(\of_1)+c_{NS}^{A}(Q_1)
+c_{NS}^{A}(Q_4)+5-\sharp{\rm dcon}
=5/6+L+(5/2-3)+(1-2)+(2/3-2)+5-0=L+3$.
The latter case is similar.
We omit the other cases for type L.

Next we assume that ${\rm Ind}(f,F)$ is  type M.
For instance, we consider the case where 
${\rm Aut(graph \:\wF)}={\rm II(1,9)}$, i.e. $\mu_f$ permute 
($\wF^{(11)}, \wF^{(12)}$), ($Q_1, Q_3$), ($Q_2, Q_4$) and ($Q_5, -Q_5$).
By choosing $\wF^{(11)}$, $Q_1$ and $Q_3$ as representatives of the orbits, we have 
${\rm Ind}={\rm sub}(\of_{11})+{\rm sub}(\of_{2})+c_{NS}^{NA}(Q_1)+c_{NS}^{NA}(Q_3)
+c_{NS}^{A}(Q_5)+5-\sharp{\rm dcon}
=(5/2-2)+5/2+(0+0-5/2)+(0+0-5/2)+(1-2)+5-0=2$.
We also omit the other cases for type M.
\qed

\section{Main theorems in Part II and their implications}
\label{MT}
By summarizing the results in the previous sections, 
we classify all the non-hyperelliptic fiber germs of genus 3 via their 
Castelnuovo-Horikawa indices including their existence, which are the main 
results of the present paper.
At the same time, we present several consequences induced from them.

\begin{theorem}
\label{MT1}
Let $(f, F)$ be a nonhyperelliptic fiber germ of genus 3, and 
$L=[[d_H(f, F)]$ be the lower integral part of its hyperelliptic degree.
Let $\overline{\cA}_{{\rm sep}}$ be the set of orbits of separated annuli with respect to the 
monodromy map $\mu_f$, and 
$K=\sum_{\cA \in \overline{\cA}_{{\rm sep}}}\bK(\cA)$ be the summation of the 
proper integral part of the absolute value of the screw number $\bs(\cA)$.

Then there exists an integer $\cI_0(f, F)$ which is 
uniquely determined by Nielsen-Matsumoto-Montesios'  data for $\mu_f$  
such that the Castelnuovo-Horikawa index is given by
\begin{equation}
\label{Eqmain}
{\rm Ind}(f,F)=\cI_0(f, F)+L+2K.
\end{equation}
More precisely, we have the following:

{\rm (i)} \ If $f$ is non-mixed and $\overline{\cA}_{{\rm sep}}=\emptyset$, 
then we have 
${\rm Ind}(f,F)=\cI_0(f, F)$ 
such that the classification of germs according to the values 
$\cI_0(f, F)$ are given in Table VII in \S15.

{\rm (ii)} \ If $f$ is mixed and $\overline{\cA}_{{\rm sep}}=\emptyset$, 
then we have 
${\rm Ind}(f,F)=\cI_0(f, F)+L$ 
such that the classification according to 
$\cI_0(f, F)$ are given in Table VIII in \S15.

{\rm (iii)} \ If $f$ is non-mixed and $\overline{\cA}_{{\rm sep}} \not= \emptyset$, 
then we have 
${\rm Ind}(f,F)=\cI_0(f, F)+2K$ 
such that the classification according to 
$\cI_0(f, F)$ are given in Table IX in \S15.

{\rm (iv)} \ If  $f$ is mixed and $\overline{\cA}_{{\rm sep}} \not= \emptyset$, 
then we have 
${\rm Ind}(f,F)=\cI_0(f, F)+L+2K$ 
such that the classification according to 
$\cI_0(f, F)$ are given in Table X in \S15.

\end{theorem}

{\it Proof} \quad The assertion follows from Propositions 
\ref{typeAthm}, \ref{typeBthm}, \ref{typeCthm}, \ref{typeDthm}, \ref{SeriesEIaTh}, \ref{SeriesEIIaTh},
\ref{SeriesEIbTh},  \ref{SeriesEIIbTh}, \ref{SeriesHTh} and \ref{ThSeriesL}.
\qed

\bigskip

We assume that $f:S \rightarrow \Delta, \:F=f^{-1}(0)$ is semi-stable, i.e. $F$ is a semi-stable curve.
By the contraction $\tau: S \rightarrow \wS$ of chains of $(-2)$-curves, 
we obtain the stable family $\wf:\wS \rightarrow \Delta, \:\wF=\wf^{-1}(0)$.
Suppose that $\{ P_1, \cdots, P_{r_1} \}$ is the set of separated nodes on $\wF$ such that each 
germ $(\wS, P_i)$ is $A_{n(P_i)}$-singularity 
, i.e. $\tau^{-1}(P_i)$ consists of a chain of 
$(-2)$-curves  of length $n(P_i)$ (where $n(P_i)=0$ means that $(\wS, P_i)$ a non-singular point).
Then we have $|\bs(P_i)|=\bK(P_i)=n(P_i)+1$.
Moreover $G$ is the unit group acts on $\wf$ trivially, i.e. $\cI_0(f, F)=0$.
Therefore it follows from (\ref{Eqmain}) that 
\begin{equation}
\label{Eqss}
{\rm Ind}(f,F)=L+  \sum_{i=1}^{r_1} 2 \left( n(P_i)+1 \right).
\end{equation}
In particular, if $\cI_0(f, F)$ is non-zero, then  $f$ is at least {\it unstable}, i.e. not semi-stable.
This is the motivation of the following definition.

\begin{definition}
\label{DefUC}
For a non-hyperelliptic fiber germ $(f, F)$ of genus 3, we call $\cI_0(f, F)$ 
{\em the unstable defect} of  Castelnuovo-Horikawa index.
\end{definition}

Next we assume that $(f, F)$ is unstable and there exists a separated node $P$ on the 
central fiber $\wF$ of the precise 
stable reduction $\wf$ satisfying $\bK(P)=-1$ so that $K$ in (\ref{Eqmain}) is negative.
Then there certainly exists a linear term with respect to the Kronecker's delta 
$\delta_P^*$ (Def.~\ref{Def4.1}) which cancel this negativity 
so that ${\rm Ind}(f,F)$ is non-negative.
From this reason, by setting
\begin{equation}
\label{Eq6.3}
K^{+}=\sum_{\cA \in \overline{\cA}_{{\rm sep}}}max \left(\bK(\cA), 0 \right), \:\:\:
\widetilde{\cI_0}(f, F)=\cI_0(f, F)+2(K-K^{+}).
\end{equation}

\begin{coro}
\label{Cor6.3}{\bf (Definition)} \quad  
From (\ref{Eq6.3}), we rewrite (\ref{Eqmain}) as 
\begin{equation}
\label{Eq6.4}
{\rm Ind}(f,F)=\widetilde{\cI}_0(f, F)+L+2K^{+}, \:\:\:\: L \geq 0, \:\:K^{+} \geq 0.
\end{equation}
Then we have $0 \leq \widetilde{\cI}_0(f, F) \leq 5$.
We call $\widetilde{\cI}_0(f, F)$ {\em the initial Index} of $(f,F)$.
\end{coro}

{\it Proof} \quad The assertion follows from Tables VII, VIII, IX and X.
\qed

\bigskip

Now the monodromy data of $f$ consists of (a) the action to the graph, (b) the screw numbers and (c) the dTV's 
as in \S3.1 or \cite[Th.6.1]{AM}.
Here the co-valencies of both  banks, which are a part of the data of the screw number, 
are  in really contained in the data (c).
By noticing this fact, 
the unstable defect $\cI_0(f, F)$  is determined by the data of (a) and (c) 
(independent of (b)).
In the terminology of \cite[\S5.5]{AM}, the value $\cI_0(f, F)$ is 
determined by the orbifold structure $(T_{\sigma}^{\varphi}, W(\sigma))$ of the 
equi-symmetric strata of $\oM_3$, where $\sigma$ and $\varphi$  are determined by the data (a) and (c) 
respectively.
This fact is also true for the initial Index $\widetilde{\cI}_0(f, F)$, 
because the condition $\bK(\cA)=-1$ is determined by the co-valencies of both banks of $\cA$.

In other words, the invariants $\cI_0(f, F)$ and $\widetilde{\cI}_0(f, F)$ are uniquely 
determined by the smallest equi-symmetric strata of $\oM_3$ to which the moduli point of $f$ 
belongs.
These strata are classified by \cite{AI}, and we have determined the values 
$\widetilde{\cI}_0(f, F)$ (which are direct from $\cI_0(f, F)$) according to this classification.

Now we consider the converse problem, i.e. 
for a preassigned datum in $\widetilde{\cI}_0(f, F)$ and values of 
$L$ and $K^{+}$, we ask the existence of $(f, F)$ which satisfies (\ref{Eq6.4}).

\begin{theorem}
\label{ThmainII}
For the existence of non-hyperelliptic fiber germs $(f, F)$ of genus 3, 
we have the following:

{\rm (i)} \ For any data $\cI_0(f, F)$ in Table VII in \S15,  
there exists a non-mixed germ $(f, F)$ with 
$\overline{\cA}_{{\rm sep}}=\emptyset$ 
such that the Castelnuovo-Horikawa index satisfies 
${\rm Ind}(f,F)=\cI_0(f, F)$.

{\rm (ii)} \ For any non-negative integer $\ell$ and a data $\cI_0(f, F)$ 
in Table VIII in \S15, there exist a mixed germ $(f, F)$ 
with $\overline{\cA}_{{\rm sep}}=\emptyset$ which 
satisfies 
$$
{\rm Ind}(f,F)=\cI_0(f, F)+\ell, \:\:\:\: \ell=[[d_H(f, F)].
$$

{\rm (iii)}  For any non-negative integer $k$ 
and the  value $\widetilde{\cI}_0(f, F)$
induced from a data $\cI_0(f, F)$ in Table IX in \S15, 
there exist a  non-mixed germ $(f, F)$ 
with $\overline{\cA}_{{\rm sep}} \not= \emptyset$  
which satisfies 
$$
{\rm Ind}(f,F)=\widetilde{\cI}_0(f, F)+2k, \:\:\:\: 
k=\sum_{\cA \in \overline{\cA}_{{\rm sep}}}max \left(\bK(\cA), 0 \right).
$$

{\rm (iv)} \ For any pair of non-negative integers $(\ell, k)$ and 
the value $\widetilde{\cI}_0(f, F)$
induced from a data $\cI_0(f, F)$ in Table X in \S15, 
there exist a mixed germ $(f, F)$ 
with $\overline{\cA}_{{\rm sep}} \not= \emptyset$  
which satisfies 
$$
{\rm Ind}(f,F)=\widetilde{\cI}_0(f, F)+\ell+2k, \:\:\:\: 
\ell=[[d_H(f, F)], \:\:\:\:
k=\sum_{\cA \in \overline{\cA}_{{\rm sep}}}max \left(\bK(\cA), 0 \right).
$$
\end{theorem}

{\it Proof} \quad 
Note that, by the arguments of subsections in \S5, 
the generator of a separated node of $\wF$ cannot be 
the dual ${\bf H}$-vertical vector, i.e. $[[d_H(f, F)]$ and $\bK(\cA)$ of 
a separated annulus $\cA$ are mutually independent.
Therefore 
the assertions follow from Theorems 3.6, 3.8. 
\qed 

\begin{remark}
\label{Remtree}{\bf (Appearance or non-appearance of $K$ and $L$ on configuration $F$)}

On the configuration or the dual graph of the singular fiber $F$, 
there often exist chains of $(-2)$-curves which may be identified 
with a part of generalized 
quotient \cite[\S3]{MM} of annuli near cut curves with respect 
to the monodromy map $\mu_f$.
The relation between the length of these chains and the integers 
$K$ and $L$ in the index formula (\ref{Eqmain}) (or $\ell$ and $k$ in Theorem \ref{ThmainII}) is the following.

First, since $K$ coincides with the integral part of 
Nielsen's screw number with respect to a separated cut curve for $\mu_f$, 
there certainly appear as the length of a chain of $(-2)$-curves on 
the configuration of $F$, which we call {\em $K$-chain} on $F$.

On the other hand, since $L$ is the integral part of hyperelliptic degree, 
the discussions in \S5 say that $L$ does not effect 
the configuration of $F$ except for Series $\overline{E}$.
If the germ $(f, F)$ belongs to Series $\overline{E}$, 
then the integral part of Nielsen's screw number at 
non-separated nodes $Q_1$ and $Q_2$ in \S5.7 
determine $L$ (see the discussions in the proof of 
Lemmata 5.16, 5.18).
Therefore $L$ appear as the length of a chain in the configuration of $F$, 
which we call {\em $L$-chain} on $F$.
The length of other $(-2)$-chain corresponding to the gereralized quotient of a 
non-separated cut curve for $\mu_f$, or equivalently a non-separated 
node of $\wF$ contributes neither $K$ nor $L$, which we call 
a {\em $0$-chain} on $F$.

Note that, $K$-, $L$-, $0$-chains for multiples fibers are indicated 
on  figures in Table XI in \S16.
\end{remark}

It is important to detect multiple fibers $F$, i.e. whose irreducible decompositions 
$F=\sum_{i=1}^{r} m_i F_i$ satisfy $\gcd(m_1, \cdots, m_r) \geq 2$  
for future studies from several viewpoints, 
e.g. for relations between  Morsifications$^{(*)}$ and 
\footnote{Any fiber germ of genus 3 has morsification into 
atoms by Takamura's theorem \cite{TakSp}. 
Although the delicate questions by \cite{Reid} related to Indices 
still seems to be  discussed furthermore.} 
Indices (\cite{Reid}), 
for analysis of the base points of canonical linear systems on surfaces (\cite{Konno2010}),  for boundary analysis of compactified moduli of curves 
via Artin stack (\cite{E}) and so on.

As a consequence of Theorem \ref{MT1}, 
we have the following classification of these fibers.

\begin{coro}
\label{multipleF}
The classification of Castelnuovo-Horikawa indices of 
multiple fiber germs of non-hyperelliptic 
fibrations of genus 3 is the following.
We indicate the type and its Index of each germ given in 
\S5
below and the configuration of $F$ in Table XI.

\noindent {\rm (1)}  $(A_3, \gamma_2)$, ${\rm Ind}=L+3$, 
\qquad \qquad \qquad \quad \ \ 
{\rm (2)}  $(A_1, \gamma \alpha_{4c})$, ${\rm Ind}=L+2K_P+3$, \ 

\noindent {\rm (3)}  $(C_{111}, \alpha_{2uii}*)$, ${\rm Ind}=L+2K_P+3$, 
\qquad \ 
{\rm (4)}  $(C_{001}, \alpha_{2uii}\cdot \alpha s_{1i})$, 
${\rm Ind}=L+2K_P+3$, \ 

\noindent {\rm (5)} $(C_{001}, \alpha_{2uii}\cdot \alpha s_{2i})$, 
${\rm Ind}=L+2K_P+4$, 
\
{\rm (6)} $(E_{11}, {\rm II(a)}, \alpha_{2uii}\cdot \alpha_{2uii})$, 
${\rm Ind}=L+3$, \ 

\noindent 
{\rm (7)} $(E_{11}, {\rm II(b)}, \alpha_{4aii}^3)$, 
${\rm Ind}=L+\delta_{Q_1}^*+2$, 
\hspace{0.40cm}
{\rm (8)} $(E_{11}, {\rm II(b)}, \alpha_{3aii}^2)$, 
${\rm Ind}=L+\delta_{Q_1}^*+2$, 

\noindent 
{\rm (9)} $(E_{11}, {\rm II(b)}, \alpha_{2aii})$, 
${\rm Ind}=L+3$,
\hspace{1.40cm}
{\rm (10)} $(E_{11}, {\rm II(b)}, \alpha_{1aii})$, 
${\rm Ind}=L+3$,

\noindent 
{\rm (11)} $(E_{00}, {\rm II(b)}, \alpha s_{1aii})$, 
${\rm Ind}=L+3$,
\hspace{1.06cm}
{\rm (12)} $(E_{00}, {\rm II(b)}, \alpha s_{2aii})$, 
${\rm Ind}=L+4$,

\noindent 
{\rm (13)} $(F_{1}, {\rm II(b)}, \alpha_{i}^*)$, 
${\rm Ind}=L+2K_P+3$,
\hspace{0.5cm}
{\rm (14)} $(F_{0}, {\rm II(b)}, \alpha s_{1i})$, 
${\rm Ind}=L+2K_P+3$,

\noindent 
{\rm (15)} $(F_{0}, {\rm II(b)}, \alpha s_{2i})$, 
${\rm Ind}=L+2K_P+4$,
\hspace{0.23cm}
{\rm (16)} $(N, {\rm II(b)}, s_{1iii})$, 
${\rm Ind}=L+3$,

\noindent 
{\rm (17)} $(N, {\rm II(b)}, s_{2iii})$, 
${\rm Ind}=L+3$,
\hspace{1.7cm}
{\rm (18)} $(O, {\rm IV(1,3)})$, 
${\rm Ind}=4$,

\noindent 
{\rm (19)} $(L, {\rm IV(1,1)})$, 
${\rm Ind}=L+4$.
\end{coro}

{\it Proof} \quad Easy calculations.
\qed

\bigskip

Lastly, from the global point of view, we have the following.

\begin{coro}
\label{Otherinv}
Let $f:S \rightarrow B$ be a global non-hyperelliptic 
fibration of genus 3.
For a fiber germ $(f, F_P)$ of $P \in {\rm Ecrit}(f)$ 
in (\ref{EqLocconcent}), we define 
\begin{equation}
\label{locchiK}
\chi_{{\rm loc}}(f, F_P)=
\frac{{\rm Ind}(f, F_P)+\cE_{{\rm top}}(F_P)}{9}, \ \ 
K_{{\rm loc}}^2(f, F_P)=
\frac{4{\rm Ind}(f, F_P)+\cE_{{\rm top}}(F_P)}{3}.
\end{equation}
By setting $\chi_{f}={\deg }\: f_*(K_{S/B})$, we have 
\begin{equation}
\label{glochiK}
\chi_{\bff}=
\sum_{P \in {\rm Ecrit}(f)} \chi_{{\rm loc}}(f, F_P), \ \ 
K_{S/B}^2=\sum_{P \in {\rm Ecrit}(\bff)}
K_{{\rm loc}}^2(f, F_P).
\end{equation}
Since the configuration of $F_P$ is determined by \cite{AI} 
for given local monodromy, the topological Euler contribution 
$\cE_{{\rm top}}(F_P)$ could be explicitly determined by 
Lemma \ref{differncetopeulerrelmin}.
Hence Theorem \ref{MT1} implies the explicit localization of 
the global invariants $\chi_{f}$ and $K_{S/B}^2$ 
via (\ref{locchiK}) and (\ref{glochiK}).
\end{coro}

{\it Proof} \quad 
Since (\ref{Defpreind}) for $g=3$ implies 
${\rm Ind}(\bff, F_P)=(9/4)\sigma(\bff, F_P)+(5/4)\cE_{{\rm top}}(F_P)$, 
it follows from Hirzebruch signature formula that 
\begin{align*}
K_{\bS/\bB}^2&=\sum_{P \in {\rm Ecrit}(\bff)} 
\left( 3\sigma(\bff, F_P)+2 \cE_{{\rm top}}(F_P) \right) \\
 &= \sum_{P \in {\rm Ecrit}(\bff)} 
\left( \frac{4{\rm Ind}(\bff, F_P)-5\cE_{{\rm top}}(F_P)}{3}
+2\cE_{{\rm top}}(F_P) \right)
=\sum_{P \in {\rm Ecrit}(\bff)}
K_{{\rm loc}}^2(\bff, F_P).
\end{align*}
From this and Proposition \ref{locsigtopreHor}, we have 
\begin{align*}
\chi_{\bff}&=
\frac{K_{\bS/\bB}^2-\sum_{P \in {\rm Ecrit}(\bff)}{\rm Ind}(\bff, F_P)}{3} \\
 &= \sum_{P \in {\rm Ecrit}(\bff)} \frac{1}{3} \left( \frac{4{\rm Ind}(\bff, F_P)+\cE_{{\rm top}}(F_P)}{3}
 -{\rm Ind}(\bff, F_P) \right)
 =\sum_{P \in {\rm Ecrit}(\bff)} \chi_{{\rm loc}}(\bff, F_P).
\end{align*}
The other claims are clear.
\qed

\medskip

\begin{remark}
\label{RemCom}
If one could determine 
${\rm Ind}_{{\rm C}}(\bff, \bff^{-1}(b_i))$ of  
(\ref{EqlocgloindC}) by analyzing singularities on $\bS'$ 
modulo elementary transformations of the ambient $\bP^2$-bundle,
it might be a rather direct extension of 
\cite{Horikawagenus2} and \cite{certaingenus3}.
\end{remark}

\pagebreak

\part{Fundamental Tables}
Part III is devoted to write down the fundamental and 
important tables 
which are presented and proved in some place of the article and used 
in several places.
In \S12, we show the one table 
with  respect to the leading term of 
hyperelliptic degree  

\medskip

{\bf Table I: \ The value $\whd_{\cH}$ for the monodromy $\mu_f$ 
(Th.6.1)}

\medskip

\noindent which is presented in Theorem 6.1, and used in many places of 
the discussions in \S8 $\sim$ \S11.
Note that, in Table I, we use simplified notations by omitting 
the range of the integers $k, k_1, k_2$.
In \S13, we show the three tables  
with respect to the invariants of fiber germs 
with periodic monodromies. The first is  

\medskip

{\bf Table II : \ 
Invariants for  periodic  monodromy of g=3 (Prop.7.1, Prop.10.1)}

\medskip

\noindent 
which is presented in Propositions 7.1 and 10.1, and 
used in the discussions of  \S10.1.
The other two are
 
\medskip

{\bf Table III  :  \ 
Invariants for  periodic monodrmy of g=2 (Prop.7.1, Lem.9.4)}

{\bf Table IV  : \  
Invariants for  periodic monodrmy of g=1 (Prop.7.1, Lem.9.4)}

\medskip

\noindent which are  presented in Propositions 7.1 
and Lemma 9.4, and 
used in the discussions of \S10.1, \S10.2 etc.
In \S14, we show the two tables 
with 
respect to the invariants of non-amphidrome nodes 
of fiber germs with $\bK=-1$. 

\medskip

{\bf Table V  : \ 
Invariants of separated annuli for $g \leq 2$ (Prop.7.6)}

{\bf Table VI  : \ 
Invariants of non-separated annuli for $g \leq 2$ (Prop.7.6)}

\medskip

\noindent These are presented in  Proposition 7.6, and also used 
in the discussions of  \S9.1, \S10.1, \S10.4, \S10.5 etc.
In \S15, we show the four tables 
with respect to the unstable defects of 
Castelnuovo-Horikawa indices. 

\medskip

{\bf Table VII: \ The defects $\cI_0$ with 
for non-mixed germs with $\overline{\cA}_{{\rm sep}}=\emptyset$ 
(Th.11.1)}

{\bf Table VIII: \  The  defects $\cI_0$ for 
mixed germs with $\overline{\cA}_{{\rm sep}}=\emptyset$) (Th.11.1)}

{\bf Table IX: \  The  defects $\cI_0$ 
for non-mixed germs with $\overline{\cA}_{{\rm sep}}
\not=\emptyset$ (Th.11.1)}

{\bf Table X: \  The  defects $\cI_0$ for  
mixed germs with $\overline{\cA}_{{\rm sep}}
\not=\emptyset$ (Th.11.1)}

\medskip

\noindent These are presented in Theorem 11.1, an also used in Theorem 11.4.
In \S16, we show the table
with respect to the figures and invariants of multiple fibers 

\medskip

{\bf Table XI: \ Configurations of multiple fibers for $g=3$ 
(Cor.11.6)}

\medskip

\noindent which  is presented in Corollary 11.6.

\pagebreak

\section{The leading terms of hyperelliptic degrees}
\label{TbLHD}

\begin{center}
{\bf Table I: \ The values $\whd_{\cH}$ for the monodromy $\mu_f$ (Th.6.1)}
\end{center}

\begin{tabular}{|c||c|c|c|c|c|c|c|c|c|c|} 
\hline
cl. & \multicolumn{5}{|c|}{$A_3$} & 
\multicolumn{5}{|c|}{$A_2$} \\ \hline
$\mu_f$ & $\gamma_{14}^{k}$ & 
$\gamma_{12a}^{k}$ & 
$\gamma_{8a}^{k}$ & 
$\gamma_{4}^{k}$ & 
$\gamma_{2}^{k}$ &
$\gamma \beta_{10}^{2k}$ &
$\gamma \beta_{6a}^{k}$ &
$\gamma \beta_{10b}^{k}$ &
$\gamma \beta_{6b}^{k}$ &
$\gamma \beta_{6c}^{k}$ 
\\ \hline
$\whd_{\cH}$ &
$\left\{ \frac{3k}{14} \right\rangle$ &
$\left\{ \frac{k}{4} \right\rangle$ &
$\left\{ \frac{k}{4} \right\rangle$ &
$1$ &
$\left\{ \frac{k}{2} \right\rangle$  &
$\left\{ \frac{3k}{5} \right\rangle$ &
$\left\{ \frac{k}{6} \right\rangle$ &
$\left\{ \frac{3k}{10} \right\rangle$ &
$\left\{ \frac{k}{3} \right\rangle$ &
$\left\{ \frac{k}{6} \right\rangle$ 
\\ \hline \hline
cl. & \multicolumn{5}{|c|}{$A_1$} & 
\multicolumn{3}{|c|}{$A_0$} &  
\multicolumn{2}{|c|}{$B$}
\\ \hline
$\mu_f$ & 
$\gamma \alpha_{4a}^{[k]}$ & 
$\gamma \alpha_{4b}^{[k]}$ & 
$\gamma \alpha_{2}$ & 
$\gamma \alpha_{2ua}^{[1]}$ & 
$\gamma \alpha_{2ub}^{[1]}$ & 
$\gamma s_{6}^{[k]}$ & 
$\gamma s_{2a}^{[1]}$ & 
$\gamma s_{2b}^{[1]}$ &
$\beta_{10i*}^{[k]}$ & 
$\beta_{8i *}^{[k]}$ 
\\ \hline
$\whd_{\cH}$ &
$\left\{ \frac{k}{4} \right\rangle$ &
$\left\{ \frac{3k}{4} \right\rangle$ &
$1$ &
$1$ &
$\frac{1}{2}$ &
$\left\{ \frac{k}{2} \right\rangle$ &
$1$ &
$\frac{1}{2}$ &
$\frac{k}{10}$ &
$\frac{k}{8}$ 
\\ \hline \hline
cl. & \multicolumn{2}{|c|}{$B$} & 
\multicolumn{8}{|c|}{$C$} 
\\ \hline 
$\mu_f$ & 
$\beta \alpha_{6i*}^{[k]}$ & 
$\beta s_{4i *}^{[k]}$ & 
$\alpha_{4ii *}^{[k]}$ & 
$\alpha s_{2aii *}^{[k]}$ & 
$\alpha_{4bii *}^{[k]}$ & 
$\alpha_{2bii *}^{[1]}$ & 
$\alpha_{2uii *}^{[1]}$ & 
$\alpha s_{2bii *}^{[1]}$ & 
$\alpha s_{2cii *}^{[1]}$ 
 & 
\\ \hline
$\whd_{\cH}$ &
$\frac{k}{6}$ &
$\frac{k}{4}$ &
$\frac{k}{4}$ &
$\frac{k}{2}$ &
$\left\{ \frac{3k}{4} \right\rangle$ & 
$1$ & 
$\frac{1}{2}$ &  
$1$ &
$\frac{1}{2}$ 
 & 
\\ \hline 
\end{tabular}

\begin{tabular}{|c||c|c|c|c|c|c|} 
\hline
cl. & 
\multicolumn{6}{|c|}{$E_{11}$} 
\\ \hline 
$\mu_f$ & 
$\alpha_{3aii}^{k_1} \alpha_{3aii}^{k_2}$ & 
$\alpha_{3aii}^{k_1} \alpha_{4aii}^{k_2}$ & 
$\alpha_{4aii}^{k_1} \alpha_{4aii}^{k_2}$ &
$(\alpha_{3aii}^{k})^*$ &
$(\alpha_{4aii}^{k})^*$ & 
$\alpha_{6bii}^{k_1}  \alpha_{6bii}^{k_2}$
\\ \hline
$\whd_{\cH}$ & 
$\left\{ \frac{k_1+k_2}{3} \right\rangle$ & 
$\left\{ \frac{4k_1+3k_2}{12} \right\rangle$ & 
$\left\{ \frac{k_1+k_2}{4} \right\rangle$ &
$\left\{ \frac{k}{3} \right\rangle$ &
$\left\{ \frac{k}{4} \right\rangle$ & 
$\left\{ \frac{k_1+k_2+3}{6} \right\rangle$
\\ \hline \hline
cl. & \multicolumn{6}{|c|}{$E_{11}$} 
\\ \hline 
$\mu_f$ & 
$\alpha_{6bii}^{k_1}  \alpha_{4bii}^{k_2}$ &
$\alpha_{4bii}^{k_1}  \alpha_{4bii}^{k_2}$ & 
$\alpha_{6bii}^{k}  \alpha_{2uii}$ &
$\alpha_{4bii}^{k}  \alpha_{2uii}$ &
$\alpha_{2uii}  \alpha_{2uii}$ &
$(\alpha_{3aii}^{k})^{**}$ 
\\ \hline
$\whd_{\cH}$ & 
$\left\{ \frac{2k_1+3k_2+6}{12} \right\rangle \:$ &
$\left\{ \frac{k_1+k_2+2}{4} \right\rangle \:$ &
$\left\{ \frac{k+3}{6} \right\rangle$ & 
$\left\{ \frac{k+2}{4} \right\rangle$  &
$\frac{1}{2}$ & 
$\left\{ \frac{2k+3}{6} \right\rangle$
\\ \hline \hline
cl. & \multicolumn{1}{|c|}{$E_{11}$} &
\multicolumn{5}{|c|}{$E_{10}$} 
\\ \hline 
$\mu_f$ & 
$(\alpha_{4aii}^{k})^{**}$ &
$\alpha_{3aii}^{k_1} s_{2aii}^{k_2}$ &
$\alpha_{4aii}^{k_1} s_{2aii}^{k_2}$ &
$\alpha_{6bii}^{k} \alpha s_{2bii} \:$ & 
$\alpha_{4bii}^{k} \alpha s_{2bii} \:$ & 
$\alpha_{2uii} \alpha s_{2bii} \:$ 
\\ \hline
$\whd_{\cH}$ & 
$\left\{ \frac{k+2}{4} \right\rangle$ & 
$\left\{ \frac{2k_1+3k_2}{6} \right\rangle$ &
$\left\{ \frac{k_1+2k_2}{4} \right\rangle$ &
$\left\{ \frac{k}{6} \right\rangle$ &
$\left\{ \frac{k}{4} \right\rangle$ &
$1$ 
\\ \hline \hline
cl. & 
\multicolumn{3}{|c|}{$E_{10}$} & 
\multicolumn{3}{|c|}{$E_{00}$} 
\\ \hline 
$\mu_f$ & 
$\alpha_{6eii}^{k} s_{2cii} \:$ & 
$\alpha_{4eii}^{k} s_{2cii} \:$ & 
$\alpha_{2uii} s_{2cii} \:$ &
$\alpha s_{2aii}^{k_1} \alpha s_{2aii}^{k_2}$ &
$(\alpha s_{2aii}^{k})^* $ &
$\alpha s_{2bii} \alpha s_{2bii}$ 
\\ \hline
$\whd_{\cH}$ & 
$\left\{ \frac{k+3}{6} \right\rangle$ &
$\left\{ \frac{k+2}{4} \right\rangle$ &
$\frac{1}{2}$ &
$\left\{ \frac{k_1+k_2}{2} \right\rangle$ & 
$\left\{ \frac{k}{2} \right\rangle$ &
$\frac{1}{2}$ 
\\ \hline \hline
cl. & \multicolumn{3}{|c|}{$E_{00}$} &
\multicolumn{3}{|c|}{$F$} 
\\ \hline 
$\mu_f$ & 
$\alpha s_{2bii} \alpha s_{2cii}$ & 
$\alpha s_{2cii} \alpha s_{2cii}$ & 
$(\alpha s_{2aii}^{k})^{**}$ &
$s_{1iii*} s_{1iii*}$ &
$(s_{1iii2})^{\star}$ &
$s_{2aiii*} s_{2aiii*}$
\\ \hline
$\whd_{\cH}$ & 
$1$ &
$\frac{1}{2}$ & 
$\left\{ \frac{k+1}{2} \right\rangle$ &
$1$ &
$1$ &
$\frac{1}{2}$ 
\\ \hline \hline
cl. & 
\multicolumn{1}{|c|}{$F$} &
\multicolumn{5}{|c|}{$G_{1,1}, \:G_{0,1}$}  
\\ \hline
$\mu_f$ & 
$(s_{1iii*})^{\star \star}$ & 
$\alpha_{3aii}^{k} s_{1iii*}$ & 
$\alpha_{4aii}^{k} s_{1iii*}$ & 
$\alpha_{6bii}^{k} s_{2aiii*}$ & 
$\alpha_{4bii}^{k} s_{2aiii*}$ & 
$\alpha_{2uii} s_{2aiii*}$ 
\\ \hline
$\whd_{\cH}$ & 
$\frac{1}{2}$ &
$\frac{k}{3}$ &
$\frac{k}{4}$ &
$\frac{k}{6}$ &
$\frac{k}{4}$ &
1
\\ \hline \hline
cl. & 
\multicolumn{3}{|c|}{$G_{1,0}, \: G_{0,0}$} &
\multicolumn{3}{|c|}{$J_1$} 
\\ \hline
$\mu_f$ & 
$\alpha s_{2aii}^{k}  s_{1iii*}$ & 
$\alpha s_{2bii} s_{2aiii*}$ & 
$\alpha s_{2cii} s_{2aiii*}$ &
$\alpha_{3aii}^{k_1} s_{2biii2}^{k_2}$ &
$\alpha_{4aii}^{k_1} s_{2biii2}^{k_2}$ &
$\alpha_{6bii}^{k} s_{1iii}^{\star}$ 
\\ \hline
$\whd_{\cH}$ & 
$\left\{ \frac{k}{2} \right\rangle$ &
$\frac{1}{2}$ &
1 &
$\left\{ \frac{2k_1+3k_2}{6} \right\rangle$ & 
$\left\{ \frac{k_1+2k_2}{4} \right\rangle$ & 
$\left\{ \frac{k}{6} \right\rangle$ 
\\ \hline \hline
\end{tabular}

\begin{flushright}
(Table I continued)
\end{flushright}

\pagebreak

\begin{figure}
\begin{tabular}{|c||c|c|c|c|c|c|} 
\hline
cl. & 
\multicolumn{6}{|c|}{$J_1$} 
\\ \hline 
$\mu_f$ & 
$\alpha_{4bii}^{k} s_{1iii}^{\star}$  &
$\alpha_{2uii} s_{1iii}^{\star}$  &
$\alpha_{6bii}^{k} s_{2biii}^{\star}$  &
$\alpha_{4bii}^{k} s_{2biii}^{\star}$  & 
$\alpha_{2uii} s_{2biii}^{\star}$  & 
\\ \hline
$\whd_{\cH}$ & 
$\left\{ \frac{k}{4} \right\rangle$ &
1 &
$\left\{ \frac{k+3}{6} \right\rangle$ &
$\left\{ \frac{k+2}{4} \right\rangle$ &
$\frac{1}{2}$ & 
\\ \hline 
cl. & 
\multicolumn{5}{|c|}{$J_{0}$} &
\multicolumn{1}{|c|}{$K$}
\\ \hline 
$\mu_f$ & 
$\alpha s_{2aii}^{k_1} s_{2bii2}^{k_2}$ &
$\alpha s_{2bii} s_{1iii}^{\star}$ &
$\alpha s_{2bii} s_{2biii}^{\star}$ &
$\alpha s_{2cii} s_{1iii}^{\star}$ &
$\alpha s_{2cii} s_{2biii}^{\star}$ &
$s_{1iii*} s_{2biii2}^{k}$ 
\\ \hline
$\whd_{\cH}$ & 
$\left\{ \frac{k_1+k_2}{2} \right\rangle$ &
$\frac{1}{2}$ &
1 &
1 &
$\frac{1}{2}$ &
$\frac{k}{2}$ 
\\ \hline \hline
cl. & 
\multicolumn{2}{|c|}{$K$} &
\multicolumn{4}{|c|}{$L$} 
\\ \hline
$\mu_f$ & 
$s_{2aiii*} s_{1iii}^{\star}$ &
$s_{2aiii*} s_{2biii}^{\star}$ &
$(s_{3iiii}^{\star})^{[k]}$ &
$(s_{2iiii}^{\star})^{[k]}$ & 
$s_{4iiii}^{[k]}$ & 
$s_{1aiiii}^{\star}$ 
\\ \hline
$\whd_{\cH}$ & 
$\frac{1}{2}$ &
1 &
$\left\{ \frac{5k}{6} \right\rangle$ &
$1$ &
$\left\{ \frac{k}{2} \right\rangle$ & 
$\frac{1}{2}$ 
\\ \hline \hline
cl. & 
\multicolumn{3}{|c|}{$L$} &
\multicolumn{3}{|c|}{$N$}
\\ \hline
$\mu_f$ & 
$s_{1biiii}^{\star}$ &
$s_{1ciiii}^{\star}$ &
$s_{2biiii}$ &
$s_{2biii2}^{k_1} s_{2biii2}^{k_2}$ &
$(s_{2iii2}^{\star})^{k}$ &
$s_{1iii}^{\star} s_{2niia}$ 
\\ \hline
$\whd_{\cH}$ & 
$1$ &
$\frac{1}{2}$ &
$\frac{1}{2}$ &
$\frac{k_1+k_2}{2}$ &
$\frac{k}{2}$ &
$\frac{1}{2}$ 
\\ \hline \hline 
cl. & 
\multicolumn{6}{|c|}{$N$}
\\ \hline
$\mu_f$ & 
$s_{1iii}^{\star} s_{2biii}^{\star}$ &
$s_{2biii}^{\star} s_{2biii}^{\star}$ &
$((s_{2biii}^{\star})^{k})^{**}$ & & & 
\\ \hline
$\whd_{\cH}$ & 
1 &
$\frac{1}{2}$ &
$\frac{k+1}{2}$ & & & 
\\ \hline
\end{tabular}

\end{figure}

\section{Invariants of germs with periodic  monodromies}

\begin{center}
{\bf Table II} : \ 
{\bf Invariants for  periodic  monodromy of g=3 (Prop.7.1, Prop.10.1) }  
\end{center}

\begin{small}

\begin{tabular}{|c||c|c|c|c|c||c|} \hline
basket&total valency&$\{ d_{\cH} \rangle$
&Lsd&$\chi_{\rm top}$&$\sharp {\rm cont}$&Ind\\ \hline \hline
id.&1&0&0&$-4$&0&L+1 \\ \hline
hyp.inv.&(1/2)$\times$ 8 ($\gamma_{14}^7, \gamma_{12a}^6$)&1/2&$-8$&10&0&L\\ \hline
\hline
$\gamma_{14}$&1/14+3/7+1/2&3/14&$-59/$7&7&5&L \\ \hline 
$\gamma_{14}^2$&1/7+3/7+3/7&3/7&$-55/7$&9&1&L\\ \hline
$\gamma_{14}^3$&5/14+1/7+1/2&9/14&$-44/7$&6&3&L+2\\ \hline
$\gamma_{14}^4$&4/7+5/7+5/7&6/7&$-54/7$&10&0&L+1\\ \hline
$\gamma_{14}^5$&3/14+2/7+1/2&1/14&$-43/7$&7&2&L+2\\ \hline
$\gamma_{14}^6$&5/7+1/7+1/7&2/7&$-53/7$&7&3&L\\ \hline
$\gamma_{14}^8$&2/7+6/7+6/7&5/7&$-80/7$&16&0&L\\ \hline
$\gamma_{14}^9$&11/14+5/7+1/2&13/14&$-55/14$&11&0&L+2\\ \hline
$\gamma_{14}^{10}$&3/7+2/7+2/7&1/7&$-51/7$&9&1&L+1\\ \hline
$\gamma_{14}^{11}$&9/14+6/7+1/2&5/14&$-68/7$&14&0&L+1\\ \hline
$\gamma_{14}^{12}$&6/7+4/7+4/7&4/7&$-64/7$&12&0&L\\ \hline
$\gamma_{14}^{13}$&13/14+4/7+1/2&11/14&$-88/7$&18&0&L\\ \hline
\hline 

\end{tabular}

\begin{flushright}
(Table II continued)
\end{flushright}

\pagebreak

\begin{tabular}{|c||c|c|c|c|c||c|} \hline
$\gamma_{12a}$&1/12+5/12+1/2&1/4&$-8$&7&4&L\\ \hline
$\gamma_{12a}^2, \gamma_{12a}^{10}$&1/6+5/6+1/2+1/2&1/2&$-8$&10&0&L\\ \hline
$\gamma_{12a}^3$&1/4+1/4+1/2+1/2+1/2&3/4&$-6$&7&0&L+1\\ \hline
$\gamma_{12a}^4, \gamma_{12a}^8$&1/3+2/3,\  $\bar{g}$=1&1&$-3$&3&0&L+3\\ \hline
$\gamma_{12a}^5$&5/12+1/12+1/2&1/4&$-8$&7&4&L\\ \hline
$\gamma_{12a}^7$&7/12+11/12+1/2&3/4&$-12$&17&0&L\\ \hline
$\gamma_{12a}^9$&3/4+3/4+1/2+1/2+1/2&1/4&$-8$&11&0&L+1\\ \hline
$\gamma_{12a}^{11}$&11/12+7/12+1/2&3/4&$-12$&17&0&L\\  \hline
\hline
$\gamma_{12b}$&11/12+3/4+1/3&0&$-35/3$&17&0&0 \\ \hline 
$\gamma_{12b}^2$&5/6+1/3+1/3+1/2&0&$-22/3$&10&0&1 \\ \hline 
$\gamma_{12b}^3, \gamma_{8b}^6$&3/4+3/4+3/4+3/4&0&$-10$&14&0&0 \\ \hline 
$\gamma_{12b}^4,\gamma_{9}^6$&2/3+1/3+1/3+1/3+1/3&0&$-20/3$&8&0&0 \\ \hline 
$\gamma_{12b}^5$&7/12+3/4+2/3&0&$-22/3$&10&0&1 \\ \hline 
$\gamma_{12b}^6, \gamma_{8b}^4$&1/2+1/2+1/2+1/2, \:$g^{\prime}$=1&0&$-4$&4&0&1 \\ \hline 
$\gamma_{12b}^7$&5/12+1/4+1/3&0&$-17/3$&7&1&2 \\ \hline 
$\gamma_{12b}^8,\gamma_{9}^3$&1/3+2/3+2/3+2/3+2/3&0&$-25/3$&11&0&0 \\ \hline 
$\gamma_{12b}^9, \gamma_{8b}^2$&1/4+1/4+1/4+1/4&0&$-6$&6&1&0 \\ \hline 
$\gamma_{12b}^{10}$&1/6+2/3+2/3+1/2&0&$-20/3$&8&0&0 \\ \hline 
$\gamma_{12b}^{11}$&1/12+1/4+2/3&0&$-22/3$&6&4&0 \\ \hline 
$\gamma_{9}$&4/9+8/9+2/3&0&$-100/9$&16&0&1 \\ \hline 
$\gamma_{9}^2$&2/9+4/9+1/3&0&$-65/9$&9&1&1 \\ \hline 
$\gamma_{9}^4$&1/9+2/9+2/3&0&$-67/9$&7&3&0 \\ \hline 
$\gamma_{9}^5$&8/9+7/9+1/3&0&$-95/9$&15&0&0 \\ \hline 
$\gamma_{9}^7$&7/9+5/9+2/3&0&$-70/9$&10&0&0 \\ \hline
$\gamma_{9}^8$&5/9+1/9+1/3&0&$-62/9$&6&3&0 \\ \hline
\hline
$\gamma_{8a}$&1/8+1/8+3/4&1/4&$-8$&7&4&L\\ \hline
$\gamma_{8a}^2, \gamma_{8a}^6$&1/4+1/4+3/4+3/4&1/2&$-8$&10&0&L\\ \hline 
$\gamma_{8a}^3$&3/8+3/8+1/4&3/4&$-6$&7&1&L+2\\ \hline
$\gamma_{8a}^4, \gamma_{4}^2$&1/2 $\times$ 4, \ $\bar{g}$=1&1&$-4$&4&0&L+2\\ \hline
$\gamma_{8a}^5$&5/8+5/8+3/4&1/4&$-8$&11&0&L+1\\ \hline
$\gamma_{8a}^7$&7/8+7/8+1/4&3/4&$-12$&17&0&L\\ \hline
\hline
$\gamma_{8b},\gamma_{8b}^5$&1/8+5/8+1/4&0&$-7$&7&2&0 \\ \hline 
$\gamma_{8b}^3,\gamma_{8b}^7$&3/8+7/8+3/4&0&$-10$&14&0&0 \\ \hline 
\hline
$\gamma_{7},\gamma_{7}^2,\gamma_{7}^4$&1/7+2/7+4/7&0&$-7$&7&2&0 \\ \hline 
$\gamma_{7}^3,\gamma_{7}^5,\gamma_{7}^6$&3/7+5/7+6/7&0&$-10$&14&0&0 \\ \hline 
\hline
$\gamma_{4}, \gamma_{4}^3$&1/2+1/2 (N=4, $\bar{g}$=1)&1&$-2$ & 2&0 &L+4 \\ \hline
\hline
$\gamma_{2}$&unram. cov.(N=2, $\bar{g}$=2)&1/2 &0 &$-2$& 0&L+3 \\ \hline
\end{tabular}

\end{small}

\pagebreak

\begin{center}
{\bf Table III}  : \  
{\bf Invariants for  periodic monodrmy of g=2 (Prop.7.1, Lem.9.4)} 
\end{center}

\begin{center}
\begin{tabular}{|c||c|c|c|c||c|} \hline
basket&total valency
&Lsd&$\chi_{\rm top}$&$\sharp {\rm cont}$&sub \\ \hline \hline
id.&0&$0$&$-2$&0 &$-5/2$\\ \hline
hyp.inv.&(1/2) $\times$ 6 ($\beta_{10}^5, \beta_{8}^4, \beta_{6b}^3$)&$-6$&8&0&$-7/2$ \\ \hline 
\hline
$\beta_{10}$&1/10+2/5+1/2&$-32/5$ &6&4&$-29/10$ \\ \hline
$\beta_{10}^2$&1/5+2/5+2/5&$-29/5$&7&1&$-23/10$ \\ \hline
$\beta_{10}^3$&7/10+4/5+1/2&$-36/5$&10&0& $-37/10$ \\ \hline
$\beta_{10}^4$&3/5+1/5+1/5&$-28/5$&6&2& $-31/10$  \\ \hline
$\beta_{10}^6$&2/5+4/5+4/5&$-42/5$&12&0& $-39/10$  \\ \hline
$\beta_{10}^7$&3/10+1/5+1/2&$-29/5$&7&2& $-23/10$  \\ \hline
$\beta_{10}^8$&4/5+3/5+3/5&$-36/5$ &10&0& $-37/10$  \\ \hline
$\beta_{10}^9$&9/10+3/5+1/2&$-48/5$&14&0& $-41/10$  \\ \hline
\hline
$\beta_{8}, \beta_{8}^3$&1/8+3/8+1/2&$-6$&6&3& $-3$ \\ \hline
$\beta_{8}^2, \beta_{8}^6$&1/4+3/4+1/2+1/2&$-6$&8&0& $-7/2$  \\ \hline
$\beta_{8}^5, \beta_{8}^7$&5/8+7/8+1/2&$-9$&13&0& $-4$  \\ \hline
\hline
$\beta_{6a}$&1/6+1/6+2/3&$-6$&6&3& $-3$ \\ \hline
$\beta_{6a}^2, \beta_{6a}^4, \beta_{6b}^2, \beta_{6b}^2$
&1/3+1/3+2/3+2/3&$-6$&8&0& $-7/2$  \\ \hline
$\beta_{6a}^3$&1/2+1/2, $\bar{g}$=1&$-2$&2&0& $-2$  \\ \hline
$\beta_{6a}^5$&5/6+5/6+1/3&$-9$&13&0& $-4$  \\ \hline
\hline
$\beta_{6b}, \beta_{6b}^5$&1/3+2/3+1/2+1/2&$-5$&7&0& $-5/2$ \\ \hline
\end{tabular}
\end{center}

\bigskip

\begin{center}
{\bf Table IV}  :  \ 
{\bf Invariants for  periodic monodrmy of g=1 (Prop.7.1)} 
\end{center}

\begin{center}
\begin{tabular}{|c||c|c|c|c|c|} \hline
basket&total valency
&Lsd&$\chi_{\rm top}$&$\sharp {\rm cont}$&$(\delta/\lambda)_{\rm fix}$ \\ \hline \hline
id.&0&0&0&0&0 \\ \hline
hyp.inv.&(1/2) $\times$ 4 ($\alpha_{6}^3, \alpha_{4}^2$)&$-4$&6&0&1/2 \\ \hline 
\hline
$\alpha_{6}$&1/6+1/3+1/2&$-13/3$&5&3&1/6 \\ \hline
$\alpha_{6}^2$&1/3+1/3+1/3&$-11/3$&5&1&1/3 \\ \hline
$\alpha_{6}^4$&2/3+2/3+2/3&$-16/3$&8&0&2/3 \\ \hline
$\alpha_{6}^5$&5/6+2/3+1/2&$-20/3$&10&0&5/6 \\ \hline
\hline
$\alpha_{4}$&1/4+1/4+1/2&$-4$&5&2&1/4 \\ \hline
$\alpha_{4}^3$&3/4+3/4+1/2&$-6$&9&0&3/4 \\ \hline
\end{tabular}
\end{center}

\vspace{2cm}

\section{Invariants of non-amphidrome annuli with $K=-1$}
\label{TNA}

\begin{center}
{\bf Table V}  : \ 
{\bf Invariants of separated annuli for $g \leq 2$ (Prop.7.6)} 
\end{center}

\begin{small}
\vspace{-0.4cm}
\begin{flushleft}
\begin{tabular}{|c|c||c|c|c|c|c|c|c|c|c|c||c|c|c|c|c|c|} \hline
$\frac{\delta^{(1)}}{\lambda^{(1)}} \downarrow $
& $\frac{\delta^{(2)}}{\lambda^{(2)}} \rightarrow $
&$\frac{9}{10}$&$\frac{4}{5}$&$\frac{7}{10}$
&$\frac{3}{5}$&$\frac{2}{5}$&$\frac{3}{10}$&$\frac{1}{5}$
&$\frac{7}{8}$&$\frac{5}{8}$&$\frac{3}{8}$
&$\frac{5}{6}$&$\frac{2}{3}$&$\frac{1}{3}^{(*)}$
&$\frac{3}{4}$&$\frac{1}{4}^{(*)}$
&$\frac{1}{2}$\\
  \hline \hline
 &$\epsilon_t(\cA)$ &1 &1 &1 & 1& 2& 3&4 
&1 &1 &2 
&1 &1 & 2 
& 1& 3 &1 \\
$\frac{5}{6}$  &$\sharp{\rm dc}$  &0 &0 &0 &0 &0 & 0&1 &0 &0 &0 &0 &0 
&0 &0&0&0\\
  &$\ocE$ &1 &1 &1 & 1& 2& 3&3 
&1 &1 &2 
&1 &1 
&2 & 1& 3 &1 \\  \hline
 &$\epsilon_t(\cA)$
&1&1&1&1&2&$\times$&$\times$ 
&1&1&2 
&1&1&$\times$ 
&1&$\times$&1 \\
$\frac{2}{3}$&$\sharp{\rm dc}$
&0&0&0&0&0& & 
&0&0&0
&0&0& 
&0& &0 \\ 
  &$\ocE$
&1&1&1&1&2&$\times$&$\times$ 
&1&1&2 
&1&1&$\times$ 
&1&$\times$&1 \\ \hline
  &$\epsilon_t(\cA)$  &2 &$\times$  &2 &2 &$\times$ & $\times$&$\times$ &
2 & $\times$&$\times$ & 2&$\times$ &$\times$ &2&$\times$& $\times$\\
$\frac{1}{3}$  &$\sharp{\rm dc}$  &1 & &1 &1 & & & &1 & & &1 & & &1& & \\ 
  &$\ocE$  &1 &$\times$  &1 &1 &$\times$ & $\times$&$\times$ &
1 & $\times$&$\times$ & 1&$\times$ &$\times$ &1&$\times$& $\times$\\
\hline
  &$\epsilon_t(\cA)$  & 5&$\times$ &$\times$ &$\times$ & $\times$
 &$\times$ &$\times$ &5 &$\times$ &$\times$ &$\times$ & $\times$& 
 $\times$& $\times$& $\times$& $\times$\\
 $\frac{1}{6}$  &$\sharp{\rm dc}$  &3 & & & & & & & 3& & & & & & & & \\ 
  &$\ocE$  & 2&$\times$ &$\times$ &$\times$ & $\times$
 &$\times$ &$\times$ &2 &$\times$ &$\times$ &$\times$ & $\times$& 
 $\times$& $\times$& $\times$& $\times$\\ 
 \hline
  &$\epsilon_t(\cA)$  &1 &3 & 1&1 &2 &1 &$\times$ & 1
&1 &2 &1 & 1 &1 &1&$\times$&1\\
$\frac{3}{4}$  &$\sharp{\rm dc}$   &0 &0 &0 &0 & 0&0 & & 0&0 &0 &0 &0 &0&0& &0 \\ 
  &$\ocE$  &1 &3 & 1&1 &2 &1 &$\times$ & 1
&1 &2 &1 &1 &1 &1&$\times$&1\\
\hline
 &$\epsilon_t(\cA)$  &3 &$\times$ &$\times$ & $\times$ &$\times$ &$\times$ 
&$\times$ &3 &$\times$ &$\times$ &3 &$\times$ &$\times$ & $\times$ &$\times$& $\times$\\
$\frac{1}{4}$   &$\sharp{\rm dc}$   &2 & & & & & & & 2 & & & 2& & & & & \\ 
 &$\ocE$  &1 &$\times$ &$\times$ & $\times$ &$\times$ &$\times$ 
&$\times$ &1 &$\times$ &$\times$ &1 &$\times$ &$\times$ & $\times$ &$\times$& $\times$\\
\hline
 &$\epsilon_t(\cA)$  &1 & $\times$ &1 &1 &$\times$ &1 &$\times$ &1 & 1
 &$\times$ & 1&1 &$\times$ &1& $\times$& $\times$\\
 $\frac{1}{2}$  &$\sharp{\rm dc}$  &0 & & 0& 0& & 0& & 0&0 & &0 & 0& &0& & \\ 
 &$\ocE$  &1 & $\times$ &1 &1 &$\times$ &1 &$\times$ &1 & 1
 &$\times$ & 1&1 &$\times$ &1& $\times$& $\times$\\ 
 \hline
\end{tabular}
\end{flushleft}
\end{small}

\noindent 
In this table, $\delta^{(i)}/\lambda^{(i)}$ is a covalency of genus $i$ for $i=1,2$. 
Note that, One may also consider
$\delta^{(2)}/\lambda^{(2)}=5/6,2/3,3/4.1/2$ as co-valencies of genus 1, 
but this is not the case for 1/3 and 1/4. For instance, compare  $\sharp{\rm dc}(5/6,1/4)=0$ with $\sharp{\rm dc}(1/4,5/6)=2$.

\bigskip

\begin{center}
{\bf Table VI: Invariants  
for non-separated annuli for $g \leq 2$ (Prop.7.6)} 
\end{center}

\begin{center}
\begin{tabular}{|c||c|c|c|c|c|c|c|} \hline
$\delta^{(1)}/\lambda^{(1)}$ 
&4/5&4/5&4/5&3/5&7/8&5/6&2/3\\
$\delta^{(2)}/\lambda^{(2)}$
&4/5&2/5&3/5&3/5&5/8&5/6&2/3\\
 \hline \hline
$\epsilon_t(\cA)$& 1&2 &2 &1 &1 &1 & 1\\
$\sharp{\rm dcon}$ &0 &0 &0 &0 & 0&0 &0 \\
\hline
\end{tabular}
\end{center}

\vspace{3cm}

\section{Unstable defects of Castelnuovo-Horikawa indices}
\label{TUD}

{\bf Table VII: \ 
The defects $\cI_0$ for non-mixed germs with $\overline{\cA}_{{\rm sep}}=\emptyset$ (Th.11.1)}

\bigskip

\begin{small}
\begin{tabular}{|c|l|} \hline
$\cI_0$&$\:\:\:\:\:\:\:\:\:\:\:\:\:\:\:\:\:\:\:\:
\:\:\:\:\:\:\:\:\:\:\:\:\:\:\:d_f\:\:\:({\rm type} \:\:\:{\rm auto.}\:\:\: {\rm dTV}\: )$\\
\hline
\hline
$4$&$[O, {\rm IV}(1,3)]$\\
\hline
$3$&$[A_1,\gamma \alpha_{4c}],\: [O, {\rm II}(2,6)]$\\
\hline
$2$&$[A_3,\gamma_{12b}^7],\: [A_0,\gamma s_{2c}],\:
 [H_1, {\rm III(0,1)};\alpha_{6ciii}, \:\alpha_{3uiii}], \:
 [O,{\rm III}(1,2)],\:[M,{\rm II}(1,9)]$\\
\hline
$1$&$[A_3,\gamma_{12b}^j, j=2,5,6],\:[A_3,\gamma_{9}^j, j=1,2], \:[A_3,\gamma_{8b}^4],\:
[A_2,\gamma \beta_{5b}],\:[A_0,\gamma s_{4}]$, \\
 &$
 [H_1, {\rm II(0,1)},\alpha_{6biii}],\:[H_1, {\rm III(0,1)},\alpha_{3ciii}], \:[O, {\rm II}(1,10)]$\\
\hline
$2\delta_P^*$&$[A_2,\gamma \beta_{5b}^j, j=2,4]$\\
\hline
$\delta_P^*$&$[A_2,\gamma \beta_{8}^5]$\\
\hline
$\delta_{Q_3}^*$&$[H_1, {\rm II(0,1)},\alpha_{6biii}^5,\alpha_{4biii}^3]$\\
\hline
 &$[A_3,\gamma_{12b}^j, j=1,3,4,8,9,10,11],\:[A_3,\gamma_{9}^j, 3 \leq j \leq 7], \:
[A_3,\gamma_{8b}^j, j=1,2,3,5,6,7]$,\\
$0$ &$ [A_3,\gamma_{7}^j, 1 \leq j \leq 6],\:
[A_2,\gamma \beta_{8a}^j, j=1,2,3,4,6,7],\:
[A_2,\gamma \beta_{5b}^3, \gamma \beta_{3b},\gamma \beta_{4a}],\:[A_1,\gamma \alpha_{2d}], \:
$\\
 &$[H_1, {\rm Id},\alpha_{aiii}^*], \:
 [H_1, {\rm II(0,1)},\alpha_{4biii},\:\alpha_{2biii}], \:
 [H_1, {\rm III(0,1)}, \alpha_{6ciii}^5,\:\alpha_{3ciii}^2],\:
 [H_0,\alpha s_{iii}^*],
 $\\
  &$ [O, {\rm Id}], \:
 [M, {\rm Id},{\rm II(0,1)},{\rm II(0,2)},{\rm IV(1,2)}]$\\
\hline
\end{tabular}
\end{small}

\bigskip

{\bf Table VIII: \ 
The defects $\cI_0$ for mixed  germs with $\overline{\cA}_{{\rm sep}}=\emptyset$ (Th.11.1)}
\vspace{-0.4cm}
\begin{small}
\begin{flushleft}
\begin{tabular}{|c|l|} \hline
$\cI_0$&$\:\:\:\:\:\:\:\:\:\:\:\:\:\:\:\:\:\:\:\:
\:\:\:\:\:\:\:\:\:\:\:\:\:\:\:d_f\:\:\:({\rm type} \:\:\:{\rm auto.}\:\:\: {\rm dTV}\: )$\\
\hline
\hline
$4$&$[A_3, \gamma_{4}^j, j=1,3],\:[E_{00}, {\rm IIb}, \alpha s_{2aii}],\:
[J, {\rm IIa}, \alpha_{2uii}\cdot s_{1iii}], \:
[N, {\rm IIa}, s_{1iii}\cdot s_{1iii}, s_{1iii}\cdot s_{2iii}],\:
$\\
 &$[L, {\rm II(1,8)}, {\rm IV(1,1)}]$\\
\hline
 &$[A_3,\gamma_{12a}^j, j=4,8], \:
 [A_3,\gamma_2],\:
[A_1,\gamma \alpha_{2c}], \:
[A_0,\gamma s_{6}^j, j=2,3],\:[A_0,\gamma s_{2a}],$\\
$3$ &$
 [E_{11}, {\rm IIa}, \alpha_{4bii}^2 \cdot \alpha_{2uii},\:\alpha_{2uii} \cdot \alpha_{2uii}],\:
[E_{10}, {\rm IIa}, \alpha_{2uii} \cdot \alpha s_{2bii}],
 [E_{11}, {\rm IIb}, \alpha_{aii}^{{\rm genII}}],$\\
 &$[E_{00}, {\rm IIb}, \alpha s_{1aii}],\:
 [J, {\rm IIa}, \alpha_{2bii} \cdot s_{1iii},\:  \alpha_{2uii} \cdot s_{2iii},\:
   \alpha s_{2bii} \cdot s_{1iii}],$\\
   &$[J, {\rm IIa},\alpha s_{2bii} \cdot s_{2iii},\: \alpha s_{2b'ii} \cdot s_{1iii}],\:
[N, {\rm IIa}, s_{2iii} \cdot s_{2iii}],\:
[N, {\rm IIb}, s_{1iii},s_{2iii}]$\\
\hline
$\delta_{P}^*+2$&$[A_2,\gamma \beta_{5a}]
$\\
\hline
$\delta_{Q_1}^*+2$&$ [E_{11}, {\rm IIb}, \alpha_{4aii}^{3}, \alpha_{3aii}^2] $\\
\hline
 &$[A_3,\gamma_{14}^j, j=3,5,9],\:[A_3,\gamma_{8a}^3, \gamma_{8a}^4],\:
[A_2,\gamma \beta_{6a}^3],\:
 [A_2,\gamma \beta_{6b}^3, \:\gamma \beta_{6c}^5],\:
 [A_1,\gamma \alpha_{1}, \:\gamma \alpha_{2a},\:\gamma \alpha_{2b}], \:
 $\\
 &$  [A_1,\gamma \alpha_{4b}^j, 1 \leq j \leq 3],\:
 [A_0,\gamma s_{2b}],\:
 [E_{11}, {\rm IIa}, \alpha_{4bii}^2 \cdot \alpha_{4bii}^2, \:
 \alpha_{6bii} \cdot \alpha _{2uii}, \:\alpha _{4bii} \cdot \alpha _{2uii}],\:
$\\
$2$ &$ [E_{11}, {\rm Ib}, \alpha _{1aii}],\:[E_{10}, {\rm IIa}, \alpha_{4bii}^2 \cdot \alpha s_{2bii}, \:
 \alpha_{4bii}^2 \cdot \alpha s_{2b'ii}, \:\alpha_{2uii} \cdot \alpha s_{2b'ii}],\:
$\\
 &$  [E_{00}, {\rm Ia}, \alpha s_{2aii} \cdot \alpha s_{2aii}],[E_{00}, {\rm IIa},\alpha s_{2bii} \cdot \alpha s_{2bii},\:\alpha s_{2bii} \cdot \alpha s_{2b'ii}],\:
 [J, {\rm IIa},\alpha_{bii}^{{\rm gen}} \cdot s_{1iii}],$\\
 &$ [J, {\rm IIa},\alpha_{2bii} \cdot s_{2iii}, \:\alpha_{2b'ii} \cdot s_{2iii}],\:
  [N, {\rm Ib}, s_{1iii}], \:
[L, {\rm II(0,2)}, {\rm II(1,7)}]$\\
\hline
$\delta_P^*+1$&$[A_2,\gamma \beta_{5a}^2,\:\gamma \beta_{6a}^4,\:
\gamma \beta_{6a}^5],\:[A_1,\gamma \alpha_{4a}^3]$\\
\hline
$\delta_{Q_4}^*+1$&$[L, {\rm III(0,1)}]$\\
\hline
\end{tabular}
\end{flushleft}

\begin{flushright}
(Table VIII continued)
\end{flushright}

\pagebreak


\begin{flushleft}
\begin{tabular}{|c|l|} \hline
 &$[A_3, {\rm Id}], \:[A_3,\gamma_{14}^j, j=4,10,11],\:[A_3,\gamma_{12a}^3,\gamma_{12a}^9],\:
 [A_3,\gamma_{8a}^5], \:[A_2,\gamma \beta_{10b}^j, j=1,3,5,7],$\\
 &$
[A_2,\gamma \beta_{6b},\:\gamma \beta_{6c}],\:\:[A_2,\gamma \beta_{1}],\:
[A_1,\gamma \alpha_{4a}, \gamma \alpha_{4a}^2,\:
[A_0,\gamma s_{1}],\: [A_0,\gamma s_{6}],\:
$\\
 &$[E_{11}, {\rm Ia},\alpha_{1aii} \cdot \alpha_{1aii}],\:
 [E_{10}, {\rm Ia},\alpha s_{1aii} \cdot \alpha_{1aii},\:
\alpha s_{2aii} \cdot \alpha_{aii}^{{\rm gen}}],\:$\\
 &$[E_{00}, {\rm Ia},\alpha s_{1aii} \cdot \alpha s_{1aii},\:
\alpha s_{1aii} \cdot \alpha s_{2aii}]$\\
$1$  &$ [E_{11}, {\rm IIa}, \alpha_{6bii} \cdot \alpha_{6bii},\: \alpha_{6bii} \cdot \alpha_{4bii},\:
 \alpha_{6bii} \cdot \alpha_{4bii}^2,\:\alpha_{6bii}^5 \cdot \alpha_{4bii}^2,
 \alpha_{4bii} \cdot \alpha_{4bii}^2,\:\alpha_{4bii}^3 \cdot \alpha_{4bii}^2],\:$\\
  &$ [E_{11}, {\rm IIa},
  \alpha_{6bii}^5 \cdot \alpha_{2uii},\:\alpha_{4bii}^3 \cdot \alpha_{2uii}],\:
   [E_{10}, {\rm IIa},\alpha_{6bii} \cdot \alpha s_{2bii},\:
   \alpha_{6bii}^5 \cdot \alpha s_{2bii}, \:\alpha_{4bii} \cdot \alpha s_{2bii}], \:$\\
   &$[E_{10}, {\rm IIa},
   \alpha_{4bii}^3 \cdot \alpha s_{2bii}, \:\alpha_{6bii} \cdot \alpha s_{2b'ii}, 
   \:\alpha_{4bii} \cdot \alpha s_{2b'ii}],$\\
  &$ [E_{00}, {\rm IIa},\alpha s_{2b'ii} \cdot \alpha s_{2b'ii}],\:
  [E_{11}, {\rm Ib}, \alpha_{aii}^{{\rm gen}}], \: 
   [E_{00}, {\rm Ib}, \alpha s_{1aii}, \: \alpha s_{2aii}], \:   $\\
  &$
 [J, {\rm Ia},\alpha_{1aii} \cdot s_{1iii}, \:s_{1ii} \cdot s_{1iii}],\:
  [J, {\rm Ia}, s_{2ii} \cdot s_{1iii},
 \:s_{2ii} \cdot s_{2iii}], \: [J, {\rm IIa},\alpha_{bii}^{{\rm gen}} \cdot s_{2iii}],
$\\
 &$[N, {\rm Ib}, s_{2iii}],\:[L, {\rm Id},{\rm II(0,1)},{\rm II(1,5)}, {\rm IV(1,1)}]$\\
\hline
$2\delta_{Q_1}^*$&$[E_{10}, {\rm Ia}, \alpha s_{2aii} \cdot \alpha_{4aii}^3, \: 
\alpha s_{2aii} \cdot \alpha_{3aii}^2] 
$\\
\hline
$\delta_{Q_1}^*$&$ [E_{11}, {\rm IIa}, \alpha_{6bii}^5 \cdot \alpha_{4bii}]$\\
\hline
 &$[A_3,\gamma_{14}^j, j=1,2,6,7,8,12,13],\:
[A_3,\gamma_{12a}^j, j=1,2,5,6,7,10,11],
$ \\
 &$[A_3,\gamma_{8a}^j, j=1,2,6,7],\:
 [A_2,\gamma \beta_{5a}^3, \gamma \beta_{5a}^4],\:
 [A_2,\gamma \beta_{6a}, \gamma \beta_{6a}^2],\:
 [A_2,\gamma \beta_{10b}^9,\:\gamma \beta_{6b}^5],\:  
$\\
$0$ &$  [E_{11}, {\rm Ia}, (\alpha_{aii})^{{\rm small}}], \:
 [E_{10}, {\rm Ia},\alpha s_{1aii} \cdot \alpha_{aii}^{{\rm gen}}],$\\
 &$ [E_{11}, {\rm IIa},\alpha_{6bii} \cdot \alpha_{6bii}^5,\:
  \alpha_{6bii} \cdot \alpha_{4bii}^3,\:
  \alpha_{4bii} \cdot \alpha_{4bii}^3,\:
  \alpha_{4bii}^3 \cdot \alpha_{4bii}^3],$\\
 &$ [E_{10}, {\rm IIa},\alpha_{6bii}^5 \cdot \alpha s_{2b'ii},\: \alpha_{4bii}^3 \cdot \alpha s_{2b'ii}]$,\\
  &$[J, {\rm Ia},\alpha_{aii}^{{\rm genI}} \cdot s_{1iii}, \:
  \alpha_{aii}^{{\rm genII}} \cdot s_{2iii}, \:
  s_{1ii} \cdot s_{2iii}],\:
[L, {\rm IV(0,1)}]$ \\
\hline
$3\delta_{Q_1}^*-1$&$[E_{11}, {\rm Ia}, \alpha_{4aii}^3 \cdot \alpha_{3aii}]$\\
\hline
$2\delta_{Q_1}^*-1$&$ [E_{11}, {\rm Ia}, (\alpha_{aii})^{{\rm big}}], \:
[J, {\rm Ia},\alpha_{4aii}^3 \cdot s_{2iii}, \alpha_{3aii}^2 \cdot s_{2iii}]$\\
\hline
$\delta_{Q_1}^*-1$&$
[E_{11}, {\rm IIa}, \alpha_{6bii}^5 \cdot \alpha_{6bii}^5, \:
\alpha_{6bii}^5 \cdot \alpha_{4bii}^3]$ \\
\hline
\end{tabular}
\end{flushleft}
\end{small}

{\bf Table IX: \  
The defects $\cI_0$ for non-mixed germs with $\*{\cA}_{{\rm sep}}
\not=\emptyset$ (Th.11.1)}

\begin{small}
\begin{flushleft}
\begin{tabular}{|c|l|} \hline
$\cI_0$&$\:\:\:\:\:\:\:\:\:\:\:\:\:\:\:\:\:\:\:\:
\:\:\:\:\:\:\:\:\:\:\:\:\:\:\:d_f\:\:\:({\rm type} \:\:\:{\rm auto.}\:\:\: {\rm dTV}\: )$\\
\hline
\hline
$\delta_{P_1}^*+\delta_{P_2}^*+4$&
$[C_{001}, \alpha_{3aii}^2 \cdot \alpha s_{2i} \cdot \alpha s_{2i}]$ \\
\hline
$4$
 &$[D_{000}, {\rm II(1,1)}, \alpha s_{2i}, \alpha s_{2i}]$\\
\hline
$\delta_{P_1}^*+\delta_{P_2}^*+3$&$[C_{101}, \alpha_{3aii}^2 \cdot \alpha s_{2i}], \:
 [C_{001}, \alpha_{3aii} \cdot \alpha s_{2i} \cdot \alpha s_{2i}]
$\\
\hline
$\delta_{P}^*+3$&$ [C_{111}, {\rm II(1,1)}, \alpha_{6bii} \cdot *],\:
[C_{001}, {\rm II(1,1)}, \alpha_{6bii}^5 \cdot \alpha s_{2i}]$\\
\hline
$\delta_{P_1}^*+3$&$ [C_{001}, \alpha_{3aii}^2 \cdot \alpha s_{1i} \cdot \alpha s_{2i}], \:
[D_{100}, {\rm II(1,1)}, \alpha s_{2i}]$\\
\hline
$3$&$
[B_{20}, \beta_{6ai}^3 \cdot \alpha s_{2i}], \:
[B_{00}, \beta s_{2ai} \cdot \alpha s_{2i}],\:
[D_{110}, {\rm II(1,1)}, \alpha s_{2i}], $\\
 &$[D_{000}, {\rm Id}, \alpha s_{2i} \cdot \alpha s_{2i} \cdot \alpha s_{2i}],\:
 [D_{000}, {\rm II(1,1)}, \alpha s_{1i} \cdot \alpha s_{2i}],\:
 [D_{000}, {\rm III(1,1)}, \alpha s_{2i}]$\\
\hline
$2\delta_{P}^*+2$&$[B_{21}, \beta_{5ai}^3 \cdot *], \:
[B_{20}, \beta_{5ai}^3 \cdot \alpha s_{2i}]
$\\
\hline
$\delta_{P_1}^*+\delta_{P_2}^*+2$&$[C_{111}, \alpha_{3aii}^2 \cdot *]
$\\
\hline
$\delta_{P}^*+2$&$[B_{21}, \beta_{6ai}^3 \cdot *], \:
[B_{20}, \beta_{6ai}^j \cdot \alpha s_{2i}, j=4,5], \:
[B_{10}, \beta \alpha_{4i}^3 \cdot \alpha s_{2i}]$,\\
  &$ [C_{111}, {\rm II(1,1)}, \alpha_{6bii}^5 \cdot *],\:
[I_0, {\rm III(0,1)}, s_{3iiii}^2]
$\\
\hline
$\delta_{P_1}^*+2$&$[C_{101}, \alpha_{3aii} \cdot \alpha s_{2i}], \:
[C_{101}, \alpha_{3aii}^2 \cdot \alpha s_{1i}], \:
 [C_{001}, \alpha_{3aii} \cdot \alpha s_{1i} \cdot \alpha s_{2i}], $\\
 &$ [D_{100}, {\rm II(1,1)}, \alpha s_{1i}]$\\
\hline
\end{tabular}
\end{flushleft}

\begin{flushright}
(Table IX continued)
\end{flushright}

\pagebreak

\begin{flushleft}
\begin{tabular}{|c|l|} \hline
$\delta_{P_3}^*+2$&$[D_{111}, {\rm II(1,1)}]$ \\
\hline
 &$[B_{20}, \beta_{6ai}^3 \cdot \alpha s_{1i}, \:\beta_{5ai}^3 \cdot \alpha s_{1i}],\:
[B_{10}, \beta \alpha_{4i}^2 \cdot \alpha s_{2i}],
 [C_{001}, \alpha_{3aii}^2 \cdot \alpha s_{1i} \cdot \alpha s_{1i}],$ \\
$2$ &$[C_{001}, {\rm II(1,1)}, \alpha_{6bii}^5 \cdot \alpha s_{1i}], \:
 [D_{111}, {\rm III(1,1)}], \:
 [D_{110}, {\rm II(1,1)}, \alpha s_{1i}], \: 
 $\\
  &$[D_{100}, {\rm Id}, \alpha s_{2i} \cdot \alpha s_{2i}],\:
  [D_{000}, {\rm Id}, \alpha s_{1i} \cdot \alpha s_{2i} \cdot \alpha s_{2i}],$\\
  &$[D_{000}, {\rm II(1,1)}, \alpha s_{1i} \cdot \alpha s_{1i}],\:
  [D_{000}, {\rm III(1,1)}, \alpha s_{1i}]$\\
\hline
$\delta_{\bP}^I+2\delta_{\bP}^{II}+1$&$ [C_{111}, \alpha_{3aii} \cdot *]$ 
\\
\hline
$3\delta_{P}^*+1$&$[B_{21}, \beta_{5aii}^4 \cdot \alpha_{4i}^3]
$\\
\hline
$2\delta_{P}^*+1$&$[I_0, {\rm III(0,1)}, s_{3iiii}]$\\
\hline
$\delta_{P}^*+1$&$[B_{21}, \beta_{6ai}^4 \cdot *, \:\beta_{6ai}^5 \cdot *, \:
\beta_{5ai}^4 \cdot \alpha_i^{{\rm genII}}], \:[B_{20}, \beta_{5ai}^4 \cdot \alpha s_{2i}], \:
$\\
 &$[I_1, {\rm II(0,1)}], \:
 [I_1, {\rm III(0,1)}, s_{3iiii}^2]
$\\
\hline
$\delta_{P_1}^*+1$&$[C_{101}, \alpha_{3aii} \cdot \alpha s_{1i}]
$\\
\hline
 &$[B_{20}, \beta_{6ai}^j \cdot \alpha s_{2i}, j=1,2], \:
[B_{20}, \beta_{6ai}^j \cdot \alpha s_{1i}, j=4,5], \:
[B_{20}, \beta_{5ai}^4 \cdot \alpha s_{1i}], $\\
$1$ &$[B_{10}, \beta \alpha_{4i} \cdot \alpha s_{2i}],
 [C_{001}, \alpha_{3aii} \cdot \alpha s_{1i} \cdot \alpha s_{1i}], \:
 [D_{110}, {\rm Id}, \alpha s_{2i}],\:
 [D_{100}, {\rm Id}, \alpha s_{1i} \cdot \alpha s_{2i}],$ \\
  &$[D_{000}, {\rm Id}, \alpha s_{1i} \cdot \alpha s_{1i} \cdot \alpha s_{2i}],\:
   [I_0, {\rm Id}, {\rm II(0,1)}, \alpha s_{2i}]$\\
\hline
$3\delta_{P}^*$&$[B_{21}, \beta_{5ai} \cdot *],\:
[B_{20}, \beta_{5ai} \cdot \alpha s_{2i}]$ 
\\
\hline
$2\delta_{P}^*$&$[B_{21}, \beta_{6ai}^2 \cdot *, \:\beta_{5ai}^2 \cdot *],\:
[B_{20}, \beta_{5ai}^2 \cdot \alpha s_{2i}], \:
[I_1, {\rm III(0,1)}, s_{3iiii}]$ 
\\
\hline
 &$[B_{21}, \beta_{6ai} \cdot *],\:
[B_{20}, \beta_{6ai}^j \cdot \alpha s_{1i}, j=1,2], \:
[B_{20}, \beta_{5ai}^j \cdot \alpha s_{1i}, j=1,2], \:$ \\
$0$ &$[D_{111}, {\rm Id}],\:[D_{110}, {\rm Id}, \alpha s_{1i}],\:
 [D_{100}, {\rm Id}, \alpha s_{1i} \cdot \alpha s_{1i}],\:
  [D_{000}, {\rm Id}, \alpha s_{1i} \cdot \alpha s_{1i} \cdot \alpha s_{1i}],\:$\\
  &$[I_1, {\rm Id}], \:
  [I_0, {\rm Id}, {\rm II(0,1)}, \alpha s_{1i}]$\\
\hline
\end{tabular}
\end{flushleft}
\end{small}


{\bf Table X: \   
The defects $\cI_0$ for mixed germs with $\overline{\cA}_{{\rm sep}}
\not=\emptyset$ (Th.11.1)}

\vspace{-0.5cm}
\begin{small}
\begin{flushleft}
\begin{tabular}{|c|l|} \hline
$\cI_0$&$\:\:\:\:\:\:\:\:\:\:\:\:\:\:\:\:\:\:\:\:
\:\:\:\:\:\:\:\:\:\:\:\:\:\:\:d_f\:\:\:({\rm type} \:\:\:{\rm auto.}\:\:\: {\rm dTV}\: )$\\
\hline
\hline

$\delta_{P_1}^*+\delta_{P_2}^*+5$&$
[C_{001}, \alpha_{4aii}^3 \cdot \alpha s_{2i} \cdot \alpha s_{2i}]$\\
\hline
$5$&$[C_{000},\alpha s_{2aii} \cdot \alpha s_{2i} \cdot \alpha s_{2i}], \:
 [C_{001},{\rm II(1,1)}, \alpha_{4bii} \cdot \alpha s_{2i}]$\\
\hline
$\delta_{P_1}^*+\delta_{P_2}^*+4$&$[C_{101}, \alpha_{4aii}^3 \cdot \alpha s_{2i}], \:
[C_{001}, \alpha_{4aii}^2 \cdot \alpha s_{2i} \cdot \alpha s_{2i}]$\\
\hline
$\delta_{P}^*+4$&$[B_{00}, \beta s_{4i}^3 \cdot \alpha s_{2i}],\:
[C_{111}, {\rm II(1,1)}, \alpha_{4bii} \cdot *]
$\\
\hline
$\delta_{P_1}^*+4$&$ [C_{001}, \alpha_{4aii}^3 \cdot \alpha s_{1i} \cdot \alpha s_{2i}],\:
[C_{100},\alpha s_{2aii} \cdot \alpha s_{2i}], \:$\\
\hline
 &$[B_{00}, \beta s_{4i}^2 \cdot \alpha s_{2i}],\:
[C_{000},\alpha s_{2aii} \cdot \alpha s_{1i} \cdot \alpha s_{2i}],\:
 [C_{001}, {\rm II(1,1)}, \alpha_{4bii} \cdot \alpha s_{1i}, \:\alpha_{2uii} \cdot \alpha s_{2i}],
$ \\
$4$ &$ [C_{001}, {\rm II(1,1)}, \alpha_{6bii} \cdot \alpha s_{2i}],
 [C_{000}, {\rm II(1,1)}, \alpha s_{2b'ii} \cdot \alpha s_{1i}],
 [F, {\rm IIa},\alpha s_{2i} \cdot \alpha s_{2i}], 
 $\\
  &$[F, {\rm IIb}, \alpha s_{2i}], \:
  [G, {\rm IIa}, \alpha_{2uii} \cdot \alpha s_{2i}], \:
  [K, {\rm IIa},\alpha s_{2i} \cdot s_{1iii}, \:\alpha s_{2i} \cdot s_{2iii}]$\\
\hline
$\delta_{P_1}^*+\delta_{P_2}^*+3$&$[C_{111}, \alpha_{4aii}^3 \cdot *],\:
 [C_{001}, \alpha_{1aii} \cdot \alpha s_{2i} \cdot \alpha s_{2i},\:
 \alpha_{4aii} \cdot \alpha s_{2i} \cdot \alpha s_{2i}], \:
 [C_{110}, \alpha s_{2aii} \cdot *]$\\
\hline
$\delta_{P}^*+\delta_{Q_1}^*+3$&$[B_{10}, \beta \alpha_{6i}^4 \cdot \alpha s_{2i}]
$\\
\hline
$\delta_{P}^*+3$&$[B_{20}, \beta_{10i}^j \cdot \alpha s_{2i}, j=7,8,9], \:
[B_{20}, \beta_{8i}^j \cdot \alpha s_{2i}, j=6,7],\:
[B_{10}, \beta \alpha_{6i}^5 \cdot \alpha s_{2i}],$\\
 &$  [B_{01}, B_{00}, \beta s_{4i}^j \cdot *^{{\rm gen}}, j=2,3],\:
 [G, {\rm IIa},\alpha_{2uii} \cdot \alpha_{i}^*],\:
 [K, {\rm IIa},\alpha_{i}^* \cdot s_{1iii}, \:\alpha_{i}^* \cdot s_{2iii}]$\\
\hline
$\delta_{P_1}^*+3$&$[C_{101}, \alpha_{4aii}^3 \cdot \alpha s_{1i}, \:
 \alpha_{4aii}^2 \cdot \alpha s_{2i}],\:
  [C_{001}, \alpha_{4aii}^2 \cdot \alpha s_{1i} \cdot \alpha s_{2i}], \:
  [C_{100},\alpha s_{2aii} \cdot \alpha s_{1i}], $\\
  &$ [F, {\rm IIa},\alpha_{i}^* \cdot \alpha s_{2i}],\:
  [G, {\rm IIa}, 
 \alpha s_{2bii} \cdot \alpha s_{2i}, \:
\alpha s_{2b'ii} \cdot \alpha s_{2i}]
  $\\
\hline
\end{tabular}
\end{flushleft}

\begin{flushright}
(Table X continued)
\end{flushright}

\begin{flushleft}
\begin{tabular}{|c|l|} \hline
 &$[B_{10}, \beta \alpha_{6i}^3 \cdot \alpha s_{2i}],\:
 [C_{001},\alpha_{4aii}^3 \cdot \alpha s_{1i} \cdot \alpha s_{1i}], \: $\\
 &$[C_{000},\alpha s_{1aii} \cdot \alpha s_{2i} \cdot \alpha s_{2i}, \: 
\alpha s_{2aii} \cdot \alpha s_{1i} \cdot \alpha s_{1i}], \:
[C_{111}, {\rm II(1,1)}, \alpha_{2uii} \cdot *],$ \\
 &$
  [C_{001}, {\rm II(1,1)}, \alpha_{4bii}^3 \cdot \alpha s_{2i}, \:\alpha_{2bii} \cdot \alpha s_{2i}, \:
  \alpha_{2uii} \cdot \alpha s_{1i},\:\alpha_{6bii} \cdot \alpha s_{1i}],$\\
$3$  &$
[C_{110},{\rm II(1,1)}, \alpha_{2bii} \cdot *], \:
   [C_{000}, {\rm II(1,1)}, \alpha s_{2bii} \cdot \alpha s_{2i}, \:\alpha s_{2b'ii} \cdot \alpha s_{2i}],
   $\\
  &$[F, {\rm Ia},\alpha s_{2i} \cdot \alpha s_{2i}],\:
  [F, {\rm IIa},\alpha s_{1i} \cdot \alpha s_{2i}, \:
   \alpha_{2bii} \cdot \alpha s_{2i}, \:
    \alpha_{2uii} \cdot \alpha s_{1i}],\:
      [F, {\rm Ib},\alpha s_{2i}],\:
   $\\
  &$ [F, {\rm IIb},\alpha_{i}^*, \:\alpha s_{1i}],\:
[G, {\rm IIa},
  \alpha s_{2bii} \cdot \alpha s_{2i}, \:
  \alpha s_{2b'ii} \cdot \alpha s_{2i}],\:
 [K, {\rm IIa},\alpha s_{1i} \cdot s_{1iii}, \:\alpha s_{1i} \cdot s_{2iii}]
 $\\
\hline
$2\delta_{P}^*+2$&$[B_{21}, \:\beta_{10i}^9 \cdot \alpha_{6i}, \:\beta_{8i}^7 \cdot \alpha_{6i}]$ 
\\
\hline
$\delta_{P_1}^*+\delta_{P_2}^*+2$&$[C_{111}, \alpha_{2aii} \cdot *],\:
 [F, {\rm IIa}, \alpha_i^* \cdot \alpha_i^*]
 $\\
\hline
$\delta_{P}^*+\delta_{Q_1}^*+2$&$[B_{11}, B_{10},\beta \alpha_{6i}^4 \cdot *^{{\rm gen}}]$\\
\hline
$\delta_{P}^*+2$&$[B_{21}, \beta_{10i}^7 \cdot *, \:\beta_{10i}^8 \cdot *, \:
\:\beta_{10i}^9 \cdot \alpha_i^{{\rm genI}}, \:
\beta_{8i}^6 \cdot *, \:\beta_{8i}^7 \cdot \alpha_i^{{\rm genI}}],\:
[B_{20}, \beta_{10i}^6 \cdot \alpha s_{2i}, \:\beta_{8i}^5 \cdot \alpha s_{2i}], \:$\\
 &$[B_{11}, B_{10}, \beta \alpha_{6i}^j \cdot *^{{\rm gen}}, j=3,5],\:
 [B_{01}, B_{00}, \beta s_{2ai} \cdot *^{{\rm gen}}],\:$\\
 &$[C_{111}, {\rm II(1,1)}, \alpha_{4bii}^3 \cdot *],\:
  [G, {\rm IIa},\alpha_{2bii} \cdot \alpha_{i}^*, \:
  \alpha s_{2bii} \cdot \alpha_{i}^*, \:
  \alpha s_{2b'ii} \cdot \alpha_{i}^*]$\\
\hline
$\delta_{P_1}^*+2$&$[C_{101}, \alpha_{4aii}^2 \cdot \alpha s_{1i}, 
\: \alpha_{4aii} \cdot \alpha s_{2i}], \:
[C_{001}, \alpha_{1aii} \cdot \alpha s_{1i} \cdot \alpha s_{2i},\:
 \alpha_{4aii} \cdot \alpha s_{1i} \cdot \alpha s_{2i}],
$\\
 &$ [F, {\rm IIa}, \alpha_i^* \cdot \alpha s_{1i}]
$\\
\hline
 &$[B_{20}, \beta_{1i} \cdot \alpha s_{2i}],\:
[B_{20}, \beta_{10i}^j \cdot \alpha s_{1i}, j=7,8,9],\:
[B_{20}, \beta_{10i}^j \cdot \alpha s_{2i}, j=2,4,5],\:$ \\
 &$ [B_{20}, \beta_{8i}^j \cdot \alpha s_{2i},j=3,4],\:
 [B_{20}, \beta_{8i}^j \cdot \alpha s_{1i},j=6,7],\:
 [B_{10}, \beta \alpha_{6i}^2 \cdot \alpha s_{2i}],$\\
  &$[B_{00}, \beta s_{1i} \cdot \alpha s_{2i},\:\beta s_{4i} \cdot \alpha s_{2i}],
  [C_{101}, \alpha_{1aii} \cdot \alpha s_{2i}],\:
  [C_{001}, \alpha_{4aii}^2 \cdot \alpha s_{1i} \cdot \alpha s_{1i}],\:
$\\
$2$ &$ [C_{100},\alpha s_{1aii} \cdot \alpha s_{2i}], \:
 [C_{000},\alpha s_{1aii} \cdot \alpha s_{1i} \cdot \alpha s_{2i}], \:
 [C_{111}, {\rm II(1,1)}, \alpha_{2bii} \cdot *],
 $\\
 &$  [C_{001},{\rm II(1,1)}, \alpha_{4bii}^3 \cdot \alpha s_{1i},\:
 \alpha_{2bii} \cdot \alpha s_{1i}], \:$\\
   &$[C_{110},{\rm II(1,1)}, \alpha_{2b'ii} \cdot *],\:
    [C_{000}, {\rm II(1,1)}, \alpha s_{2bii} \cdot \alpha s_{1i}],\:
 $\\
 &$ [F, {\rm Ia}, \alpha_i^* \cdot \alpha s_{2i}],\:
 [F, {\rm Ia},\alpha s_{1i} \cdot \alpha s_{2i}],\:
 [F, {\rm IIa},\alpha s_{1i} \cdot \alpha s_{1i}],\:
 [F, {\rm Ib},\alpha_i^*, \: \alpha s_{1i}],\:$\\
  &$ [G,  {\rm Ia}, \alpha_{1aii} \cdot \alpha s_{2i}, \:
 \alpha s_{aii}^* \cdot \alpha s_{2i}, \:
  \alpha s_{2aii} \cdot \alpha_{1i}],$\\
 &$[G, {\rm IIa}, \alpha_{bii}^{{\rm gen}} \cdot \alpha s_{2i}, \:
 \alpha_{2bii} \cdot \alpha s_{1i}, \:
 \alpha s_{2bii} \cdot \alpha s_{1i}, \:
\alpha s_{2b'ii} \cdot \alpha s_{1i}]
 $\\
\hline
$\delta_{\bP}^I+3\delta_{\bP}^{II}+1$&$ [C_{111}, \alpha_{4aii} \cdot *]$ 
\\
\hline
$3\delta_{P}^*+1$&$[B_{21}, \beta_{10i}^2 \cdot *]$ 
\\
\hline
$2\delta_{P}^*+1$&$[B_{21}, \beta_{10i}^4 \cdot *, \:\beta_{8i}^3 \cdot *],\:
$ 
\\
\hline
$\delta_{P}^*+1$&$[B_{21}, \beta_{10i}^5 \cdot *, \:\beta_{10i}^6 \cdot *, \:
\beta_{8i}^4 \cdot *, \:\beta_{8i}^5 \cdot *],\:
[B_{20}, \beta_{10i}^6 \cdot \alpha s_{2i}],\:
[B_{11}, B_{10}, \beta \alpha_{6i}^2 \cdot *^{{\rm gen}}], 
$\\
 &$[B_{11}, B_{10}, \beta \alpha_{4i}^j \cdot *^{{\rm gen}},j=1,2,3],\:
 [B_{01}, B_{00}, \beta s_{4i} \cdot *^{{\rm gen}}],\:
  [G, {\rm IIa},\alpha_{bii}^{{\rm gen}} \cdot \alpha_{i}^*]$\\
\hline
$\delta_{P_1}^*+1$&$[C_{101}, \alpha_{4aii} \cdot \alpha s_{1i}],\:$\\
\hline
 &$[B_{21}, \beta_{1i} \cdot *],\:[B_{20}, \beta_{1i} \cdot \alpha s_{1i}],\:
[B_{20}, \beta_{10i}^j \cdot \alpha s_{1i}, j=2,4,5,6],\:
$ \\
 &$[B_{20}, \beta_{10i}^j \cdot \alpha s_{2i}, j=1,3],\:
 [B_{20}, \beta_{8i}^j \cdot \alpha s_{2i},j=1,2],\:
 [B_{20}, \beta_{8i}^j \cdot \alpha s_{1i},j=3,4,5],\:$
 \\
  &$[B_{11}, B_{10}, \beta \alpha_{1i} \cdot *^{{\rm gen}}], \:
  [B_{10}, \beta \alpha_{1i} \cdot \alpha s_{2i}, \:\beta \alpha_{6i} \cdot \alpha s_{2i}], \:
  [B_{01}, B_{00}, \beta s_{1i} \cdot *^{{\rm gen}}],\:
 $\\
 $1$ &$ [C_{111}, \alpha_{1aii} \cdot *],\:
  [C_{101}, \alpha_{1aii} \cdot \alpha s_{1i}],\:
  [C_{001}, \alpha_{\ell aii} \cdot \alpha s_{1i} \cdot \alpha s_{1i}, \ell=1,4], \:
   $\\
   &$[C_{110},\alpha s_{1aii} \cdot *],\:
    [C_{100},\alpha s_{1aii} \cdot \alpha s_{1i}], \:
   [C_{000},\alpha s_{1aii} \cdot \alpha s_{1i} \cdot \alpha s_{1i}],$\\
 &$[F, {\rm Ia}, \alpha_i^* \cdot \alpha_i^*, \: \alpha_i^* \cdot \alpha s_{1i},\:
   \alpha s_{1i} \cdot \alpha s_{1i}, ],$\\
  &$[G,  {\rm Ia}, \alpha_{aii}^{{\rm gen}} \cdot \alpha s_{2i}, \:
 \alpha_{1aii} \cdot \alpha_i^*, \:
  \alpha_{1aii} \cdot \alpha s_{1i}, \:
  \alpha s_{aii}^{*} \cdot \alpha s_{1i}, \:
  \alpha s_{2aii} \cdot \alpha_{i}^{{\rm gen}}, 
  \: \alpha s_{1aii} \cdot \alpha_{1i}],$\\
  &$
 [G, {\rm IIa}, \alpha_{bii}^{{\rm gen}} \cdot \alpha s_{1i}], \:
 [K, {\rm Ia},\alpha s_{2i} \cdot s_{iii}^*]$\\
\hline

\end{tabular}
\end{flushleft}

\begin{flushright}
(Table X continued)
\end{flushright}

\pagebreak

\begin{flushleft}
\begin{tabular}{|c|l|} \hline
$3\delta_{P}^*$&$[B_{21}, \beta_{10i}^3 \cdot *, \: \beta_{8i}^2 \cdot *]$ 
\\
\hline
$0$ &$[B_{21}, \beta_{10i} \cdot *, \:\beta_{8i} \cdot \alpha_i],\:
[B_{20}, \beta_{10i}^j \cdot \alpha s_{1i},j=1,3],\:
[B_{20}, \beta_{8i}^j \cdot \alpha s_{1i},j=1,2]$,\:\\
 &$[B_{11}, B_{10}, \beta \alpha_{6i} \cdot *^{{\rm gen}}], \: 
[G,  {\rm Ia}, \alpha_{aii}^{{\rm gen}} \cdot \alpha_i^*, \:
 \alpha_{aii}^{{\rm gen}} \cdot \alpha s_{1i}, \:
  \alpha_{1aii} \cdot \alpha_{i}^{{\rm gen}}],\:
[K,  {\rm Ia}, \alpha_{i}^{*} \cdot s_{iii}^*,\:\alpha s_{1i} \cdot s_{iii}^*]$\\
\hline
\end{tabular}
\end{flushleft}

\end{small}

\bigskip


\section{Classification of multiple fibers for $g=3$}
\label{TCM}

We comments on the notations of 
the following Table XI. Straight or curved line
means an irreducible component or a chain of nonsingular rational 
curves in $F$. They meet transversally at crossing points.
We assign the multiplicity of a component 
or the sequence of multiplicities 
in each line.
If a component is not a non-singular rational curve, it 
is an non-singular elliptic curve or a non-singular genus two 
curve, which is also assigned beside the line. 
(Compare with the notations in \cite[Table I]{AI}.)
$2D$ is a double of an elliptic tail, i.e. a configuration of a degenerate 
elliptic curve in \cite[\S6]{Kodaira}.
If a tree is a $K$-chain or $L$-chain in Remark \ref{Remtree}, 
we use a dark line and assign $K$ or $L$ beside it. 

For instance, the graph  (4) means the irreducible decomposition 
$F=2E_1+2C_1+2E_2+2C_2$ with $E_1C_1=E_2C_1=1, E_2C_2=2$ where $E_1$ is a 
non-singular elliptic curve, $E_2$ is 
a non-singular rational curve, 
$C_1$ is a $K$-chain and $C_2$ is a zero-chain (in Remark \ref{Remtree}) 
such that multiplicities of all the components of $C_1$ and $C_2$ are 2, 
etc.

\bigskip

\begin{center}
{\bf Table XI: \ Configurations of multiple fibers 
(Cor.\ref{multipleF})}
\end{center}

\vspace{-0.4cm}

\begin{small}
\begin{figure}[h]
\setlength{\unitlength}{0.50mm}
\begin{picture}(280,128)(0,0)

\put(2, 118){\makebox(3,3){(1)}}
\put(9,106){\line(1,0){43}}
\put(22, 111){\makebox(20,3){genus two}}
\put(28, 98){\makebox(3,3){2}}

\put(82, 118){\makebox(3,3){(2)}}
\put(107, 116){\makebox(20,3){elliptic}}
\put(114, 106){\makebox(3,3){4}}
\put(90,112){\line(1,0){42}}
\begingroup
\linethickness{1.4pt}
\cbezier(95,118)(95,90)(98,88)(134,85)
\endgroup
\put(93, 81){\makebox(20,3){$4 \cdots 4$}}
\put(122,95){\line(0,-1){20}}
\put(129,95){\line(0,-1){20}}
\put(121, 69){\makebox(3,3){2}}
\put(128, 69){\makebox(3,3){2}}
\put(90, 94){\makebox(3,3){$K$}}

\put(162, 118){\makebox(3,3){(3)}}
\put(187, 116){\makebox(20,3){elliptic}}
\put(194, 106){\makebox(3,3){2}}
\put(170,112){\line(1,0){42}}
\begingroup
\linethickness{1.4pt}
\cbezier(175,118)(175,90)(178,88)(214,85)
\endgroup
\put(169, 97){\makebox(3,3){$K$}}
\put(174, 80){\makebox(20,3){$2 \cdots 2$}}
\put(205,95){\line(0,-1){25}}
\put(210, 77){\makebox(3,3){2D}}
\put(195, 66){\makebox(20,3){elliptic tail}}

\put(242, 118){\makebox(3,3){(4)}}
\put(269, 116){\makebox(20,3){elliptic}}
\put(276, 106){\makebox(3,3){2}}
\put(252,112){\line(1,0){40}}
\put(252,95){\line(1,0){40}}
\cbezier(268,97)(271,82)(286,82)(289,97)
\begingroup
\linethickness{1.4pt}
\put(257,117){\line(0,-1){38}}
\endgroup
\put(246, 72){\makebox(20,3){$2 \cdots 2$}}
\put(273, 80){\makebox(20,3){$2 \cdots 2$}}
\put(261, 89){\makebox(3,3){2}}
\put(250.5, 102){\makebox(3,3){$K$}}

\put(2, 50){\makebox(3,3){(5)}}
\put(27, 48){\makebox(20,3){elliptic}}
\put(34, 38){\makebox(3,3){2}}
\put(10,44){\line(1,0){42}}
\begingroup
\linethickness{1.4pt}
\cbezier(15,50)(15,22)(18,20)(54,17)
\endgroup
\put(9, 28){\makebox(3,3){$K$}}
\put(11, 14){\makebox(20,3){$2 \cdots 2$}}
\put(46,22){\line(0,-1){42}}
\put(40, -7){\makebox(3,3){4}}
\put(43,4){\line(1,0){40}}
\put(74,7){\line(0,-1){10}}
\put(80,7){\line(0,-1){10}}
\put(73, -9){\makebox(3,3){2}}
\put(79, -9){\makebox(3,3){2}}
\put(49, 7){\makebox(20,3){$4 \cdots 4$}}
\put(43,-14){\line(1,0){15}}
\put(53, -20){\makebox(3,3){2}}

\put(82, 50){\makebox(3,3){(6)}}
\put(109, 48){\makebox(20,3){elliptic}}
\put(116, 38){\makebox(3,3){2}}
\put(92,44){\line(1,0){42}}
\begingroup
\linethickness{1.4pt}
\put(97,50){\line(0,-1){61}}
\endgroup
\put(91, 24){\makebox(3,3){$L$}}
\put(100, 18){\makebox(20,3){$2 \cdots 2$}}
\put(109, -2){\makebox(20,3){elliptic}}
\put(116, -12){\makebox(3,3){2}}
\put(92,-6){\line(1,0){42}}

\put(162, 50){\makebox(3,3){(7)}}
\put(175,45){\line(1,0){42}}
\put(188, 39){\makebox(3,3){8}}
\put(197,53){\line(0,-1){14}}
\put(200, 50){\makebox(3,3){4}}
\begingroup
\linethickness{1.4pt}
\put(175,2){\line(1,0){42}}
\endgroup
\put(194, 5){\makebox(3,3){$L$}}
\put(185, -4){\makebox(20,3){$2 \cdots 2$}}
\put(180,50){\line(0,-1){22}}
\put(180,18){\line(0,-1){22}}
\put(171, 21){\makebox(18,3){$6,4,2$}}
\put(212,50){\line(0,-1){22}}
\put(212,18){\line(0,-1){22}}
\put(203, 21){\makebox(18,3){$6,4,2$}}
\put(182, -18){\makebox(30,3){$K_P \geq 0 \: (\delta_P^*=0)$}}

\put(248,44){\line(1,0){40}}
\put(248,6){\line(1,0){40}}
\put(254,50){\line(0,-1){50}}
\put(282,50){\line(0,-1){50}}
\put(270,53){\line(0,-1){16}}
\put(273,50){\makebox(3,3){4}}
\put(261,39){\makebox(3,3){8}}
\put(249,25){\makebox(3,3){6}}
\put(284.5,25){\makebox(3,3){6}}
\put(267,0){\makebox(3,3){4}}
\put(258, -16){\makebox(30,3){$K_P = -1 \: (\delta_P^*=1)$}}

\end{picture}
\end{figure}

\bigskip

\begin{flushright}
(Table XI continued)
\end{flushright}

\pagebreak

\begin{figure}[h]
\setlength{\unitlength}{0.50mm}
\begin{picture}(280,210)(0,-10)

\put(2, 202){\makebox(3,3){(8)}}
\put(15,191){\line(1,0){42}}
\put(26, 185){\makebox(3,3){6}}
\put(37,195){\line(0,-1){10}}
\put(34, 197){\makebox(6,3){4,2}}
\put(37,202){\line(0,1){6}}
\put(20,195){\line(0,-1){18}}
\put(20,167){\line(0,-1){18}}
\put(13, 170){\makebox(12,3){$4,2$}}
\put(52,195){\line(0,-1){18}}
\put(52,167){\line(0,-1){18}}
\put(45, 170){\makebox(12,3){$4,2$}}
\begingroup
\linethickness{1.4pt}
\put(15,154){\line(1,0){42}}
\endgroup
\put(10, 153){\makebox(3,3){$L$}}
\put(26, 158){\makebox(20,3){$2 \cdots 2$}}
\put(22, 141){\makebox(30,3){$K_P \geq 0 \: (\delta_P^*=0)$}}

\put(87,191){\line(1,0){40}}
\put(97, 185){\makebox(3,3){6}}
\put(107,195){\line(0,-1){10}}
\put(104, 197){\makebox(6,3){4,2}}
\put(107,202){\line(0,1){6}}
\put(91,195){\line(0,-1){40}}
\put(123,195){\line(0,-1){40}}
\put(87,159){\line(1,0){40}}
\put(86, 174){\makebox(3,3){4}}
\put(125, 174){\makebox(3,3){4}}
\put(105, 162){\makebox(3,3){2}}
\put(95, 146){\makebox(30,3){$K_P = -1 \: (\delta_P^*=1)$}}

\put(162, 202){\makebox(3,3){(9)}}
\put(172,192){\line(1,0){48}}
\put(186, 195){\makebox(3,3){4}}
\begingroup
\linethickness{1.4pt}
\cbezier(175,196)(178,175)(197,175)(200,196)
\endgroup
\put(172, 183){\makebox(3,3){$L$}}
\put(207,200){\line(0,-1){21}}
\put(215,200){\line(0,-1){21}}
\put(205.5, 173){\makebox(3,3){2}}
\put(213.5, 173){\makebox(3,3){2}}
\put(177, 172){\makebox(20,3){$2 \cdots 2$}}

\put(242, 202){\makebox(3,3){(10)}}
\put(252,192){\line(1,0){52}}
\begingroup
\linethickness{1.4pt}
\cbezier(255,196)(258,175)(276,175)(279,196)
\endgroup
\put(253, 182){\makebox(3,3){$L$}}
\put(283, 185){\makebox(20,3){elliptic}}
\put(290, 196){\makebox(3,3){2}}
\put(257, 172){\makebox(20,3){$2 \cdots 2$}}

\put(2, 127){\makebox(3,3){(11)}}
\put(10,118){\line(1,0){54}}
\begingroup
\linethickness{1.4pt}
\cbezier(13,121)(17,101)(29,101)(32,122)
\endgroup
\put(10, 110){\makebox(3,3){$L$}}
\cbezier(41,121)(44,101)(58,101)(61,122)
\put(35, 122){\makebox(3,3){2}}
\put(12, 99){\makebox(20,3){$2 \cdots 2$}}
\put(41, 99){\makebox(20,3){$2 \cdots 2$}}

\put(82, 127){\makebox(3,3){(12)}}
\put(92,123){\line(1,0){50}}
\put(118, 127){\makebox(3,3){4}}
\begingroup
\linethickness{1.4pt}
\cbezier(95,126)(98,103)(112,103)(115,126)
\endgroup
\put(91.5, 112){\makebox(3,3){$L$}}
\cbezier(124,126)(127,105)(140,109)(144,109)
\put(95, 101){\makebox(20,3){$2 \cdots 2$}}
\put(129, 116){\makebox(20,3){$4 \cdots 4$}}
\put(137,113){\line(0,-1){11}}
\put(142,113){\line(0,-1){11}}
\put(135, 96){\makebox(3,3){2}}
\put(141, 96){\makebox(3,3){2}}

\put(162, 127){\makebox(3,3){(13)}}
\put(173,128){\line(1,0){50}}
\put(199, 132){\makebox(3,3){2}}
\begingroup
\linethickness{1.4pt}
\cbezier(176,131)(179,108)(193,108)(196,131)
\cbezier(205,131)(208,110)(222,114)(225,114)
\endgroup
\put(173, 119){\makebox(3,3){$L$}}
\put(201, 118){\makebox(3,3){$K$}}
\put(220,118){\line(0,-1){19}}
\put(176, 106){\makebox(20,3){$2 \cdots 2$}}
\put(211, 121){\makebox(20,3){$2 \cdots 2$}}
\put(212, 105){\makebox(3,3){2D}}
\put(210, 92){\makebox(20,3){elliptic tail}}

\put(242, 127){\makebox(3,3){(14)}}
\put(253,132){\line(1,0){52}}
\put(253,106){\line(1,0){52}}
\put(268,136){\makebox(3,3){2}}
\put(268,100){\makebox(3,3){2}}
\begingroup
\linethickness{1.4pt}
\cbezier(282,135)(285,117)(299,117)(302,135)
\put(256,135){\line(0,-1){32}}
\endgroup
\put(250, 114){\makebox(3,3){$K$}}
\put(302, 125.5){\makebox(3,3){$L$}}
\cbezier(282,109)(285,91)(299,91)(302,109)
\put(258, 118){\makebox(20,3){$2 \cdots 2$}}
\put(283, 117){\makebox(20,3){$2 \cdots 2$}}
\put(283, 91){\makebox(20,3){$2 \cdots 2$}}

\put(2, 70){\makebox(3,3){(15)}}
\put(14,70){\line(1,0){52}}
\put(39,76){\line(0,-1){11}}
\put(37,59){\makebox(3,3){2}}
\put(53,73){\makebox(3,3){4}}
\begingroup
\linethickness{1.4pt}
\put(44,73){\line(0,-1){30}}
\cbezier(50,50)(53,35)(64,35)(67,50)
\endgroup
\put(43, 75){\makebox(3,3){$K$}}
\put(67, 41){\makebox(3,3){$L$}}
\cbezier(34,73)(32,41)(15,52)(11,49)
\put(49, 33){\makebox(20,3){$2 \cdots 2$}}
\put(46, 59){\makebox(20,3){$2 \cdots 2$}}
\put(9, 60){\makebox(20,3){$4 \cdots 4$}}
\put(19,54){\line(0,-1){10}}
\put(14,54){\line(0,-1){10}}
\put(18,38){\makebox(3,3){2}}
\put(12,38){\makebox(3,3){2}}
\put(40,47){\line(1,0){30}}
\put(57,50){\makebox(3,3){2}}

\put(82, 70){\makebox(3,3){(16)}}
\put(96,66){\line(1,0){40}}
\put(96,44){\line(1,0){40}}
\put(122,60){\makebox(3,3){2}}
\put(106,47){\makebox(3,3){2}}
\begingroup
\linethickness{1.4pt}
\put(100,70){\line(0,-1){30}}
\endgroup
\put(94, 54){\makebox(3,3){$L$}}
\put(132,70){\line(0,-1){30}}
\put(116,70){\line(0,-1){30}}
\put(106, 73){\makebox(20,3){$2 \cdots 2$}}
\put(89, 33){\makebox(20,3){$2 \cdots 2$}}
\put(124, 33){\makebox(20,3){$2 \cdots 2$}}

\put(162, 70){\makebox(3,3){(17)}}
\put(176,66){\line(1,0){40}}
\put(176,44){\line(1,0){40}}
\begingroup
\linethickness{1.4pt}
\put(180,70){\line(0,-1){30}}
\endgroup
\put(174, 54){\makebox(3,3){$L$}}
\put(202,70){\line(0,-1){30}}
\put(212,71){\line(0,-1){9}}
\put(212,48){\line(0,-1){9}}
\put(170, 33){\makebox(20,3){$4 \cdots 4$}}
\put(204, 53){\makebox(20,3){$2 \cdots 2$}}
\put(190,69){\makebox(3,3){4}}
\put(190,47){\makebox(3,3){4}}
\put(211,74){\makebox(3,3){2}}
\put(211,33){\makebox(3,3){2}}

\put(242, 70){\makebox(3,3){(18)}}
\put(256,66){\line(1,0){50}}
\cbezier(275,70)(278,41)(252,52)(255,49)
\cbezier(284,70)(287,55)(301,55)(304,70)
\put(262,54){\line(0,-1){10}}
\put(257,54){\line(0,-1){10}}
\put(251,58){\makebox(20,3){$4 \cdots 4$}}
\put(283,53){\makebox(20,3){$4 \cdots 4$}}
\put(261,38){\makebox(3,3){2}}
\put(255,38){\makebox(3,3){2}}
\put(278,69){\makebox(3,3){4}}

\put(2, 17){\makebox(3,3){(19)}}
\put(12,13){\line(1,0){56}}
\begingroup
\linethickness{1.4pt}
\cbezier(16,17)(19,-3)(35,-3)(38,17)
\endgroup
\put(12, 6){\makebox(3,3){$L$}}
\put(16,-2){\makebox(20,3){$8 \cdots 8$}}
\put(48,17){\line(0,-1){12}}
\put(47,0){\makebox(3,3){2}}
\put(64,17){\line(0,-1){11}}
\put(60,0){\makebox(10,2){6,4,2}}
\put(64,-2){\line(0,-1){9}}
\put(26,16){\makebox(3,3){8}}

\end{picture}
\end{figure}
\end{small}


\begin{small}

\end{small}

\bigskip

\begin{flushleft}
Tadashi Ashikaga, \\
Research Institute for Engineering and Technology, 
Tohoku-Gakuin University, \\
Shimuzu-koji, Wakabayashi-ku, 
984-8588, Sendai, Japan; \\
e-mail: ashikaga@g.tohoku-gakuin.ac.jp
\end{flushleft}

\end{document}